\RequirePackage{fix-cm}
\documentclass[10pt,a4paper]{article}
\usepackage[hmargin=1.04in,top=1.02in,bottom=1.04in,includeheadfoot,headheight=14pt,headsep=8pt,footskip=20pt]{geometry}
\usepackage{amsmath,amssymb,amsthm,mathtools,booktabs,array,graphicx,adjustbox}
\usepackage{microtype,enumitem,xcolor,fancyhdr,needspace}
\usepackage[unicode,colorlinks=true,breaklinks=true,bookmarksopen=true,bookmarksopenlevel=0,bookmarksnumbered=true]{hyperref}
\definecolor{deep}{HTML}{16374F}\definecolor{link}{HTML}{046861}
\hypersetup{linkcolor=link,urlcolor=link,citecolor=link,pdftitle={The sharp uniform constant in the Manickam--Mikl\'os--Singhi problem},pdfauthor={Shiao Liu}}
\newcommand{\gout}{g_{\mathrm{out}}}
\newcommand{\estar}{e_{\star}}
\newcommand{\E}{\mathbb E}
\DeclareMathOperator{\Var}{Var}
\newcommand{\ind}{\mathbf 1}
\newcommand{\Rstar}{\mathcal R_{*}}
\newcommand{\Rzero}{\mathcal R_{0}}

\newcommand{\ax}[1]{\href{https://doi.org/10.48550/arXiv.#1}{doi:10.48550/arXiv.#1}}
\newtheorem{theorem}{Theorem}[section]
\newtheorem{lemma}[theorem]{Lemma}
\newtheorem{proposition}[theorem]{Proposition}
\newtheorem{corollary}[theorem]{Corollary}
\theoremstyle{remark}
\allowdisplaybreaks[2]
\setlist{nosep,leftmargin=*}
\def\LongProof{1}
\definecolor{ink}{HTML}{142839}
\colorlet{accent}{link}
\definecolor{muted}{HTML}{405968}
\newcommand{\paperref}[2]{\hyperref[#1]{#2}}
\makeatletter
\newcommand{\markid}[2]{\phantomsection\def\@currentlabel{#1}\label{#2}}
\makeatother
\newsavebox{\formula}
\newcommand{\eqblock}[1]{%
\par\nobreak\noindent\sbox{\formula}{$\displaystyle #1$}%
\ifdim\wd\formula>1.33\linewidth\typeout{WIDE \the\inputlineno: \the\wd\formula}\fi
\makebox[\linewidth][c]{\adjustbox{max width=.985\linewidth}{\usebox{\formula}}}\par}
\newcommand{\headtwo}[1]{{\sffamily\bfseries\color{ink}\fontsize{16}{20}\selectfont #1\par}\nobreak\vspace{.8mm}{\color{accent}\hrule height .7pt}\nobreak\vspace{1.2mm}}
\newcommand{\headthree}[1]{\Needspace{5.5\baselineskip}\par\addvspace{7pt}{\sffamily\bfseries\large\color{accent}#1\par}\nobreak}
\newcommand{\headfour}[1]{\Needspace{4.3\baselineskip}\par\addvspace{5pt}{\sffamily\bfseries\color{ink}#1\par}\nobreak}
\newcommand{\navline}[3]{\noindent\hyperref[#1]{\makebox[.104\linewidth][l]{\color{accent}\sffamily\bfseries #2}#3\enspace\dotfill\enspace\textsf{\pageref*{#1}}}\par}
\newenvironment{extended}{\begingroup\setlength{\parindent}{0pt}\setlength{\parskip}{2.1pt plus .6pt minus .7pt}\linespread{1.0}\normalsize\emergencystretch=3em\raggedbottom}{\par\endgroup}
\newcommand{\detailref}[2]{\ifdefined\LongProof\hyperref[#1]{#2}\else#2\fi}
\DeclareUnicodeCharacter{00B7}{\ensuremath{\cdot}}
\hypersetup{pdfproducer={},pdfcreator={}}
\ifdefined\pdfinfoomitdate\pdfinfoomitdate=1\fi
\ifdefined\pdfsuppressptexinfo\pdfsuppressptexinfo=15\fi

\newcommand{\route}[3]{\noindent\hyperref[#1]{\makebox[.085\linewidth][l]{\color{accent}\sffamily\bfseries #2}#3\enspace\dotfill\enspace\textsf{\pageref*{#1}}}\par}
\makeatletter
\renewcommand{\section}{\@startsection{section}{1}{0pt}
  {-3ex plus -1ex minus -.2ex}{1.45ex plus .2ex}
  {\normalfont\sffamily\fontsize{16}{20}\selectfont\bfseries\color{ink}}}
\renewcommand{\subsection}{\@startsection{subsection}{2}{0pt}
  {-2.5ex plus -.7ex minus -.2ex}{1.05ex plus .15ex}
  {\normalfont\sffamily\large\bfseries\color{accent}}}
\makeatother
\begin{document}
\setlength{\abovedisplayskip}{5pt plus 2pt minus 2pt}
\setlength{\belowdisplayskip}{5pt plus 2pt minus 2pt}
\thispagestyle{plain}
\begin{center}
{\LARGE\bfseries\color{deep} The sharp uniform constant in the\\[3pt] Manickam--Mikl\'os--Singhi problem\par}
\vspace{9pt}
{\large Shiao Liu}\par\vspace{2pt}
{\small Independent Researcher, Beijing, China\quad
\href{mailto:liushiao1@gmail.com}{\texttt{liushiao1@gmail.com}}}
\end{center}
\begingroup
\linespread{1.07}\normalsize
\setlength{\parskip}{3pt plus .5pt minus .5pt}
\setlength{\abovedisplayskip}{7pt plus 2pt minus 1pt}
\setlength{\belowdisplayskip}{7pt plus 2pt minus 1pt}
\begin{abstract}\normalsize
How few of the $k$-subsets of a zero-sum list can have nonnegative sum?
We prove that the minimum proportion is $k/n$ whenever $3n>10k$.
The constant is sharp already for triples. Sampling both extensions
of a set and sets disjoint from it bounds how often a set containing
a largest weight can fail. We then count by the largest two or three
weights. Ordering the conditional success probabilities lets us compare
these counts by partial sums. The proof uses exact finite calculations
and five seven-sum bounds from the literature.
\end{abstract}
\section{Why a star can lose}\label{first}
Write $x(S)=\sum_{i\in S}x_i$ and call a set \emph{successful} if
$x(S)\ge0$. All coordinates are labelled. For $1\le k\le n$ let
\[
 N_+(x;k)=\#\{S\in\tbinom{[n]}k:x(S)\ge0\},
 \qquad Q(n,k)=\min_{\sum_i x_i\ge0}N_+(x;k)/\tbinom nk .
\]
In the list $(n-1,-1,\ldots,-1)$ a set succeeds exactly when it contains
the first label. This family is a \emph{star}. Manickam and Mikl\'os~\cite{MM}
and Manickam and Singhi~\cite{MS} asked whether there are always at least
as many successful sets as members of a star when $n\ge4k$.

\begin{theorem}\label{thm:main}
If $3n>10k$ and $\sum_i x_i\ge0$, then
$N_+(x;k)\ge\binom{n-1}{k-1}$. Hence $Q(n,k)=k/n$.
\end{theorem}
The bound for $n\ge4k$ is known~\cite{FC,IKT,WL}. We use
\cite[Theorem~4]{IKT} in that range and prove the bound for every pair
with $10k/3<n<4k$.

\paragraph{Why a partition almost works.}
If $n=mk$, a random partition into $m$ sets of size $k$ has at least
one successful part. Its expected number of successes is therefore
at least one, giving the lower bound $1/m=k/n$.
With labels left over, a single unused positive weight can carry
the entire surplus. All the complete parts may fail.

\paragraph{A loss of one triple.}
Take seven copies of $3$ and three copies of $-7$. The total is zero
and only all-positive triples succeed. Fix one of the seven positive
labels and compare the successes with its star.
\[
 \underbrace{\binom92-\binom62}_{21\ \text{failures inside}}
 \quad>\quad
 \underbrace{\binom63}_{20\ \text{successes outside}} .
\]
Thus $35$ triples succeed, one short of $36$. Consequently no constant
$C<10/3$ can ensure the conclusion for every $n>Ck$. The example also shows why local
repairs are difficult. In any failed set containing a largest weight,
\emph{every} replacement of that weight still fails. Where can the
missing successes come from?

\clearpage\subsection{Two ways to leave a star}\label{intro:shift}
For this overview take $k\ge3$ and $n>3k$.
Subtracting the mean can only decrease the number of successes. Scale
the largest weight to $1$, setting aside the trivial all-zero case.
Fix its label, say $1$, and write $\beta$ for the fraction of failures
inside its star and $\gout$ for the fraction of successes outside. There are
$r=(n-k)/k$ times as many sets outside as inside. The exact comparison is
\[
 \frac{N_+(x;k)-\binom{n-1}{k-1}}{\binom{n-1}{k-1}}
 =r\gout-\beta .
\]
Suppose that $r\gout<\beta$. Take a uniform $(k-1)$-set $D$ avoiding label $1$
and write $X=1+x(D)$. For this \emph{same} $D$, measure the fraction
of successes in two families of $k$-sets avoiding $1$.
\begin{align*}
 U(D)&=\Pr(x(S)\ge0\mid S\supset D),\\
 V(D)&=\Pr(x(S)\ge0\mid S\cap D=\varnothing).
\end{align*}
Here $S$ is uniform off the star and the probabilities are evaluated
with $D$ fixed. Both functions average to $\gout$ by symmetry. Yet on
the event $X<0$ their behaviour is quite different.
\begin{itemize}[label=$\bullet$,leftmargin=1.6em,itemsep=3pt,topsep=4pt]
\item Every extension replaces $1$ by a weight at most $1$. Thus $U(D)=0$.
In fact the average new sum is $X-1-X/(n-k)$.
\item A disjoint sample comes from the unused labels, of total $-X>0$.
A lower bound $\tau/r$ on their success fraction gives $V(D)\ge\tau/r$.
\end{itemize}

\paragraph{The ten-label example again.}
If $D$ consists of one positive and one negative label, its star triple
fails. Among the seven unused labels five are positive, so
$U(D)=0$ while $V(D)=\binom53/\binom73=2/7$.
If both labels in $D$ are negative, $U(D)$ is still zero but $V(D)=4/7$.
The problem is that several failed sets can point to the same successes.

\paragraph{Why add a function that vanishes?}
On every failure, $V+\omega U$ has the same value as $V$.
A suitable $\omega$ can lower the variance bound for $V+\omega U$.
For instance, if $D$ contains a particularly large weight, this helps
extensions but removes that weight from every disjoint sample.
The linear contributions have opposite signs. Section~3.4 turns this
observation into a bound
\[
 \operatorname{Var}\{r(V+\omega U)\}\le S_\omega^2 \gout(1-\gout).
\]
Taking the covariance with $\mathbf1_{\{X<0\}}$ and using $r\gout<\beta$
gives, for $n>3k$ and $\omega\ge0$,
\[
 \tau\le(1+\omega)\beta+
 S_\omega\sqrt{(1-\beta)(1-\beta/r)/r}.
\]

\paragraph{A numerical consequence.}
For a minimal counterexample at $(37,11)$, Lemma~4.1 gives $\tau=.686$.
With the unshifted norm bound the right side at $\beta=.30$ exceeds $.79$.
With $\omega=.14$ we may take $S_\omega=2/3$, giving less than $.681$.
The right side is concave in $\beta$ and exceeds $\tau$ at $1$,
so now $\beta>.30$. Which weights could cause so many losses? To find
out we separate the sets containing the second largest weight from
those that avoid it.

\clearpage\subsection{An ordered count and its three partial sums}\label{intro:order}
Call the three largest labelled weights $1,a,c$, even when values
coincide. A failed star set leaves positive total outside it,
so $a>0$. Distinguish $1,a$ and call the remaining $M=n-2$ labels
the tail. Count in units of $\binom{M}{k-1}$ and put
\[
 \rho=\frac{M-k+1}{k},\qquad \lambda=\frac{k-1}{M-k+2}.
\]
\begin{center}
\begin{tabular}{@{}lcccc@{}}\toprule
Distinguished labels present & $1$ alone & $a$ alone & neither & both\\\midrule
Number of sets in these units & $1$ & $1$ & $\rho$ & $\lambda$\\
Fraction successful & $g_1$ & $g_a$ & $F$ & $1-\delta$\\\bottomrule
\end{tabular}
\end{center}
The star has size $1+\lambda$. Its losses and the successes outside it are
\[
 (1+\lambda)\beta=1-g_1+\lambda\delta,\qquad
 (1+\lambda)r\gout=g_a+\rho F.
\]
Thus the bound on $\beta$ constrains $g_1$ and $\delta$ together.
The deficit $r\gout<\beta$ becomes
\[
 g_1+g_a+\rho F<1+\lambda\delta .
\]
We also have $g_1\ge g_a\ge F$. Indeed $1\ge a$, and replacing a
uniform member of a tail $k$-set by $a$ can only increase its sum.

For the ten labels on page~1, take two positive labels. Then
$g_1=g_a=10/28$, $F=10/56$ and $\delta=3/8$.
With $\rho=2$ and $\lambda=2/7$, the deficit reads $30/28<31/28$.
The missing triple is still visible.

\paragraph{The three differences.}
For any coefficients $u,v,w$, the identity
\[
 u g_1+v g_a+w F
 =u(g_1-g_a)+(u+v)(g_a-F)+(u+v+w)F
\]
gives an upper bound of zero whenever the three partial sums are
nonpositive. In particular, $w$ itself may be positive.

\paragraph{Why these particular probabilities occur.}
For a random $(k-1)$-sum $Z$ from the tail put
$b=(1+a)/(M-k)$ and $T=\mathbb E(Z-b)_+$, where $y_\pm=\max(\pm y,0)$.
Splitting at $-1,-a,b$ gives
\[
 \mathbb E(1+Z)_+
 \le (1-a)g_1+(a+b)g_a+T .
\]
Adding a random unused tail label gives conditional mean
$(M-k)(Z-b)/(M-k+1)$. By bounding the mean sum of a successful
extension we get $T\le q\rho F$ for a suitable $q$.
To compare the display with $Q(g_1+g_a+\rho F)$ we need only control
\[
 1-a-Q,\qquad 1+b-2Q,\qquad 1+b+\rho q-(2+\rho)Q .
\]
Put $\mu=\mathbb E(1+Z)$ and $e_1=\mathbb E(1+Z)_-$.
A failure with both labels still fails on replacing $a$ by a random
unused tail label, with conditional mean sum below $-a$. Thus
$e_1\ge a\delta$. If the three partial sums are nonpositive at $Q=\mu>0$
and $\lambda\mu\le a$, we have an immediate contradiction
\[
 \mu+e_1\le\mu(g_1+g_a+\rho F)<\mu(1+\lambda\delta)\le\mu+e_1 .
\]
\clearpage\subsection{Why the third weight decides the count}\label{intro:third}
Consider the 23 coprime pairs with $10/3<n/k<24/7$ and $11\le k<30$.

\paragraph{What a loss costs.}
For the full star put $\estar=\mathbb E X_-$.
Let $Y$ be the sum obtained by replacing the maximum as on
page~\pageref{intro:shift}. Its mean is $-k/(n-1)$. Write $m$ for
the mean of $Y$ given success, taking $m=0$ if there are no successes.
Every failure contributes at least one unit in conditional expectation
to $Y_-$. More precisely,
\[
 \beta+\left(1-\frac1{n-k}\right)\estar\le\mathbb E Y_-
 =m\gout+\frac{k}{n-1}.
\]
At $(37,11)$ the bound $\beta>.30$ on page~\pageref{intro:shift} gives
\[
 \frac{25}{26}\estar\le m\gout+\frac{11}{36}-\beta
       <m\gout+\frac{1}{180}.
\]
Thus deep losses in the star require a large contribution from successes
outside it. Section~4 compares the second moments of
$X$ and $Y$. Both variances depend on the same centred sum of squares. This bounds $d=\sum_i x_i^2$ and
$\sigma=-\min_i x_i$ on the scale with maximum $1$.

\paragraph{Forcing a second large weight.}
These bounds control the multiplier $q$ on page~\pageref{intro:order}.
When $2\mu>1+b$, the third
partial sum allows
\[
 q=\mu+\frac{2\mu-1-b}{\rho}>\mu .
\]
This weaker requirement on $T$ is easier to prove. With $Q=\mu$, the first partial
sum is nonpositive exactly when $a\ge(k-1)/(n-k-1)$, since
$\mu=1-(k-1)(1+a)/(n-2)$. In \hyperref[uniformrange]{Section~5.4}
one quadratic estimate therefore treats the interval from this
threshold to $.60$. For smaller $a$ we retain the term in $g_1$ or
compare third moments. For larger $a$ we exploit disjoint failures.
Together these arguments force $a>.67$ in all 23 cases.

\paragraph{Using the third weight twice.}
Suppose first that $c$ is small. After removing $1,a$, \emph{every}
tail entry is at most $c$. This improves the exchange bound on $T$.
Together with the conditional variance it rules out $c\le.35$ in the
same 23 cases.

If $c$ is large, remove it too. The sets containing $a,c$ but missing
$1$ now contribute a separate term. In units of $\binom{n-3}{k-1}$,
write $\lambda'$ for their number and $D$ for the number of failures
containing at least two distinguished labels. If $L$ counts successes
with at most one such label, then
\[
 \text{excess over the star}=L-1+\lambda'-D .
\]
For a fixed tail sample the three pair sums are ordered, so their
failure events are nested. Write $e'=\mathbb E(1+Z')_-$ for a random
$(k-1)$-sum $Z'$ on the shorter tail. Successive pair failures
require a weakly larger mean deficit after a random extension.
We bound the number of failed pairs by a line of slope $s$ in that
deficit, reserving the excess above the last threshold for triples.
Averaging gives $D\le se'+C$.
Section~6 multiplies the truncation inequality by the same $s$ and
uses the ordered probabilities to get $L\ge se'+B$. Hence
\[
  L-1+\lambda'-D\ge (se'+B)-1+\lambda'-(se'+C)=B+\lambda'-1-C>0 .
\]
The negative part cancels, and both possibilities for $c$ are excluded.
\clearpage\subsection{How the proof closes}\label{guide}

\paragraph{Where the finite list comes from.}
Take a counterexample with $k$ minimal among all pairs with $3n>10k$.
A common divisor would let us group the labels and reduce $k$.
Thus $\gcd(n,k)=1$. We have $n<4k$ by~\cite[Theorem~4]{IKT}.
Two identities determine which smaller samples are available.
\[
 \begin{aligned}
 3(n-3)-10(k-1)&=(3n-10k)+1,\\
 3(n-2k)-10(n-3k)&=24k-7n.
 \end{aligned}
\]
On removing three labels of total $A$, we shift the remaining weights
by $A/(n-3)$ before applying induction at $k-1$. After two disjoint
failures, the unused weights have positive total. Center them and
reverse signs. A nonnegative $(n-3k)$-sum then leaves a positive
$k$-sum in the original weights. This use of induction requires
$n/k<24/7$.

\paragraph{The infinite ranges.}
For $7/2<n/k<4$, the three-label count rules out $c\ge.30$
once $a$ is large and $d$ is small. For $39/11\le n/k<4$,
Appendices A--B exclude the other case by counting with two labels.
For $7/2<n/k<39/11$, Appendix C
deletes the two smallest entries in succession and forces the same
conditional probability $g_1$ to satisfy $g_1<.534$ and $g_1>.545$.

For $24/7<n/k<7/2$, Appendix D forces $a>.69$, $c<.35$ and $d\le7.25$
in its two ranges. Sampling after two disjoint failures rules out this
combination, with a separate complement estimate in place of the second
induction above. Appendices E--F treat the exceptional pairs.
For $10/3<n/k<24/7$ and $k\ge30$, the same three bounds follow in F.
Now the second induction supplies the missing tail successes.

The ratios $7/2,24/7,17/5$ reduce by grouping to $(7,2),(24,7),(17,5)$.
Their respective inputs are a direct count, Hartke--Stolee~\cite{HS}
and an integer certificate. Of the 25 coprime pairs with $k<30$ in
$(10/3,24/7)$, this removes $(17,5)$. There are 17 pairs below $17/5$
and seven above it.

\paragraph{The last two cases.}
For 23 pairs the logic of Sections~4--6 is
\[
 \begin{gathered}
 \text{more losses than gains}
 \quad\Longrightarrow\quad d<9.44,\quad \sigma<1.92,\quad a>.67,\\
 \underbrace{c>.35}_{\text{keep two labels}}
 \qquad\text{and}\qquad
 \underbrace{c<.35}_{\text{keep three labels}} .
 \end{gathered}
\]
At $(27,8)$ we only obtain $a>.60$. The two-label argument gives
$c>.50$ if $a\le.70$ and $c>.38$ otherwise. In the second range
Section~7 uses two lower shadows. One bounds the failures containing
$a,c$. The other counts successes containing $c$ by considering
\emph{all} eight deletions of each successful tail 8-set. When fewer than
$\binom{21}8$ such sets succeed, Kruskal--Katona lets us bound the
shadow from below using the initial colex segment on 21 labels. There a 7-set has
at most $21-7=14$ extensions, compared with $24-7=17$ on the full tail. This gives the
factor $17/14$ needed to finish the count.

\paragraph{What must be checked.}
Sections~2--7 give the deduction. Appendices G--M supply the remaining
comparisons and certificates. Section~2.5 identifies the five external
seven-sum bounds from~\cite{HS}.

\par\endgroup

\clearpage\subsection{The scope of the result}\label{scope}
Let $f(k)$ be the least integer $m\ge k$ for which $Q(n,k)=k/n$ for all
$n\ge m$. The theorem and the example give
\[
 f(k)\le \lfloor 10k/3\rfloor+1,\qquad
 \sup_{k\ge1}\frac{f(k)-1}{k}=\frac{10}{3}.
\]
The supremum is attained at $k=3$. This argument makes no assertion
about the other points on $3n=10k$.

\paragraph{Known bounds.}
Fan and Chen~\cite{FC},
Iarovikova, Kupavskii and Tian~\cite{IKT}, and Wen and Lv~\cite{WL}
prove the bound for $n\ge4k$. Fan and Chen also prove stability and a
signed Bernoulli bound for $p\le1/4$~\cite[Corollary~5.2]{FC}.
Wen and Lv obtain the bound for $n\ge(4-\delta)k$ for some absolute
$\delta>0$ and all sufficiently large $k$.
We use the shifted exchange of~\cite[Lemma~4.1]{WL} and derive
\cite[Corollary~8]{IKT} from the operators used to compare stars
and complements. Section~2.5 lists the inputs from~\cite{HS}.

The author's earlier manuscript~\cite{old} treats $n\ge4k$ by
disjoint sampling and slice moments. We use no result from that manuscript.

For $k\ge3$, Hartke and Stolee~\cite[Conjecture~2]{HS} propose
as the individual threshold the first $N_k\ge k+3$ for which
$\binom{N_k-3}{k}\ge\binom{N_k-1}{k-1}$, a prediction with limiting
ratio about $3.147899$. Theorem~\ref{thm:main} leaves this finer problem open.

\subsection{An application to independent sampling}
We pass from sampling without replacement to independent sampling
as in~\cite{WL}. For positive weights see~\cite{Liu} for $p\le1/3$.
\begin{corollary}\label{cor:bernoulli}
Let $B_1,\ldots,B_m$ be independent Bernoulli variables with common
parameter $0\le p\le3/10$. For any real $u_1,\ldots,u_m$,
\[
 \Pr\left(\sum_{i=1}^m u_i(B_i-p)\ge0\right)\ge p.
\]
\end{corollary}
\begin{proof}
Assume $p>0$. Pad the weights with zeros to length $N$ and subtract
their mean. Set $b=\lceil pN\rceil-1$. For large $N$, $1\le b<3N/10$.
By Theorem~\ref{thm:main}, the inclusion indicators $I_i$ of a uniform
$b$-set satisfy $\Pr(\sum_i u_i(I_i-b/N)\ge0)\ge b/N$. Each specified
pattern with $j$ ones on the first $m$ coordinates has probability
$(b)_j(N-b)_{m-j}/(N)_m$, with falling factorials. This converges to
$p^j(1-p)^{m-j}$. Every pattern giving a strictly negative limiting sum
is eventually negative. Summing over these finitely many patterns proves
the claim, including the case of atoms at zero.
\end{proof}

For $0<p\le3/10$, a single positive coefficient attains the bound. We do not claim optimality
of the range of $p$. Three coefficients equal to $-1$ give
$(1-p)^3$ for $0<p<1/3$, so the range cannot extend beyond
the root $p_*\simeq .317672$ of $(1-p_*)^3=p_*$.

\medskip\noindent\textit{Conventions.}
We reserve $Q(n,k)$ for the minimum over all eligible vectors. The symbols $x_i$ refer to labelled
entries even when their weights agree. All terminating decimals in the
proof denote exact rationals. The \hyperref[appguide]{appendix index}
gives the hypotheses and location of each technical calculation.
\clearpage\section{Two reductions in sample size}\label{s2}

\subsection{A strict counterexample and grouping}

Suppose Theorem 1.1 fails. Choose a counterexample with $k$ minimal
among \emph{all} pairs satisfying $3n>10k$. Clearly $k>1$.
Subtract the mean from every weight. This preserves every strictly
negative $k$-sum. Now increase one largest weight by $(n-1)\varepsilon$
and decrease each other weight by $\varepsilon$. The total remains zero.
A $k$-sum changes by $(n-k)\varepsilon$ or $-k\varepsilon$, according as
it contains the chosen label or avoids it. Choose $\varepsilon>0$ small
enough to preserve all nonzero signs. The number of nonnegative sums
has not increased, and none of the $k$-sums vanishes. We call this a
\emph{strict counterexample}. In such a population success and failure
mean a positive and a negative sum, respectively. When using induction
we count zero sums as successes.

\begin{lemma}\label{s2:group}
For every positive integer $b$ we have $Q(bn,bk)\ge Q(n,k)$.
\end{lemma}
\begin{proof}
Partition the $bn$ labels uniformly into $n$ labelled groups of size
$b$. Conditional on this partition, take the group sums as weights.
A uniform choice of $k$ groups succeeds with probability at least
$Q(n,k)$. By permutation symmetry its union is marginally uniform
among the $bk$-sets.
\end{proof}

In particular, $\gcd(n,k)=1$ in the minimal counterexample. Otherwise
we could divide both parameters by their common divisor, apply
minimality at the same ratio and then use Lemma~\ref{s2:group}.

We also record a base case for grouping. Order seven weights as $x_1\ge\cdots\ge x_7$. If at most five pairs
succeed, then
\[
 x_1+x_7<0,\qquad x_2+x_5<0,\qquad x_3+x_4<0 .
\]
Indeed, nonnegativity would give at least six, seven and six successful
pairs, respectively, by the ordering. Since also $x_6\le x_4<0$,
summing contradicts the total. This proves $Q(7,2)=2/7$.

\subsection{Two ways to reduce the sample size}
\begin{lemma}\label{s2:three}
In a minimal counterexample, $Q(n-3,k-1)=(k-1)/(n-3)$.
If any $n-3$ weights have sum $-A$ and $Z$ is a uniform $(k-1)$-sum
among them, then
\[
 u\ge\frac{k-1}{n-3}A\qquad\Longrightarrow\qquad
 \Pr(u+Z\ge0)\ge\frac{k-1}{n-3}.
\]
\end{lemma}
\begin{proof}
Since $3(n-3)-10(k-1)=(3n-10k)+1>0$, minimality gives the equality.
Add $u/(k-1)$ to each of the $n-3$ weights and apply it.
\end{proof}

\begin{lemma}\label{s2:complement}
Suppose the minimal counterexample also satisfies $7n<24k$.
In any population of $n-2k$ weights of strictly positive total,
a uniform $k$-sum is strictly positive with probability at least
$\chi=(n-3k)/(n-2k)$.
\end{lemma}
\begin{proof}
Put $h'=n-3k$. We have $0<h'<k$ and
\[
 3(n-2k)-10h'=24k-7n>0 .
\]
Center these weights and reverse their signs. By minimality a proportion
at least $\chi$ of the $h'$-sets have nonnegative sum. Their complements
are $k$-sets of nonnegative sum in the centered original weights, hence
of strictly positive sum before centering.
\end{proof}

\Needspace{14\baselineskip}\paragraph{A common count with three distinguished labels.}
Write $1,a,c$ for the three largest weights after centering and scaling,
$d$ for the sum of squares and $-\sigma$ for the minimum. Each row below
implies more than a star of successes. The only smaller-sample hypothesis
is $Q(n-3,k-1)\ge(k-1)/(n-3)$.
\begin{center}
\begin{tabular}{@{}lcccl@{}}
\toprule
Range & $a\ge$ & $c\ge$ & $d\le$ & Extra condition and proof\\
\midrule
$7/2<n/k<4,\ k\ge8$ & $.72$ & $.30$ & $7.25$ & \detailref{newAthree}{Lemma~A.1}\\
$10/3<n/k\le7/2,\ k\ge11$ & $.67$ & $.35$ & $9.44$ & $\sigma\le1.92$, Lemma~\ref{s6:three}\\
\bottomrule
\end{tabular}
\end{center}
Both estimates control the four types of failures containing at least two
distinguished labels by a single negative part. Their proofs use the
sampling identities of Section~3 and the \paperref{triplecomparison}{comparison in Section~6.1}
independently of the reduction below.

\subsection{Partition of the parameter range}

\begin{proposition}\label{s2:reduction}
The parameters of a minimal counterexample belong to
\[
 \Rstar=\{(n,k):1\le k<30,\ 10k<3n,\ 7n<24k,\ 5n\ne17k,\ \gcd(n,k)=1\}.
\]
\end{proposition}

\begin{proof}
Write $x=n/k$. For $x\ge4$ use \cite[Theorem~4]{IKT}.
Three boundary ratios follow directly by grouping. For $x=7/2$
use $(7,2)$ from Section~2.1. For $x=24/7$ use $(24,7)$ from \cite[Table~3]{HS}. For $x=17/5$
use $(17,5)$, for which we include an integer certificate. Lemma~\ref{s2:group}
handles all multiples in each case.

The sign of $24k-7n$ determines whether we may apply
Lemma~\ref{s2:complement} after two disjoint failures. Above $24/7$ the
appendices supply other bounds for complementary samples. Below it, one
argument works for every $k\ge30$. The remaining cuts at $18/5$, $39/11$ and $45/13$ record where we switch
the estimates for complements and extreme weights. We make no claim
that these intermediate cutoffs are sharp. The last two columns
give the decisive step and the details of each exclusion.
\begin{center}
\small\setlength{\tabcolsep}{4pt}
\begin{tabular}{@{}llll@{}}
\toprule
Ratio $x$ & Cases & Decisive step & Proof\\
\midrule
$18/5\le x<4$ & All & Two labels or direct count & \detailref{locA.0}{A.0--A.6}\\
$39/11\le x<18/5$ & All & \detailref{newBtail}{Two-label tail bound} & \detailref{locB.1}{B.1--B.6}\\
$7/2<x<39/11$ & $k\ge13$ & \detailref{twominima}{Two deletions} & \detailref{locC.1}{C.1--C.7}\\
$45/13\le x<7/2$ & $k\ge13$ & \detailref{disjointex}{Disjoint failures} & \detailref{locD.1}{D.1--D.6}\\
$24/7<x<45/13$ & $k\ge20$ & \detailref{disjointex}{Disjoint failures} & \detailref{locD.1}{D.1--D.6}\\
 & $(38,11)$ & Use $(16,5)$ & \detailref{locE.1}{E.1--E.6}\\
 & $(31,9),(55,16)$ & Use $(13,4),(23,7)$ & \detailref{locE.7}{E.7}, \detailref{locF.1}{F.1--F.6}\\
 & $(62,18)$ & Group in pairs & Lemma~\ref{s2:group}\\
$10/3<x<24/7$ & $k\ge30$ & \detailref{locE.5proof}{Common tail bound} & \detailref{locE.2A}{E.2A}, \detailref{locE.3}{E.3--E.5}, \detailref{locF.1}{F.1--F.6}\\
\bottomrule
\end{tabular}
\end{center}

If $b_1/q_1<b_2/q_2$ and $b_2q_1-b_1q_2=1$,
every pair with ratio strictly between them has a unique expression
\[
 (n,k)=i(b_1,q_1)+j(b_2,q_2),\quad
 i=b_2 k-q_2 n,\quad j=q_1 n-b_1 k.
\]
Both coefficients are positive integers. The inverse is integral, so
$\gcd(n,k)=\gcd(i,j)$. Thus $k\ge q_1+q_2$. This gives
$k\ge13$ between $7/2$ and $39/11$, and $k\ge15$ between $45/13$
and $7/2$. At $45/13$ the denominator is a multiple of $13$.

For $24/7<x<45/13$ and $k<20$ put $i=7n-24k$, $j=45k-13n$.
Then $i,j\ge1$, $13i+7j=3k<60$ and $i+j\equiv0\pmod3$.
The possibilities are $(1,2),(2,1),(1,5),(2,4)$. Substitution in
$3n=45i+24j$ gives precisely the four pairs in the table.

\Needspace{16\baselineskip}\paragraph{What one failed set tells us.}
The estimates for the open ranges start with a bound
$Q(n-k,k)\ge\tau k/(n-k)$. The $n-k$ unused labels of a failed star
set have positive total, so the bound applies after centering them.
Back on the original $n$ labels, normalize the maximum to $1$ and
let $X,Y$ be uniform $k$-sums conditional on
including and avoiding this label. The complement bound gives a lower
bound on $\Pr(X<0)$ by \eqref{s3:P}. To see how this constrains
$d=\sum_i x_i^2$, observe that both random parts sample the same
$n-1$ weights. For a sample of size $l$ the variance is proportional
to $l(n-1-l)$. Hence
\[
 \Var Y=\frac{k(n-k-1)}{(k-1)(n-k)}\Var X,
 \qquad
 \Var X=\frac{(k-1)(n-k)}{(n-1)(n-2)}
 \left(d-1-\frac1{n-1}\right).
\]
Thus the exchange estimates inside and outside the star constrain
one unknown. For example, in $7/2<x<39/11$,
\detailref{locC.2}{C.2} gives $\tau=.702$ and
\detailref{locC.3}{C.3} obtains $d<6.70$, improved to $d<6.10$
if the second largest weight $a$ is at most $.76$.

\paragraph{How a small third weight changes the count.}
In the ranges of \detailref{locA.3}{A.3}, \detailref{locB.4}{B.4}
and \detailref{locC.4}{C.4}, the two-label count forces $a>.72$.
Since $d\le7.25$, Lemma~\ref{s2:three} and the
\detailref{newAthree}{three-label bound in A.3} then force the third
largest weight $c$ below $.30$.
For $39/11\le x<4$ and $k\ge9$ the
\detailref{newBtail}{tail lemma in B.5} already excludes
$a\ge.66$, $c\le.355$, $d\le7.25$ together. Its proof is independent
of Propositions A and B, so \detailref{locA.4}{A.4} can use it as well.
\detailref{locA.4}{A.4} and \detailref{locA.5}{A.5} handle $k=8$.

Here is the comparison used on both sides of $7/2$. In the tail of
$M=n-2$ labels let $Z,Y$ be uniform sums of sizes $s=k-1$ and $k$.
Put $A=1+a$, $U=M-s$, $h=A/(U-1)$, $\rho=U/k$, $\lambda=s/(U+1)$ and
\[
 \begin{gathered}
 W=1+Z,\qquad \mu=\E W=1-sA/M,\qquad e=e_1=\E W_-,\\
 g_1=\Pr(W>0),\qquad g_a=\Pr(a+Z>0),\qquad F=\Pr(Y>0).
 \end{gathered}
\]
Here $h$ is the cutoff $b$ of Section~\ref{intro:order}.
Extend the sample for $Z$ by one uniform unused label. Its new sum has
conditional mean $(U-1)(Z-h)/U$. Thus any bound $\E Y_+\le\theta F$
implies $\E(Z-h)_+\le U\theta F/(U-1)$ by convexity. By the truncation and failure
count of Section~\ref{intro:order}, for $a>0$,
\[
 \mu+e\le(1-a)g_1+(a+h)g_a+\frac{U\theta}{U-1}F,
 \qquad g_1+g_a+\rho F<1+\lambda e/a .
\]
Eliminating $g_a$ gives
\[
 (2a+h-1)g_1<
 (a+h)(1+\lambda e/a)-\mu-e
 -\left((a+h)\rho-\frac{U\theta}{U-1}\right)F .
\]
A small upper bound on the tail entries helps reduce $\theta$ by
exchange. Once the coefficient in parentheses is positive, every
lower bound on $F$ tightens the upper bound on $g_1$ for $a>1/2$.

\phantomsection\label{twominima}\paragraph{Why delete the two smallest weights?}
For $7/2<x<39/11$ write $-\sigma,-\sigma_2$ for the two smallest
weights in increasing order. The difficulty is that $F$ could be
very small. The event $0<W\le1-a$ has probability $g_1-g_a$.
On it $(W-q)^2\ge(q+a-1)^2$ for $q>1-a$. Hence
\[
 \E W_+^2\ge 2q(\mu+e)-q^2g_1+(q+a-1)^2(g_1-g_a).
\]
Comparing this with the exchange upper bound,
\detailref{locC.5.4}{C.5.4} and \detailref{locC.5.5}{C.5.5} give
\[
 g_1<.534,\qquad F<.021,\qquad .72<\sigma<1.25,\qquad
 V_1=\frac{\sum_{i\ {\rm in\ tail}}x_i^2-\sigma^2}{(A-\sigma)^2}>.88+11F .
\]
Delete the minimum, reverse signs and divide by $A-\sigma$.
The resulting weights sum to one and have sum of squares $V_1$.
A negative $k$-sum now corresponds to an original tail success avoiding
the minimum, so its probability is at most $MF/(M-k)\le1.43F$.
Integrating \eqref{s3:ikt} over shifts bounds the third moment of the
negative part of the new sum.
Together with the lower bound on $V_1$ this forces the new maximum
$z=\sigma_2/(A-\sigma)>.20$ in \detailref{locC.6.2}{C.6.2}.

After both deletions the remaining tail has total $-R$, where
$R=A-\sigma-\sigma_2$. Its success probability is at most $2.06F$,
below the $.20$ guaranteed by \eqref{s3:ikt} and Cauchy--Schwarz
if $R\le0$. Thus $R>0$. Reversing signs and dividing by $R$ gives
a sum of squares $V_2\le1+21.1F$ by \detailref{locC.6.3}{C.6.3}.
Thus
\[
 .88+11F<V_1=z^2+(1-z)^2V_2\le z^2+(1-z)^2(1+21.1F).
\]
Convexity and the endpoint values exclude $.20\le z\le.925$.
Consequently $R=(1-z)(A-\sigma)<.096$. When $Z$ omits both minima,
$W$ has mean above $1-.30\cdot.096$ and variance below
$.22\cdot1.45\cdot.096^2$. When it includes only the second minimum,
the mean is at least $1-A/2+(\tfrac12-(s-1)/(M-2))R>0$.
The two events have probabilities at least $25/49$ and $.20$,
respectively. Chebyshev's inequality in the first and \eqref{s3:ikt}
with Cauchy--Schwarz in the second give
\[
 g_1>\frac{25}{49}
 \left(1-\frac{.22\cdot1.45\cdot.096^2}{(1-.30\cdot.096)^2}\right)
 +.20\cdot.26\cdot.71>.545 ,
\]
contradicting the upper bound on the same probability.

\phantomsection\label{disjointex}\paragraph{How two disjoint failures supply tail successes.}
In the two ranges of D and for $10/3<x<24/7$, $k\ge30$,
\detailref{locD.3}{D.3--D.4} and \detailref{locF.3}{F.3--F.4}
give $a>.69$, $c<.35$, $d\le7.25$. Choose a uniform ordered pair of
disjoint tail $s$-sets, adjoin $1,a$ respectively and let $B$ be the event that
both sets fail. A subsequent uniform $k$-set of unused labels is
marginally uniform on the tail. On $B$ the $n-2k$ unused weights
have positive total. If their success proportion is at least $\chi$,
the disjointness estimate of Section~3.3 gives
\[
 F\ge\chi\Pr(B)\ge
 \chi\left((1-g_1)(1-g_a)-\frac{s}{4U}\right).
\]
Here $s/U$ bounds the norm on centred functions and $1/4$ bounds
the product of the standard deviations of two indicators.

Put $l=n-3k$. For $24k-7n>0$, Lemma~\ref{s2:complement}
gives $\chi=l/(n-2k)$. In D the sign is reversed. Write the new sum
as the unused total minus a uniform $l$-sum. Its mean is positive,
so \eqref{s3:ikt} and Cauchy--Schwarz give
$\chi=l(k-1)/[(n-2k)(n-2k-1)]$. Substituting
$1-g_a>g_1+\rho F-\lambda e/a$ and using the upper bound on
$\lambda e/a$ from D.5.3 gives a concave quadratic in $g_1$
on the right. Testing both endpoints of the interval for $g_1$ in
\detailref{locD.5.3}{D.5.3} gives $F>.035$ in range I and $F>.033$ in II.
The resulting upper bound on $g_1$ and the exchange bound on
$\E W_+^2$ contradict $(\mu+e)^2\le g_1\E W_+^2$.

The \detailref{locE.5.1}{common tail lemma in E.5.1} gives this
contradiction for $10/3<x<24/7$ for $k\ge25$ under the three weight
bounds above. Its \detailref{locE.5proof}{proof} retains the dependence
on $F$ in the truncation estimate. We apply it here for $k\ge30$.
For $(31,9),(38,11),(55,16)$ the complementary pairs are
$(13,4),(16,5),(23,7)$ respectively. The counts in Section~\ref{smallcases}
supply $\chi$ for the first pair in \detailref{locE.7}{E.7} and
\detailref{locF.5}{F.5}, the second in \detailref{locE.5.4}{E.5.4} and
$.79(7/23)$ for the third in the \detailref{locE.5proof}{proof of E.5.1}. This excludes every
remaining pair outside $\Rstar$.
\end{proof}

\clearpage\subsection{The remaining pairs}
The cut $17/5$ splits $(10/3,24/7)$ into two intervals with determinant
one. Applying the same identity with $i,j\ge1$ coprime gives
\[
\begin{array}{lcc}
(n,k)&\text{Restriction}&\text{Number of pairs}\\\hline
i(10,3)+j(17,5)&3i+5j<30&17\\
i(17,5)+j(24,7)&5i+7j<30&7
\end{array}
\]
Only $i=j=1$ in the first row gives $k<11$, namely $(27,8)$.
The other row starts at $k=12$. The counts follow by taking
$j=1,\ldots,5$ in the first row and $j=1,2,3$ in the second.
The list is recorded in \texttt{primitive\_24.csv}.

Write $\Rzero=\Rstar\setminus\{(27,8)\}$. Each of its 23 pairs has
$k\ge11$. Some complementary estimates call on a pair in the same list.
For instance, Lemma~\ref{s2:complement} at $(89,26)$ uses $(37,11)$,
which in turn uses $(15,4)$. The sample size decreases at each step.

\subsection{Small samples and the boundary of the induction}\label{smallcases}
Write $g(N,b)=\binom Nb Q(N,b)$. Our ten integer certificates include
$g(13,4)\ge210$, $g(16,5)\ge1287$ for E and F and the star bounds at
$(17,5)$ and $(23,6)$. Grouping reduces $(21,6)$ to $(7,2)$ and
$(22,6)$ to $(11,3)$. Both auxiliary lower bounds are attained. For $k=4,5$ take $3k-2$
copies of $3$ and three copies of $-(3k-2)$. Only all-positive
$k$-sets succeed, giving $\binom{10}4=210$ and $\binom{13}5=1287$.
For $k=7$ we use the following external counts
from Hartke and Stolee~\cite{HS}. We use the numbering of their
preprint. Table~3 gives the counts and Section~4.2 describes the
use of floating-point linear programming.
\begin{center}\small
\begin{tabular}{@{}rrl@{}}
\toprule
$n$ & $\binom{n-1}{6}$ & Use in the proof\\\midrule
23 & 74,613 & Complements for $(55,16)$ in \detailref{locF.2.3}{F.2.3} and the \detailref{locE.5proof}{proof of E.5.1}\\
24 & 100,947 & Grouping at $24/7$ and the tail in Proposition~7.1\\
25 & 134,596 & The small case and its multiple in B.1\\
26 & 177,100 & The small cases at the start of Appendix A\\
27 & 230,230 & The small cases at the start of Appendix A\\\bottomrule
\end{tabular}
\end{center}

The first row requires care because $3\cdot23-10\cdot7=-1$.
In F.2.3 the complement of a failed $16$-set among $39$ labels has
$23$ entries of positive total. Centering and reversing signs, then
deleting a nonnegative seven-set, leaves a strictly positive $16$-sum
in the original entries. Thus the conditional lower bound is $7/23$.
In the \detailref{locE.5proof}{proof of E.5.1} we use the weaker $.79(7/23)$. Neither step invokes the
induction hypothesis at $(23,7)$. The entry for $(24,7)$ has two
roles. The boundary $n/k=24/7$ requires a base case. In the final
minimal-counterexample argument at $(27,8)$, Lemma~2.2 also supplies
the tail bound used in Proposition~7.1.

\clearpage\section{Sampling, exchange and disjointness}\label{s3:main}

\subsection{Two normalizations}
We want to compare the total size of the successful sums with the
contribution of one large weight. Both can serve as units. The same
calculation works on the original population and on a complement.

Let $S$ be a uniform $k$-set of $N$ labels, $1\le k<N$, with sum
$F=\sum_{i\in S}w_i$, where $\sum_i w_i=0$. Write
$z_+=\max(z,0)$ and $z_-=\max(-z,0)$. The inclusion probability of one
label is $p=k/N$. Given its inclusion, the chance of including any
other specified label is $s=(k-1)/(N-1)$. Thus, with $Q_0=1-s$,
\[
 \E[F\ind_{\{i\in S\}}]=pw_i+ps\sum_{j\ne i} w_j=pQ_0w_i,\qquad
 \E F^2=pQ_0\sum_i w_i^2 .
\]
Here $Q_0$ is a sampling factor. We reserve $Q(N,k)$ for the extremal
probability. For nonconstant weights, $\E F_+=\E F_->0$.

\paragraph{Measuring weights by successful sums.}
Normalize $\E F_+=pQ_0$. The first identity bounds every weight in
absolute value by $1$. Write $a_0$ for the maximum, $-B$ for the
minimum and $D=\sum_i w_i^2$.

\paragraph{Measuring sums by the largest weight.}
Divide by $a_0$. The ordered weights are now $1,a,c,\ldots,-\sigma$
with $\sigma=B/a_0$ and sum of squares $d=D/a_0^2$. Set
\[
 q=1-p,\quad r=q/p,\quad v=1/k,\quad \ell=k/(N-1).
\]
Then $s=(1-v)\ell$ and $Q_0=r\ell$. In particular $ra_0>\max(B,\kappa)$
implies both $\sigma<r$ and $a_0>\kappa/r$.

Fix a maximum label. On this second scale let $X,Y$ be the sums given
its inclusion and its omission, respectively. The other $N-1$ weights
have mean $-1/(N-1)$ and centred sum of squares $d-R_0$, where
$R_0=N/(N-1)=(1+r)\ell$. Sampling $k-1$ or $k$ of these weights gives,
for $N\ge3$,
\[
 \begin{aligned}
 \E X&=Q_0, &\Var X&=jQ_0(d-R_0), &j&=\frac{k-1}{N-2},\\[3pt]
 \E Y&=-\ell, &\Var Y&=G(d-R_0), &G&=\frac{k(N-k-1)}{(N-1)(N-2)} .
 \end{aligned}
\]
Use $\beta=\Pr(X<0)$, $\estar=\E X_-$ and $\gout=\Pr(Y\ge0)$.
In a strict counterexample $p(1-\beta)+q\gout<p$, so $r\gout<\beta$.
Replacing a uniform summand of $Y$ by the maximum produces a sample
with law $X$ and can only increase the sum. Thus $\gout\le1-\beta$
and $\gout<p$.

\paragraph{Coefficients used in the variance estimates.}
For reference, $L=k/(N-2)$, $j=(1-v)L$, $G=(r-v)\ell L$ and
\[
 C=(1-v)G,\qquad C_o=(r-2v)\ell L,\qquad
 J=GR_0-\ell^2,\qquad \eta_{\star}=1-v/r.
\]
In local calculations for this star the appendices may shorten
$(\gout,\estar,\eta_\star)$ to $(g,e,\eta)$. After two or more labels
have been fixed, the probabilities and expectations refer to the
indicated smaller samples.
\subsection{A weighted exchange}

Let $Z=\theta+\sum_{i\in S}z_i$ for a uniform $b$-set $S$ of $M$
labels, where $\sum_i z_i=0$. Set
$\nu=\Var Z=b(M-b)\sum_i z_i^2/[M(M-1)]$.
For $2\le b\le M/2$ we use the positive-part inequality
of Iarovikova, Kupavskii and Tian~\cite[Corollary~8]{IKT},
\[
 \frac{b(M-b-1)}{M(M-1)}\E Z_+^2
 \le (\E Z_+)^2-\frac{b}{M-1}\theta\,\E Z_+.\tag{1}\label{s3:ikt}
\]
We derive (1) in Section~3.3 for every real shift $\theta$, including
the shifts arising from conditioning on labels. A second bound uses
the range of the individual summands. For $M\ge4$ and
$s=(\sum_i z_i^2)^{1/2}>0$ the next bound is Wen and Lv's
exchange inequality~\cite[Lemma~4.1]{WL}. Apply it to $z_i/s$ with
threshold $-\theta/s$ and radius $u/s$, and multiply by $s^2$.
Their coefficient satisfies $s\Gamma_{\rm WL}(u/s)=\Gamma$.
We include the cases $s=0$ and $M=2,3$ in the proof.

\begin{lemma}\label{s3:exchange}
Let $1\le b<M$. Choose a radius $u>0$ such that
$-Mu/b\le z_i\le Mu/(M-b)$ for every $i$. Write
$\Gamma=Mu/(M-1)+\nu/(Mu)$. Then
\[
 \E Z_+^2\le
 \left(\nu-\theta\Gamma+\frac{\theta^2}{M-1}\right)\Pr(Z>0)
 +\left(\Gamma+\frac{M-2}{M-1}\theta\right)\E Z_+.\tag{A}\label{s3:A}
\]
\end{lemma}

\begin{proof}
Set $\alpha=Mu/b$, $\gamma=Mu/(M-b)$. For $i\in S$, $j\notin S$
give the exchange of $i$ for $j$ weight
$W_{ij}=(z_i+\alpha)(\gamma-z_j)\ge0$. If $Z'$ is the new sum, convexity gives
\[
 W_{ij}(Z_+-Z'_+)\le W_{ij}\ind_{\{Z>0\}}(z_i-z_j).
\]
Sum over the exchanges and average over $S$. Reversing the exchange
in the term with $Z'_+$ replaces the weight by $W_{ji}$.
Since $W_{ij}-W_{ji}=(\alpha+\gamma)(z_i-z_j)$, the left side becomes
$(\alpha+\gamma)M\E[(Z-\theta)Z_+]$.
On the right the two sums of factors,
$\sum_{i\in S}(z_i+\alpha)$ and $\sum_{j\notin S}(\gamma-z_j)$,
both equal $Mu+Z-\theta$. Thus the right side is
\[
 \E\left[\ind_{\{Z>0\}}(Mu+Z-\theta)
 \left(\sum_i z_i^2+(\alpha+\gamma)(Z-\theta)\right)\right].
\]
Divide by $(\alpha+\gamma)(M-1)$ and collect the terms in $\E Z_+^2$.
\end{proof}

If $Z$ never vanishes, put $u_0=\Pr(Z<0)$, $e=\E Z_-$ and $x=\E Z_-^2$.
Substituting $\E Z_+^2=\nu+\theta^2-x$ and $\E Z_+=\theta+e$ in (A) gives
\[
 \nu u_0\le\bigl(\Gamma-\theta/(M-1)\bigr)(\theta u_0+e)+\theta e+x.
 \tag{A$-$}\label{s3:Aneg}
\]

\paragraph{Exchange on a tail.}
Let $Y$ be a uniform $k$-sum from $M>k$ entries $x_i$ of total
$-A$ and squared norm $D$. Suppose $-R\le x_i\le B$,
$A,B,R\ge0$, $B+R>0$ and $kR=(M-k)B+A$. With $F=\Pr(Y>0)$,
\[
 (M-1)\E Y_+^2\le kR\,\frac{D+BA}{R+B}F
 +\left(k(R-A)+\frac{D+BA}{R+B}\right)\E Y_+ .\tag{AT}\label{s3:tail}
\]
Indeed, in (A) put $b=k$, $z_i=x_i+A/M$, $\theta=-kA/M$ and
$Mu=k(R-A/M)=(M-k)(B+A/M)$. Then
$\nu=k(M-k)(D-A^2/M)/[M(M-1)]$ and
$Mu=k(M-k)(R+B)/M$. Substitution gives (AT). The coefficient
of $F$ is nonnegative, so we may take $F=\Pr(Y\ge0)$ as well.
For $F>0$ the inequality $\E Y_+^2\ge(\E Y_+)^2/F$ yields a
quadratic bound on $\E Y_+/F$. If $F=0$, then $\E Y_+=0$.

\subsection{Two averaging operators}

Use the uniform measure on each layer of subsets of $[M]$. For
$2\le b\le M/2$ let $\mathcal P$ average over disjoint $b$-sets and
$\mathcal U$ over $b$-sets extending a given $(b-1)$-set.
Let $V_i$ be the span of $f_I(S)=\ind_{\{I\subseteq S\}}$ for
$|I|=i$. Summing over one-point extensions gives
$0=V_{-1}\subseteq V_0\subseteq\cdots\subseteq V_b$, the full space.

\begin{lemma}\label{s3:spectrum}
On $V_i\cap V_{i-1}^{\perp}$ the eigenvalues of $\mathcal P$ and
$\mathcal U^*\mathcal U$, respectively, are
\[
 \pi_i=(-1)^i\frac{(b)_i}{(M-b)_i},\qquad
 \xi_i=\left(1-\frac ib\right)\left(1-\frac i{M-b+1}\right),
 \tag{S}\label{s3:S}
\]
where $(a)_i$ denotes a falling factorial.
\end{lemma}

\begin{proof}
We have $\mathcal P f_I(S)=(b)_i\ind_{\{S\cap I=\varnothing\}}/(M-b)_i$.
Inclusion--exclusion leaves $\pi_i f_I$ modulo $V_{i-1}$.
The adjoint $\mathcal U^*$ deletes a uniform element. Thus
$\mathcal U^*\mathcal U$ first deletes and then adds, allowing the
deleted element to return. The probability of finishing with all of $I$
is $a=1-i/b+i/[b(M-b+1)]$ if $I\subseteq S$,
$c=(b-i+1)/[b(M-b+1)]$ if exactly one element is missing, and zero
otherwise. Hence the image of $f_I$ is
$(a-ic)f_I+c\sum_{t\in I}f_{I\setminus\{t\}}$, with $a-ic=\xi_i$.
Both operators are self-adjoint and preserve every $V_i$, so the
coefficients modulo $V_{i-1}$ give the claimed eigenvalues.
\end{proof}

For instance, if $(S,T)$ is a uniform ordered pair of disjoint $b$-sets,
centring the two indicators and using $|\pi_i|\le b/(M-b)$ for $i\ge1$
and the variance bound $1/4$ gives
\[
 \Pr(S\in\mathcal E,T\in\mathcal F)\ge
 \Pr(S\in\mathcal E)\Pr(T\in\mathcal F)-\frac b{4(M-b)}.\tag{D}\label{s3:D}
\]

\medskip\noindent\emph{Derivation of (1).}
Put $f=Z_+$ and define
\[
 L_J=\frac{M-b+1}{M-b}(I-\mathcal U^*\mathcal U),\qquad
 R=\frac{M-b}{M(M-1)}\bigl[b^2L_J+(M-b-1)(I-\mathcal P)\bigr].
\]
On level $i$, the eigenvalue of $L_J$ is $i(M-i+1)/[b(M-b)]$.
By (S), $R$ annihilates constants and has eigenvalue $1$ on levels $1,2$.
On all higher levels its eigenvalue is at least $1$, since
$i(M-i+1)$ increases up to $b$ and $\pi_i\le\pi_2$ for $i\ge2$.
Where $f>0$, we have $f=Z$ and $L_J f\le L_J Z$ because $f\ge Z$
everywhere. Also $(I-\mathcal P)f\le f$. Since $Z-\theta$ lies on
level $1$, we obtain
\[
 \Var f\le\langle f,Rf\rangle
 \le \frac b{M-1}\E[f(Z-\theta)]
 +\frac{(M-b)(M-b-1)}{M(M-1)}\E f^2 .
\]
Using $fZ=f^2$ and rearranging gives (1), even if $Z$ has an atom at zero.

\subsection{From complement counts to a failure probability}\label{details:shift}
We now prove the estimate on page~\pageref{intro:shift}.
The operators $\mathcal U$ and $\mathcal U\mathcal P$ applied to the
outside indicator give the two conditional proportions $U(D)$ and
$V(D)$. On centred functions, shifting the former into the latter
allows cancellation on the first nonconstant level.

\noindent\emph{A bound for two adjacent layers.}
Take $k\ge2$, $N\ge2k+1$, $M=N-1$, $b=k$, $r=(N-k)/k$ and
$v=1/k$. Let $f,h$ be indicators
on the $(k-1)$- and $k$-layers of $[M]$, with means $\beta,g$.
Suppose that for some $\tau\ge0$,
\[
 \langle f,\mathcal U h\rangle=0,\qquad
 \langle f,\mathcal U\mathcal P h\rangle\ge\beta\tau/r .
\]
For $\omega\ge0$ choose $S\ge0$ satisfying
\[
 S^2\ge r^2\max\left\{(1-v)(1-v/r)\left(\frac1{r-v}-\omega\right)^2,
 (1-2v)(1-2v/r)\left(\frac{1-v}{(r-v)(r-2v)}+\omega\right)^2\right\}.
\]
Then
\[
 \beta\tau\le r(1+\omega)\beta g+S\sqrt{\beta(1-\beta)g(1-g)} .
\]
To prove this, put $T=r\mathcal U(\mathcal P+\omega I)$. The first
hypothesis lets us choose the shift without changing the inner product.
Separating the constants gives
\[
 \beta\tau\le\langle f,Th\rangle
 =r(1+\omega)\beta g+\langle f-\beta,T(h-g)\rangle.
\]
By (S), $T^*T$ has eigenvalue $r^2\xi_i(\pi_i+\omega)^2$ on level $i$.
A small positive shift reduces the first nonconstant contribution since
$\pi_1<0$. For $i\ge2$ we have $\xi_i\le\xi_2$ and $|\pi_i|\le\pi_2$,
so $S$ bounds the norm of $T$ on mean-zero functions. Cauchy--Schwarz
now gives the claim since $\|f-\beta\|^2=\beta(1-\beta)$ and
$\|h-g\|^2=g(1-g)$.

\medskip\noindent\emph{Application to a star.}
For $N>3k$ omit the maximum label. Let $f$ indicate failure after
adjoining it, and $h$ success off the star, with mean $\gout$. Assume the complement
of each failed star set has success proportion at least $\tau/r$.
Replacing the maximum preserves failure, so the first hypothesis holds.
For the second, extension followed by disjoint sampling is uniform
on the complementary $k$-sets, each target allowing $N-2k$ extensions.
In a strict counterexample $0\le \gout<\beta/r<1/2$. Divide by
$\beta>0$ and use monotonicity of $\gout(1-\gout)$ on this interval to get
\[
 \tau\le r(1+\omega)\gout+S\sqrt{\frac{1-\beta}{\beta}\gout(1-\gout)}
 \le (1+\omega)\beta+S\sqrt{(1-\beta)(1-\beta/r)/r}.\tag{P}\label{s3:P}
\]
The last expression is concave as the square root is a geometric
mean of nonnegative affine functions. If $1+\omega\ge\tau$, it is
at least $\tau$ on $[\beta,1]$. A value below $\tau$ at $b_0\in[0,1]$
then proves $\beta>b_0$.

\paragraph{The example on page~\pageref{intro:shift}.}
For $(37,11)$, $r=26/11$ and $v=1/11$. At $\omega=0$ the maximum
giving $S^2$ is $52/55$. At $\omega=7/50$ the two terms, including the
factor $r^2$, are $585/1331$ and $366951/831875$, both below $4/9$.
Substitution in (P) gives the two bounds quoted earlier.

\subsection{Comparing counts on a parameter interval}\label{signmethod}
All terminating decimals in inequalities are exact. Once a count is
reduced to a polynomial sign on a box, we check the coefficients
after mapping each interval to the positive half-line. A second
calculation uses Bernstein coefficients. The endpoint and denominator
checks are given in \paperref{Msign}{Appendix~M.2}. We give the choices
of samples and the combinations of inequalities where they enter the proof.

\subsection{A common count for two or three distinguished labels}\label{s3:split}
We now pass from the whole population to its largest weights.
Fix $h\in\{2,3\}$ with $h\le k$. Write these weights as
$1=u_1\ge\cdots\ge u_h>0$ and put $A=\sum_{i=1}^h u_i$.
The remaining $M=n-h>k$ entries sum to $-A$.
Let $Z,Y$ be uniform tail sums of sizes $k-1,k$ respectively. Write
\[
 g_i=\Pr(u_i+Z\ge0),\quad F=\Pr(Y\ge0),\quad
 \rho=\frac{M-k+1}{k},\quad \lambda=\frac{k-1}{M-k+2}.
\]
The order of the weights and deletion of a uniform label from $Y$
give $g_1\ge\cdots\ge g_h\ge F$. All probabilities here include ties.

\begin{lemma}[Counting by distinguished labels]\label{ordered}
In units of $\binom M{k-1}$ let $D$ be the number of failures
containing at least two distinguished labels. The excess over the star is
\[
 \Delta:=\frac{N_+(x;k)-\binom{n-1}{k-1}}{\binom M{k-1}}
 =\rho F+\sum_{i=1}^h g_i-1+\binom{h-1}2\lambda-D .
\]
Put $b=A/(M-k)$, $g_{h+1}=0$, $u_{h+1}=-b$,
$T=\E(Z-b)_+$, $\mu=\E(1+Z)$ and $e=\E(1+Z)_-$. Then
\[
 \mu+e\le \sum_{i=1}^h(1-u_{i+1})(g_i-g_{i+1})+T .
\]
If $\E Y_+\le tF$ for $t>0$, then $JT\le\rho F$ for $J=(M-k)/(kt)$.
\end{lemma}

\begin{proof}
Count sets with no distinguished label and with exactly one, then
temporarily count all sets with at least two as successes. Among
these last sets the only ones outside the star must contain the
other two distinguished labels. For $h=3$ this adds $\binom M{k-2}$
sets, giving the term $\lambda$. Subtracting $D$ proves the first formula.

For each $Z$ the successful labels form an initial segment. If its
length is $i$ with $1\le i<h$, then $1+Z<1-u_{i+1}$. If all succeed,
use $1+Z\le 1+b+(Z-b)_+$. Taking expectations gives the second formula.
Finally extend the sample for $Z$ by one uniform unused tail label.
The conditional mean of $Y$ is $(M-k)(Z-b)/(M-k+1)$. Jensen's
inequality gives the asserted bound on $T$.
\end{proof}

\paragraph{The partial sums of the coefficients.}
For $p_1\ge\cdots\ge p_m\ge p_{m+1}=0$,
\[
 \sum_{i=1}^m c_i p_i
 =\sum_{j=1}^m (c_1+\cdots+c_j)(p_j-p_{j+1}) .
\]
Thus nonnegative partial sums suffice for a lower bound of zero.
They are necessary if we use only the ordering, by taking $p_i=1$
up to any chosen index and zero afterwards. Section~5 applies this
test to $(g_1,g_2,F)$ and Section~6 to $(g_1,g_2,g_3)$ after
eliminating $F$. In these sections we write $g_a$ for $g_2$ and
$g_c$ for $g_3$, using the distinguished weights as subscripts.
In the second application the failure bound
$D\le se+\kappa y$ is paired with the truncation multiplied by $s$.
The terms involving $e$, the expected negative part for this three-label tail, cancel exactly.

\par\medskip\begin{extended}
\Needspace{24\baselineskip}\def\where{Section 4\quad The sum of squares}\phantomsection\label{sec4}
\Needspace{8\baselineskip}\pdfbookmark[1]{4 What a failed set forces on its complement}{h17}\headtwo{4\quad What a failed set forces on its complement}
Fix a minimal counterexample with $(n,k)\in\Rstar$. Choose a label of
maximum weight as the centre of the star. A failed star set leaves
$n-k$ labels with positive total. A lower bound on the fraction of
successful $k$-sets there forces successes outside the star. To see how
many failures this entails, we also track the mean sum of an outside
success.

We use the same two sampling procedures on two populations. In each
row $X,Y$ are sums inside and outside the star of the current population,
as in Section~3.1. We ask whether the overall probability of success
can fall below $\mu$. Given any star failure, a uniform $k$-set disjoint
from it succeeds with probability at least $q_0$.
\eqblock{\begin{array}{lccc}
& N &\mu&q_0\\ \hline
\text{complement}& n-k &\tau k/(n-k)&(n-3k)/(n-2k)\\
\text{original population}&n & k/n & \tau k/(n-k)
\end{array}}
In the first row we argue by contradiction for an arbitrary population
of $n-k$ labels with nonnegative total. We centre and perturb a
hypothetical counterexample as in Section~2.1, choose its own maximum
and normalize its weights independently. Lemma~2.3 supplies the first
$q_0$. Once we prove the first target, we can apply it to the complement
of \emph{every} failed star set in the original population. This gives
the second $q_0$.

We evaluate all parameters, including $r=(N-k)/k$, at the $N$ of the
current row. On scaling the maximum to $1$, write
\eqblock{\beta=\Pr(X<0),\qquad \estar=\E X_-,\qquad
 \gout=\Pr(Y>0),\qquad m=\E(Y\mid Y>0).}
Set $m=0$ provisionally if $\gout=0$.

\Needspace{7\baselineskip}\pdfbookmark[2]{4.1 The mean of a success outside the star}{h18}\phantomsection\label{loc4.1}\headthree{4.1\quad The mean of a success outside the star}

{\sffamily\bfseries\color{accent} Lemma 4.1 (Complement bound).}
Under the minimality assumption, $Q(n-k,k)\ge\tau k/(n-k)$ with the
coefficients $.672\le\tau\le.690$ specified in \paperref{locI.1}{I.1}.

{\sffamily\bfseries\color{accent} Proof.} Suppose the first target fails.
We couple $X$ and $Y$ in two ways.

\emph{Exchange.} Replace the centre of a uniform star set by a uniformly
chosen unused label of weight $w$. Every outside set has $k$ predecessors,
so the result is uniform. Since the unused weights sum to $-X$, we have
$\E(w\mid X)=-X/(N-k)$. Thus $Y=X-1+w$ is negative whenever $X<0$,
with mean deficit $1+\eta_{\star} X_-$ on this event, where $\eta_{\star}=1-v/r$.
Consequently $\E Y_-=m\gout+\ell\ge\beta+\eta_{\star}\estar$.
Also, after dividing the first-scale weights by $a_0$, we have
$\E F_+=pQ_0/a_0=p(Q_0+\estar)+qm\gout$. Together these give
\eqblock{m\gout+\estar/r=\ell(1/a_0-1),\qquad
 m\gout+\ell\ge\beta+\eta_{\star}\estar. \qquad\text{(4.1)}}

\emph{Disjoint sampling.} Draw a uniform $k$-set $T$ disjoint from a
uniform star set $S$. By symmetry $T$ is uniform outside the star, so
$\gout\ge q_0\beta$. In particular $\gout>0$ since
$p(1-\beta)+q\gout<\mu\le p$ forces $\beta>0$. Put $c=(n-3k)/k$ in
this auxiliary population. Using $q_0=c/r$ and $\gout\le1-\beta$ gives
\eqblock{\begin{gathered}
 \beta>\beta_{\gout}=1-\tau+r\gout,\qquad
 \beta>\beta_0=\frac{1-\tau}{1-c},\\
 g_0=\frac{(1-\tau)c}{r(1-c)}<\gout<\mu .
 \end{gathered}\qquad\text{(4.2)}}
The difference $\gout-q_0\beta$ also limits $m$. When the compulsory
successes on failed complements account for nearly all outside successes,
their mean sum cannot be arbitrarily large. More precisely, with
$\chi_*=(k-1)/(N-1-k)$ we have
\eqblock{\boxed{\left(\left[\chi_*(m+\ell)-Q_0\right]\gout-q_0\estar\right)_+^2\le
 (1-q_0)(\gout-q_0\beta)\,\frac{\estar(\estar+jQ_0)}{C}.}
 \qquad\text{(C)}}
Indeed, put $t(S)=\Pr(Y>0\mid S)$. Conditional on $T$, the $k-1$
noncentral labels of $S$ are uniform among the $N-1-k$ available labels.
Thus
\eqblock{\E[X\mid T]=1-\chi_*(1+Y)=Q_0-\chi_*(Y+\ell).}
It follows that $\E[t(S)X]=(Q_0-\chi_*(m+\ell))\gout$. With
$R=(t(S)-q_0)\mathbf1_{X<0}$ we have $0\le R\le1-q_0$ and
$\E R\le\gout-q_0\beta$. Since $\E[t(S)X_+]\ge0$, we obtain
\eqblock{[\chi_*(m+\ell)-Q_0]\gout-q_0\estar\le \E[RX_-]
 \le \sqrt{(1-q_0)(\gout-q_0\beta)\E X_-^2}.}
Applying (1) to $-X$ gives (C).\par
\Needspace{7\baselineskip}\pdfbookmark[2]{4.2 One variance for the two conditional sums}{h19}\phantomsection\label{loc4.2}\headthree{4.2\quad One variance for the two conditional sums}

After deleting the centre, let $D_c$ be the sum of squares of the
centred remaining entries. The two variances determine the same quantity,
\eqblock{\frac{\Var X}{jQ_0}=D_c=\frac{\Var Y}{G}.}
A large $m$ forces a large second moment outside the star. At the same
time, (4.1) and (4.2) bound the mean deficit in the star by
\eqblock{0\le\estar\le E(\gout)=\frac{(m-r)\gout+\ell+\tau-1}{\eta_{\star}}.}
Both exchanges in this comparison use $M=N-1$ centred entries.
Use $(b,u)=(k,h_y)$ for $Y$ and $(k-1,h_x)$ for $X$, with valid
radii $h_y,h_x$ as in Lemma~3.1. Put
\eqblock{\begin{aligned}
 D_y&=1+(m+\ell)v\ell/h_y,&J_y&=(m+\ell)(h_yL/\ell+vL\ell)-\ell m,\\
 K&=h_x L/\ell-vLQ_0,&W&=Q_0\beta_{\gout}+E(\gout).
\end{aligned}}
Applying (A) to $Y$ and dividing by $\gout$ gives
$m^2\le\E(Y^2\mid Y>0)\le D_y G D_c+J_y$.
For $X$, divide (A$-$) by $\beta$ to get
\eqblock{\left[1-\frac{v\ell}{h_x}\left(Q_0+\frac{\estar}{\beta}\right)\right]\Var X
 \le K\left(Q_0+\frac{\estar}{\beta}\right)
 +\frac{Q_0\estar+\E X_-^2}{\beta}.}
By (1) for $-X$, $\E X_-^2\le\estar(\estar+jQ_0)/C$.
For $K>0$ we may bound $\estar$ above by $E(\gout)$ and $\beta$
below by $\beta_{\gout}>0$ in the fractions on both sides.
Multiplying by $\beta_{\gout}$ gives
\eqblock{\left(\beta_{\gout}-\frac{v\ell W}{h_x}\right)\Var X
 \le KW+Q_0 E(\gout)+\frac{E(\gout)(E(\gout)+jQ_0)}{C}.}
When $\beta_{\gout}>v\ell W/h_x$, divide by the positive coefficient
and combine the two estimates to obtain
\markid{4.2a}{jointvariance}
\eqblock{\frac{m^2-J_y}{D_y G}\ \le\ D_c\ \le\
 \frac{KW+Q_0 E(\gout)+E(\gout)(E(\gout)+jQ_0)/C}
 {jQ_0(\beta_{\gout}-v\ell W/h_x)}.\qquad\text{(4.2a)}}
For fixed $m$ and radii, the upper bound minus the lower bound,
after clearing positive denominators, is convex quadratic or affine in
$\gout$. Strict negativity at both endpoints excludes the interval.
The slope of $E(\gout)$ changes sign only at $m=r$.

For $k\ge11$, \paperref{locI.2}{I.2} constructs the radii by linear
interpolation and verifies that (4.2a), (C) and the positive-part
bound for $X$ together exclude every admissible $(m,\gout)$.
For the initial estimates on the extreme entries, start with the
first scale in \paperref{locI.1}{I.1} and the statement of (4.3) in
\paperref{locI.2}{I.2}. Its proof is in \paperref{locG.1}{G.1}.
The rest of I.2 uses (4.3) on passing to the second scale.
\Needspace{7\baselineskip}\pdfbookmark[2]{4.3 A shadow bound on nineteen labels}{h20}\phantomsection\label{loc4.3}\headthree{4.3\quad A shadow bound on nineteen labels}

For $(27,8)$ the auxiliary population has size $19$ and
$\tau=.672$ by \paperref{locI.1}{I.1}. Deleting any label from a
successful outside $8$-set and adjoining the centre gives a successful
star set. Thus each member of the lower shadow gives a distinct success
in the star. If there were at least $11{,}043$ outside successes,
select that many. Their number has the binomial expansion
\eqblock{11{,}043=\binom{15}{8}+\binom{14}{7}+\binom{12}{6}+\binom{10}{5}.}
By Kruskal--Katona~\cite{Ka,Kr} their lower shadow has size at least
\eqblock{\binom{15}{7}+\binom{14}{6}+\binom{12}{5}+\binom{10}{4}
 =6{,}435+3{,}003+792+210=10{,}440.}
The two families together exceed the target, since
\eqblock{11{,}043+10{,}440=21{,}483>
 .672\binom{18}{7}=21{,}385.728.}
Thus $\gout\le11{,}042/\binom{18}8$. In this range (4.1) forces the
left side of (C) above its right side. The endpoint calculation is in
\paperref{locI.3}{I.3}. This proves Lemma~4.1. $\square$\par
\Needspace{7\baselineskip}\pdfbookmark[2]{4.4 Controlling the extreme entries}{h21}\phantomsection\label{loc4.4}\headthree{4.4\quad Controlling the extreme entries}

Return to $N=n$ and reset the sampling parameters. On the first scale
$\E F_+=pQ_0$, let the largest and smallest weights be $a_0$ and $-B$.
Dividing by $a_0$ multiplies the sum of squares by $1/a_0^2$. We need
a lower bound on $a_0$ and an upper bound on $B/a_0$.
\Needspace{4.5\baselineskip}{\sffamily\bfseries\color{accent} Lemma 4.2 (First normalization).} In a strict counterexample,\par
\eqblock{ ra_0>\max(B,\delta),\qquad
 \delta=\begin{cases}.50,&(n,k)=(27,8),\\ .52,&k\ge11.\end{cases} \qquad\text{(4.4)}}
{\sffamily\bfseries\color{accent} Proof.} If the bound fails,
$b=\max(B,\delta)$ makes $pb$ a valid radius in (A) for $F$.
As $\Pr(F>0)<p$ and $\E F_+=pQ_0$, Cauchy--Schwarz and (A) imply
\eqblock{ Q_0<\frac{\E F_+^2}{pQ_0}\le\ell b+(p+qv\ell/b)D.}
To bound $D$ in the other direction, condition on the minimum. For small
$B$ it suffices to bound second moments on the two resulting layers.
When $B$ is larger we use that a nonnegative function has nonnegative
inner product with its disjoint average.

Specifically, let $Y'$ be the sum conditional on avoiding the minimum,
and put $\theta=\ell B$, $\nu=\Var Y'$, $e=\E Y'_-$, $z=\E[(Y'_-)^2]$.
The covariance of $Y'_-$ and $Y'$ is $-z-\theta e$. Hence for $\nu>0$
the degree-one projection of $Y'_-$ has squared norm at least
$(z+\theta e)^2/\nu$. Lemma~3.2 assigns eigenvalue $-\rho$ to this
projection and bounds all higher eigenvalues above by $\rho_2$, where
$\rho=1/(r-v)$ and $\rho_2=\rho(1-v)/(r-2v)$. It follows that
\eqblock{ (\rho+\rho_2)(z+\theta e)^2\le \nu[(1-\rho_2)e^2+\rho_2 z]. \qquad\text{(E1)}}
If $\nu=0$ the covariance vanishes and (E1) still holds.

\emph{Why keep three negative entries?}
For $(47,14),(37,11),(27,8)$ the estimates using the minimum alone
leave intervals of $B$ open. On parts of these intervals, deleting the
smallest entry and then the next smallest forces lower bounds on the
magnitudes of the next two negative entries. Their \emph{sum} with
$B$ is decisive. The count in \paperref{threeNeg}{Lemma~G.1} gives
the following implication on the first scale. For any three entries
$-B_i\le0$ in a zero-sum population with one of these parameter pairs,
\eqblock{B_1+B_2+B_3\ge
 \begin{cases}1.595,&k=11,14,\\1.60,&k=8\end{cases}
 \quad\Longrightarrow\quad \Pr(F>0)\ge p.}
In fact the proof counts only sets meeting the three labels at most
once. For $(37,11)$, for example, the interval $.644\le B\le.715$
gives $B_1=B\ge.644$, $B_2>.585$ and $B_3>.366$, so their sum
exceeds $1.595$.

\paperref{locI.4}{Appendix I.4} combines the bounds over $0\le B\le1$,
with the exceptional intervals treated in
\paperref{locG.3}{G.3}--\paperref{locG.6}{G.6}. Together they exclude
$ra_0\le b$, proving the lemma. $\square$\par
\Needspace{7\baselineskip}\pdfbookmark[2]{4.5 From the complement to the frequency of failures}{h22}\phantomsection\label{loc4.5}\headthree{4.5\quad From the complement to the frequency of failures}
Restore the second scale $1,a,\ldots,-\sigma$ in the original population.
Here $X$ includes the maximum and $Y$ avoids it. We again use
$\estar=\E X_-$, $\gout=\Pr(Y>0)$ and $m=\E(Y\mid Y>0)$.
By Lemma~4.1 every failed star set has success proportion at least
$\tau/r$ in its complement. Disjoint sampling, the counterexample
inequality and exchange give, respectively,
\eqblock{\tau\beta\le r\gout<\beta,\qquad \gout\le1-\beta.}
These bounds permit arbitrarily small $\beta$. An exchange out of a
failed set always fails, so (P) in Section~3.4 gives the additional bound
\eqblock{\tau\le(1+\omega)\beta+
 S\sqrt{(1-\beta)(1-\beta/r)/r}.}
With the shift and norm bound in \paperref{locI.5}{I.5}, concavity
forces $\beta>b_0$ for the thresholds in Lemma~4.3. For instance, the
illustration for $(37,11)$ in Section~3.4 uses $\omega=7/50$ and
$S=2/3$ to obtain $\beta>.30$. The more precise choices
$\omega=.1397184$ and $S=.6635852$ in I.5 give $\beta>.30814$.

We now use this lower bound in the exchange inequality (4.1),
\eqblock{\eta_{\star}\estar\le m\gout+\ell-\beta<(m-r)\gout+\ell.}
Once $m<r$, increasing $\gout$ tightens the last bound on $\estar$.
We next prove $m<r$ and use both bounds on the deficit to control $d$.
\Needspace{7\baselineskip}\pdfbookmark[2]{4.6 Eliminating the conditional second moment}{h23}\phantomsection\label{loc4.6}\headthree{4.6\quad Eliminating the conditional second moment}
{\sffamily\bfseries\color{accent} Lemma 4.3 (Second normalization).}
In a strict counterexample the following bounds hold.
\eqblock{\begin{array}{c|ccc}
 &\beta>&d<&\sigma<\\\hline
 k\ge12&.29032&8.51&1.80\\
 (37,11)&.30814&9.44&1.92\\
 (27,8)&.3020791&12.13&2.355
\end{array}}
If $k\ge11$ and $a\le.60$, then $d<6.34$ and $\sigma<1.35$.
For $(27,8)$, if $a\le.70$ we also have $d<7.51$ and $\sigma<1.588$,
and if $a\le.95$ then $\sigma<2.17$. The complete bounds conditional
on $a$, including those on $m$ used in Section~5, are part of this lemma
and appear in \paperref{locI.6}{I.6}.

{\sffamily\bfseries\color{accent} Proof.} Put $\nu=G(d-R_0)$ and
$t=\E(Y^2\mid Y>0)$. The lower bound in \paperref{jointvariance}{(4.2a)}
comes from $m^2\le t\le D_y\nu+J_y$, which still holds with the
current parameters. For the upper bound on $\nu$ we use another
consequence of the exchange $Y=X-1+w$. Conditional on the outside set,
$w$ is a uniform member of it, so $\E(w\mid Y)=vY$. In the forward
direction $\E(w\mid X)=-vX/r$. Since
$0\le Y_--X_-\le1-w$, we have
\eqblock{Y_-^2-X_-^2\le(1-w)(Y_-+X_-).}
Taking expectations and using $\E Y_-=m\gout+\ell$ gives
\eqblock{(1-v)\E Y_-^2\le m\gout+\ell+\estar+\eta_{\star}\E X_-^2.}
Now $\nu+\ell^2=\gout t+\E Y_-^2$. Apply (1) to $-X$ and set
\eqblock{z(\gout)=\frac{(m-r)\gout+\ell}{\eta_{\star}},\qquad
 U(z,\gout)=\frac{m\gout+\ell+z+\eta_{\star} z(z+jQ_0)/C}{1-v}-\ell^2.}
Since $\estar\le z(\gout)$, we have
$\nu\le U(z(\gout),\gout)+\gout t$. Whenever $1-\gout D_y>0$ the
two bounds on $t$ give
\eqblock{\frac{m^2-J_y}{D_y}\le\nu\le
 \frac{U(z(\gout),\gout)+\gout J_y}{1-\gout D_y}.}
As in Section~4.2, clearing denominators reduces the comparison to
the endpoints in $\gout$. This test, supplemented for $(27,8)$
by (A$-$) inside the star, gives $m<r$ in \paperref{locI.5}{I.5}.

For the final bound put $y=\max(\gout,b_0/r)$. Since $\beta\ge ry$,
$\eta_{\star}\estar\le m\gout+\ell-\beta\le my+\ell-ry$.
Also $\gout t\le yt$, so the same upper bound holds with $y$ in
place of $\gout$ when $1-yD_y>0$. To exclude $d\ge d_*$ we have two
lower bounds for $\nu$, namely $(m^2-J_y)/D_y$ and $G(d_*-R_0)$.
Only the larger needs to exceed the upper bound.
\paperref{locI.6}{Appendix I.6} verifies this comparison and uses
the improved bound on $d$ to control $m$ and then $\sigma$. $\square$\par
\par\bigskip\Needspace{23\baselineskip}\def\where{Section 5\quad The second largest entry}\phantomsection\label{sec5}
\pdfbookmark[1]{5 Why the second largest entry must be large}{h25}\headtwo{5\quad Why the second largest entry must be large}
Suppose a minimal counterexample has parameters $(n,k)\in\Rstar$.
Normalize the weights to have sum zero and maximum $1$. Let $a$ be the
second largest weight, $-\sigma$ the minimum and $d$ the sum of squares.
We shall prove
\eqblock{a>.67\quad\text{for the 23 pairs in }\Rzero,\qquad
 a>.60\quad\text{for }(n,k)=(27,8).}
The failures in the star of $1$ force a large third moment of the
negative part outside the star. If $a$ is very small, the positive
sums outside the star cannot compensate for this. For larger $a$ we
separate the samples according to which of the two largest labels
they contain and compare the resulting success probabilities.

\Needspace{8\baselineskip}\pdfbookmark[2]{5.1 The cost of a failed star sample}{h26}\phantomsection\label{sec5a}\headthree{5.1\quad The cost of a failed star sample}
Let $X$ be the sum on a uniform $k$-set containing $1$. Replace $1$ by a
uniform unused label, giving a sum $Y$ uniform outside the star.
Recall that
\eqblock{\beta=\Pr(X<0),\qquad \estar=\mathbb E X_-,\qquad
 \gout=\Pr(Y>0)<\beta/r,\qquad r=(n-k)/k.}
A failed star set leaves a complement of positive total, so $a>0$.
On $X<0$ we have $Y<0$ and
$\mathbb E(Y_-\mid X)=1+\eta_{\star} X_-$, where
$\eta_{\star}=1-1/(n-k)$. Jensen's inequality and $Y\le ka$ give
\eqblock{\mathbb E Y_-^3\ge
 \mathbb E\big[{\bf1}_{X<0}(1+\eta_{\star}X_-)^3\big],\qquad
 \mathbb E Y_+^3\le (ka)^3\gout.}
We compare these bounds through
$\mathbb E Y_+^3=\mathbb E Y^3+\mathbb E Y_-^3$.
For the first term on the right, centre the entries other than $1$
by writing $z_i=x_i+1/(n-1)$. Expanding
$\sum_i(z_i+\sigma-1/(n-1))(z_i-t)^2\ge0$ bounds $\sum_i z_i^3$
from below and hence also $\mathbb E Y^3$. For the second term, use
$z^3\ge 2hz^2-h^2z$ for $z=X_-\ge0$ in the Jensen bound.
On the left, $(ka-y)(y-t)^2\ge0$ on $[0,ka]$ improves the crude
upper bound. This eliminates the third moments, leaving a necessary
inequality in moments of order at most two
(\paperref{locJ.1}{Appendix~J.1}).

The failure probability and the size of a loss enter this comparison
together. For $c\ge0$ give a failed set weight $1+cX_-$, so that
\eqblock{f_c={\bf1}_{X<0}+cX_-,\qquad
 \mathbb E f_c=\beta+c\estar,\qquad
 \mathbb E f_c^2=\beta+2c\estar+c^2x,\quad x=\mathbb E X_-^2.}
Every set with positive weight fails after exchange and has success
probability at least $\tau/r$ on its complement. Thus the two averages
in \paperref{details:shift}{Section~3.4} can be weighted by $f_c$.
The resulting projection bound in \paperref{locH.2}{H.2} constrains
the same $x$ as the third-moment inequality. At $(27,8)$ we also use
a fourth-moment bound. In \paperref{locH.3}{H.3} the inequality
$y(kb-y)(y-h)^2\ge0$ at $y=Y_-$ with $b\ge\sigma$ bounds $\mathbb E Y_-^4$
from above, for comparison with the fourth moment obtained by
expanding the centred sample sum.

{\sffamily\bfseries\color{accent} How the finite check proves the bound.}
Write each necessary inequality as $R_i\ge0$. On each parameter box
\paperref{locJ.1}{J.1} gives a lower bound $\nu_*$ for
$\nu=\operatorname{Var}Y$ and the certificates in \paperref{locH.4}{H.4} supply
nonnegative integer weights $c_i$. At every vertex the combination
has the form
\eqblock{\sum_i c_i R_i=C_0+C_1(\nu-\nu_*)+C_2x,
 \qquad C_0,C_1,C_2<0.}
For example, on the $(41,12)$ box in \paperref{locH.4}{H.4} the
three coefficients are below $-5.38,-6.16,-5.31$, respectively.
Since $\nu\ge\nu_*$ and $x\ge0$, the right side is strictly negative
at every vertex for any fixed feasible $(\nu,x)$. Convexity in
$(\beta,\estar)$ and then in each of $\sigma$ and
$m=\mathbb E(Y\mid Y>0)$ bounds the combination at any point by a
convex combination of its vertex values. This contradicts
$\sum_i c_i R_i\ge0$ throughout the box. The boxes cover $a\le.20$
for the 23 pairs and $a\le.27$ for $(27,8)$.

\Needspace{9\baselineskip}\pdfbookmark[2]{5.2 One comparison for the two largest labels}{h27}\phantomsection\label{sec5b}\headthree{5.2\quad One comparison for the two largest labels}
Remove $1,a$. The remaining $M=n-2$ entries form the tail, of total
$-A=-(1+a)$. Let $Z_i$ be a uniform sum of $k-i$ tail entries. Set
\eqblock{s=k-1,\quad U=M-s,\quad p=s/M,\quad \rho=U/k,\quad
 \lambda=s/(U+1),\quad b=A/(U-1).}
Here $p$ is the sampling fraction for $Z_1$. The sum $X$ in
Section~5.1 uses all star sets. Conditional on omitting $a$ its law
is that of $W=1+Z_1$, with success probability $g_1$ and mean
negative part $e_1=\mathbb E W_-$. In units of $\binom M s$ the four
classes have the following sizes.
\begin{center}\small
\begin{tabular}{@{}lcccc@{}}\toprule
Labels present & $1$ alone & $a$ alone & neither & both\\\midrule
Sum & $W=1+Z_1$ & $a+Z_1$ & $Z_0$ & $W_2=A+Z_2$\\
Number of sets & $1$ & $1$ & $\rho$ & $\lambda$\\
Success probability & $g_1$ & $g_a$ & $F$ & $1-\delta$\\\bottomrule
\end{tabular}\end{center}
Counting failures inside the star and successes outside gives
\eqblock{(1+\lambda)\beta=1-g_1+\lambda\delta,\qquad
 (1+\lambda)r\gout=g_a+\rho F.}
Thus $r\gout<\beta$ becomes $g_1+g_a+\rho F<1+\lambda\delta$.
Similarly, $(1+\lambda)\estar=e_1+\lambda\mathbb E(W_2)_-$.
Put $\mu=\mathbb E W=1-pA$, $P=\mathbb E W_+=\mu+e_1$ and
$T=\mathbb E(Z_1-b)_+$. With two distinguished labels,
\paperref{ordered}{Lemma~3.3} gives
\eqblock{g_1\ge g_a\ge F,\qquad P\le (1-a)g_1+(a+b)g_a+T.}

{\sffamily\bfseries\color{accent} The mean of a successful tail sum.}
Extend the sample for $Z_1$ by one uniform unused tail label.
The resulting $k$-sum $Z_0$ has conditional mean
$Z_1-(A+Z_1)/U=(U-1)(Z_1-b)/U$. By Jensen's inequality,
\eqblock{\frac{U-1}{U}T\le\mathbb E(Z_0)_+.}
Thus $T=0$ if $F=0$. For $F>0$ put
$\theta=\mathbb E(Z_0)_+/F$. Since $U-1=M-k$, we have
\eqblock{\theta\le t\le\frac{M-k}{k}q
 \quad\Longrightarrow\quad T\le\frac U{U-1}tF\le q\rho F.}
To bound $\theta$, choose $B\ge a$, $d'\ge d$ and
$R=((M-k)B+A)/k\ge\sigma$. Apply
\paperref{s3:tail}{(AT)} to the tail with sum of squares
$d-1-a^2$ and use $\mathbb E(Z_0)_+^2\ge F\theta^2$. Division by
$kF$ gives
\eqblock{\Phi(\theta)\le0,\qquad
 \Phi(t)=\frac{M-1}{k}t^2+(A-R)t-
 \frac{R+t/k}{B+R}(d'-1-a^2+BA).}
The leading coefficient is positive and $\Phi(0)\le0$.
Thus $\Phi(t)>0$ at any $t>0$ implies $\theta<t$.
This is the exchange test (I$'$) in \paperref{locJ.2}{J.2}.

\Needspace{8\baselineskip}{\sffamily\bfseries\color{accent}\markid{5.1}{s5:order}Lemma 5.1.}
If $T\le q\rho F$, then for every $Q>0$,
\eqblock{\begin{aligned}
 P&<Q(1+\lambda\delta)+h g_1,\\
 h&=\max\{1-a-Q,\ 1+b-2Q,\ 1+b+\rho q-(2+\rho)Q\}.
\end{aligned}}
{\sffamily\bfseries\color{accent} Proof.}
Apply the partial sum identity in \paperref{s3:split}{Section~\ref*{s3:split}}.
Subtract $Q(g_1+g_a+\rho F)$ from $(1-a)g_1+(a+b)g_a+q\rho F$.
The result is the sum of the three expressions defining $h$ multiplied,
in order, by
\eqblock{g_1-g_a,\qquad g_a-F,\qquad F.}
These are nonnegative and sum to $g_1$. This proves the lemma by the
strict deficit. The coefficient $h$ is best possible for this linear
comparison using only the ordering, since any one of the three
terms can carry all the mass. \hfill$\square$

\Needspace{9\baselineskip}\pdfbookmark[2]{5.3 Where the two signs change}{h28}\phantomsection\label{sec5c}\headthree{5.3\quad Where the two signs change}
Replace $a$ in $W_2$ by a uniform unused tail entry to obtain $W$.
Then $W\le W_2$, and on $W_2<0$ the conditional mean of $W_-$ is
$a+(1-1/(U+1))(W_2)_-$. Hence $\delta\le1-g_1$ and
$z=e_1-a\delta\ge0$. Since $\beta$ is a weighted average of
$\delta$ and $1-g_1$, we have $\delta\le\beta\le1-g_1$.
Substitute $1-g_1=(1+\lambda)\beta-\lambda\delta$ into
$P-(1-a)g_1=\mu+e_1-(1-a)g_1$ to obtain
\eqblock{P-(1-a)g_1=\underbrace{a-pA}_{\mu-(1-a)}+\beta+z+
 \underbrace{[\lambda(1-a)-a]}_{L(a)}(\beta-\delta).}
The coefficient of $\beta-\delta$ vanishes at $\alpha$, and the mean
$\mu$ reaches $1-a$ at $\eta$, where
\eqblock{\alpha=\frac{\lambda}{1+\lambda}=\frac{k-1}{n-1},
 \qquad\eta=\frac p{1-p}=\frac{s}{U}=\frac{k-1}{n-k-1}.}
For $L(a)\ge0$ an upper bound on $\delta$ improves the lower bound
on the right. For $L(a)\le0$ we can use $\delta\ge0$.
Once $\mu\ge1-a$, choosing $Q\ge\mu$ makes the first coefficient
in Lemma~5.1 nonpositive.

\Needspace{8\baselineskip}\pdfbookmark[2]{5.4 Using the two signs}{h29}\phantomsection\label{sec5d}\headthree{5.4\quad Using the two signs}
Suppose $(n,k)\in\Rzero$ and $.20<a\le.67$. Here
$.20<\alpha<p<\eta<.50$ and $\beta\ge\beta_*=.288$ by
\paperref{loc4.6}{Lemma~4.3}.
For $a\le\eta$, choose $Q>a+b$ and $q=((1+\rho)Q-a-b)/\rho$.
The first and last coefficients in Lemma~5.1 agree and dominate the
middle one. When $T\le q\rho F$ this gives
\eqblock{P-(1-a)g_1<Q(1-g_1+\lambda\delta)=Q(1+\lambda)\beta.}
Since $\beta>0$, we can write this as
\eqblock{\frac{P-(1-a)g_1}{(1+\lambda)\beta}<Q. \qquad\text{(D5)}}
To obtain a contradiction, choose $Q$ equal to a lower bound for
this quotient. For $a\le\alpha$ use a bound $\delta\le\theta_\delta\beta$
in the identity of Section~5.3. For $a\ge\alpha$ use
$\beta-\delta\le\beta$ and $z\ge0$. This gives
\eqblock{Q=\begin{cases}
 \dfrac{a-pA+\beta+z+L(a)(1-\theta_\delta)\beta}{(1+\lambda)\beta},& a\le\alpha,\\[6pt]
 1-a+\dfrac{a-pA}{(1+\lambda)\beta_*},&\alpha\le a\le\eta.
 \end{cases}}
In the second line we used $a-pA\le0$ and $\beta\ge\beta_*$.
Both lower bounds apply at $a=\alpha$, so either choice suffices.
A spectral estimate for the coupling in Section~5.3 improves
$\theta_\delta=1$ when both $\beta,z$ are small.
\paperref{locJ.3}{J.3} and \paperref{locJ.4}{J.4} verify $Q>a+b$ and
the exchange test at these choices.

{\sffamily\bfseries\color{accent}\phantomsection\label{uniformrange}The interval $\eta\le a\le .60$.}
At $a=\eta$ we have $1-a=\mu$. Beyond this point the first term in Lemma~5.1 is nonpositive with $Q=\mu$. We can afford a larger multiplier on $F$ by setting
\eqblock{q=\mu+\frac{2\mu-1-b}{\rho}.}
This makes the last term in $h$ zero. We show that $2\mu\ge1+b$ and $T\le q\rho F$. Since $\lambda\le\eta\le a$ and $a\delta\le e_1$, Lemma~5.1 will then give the contradiction
\eqblock{\mu+e_1=P<\mu(1+\lambda\delta)\le\mu+e_1.}

Here is the calculation, uniform in $n,k$. Write $v=1/k$, ${\zeta}=(M-k)/k$, $x=.60-a$. We have
\eqblock{\frac{24}{11}\le {\zeta}_0:=\frac{7-5v}{3}\le {\zeta} < \frac{17}{7}-2v,
 \quad p=\frac{1-v}{1+{\zeta}},\quad b=\frac{vA}{{\zeta}},\quad \rho={\zeta}+v.}
The lower bound on ${\zeta}$ uses integrality of $3n-10k$. Both ${\zeta}\mu$ and $2\mu-1-b$ increase with ${\zeta}$. At $a=.60$ and ${\zeta}={\zeta}_0$ these functions of $v$ are
\eqblock{\frac{(7-5v)(26-v)}{75(2-v)},\qquad
 \frac{5v^2-89v+14}{25(2-v)(7-5v)}.}
Both decrease on $[0,1/11]$ by differentiation. Thus at $a=.60$ they are at least $456/385$ and $2/105$, respectively. Decreasing $a$ by $x$ increases the first by ${\zeta}px\ge .60x$ and cannot decrease the second, since $p>.28$ by the upper bound on ${\zeta}$. As ${\zeta}/\rho\ge24/25$, we get
\eqblock{{\zeta}q\ge456/385+.60x+(24/25)(2/105)>t:=1.20+.60x.}

\Needspace{15\baselineskip}For the tail exchange use $B=.60$, $R={\zeta}B+vA$ and $d'=6.34$. Lemma~4.3 gives $d<d'$ and $\sigma<1.35$. Since $a\ge\eta>.38$, we have $1.40\le R<1.50$. We evaluate the quadratic $\Phi$ from \paperref{sec5b}{Section~5.2} at this $t$. Indeed $E=d'-1-a^2+BA=5.94+.60x-x^2$ and
\eqblock{\begin{aligned}
 &\Phi(t)=(1+{\zeta}-v)t^2+(A-R)t-\frac{R+vt}{B+R}E\\
 &\quad\ge \frac{34}{11}t^2+
 \left(\frac{10}{11}A-\frac{24}{11}B\right)t
 -\frac{1.50+t/11}{2.10}(5.94+.60x)\\
 &\quad=\frac{57}{770}+\frac{5454}{1925}x+\frac{1062}{1925}x^2>0 .
\end{aligned}}
The first two terms together increase with ${\zeta}$ because $t>B$. The fraction increases with $R$ because $vt<B$. Hence $\Phi(t)>0$ with $t<\zeta q$, which gives $T\le q\rho F$.\par

{\sffamily\bfseries\color{accent} The interval $.60\le a\le.67$.}
Take $q=Q=Q(e_1)=(\mu+e_1)/(1+\lambda e_1/a)$.
This increases from $\mu\ge1-a$ since $a>\lambda\mu$.
If $2Q\ge1+b$ and the exchange test passes, all three coefficients
are nonpositive, giving
\eqblock{P<Q(1+\lambda\delta)\le Q(1+\lambda e_1/a)=P.}
The tests in \paperref{locJ.4}{J.4} leave only $a\ge.60$, $e_1\le.025$.

In this last case we need a lower bound on $F$. Draw a uniform ordered
pair of disjoint tail $s$-sets. Adjoin $1$ to the first and $a$ to
the second, and let $\mathcal B$ be the event that both fail.
Draw a uniform $k$-set from the remaining $n-2k$ labels.
Before conditioning on $\mathcal B$ it is uniform in the tail by
symmetry. On $\mathcal B$ the remaining labels have positive total,
so \paperref{s2:complement}{Lemma~2.3} gives a conditional success
probability at least $\chi=(n-3k)/(n-2k)$. Averaging and then using
\paperref{s3:D}{(D)} yields
\eqblock{F\ge\chi\Pr(\mathcal B)\ge
 \chi\left[(1-g_1)(1-g_a)-\frac{s}{4U}\right].}
The strict count gives $1-g_a>g_1+\rho F-\lambda\delta$, where
$\delta\le.025/a$. Substitution gives the bound used again in
\paperref{loc6.5}{Section~6.5} as (T9). By \paperref{locJ.4}{J.4},
$.39<g_1<.62$. At $F=.04$ the resulting lower bound exceeds $.04$
at both endpoints in $g_1$. It is concave in $g_1$ and has slope
$\chi\rho(1-g_1)<1$ in $F$, so $F>.04$.

Take $Q=(1+b)/2$ and $q=.4$. The middle coefficient is zero,
the first is nonpositive, and the last is $-\rho(Q-q)$.
Keeping its contribution in the proof of Lemma~5.1 yields
\eqblock{P<Q(1+\lambda e_1/a)-.04\rho(Q-q)<\mu+e_1.}
\paperref{locJ.4}{J.4} verifies the exchange test at $q=.4$,
the two endpoint comparisons and the final strict inequality. This excludes $a\le.67$.

\Needspace{7\baselineskip}\pdfbookmark[2]{5.5 The pair (27,8)}{h30}\phantomsection\label{sec5e}\headthree{5.5\quad The pair $(27,8)$}
For $(27,8)$ it suffices to exclude $.27<a\le.60$. Here $\eta=7/18$.
On $[.27,.45]$ one can keep the term $(1-a)g_1$ in (D5) even beyond
$\eta$. On $[.45,.60]$ one has $2\mu>1+b$ throughout, so the choice
$q=Q(\min\{e_1,.116\})$ needs no estimate for disjoint samples.
\paperref{locJ.5}{Appendix~J.5} verifies both bounds with the constants
for this pair. This proves $a>.60$ and completes the argument.\par
\par\medskip\Needspace{25\baselineskip}\def\where{Section 6\quad The third largest weight and the tail count}\phantomsection\label{sec6}
\Needspace{6\baselineskip}\pdfbookmark[1]{6 The third largest weight and the tail count}{h31}\headtwo{6\quad The third largest weight and the tail count}
The third largest weight $c$ enters two different counts. When $c$ is
large, we count the successes obtained by adding it to a tail sample.
When $c$ is small, it bounds every entry left after removing $1,a$.
On $\mathcal R_0$ the first count forces
$c<.35$ and the second forces $c>.35$. For $(27,8)$ we strengthen the
first count by taking two shadows in Section~7.\par
\Needspace{6\baselineskip}\pdfbookmark[2]{6.1 Four kinds of failure and one negative part}{h32}\phantomsection\label{loc6.1}\headthree{6.1\quad Four kinds of failure and one negative part}
Let $k\ge3$ and $M=n-3>k$. Consider $n$ weights of total zero with
three largest entries $1\ge a\ge c>0$. Put $A=1+a+c$. The other $M$
labels form the tail. Write $Z_j$ for a uniform $j$-sum in this tail,
$Z=Z_{k-1}$ and $Y=Z_k$. Set\par
\eqblock{\begin{gathered}
 U=M-k+1,\quad p=(k-1)/M,\quad q=1/(U+1),\quad \rho=U/k,\\
 \lambda=(k-1)q=p(1-q)/(1-p),\qquad \lambda_2=(k-2)/(U+2),\\
 g_u=\Pr(u+Z\ge0),\quad F=\Pr(Z_k\ge0),\quad
 \delta_{uv}=\Pr(u+v+Z_{k-2}<0),\quad \delta_*=\Pr(A+Z_{k-3}<0).
\end{gathered}}
Subscripts identify labels even when their weights coincide. Here $g_1$
and $e=\mathbb E(1+Z)_-$ refer to sets containing $1$ and omitting
\emph{both} $a$ and $c$. Put\par
\eqblock{\mu=\mathbb E(1+Z)=1-pA,\qquad b=A/(U-1),\qquad T=\mathbb E(Z-b)_+.}
The following result separates the common count from the parameter
choices in Lemma~6.1, Section~7 and Appendices~A and~D.\par
\Needspace{9\baselineskip}{\sffamily\bfseries\color{accent}\markid{Three-label comparison}{triplecomparison}Lemma (Three-label comparison).}
For the population above, the excess over a star in units of $\binom{M}{k-1}$ is\par
\markid{6.1}{s6:count}\eqblock{\begin{aligned}
 \Delta&=\frac{N_+-\binom{n-1}{k-1}}{\binom{M}{k-1}}
 =g_1+g_a+g_c+\rho F-1+\lambda-D,\\
 D&=\lambda(\delta_{ac}+\delta_{1c}+\delta_{1a})+\lambda\lambda_2\delta_* .
\end{aligned}\qquad\text{(6.1)}}
Define the three thresholds\par
\eqblock{L_0=a+c-1+q,\qquad L_1=c+aq,\qquad L_2=a+cq.}
Suppose $L_0>0$, $\kappa\ge\delta_{ac}$ and $s>0$ satisfies
$s(1-q)c\ge\lambda\lambda_2$. For
$y=\max\{0,\lambda-sL_0,2\lambda-sL_1,3\lambda-sL_2\}$ we have\par
\markid{6.2}{s6:fail}\eqblock{ \boxed{D\le se+\kappa y.}\qquad\text{(6.2)}}
Suppose further that $JT\le\rho F$ and $g_c\ge\gamma F$ for some
$J,\gamma>0$. Choose $\bar\rho\ge\rho$, $\lambda_0\le\lambda$ and put
$H=s/J$. Define\par
\eqblock{r_1=1-s(1-a),\qquad r_2=2-s(1-c),\qquad
 r_3=3-s(1+b)-\bar\rho(H-1)_+/\gamma.}
If $r_1,r_2,r_3\ge0$ and $g_1\ge p$, take $m=\min(r_1,r_2,r_3)$.
If also $g_a\ge p$, we may take $m=\min(r_2,r_3)$. In either case,\par
\markid{6.3}{s6:gain}\eqblock{\boxed{\Delta\ge G:=s\mu-1+\lambda_0-\kappa y+pm.}\qquad\text{(6.3)}}
\Needspace{5\baselineskip}{\sffamily\bfseries\color{accent}Proof.}
Apply Lemma~\ref{ordered} to the three labels. The gain $\lambda$ in
\eqref{s6:count} counts the sets containing $a,c$ and omitting $1$.
Each specified pair contributes $\lambda$ times its failure probability
to $D$, and the triple contributes $\lambda\lambda_2\delta_*$. This
gives \eqref{s6:count}. We bound all four losses by the same negative part.\par
Extend a uniform sample of $k-2$ tail labels by one random unused tail label.
The conditional mean of $-1-Z$ is
$V=-1-Z_{k-2}+q(A+Z_{k-2})$, so $\mathbb E V_+\le e$.
The failures for $(a,c),(1,c),(1,a)$ are nested. They occur precisely
when $V$ exceeds $L_0,L_1,L_2$, respectively. Indeed, substituting
$Z_{k-2}=-a-c,-1-c,-1-a$ gives these thresholds in nondecreasing order.
If $V$ exceeds exactly $i\ge1$ thresholds, then $i\lambda\le y+sL_{i-1}$.
When $V>L_2$, we reserve the excess $s(V-L_2)$ for failures involving
all three labels. This gives the pointwise bound\par
\eqblock{ \lambda\sum_{i=0}^2{\bf1}_{V>L_i}+s(V-L_2)_+
 \le sV_++y{\bf1}_{V>L_0}.}
To see what the excess measures, note that $V-L_2=(1-q)(-1-a-Z_{k-2})$.
Start with a uniform $(k-3)$-set of tail labels. On $A+Z_{k-3}<0$,
after one random extension the conditional mean of $-1-a-Z_{k-2}$ is
$c-(1-1/(U+2))(A+Z_{k-3})>c$. Thus
$s\mathbb E(V-L_2)_+\ge s(1-q)c\,\delta_*\ge\lambda\lambda_2\delta_*$.
Taking expectations in the pointwise inequality and using
$\Pr(V>L_0)=\delta_{ac}\le\kappa$ proves \eqref{s6:fail}.\par
{\sffamily\bfseries\color{accent}Cancelling the negative part.}
Truncating at $-1,-a,-c,b$ as in Lemma~\ref{ordered} gives\par
\eqblock{ \mu+e=\mathbb E(1+Z)_+\le(1-a)(g_1-g_a)+(1-c)(g_a-g_c)+(1+b)g_c+T .}
Multiply by the same $s$ as in \eqref{s6:fail}. The failure count
gives $D-\kappa y\le se$, and the truncation bounds $se$ from above.
To combine them, use $sT\le H\rho F$
and $\rho(1-H)F\ge-\bar\rho(H-1)_+g_c/\gamma$. Substituting in
\eqref{s6:count} yields\par
\eqblock{\Delta\ge s\mu-1+\lambda-\kappa y+r_1(g_1-g_a)+r_2(g_a-g_c)+r_3g_c.}
The three probabilities multiplying the $r_i$ are nonnegative and
sum to $g_1$. The last two sum to $g_a$. The assumed lower bound on
$g_1$ or $g_a$ now gives \eqref{s6:gain}. $\square$\par
\Needspace{6\baselineskip}\pdfbookmark[2]{6.2 The cost of a large positive tail sum}{h33}\phantomsection\label{loc6.2}\headthree{6.2\quad The cost of a large positive tail sum}
We give a sufficient condition for the hypothesis $JT\le\rho F$.
The tail extension in Lemma~\ref{ordered} gives, for $t>0$,\par
\eqblock{\mathbb E Y_+\le tF\quad\Longrightarrow\quad
 JT\le\rho F,\qquad J=\frac{U-1}{kt}.}
Let $d$ be the sum of squares of all $n$ weights and $-\sigma$ their
minimum. Choose $B\ge c$, $d_*\ge d$ and $J_0>0$.
Put $v=1/k,\ w=(U+1)/k$ and $J=J_0(1-2q)$. Then $v=qw$. Define\par
\eqblock{\begin{gathered}
 D_0=B+q(A-2B),\qquad R=wD_0,\quad L=B+R,\quad t=w/J_0,\\
 E=d_*-1-a^2-c^2+BA,\qquad
 \Phi=[1+w(1-3q)]t^2+(A-R)t-\frac{R+vt}{L}E.
\end{gathered}}
{\sffamily\bfseries\color{accent} Exchange criterion.}
If $R\ge\sigma$ and $\Phi>0$, then $\mathbb E Y_+\le tF$.
Indeed $kR=(M-k)B+A$ and the sum of the squared tail entries is at most $E-BA$.
In (AT) of Section~3.2 we can replace $\Pr(Y>0)$ by $F=\Pr(Y\ge0)$
because its coefficient is nonnegative. For $F>0$, write
$z=\mathbb E Y_+/F$. Then $\mathbb E Y_+^2\ge Fz^2$ gives\par
\eqblock{ \frac{M-1}{k}z^2+(A-R)z-(R+vz)E/L\le0.}
This quadratic has negative constant term and its value at $t$ is $\Phi$,
since $(M-1)/k=1+w(1-3q)$. Hence $z<t$. When $F=0$ we have
$\mathbb E Y_+=0$. For the applications in Appendices~K and~L, fix
$B,J_0,d_*,w,q$. With $z$ now denoting either $a$ or $c$ we have\par
\eqblock{\begin{aligned}
 \partial_z\Phi&=(1-v)t+(2z-B)\frac{R+vt}{B+R}-\frac{v(B-vt)E}{(B+R)^2},\\
 \Phi/t&=[1+w(1-3q)]w/J_0+A-wD_0-E\frac{J_0D_0+qw}{B+wD_0}.
\end{aligned}}
\Needspace{10\baselineskip}\pdfbookmark[2]{6.3 Applying the comparison to a large third weight}{h35}\phantomsection\label{loc6.3}\headthree{6.3\quad Applying the comparison to a large third weight}
\Needspace{4.5\baselineskip}{\sffamily\bfseries\color{accent} \markid{6.1}{s6:three}Lemma 6.1 (Three distinguished labels).} Suppose $k\ge11$, $10/3<n/k\le7/2$ and $Q(n-3,k-1)\ge(k-1)/(n-3)$. Let the weights sum to zero, with three largest entries $1,a,c$ in that order, sum of squares $d\le9.44$ and minimum $-\sigma$, where $\sigma\le1.92$. If $a\ge.67,\ c\ge.35$, then the number of nonnegative $k$-sums satisfies $N_+>\binom{n-1}{k-1}$.\par
{\sffamily\bfseries\color{accent}Proof.}
We apply the \paperref{triplecomparison}{three-label comparison}.
For $u\ge pA$, adding $u/(k-1)$ to each tail weight makes the total
nonnegative. The hypothesis on $Q$ then gives $g_u\ge p$. Since
$p\le.30$ and $A\le3$, this gives $g_1\ge p$.
Replacing a uniform member of a tail $k$-set by $c$ preserves success,
so $g_c\ge F$. Replacing a uniform tail label in a sample completed
by $a$ gives $\delta_{ac}\le1-g_a$. Thus when $a\ge pA$
we can both omit $r_1$ from the minimum and take $\kappa=1-p$.\par
Use $\gamma=1$, $\bar\rho=5/2-4q$ and
$\lambda_0=(1-q)(100p-9)/49$. The last choice uses the tangent
to $p/(1-p)$ at $.30$. We have $L_0\ge.02+q>0$.
\paperref{locK.1}{Appendix~K.1} chooses $s,J,\kappa$ in three ranges,
verifies $\bar\rho\ge\rho$, the slope condition, the exchange criterion
of Section~6.2 and the coefficient signs, and reduces the bound on $G$
to the vertices by concavity. By \eqref{s6:gain},
$\Delta\ge139/87500>0$, as required. $\square$\par
\Needspace{6\baselineskip}\pdfbookmark[2]{6.4 What a small third weight would imply}{h36}\phantomsection\label{loc6.4}\headthree{6.4\quad What a small third weight would imply}
\Needspace{4.5\baselineskip}{\sffamily\bfseries\color{accent} \markid{6.2}{s6:tail}Lemma 6.2 (the tail).} Suppose that the minimal counterexample of Section~2 lies in $\mathcal R_*$. If $a$ lies in the indicated interval of a row of the table and $d\le d_*,\ \sigma\le\sigma_*$, then $c>c_0$.\par
\par\noindent\makebox[\linewidth][c]{\small\renewcommand{\arraystretch}{1.23}\setlength{\tabcolsep}{5.5pt}\begin{adjustbox}{max width=.996\linewidth}\begin{tabular}{@{}lllll@{}}\toprule
Parameters & $a$ & $d_*$ & $\sigma_*$ & $c_0$\\\midrule
$\mathcal R_0$ & $[.67,1]$ & $9.44$ & $1.92$ & $.35$\\
$(27,8)$ & $[.60,.70]$ & $12.13$ & $2.355$ & $.50$\\
$(27,8)$ & $[.70,1]$ & $12.13$ & $2.355$ & $.38$\\
\bottomrule\end{tabular}\end{adjustbox}}\par
\Needspace{4.5\baselineskip}{\sffamily\bfseries\color{accent} Proof.} Suppose $c\le c_0$. Only the labels carrying $1,a$ are now distinguished. The tail includes the label carrying $c$, so write $M=n-2,\ s=k-1,\ U=M-s,\ A=1+a,\ j=s/M$ and set\par
\eqblock{ h=A/(U-1),\qquad \lambda=s/(U+1),\qquad \rho=U/k,\qquad f=s/(M-1).}
Let $S$ be a uniformly chosen $s$-subset of the tail and let $Z$ be its sum. Extend it by one uniformly chosen unused tail label and denote the resulting $k$-sum by $Y$. For $b\in\{1,a\}$ define\par
\eqblock{ W_b=b+Z,\quad P_b=\mathbb E(W_b)_+,\quad g_b=\Pr(W_b>0),\quad F=\Pr(Y>0).}
We have returned to the conditioning of Section~5.2. The sample for
$W_1$ contains $1$ and omits $a$, with $c$ now available in the tail.
For the rest of Section~6 abbreviate $W=W_1$, $P=P_1$, $g=g_1$ and
$e=e_1=\mathbb E W_-$. Set $\mu=1-jA>0$ and $t=e/\mu$, so
$P=\mu(1+t)$.\par
Here every $k$-sum is nonzero by Section~2.1. Let $\delta$ be the failure
probability given both distinguished labels. Given a failing pair completion
with $k-2$ tail labels of sum $z<-A$, one random extension gives $W$ of
conditional mean $1+z+(-A-z)/(U+1)<-a$. Thus $\delta\le e/a$.
Replacing a uniform member of a tail $k$-set by $a$ preserves
every success. Hence $g\ge g_a\ge F$. With any bound $E\ge\lambda\delta$
the count of Lemma~\ref{ordered} gives\par
\eqblock{(\rho+2)F\le \rho F+g+g_a<1+\lambda\delta\le 1+E.}
This already bounds $F$ from above. To reach a contradiction we seek a
lower bound on $g+g_a$ that accounts for the same $F$.
\paperref{locK.2}{Appendix~K.2} gives the bound $t<1.3$ and a refinement of
$E=\lambda e/a$ for $(27,8)$.\par
\Needspace{6\baselineskip}\pdfbookmark[2]{6.5 Counting extensions and disjoint failures}{h37}\phantomsection\label{loc6.5}\headthree{6.5\quad Counting extensions and disjoint failures}
The minimum label matters here. Counting all extensions by their signed
sums loses information when one very negative weight turns a success into
a failure. We can recover part of the loss by correcting just this extension.\par
Fix a tail label $m$ of minimum weight $-\sigma$. When $W_b>0$, first count the signed sum for every possible extension of $S$. If $m\notin S$, correct the extension by $m$ by replacing $Z-\sigma$ with its positive part. Since
$\sum_{i\notin S}(Z+x_i)=(U-1)Z-A$, we obtain\par
\eqblock{ U\mathbb E Y_+\ \ge\ (U-1)\{P_b-(b+h)g_b\}+J_b,\qquad
 J_b=\mathbb E[\mathbf 1_{\{m\notin S,\,W_b>0\}}(\sigma-Z)_+].}
We may take $J=0$ as a common lower bound for $J_1,J_a$. A second
moment bound for $W_+$ can improve $J$ by Cauchy--Schwarz
(\paperref{locK.3}{Appendix~K.3}).\par
Given $\mathbb E Y_+\le\theta F$, set $R=(U\theta F-J)/(U-1)$. Comparing the bounds for $U\mathbb E Y_+$ gives\par
\eqblock{ (1+h)g\ge P-R,\qquad (a+h)g_a\ge P-R-(1-a)g .}
The second inequality uses $P_a\ge P-(1-a)g$, obtained by subtracting at most $1-a$ from each
positive $W$. Since $L=2a+h-1>0$, they imply
$(a+h)(g+g_a)\ge P-R+Lg$ and $g+g_a\ge2(P-R)/(1+h)$.
Combined with the strict count, these give an upper bound for $g$ and
a necessary inequality involving $t,F,J$.
The exact forms in \paperref{locK.3}{K.3} are affine in $F$.
To bound a term with a negative coefficient from below we can use
$F<(1+E)/(\rho+2)$. A positive coefficient calls for a lower bound on $F$.\par
{\sffamily\bfseries\color{accent} Lower bound on $F$.} Adjoin $1,a$ to two uniform disjoint tail $s$-sets, respectively. By (D), both fail with probability at least $(1-g)(1-g_a)-s/(4U)$. On this event the remaining $n-2k$ labels have positive sum. A uniform $k$-set among them has success probability at least $\chi=(n-3k)/(n-2k)$ by Lemma~2.3. Its unconditional law is uniform on the tail. Hence $1-g_a>g-E+\rho F$ gives\par
\eqblock{ F\ge\chi\left[(1-g)(g-E+\rho F)-\frac{s}{4U}\right].\qquad\text{(T9)}}
Since $n/k<24/7$, we have $\chi<.30$ and $\rho<17/7$. For $0\le g_L\le g\le g_H\le1$, concavity of the right side in $g$ at fixed $F$ and $\chi\rho<1$ therefore give\par
\eqblock{ F\ge\min_{w\in\{g_L,g_H\}}
 \frac{\chi((1-w)(w-E)-s/(4U))}{1-\chi\rho(1-w)} .\qquad\text{(6.4)}}
\Needspace{6\baselineskip}\pdfbookmark[2]{6.6 Closing the bounds by a second moment}{h40}\phantomsection\label{loc6.6}\headthree{6.6\quad Closing the bounds by a second moment}
Two applications of exchange now work in opposite directions. For $Y$,
the upper bound $c_0$ on every tail entry limits the mean of a successful
sum. As in Section~6.2, (AT) gives $\mathbb E Y_+\le\theta F$ for any
$\theta$ above the positive root in \paperref{locK.4}{K.4}. A better
upper bound on $D=\sum_{\rm tail}x_i^2$ decreases this root.\par

For $W$, given the upper bound $g_H$ for $g$, use (1) on $-W$ and
(A$-$) on $W$. Under the positivity conditions in \paperref{locK.4}{K.4},
these bound $\operatorname{Var}W/\mu^2$ and $\mathbb E W_+^2/\mu^2$
by the explicit functions $V(t)$ and $T(t)$ there. Since
$P^2\le g\mathbb E W_+^2$ and
$\operatorname{Var}W=jU(D-A^2/M)/(M-1)$, we have\par
\eqblock{
 \mathbb E W_+^2\le\mu^2T(t),\qquad
 g\ge\frac{(1+t)^2}{T(t)},\qquad
 D\le\frac{(M-1)\mu^2 V(t)}{jU}+\frac{A^2}M .\qquad\text{(6.5)}}
If the lower bound for $g$ exceeds $g_H$, we are done. Otherwise
(6.5) bounds $D$ for the next exchange, gives a lower endpoint for
(6.4), and supplies the second moment needed to improve $J$.\par
\Needspace{6\baselineskip}\pdfbookmark[2]{6.7 The finite comparison}{h41}\phantomsection\label{loc6.7}\headthree{6.7\quad The finite comparison}
Consider a closed box in $a,t,\sigma$ within the ranges of Lemma~6.2
and $0\le t\le1.3$. Start with $D\le d_*-1-a_-^2$, where $a_-$ is
the left endpoint for $a$.
Take $g_H=1$ and zero as the initial lower bound for both $F$ and $J$.
One round proceeds as follows.\par
{\sffamily\bfseries\color{accent}Exchange and counting.}
Bound $\sigma$ by (T1) in \paperref{locK.4}{K.4} and use the current
upper bound on $D$ in (T3) to obtain $\theta$. The second inequality
of (T10) in \paperref{locK.3}{K.3} can exclude the box or raise the
lower bound for $F$. The first gives an upper bound $g_H$ because
$L=2a+h-1>0$. In both tests we need a lower bound on a coefficient
times $F$. A negative coefficient calls for the upper bound
$(1+E)/(\rho+2)$ from Section~6.4, and a nonnegative coefficient
calls for the current lower bound on $F$.\par
{\sffamily\bfseries\color{accent}Variance and disjoint failures.}
Once $0<g_H<1$ and the denominator and radius tests of K.4 hold, use
(6.5) to bound $D$ from above and $g$ from below by $g_L$.
Before substituting endpoints, the necessary inequality
$(1+t)^2\le g_HT(t)$ reduces to a cubic sign test in $t$.
Use $[g_L,g_H]$ in
(6.4) to improve the lower bound on $F$, and the second moment in
(6.5) to improve $J$ by K.3. These bounds are now available for
the next round.\par
Keep the tighter bound at each step. If a prerequisite fails or eight
rounds leave the box undecided, subdivide as in
\paperref{locK.5}{Appendix~K.5}. The rational checks there exclude
every box, proving Lemma~6.2. $\square$\par
\Needspace{10\baselineskip}{\sffamily\bfseries\color{accent} \markid{6.3}{s6:ordinary}Corollary 6.3.} No minimal counterexample lies in $\mathcal R_0$.\par
\Needspace{4.5\baselineskip}{\sffamily\bfseries\color{accent} Proof.} Lemma~4.3 and Section~5 give $d<9.44,\ \sigma<1.92$ and $a>.67$ on $\mathcal R_0$. By Lemma~6.2, $c>.35$. As $k\ge11$, $10/3<n/k<24/7<7/2$ and Lemma~2.2 applies, Lemma~6.1 contradicts the strict star deficit. $\square$\par

\end{extended}
\setcounter{section}{6}
\Needspace{21\baselineskip}\section{Two shadows for the pair \texorpdfstring{$(27,8)$}{(27,8)}}\label{s7}

For $(27,8)$, deletion of a random tail label gives only $g_c\ge F$.
Counting \emph{all} possible deletions improves this by a factor of
$17/14$ in the range where we need it. A second use of shadows bounds
the probability of a failure containing both $a$ and $c$.

\begin{proposition}\label{s7:count}
Let $x_1\ge\cdots\ge x_{27}$ sum to zero, with $x_1=1$,
$x_2=a$ and $x_3=c$. If $a,c$ lie in one of the following ranges and
$d\le d_*$, $\sigma\le\sigma_*$ in that row, then $N_+(x;8)>\binom{26}7+\binom{24}7/2500$.
\begin{center}
\begin{tabular}{ccccc}
\toprule
 & $a$ & $c$ & $d_*$ & $\sigma_*$\\
\midrule
I   & $[.60,.70]$ & $[.50,a]$   & $7.51$ & $1.588$\\
II & $[.70,1]$ & $[.38,a]$ & $12.13$ & $2.355+2.3(1-a)(a-.95)$\\
\bottomrule
\end{tabular}
\end{center}
\end{proposition}

\begin{proof}
Remove the first three labels and use the notation of \eqref{s6:count}
with $M=24$, $A=1+a+c$ and
\[
 U=17,\quad p=7/24,\quad q=1/18,\quad \rho=17/8,\quad
 \lambda=7/18,\quad \lambda_2=6/19,\quad b=A/16 .
\]
The count includes zero sums. Adding $u/7$ to each tail weight
makes the total nonnegative for $u\ge pA$. The $(24,7)$ bound
in Section~2.5 then gives $g_u\ge p$. Since $pA\le7/8$, we have
$g_1\ge p$. In row I we also use $g_c\ge F$ and $\delta_{ac}\le1$.

\medskip\noindent\textit{The two shadows in row II.}
Since $17a-7(1+c)\ge10a-7\ge0$, we have $a\ge pA$ and $g_a\ge p$.
The family $\mathcal F$ of tail $7$-sets with $a+Z_7\ge0$
therefore contains at least $\binom{23}6=100947$ sets.
Each $6$-set in its lower shadow succeeds on adding $a,c$, since
the deleted weight was at most $c$. The Kruskal--Katona theorem
\cite{Ka,Kr} gives
\[
\begin{aligned}
 100947&=\binom{20}7+\binom{18}6+\binom{16}5+\binom{12}4,\\
 |\partial\mathcal F|&\ge\binom{20}6+\binom{18}5+\binom{16}4+\binom{12}3
 =49368 .
\end{aligned}
\]
Hence $\delta_{ac}\le1-49368/\binom{24}6<.634$.
Replacing $c$ by a random unused tail label preserves failure, so
$\delta_*\le\delta_{1a}$. The order of the three weights gives
$\delta_{1a}\le\delta_{1c}\le\delta_{ac}$.
If $F\ge\binom{21}8/\binom{24}8=70/253$ then $g_c\ge F$ and
\eqref{s6:count} give
\[
 \Delta\ge(1+\rho)\frac{70}{253}+2p-1+\lambda-.634\lambda(3+\lambda_2)
 =\frac{835859}{43263000}>.019 .
\]
\Needspace{10\baselineskip}Otherwise the successful tail $8$-sets number less than $\binom{21}8$.
By Kruskal--Katona their lower shadow is at least as large as that of the initial colexicographic segment of the same size.
This segment uses at most $21$ labels, so each $7$-set belongs to at most $14$ members. Counting eight incidences per member and adjoining $c$ to the original shadow gives
\[
 g_c\binom{24}7\ge\frac8{14}F\binom{24}8,\qquad g_c\ge\frac{17}{14}F .
\]
\Needspace{21\baselineskip}\medskip\noindent\textit{The common test.}
We now have $g_c\ge\gamma F$ and $\delta_{ac}\le\kappa$, with
$(\gamma,\kappa)=(1,1)$ in I and $(17/14,.634)$ in II.
Apply the \paperref{triplecomparison}{three-label comparison} of
Section~6.1 with $\lambda_0=\lambda$ and $\bar\rho=\rho$.
Row I uses $g_1\ge p$, and row II also uses $g_a\ge p$.
For $k=8$, \paperref{appL}{Appendix~L} verifies the slope condition,
the exchange bound $JT\le\rho F$ and the coefficient signs in each row.
Thus \eqref{s6:gain} gives
\begin{equation}\label{s7:gain}
 \Delta\ge G=s\mu-1+\lambda-\kappa y+pm,\qquad
 m=\begin{cases}\min(r_1,r_2,r_3)&\text{in I},\\
                 \min(r_2,r_3)&\text{in II}.
   \end{cases}\tag{7.1}
\end{equation}

Here $s$ and $J$ are the multipliers in Sections~6.1--6.2, with
$H=s/J$ and $r_3=3-s(1+b)-(\rho/\gamma)(H-1)_+$.
The two shadow estimates enter different terms of \eqref{s7:gain}.
The first shadow reduces the penalty $\kappa y$ for failed pairs.
The second increases $\gamma$ and reduces the amount lost in $r_3$ when $H>1$.
With the choices of $s,J$ in \paperref{appL}{Appendix~L} we get
$G>1/2500$ on both regions. This proves the proposition by \eqref{s6:count}.
\end{proof}

\begin{proof}[Proof of Theorem 1.1]
By Section~2 and Corollary~\ref{s6:ordinary}, a minimal counterexample must have $(n,k)=(27,8)$. By Section~5, $a>.60$.
Lemma~4.3 gives $d<12.13,\ \sigma<2.355$, so Lemma~\ref{s6:tail}
applies. For $a\le.70$ we get $c>.50$, and Lemma~4.3 also gives
$d<7.51,\ \sigma<1.588$. For $a>.70$ we get $c>.38$.
On $[.70,.95]$ Lemma~4.3 gives $\sigma<2.17<2.1825\le\sigma_*$
in row II. On $[.95,1]$ the cap is at least
$2.355$. Thus in either range Proposition~\ref{s7:count} contradicts
the star deficit. The star construction gives equality in the theorem.\phantomsection\label{endproof}
\end{proof}
\par\bigskip\Needspace{17\baselineskip}\phantomsection\addcontentsline{toc}{section}{Declarations}\section*{Declarations}
\par\medskip\noindent\textbf{Funding.} This research did not receive any specific grant from funding agencies in the public, commercial, or not-for-profit sectors.\par

\par\medskip\noindent\textbf{Declaration of competing interests.} The author declares no competing financial interests or personal relationships that could have influenced the work reported in this article.\par
\Needspace{5\baselineskip}
\par\medskip\noindent\textbf{AI disclosure.} ChatGPT (OpenAI) was used to assist with the development and checking of mathematical arguments and the preparation of the manuscript. The author takes full responsibility for the final results and proofs.\par
\clearpage\phantomsection\addcontentsline{toc}{section}{References}\begingroup\setlength{\itemsep}{4pt}\endgroup

\clearpage\phantomsection\label{appguide}\addcontentsline{toc}{section}{Guide to the appendices}
\begin{extended}
\headtwo{Guide to the appendices}
The main proof ends on page~\pageref{endproof}. Each appendix below
answers a specific question used in that proof. Where we need an earlier
estimate from another range, we use its stated hypotheses directly.

\headthree{Which parameters survive Section 2?}
\route{appA}{A}{$18/5\le n/k<4$, including $(29,8)$}
\route{appB}{B}{$39/11\le n/k<18/5$}
\route{appC}{C}{$7/2<n/k<39/11$}
\route{appD}{D}{The two ranges between $24/7$ and $7/2$}
\route{appE}{E}{Shared estimates, $(38,11)$ and the tail at $(31,9)$}
\route{appF}{F}{$10/3<n/k<24/7$ for $k\ge30$, and the pairs $(31,9)$ and $(55,16)$}

The common count in \paperref{triplecomparison}{Section~6.1} is used
with different constants in \paperref{newAthree}{Lemma~A.1} and in D--F.
The two-label bound in \paperref{newBtail}{Lemma~B.1} also applies in A.
The \paperref{locE.5proof}{proof of E.5.1} follows E.5.3.
\paperref{locF.5.1}{F.5.1} applies it to the range L and the pair $(55,16)$.

\headthree{What bounds are needed for the 24 remaining pairs?}
\route{appG}{G}{Extreme weights and the exceptional intervals in Section 4}
\route{appH}{H}{Moment inequalities and the sign tests for Section 5}
\route{appI}{I}{Complements and variance bounds, following Sections 4.1--4.6}
\route{appJ}{J}{The two largest labels, following Sections 5.1--5.5}
\route{appK}{K}{Three-label parameters and the tail argument of Section 6}
\route{appL}{L}{The polynomial comparisons for $(27,8)$ in Section 7}
\route{verification}{M}{Integer trees, rational comparisons and external inputs}

For Section~4, start with \paperref{locI.1}{I.1} and (4.3) in
\paperref{locI.2}{I.2}, use \paperref{locG.1}{G.1}, then return to I.2.
For $(27,8)$ read I.3 with G.2. For the remaining pairs read I.4
with G.3--G.6. For the second weight, \paperref{locJ.1}{J.1} gives
the parameters for H. The interval $\eta\le a\le.60$ in
\paperref{uniformrange}{Section~5.4} uses only the rows of
\paperref{locI.6}{I.6} with $a_*=.60$ and the exchange inequality.
For the third weight use \paperref{locK.1}{K.1}, then K.2--K.5 for
the tail after removal of the first two labels.

\headthree{Notation when the population changes}
Recompute $r,\ell,j$ at each population size. In the first normalization
$\mathbb E F_+=pQ_0$ and the largest weight is $a_0$. In the second
normalization it is $1$ and the sum of squares is $d=D/a_0^2$.
After removing the first two or three entries the remaining total is
$-A$, where $A=1+a$ or $A=1+a+c$. Unless a section or appendix is
specified, equation numbers in each appendix are local.
\end{extended}

\clearpage\begin{extended}
\def\where{Technical appendices}
\renewcommand{\normalsize}{\fontsize{10}{12}\selectfont}
\renewcommand{\small}{\fontsize{10}{11.75}\selectfont}
\normalsize
\setlength{\abovedisplayskip}{5pt plus 2pt minus 2pt}
\setlength{\belowdisplayskip}{5pt plus 2pt minus 2pt}
\fancyhead[L]{\sffamily\footnotesize\color{deep}Nonnegative subset sums}
\fancyhead[R]{\sffamily\footnotesize\color{accent}\where}
\clearpage\def\where{Appendix A\quad Large ratios}\phantomsection\label{appA}
\Needspace{6\baselineskip}\pdfbookmark[1]{Appendix A. Complement bounds for ratios at least 18/5}{h51}\headtwo{Appendix A\quad Complement bounds for ratios at least $18/5$}
\Needspace{4.5\baselineskip}{\sffamily\bfseries\color{accent} Proposition A.} If $5n\ge18k$, then $Q(n,k)=k/n$.\par
By \cite[Theorem~4]{IKT} we need only $18/5\le n/k<4$. The integer certificates of the main text give the star bounds at $(11,3),(15,4),(18,5),(19,5),(23,6)$, and \paperref{smallcases}{Section~2.5} covers $(22,6),(26,7),(27,7)$. Thus a strict zero-sum counterexample of least $k$ as in Section~2.1 has $k\ge8$. Since $(n-3)/(k-1)>n/k$, minimality gives $Q(n-3,k-1)\ge(k-1)/(n-3)$, including when $n-3\ge4(k-1)$.\par
Equation numbers are local to each appendix except for the sampling inequalities \paperref{s3:ikt}{(1)}, \paperref{s3:A}{(A)} and \paperref{s3:Aneg}{(A$-$)} of Section~3.2. We use $Q_0$ for a conditional mean coefficient and interpret all terminating decimals as exact rationals.\par
\Needspace{6\baselineskip}\pdfbookmark[2]{A.0 Integer ranges and parameters}{h52}\phantomsection\label{locA.0}\headthree{A.0\quad Integer ranges and parameters}
By Lemma~2.1 of the main text, $Q(hn_0,hk_0)\ge Q(n_0,k_0)$. In particular, $(33,9)$ and $(36,10)$ follow from $(11,3)$ and $(18,5)$, respectively.\par
Set $r=(n-k)/k,\ v=1/k$. Throughout the table, $r\le3$. The range of $v$ is $0\le v\le1/K$ except in row~V, where it is $1/20\le v\le1/15$. In the sign tests $v=0$ denotes a limiting endpoint. In each row $\tau$ is the multiplier in the complement bound, $b_*$ bounds from below the probability of a negative sum conditional on including the maximum in the original population, and $m_L,m_U$ will be used in Section~A.2.3.\par
\par\noindent\makebox[\linewidth][c]{\small\renewcommand{\arraystretch}{1.23}\setlength{\tabcolsep}{5.5pt}\begin{adjustbox}{max width=.996\linewidth}\begin{tabular}{@{}lllllll@{}}\toprule
Region & $K$ & Lower bound on $r$ & $\tau$ & $b_*$ & $m_L$ & $m_U$\\\midrule
I & 8 & $2.75$ & $.706$ & $.351+.222v$ & $.5$ & $1.45$\\
II & 10 & $2.70$ & $.706$ & $.351+.222v$ & $.5$ & $1.45$\\
III & 11 & $29/11$ & $.704$ & $.342+.215v$ & $.5$ & $1.435$\\
IV & 13 & $2.615$ & $.705$ & $.341+.215v$ & $.49$ & $1.415$\\
V & 15 & $2.60$ & $.705$ & $.3394+.215v$ & $.46$ & $1.40$\\
VI & 20 & $2.60$ & $.708$ & $.343+.215v$ & $.49$ & $1.38$\\
\bottomrule\end{tabular}\end{adjustbox}}\par
Apart from $(29,8)$ and the two grouped pairs, the least $n$ for $k=8,\ldots,14$ are $30,34,37,40,44,47,51$, covered by I--IV. Use V for $15\le k<20$ and VI thereafter. Section~A.1 proves $Q(n-k,k)\ge\tau/r$. This controls the failure probability in the star of the maximum in Section~A.2. Sections~A.3--A.4 count according to inclusion of the next two labels, and Section~A.5 treats $(29,8)$.\par
\Needspace{6\baselineskip}\pdfbookmark[2]{A.1 The proportion of successes in a complement}{h53}\phantomsection\label{locA.1}\headthree{A.1\quad The proportion of successes in a complement}
{\sffamily\bfseries\color{accent} Auxiliary proposition.} For $N\le3k$ and $r=(N-k)/k$ in the following ranges, $Q(N,k)\ge\tau k/N$. Here $m_0$ bounds a conditional mean from below. For $N=n-k$ this $r$ is one less than in Section~A.0.\par
\par\noindent\makebox[\linewidth][c]{\small\renewcommand{\arraystretch}{1.23}\setlength{\tabcolsep}{5.5pt}\begin{adjustbox}{max width=.996\linewidth}\begin{tabular}{@{}llll@{}}\toprule
Minimum $N/k$ & Minimum $k$ & $\tau$ & $m_0$\\\midrule
$2.60$ & 20 & $.708$ & $.65$\\
$2.60$ & 15 & $.705$ & $.65$\\
$2.615$ & 13 & $.705$ & $.685$\\
$29/11$ & 11 & $.704$ & $.74$\\
$2.70$ & 10 & $.706$ & $.89$\\
$2.75$ & 8 & $.706$ & $.89$\\
\bottomrule\end{tabular}\end{adjustbox}}\par
{\sffamily\bfseries\color{accent} Parameters.} We give the formulas for the first four rows. The last two rows use the same proof with the following substitutions throughout. Replace $M_0=.56+.2r$ by $M_0=1$, the upper bound $1.43$ on the mean of a positive sum outside the star by $1.37$, the cut point $1.16$ by $1.22$ and the lower bound $.125$ by $.145$. The other parameters, including $.96$ and $1.23$, remain unchanged.\par
For a translated uniform $s$-sum $Z$ on $M$ labels, $2\le s\le M/2$, we recall \paperref{s3:ikt}{(1)} from Section~3.2, proved in Section~3.3 (see also \cite[Corollary~8]{IKT}),\par
\eqblock{\frac{s(M-s-1)}{M(M-1)}\mathbb E Z_+^2
 \le (\mathbb E Z_+)^2-\frac{s}{M-1}\mathbb E Z\,\mathbb E Z_+ . \qquad\text{(1)}}
In \texttt{aux.py} the first coordinate of each rectangle is $r=N/k-1$ and the table is read from top to bottom. The other coordinates are $v$ and the scalar under test. The latter may represent an extreme weight before rescaling or a conditional mean afterwards.\par
Put $r=(N-k)/k,\ v=1/k$ and set\par
\eqblock{p=1/(1+r),\ q=1-p,\ \mu=\tau p,\quad
\ell=1/(1+r-v),\ L=1/(1+r-2v),\ Q_0=r\ell,\ j=(1-v)L.}
Also let\par
\eqblock{C=(1-v)(r-v)\ell L,\qquad G=(r-v)\ell L,\qquad
 J=G(1+r)\ell-\ell^2.}
By Section~2.1 we may assume zero total, no zero $k$-sums and $\Pr(F>0)<\mu$ for a uniform $k$-sum $F$.\par
For translated sample sums we use \paperref{s3:A}{(A)} of Lemma~\ref{s3:exchange} and its rearrangement \paperref{s3:Aneg}{(A$-$)}. Use the remaining population size for $M$, the number of labels still to be drawn for $b$, and the full conditional mean for $\theta$. In particular, conditioning on the inclusion of one label changes $b$ to $k-1$.\par
\Needspace{4\baselineskip}\pdfbookmark[3]{Comparing the two extreme weights}{h54}\headfour{Comparing the two extreme weights}
First normalize by $\mathbb E F_+=\lambda=pQ_0$. Let $a=\max w_i, -B=\min w_i$. The identity $\mathbb E[F\mathbf{1}_{i\in S}]=\lambda w_i$ gives $a,B\le1$. Put $x=\mathbb E F_+^2/\lambda, y=\mathbb E F_-^2/\lambda$, so $x+y=\sum w_i^2$. Cauchy--Schwarz and (1) give $x>Q_0/\tau, y\le r/(r-v)$, respectively.\par
We claim that $ra>\max(B,.84)$. If $ra\le.84$ and $B\le.84$, taking $M=N,\theta=0,u=.84p$ in (A) gives\par
\eqblock{x\le .84\ell+(\mu+qv\ell/.84)(x+y).}
This contradicts $x>Q_0/\tau$ and $y\le r/(r-v)$, since $Q_0/\tau> .84\ell+(\mu+qv\ell/.84)(Q_0/\tau+r/(r-v))$.\par
It remains to exclude $.84\le B\le1$ with $ra\le B$. Write $\eta=1-j,\ D=x+y$. Let $X'$ and $Y'$ denote the sums conditional on including and avoiding a minimum label, respectively. Put\par
\eqblock{a_1=\mathbb E X'_+,\quad S=\mathbb E[(X'_+)^2],\quad
 x'=x-S/Q_0,\quad h=\mathbb E Y'_+=\ell-a_1/r .}
Since $\mathbb E X'=-Q_0B$ and $p\mathbb E X'_-\le\lambda$, we have $0\le a_1\le Q_0(1-B)$. By (1), $S\le a_1(a_1+jQ_0B)/C$, hence\par
\eqblock{x'>X_0(a_1)=Q_0/\tau-a_1(a_1+jQ_0B)/(CQ_0).}
The full second moment conditional on including the minimum, multiplied by $p/\lambda$, is $jD+(1-2j)B^2$. The positive part contributes $S/Q_0$. Also $\mathbb E Y'_-\le\ell(1-B)$. Applying (1) to $-Y'$ and multiplying by $q/\lambda$ bounds the contribution of the negative part outside the minimum label by $(1-B)(1-B+1/(r-2v))$. Thus\par
\eqblock{\eta D\le x'+R(B),\qquad R(B)=2\eta B^2-(2+1/(r-2v))B+1+1/(r-2v).}
For $Y'$ take $M=N-1,\theta=\ell B, u=\ell B(1+v\ell)$. The centered remaining weights lie between $-B(1+v\ell)$ and $B/r-Bv\ell$, as required by (A). Write\par
\eqblock{P=\Pr(Y'>0)\le \tau/r,\quad
 V(x')=G[(x'+R(B))/\eta-(1+r)\ell B^2],\quad
 \Gamma(x')=uL/\ell+v\ell V(x')/u .}
Then $\operatorname{Var}(Y')\le V(x')$. The coefficient of the variance on the right of (A) is $P+(v\ell/u)(h-\theta P)\ge0$, so\par
\eqblock{\ell x'=\mathbb E[(Y'_+)^2]\le
 [V(x')-\theta\Gamma(x')+vL\theta^2]P+
 [\Gamma(x')+(1-vL)\theta]h. \qquad\text{(C)}}
The slope of the right side minus the left in $x'$ is at most $G(\tau/r+v\ell^2/u)/\eta-\ell<0$, so we can replace $x'$ by $X_0(a_1)$. The resulting difference is affine in $P$ and, for fixed $P$, convex in $a_1$. Indeed, apart from affine terms it equals\par
\eqblock{\frac{a_1(a_1+jQ_0B)}{CQ_0}\left[\ell-\frac G\eta
 \left(P+\frac{v\ell}u(h-\theta P)\right)\right],}
where the bracket is positive and increasing in $a_1$. The difference is strictly negative at all four combinations of $a_1=0,Q_0(1-B)$ and $P=0,\tau/r$. This contradicts (C), proving $ra>\max(B,.84)$.\par
\Needspace{4\baselineskip}\pdfbookmark[3]{A stronger lower bound on the maximum}{h55}\headfour{A stronger lower bound on the maximum}
Keep the normalization $\mathbb E F_+=\lambda$. Let $X$ denote a uniform $k$-sum through the maximum and $Y$ a uniform $k$-sum avoiding it. Write $\beta=\Pr(X<0),\ g=\Pr(Y>0)$. A counterexample satisfies $\beta>1-\tau+rg$. The complement of each failed star set has positive total. If all its weights coincide, every $k$-sum in it is positive. Otherwise center the complement and reverse signs. Apply (1) and Cauchy--Schwarz to the complementary sample of size $N-2k$. Its sum has mean zero and positive variance, so its positive-part expectation is nonzero and can be canceled. Thus in the original weights the probability of a strictly positive sum in the complement is at least $(N-2k)(k-1)/[(N-k)(N-k-1)]$. Averaging first over the uniform star set makes the second set uniform outside the star by symmetry. We use the conditional lower bound only on the event that the first set fails. Hence\par
\eqblock{c=\frac{(r-1)(1-v)}{r-v},\quad
 g\ge c\beta/r,\quad
 \beta>\beta_0=\frac{1-\tau}{1-c},\quad
 g>g_0=c\beta_0/r>0.}
In the sample for $X$ replace $a$ by a uniformly chosen unused weight $w_i$. The result has law $Y$, with $Y\le X$. Thus $g\le1-\beta$ and in particular $g<\mu$. On $X<0$ we have $\mathbb E[Y_-\mid X]=a+(1-v/r)X_-$. Also $Y_-^2-X_-^2\le(a-w_i)(Y_-+X_-)$. Using $\mathbb E[w_i\mid Y]=Y/k$ and $\mathbb E[w_i\mid X]=-X/(N-k)$ gives\par
\eqblock{\mathbb E Y_-\ge a\beta+(1-v/r)\mathbb E X_-,
 \quad (1-v)\mathbb E Y_-^2\le
 a(\mathbb E Y_-+\mathbb E X_-)+(1-v/r)\mathbb E X_-^2. \qquad\text{(B)}}
Put $C=(1-v)(r-v)\ell L$ and $\delta=\mathbb E X_-/\lambda$. By (1),\par
$\mathbb E X_-^2/\lambda\le \delta(\lambda\delta+jQ_0a)/C$.\par
Combining $p\mathbb E X_-+q\mathbb E Y_-=\lambda$ with (B) yields\par
\eqblock{0\le(1-pv)\delta\le z=1-a\beta_0/\ell,\quad
 (1-v)y\le a[1+(1-2p)\delta]+(1-2pv)\delta(\lambda\delta+jQ_0a)/C .}
Here $z\ge0$ and the right side is increasing in $\delta$. Substituting its upper bound, simplifying and writing $Y_*=r/(r-v)$, we obtain\par
\eqblock{y\le Y(a)=\frac{a+[r-1+(1+r-2v)Y_*]\ell a z+Y_*(\ell/L)^2 z^2/(1-v)}{1-v}.}
Take $M_0=.56+.2r$. If $w=ra\le M_0$, we may use $M=N,\theta=0,u=pw$ in (A) since $w>B$. However, direct verification gives\par
\eqblock{Q_0/\tau>\ell w+(\mu+qv\ell/w)(Q_0/\tau+Y(w/r)),\qquad .84\le w\le M_0}
contradicting (A) and the bounds on the two second moments. Hence $ra>M_0$.\par
\Needspace{4\baselineskip}\pdfbookmark[3]{The mean of a successful sum outside the star}{h56}\headfour{The mean of a successful sum outside the star}
Rescale to make the maximum $1$. Continue to write $-B$ for the minimum, so $B<r$. Put\par
\eqblock{m=\mathbb E Y_+/g,\qquad
 t=\mathbb E Y_+^2/g,\qquad e=\mathbb E X_-.}
The bound before rescaling gives\par
\eqblock{p(Q_0+e)+qmg=\mathbb E F_+=\lambda/a_{\rm old}<\lambda r/M_0.}
Thus $mg<H_0=\ell(r/M_0-1)$.\par
Replacement of the maximum gives $mg+\ell\ge\beta+(1-v/r)e$, whence\par
\eqblock{0\le e\le e(g):=\frac{(m-r)g+\ell-1+\tau}{1-v/r}.}
Since $\ell-1+\tau>0$ and $(r-m_0)g_0>\ell-1+\tau$, we obtain $m>m_0$. When $m<r$ we also have $g\le g_{\max}=(\ell-1+\tau)/(r-m)$.\par
Set $d=\sum w_i^2$ and write\par
\eqblock{C=(1-v)(r-v)\ell L,\quad G=(r-v)\ell L,\quad J=G(1+r)\ell-\ell^2,
\qquad b_*=(r-1)L,\quad A=(q+vpm)L .}
Applying (1) to $-X$ gives $\mathbb E X_-^2\le S(g)=e(g)(e(g)+jQ_0)/C$. By (B) and $\mathbb E Y^2=Gd-J$,\par
\eqblock{Gd\le E(g)+gt,\quad
 E(g)=\frac{mg+\ell+e(g)+(1-v/r)S(g)}{1-v}+J .}
Applying (A) with $M=N-1,z_i=w_i+1/(N-1),\theta=-\ell,u=(1-\ell)(1+v\ell)=\ell(r-v\ell)$ gives $t\le Ad+b_*m$. Hence\par
\eqblock{H(g,A):=(G-gA)m^2-G b_*m-A E(g)\le0 ,}
since $t\ge m^2$, and the unit maximum gives $m\le k$, so $A\le L$ and $G-\mu L>0$. For fixed $m$, $H$ is concave in $g$. For $m\ge1.43$, both endpoints $0,H_0/m$ give $H(g,A)>0$, hence $m<1.43$. For $1.16\le m\le1.43$ the two endpoints $0,.125$ also give $H(g,A)>0$, so this range requires $g>.125$.\par
\Needspace{4\baselineskip}\pdfbookmark[3]{Conditioning on the second largest and the least weights}{h57}\headfour{Conditioning on the second largest and the least weights}
Choose $g_*,\beta_*,u$ from the table. In each row $g>g_*,\ \beta>\beta_*$, and since $m<r$ we have $e\le e_*=e(g_*)$. A row with $e_*<0$ is impossible. In the remaining rows $1-2j>0$ and $f<1$ in the notation below, so the denominator defining $u_0$ is positive before it is cleared.\par
\par\noindent\makebox[\linewidth][c]{\small\renewcommand{\arraystretch}{1.23}\setlength{\tabcolsep}{5.5pt}\begin{adjustbox}{max width=.996\linewidth}\begin{tabular}{@{}llll@{}}\toprule
Range of $m$ & $g_*$ & $\beta_*$ & $u$\\\midrule
$[m_0,.96]$ & $g_0$ & $\beta_0$ & $.75m-.275$\\
$[.96,1.16]$ & $g_0$ & $\beta_0$ & $.45m+.014$\\
$[1.16,1.43]$ & $.125$ & $1-\tau+.125r$ & $.25m+.175$\\
\bottomrule\end{tabular}\end{adjustbox}}\par
{\sffamily\bfseries\color{accent} Second largest weight.} Denote it by $b$. We seek $(1-\ell)(b+v\ell)<u$. Suppose instead $b\ge b_0=u/(1-\ell)-v\ell>0$. Split the star according to the presence of $b$. Write $W$ for the sum when present and $U$ when absent. With $s=(1-v)\ell$, the law of $X$ is the mixture with mass $s$ on the law of $W$ and mass $1-s$ on the law of $U$. In the sample for $W$ replace $b$ by a random unused tail label to obtain a sample with law $U$. On $W<0$ we have $U\le W$ and $\mathbb E[U_-\mid W]=b+(1-1/(N-k))W_-$. Thus\par
\eqblock{(1-s)b\Pr(W<0)\le (1-s)\mathbb E U_-\le e.}
We also have $\mathbb E U=1-j(1+b)\ge1-2j>0$. Set $f=(1-v)/(1+r-3v)$. Applying (1) and Cauchy--Schwarz to $U$ gives\par
\eqblock{\Pr(U>0)\ge
 f(r-2v)L\frac{(1-2j)(1-s)+e_*}
 {(1-f)(1-2j)(1-s)+e_*}=:u_0.}
Consequently\par
\eqblock{\beta\le(1-s)(1-u_0)+\frac{s e_*}{b_0(1-s)}<\beta_*,}
a contradiction. To verify the last strict inequality, clear the denominator in $u_0$, which is positive since $e_*\ge0$.\par
{\sffamily\bfseries\color{accent} Minimum weight.} Now split the star according to inclusion of the minimum $-B$. Denote the sum conditional on including it by $W'$. Writing $\rho=rL,\ \sigma=\mathbb E W'=\rho(1-B)$ gives $e\ge s\mathbb E W'_- \ge s\rho(B-1)$. In the last two rows this gives directly\par
\eqblock{\ell(B-v\ell)\le\ell(1-v\ell)+\frac{e_*}{(1-v)\rho}<u .}
The first row needs a stronger estimate. The second moment inside the star satisfies\par
\eqblock{Q_0^2+jQ_0[d-(1+r)\ell]=\mathbb E X^2\ge Q_0^2/(1-\beta),}
so $d\ge d_0=(1+r)\ell+Q_0\beta_0/[j(1-\beta_0)]$. Also\par
\eqblock{\mathbb E W'_-\le e_*/s\le z=.30(m-.65).}
Let $f'=(1-2v)/(1+r-3v)$, $C'=f'(r-v)L$ and $V'=f'rL$. Apply (1) to both $W'$ and $-W'$. Since $\mathbb E W'_+=\sigma+\mathbb E W'_-$ and $h(\sigma+h)$ is increasing for $h\ge\max(0,-\sigma)$, we obtain\par
\eqblock{\begin{aligned}
 C'V'[d_0-1-B^2-vL(1-B)^2]
 &\le C'\operatorname{Var}(W')\\
 &\le (1-f'-C')\sigma^2+2z(\sigma+z).
 \end{aligned}}
Put $B_0=1.3m-.34$. If $B\ge B_0$, then $B\le1+z/\rho$. The left side minus the right in the preceding inequality is concave in $B$ and strictly positive at both $B_0$ and $1+z/\rho$, a contradiction. Hence $B<B_0$ and $\ell(B-v\ell)<\ell(B_0-v\ell)<u$.\par
\Needspace{4\baselineskip}\pdfbookmark[3]{The final exchange}{h58}\headfour{The final exchange}
We may now use the radius $u$ in the table for (A) outside the star. Here $\nu=Gd-J-\ell^2\le E(g)+gt-J-\ell^2$. Write $D_*=1+(m+\ell)v\ell/u$. Substituting in (A) and using $1-\mu D_*>0$ gives\par
\eqblock{(1-gD_*)m^2-D_*(E(g)-J-\ell^2)-u(L/\ell)(m+\ell)
      +\ell(1-vL)m-vL\ell^2\le0 .}
The left side is concave in $g$. In the first two rows and the part of the last row with $m\le1.23$, use lower endpoint $g_*$ and upper endpoint $g_{\max}$. For $m\ge1.23$ in the last row use $g_*$ and $H_0/m$. The left side is strictly positive at all these endpoints, a contradiction.\par
\Needspace{6\baselineskip}\pdfbookmark[2]{A.2 From the auxiliary population to a lower bound on the second largest weight}{h59}\phantomsection\label{locA.2}\headthree{A.2\quad From the auxiliary population to a lower bound on the second largest weight}
Return to the original population, with $N=n$ and $r=(n-k)/k$. At this size we use only the notation and general moment identities of Section~A.1. Its auxiliary proposition applies in \paperref{locA.2.2}{Section~A.2.2} to the $n-k$ labels left by a failed set. Write $C_o=(r-2v)\ell L$ and $b=(r-1)L$, reserving $b_*$ for the failure bound in Section~A.0.\par
\Needspace{4\baselineskip}\pdfbookmark[3]{A.2.1 Comparing the positive and negative extremes}{h60}\phantomsection\label{locA.2.1}\headfour{A.2.1\quad Comparing the positive and negative extremes}
The six regions of Section~A.0 lie in the union of $2.60\le r\le3,\ k\ge11$ and $2.70\le r\le3,\ k\ge8$. We use these two rectangles throughout this subsection, in particular for $C_o>.17$ and $L<.30$. Scale the weights so that a uniform $k$-term sum $F$ satisfies $\mathbb E F_+=\lambda=pQ_0$. Write $a_0$ and $-B$ for the largest and smallest weights, respectively. As in Section~A.1,\par
\eqblock{a_0,B\le1,\qquad x=\mathbb E F_+^2/\lambda>Q_0,\qquad
 y=\mathbb E F_-^2/\lambda\le r/(r-v).}
We claim that $ra_0>\max(2/3,B)$. If $ra_0,B\le2/3$, applying (A) to $F$ with exchange parameter $p(2/3)$ gives\par
\eqblock{x\le (2/3)\ell+(p+qv\ell/(2/3))(x+y).}
The coefficient of $x$ on the right is less than 1. Replacing $x$ by $Q_0$ and $y$ by its upper bound above gives a right-hand side strictly less than $Q_0$, a contradiction.\par
It remains to rule out $B\ge2/3$ and $ra_0\le B$. Write $W$ for the sum of a uniform sample conditioned to miss a specified minimum. Put\par
\eqblock{M=n-1,\quad \mu=\mathbb E W=\ell B,\quad g=\Pr(W>0)<1/r\le.385,\quad u=1-g.}
The mean sum conditional on containing this minimum is $-Q_0B$, so $\mathbb E W_-\le\ell(1-B)$. Put\par
\eqblock{t=\mathbb E W_-/\mu\le1/2,\qquad
 X=\mathbb E W_-^2/\mu^2,\qquad z=\operatorname{Var}(W)/\mu^2 .}
After subtracting $B/M$ from each remaining weight, the weights lie between $-B-B/M$ and $B/r-B/M$. In (A) we may take the exchange parameter $H=\mu(1+1/M)$, since $\ell(B+B/M)=H$ and $(1-\ell)(B/r-B/M)\le H$. Expanding and rearranging (A) gives\par
\eqblock{zu\le\left(\frac{\Gamma}{\mu}-\frac1{M-1}\right)(u+t)+t+X.
 \qquad\text{(2)}}
This also follows directly from $\mathbb E W_+^2/\mu^2=1+z-X$. The expression in parentheses is $1+vL+z/(M+1)\le1.04+.036z$. Cauchy--Schwarz and the application of (1) to $-W$ give, respectively,\par
\eqblock{z\ge(1+t)^2/g-1+X,\qquad
 X\le t(t+L)/C_o\le X_0=t(t+.30)/.17.}
Since $u-.036(u+t)>0$, substitution in (2) gives\par
\eqblock{\left(\frac{(1+t)^2}{g}-1\right)[u-.036(u+t)]
 -X_0[g+.036(u+t)]-1.04(u+t)-t\le0.}
After substituting $g=1-u$, the left-hand side is strictly increasing in $u$, with derivative at least $.964(1/.385-1)-1.04>0$. At $g=.385$ it is strictly positive throughout $0\le t\le1/2$. This contradiction proves the claim.\par
\Needspace{4\baselineskip}\pdfbookmark[3]{A.2.2 A spectral bound for disjoint sampling}{h61}\phantomsection\label{locA.2.2}\headfour{A.2.2\quad A spectral bound for disjoint sampling}
From now on scale the largest weight to 1. Denote the next two weights by $a,c$ and again write $-B$ for the minimum. We have proved $B<r$. Write $X$ for the sum of a uniform $k$-set containing a specified maximum and $Y$ for the sum of a uniform $k$-set avoiding it. Define\par
\eqblock{\beta=\Pr(X<0),\quad g=\Pr(Y>0),\quad
 m=\mathbb E Y_+/g,\qquad t=\mathbb E Y_+^2/g .}
Here $g$ is the outside success probability $g_{\rm out}$, and $\beta$ refers to the entire star. A counterexample gives $g<\beta/r$. Replacing one label by the maximum gives $g\le1-\beta$, so $g<p$. Each failed star set leaves $N=n-k=rk\le3k$ labels of positive total. Subtract their mean and apply the matching row of \paperref{locA.1}{Section~A.1}. At least a proportion $\tau k/N=\tau/r$ of the original sums on this complement are strictly positive. In particular $g>0$. Use the extension and disjoint averaging operators $\mathcal U,\mathcal P$ of Section~3.4 on the other $n-1$ labels, with $f=\mathbf1_{X<0}$ and $h=\mathbf1_{Y>0}$. An extension of a failure cannot succeed outside the star, so\par
\eqblock{\langle f,\mathcal U h\rangle=0,\qquad
 \langle f,\mathcal U\mathcal P h\rangle\ge\beta\tau/r .}
Set $\omega=(1/r-1/r^2)/2+.146v+.20v^2$ and write $\mathcal S$ for the bound on the norm of $\mathcal U(\mathcal P+\omega I)$ on centered functions, so $r\mathcal S$ is the least admissible $S$ in \paperref{s3:P}{(P)} of Section~3.4. Since $g<\beta/r<1/2$, that inequality gives\par
\eqblock{\tau\le(1+\omega)\beta+\mathcal S\sqrt{r(1-\beta)(1-\beta/r)} .
 \qquad\text{(3)}}
The right-hand side is concave in $\beta$ and exceeds $\tau$ at 1. The value $b_*$ in the parameter table satisfies\par
\eqblock{T=\tau-(1+\omega)b_*>0,\qquad
 T^2>r\mathcal S^2(1-b_*)(1-b_*/r).}
The superlevel sets of a concave function are intervals, so $\beta>b_*$.\par
\Needspace{4\baselineskip}\pdfbookmark[3]{A.2.3 Bounding the sum of squares}{h62}\phantomsection\label{locA.2.3}\headfour{A.2.3\quad Bounding the sum of squares}
Let $d=\sum_i w_i^2$. To apply the exchange inequalities (B) and inequality (1) of Section~A.1, put\par
\eqblock{e(g)=\frac{(m-r)g+\ell}{1-v/r},\qquad
 E(g)=\frac{mg+\ell+e(g)+(1-v/r)e(g)(e(g)+jQ_0)/C}{1-v}+J .}
As in Section~A.1, put $A=(q+vpm)L,\ b=(r-1)L$. We have\par
\eqblock{0\le\mathbb E X_-\le e(g),\qquad
 Gd\le E(g)+gt,\qquad m^2\le t\le Ad+bm .
 \qquad\text{(4)}}
Here $\mathbb E Y^2=Gd-J$ follows from the sampling variance formula. Since $m\le k$, we have $A\le L$ and hence $G-gA\ge G-pL>0$. Moreover, (1) applied to $Y$ gives $C_o t\le m(mg+L\ell)$, so\par
\eqblock{g\ge g_0=C_o-\ell L/m,\qquad
 g\le g_{\max}=\ell/(r-m)\quad(m<r).}
From $mg+\ell\ge\beta>\max(b_*,rg)$ we obtain $m>m_0=r(1-\ell/b_*)>m_L$. Indeed, use the first term of the maximum when $g\le b_*/r$ and the second when $g\ge b_*/r$. On the other hand, returning to the initial scaling of Section~A.2.1, we see that $ra_0>2/3$ implies\par
\eqblock{pQ_0+qmg\le\mathbb E F_+=\lambda/a_0<1.5r\lambda,\qquad
 mg<\ell(1.5r-1)<1 .}
Since $8 C_o-\ell L>1$, the bound $g\ge g_0$ now gives $m<8$.\par
By (4),\par
\eqblock{\Phi(g)=(G-gA)m^2-Gbm-AE(g)\le0,\qquad
 (G-gA)d\le E(g)+gbm.}
For fixed $m$, the function $E(g)$ is a convex quadratic, so both $\Phi$ and $(G-gA)6.30-gbm-E(g)$ are concave in $g$. The sign verification script checks the following endpoints.\par
$\bullet$ For $m_U\le m\le1.55$, both $\Phi(g_0)$ and $\Phi(g_{\max})$ are strictly positive.\par
$\bullet$ For $1.55\le m\le8$, both $\Phi(g_0)$ and $\Phi(p)$ are strictly positive.\par
$\bullet$ For $m_L\le m\le m_U$, the expression $(G-gA)6.30-gbm-E(g)$ is strictly positive at both $g_0,g_{\max}$.\par
Together these checks give $m<m_U,\ d<6.30$. We use concavity only on intervals containing the actual $g$. The endpoints need not correspond to feasible distributions.\par
\Needspace{4\baselineskip}\pdfbookmark[3]{A.2.4 Two applications of disjointness of events}{h63}\phantomsection\label{locA.2.4}\headfour{A.2.4\quad Two applications of disjointness of events}
Put $s=(1-v)\ell,\ R=(1+r)\ell,\ \eta=1-v/r$. Write $e=\mathbb E X_-,\ x=\mathbb E X_-^2$. The variance in the star is $jQ_0(d-R)$, and the coefficient in the bound for the second moment of the negative part is $C$. By (B) and (1),\par
\eqblock{mg\ge\beta-\ell+\eta e,\qquad x\le X_0(e):=e(e+jQ_0)/C .}
Put $W(e)=b_*-\ell+\eta e$. The following table gives the parameters used below.\par
\par\noindent\makebox[\linewidth][c]{\small\renewcommand{\arraystretch}{1.23}\setlength{\tabcolsep}{5.5pt}\begin{adjustbox}{max width=.996\linewidth}\begin{tabular}{@{}llll@{}}\toprule
Region & $D_0$ & $e_*$ & $m_*$\\\midrule
I, II & $1.42+1.6v$ & $.04$ & $.90$\\
III & $1.30+1.8v$ & $.044$ & $.85$\\
IV & $1.27+1.8v$ & $.044$ & $.82$\\
V & $1.22+1.8v$ & $.0445$ & $.83$\\
VI & $1.27+1.8v$ & $.044$ & $.82$\\
\bottomrule\end{tabular}\end{adjustbox}}\par
{\sffamily\bfseries\color{accent} First comparison.} Draw the set defining $Y$, delete a uniform term and insert the maximum to obtain $X$. Since $X\ge Y$, the events $\{X<0\}$ and $\{Y>0\}$ are disjoint. The contribution of the former to the expectation of $(X-1)^2$ is $\beta+2e+x$. On the latter event, conditional on the drawn set, the mean of $X-1$ is $(1-v)Y$, so the contribution of this event to the second moment is at least $(1-v)^2gt$. Using $z^2\ge1.5z-.5625$, $g<\beta/r$ and the lower bound on $mg$ above, we get\par
\eqblock{\nu_X=\operatorname{Var}(X)\ge F(e)+x,\qquad
 F(e)=b_*+2e-(1-Q_0)^2+1.5(1-v)W(e)-.5625 b_*/r. \qquad\text{(5)}}
In the last step we decrease $\beta$ to $b_*$, since its coefficient $1+1.5(1-v)-.5625/r$ is positive.\par
{\sffamily\bfseries\color{accent} Second comparison.} Fix the maximum and a minimum $-B$. The subscripts $10,11,00$ indicate that of these two labels the set contains just the maximum, both or neither, respectively. Write $\beta_{10},\beta_{11}$ for the failure probabilities in the first two classes and $\gamma_{00}$ for the success probability in the third. Draw a uniform set of type $11$ and sample $k$ labels uniformly from its complement. The resulting set is marginally uniform in class $00$, so\par
\eqblock{\gamma_{00}\ge(\tau/r)\beta_{11},\qquad (1-\ell)\gamma_{00}\le g<\beta/r .}
Since $\beta=(1-s)\beta_{10}+s\beta_{11}$, we obtain\par
\eqblock{\beta_{10}>P_0\beta>P_0b_*,\qquad
 P_0=\frac{1-s/[(1-\ell)\tau]}{1-s}>0 .}
Let $X_{10},Y_{00}$ denote the corresponding subset sums. Delete a uniform term from the set defining $Y_{00}$ and insert the maximum to obtain $X_{10}$. Again $X_{10}\ge Y_{00}$. Set $\delta=.15$ and apply the same argument with disjoint events to $(X_{10}-1-\delta)^2$. Failure contributes at least $(1+\delta)^2\beta_{10}$. On $Y_{00}>0$ the conditional mean gives a contribution of at least\par
\eqblock{\mathbb E[((1-v)Y_{00}-\delta)_+^2]\ge
 \mathbb E[((1-v)Y-\delta)_+^2]\ge
 1.2(1-v)mg-(1.2\delta+.36)g .}
Indeed, replacing the minimum, when present, by a uniform unused term can only increase the sum. In the last step we restrict to $Y>0$ and use $z_+^2\ge1.2z-.36$. The bounds on $mg,g$ show that this last expression is at least\par
$\Delta(e)=1.2(1-v)W(e)-(1.2\delta+.36)b_*/r$, again because the coefficient of $\beta$ is positive.\par
On the other hand, $\mathbb E X_{10}=1-j+jB$ and the variance is at most $V(d-1-B^2)$, where $V=j(1-j)(n-2)/(n-3)>j^2$. Thus\par
\eqblock{V(d-1-B^2)+(j(B-1)-\delta)^2>
 (1+\delta)^2 P_0 b_*+\Delta(e) .}
Replacing $V(B-1)^2-(j(B-1)-\delta)^2$ by its minimum $-\delta^2 V/(V-j^2)$ gives\par
\eqblock{d> 2B+D_0+5e . \qquad\text{(6)}}
Here we have used the two parameter inequalities\par
$(1+\delta)^2P_0b_*+\Delta(0)-\delta^2V/(V-j^2)>VD_0$\par
and $1.2(1-v)\eta>5V$. This step retains the constraint on the minimum imposed by the first moment of the negative part.\par
\Needspace{4\baselineskip}\pdfbookmark[3]{A.2.5 One exchange inside the star and one outside}{h64}\phantomsection\label{locA.2.5}\headfour{A.2.5\quad One exchange inside the star and one outside}
Suppose for a contradiction that $a\le.205$. Given $d>2B+D$, we can apply (A) to $X$ and $Y$ using the $n-1$ centered weights other than the maximum. The table gives the sampling fraction $z$, variance coefficient $K$ and mean.\par
\par\noindent\makebox[\linewidth][c]{\small\renewcommand{\arraystretch}{1.23}\setlength{\tabcolsep}{5.5pt}\begin{adjustbox}{max width=.996\linewidth}\begin{tabular}{@{}llll@{}}\toprule
Variable & $z$ & $K$ & Mean\\\midrule
$X$ & $s$ & $jQ_0$ & $Q_0$\\
$Y$ & $\ell$ & $G$ & $-\ell$\\
\bottomrule\end{tabular}\end{adjustbox}}\par
The variance is $\nu=K(d-R)$. Put $h=(1-z)(.205+v\ell)$ and take the exchange parameter\par
$H=\max\{h,z(d-D-2v\ell)/2\}$, which controls both extremes. Put $F_0=D+2v\ell-R>0$, where positivity has been checked at $D=D_0$. According to which term achieves the maximum, we have $\Gamma\le A_0+A_1\nu$ with\par
\eqblock{(A_0,A_1)=
 \left(hL/\ell,v\ell/h\right)
 \quad\text{or}\quad
 \left(-\frac{zL F_0}{2\ell}+v\ell K(2/z+F_0/h),
       \frac{zL}{2\ell K}\right).}
In the second case we use $\nu/H=K(2/z+F_0/H)$, applying $H\ge h$ only to the last term.\par
{\sffamily\bfseries\color{accent} First consider $X$ with $D=D_0+5e$.} Rearranging (A) gives\par
$\beta\nu_X\le(\Gamma-vLQ_0)(Q_0\beta+e)+Q_0e+x$. Divide by $\beta$ and use $\beta>b_*$ to enlarge the right-hand side. Here $\Gamma-vLQ_0>0$ follows directly from $H\ge h$. Put $f=Q_0+e/b_*$ and $Z=1-A_1 f$. If $0\le e\le e_*$, then $Z$ lies in $(0,1]$ in both cases. Substituting (5) and then using $x\le X_0(e)$ gives\par
\eqblock{ZF(e)-(A_0-vLQ_0)f-Q_0e/b_*-(1/b_*-Z)X_0(e)\le0.}
In both cases the left-hand side is strictly positive throughout this interval. Hence $e>e_*$. Now $mg\ge\beta-\ell+\eta e,\ g<\beta/r,\ \ell>\eta e_*$ gives\par
$m>rW(e_*)/b_*>m_*$.\par
{\sffamily\bfseries\color{accent} Next consider $Y$ with $D=D_0+5e_*$.} Put $w=m+\ell$. By (A),\par
\eqblock{t\le D_1\nu_Y+B_1,\qquad
 D_1=1+w A_1,\qquad B_1=w(A_0+vL\ell)-\ell m .}
By $m\le m_U<r$ all denominators $r-m$ below are positive. Write $\widehat g=\max(g,b_*/r)$. Since $\beta\ge r\widehat g$,\par
$\eta e\le mg+\ell-\beta\le(m-r)\widehat g+\ell$.\par
Thus we still have $Gd\le E(\widehat g)+\widehat g t$. Moreover, $\widehat g\le g_{\max}$. Use the sharper upper endpoint $g_U=(\ell-\eta e_*)/(r-m)$ in region V and $g_U=g_{\max}$ elsewhere. In both cases $1-g_U D_1>0$. Using $\nu_Y=Gd-J-\ell^2$ and $t\ge m^2$ gives\par
\eqblock{(1-\widehat gD_1)m^2-D_1(E(\widehat g)-J-\ell^2)-B_1\le0 .}
The left-hand side is concave in $\widehat g$ and strictly positive at both endpoints $b_*/r,g_U$ for $m_*\le m\le m_U$. This contradiction proves $a>.205$.\par
\Needspace{6\baselineskip}\pdfbookmark[2]{A.3 Marking the two or three largest weights}{h65}\phantomsection\label{locA.3}\headthree{A.3\quad Marking the two or three largest weights}
{\sffamily\bfseries\color{accent} Claim.} Under the hypotheses of Section~A.0, $d\le6.30$, $a\ge.205$ and $\beta\ge b_0$, a strict counterexample of least $k$ to Proposition~A must have $a>.765$ and $c<.30$ in III--VI, where $b_0=.34$. In I--II take $b_0=.349$ and replace $.765$ by $.80$. Section~A.2 supplies these hypotheses, since even in V we have $b_*\ge.3394+.215/20>.34$. Set $d_0=6.30$.\par
\Needspace{4\baselineskip}\pdfbookmark[3]{Common exchange and truncation bounds}{h66}\headfour{Common exchange and truncation bounds}
We now condition on exactly which marked labels occur. Take the first $m$ weights as the head, where $m=2$ or $3$. Let $A$ be their sum. The tail has $M=n-m$ terms. Write $Z_j$ for the sum of $k-j$ uniformly sampled tail weights and put $Z=Z_1$. Let\par
\eqblock{U=M-k+1,\quad \rho=U/k,\quad \lambda=(k-1)/(U+1),\quad
 b=A/(U-1),\quad p=(k-1)/M,\quad f=(k-1)/(M-1),}
\eqblock{\mu=1-pA,\quad e=\mathbb E(1+Z)_-,\quad
 T=\mathbb E(Z-b)_+,\quad F=\Pr(Z_0>0),\quad g_h=\Pr(h+Z>0).}
Here $g_1$ is the success probability when the maximum is the only marked label drawn. The expectation $e$ is taken on this same class. For the sum $V$ of $k-1$ sampled tail weights plus any constant, (1) gives\par
\eqblock{p(1-f)\mathbb E V_+^2\le(\mathbb E V_+)^2-f\mathbb E V\,\mathbb E V_+.\qquad\text{(7)}}
Here $M\ge2(k-1)$ and $k-1\ge2$, as required. In the stated range $\mu>0$. If a set containing the maximum also contains other head labels, replacing them by uniformly chosen unused tail labels can only decrease the sum. Thus $g_1\le 1-\beta\le 1-b_0$. By (7) and Cauchy--Schwarz,\par
\eqblock{g_1\ge p-\frac{p f e}{(1-f)\mu+e}\ge p-\frac{p f e}{(1-f)\mu}.}
Put $\phi=\mu+e-T$. For every head weight $h$,\par
\eqblock{(h+b)g_h\ge\phi-(1-h)g_1. \qquad\text{(a)}}
Indeed, $(h+Z)_+\le(h+b)\mathbf{1}_{h+Z>0}+(Z-b)_+$ and $(h+Z)_+\ge (1+Z)_+-(1-h)\mathbf{1}_{1+Z>0}$.\par
We give a sufficient condition for $\rho F\ge JT$. Choose $B$ so that the tail weights lie in $[-W/k,B]$, and put\par
\eqblock{W=(M-k)B+A,\quad L=B+W/k,\quad E=d_0-\sum_{\rm heads}h^2+BA,}
\eqblock{u=\frac{W-kA+E/L}{M-1},\qquad z=\frac{WE}{L(M-1)},\qquad t=\frac{U-1}{kJ}.}
If $J>0$ and\par
\eqblock{t^2-tu-z\ge0,\qquad\text{(b)}}
then $\rho F\ge JT$. Indeed, (AT) of Section~3.2 with $R=W/k$ and the bound $E$ for the tail sum of squares plus $BA$ gives $\mathbb E Y_+^2\le u\mathbb E Y_++zF$ for $Y=Z_0$. Thus by Cauchy--Schwarz and (b), $\mathbb E Y_+\le tF$. Extending the sample for $Z$ by one uniform term gives $Y$ with conditional mean $(1-1/U)(Z-b)$, whence $(1-1/U)T\le tF$.\par
Throughout we take $B$ at least as large as the largest tail weight. Unless otherwise indicated, the lower bound on the tail weights follows from $(W/k)^2>d_0-\sum_{\rm heads}h^2$.\par
Denote the smallest tail weight by $-\sigma$ and define\par
\eqblock{R(B)=\frac{(M-k)B+A}{k},\qquad e_0(B)=p\left[\frac{U}{M-1}\left(R(B)-\frac{A}{M}\right)-\mu\right].}
If $\sigma\le R(B)$, we may use this $B$ to check (b). If $\sigma>R(B)$, condition on including the specified minimum in the sample for $Z$. The conditional mean of $1+Z$ is $\mu-U(\sigma-A/M)/(M-1)$. The inclusion probability is $p$, so $e\ge e_0(B)$.\par
\Needspace{4\baselineskip}\pdfbookmark[3]{Two head labels}{h67}\headfour{Two head labels}
Let $\delta_{1a}$ be the failure probability conditional on including both marked labels. Counting in units of $\binom M{k-1}$ reduces our target to\par
\eqblock{\rho F+g_1+g_a-\lambda\delta_{1a}\ge 1 .}
If the selected head labels are exactly $1,a$ and the sum is nonpositive, then $Z_2\le-1-a=-A$. After a uniform tail term is added, the conditional mean of $Z$ is at most $-A$, so $\delta_{1a}\le e/a$.\par
Put $y=\min\{J,1/(a+b)\}$. By (a), $g_a\ge y[\phi-(1-a)g_1]$. Since $y-J\le0$ and $\phi\le(1+b)g_1$, we have $(y-J)\phi\ge(y-J)(1+b)g_1$, whence\par
\eqblock{g_1+g_a\ge J\phi+
 \min\{1-(1-a)J,\,2-(1+b)J\}g_1 .}
Partition the sets containing the maximum according to whether they also contain $a$. This gives $g_1+\lambda(1-\delta_{1a})\le(1+\lambda)(1-\beta)$. Thus for any $w\in[0,1]$,\par
\eqblock{g_1\le1-(1+w\lambda)b_0+w\lambda e/a.}
In view of (b), it suffices to check for $D\in\{0,1-(1-a)J,2-(1+b)J\}$ that\par
\eqblock{Ja-\lambda+Dw\lambda\ge0,\qquad
 J\mu-1+D[1-(1+w\lambda)b_0]\ge0.}
Indeed, for a negative coefficient we may use the upper bound, and for a nonnegative one we may set $D$ equal to zero.\par
Use these tests with the following parameters.\par
\par\noindent\makebox[\linewidth][c]{\small\renewcommand{\arraystretch}{1.23}\setlength{\tabcolsep}{5.5pt}\begin{adjustbox}{max width=.996\linewidth}\begin{tabular}{@{}llll@{}}\toprule
Condition & $B$ & $J$ & $w$\\\midrule
$.205\le a\le.50,\ \sigma\le R(.50)$ & $.50$ & $2.345-3.50v$ & $.28$\\
$.50\le a\le.765$ & $.88$ & $[1.85+.15(a-.50)/.265]/(1+b)$ & $0$\\
\bottomrule\end{tabular}\end{adjustbox}}\par
If $.205\le a\le.50,\ \sigma> R(.50)$, we use $\delta_{1a}\le1-g_1$ instead, since replacing $a$ by any tail term cannot increase the sum. In both rows below $e\ge e_0(B')>0$.\par
\par\noindent\makebox[\linewidth][c]{\small\renewcommand{\arraystretch}{1.23}\setlength{\tabcolsep}{5.5pt}\begin{adjustbox}{max width=.996\linewidth}\begin{tabular}{@{}llll@{}}\toprule
Condition & $B'$ & $B$ & $J$\\\midrule
$R(.50)<\sigma\le R(.60)$ & $.50$ & $.60$ & $2.26-3.40v$\\
$\sigma> R(.60)$ & $.60$ & $.90$ & $1.96-2.50v+.13a$\\
\bottomrule\end{tabular}\end{adjustbox}}\par
By (b) and $0\le g_1\le1-b_0$, it suffices to check for $D\in\{0,1-(1-a)J+\lambda,2-(1+b)J+\lambda\}$ that\par
\eqblock{J(\mu+e_0(B'))-1-\lambda+D(1-b_0)\ge0 .}
{\sffamily\bfseries\color{accent} Two head labels in regions I and II.} Replace the two preceding tables by the table below. In the last row $J\mu-1>0$ follows from the respective ranges of I and II. We check the first two rows for $r\ge2.70,\ k\ge8$.\par
\par\noindent\makebox[\linewidth][c]{\small\renewcommand{\arraystretch}{1.23}\setlength{\tabcolsep}{5.5pt}\begin{adjustbox}{max width=.996\linewidth}\begin{tabular}{@{}lllll@{}}\toprule
Condition & $B'$ & $B$ & $J$ & $w$\\\midrule
$.205\le a\le.60,\ \sigma\le R(.60)$ & --- & $.60$ & $2.29-3.15v$ & $.25$\\
$.205\le a\le.60,\ \sigma>R(.60)$ & $.60$ & $.88$ & $2.07-2.54v$ & ---\\
$.60\le a\le.80$ & --- & $.85$ & $2/(1+b)$ & $0$\\
\bottomrule\end{tabular}\end{adjustbox}}\par
\Needspace{4\baselineskip}\pdfbookmark[3]{Lemma A.1. A common three-label bound}{h68}\markid{A.1}{newAthree}\headfour{Lemma A.1\quad A common three-label bound}
The only assumption on a smaller sample is the bound for $(n-3,k-1)$. Suppose $7/2<n/k<4$, $k\ge8$ and $Q(n-3,k-1)\ge(k-1)/(n-3)$. If a zero-sum population with largest weights $1,a,c$ has sum of squares $d$ and satisfies
\eqblock{a\ge.72,\qquad c\ge.30,\qquad d\le7.25,}
then the number $N_+$ of nonnegative $k$-sums satisfies
\eqblock{\Delta=\frac{N_+-\binom{n-1}{k-1}}{\binom{n-3}{k-1}}\ \ge\ \frac{133}{8000}.}
{\sffamily\bfseries\color{accent} Proof.} Use the \paperref{triplecomparison}{three-label comparison of Section~6}, with nonnegative sums as successes. Thus $M=n-3$, $A=1+a+c$, $Z$ is a uniform $(k-1)$-sum in the tail and $g_h=\Pr(h+Z\ge0)$, $F=\Pr(Z_0\ge0)$ in our indexing. Put $q=1/(U+1)$ and $w=(U+1)/k$. Since $(7k+1)/2\le n\le4k-1$,
\eqblock{\tfrac14\le p\le\tfrac27,\quad 0<q\le\tfrac1{20},\quad
 2.4\le w\le3,\quad v=qw,\qquad \lambda_2=\tfrac{k-2}{U+2}\le\lambda=\tfrac{p(1-q)}{1-p}\le.4.}
We have $pA\le2(1+2a)/7\le a$. Adding $a/(k-1)$ to each tail term and applying the hypothesis on $Q$ gives $g_a\ge p$. By label replacement, $g_1\ge g_a\ge g_c\ge F$ and $\delta_{ac}\le1-g_a\le1-p$.\par
Choose $J_0=8/5$, $s_0=2-3c/4$ and $(J,s)=(1-2q)(J_0,s_0)$. For
\eqblock{ y=\max\{0,\lambda-s(a+c-1+q),\,2\lambda-s(c+aq),\,3\lambda-s(a+cq)\},}
\eqref{s6:fail} gives $D\le se+(1-p)y$. Indeed, the three thresholds are positive and ordered, and $s(1-q)c\ge1.25\cdot.90\cdot.95\cdot.30>.4^2\ge\lambda\lambda_2$.\par
In the exchange criterion of Section~6.2 use $B=1$, $D_0=1+q(A-2)$, $R=wD_0$, $t=w/J_0$ and $E=7.25-1-a^2-c^2+A$. Then $1\le D_0\le1.05$, $E<7.71$ and $\sigma^2\le7.25-1-.72^2-.30^2<2.4^2\le R^2$. Since $A-R=2-w+(1-v)(A-2)$,
\eqblock{\begin{aligned}
 \Phi/t&=[1+w(1-3q)]w/J_0+A-R-E(J_0D_0+qw)/(1+R)\\
 &\ge (1+.85w)w/1.6+2-w-7.71(1.6\cdot1.05+1/8)/3.4>.06 ,
\end{aligned}}
where the last bound follows at $w=2.4$ by monotonicity. Thus $JT\le\rho F$.\par
Take $\gamma=1$, $\kappa=1-p$ and $\bar\rho=3$ in
\eqref{s6:gain}. The positive part in $r_3$ allows
$H=s_0/J_0$ to lie on either side of $1$. Thus
\eqblock{r_3=3-s(1+b)+3\min(0,1-5s_0/8).}
All $r_i$ are positive since $s\le s_0\le1.775$ and $s(1+b)=s_0D_0$. Since $g_a\ge p$, we may take $m=\min(r_2,r_3)$ in (6.3). The tangent to $p/(1-p)$ at $2/7$ gives $\lambda\ge\lambda_0=(1-q)(49p-4)/25$, whence
\eqblock{\Delta\ge s(1-pA)-1+(1-q)(49p-4)/25-(1-p)y+p\min(r_2,r_3).}
Expanding the extrema gives a minimum of twelve expressions. Each is affine in $p$ since $(1-p)\lambda=p(1-q)$, and concave in $q$ since the products of $s$ with the three thresholds are concave. Take endpoints in both variables. At fixed $c$ each expression is affine in $a$, leaving the segments $a=1$, $a=.72$ and $a=c$ in the stated domain. On each segment the expression has degree at most two in $c$. If its endpoint and midpoint values in order are $l,m,h$, the Bernstein coefficients are $l,2m-(l+h)/2,h$. Their minima over the twelve expressions and three segments are
\eqblock{\begin{array}{c|cc}
 &q=0&q=1/20\\ \hline
 p=1/4 &2/25&133/8000\\
 p=2/7 &19/560&4/175
\end{array}}
as verified by \texttt{unified/Three\_heads/high.py}. This proves the lemma.\par
{\sffamily\bfseries\color{accent} Completion of the claim in A.3.} The two-label tests in \texttt{heads.py} use Section~3.5. Rows with $w$ check the constant and the coefficient of $e/a$ separately, while rows with $B'$ use $e\ge e_0(B')$ and the endpoints of $g_1$. These tests give the asserted lower bounds on $a$, so Lemma~\ref{newAthree} implies $c<.30$ by minimality in Proposition~A.\par
\Needspace{6\baselineskip}\pdfbookmark[2]{A.4 Two large weights and a small third weight}{h70}\phantomsection\label{locA.4}\headthree{A.4\quad Two large weights and a small third weight}
For $k\ge9$ Lemma~\ref{newBtail} applies directly, since $r\ge2.60$, $a>.765$, $c<.30$ and $d<6.30$. Its proof uses only the basic moment and exchange inequalities and the two-label count above. For $k=8$ the opening table leaves $n=30,31$ and $a>.80$. We treat these two integers together, with
\eqblock{\begin{gathered}
 T_0=.145,\qquad G_0=.553,\qquad G_1=.285,\qquad x_0=1.54,\qquad x_1=5.69,\\
 H_0=.57,\qquad b_0=.065,\qquad\delta=.24.
\end{gathered}}
We retain the notation for counting with two head labels. Let $v=1/k,\ M=n-2,\ s=k-1,\ A=1+a,\ U=n-k-1,\ j=s/M,\ f=s/(M-1)$. From the $M$ tail weights choose $k-i$ uniformly and write $Z_i$ for their sum. Put\par
\eqblock{W=1+Z_1,\quad\mu=1-jA,\quad e=\mathbb E W_-,\quad V=\operatorname{Var} W,\quad g_1=\Pr(W>0),\quad g_a=\Pr(a+Z_1>0).}
Also put $h=A/(U-1),\ \lambda=s/(n-k),\ \rho=U/k,\ F=\Pr(Z_0>0)$ and $T=\mathbb E(Z_1-h)_+$.\par
\Needspace{4\baselineskip}\pdfbookmark[3]{A.4.1 Two preliminary bounds}{h71}\phantomsection\label{locA.4.1}\headfour{A.4.1\quad Two preliminary bounds}
The count and (a) of Section~A.3 give
\eqblock{\rho F+g_1+g_a<1+\lambda e/a,\qquad
 \mu+e-T\le\min\{(1+h)g_1,(a+h)g_a+(1-a)g_1\}.}
Apply (b) there with $B=.85$, $d_0=6.30$ and $J=2/(1+h)$. Both $R(B)^2>6.30-1-a^2$ and (b) hold, giving $\rho F\ge2T/(1+h)$.\par
Since $2/(1+h)\ge1/(a+h)$ and $2a+h-1>0$, substituting the lower bounds for $g_a$ and then $g_1$ in the counting inequality gives\par
\eqblock{e<\frac{1+h-2\mu}{2-\lambda(1+h)/a},\qquad
 g_1<\frac{(a+h)(1+\lambda e/a)-\mu-e}{2a+h-1}.
\qquad\text{(4.1)}}
Write $t=e/\mu,\ u=1-g_1$ and let $t_*$ denote the first upper bound in (4.1) divided by $\mu$. Here $2-\lambda(1+h)/a>0$ since $\lambda\le 1/2.60$, $h\le 2/(8\cdot 2.60-2)$ and $a\ge.80$. Bounding the intercept and slope of the second upper bound separately gives\par
\eqblock{t<t_*\le T_0,\qquad g_1<G_0-G_1t,\qquad
 C=j(1-f),\quad C(x_0+x_1t)>f+t.
\qquad\text{(4.2)}}
\Needspace{4\baselineskip}\pdfbookmark[3]{A.4.2 Controlling the minimum by the mean negative part}{h72}\phantomsection\label{locA.4.2}\headfour{A.4.2\quad Controlling the minimum by the mean negative part}
The centered tail weights $y_i=w_i+A/M$ sum to zero. Write $-D$ for their minimum. Conditional on including this minimum, the mean of $W$ is $\mu-(M-s)D/(M-1)$. Thus\par
\eqblock{e\ge j\left(\frac{M-s}{M-1}D-\mu\right),\quad
 \frac{jD}{\mu}\le (j+t_*)\frac{M-1}{M-s}<H_0.}
We also have $(1-j)\max_i y_i\le(1-j)(.30+A/M)<H_0\mu$. Thus the common choice $H=H_0\mu$ ensures $y_i\in[-H/j,H/(1-j)]$ for every tail label.\par
Apply (A$-$) of Section~3.2 to $W$ with radius $H$ and set $\Gamma=MH/(M-1)+V/(MH)$. This gives\par
\eqblock{V u\le \left(\Gamma-\frac{\mu}{M-1}\right)(\mu u+e)+\mu e+\mathbb E W_-^2.
\qquad\text{(4.3)}}
\Needspace{4\baselineskip}\pdfbookmark[3]{A.4.3 A quartic polynomial}{h73}\phantomsection\label{locA.4.3}\headfour{A.4.3\quad A quartic polynomial}
Put $z=V/\mu^2,\ x=\mathbb E W_-^2/\mu^2$. Cauchy--Schwarz and the positive-part second moment bound applied to $-W$ give\par
\eqblock{z\ge(1+t)^2/g_1-1+x,\qquad
 x\le \frac{t(t+f)}{C}\le X_0(t):=t(x_0+x_1t).}
The last step needs only the affine inequality in $t$ from (4.2) at $t=0,T_0$. Put $b=1/(MH_0)$. We have\par
\eqblock{b\le b_0,\qquad H_0(1-H_0)>\delta.}
Consequently\par
\eqblock{\frac{\Gamma}{\mu}-\frac1{M-1}
 =H_0-\frac{1-H_0}{M-1}+bz\le H_0+b(z-\delta)\le H_0+b_0(z-\delta).}
The last step uses $z\ge1/.553-1>\delta$. By (4.2), $u-b_0(u+t)>0$, so (4.3) requires\par
\eqblock{F_*=\left(\frac{(1+t)^2}{g_1}-1\right)(u-b_0(u+t))
 -X_0(t)(g_1+b_0(u+t))-(H_0-\delta b_0)(u+t)-t\le0.}
For fixed $t$, the function $F_*$ just defined is strictly increasing in $u$, since its derivative is at least $.935(1/.553-1)-.57>0$. Thus it suffices to substitute $g_1=G_0-G_1t$ and $u=1-g_1$. Then $g_1F_*$ is a polynomial of degree at most four, strictly positive on the entire interval $0\le t\le T_0$. This is a contradiction.\par
The $k_0=8$ test of \texttt{tail.py} verifies these signs on $2.70\le r\le3$, $0\le v\le1/8$ and $.80\le a\le1$. This leaves only $(29,8)$.\par
\Needspace{6\baselineskip}\pdfbookmark[2]{A.5 The case (29,8)}{h74}\phantomsection\label{locA.5}\headthree{A.5\quad The case $(n,k)=(29,8)$}
The notation in this section is local. A fourth moment estimate first reduces the auxiliary problem to $Q(13,5)$. We then return to the 29 weights with $\tau=.70$. The basic spectral bound yields $\beta>.3647$. Section~A.5.2 shows that $d\ge6.30$ implies $d<6.95,\ a>.85$. Sections~A.5.3--A.5.5 rule out $d\le6.30$, and Section~A.5.6 rules out larger values of $d$.\par
\Needspace{4\baselineskip}\pdfbookmark[3]{A.5.1 Disjoint averaging on the complement and a fourth moment bound}{h75}\phantomsection\label{locA.5.1}\headfour{A.5.1\quad Disjoint averaging on the complement and a fourth moment bound}
\Needspace{4.5\baselineskip}{\sffamily\bfseries\color{accent} Proposition.} We have $Q(21,8)>4/15=.70\cdot8/21$, where $Q(N,k)$ denotes the minimum proportion of nonnegative $k$-term sums among populations with nonnegative total weight.\par
We first prove a general estimate for disjoint averaging, reducing all finite counting to $13$ weights. The 23 rows below require only inclusion counts for five-element sets and integer addition. They use no floating-point arithmetic, linear programming or branching search. The accompanying script \texttt{check21.py} verifies each row using the Python standard library.\par
{\sffamily\bfseries\color{accent} Disjoint averaging and the fourth moment.}\par
Suppose $2k<N$. For nonconstant weights, first center them, then add $(N-1)\varepsilon$ to a specified maximum and subtract $\varepsilon$ from each other weight for sufficiently small positive $\varepsilon$. This breaks all zero sums without increasing the number of nonnegative sets. Write $F$ for the sum of a uniform $k$-set and scale so that\par
\eqblock{\mathbb E F_+=\mathbb E F_-=\lambda=\frac{k(N-k)}{N(N-1)}.}
Put $\mu=\Pr(F>0)$, $f=\mathbf{1}_{F>0}$ and $\rho=k/(N-k)$. Let $K$ average over all disjoint $k$-sets. This operator is self-adjoint and $KF=-\rho F$.\par
If $Q(N-k,k)\ge c$ and $0<c<\rho$, define\par
\eqblock{R=Kf-c(1-f).}
Whenever $F<0$, the complement has strictly positive total weight, so $Kf\ge c$. Thus $R\ge0$, and on $F<0$ we have $R\le1-c$. Moreover,\par
\eqblock{\mathbb E R=(1+c)\mu-c,\qquad
 -\mathbb E(FR)=(\rho-c)\lambda .}
H\"older's inequality gives\par
\eqblock{\boxed{(\rho-c)^4\lambda^4
 \le \mathbb E F_-^4\,(1-c)\big((1+c)\mu-c\big)^3.} \qquad\text{(8)}}
Indeed, $-\mathbb E(FR)\le \mathbb E F_-R$ and $\mathbb E[\mathbf{1}_{F<0}R^{4/3}]\le(1-c)^{1/3}\mathbb E R$.\par
{\sffamily\bfseries\color{accent} A general recursive bound.} Let $N>2k,\ k\ge2$ and retain\par
$\rho=k/(N-k),\ \lambda=k(N-k)/[N(N-1)]$. Introduce\par
\eqblock{ M=\frac{N-k}{N-k-1},\quad J=\frac{(k-1)(N-k-1)}{(N-2)(N-3)},\qquad
 A=\begin{cases}3J+(1-6J)/N,&6J\ge1,\\1-3J,&6J<1,\end{cases}}
\eqblock{ B=AM^2+\frac{(1+2AM)^2}{4(2-A)} .}
If $0<c<\rho$ and $Q(N-k,k)\ge c$, then\par
\eqblock{ \boxed{Q(N,k)\ \ge\
 \frac{c+\lambda\sqrt[3]{(\rho-c)^4/[(1-c)B]}}{1+c}.} \qquad\text{(9)}}
To prove this bound, keep the preceding scaling and put $x=\mathbb E F_+^2/\lambda,\ y=\mathbb E F_-^2/\lambda$. Applying (1) to $F,-F$ gives $x,y\le M$. Write $D=\sum w_i^2=x+y,\ D_4=\sum w_i^4$. Let $P_j$ denote the probability that any specified $j$ terms are all selected, taken to be zero when $j>k$. Expanding the fourth power according to the number of distinct indices and using $\sum w_i=0$ gives\par
\eqblock{ \begin{aligned}
 \mathbb E F^4
 &=3(P_2-2P_3+P_4)D^2+(P_1-7P_2+12P_3-6P_4)D_4\\
 &=\lambda[3JD^2+(1-6J)D_4]\le\lambda A D^2 .
 \end{aligned}}
The last step uses $D^2/N\le D_4\le D^2$. Since $J\le (N-2)/[4(N-3)]$ and $N\ge5$, we have $0<A<2$. Jensen's inequality with density $F_+/\lambda$ gives $\mathbb E F_+^4\ge\lambda x^3$. The key observation is $x(x-1)^2\ge0$, whence\par
\eqblock{ \begin{aligned}
 \mathbb E F_-^4/\lambda
 &\le A(x+M)^2-x^3\\
 &\le -(2-A)x^2+(1+2AM)x+AM^2\le B .
 \end{aligned}}
Substituting this upper bound, independent of $x$, into (8) and taking cube roots gives (9). For constant weights the conclusion follows directly since the probability is 1.\par
{\sffamily\bfseries\color{accent} Application to $(21,8)$.}\par
For 13 weights of total $T\ge0$, replace each $w_i$ by $T/5-w_i$. The new total is $8T/5$, and each five-term sum equals the original sum on the complementary eight terms. Thus the count for five-element sets below allows $c=387/1287=43/143$. At $N=21,k=8$ we have\par
$\rho=8/13,\ \lambda=26/105,\ J=14/57,\ A=5/7,\ M=13/12,\ B=1361/648$. Formula (9) gives\par
\eqblock{ Q(21,8)\ge
 \frac{43/143+\sqrt[3]{314928/3106707065}}{1+43/143}
 >\frac{26703}{100000}>\frac4{15}.}
For the first strict inequality it suffices to compare $314928/3106707065$ with $(333379/7150000)^3$. If the complement has strictly positive total, subtract its positive mean before applying the lower bound for nonnegative sums. This gives the same lower bound for the proportion of strictly positive eight-term sums in the original weights.\par
{\sffamily\bfseries\color{accent} The 23 integer sums.}\par
Let $a_1\ge\cdots\ge a_{13}$ and $\sum_i a_i\ge0$. Write $U(S)$ for the family of all five-element sets $T$ satisfying $t_i\le s_i$ in every position, with indices listed in increasing order. If $S$ has nonnegative sum, every member of $U(S)$ does as well.\par
Suppose for a contradiction that at most 386 five-element sets have nonnegative sum. Let $\mathcal P$ be the family already proved nonnegative, initially empty. The first column below gives $|\mathcal P|$. The second gives the set $S$ to be proved nonnegative in that row, with a dash in the last row when no such set is specified. The third column lists a sum of five-element sets. The digits $A,B,C,D$ denote $10,11,12,13$, respectively, and coefficients indicate multiplicities. Each row requires just two checks.\par
1. Every set $T$ occurring in the sum except the one specified in the second column satisfies $|\mathcal P\cup U(T)|\ge387$ and hence has strictly negative sum. This count examines only $\binom{13}{5}=1287$ five-element sets.\par
2. The third column contains 13 five-element sets with multiplicities. Let label $i$ occur $d_i$ times. For $1\le j\le13$ we have $\sum_{i\le j}d_i\ge5j$, with equality at $j=13$. Summation by parts gives\par
\eqblock{\sum_i d_i a_i
 =5\sum_i a_i+\sum_{j<13}\left(\sum_{i\le j}d_i-5j\right)(a_j-a_{j+1})\ge0.}
Thus the set in the second column must be nonnegative. Update $\mathcal P\leftarrow\mathcal P\cup U(S)$ and continue. In the final row every summand is strictly negative, whereas the second check gives a nonnegative total. This proves $Q(13,5)\ge387/1287>3/10$.\par
\par\noindent\makebox[\linewidth][c]{\small\renewcommand{\arraystretch}{1.23}\setlength{\tabcolsep}{5.5pt}\begin{adjustbox}{max width=.996\linewidth}\begin{tabular}{@{}lll@{}}\toprule
Count & New set & Sum of 13 terms\\\midrule
0 & 1568B & 2·348AC + 346AD + 2·247AD + 2·239CD + 6·1568B\\
125 & 1379B & 2·456BC + 4678D + 2·256AD + 8·1379B\\
149 & 1258D & 3·369AB + 3·3579C + 347BC + 248BC + 5·1258D\\
173 & 2367A & 5·159BD + 8·2367A\\
195 & 1367D & 4789B + 2·458AB + 3·257AC + 2·248BC + 5·1367D\\
209 & 126AC & 4689B + 2·358AB + 2·4578D + 3569D + 2·3479D + 5·126AC\\
222 & 1479B & 2·356AC + 3578D + 2·256AD + 2·238CD + 6·1479B\\
231 & 1468C & 367AB + 2·358AB + 2·238BD + 8·1468C\\
239 & 2347C & 2·4679B + 358AB + 3·169AD + 2·158BD + 5·2347C\\
245 & 2358B & 3·169AD + 167CD + 149CD + 8·2358B\\
253 & 125AD & 4589B + 3·3689B + 4678C + 3579C + 2·347AC + 5·125AD\\
259 & 136AC & 4589B + 357AB + 278AB + 3578D + 2·2579D + 2·2489D + 5·136AC\\
268 & 24579 & 2·18ABC + 2·238BD + 3·167CD + 6·24579\\
273 & 1289C & 4·357AB + 4568D + 2·3469D + 246BD + 167CD + 4·1289C\\
278 & 1369D & 2·357AB + 268AB + 4578C + 2·257AC + 2·248AC + 5·1369D\\
286 & 127AD & 3·3579B + 3678C + 2·3569C + 2·346BC + 5·127AD\\
292 & 134BD & 2·4689A + 268AB + 3578C + 4·2579C + 168AD + 4·134BD\\
299 & 1579B & 348AB + 3578C + 346AC + 3·246AD + 2·237CD + 5·1579B\\
306 & 2379A & 356AB + 2·4568C + 256BC + 167BD + 158BD + 149BD + 2·148CD + 4·2379A\\
314 & 138AC & 2·4569B + 3579B + 2579C + 2578D + 2479D + 2·246AD + 167BD + 4·138AC\\
325 & 156AC & 3578B + 2·3489B + 3·2469D + 2·237BD + 5·156AC\\
336 & 3468A & 2679B + 2589B + 2569C + 2·2479C + 2·157BD + 148BD + 2·13ACD + 3·3468A\\
359 & - & 3569B + 3479B + 247AB + 3468C + 2·2469C + 238AC + 168AC + 237BC + 1589D + 2·157AD + 148AD\\
\bottomrule\end{tabular}\end{adjustbox}}\par
\Needspace{4\baselineskip}\pdfbookmark[3]{A.5.2 Bounding the sum of squares first}{h76}\phantomsection\label{locA.5.2}\headfour{A.5.2\quad Bounding the sum of squares first}
Return to the notation for the original population. The spectral bound of Section~A.2.2 requires only that the maximum be 1 and that the complement bound hold. It does not require $B<r$. Take $r=21/8,\ v=1/8,\ \omega=.14036$. As in Section~A.2.2, $r\mathcal S$ is the norm bound from Section~3.4 with equality in its definition. Taking $S=.62218,\ b=.3647$, we verify directly that\par
\eqblock{S>r\mathcal S,\qquad T=\tau-(1+\omega)b>0,\qquad
 rT^2>S^2(1-b)(1-b/r).}
Thus (3) of Section~A.2.2 gives $\beta>b$. The script \texttt{proj29.py} checks these rational comparisons. We now use $b$ again for $(r-1)L$ as in Section~A.2.3.\par
\Needspace{4.5\baselineskip}{\sffamily\bfseries\color{accent} Proposition.} Use the notation of (2)--(4) for the original population. Suppose $n=29,\ k=8$ and a strict counterexample exists. Assume the failure probability in the star of the maximum satisfies $\beta\ge .36$. Normalize the maximum to 1. If $d\ge6.30$, then\par
\eqblock{g<.20,\qquad m<1.53,\qquad d<6.95,\qquad a>.85,}
where $a$ is the second largest weight. See \texttt{energy29.py} for the sign checks.\par
{\sffamily\bfseries\color{accent} Revisiting the two extremes.}\par
Under the initial scaling $\mathbb E F_+=pQ_0$, denote the maximum by $a_0$ and the minimum by $-B$. In the criterion preceding (2) for small extremes, replace $2/3$ by $.60$. The required inequalities are\par
\eqblock{p+qv\ell/.60<1,\qquad
 Q_0>.60\ell+(p+qv\ell/.60)(Q_0+r/(r-v)).}
If $B\ge.60,\ ra_0\le B$, retain the notation $g,u,t$ of (2). We have $g<1/r,\ t\le2/3$. Keeping the exact constants gives\par
\eqblock{\left(\frac{(1+t)^2}{g}-1\right)\left(u-\frac{u+t}{29}\right)
 -\frac{t(t+L)}{C_o}\left(g+\frac{u+t}{29}\right)
 -(1+vL)(u+t)-t\le0.}
The derivative of the left-hand side with respect to $u=1-g$ is at least $(28/29)(r-1)-1-vL>0$. At $g=1/r$ the left-hand side is strictly positive for $0\le t\le2/3$. Therefore $ra_0>\max(.60,B)$.\par
{\sffamily\bfseries\color{accent} Bounding the conditional mean of positive sums outside the star by 1.70.}\par
Return to the scaling with maximum 1 and the notation $X,Y,m,g,t$ of (4) for the original population. From now on $B$ is the absolute value of the minimum in this scaling, so $B<r$. Retain\par
\eqblock{e(g)=\frac{(m-r)g+\ell}{1-v/r},\quad S(g)=e(g)(e(g)+jQ_0)/C,\quad
 E(g)=\frac{mg+\ell+e(g)+(1-v/r)S(g)}{1-v}+J .}
Since $mg+\ell\ge\beta\ge.36$ and $\beta>rg$, we have $m\ge r(1-\ell/.36)>.5$. Moreover,\par
\eqblock{pQ_0+qmg\le\mathbb E F_+<pQ_0r/.60,\qquad mg<\ell(r/.60-1)=27/28.}
Thus $g_0=C_o-\ell L/m\le g<\min(p,1/m)$. Also $m\le8$.\par
To simplify notation, observe that if $m^2\le t\le A'd+b'$, $Gd\le E(g)+gt$ and $G-gA'>0,\ A'>0$, then\par
\eqblock{\Phi(g;A',b')=(G-gA')m^2-Gb'-A'E(g)\le0,
 \qquad
 \mathcal V(g;A',b',d)=(G-gA')d-gb'-E(g)\le0 .}
With the other quantities fixed, both left-hand sides are concave in $g$. First take $A'=A=(q+vpm)L,\ b'=bm=(r-1)Lm$, as allowed by (4) and $G-pL>0$. The function $\Phi$ is strictly positive for $1.70\le m\le4$ at both $g_0,p$, and for $4\le m\le8$ at both $g_0,1/m$. Thus $m<1.70$.\par
{\sffamily\bfseries\color{accent} A shifted exchange for sums in the star.}\par
Put $s=(k-1)/(n-1)$ and $h=(1-s)(1+v\ell)$. For $X$ containing the maximum, exchange among the remaining $k-1$ terms. Adding $v\ell$ centers the outside weights. Since $h\ge s(r-v\ell)$, we may use $h$ as the parameter in (A). Write\par
\eqblock{\nu=jQ_0[d-(1+r)\ell],\quad D=(L/\ell)h-vLQ_0,\qquad e_X=\mathbb E X_- .}
Here $\nu$ is the variance of $X$ and the shift is $Q_0$. Substituting $\mathbb E X_+^2=\nu+Q_0^2-\mathbb E X_-^2$ and $\mathbb E X_+=Q_0+e_X$ into (A) gives\par
\eqblock{\nu\left[\beta-\frac{v\ell}{h}(Q_0\beta+e_X)\right]
 -D(Q_0\beta+e_X)-Q_0e_X-\mathbb E X_-^2\le0 .}
From now on assume $d\ge6.30$. Suppose for a contradiction that $g\ge g_H=.20$. Then $m\ge r-\ell/g_H>1.19$ and $0\le e_X\le e(g_H)$. Since $d\ge6.30$, the coefficient of $\beta$ in the preceding inequality, namely $\nu(1-v\ell Q_0/h)-DQ_0$, is positive and the coefficient of $e_X$ is negative. Substituting $rg_H,e(g_H),S(g_H)$ for $\beta,e_X,\mathbb E X_-^2$, respectively, must therefore leave the left-hand side nonpositive. After substitution, however, the coefficient of $\nu$ is positive, and the left-hand side is strictly positive on each of the following two intervals even when $d$ is replaced by its indicated lower bound.\par
\par\noindent\makebox[\linewidth][c]{\small\renewcommand{\arraystretch}{1.23}\setlength{\tabcolsep}{5.5pt}\begin{adjustbox}{max width=.996\linewidth}\begin{tabular}{@{}ll@{}}\toprule
Range of $m$ & Lower bound on $d$\\\midrule
$[1.19,1.48]$ & $6.30$\\
$[1.48,1.70]$ & $m(m-b)/A$\\
\bottomrule\end{tabular}\end{adjustbox}}\par
The second row follows from $m^2\le Ad+bm$. Thus $g<.20$.\par
{\sffamily\bfseries\color{accent} Two final applications of concavity.}\par
Write $g_L=.36/r,\ \widehat g=\max(g,g_L)$. Since $\beta\ge r\widehat g$,\par
\eqblock{(1-v/r)e_X\le mg+\ell-\beta\le (m-r)\widehat g+\ell .}
Thus replacing the argument by $\widehat g$ in place of $g$ preserves $Gd\le E(\widehat g)+\widehat g t$. By concavity we need only check the two endpoints $g_L,g_H$. With $A'=A,\ b'=bm$, we have at both endpoints\par
\eqblock{\Phi>0\quad(1.53\le m\le1.70),\qquad
 \mathcal V(\,\cdot\,;A,bm,6.95)>0\quad(.50\le m\le1.53).}
Hence $m<1.53$ and $d<6.95$.\par
Finally suppose for a contradiction that $a\le.85$. Conditional on also containing the minimum, the mean sum in the star is $(1-B)rL$. Therefore\par
\eqblock{s rL(B-1)\le e_X\le e(g_L),\qquad
 \ell(B-v\ell)\le\ell[1+e(g_L)/(srL)-v\ell]<H=(1-\ell)(.85+v\ell).}
Applying (A) to the sum outside the star $Y$ with parameter $H$ gives $t\le A'd+b'$, where\par
\eqblock{A'=G[1+(m+\ell)v\ell/H],\qquad
 b'=(m+\ell)[(L/\ell)H+vL\ell]-\ell m-A'(1+r)\ell .}
We have verified $G-g_H A'>0$ and at both endpoints $g_L,g_H$ we have\par
\eqblock{\Phi(\,\cdot\,;A',b')>0\quad(1.38\le m\le1.53),\qquad
 \mathcal V(\,\cdot\,;A',b',6.30)>0\quad(.50\le m\le1.38).}
This contradicts $d\ge6.30$ and proves $a>.85$.\par
\Needspace{4\baselineskip}\pdfbookmark[3]{A.5.3 Spectral projection for a small second largest weight}{h77}\phantomsection\label{locA.5.3}\headfour{A.5.3\quad Spectral projection for a small second largest weight}
Keep the notation of Section~A.2. Write $R=(1+r)\ell,\ \lambda=1-v/r,\ w=m+\ell,\ e=\mathbb E X_-,\ \nu=G(d-R)$. In this subsection take $b=.3647$ and let $S=.62218$ be an upper bound on the operator norm multiplied by $r$. By (B) and (1),\par
\eqblock{\beta+\lambda e\le mg+\ell,\qquad
 \nu\le U(e,g)+gt,\qquad
 U(e,g)=\frac{mg+\ell+e+\lambda e(e+jQ_0)/C}{1-v}-\ell^2.}
Only in this formula does $C=(1-v)G$ denote the coefficient in the negative-part second moment bound. Below, $A,C$ are used for the linear bound $t\le A\nu+C$.\par
If the second largest weight is at most $.205$, then $m\le 8\cdot.205=1.64$. We need only the auxiliary proportion and the basic moment estimates, with no global upper bound on $d$.\par
Put\par
\eqblock{\omega=.14036,\quad S=.62218,\quad b=.3647,\quad
 \alpha=1.043,\quad \theta=1.35,\quad \xi=.56,\quad h=.172.}
As before we verify that $S$ is at least the operator norm on the mean-zero subspace multiplied by $r$. The basic spectral estimate gives $\beta>b$. We also have $G>\alpha^2 jQ_0,\ h>(1-\ell)(.205+v\ell)$.\par
{\sffamily\bfseries\color{accent} A tangent plane in two variables.}\par
Retain $\beta$ in the conditional variance bound for the minimum. Put\par
\eqblock{P_0=\frac{1-s/[(1-\ell)\tau]}{1-s},\qquad
 \Phi(B,\beta)=1+B^2+\frac{P_0\beta}{V(1-P_0\beta)}(1-j+jB)^2 .}
By Section~A.2.4, $\beta_{10}>P_0\beta$. Apply the one-sided Chebyshev inequality to $X_{10}$. Its mean is $1-j+jB$ and its variance is at most $V(d-1-B^2)$, so $d>\Phi(B,\beta)$. The function $\Phi$ is jointly convex, as seen by writing it as\par
\eqblock{1+B^2-\frac{(1-j+jB)^2}{V}+
 \frac{(1-j+jB)^2}{V(1-P_0\beta)}.}
Together the first three terms form a convex quadratic since $V>j^2$. The last term is the square of an affine function divided by a positive affine function and is also convex. Here $0<P_0<1$. At $(B,\beta)=(.85,.40)$ take the tangent plane $K_0+K_1 B+K_2\beta$, where $K_1,K_2$ are the two partial derivatives and $K_0$ is determined by the function value at that point. Write $D=K_0+K_2\beta$. Then\par
\eqblock{d>K_1 B+D,\qquad D-R+K_1v\ell\ge K_0+K_2 b-R+K_1v\ell>0 .}
We may thus take $H=\max\{h,\ell[(d-D)/K_1-v\ell]\}$. As in Section~A.2.5, the first choice of coefficients in $t\le A\nu+C$ is $A=1+wv\ell/h,\ C=w(hL/\ell+vL\ell)-\ell m$. In the second case, using $\nu/H=K_1G/\ell+G(D-R+K_1v\ell)/H$ gives\par
\eqblock{A_1=1+\frac{wL}{K_1G},\qquad
 C_1=w\left[\frac L{K_1}(R-D)
 +v\ell\left(\frac{K_1G}{\ell}+\frac{G(D-R+K_1v\ell)}h\right)\right]-\ell m .}
{\sffamily\bfseries\color{accent} Checking two endpoints at fixed failure probability.}\par
Write $g'=\beta/r$. A strict counterexample satisfies\par
\eqblock{m_b:=r(1-\ell/b)<m\le1.64,\qquad b<\beta\le\frac{r\ell}{r-m},\qquad
 0\le e\le e_*(\beta):=\frac{\ell-(r-m)g'}{\lambda}.}
Fix $\beta,m$ and relax $g$ to $g'$ without increasing $\beta$. Since $1-g'A>0$, we obtain\par
\eqblock{\nu\le N(e):=\frac{U(e,g')+g'C}{1-g'A},\qquad
 0\le J(e):=A N(e)+C-m^2 .}
Put $f=\mathbf{1}_{X<0},\ h_Y=\mathbf{1}_{Y>0}$. By replacement in the star and counting in the complement,\par
$\langle f,\mathcal U(\mathcal P+\omega I)h_Y\rangle\ge \beta\tau/r$. Center the indicators and project them onto the unit vectors $(X-Q_0)/\sqrt{jQ_0(d-R)}$ and $(Y+\ell)/\sqrt{\nu}$, respectively. If $\nu=0$, then $Y=-\ell$ contradicts $g>0$. The projection coefficients are $-a_X,a_Y$, where\par
\eqblock{a_X=\frac{\beta Q_0+e}{\sqrt{jQ_0(d-R)}},\qquad
 a_Y=\frac{wg}{\sqrt\nu}.}
\Needspace{30\baselineskip}The disjointness operator acts by a scalar on the degree-one subspace. Moreover,\par
$\mathcal U(Y+\ell)=(1-v/r)(X-Q_0)$,\par
$\mathcal U^*(X-Q_0)=(1-v)(Y+\ell)$. Thus there are no cross terms between the two distinguished directions and the respective orthogonal remainders. The operator norm bound gives\par
\eqblock{\tau\beta\le (1+\omega)r\beta g+
 S\left[a_Xa_Y+\sqrt{(\beta(1-\beta)-a_X^2)(g(1-g)-a_Y^2)}\right].}
Use the parameters of this subsection. Applying the weighted arithmetic--geometric mean inequality to the square root bounds the bracket by\par
\eqblock{\frac{1}{2\theta}
 \left[\theta^2\beta(1-\beta)+g(1-g)-(\theta a_X-a_Y)^2\right].}
Since $G\ge \alpha^2 jQ_0$, expanding $(\theta a_X-a_Y-\xi\sqrt\nu)^2\ge0$ gives\par
\eqblock{(\theta a_X-a_Y)^2
 \ge 2\xi\left[\theta\alpha(\beta Q_0+e)-wg\right]-\xi^2\nu .}
The terms in the upper bound that depend on $g$ are increasing on $0\le g\le g'=\beta/r<1/2$. Substituting $g'$ into these terms and then using $N(e)$ in place of $\nu$ gives\par
\eqblock{\begin{aligned}
 0\le I(e)={}&(1+\omega)\beta^2-\tau\beta\\
 &+\frac{S}{2\theta}\left[\theta^2\beta(1-\beta)+g'(1-g')
 -2\xi\big(\theta\alpha(\beta Q_0+e)-wg'\big)+\xi^2 N(e)\right].
 \end{aligned}}
Since $\beta,m$ are fixed, the functions $N,J,I$ are convex quadratics in $e$.\par
At both endpoints $e=0,e_*(\beta)$ and for both choices of $A,C$ we check\par
\eqblock{\begin{array}{ll}
 J(e)<0,&1.05\le m\le1.64,\\
 I(e)+(.12m+.008)J(e)<0,&m_b\le m\le1.05 .
 \end{array}}
Convexity now gives a contradiction. The accompanying script \texttt{proj29.py} sets $\beta=b+[r\ell/(r-m)-b]y,\ 0\le y\le1$ and verifies the signs on both full intervals for $m$ above. After clearing denominators the bidegrees are at most $(7,3)$.\par
\Needspace{4\baselineskip}\pdfbookmark[3]{A.5.4 Joint counting when the sum of squares is at most 6.30}{h78}\phantomsection\label{locA.5.4}\headfour{A.5.4\quad Joint counting when the sum of squares is at most 6.30}
Retain the notation and criteria of the reduction using head labels. Take $n=29,k=8,d_0=6.30,b_0=.36$. If $d\le d_0,\ \beta\ge b_0$, then a strict counterexample must satisfy\par
\eqblock{a<.205\qquad\text{or}\qquad a>.75,\quad c<.30.}
Apply the two-label tests of Section~A.3 with the following parameters, checked in \texttt{heads29.py}.\par
If the $B'$ column is blank, use the original criterion with $w$. If $B'$ is given, use the criterion based on $e\ge e_0(B')>0$ and $\delta_{1a}\le1-g_1$.\par
\par\noindent\makebox[\linewidth][c]{\small\renewcommand{\arraystretch}{1.23}\setlength{\tabcolsep}{5.5pt}\begin{adjustbox}{max width=.996\linewidth}\begin{tabular}{@{}llllll@{}}\toprule
$a$ & Condition & $B'$ & $B$ & $J$ & $w$\\\midrule
$[.205,.35]$ & $\sigma\le R(.53)$ &  & $.53$ & $1.91$ & $.32$\\
$[.205,.35]$ & $R(.53)<\sigma\le R(.68)$ & $.53$ & $.68$ & $1.81$ & \\
$[.205,.35]$ & $\sigma>R(.68)$ & $.68$ & $.93$ & $1.66$ & \\
$[.35,.75]$ & $\sigma\le R(.81)$ &  & $.81$ & $[1.85+.15(a-.35)/.40]/(1+b)$ & $0$\\
$[.35,.75]$ & $\sigma>R(.81)$ & $.81$ & $.93$ & $1.68$ & \\
\bottomrule\end{tabular}\end{adjustbox}}\par
The table excludes $.205\le a\le.75$. For $a>.75$ Lemma~\ref{newAthree} gives $c<.30$, as claimed.\par
\Needspace{46\baselineskip}\pdfbookmark[3]{A.5.5 The tail bound when the sum of squares is at most 6.30}{h79}\phantomsection\label{locA.5.5}\headfour{A.5.5\quad The tail bound when the sum of squares is at most 6.30}
Let $n=29,\ k=8$. Suppose the three largest centered weights are $1,a,c'$ and $a\ge.72,\ c'\le c=.30,\ d\le6.30$. We rule out a strict counterexample. Use the notation for two large weights, with $M=27,\ s=7,\ U=20,\ j=7/27,\ f=7/26,\ C=j(1-f),\ A=1+a,\ \mu=1-jA,\ \lambda=1/3$. Draw $s$ tail terms to obtain their sum $Z_1$. Write $W=1+Z_1,\ g_1=\Pr(W>0),\ g_a=\Pr(a+Z_1>0)$ and $e=\mathbb E W_-,\ t=e/\mu,\ x=\mathbb E W_-^2/\mu^2$. Let $Y$ denote the sum of a sample of $k$ tail terms and put $F=\Pr(Y>0)$.\par
Apply the previous count with two head labels and the exchange upper bound, taking the tail upper bound $.832$ in the first exchange. This gives\par
\eqblock{(U/k)F+g_1+g_a<1+\lambda e/a,\qquad
 \mathbb E Y_+\le(19+A)F/16 .}
Taking $h=A/19$, we obtain as before\par
\eqblock{t<\frac{1+h-2\mu}{\mu(2-\lambda(1+h)/a)}<.1812,\qquad
 g_1<\frac{a+h-\mu}{2a+h-1}
 -\frac{\mu[1-\lambda(a+h)/a]}{2a+h-1}t\le .5644-.275t.}
The conditional mean given inclusion of the smallest tail weight gives\par
\eqblock{-\min w_i\le(\mu+e/j)(M-1)/U+A/M < B=1.30.}
For the exchange on the centered tail use $H=.576\mu$, since $(j+t)(M-1)/U<.576$ and $(1-j)(c+A/M)<.576\mu$. Put $u=1-g_1,\ b=1/(.576M),\ h_0=(.576M-1)/(M-1)$. By the exchange inequality (4.3) of Section~A.4 and the positive-part second moment bound,\par
\eqblock{T:=\mathbb E W_+^2\le
 T_*(x):=\mu^2\left(\frac{h_0(u+t)+t+x}{u-b(u+t)}+1-x\right),
 \qquad x\le x_*:=t(t+f)/C.}
{\sffamily\bfseries\color{accent} Weighting by the added coordinate.}\par
Let $\mathcal S$ be the chosen tail $s$-set and put $G=\mathbf{1}_{W>0}$ and $P=\mu(1+t)=\mathbb E W_+$. If $w_i\le w_j$, pairing sets containing exactly one of these two labels shows that $\mathbb E[G\mathbf{1}_{i\in\mathcal S}]\le \mathbb E[G\mathbf{1}_{j\in\mathcal S}]$. Thus $\mathbb E[G\mathbf{1}_{i\notin\mathcal S}]$ and $(c-w_i)^2$ are similarly ordered. Chebyshev's sum inequality over the tail labels gives\par
\eqblock{\mathbb E G\sum_{i\notin\mathcal S}(c-w_i)^2
 \ge (1-j)g_1\sum_i(c-w_i)^2.}
Expanding both sides and using $\sum_i w_i=-A$ and $\mathbb E[G Z_1]=P-g_1$ gives\par
\eqblock{\mathbb E G\sum_{i\notin\mathcal S} w_i^2
 \ge (1-j)g_1\sum_i w_i^2-2c(jAg_1+P-g_1).}
All sums here run over the tail. The exact sampling variance also gives\par
\eqblock{\sum_i w_i^2=\frac{T+\mu^2(x-1)}{s(M-s)/(M(M-1))}+\frac{A^2}{M}.}
For each unselected label, $G(B+w_i)(Z_1+w_i)\le(B+c)(Z_1+w_i)_+$. Sum and take expectations. The bound above and the marginal law obtained by adding a uniformly chosen label give\par
\eqblock{\begin{aligned}
 \mathcal L(T,x)={}&[B(U-1)-A-2c](P-g_1)-T+2P-g_1-A(B+2cj)g_1\\
 &+\frac{26}{7}g_1[T+\mu^2(x-1)]+(1-j)A^2g_1/M\\
 \le{}& U(B+c)\,\mathbb E Y_+.
 \end{aligned}}
If $\mathcal L<0$, the next inequality follows from $F\ge0$. If $\mathcal L\ge0$, substitute the earlier upper bound on $\mathbb E Y_+$. Thus $(U/k)F\ge .047\mathcal L(T,x)$, since $.047\, k(B+c)(21/16)<1$.\par
On the other hand, for $0<W\le1-a$ we have $(W-1)^2\ge a^2$, so $g_a\ge g_1-(T-2P+g_1)/a^2$. A counterexample therefore requires\par
\eqblock{2g_1-\frac{T-2P+g_1}{a^2}+.047\mathcal L(T,x)-1-\lambda\mu t/a<0.
\qquad\text{(*)}}
The left-hand side is strictly decreasing in $T$. After substituting $T_*(x)$ it is also decreasing in $x$. Indeed, the coefficient of $T$ is at most $-1+.047(26/7-1)<-.87$, and $T_*'(x)=\mu^2[g_1+b(u+t)]/[u-b(u+t)]\ge\mu^2 g_1$, which suffices to offset $.047(26/7)\mu^2g_1$. We may therefore substitute $x=x_*,\ T=T_*(x_*)$.\par
Finally set $g_1=(.5644-.275t)y$. On $a\in[.72,1],\,t\in[0,.1812],\,y\in[0,1]$ the left-hand side of (*) after clearing denominators is a strictly positive polynomial of multidegree $(4,3,2)$. The script \texttt{tail29.py} uses the shared sign routine to check this entire box and all preceding rational inequalities.\par
\Needspace{51\baselineskip}\pdfbookmark[3]{A.5.6 The final step for a sum of squares greater than 6.30}{h80}\phantomsection\label{locA.5.6}\headfour{A.5.6\quad The final step for a sum of squares greater than 6.30}
By Section~A.5.2 it remains to consider $6.30\le d\le7$, $a\ge.80$. Lemma~\ref{newAthree} again gives $c<.30$.\par
Use the notation for two head labels. Put $A=1+a,\ M=27,\ s=7,\ U=20,\ h=A/19,\ \mu=1-7A/27$. Write $W_1=1+Z_1$, $e=\mathbb E(W_1)_-$, $g_1=\Pr(W_1>0)$ and $\lambda=1/3$. Take the tail upper bound $B=.90$ and set\par
\eqblock{W=19B+A,\quad L=B+W/8,\quad E=d-1-a^2+BA,\quad
 u=\frac{W-8A+E/L}{26},\quad z=\frac{WE}{26L}.}
We have verified $(W/8)^2>d-1-a^2$, so $-W/8$ is a lower bound on the tail weights. In (b) of Section~A.3 we may use the actual sum of squares $d$. Put $D=2.4$. Then\par
\eqblock{t_0=\frac u2+\frac D4+\frac{u^2+4z}{4D}
 \ge \frac{u+\sqrt{u^2+4z}}2}
follows directly from the nonnegativity of a square. Take\par
\eqblock{J=\min\{2/(1+h),\,19/(8t_0)\}.}
Since $z>0$, we have $t_0>0$. Both candidates exceed $1/(a+h)$. Thus (b) and the nonnegativity of both candidate coefficients for $D$ in the two-label criterion, namely $1-(1-a)J,2-(1+h)J$, imply\par
$\rho F+g_1+g_a\ge J(\mu+e)$. Applying (a) only to $g_a$ and combining it with $\rho F\ge JT$ while retaining $g_1$ also gives an upper bound. A strict counterexample therefore requires\par
\eqblock{0\le e<e_J=\frac{1-J\mu}{J-\lambda/a},\qquad
 g_1<G(e)=\frac{(a+h)(1+\lambda e/a)-\mu-e}{2a+h-1}.}
Here $J-\lambda/a>0$, and $e_J\le0$ already gives a contradiction.\par
Center the tail and apply the exchange inequality (A) to $W_1$. Put\par
\eqblock{H=\frac{20}{27}(B+A/27),\quad
 V=\frac{140}{27\cdot26}(d-1-a^2-A^2/27),\qquad
 \gamma=\frac{27H}{26}+\frac{V}{27H}-\frac{\mu}{26}.}
The parameter $H$ also controls the negative extreme since $27H/7>W/8-A/27$. Rearranging as in Section~A.4 gives\par
$(V-\gamma\mu)(1-g_1)\le(\gamma+\mu)e+\mathbb E(W_1)_-^2$.\par
We have verified $V-\gamma\mu>0$. By (1) and $g_1<G(e)$ we must have\par
\eqblock{(V-\gamma\mu)(1-G(e))-(\gamma+\mu)e
 -\frac{e(e+7\mu/26)}{(7/27)(19/26)}<0.}
This is a concave quadratic in $e$. The script \texttt{large29.py} checks that the left-hand side is strictly positive at $e=0$ and, for each candidate for $J$, at the corresponding $e=e_J$ throughout $.80\le a\le1,\ 6.30\le d\le7$. This contradiction completes the proof for $(29,8)$.\par
\Needspace{19\baselineskip}\pdfbookmark[2]{A.6 Conclusion}{h81}\phantomsection\label{locA.6}\headthree{A.6\quad Conclusion}
Sections~A.1--A.4 and the integer boundary cases cover all of $5n\ge18k$ except $(29,8)$. Section~A.5 settles this last case. Thus for every positive integer $k$,\par
\eqblock{\boxed{\quad n\ge\lceil18k/5\rceil\quad\Longrightarrow\quad Q(n,k)=k/n.\quad}}
{\sffamily\bfseries\color{accent} Finite verification.} Sections~A.1--A.4 use \texttt{aux.py}, \texttt{main.py}, \texttt{heads.py} and \texttt{tail.py}, respectively, to check the rational expressions. Section~A.5 uses \texttt{check21.py}, \texttt{energy29.py}, \texttt{proj29.py}, \texttt{heads29.py}, \texttt{tail29.py} and \texttt{large29.py}. The first checks only the listed counts of five-element sets, prefix comparisons and fourth moment constants. The remaining five check the sum of squares, projections, two marked labels, tail bounds and the branch with a larger sum of squares, in that order. For three marked labels only \texttt{high.py} is needed.\par
\clearpage\def\where{Appendix B\quad Complement bounds and truncation}\phantomsection\label{appB}
\Needspace{6\baselineskip}\pdfbookmark[1]{Appendix B. Estimates between 39/11 and 18/5}{h82}\headtwo{Appendix B\quad Estimates between $39/11$ and $18/5$}
\Needspace{4.5\baselineskip}{\sffamily\bfseries\color{accent} Proposition B.} If $11n\ge39k$, then $Q(n,k)=k/n$.\par
\Needspace{6\baselineskip}\pdfbookmark[2]{B.1  Integer parameters and outline}{h83}\phantomsection\label{locB.1}\headthree{B.1\quad Integer parameters and outline}
Take a strict zero-sum counterexample of least $k$ for Proposition~B. By \paperref{appA}{Appendix~A}, $39/11\le n/k<18/5$. Minimality again gives $Q(n-3,k-1)\ge(k-1)/(n-3)$ whenever $k\ge2$. For $k<16$ the only pairs are
\eqblock{(25,7),\quad(32,9),\quad(39,11),\quad(43,12),\quad(50,14).}
The first follows from \paperref{smallcases}{Section~2.5} and the last by grouping into pairs. For $k\ge16$ we use $28/11\le(n-k)/k\le13/5$, $0<1/k\le1/16$, retaining integrality for the complement bounds. As before, write $1,a,c$ for the three largest entries after normalization and $d$ for the sum of squares.\par
\headfour{Which complement bound to use}
For example, a failed star set at $(32,9)$ leaves $23$ labels. To bound $Q(23,9)$ we must in turn handle $14$ labels. Negating their centered weights and taking complements converts the nine-sum question to a five-sum question. Thus the count at $(14,5)$ in \paperref{locB.2.3}{B.2.3} supplies the input to \paperref{locB.2.4}{B.2.4}, and $Q(23,9)\ge .704\cdot9/23$ supplies row~III of \paperref{locB.3}{B.3}.\par
\par\noindent\makebox[\linewidth][c]{\small\renewcommand{\arraystretch}{1.17}\setlength{\tabcolsep}{6pt}\begin{adjustbox}{max width=.996\linewidth}\begin{tabular}{@{}llll@{}}\toprule
Original pair or range & Complement & Source of the bound & Row in B.3\\\midrule
$k\ge16$ & $(n-k,k)$ & \paperref{locB.2.2}{B.2.2}, row 3 & I\\
$(43,12)$ & $(31,12)$ & \paperref{locB.2.2}{B.2.2}, rows 1 and 2 & II\\
$(32,9)$ & $(23,9)$ & \paperref{locB.2.3}{B.2.3} and \paperref{locB.2.4}{B.2.4} & III\\
$(39,11)$ & $(28,11)$ & \paperref{locB.2.5}{B.2.5}, starting with $(17,6)$ & IV\\
\bottomrule\end{tabular}\end{adjustbox}}\par
In every row Section~B.3 bounds $\beta,d$ and proves $a>.23$. Section~B.4 then gives $a>.72$ and $c<.30$, the range excluded by Lemma~\ref{newBtail}.\par
\Needspace{4\baselineskip}\pdfbookmark[3]{Notation and basic inequalities}{h84}\headfour{Notation and basic inequalities}
For a population of size $N$ we write\par
\eqblock{\begin{gathered}
r=(N-k)/k,\quad v=1/k,\quad p=1/(1+r),\quad q=1-p,\quad
\ell=1/(1+r-v),\quad L=1/(1+r-2v),\\
Q_0=r\ell,\quad s=(1-v)\ell,\quad j=(1-v)L,\quad
G=(r-v)\ell L,\quad C=(1-v)G,\quad C_o=(r-2v)\ell L,\\
R_0=(1+r)\ell,\quad J=GR_0-\ell^2 .
\end{gathered}}
Throughout this appendix we use \paperref{s3:ikt}{(1)}, \paperref{s3:A}{(A)} and \paperref{s3:Aneg}{(A$-$)} of Section~3.2. For a translated sum from a population of size $M$ with sample size $b$, inequality (1) requires $2\le b\le M/2$. The radius in the exchange inequality (A) must satisfy $u\ge\max_i\{(1-b/M)z_i,-bz_i/M\}$ and $u>0$, where $z_i$ are the centered entries.\par
\Needspace{6\baselineskip}\pdfbookmark[2]{B.2  Complements of failing sets}{h85}\phantomsection\label{locB.2}\headthree{B.2\quad Complements of failing sets}
\Needspace{4\baselineskip}\pdfbookmark[3]{B.2.1  General formulas for auxiliary populations}{h86}\phantomsection\label{locB.2.1}\headfour{B.2.1\quad General formulas for auxiliary populations}
Use the notation and general inequalities of \paperref{locA.1}{Section~A.1}. Suppose that a strict zero-sum population contradicts $Q(N,k)\ge\tau p$, with $r=(N-k)/k$, $\mu=\tau p$. Write $c/r$ for a lower bound on the proportion of positive sums in every failing star set's complement. Such bounds follow by subtracting its positive mean. In the first normalization $\mathbb E F_+=pQ_0$, use $a,-B,x,y,D=x+y$ of that section. As there, the bound $y\le Y(a)$ uses only (1), (B) and the following counting inequalities
\eqblock{\beta>1-\tau+rg,\qquad g\ge c\beta/r,\qquad g\le1-\beta,\quad
 g<\mu,\quad \beta>\beta_0=\frac{1-\tau}{1-c},\quad g>g_0=c\beta_0/r.}
Once $ra>\max(B,M_0)$, rescale the maximum to $1$ and use the same bounds as in Section~A.1,
\eqblock{mg<H_0=\ell(r/M_0-1),\qquad 0\le e\le e(g),\qquad
 H(g,A)=(G-gA)m^2-Gb_*m-AE(g)\le0.}
The left side of the last inequality is concave in $g$.\par
\Needspace{7\baselineskip}\phantomsection\label{newBsecond}{\sffamily\bfseries\color{accent} Conditional estimate for the second largest entry.}
This estimate also applies in \paperref{locI.2}{Section~I.2}, independently of the preceding comparison of the extreme entries. Assume a zero-sum population with maximum $1$, second largest entry $b\ge b_0>0$ and $2\le k-1<(N-2)/2$. For the sum $X$ in the star of the maximum suppose
$\beta=\Pr(X<0)\ge\beta_*$ and $e=\mathbb E X_-\le e_*$. Then\par
\eqblock{\beta_*\le(1-s)(1-u_0)+\frac{s e_*}{(1-s)b_0},\qquad
u_0=\frac{f(r-2v)L[(1-2j)(1-s)+e_*]}{(1-f)(1-2j)(1-s)+e_*},\quad f=\frac{1-v}{1+r-3v}.}
Indeed, split $X$ according to the presence or absence of the label of weight $b$, with conditional sums $W,U$ and respective probabilities $s,1-s$. The replacement in \paperref{locA.1}{Section~A.1} gives $(1-s)b\Pr(W<0)\le e$. Also $\mathbb E U=1-j(1+b)\ge1-2j>0$ and $\mathbb E U_-\le e_* /(1-s)$. By (1) for $k-1$ draws from $N-2$ labels and Cauchy--Schwarz, $\Pr(U>0)\ge u_0$. Combining the two classes gives the displayed estimate.\par
To prove $(1-\ell)(b+v\ell)<u$, take $b_0=u/(1-\ell)-v\ell>0$ and show that the displayed inequality fails. A negative $e_*$ excludes a row directly. Otherwise $2j<1$ and $s,f<1$ make the denominator in $u_0$ positive, so it can be cleared in the double-star tests. If $b>0$ we may also set $b_0=b$ and solve the inequality for $b$ whenever $\beta_*-(1-s)(1-u_0)>0$.\par
\Needspace{4\baselineskip}\pdfbookmark[3]{B.2.2  Three families of auxiliary populations}{h87}\phantomsection\label{locB.2.2}\headfour{B.2.2\quad Three families of auxiliary populations}
We prove $Q(N,k)\ge\tau k/N$ in each of the following three rows. All terminating decimals are exact rationals.\par
\par\noindent\makebox[\linewidth][c]{\small\renewcommand{\arraystretch}{1.23}\setlength{\tabcolsep}{5.5pt}\begin{adjustbox}{max width=.996\linewidth}\begin{tabular}{@{}lllllllll@{}}\toprule
Range & $\tau$ & $c_0$ & $W$ & $M_0$ & $T$ & $U$ & $m_0$ & $m_1$\\\midrule
$(N,k)=(19,7)$ & .704 & $6/11$ & .85 & .88 & .83 & $1-.7v$ & .87 & 1.65\\
$(N,k)=(31,12)$ & .706 & .704 & .78 & .84 & .90 & $1-.7v$ & .76 & 1.54\\
$k\ge16,\ 28/11\le N/k\le13/5$ & .702 & .704 & .783 & .783 & .91 & $1-v$ & .65 & 1.54\\
\bottomrule\end{tabular}\end{adjustbox}}\par
{\sffamily\bfseries\color{accent} 1. Improving the complement bound.}\par
In the complement of a failing set in the star as in \paperref{locA.1}{Section A.1}, put $h=N-2k$, so the population size is $k+h$. The proportion of positive $k$-sums is at least $Q(k+h,h)$. Indeed, apply this bound to $h$-sums after negating and centering the entries, then take complements. We may therefore set\par
\eqblock{c=c_0(r-1),\quad \beta_0=(1-\tau)/(1-c),\quad g_0=c\beta_0/r.}
In the first row (1) gives $c_0=(1-v)/(r-v)=6/11$. In row 2 the inner pair is $(19,7)$, exactly row 1. In the third row we have $(k+h)/h\in[8/3,17/6]$ and $h\ge9$. For $h=9,10$ we have $k\ge16,17$, respectively, so $(k+h)/h$ is at least $25/9,27/10$, respectively. For $h\ge11$ we have $8/3>29/11$. The corresponding rows of the auxiliary table in \paperref{locA.1}{Section A.1} therefore allow $c_0=.704$ in all three cases.\par
{\sffamily\bfseries\color{accent} 2. The two smallest entries.}\par
Continue with the normalization $\mathbb EF_+=\lambda$ and write $D=x+y$, $x_0=Q_0/\tau$ and $Y_*=r/(r-v)$. We claim that $ra>\max(B,W)$. If $ra,B\le W$, then (A) gives $x\le\ell W+(\mu+qv\ell/W)D$, which contradicts $x>x_0,y\le Y_*$. It remains to consider $ra\le B,\ W\le B\le1$. Using $B$ in place of $W$ now gives\par
\eqblock{D>D_0=\frac{x_0-\ell B}{\mu+qv\ell/B}.}
Denote the second smallest entry by $-B_2$ and put $\eta=1-j,\ f=(1-v)/(1+r-3v),\ C_s=f(r-2v)L,\ V_s=f(r-v)L$. Among sets excluding $-B$ and containing $-B_2$, the uniform $k$-sum $Z$ satisfies\par
\eqblock{\sigma=\mathbb EZ=jB-\eta B_2,\qquad \operatorname{Var}Z=V_s[D-B^2-B_2^2-vL(B+B_2)^2].}
Among sets excluding $-B$, the uniform sum $Y'$ satisfies $\mathbb EY'_- \le \ell(1-B)$. Hence $\mathbb EZ_-\le 1-B=:z$ and thus $B_2\le1/\eta-B$. Adding (1) for $\pm Z$ and using $z\ge\max(0,-\sigma)$ gives\par
\eqblock{C_s(\operatorname{Var}Z+\sigma^2)\le z^2+(z+\sigma)^2-f\sigma^2.}
If $B_2\ge TB$, then $\eta(1+T)B\le1$, so $B<.87$. On substituting $D_0$ for $D$ in the preceding inequality, the left side minus the right side is a concave quadratic in $B_2$. It is strictly positive at both endpoints $TB,1/\eta-B$. Hence $B_2<TB$ and we may use the following radius for $Y'$ in (A).\par
\eqblock{u=\ell BU\ \ge\ \max\{(1-\ell)(B/r-v\ell B),\,\ell(TB+v\ell B)\}.}
{\sffamily\bfseries\color{accent} 3. Keeping the positive part when the smallest entry is selected.}\par
Let $X'$ be the sum conditioned on selecting the smallest entry. Write $e'=\mathbb EX'_+$, $\theta=\ell B$, $h'=\mathbb EY'_+=\ell-e'/r$ and $P=\Pr(Y'>0)$. We have $0\le e'\le Q_0(1-B)$. By (1) and Cauchy--Schwarz,\par
\eqblock{S'=\frac{e'(e'+jQ_0B)}{CQ_0}\ge\frac{\mathbb E[(X'_+)^2]}{Q_0},\qquad P\le P_*(e')=\frac{\tau-Ce'/(e'+jQ_0B)}r.}
Set $x'=\mathbb E[(Y'_+)^2]/\ell$. Then $x'\ge x-S'$. In the application of (1) in \paperref{appA}{Appendix A} to $-Y'$, retaining the identity $\mathbb EY'_-= \ell(1-B-e'/Q_0)$ gives\par
\eqblock{\eta D\le x'+R,\qquad R=(1-2j)B^2+\frac{(1-B-e'/Q_0)(1-B-e'/Q_0+LB)}{1-L}.}
Indeed, we have $\mathbb E[(X')^2]/Q_0=jD+(1-2j)B^2$ and need only add $\mathbb E[(Y')^2]/\ell$ to this expression.\par
Set $\nu=G[D-(1+r)\ell B^2]$ and $\Gamma=uL/\ell+v\ell\nu/u$. Inequality (A) gives\par
\eqblock{\ell x'\le(\nu-\theta\Gamma+vL\theta^2)P+(\Gamma+(1-vL)\theta)h'.}
The coefficient of $\nu$ on the right is $a_*=P+v\ell(h'-\theta P)/u=(1-v\ell/U)P+v\ell h'/u$, which is nonnegative and satisfies $\ell>Ga_*/\eta$. Put $E'=Q_0(1-B)$. Take $\delta=.11$ in the third row and $\delta=.08$ in the first two. On $[0,\delta E']$ use $D\le x+Y_*$, and on $[\delta E',E']$ use $D\le (x'+R)/\eta$. By the slope bound just obtained, on both intervals we may then replace $x'$ by $x_0-S'$ and $x$ by $x_0$.\par
On each interval $P_*$ is convex, so we may enlarge the range of $P$ to the interval from zero to the chord joining the endpoint values of $P_*$. The right side minus the left side is affine in $P$. Substituting either zero or the chord gives a convex function of $e'$ on the first interval. On the second interval $a_*$ is a nonnegative decreasing affine function, and the nonaffine part is\par
\eqblock{(\ell-Ga_*/\eta)S'+(Ga_*/\eta)R.}
The first term is the product of two nonnegative increasing convex functions and the second the product of two nonnegative decreasing convex functions. Both products are convex. The difference is strictly negative at both endpoints of each interval, a contradiction. Thus $ra>\max(B,W)$. If $M_0>W$, proceed as in \paperref{appA}{Appendix A}, using $Y(a)$ and applying (A) once more on $W\le ra\le M_0$ to obtain $ra>M_0$.\par
{\sffamily\bfseries\color{accent} 4. Inserting the smallest entry directly.}\par
Rescale the largest entry to $1$ and use the notation of \paperref{appA}{Appendix A} for $m,t,e,\beta,g$ and $H_0=\ell(r/M_0-1)$. The bound $e\le e(g)$ gives $m>m_0$. For $m\ge m_1$ the concave function $H(g,A)$ is strictly positive at both endpoints $0,H_0/m$, so $m<m_1<r$.\par
Within the star, condition on including or excluding the smallest entry $-B$. Write $X_{11},X_{10}$ for the corresponding uniform sums, with respective probabilities $s,1-s$, where $s=(1-v)\ell$. Since $\beta\ge\beta_0>s$, we have $\Pr(X_{10}<0)\ge(\beta-s)/(1-s)$. From a set contributing to $X_{10}$, remove a uniformly chosen one of the $k-1$ entries other than the designated largest entry and insert $-B$. This gives the uniform law of $X_{11}$. Given an initial set of sum $z<0$, the conditional mean of the new negative part is at least\par
\eqblock{B-\frac1{k-1}+\left(1-\frac1{k-1}\right)(-z).}
If $B\le 1/(k-1)$, (D) below is immediate. Otherwise $e\ge s\Pr(X_{10}<0)(B-1/(k-1))$ and the lower bound on this probability gives\par
\eqblock{B\le\frac v{1-v}+\frac{(1-s)e}{s(\beta-s)}. \qquad\text{(D)}}
This bound replaces the variance estimate in \paperref{appA}{Appendix A} for sets in the star containing the smallest entry.\par
Use the following three ranges in each case. The first group applies to $k\ge12$ and the second to $(19,7)$.\par
\par\noindent\makebox[\linewidth][c]{\small\renewcommand{\arraystretch}{1.23}\setlength{\tabcolsep}{5.5pt}\begin{adjustbox}{max width=.996\linewidth}\begin{tabular}{@{}llll@{}}\toprule
$m$ & $g_*$ & $g^*$ & $u$\\\midrule
$[m_0,1.3]$ & $g_0$ & .175 & $.69m-.27$\\
$[1.3,1.54]$ & $g_0$ & .175 & $.50m-.020$\\
$[.90,1.54]$ & .175 & $\mu$ & $.38m-.12$\\
$[m_0,1.3]$ & $g_0$ & .14 & $.77m-.365$\\
$[1.3,1.65]$ & $g_0$ & .14 & $.64m-.177$\\
$[.90,1.65]$ & .14 & $\mu$ & $.40m-.095$\\
\bottomrule\end{tabular}\end{adjustbox}}\par
When $g$ is above the dividing point, $e(g)\ge0$ gives $m>.90$. In each row set $\beta_*=1-\tau+rg_*$ and $e_*=e(g_*)$. From (D) and $\beta\ge\beta_*,e\le e_*$ we obtain $\ell(B-v\ell)<u$. In the second row of each group, the bound $b\le1$ on the second largest entry gives $(1-\ell)(b+v\ell)<u$ directly. In the other rows use the conditioning argument of \paperref{appA}{Appendix A} for this entry. Finally, apply the original inequality (A) to $Y$ with $D_u=1+(m+\ell)v\ell/u$. We have $1-\mu D_u>0$ and\par
\eqblock{(1-gD_u)m^2-D_u(E(g)-J-\ell^2)-u(L/\ell)(m+\ell)+\ell(1-vL)m-vL\ell^2\le0.}
The left side is concave in $g$ but strictly positive at both $g_*,g^*$ in every row. This is a contradiction.\par
The scripts \texttt{auxiliary\_2811.py} and \texttt{poly.py} check these signs over the full parameter intervals by the positive coefficient method of \paperref{appA}{Appendix A}, without enumerating subsets or weight sequences.\par
\Needspace{4\baselineskip}\pdfbookmark[3]{B.2.3  Ten integer identities giving Q(14,5)=550/2002}{h88}\phantomsection\label{locB.2.3}\headfour{B.2.3\quad Ten integer identities giving $Q(14,5)=550/2002$}
Let $w_1\ge\cdots\ge w_{14}$ have nonnegative total. List the indices of each $5$-set in increasing order and define $U(S)=\{T:t_i\le s_i,\ 1\le i\le5\}$. If $S$ has nonnegative sum, so does every set in $U(S)$. Suppose that at most $549$ sets have nonnegative sum. Let $\mathcal P$ be the family of sets already known to have nonnegative sum, initially empty.\par
In the table $A,B,C,D,E$ denote labels 10 through 14 in order. Each row gives the current family size, the set $S$ whose sum is to be proved nonnegative, and a list in which an integer before the multiplication sign indicates multiplicity. For each listed set other than $S$, say $T$, one has $\#(\mathcal P\cup U(T))\ge550$. Thus $T$ has strictly negative sum. The last row has no $S$, and the same test applies to every $T$.\par
\par\noindent\makebox[\linewidth][c]{\small\renewcommand{\arraystretch}{1.23}\setlength{\tabcolsep}{5.5pt}\begin{adjustbox}{max width=.996\linewidth}\begin{tabular}{@{}lll@{}}\toprule
Known & $S$ & $5$-sets with multiplicities\\\midrule
0 & 2369B & 15BCE 3\ensuremath{\times}178DE 15ADE 9\ensuremath{\times}2369B\\
156 & 124BE & 3\ensuremath{\times}468AC 368BC 3\ensuremath{\times}3689D 2\ensuremath{\times}357AD 5\ensuremath{\times}124BE\\
203 & 138BC & 3\ensuremath{\times}4679D 259AD 356AE 2\ensuremath{\times}257AE 248AE 256CE 5\ensuremath{\times}138BC\\
269 & 1369E & 467AC 2\ensuremath{\times}358BC 27ABC 3679D 3\ensuremath{\times}258AD 249CD 5\ensuremath{\times}1369E\\
307 & 136BE & 3789C 358AC 2\ensuremath{\times}279AC 2\ensuremath{\times}3579D 2\ensuremath{\times}258AD 248CD 5\ensuremath{\times}136BE\\
327 & 137BE & 2\ensuremath{\times}4589C 2\ensuremath{\times}269AC 2689D 2\ensuremath{\times}456AD 258AD 248CD 5\ensuremath{\times}137BE\\
343 & 158AB & 3\ensuremath{\times}3679C 248BD 3479E 3\ensuremath{\times}246DE 23CDE 5\ensuremath{\times}158AB\\
396 & 148BD & 378AB 2\ensuremath{\times}3679C 357AC 2579E 3\ensuremath{\times}256AE 239CE 5\ensuremath{\times}148BD\\
438 & 3478B & 258AC 2579D 3\ensuremath{\times}16ACD 2\ensuremath{\times}2569E 239BE 159CE 14ADE 4\ensuremath{\times}3478B\\
485 & - & 358AB 2589C 2\ensuremath{\times}347AC 3479D 247AD 246BD 169BD 159CD 2469E 2\ensuremath{\times}168AE 237BE 157CE\\
\bottomrule\end{tabular}\end{adjustbox}}\par
Each row contains 14 sets counted with multiplicity. If label $i$ occurs $d_i$ times, direct counting gives $\sum_{i\le j}d_i\ge5j$ with equality at $j=14$. Hence\par
\eqblock{\sum_i d_i w_i=5\sum_i w_i+\sum_{j=1}^{13}\left(\sum_{i\le j}d_i-5j\right)(w_j-w_{j+1})\ge0.}
In each of the first nine rows this forces the sum on $S$ to be nonnegative. We then add $U(S)$ to $\mathcal P$. All sums in the last row are negative, a contradiction. The script \texttt{check14.py} verifies these counts by enumerating all $2002$ five-element sets. Conversely, take three entries equal to $11$ and eleven equal to $-3$, giving total zero. A five-element sum is nonnegative exactly when at least two of the entries equal to $11$ are chosen. The count is $3\binom{11}{3}+\binom{11}{2}=550$, proving equality.\par
\Needspace{4\baselineskip}\pdfbookmark[3]{B.2.4  The auxiliary case (23,9)}{h89}\phantomsection\label{locB.2.4}\headfour{B.2.4\quad The auxiliary case $(23,9)$}
Using the notation of Section B.2.2 and \paperref{locA.1}{Section A.1}, we prove\par
\eqblock{Q(23,9)\ge .704\cdot 9/23.}
We use $Q(14,5)\ge550/2002$. Since $(14/5)(550/2002)=10/13$, take $c_0=10/13$. Set $r=14/9,\ v=1/9,\ \tau=.704,\ W=.678,\ M_0=.71$. Put $M_W=\mu+qv\ell/W<1$. If $ra,B\le W$, then (A) gives $x\le\ell W+M_W(x+y)$. This contradicts $x>x_0$, $y\le Y_*$ and the exact identity $x_0-\ell W-M_W(x_0+Y_*)=80061/1729634500>0$.\par
{\sffamily\bfseries\color{accent} 1. The two smallest entries.}\par
To exclude $ra\le B,\ W\le B\le1$, we first sharpen the estimate for the second smallest entry. Let $Z$ be the sum conditioned on including the second smallest entry and excluding the smallest. Replacing the second smallest entry in $Z$ by the smallest gives the law of $X'$ conditioned on excluding the second smallest entry. The conditioning event has probability $1-s=Q_0$. Moreover, for $Y'$ the probability of a positive sum conditional on including the second smallest entry is at most the unconditional probability $P$, as one sees by replacing that entry by a uniformly chosen unselected entry of the same population. Hence\par
\eqblock{\mathbb EZ_-\le e'/Q_0+(B-B_2)P_*(e')-\sigma,\qquad
\mathbb EZ_-\le1-B-e'/Q_0. \qquad\text{(B2)}}
For $B_2\ge0$ the first right-hand side increases with $e'$ since $C/(rj)<1$.\par
Put $E'=Q_0(1-B)$. In the table, method I applies when $e'\le dE'$ and uses the first bound in (B2) with $e'$ replaced by $dE'$. Method II averages the two bounds in (B2) and then substitutes $\tau/r$ for $P_*(e')$. Method III simply uses $1-B$. Taking the indicated bound as $z$ in the variance argument for the second smallest entry in Section B.2.2, we prove $B_2<TB$.\par
\par\noindent\makebox[\linewidth][c]{\small\renewcommand{\arraystretch}{1.23}\setlength{\tabcolsep}{5.5pt}\begin{adjustbox}{max width=.996\linewidth}\begin{tabular}{@{}lll@{}}\toprule
$B$ & Choice of $z$ & $T$\\\midrule
$[.678,.715]$ & I, $d=.24$ & .74\\
$[.715,.76]$ & I, $d=.19$ & .74\\
$[.678,.715]$ & II & .90\\
$[.715,.76]$ & II & .84\\
$[.76,.85]$ & II & .77\\
$[.85,.92]$ & III & .77\\
\bottomrule\end{tabular}\end{adjustbox}}\par
Specifically, suppose $B_2\ge TB$ and write $z'$ for the slope of $z$ as a function of $B_2$. In the variance inequality the quadratic coefficient of the left side minus the right side is\par
\eqblock{-C_sV_s(1+vL)-(1-C_s-f)\eta^2-2z'(z'-\eta)<0.}
The difference is strictly positive at the endpoints $TB,B$ in the first five rows and at $TB,1/\eta-B$ in the last. For $B\ge .92$ the desired conclusion follows at once from $\eta(1+.77)B>1$.\par
{\sffamily\bfseries\color{accent} 2. Exchange conditional on the smallest entry.}\par
In the conditional exchange of Section B.2.2 use $u=U\ell B$ and replace the breakpoint $.08 E'$ by $\delta E'$. The first two rows below apply only to $ra\le .9B$, and the third applies to $.9B\le ra\le B$. For $B\le.76$ these three rows are restricted to the range where method I of the preceding table applies. The last two rows cover the rest.\par
\par\noindent\makebox[\linewidth][c]{\small\renewcommand{\arraystretch}{1.23}\setlength{\tabcolsep}{5.5pt}\begin{adjustbox}{max width=.996\linewidth}\begin{tabular}{@{}llll@{}}\toprule
$B$ & Upper bound on $T$ & $U$ & $\delta$\\\midrule
$[.678,.76]$ & .74 & .79 & .18\\
$[.76,1]$ & .77 & .816 & .11\\
$[.678,1]$ & .77 & .864 & .20\\
$[.678,.715]$ & .90 & .946 & .24\\
$[.715,.76]$ & .84 & .886 & .19\\
\bottomrule\end{tabular}\end{adjustbox}}\par
In the third row, on $0\le e'\le\delta E'$ use $D\le x+Y(.9B/r)$. Here $Y(a)$ is the upper bound derived in \paperref{appA}{Appendix A} from (B), and direct differentiation shows that it decreases on this range. Its derivation uses only the exchange out of the star and the bound $\beta_0$, without assuming $ra>B$. In the last two rows it suffices to check $[\delta E',E']$ using $\eta D\le x'+R$. Otherwise proceed as in Section B.2.2. At both endpoints, taking $P=0$ and then taking $P$ on the chord of $P_*$ gives contradictions. Finally use $Y(a)$ and (A) on $W\le ra\le M_0$ to obtain $ra>M_0$.\par
{\sffamily\bfseries\color{accent} 3. Bounds after normalizing the largest entry.}\par
Let $g$ be the success probability outside the star. The bound $e\le e(g)$ gives $m>.759$. Applying (1) to the positive part of $X$ and using Cauchy--Schwarz yields\par
\eqblock{\tau-rg>1-\beta\ge \frac{C(Q_0+e)}{\eta Q_0+e}.}
For $m\le y$ use $e\le[\max(0,y-r)\mu+\ell+\tau-1]/(1-v/r)$. Taking $y=1.55,1.8,2$ in turn gives $g<.245,.25,.255$, respectively. For the concave function in \paperref{appA}{Appendix A}, denoted by $H(g,A)$, consider the ranges $m\in[1.55,1.8],[1.8,2],[2,\infty)$ and the corresponding intervals for $g$ given by $[0,.21],[0,.235],[0,H_0/m]$. In each case both endpoint values are positive, excluding the three corresponding regions in the $(m,g)$-plane. Also, $g\ge .175,.215$ implies $m>.89,.99$, respectively.\par
Finally, use (D) of Section B.2.2 together with the conditioning on the second largest entry and the exchange outside the star from \paperref{appA}{Appendix A}, with the following parameters.\par
\par\noindent\makebox[\linewidth][c]{\small\renewcommand{\arraystretch}{1.23}\setlength{\tabcolsep}{5.5pt}\begin{adjustbox}{max width=.996\linewidth}\begin{tabular}{@{}llll@{}}\toprule
$m$ & $g_*$ & $g^*$ & $u$\\\midrule
$[.759,1.55]$ & $g_0$ & .175 & $.695m-.373$\\
$[.89,1.55]$ & .175 & .215 & $.51m-.27$\\
$[.99,1.55]$ & .215 & .245 & $.36m-.13$\\
$[1.55,1.8]$ & .21 & .25 & $.61m-.52$\\
$[1.8,2]$ & .235 & .255 & $.57m-.515$\\
\bottomrule\end{tabular}\end{adjustbox}}\par
Take $e_*=e(g_*)$ in the first three rows, $e_*=[(m-1.55)g^*+\ell+\tau-1]/(1-v/r)$ in the fourth and $e_*=e(g^*)$ in the last. In every case $e\le e_*$. In each row the exchange inequality fails strictly at both $g_*,g^*$. The script \texttt{k9b.py} checks the signs exactly using \texttt{poly.py}.\par
\Needspace{4\baselineskip}\pdfbookmark[3]{B.2.5  The auxiliary case (28,11)}{h90}\phantomsection\label{locB.2.5}\headfour{B.2.5\quad The auxiliary case $(28,11)$}
Using the notation of Section B.2.2 and \paperref{locA.1}{Section A.1}, we prove\par
\eqblock{Q(28,11)\ge .702\cdot11/28.}
{\sffamily\bfseries\color{accent} 1. The preliminary case $(17,6)$.}\par
Take $r=11/6,\ v=1/6,\ c_0=1/2,\ \tau=.704,\ W=M_0=1,\ m_0=1.14,\ m_1=1.65$. Here $c_0=(1-v)/(r-v)$ follows from (1) in \paperref{appA}{Appendix A}. We have\par
\eqblock{Q_0/\tau>\ell+(\mu+qv\ell)(Q_0/\tau+r/(r-v)),}
If $ra\le 1$, this inequality immediately contradicts (A), so no conditional exchange at the smallest entry is needed. Continue as in the $(19,7)$ row of Section B.2.2 with just one change. On $[1.3,1.65]$ take $u$ equal to $.64m-.165$. This proves $Q(17,6)\ge .704\cdot6/17$. The script \texttt{auxiliary\_2811.py} verifies this step exactly.\par
{\sffamily\bfseries\color{accent} 2. The smallest entry for $(28,11)$.}\par
Now take $r=17/11,\ v=1/11,\ \tau=.702,\ W=.725,\ M_0=.75$. Since $h=6$, the result for $(17,6)$ just proved allows $c_0=.704$. As in Section B.2.4, put $M_W=\mu+qv\ell/W<1$. Here $x_0-\ell W-M_W(x_0+Y_*)=644333033/1662189984000>0$, so (A) excludes $ra,B\le W$. For $ra\le B,\ W\le B\le1$ put $T=.79$ and use the second smallest entry estimate of Section B.2.4 to show that $B_2<TB$.\par
$\bullet$ For $W\le B\le .85$ use method II with $z=(1-B+(B-B_2)\tau/r-\sigma)/2$ and endpoints $TB,B$.\par
$\bullet$ For $.85\le B\le .92$ use method III with $z=1-B$ and endpoints $TB,1/\eta-B$.\par
$\bullet$ For $B\ge .92$ the result follows directly from $\eta(1+T)B>1$.\par
In the exchange conditional on the smallest entry use breakpoint $.17E'$ and radius $u=U\ell B$.\par
$\bullet$ If $ra\le .915B$, take $U=.83$ and use $D\le x+Y_*$ on the first interval.\par
$\bullet$ If $.915B\le ra\le B$, take $U=.889$ and use $D\le x+Y(.915B/r)$ on the first interval.\par
On the second interval use $\eta D\le x'+R$ in both cases. Each endpoint gives a contradiction. Then use the bound from \paperref{appA}{Appendix A} on the negative second moment, namely $Y(a)$, together with (A) to obtain $ra>M_0$.\par
{\sffamily\bfseries\color{accent} 3. Excluding small $m$ by the tail variance.}\par
Scale the largest entry to 1. If $m\le.73$, then $e\le[(.73-r)g_0+\ell+\tau-1]/(1-v/r)$. Substituting this bound and $\beta_0$ into the \paperref{newBsecond}{conditional estimate of Section~B.2.1} and (D) of Section B.2.2 gives $b<.10,\ B<.31$, respectively. Each of the remaining 27 entries $w$ satisfies\par
\eqblock{(w+.31)(.10-w)\ge0.}
These entries sum to $-1$, so\par
\eqblock{d\le1+.31-.10+27(.10)(.31).}
On the other hand, $\mathbb E X=Q_0$ and $\mathbb E X^2=Q_0[jd+(1-2j)]$. By Cauchy--Schwarz, $\mathbb E X^2\ge Q_0^2/(1-\beta_0)$, so\par
\eqblock{d\ge (1+r)\ell+\frac{Q_0\beta_0}{j(1-\beta_0)}>1+.31-.10+27(.10)(.31).}
This is a contradiction. Thus $m>.73$.\par
{\sffamily\bfseries\color{accent} 4. Exchange outside the star.}\par
Applying the same estimate to the positive part of $X$ as in Section B.2.4, for $m\le1.54,1.8$ we obtain $g<.245,.25$, respectively. The concave function $H(g,A)$ is positive at both endpoints of the $g$-interval when $m\in[1.54,1.8]$ and $g\in[0,.21]$, and also when $m\ge1.8$ and $g\in[0,H_0/m]$. This excludes both regions. Furthermore, $g\ge.15,.215$ gives $m>.80,.99$, respectively.\par
\par\noindent\makebox[\linewidth][c]{\small\renewcommand{\arraystretch}{1.23}\setlength{\tabcolsep}{5.5pt}\begin{adjustbox}{max width=.996\linewidth}\begin{tabular}{@{}llll@{}}\toprule
$m$ & $g_*$ & $g^*$ & $u$\\\midrule
$[.73,1.3]$ & $g_0$ & .15 & $.77m-.36$\\
$[1.3,1.54]$ & $g_0$ & .15 & $.65m-.21$\\
$[.80,1.54]$ & .15 & .215 & $.52m-.20$\\
$[.99,1.54]$ & .215 & .245 & $.36m-.13$\\
$[1.54,1.8]$ & .21 & .25 & $.61m-.52$\\
\bottomrule\end{tabular}\end{adjustbox}}\par
Take $e_*=e(g_*)$ in the first four rows and $e_*=[(m-1.54)g^*+\ell+\tau-1]/(1-v/r)$ in the last. Use (D) to control the smallest entry. In the second row use $b\le1$ directly and in the remaining rows apply the \paperref{newBsecond}{conditional estimate of Section~B.2.1}. The exchange inequality outside the star fails strictly at both endpoints $g_*,g^*$. The script \texttt{k11.py} checks the signs for $(28,11)$ exactly.\par
\Needspace{6\baselineskip}\pdfbookmark[2]{B.3  Sum of squares and second largest entry in the original population}{h91}\phantomsection\label{locB.3}\headthree{B.3\quad Sum of squares and second largest entry in the original population}
Return to $N=n$. With the largest entry scaled to 1, let $a,c$ again denote the second and third largest entries. Put $\eta=1-v/r$. Section B.2 gives $Q(n-k,k)\ge\tau/r$ with the values below, decreasing $\tau$ when convenient. We call rows I and II the continuous ranges. In row II the complement bound is needed only at $(43,12)$. The intervals in that row describe the range over which the algebraic inequalities are checked assuming the complement bound.\par
\par\noindent\makebox[\linewidth][c]{\small\renewcommand{\arraystretch}{1.23}\setlength{\tabcolsep}{5.5pt}\begin{adjustbox}{max width=.996\linewidth}\begin{tabular}{@{}llllllll@{}}\toprule
Row & $r$ & $v$ & $\tau$ & $\kappa$ & $b_0$ & $S$ & $\alpha$\\\midrule
I & $[28/11,2.60]$ & $(0,1/16]$ & $.702$ & $.60$ & $.328+.22v$ & $.6965-.49v$ & $1+.30v$\\
II & $[31/12,2.60]$ & $(0,1/12]$ & $.702$ & $.60$ & $.328+.22v$ & $.6936-.49v$ & $1+.30v$\\
III & $23/9$ & $1/9$ & $.704$ & $.576$ & $.3587$ & $.63569$ & $1.03734$\\
IV & $28/11$ & $1/11$ & $.700$ & $.60$ & $.348$ & $.64817$ & $1.0299$\\
\bottomrule\end{tabular}\end{adjustbox}}\par
\Needspace{4\baselineskip}\pdfbookmark[3]{B.3.1  Extreme entries and disjoint sampling}{h92}\phantomsection\label{locB.3.1}\headfour{B.3.1\quad Extreme entries and disjoint sampling}
First normalize by $\mathbb E F_+=pQ_0$ and denote the largest and smallest entries by $a_0$ and $-B$. As in \paperref{locA.2.1}{Section A.2.1} we obtain $ra_0>\max(B,\kappa)$. Indeed, the case $ra_0,B\le\kappa$ contradicts (A) since\par
\eqblock{Q_0-\ell\kappa-(p+qv\ell/\kappa)(Q_0+r/(r-v))>0,\qquad p+qv\ell/\kappa<1 .}
If $ra_0\le B,\ B\ge\kappa$, write $W$ for the uniform sum avoiding the smallest entry and set $\pi=\Pr(W>0)<1/r,\ u=1-\pi,\ t=\mathbb E W_-/(\ell B)\in[0,(1-\kappa)/\kappa]$. Keeping the original coefficients in (2) of \paperref{locA.2.1}{Section A.2.1} gives\par
\eqblock{\left((1+t)^2/\pi-1\right)[u-vp(u+t)]-
\frac{t(t+L)}{C_o}[\pi+vp(u+t)]-(1+vL)(u+t)-t\le0 .}
For $\pi\le1/r$ the first bracket is positive. Substituting $\pi=1-u$ and differentiating, we see that the derivative of the left side with respect to $u$ is at least $(1-vp)(r-1)-1-vL>0$. Yet at $\pi=1/r$ the left side is strictly positive throughout the range of $t$, a contradiction.\par
Henceforth scale the largest entry to $1$, so the smallest entry $-B$ satisfies $B<r$. Set $d=\sum_i w_i^2$ and again denote the sums inside and outside the star by $X,Y$. Write\par
\eqblock{\beta=\Pr(X<0),\quad g=\Pr(Y>0),\quad e=\mathbb E X_-,\quad
m=\mathbb E(Y\mid Y>0),\quad t=\mathbb E(Y^2\mid Y>0).}
As in \paperref{locA.2.2}{Section~A.2.2}, $0<g<\beta/r$, $g\le1-\beta$ and $g<p$. Use the same operators $\mathcal U,\mathcal P$ and indicators $f=\mathbf1_{X<0},\,h_Y=\mathbf1_{Y>0}$ with\par
\eqblock{\omega=\begin{cases}
(1/r-1/r^2)/2+.158v+.2v^2,&\text{I, II},\\
.13933,&\text{III},\\
.135443,&\text{IV}.
\end{cases}}
The tabulated $S$ strictly exceeds the bound on the norm of $r\mathcal U(\mathcal P+\omega I)$ on centered functions. The factor $r$ is already included. Since $0<g<\beta/r<1/2$, \paperref{s3:P}{(P)} of Section~3.4 gives\par
\eqblock{\tau\le (1+\omega)\beta+S\sqrt{(1-\beta)(1-\beta/r)/r}.}
At $\beta=b_0$ the quantity $\tau-(1+\omega)b_0$ is positive and its square strictly exceeds the square of the radical term. The right side is concave and its value at $1$ exceeds $\tau$, so $\beta>b_0$.\par
For example, in row~III, $r=23/9$, $v=1/9$ and $\omega=.13933$. The two candidates for the norm bound are approximately $.635676$ and $.635678$, both below $.63569$. With this last value of $S$ and $\beta=.3587$ the right side is approximately $.703929<.704$. The strict comparisons follow by squaring the positive quantities.\par
\Needspace{4\baselineskip}\pdfbookmark[3]{B.3.2  Sum of squares}{h93}\phantomsection\label{locB.3.2}\headfour{B.3.2\quad Sum of squares}
The means inside and outside the star are $Q_0,-\ell$, respectively, and the variances are $\nu_X=jQ_0(d-R_0),\ \nu=G(d-R_0)$. By (B) and (1) of \paperref{locA.1}{Section A.1},\par
\eqblock{\begin{gathered}
mg+\ell\ge\beta+\eta e,\quad \mathbb E X_-^2\le X_0(e)=e(e+jQ_0)/C,\\
\nu\le U(e,g)+gt,\qquad U(z,g)=\frac{mg+\ell+z+\eta X_0(z)}{1-v}-\ell^2.
\end{gathered}}
Apply (A) to $Y$ with $H\ge\max\{(1-\ell)(a+v\ell),\,\ell(B-v\ell)\}$. This gives\par
\eqblock{t\le\nu+(m+\ell)\left[HL/\ell+v\ell\nu/H+vL\ell\right]-\ell m.\qquad\text{(Y)}}
First take $H=(1-\ell)(1+v\ell)$ to obtain $m^2\le t\le Ad+bm$, where $A=(q+vpm)L,\ b=(r-1)L$. Since $m\le k$, we have $G-gA\ge G-pL>0$. Also $mg<\ell(r/\kappa-1)<1$ by the original normalization $\mathbb E F_+=pQ_0$ and the bound $ra_0>\kappa$. Applying (1) to $Y$ gives $g\ge g_0=C_o-\ell L/m$, so $8C_o-\ell L>1$ ensures $m<8$. The lower bound $m>r(1-\ell/b_0)>m_L$ follows from $\beta\le mg+\ell$ and $g<\beta/r$.\par
Put $z(g)=[(m-r)g+\ell]/\eta,\ E(g)=U(z(g),g)+J+\ell^2$. Fix $m,r,v$ and suppose that $A'\ge0$ and $B'$ are independent of $g$, with $t\le A'd+B'$ and $G-gA'>0$. From $e\le z(g)$ and $Gd\le E(g)+gt$ we obtain\par
\eqblock{\begin{aligned}
\Phi(g)&=(G-gA')m^2-GB'-A'E(g)\le0,\\
\mathcal V(g;d_*)&=(G-gA')d_*-gB'-E(g)\le0\quad\text{if } d\ge d_* .
\end{aligned}}
Indeed, $(G-gA')d\le E(g)+gB'$ gives the second inequality for $d\ge d_*$. Multiplying this bound by the nonnegative coefficient $A'$ and using $m^2\le A'd+B'$ gives the first. Both left sides are concave in $g$. For the following table take $A'=A,\ B'=bm$.\par
\par\noindent\makebox[\linewidth][c]{\small\renewcommand{\arraystretch}{1.23}\setlength{\tabcolsep}{5.5pt}\begin{adjustbox}{max width=.996\linewidth}\begin{tabular}{@{}llllllll@{}}\toprule
Row & $m_L$ & $m_T$ & $d_*$ & $g_H$ & $m_H$ & $m_S$ & $m_U$\\\midrule
I & $.35$ & $1.55$ & $6.50$ & $.19$ & $1$ & $1.43$ & $1.45$\\
II & $.37$ & $1.55$ & $6.50$ & $.19$ & $1$ & $1.43$ & $1.45$\\
III & $.45$ & $1.75$ & $7.25$ & $.196$ & $.90$ & $1.547$ & $1.545$\\
IV & $.40$ & $1.75$ & $6.95$ & $.196$ & $.90$ & $1.50$ & $1.50$\\
\bottomrule\end{tabular}\end{adjustbox}}\par
For $m_T\le m\le4$, the function $\Phi$ is strictly positive at $g_0,p$. For $4\le m\le8$ it is again strictly positive at the endpoints $g_0,1/m$. Hence $m<m_T$.\par
Assuming $d\ge d_*$, we first show that $g<g_H$. Otherwise $m\ge r-\ell/g_H>m_H$ and $e\le z(g_H)$. Apply (A$-$) to $X$ with $h=(1-s)(1+v\ell)\ge s(r-v\ell)$ and put $D=hL/\ell-vLQ_0$. Then\par
\eqblock{\nu_X[\beta-(v\ell/h)(Q_0\beta+e)]-D(Q_0\beta+e)-Q_0e-X_0(e)\le0.}
On the left the coefficient of $\beta$ is positive, and the expression decreases in $e$. After substituting $\beta=rg_H,\ e=z(g_H)$ the coefficient of $\nu_X$ is positive. Use the lower bound on the sum of squares given on $[m_H,m_S]$ by $d_*$ and on $[m_S,m_T]$ by $m(m-b)/A$. Both lower bounds hold on the whole feasible interval because $m^2\le Ad+bm$ and $A>0$. The switch at $m_S$ only chooses the bound used in this test. Substituting these bounds for $d$ makes the left side strictly positive in both cases, a contradiction.\par
Now set $\widehat g=\max(g,b_0/r)$. Since $\beta\ge r\widehat g$, we have $\eta e\le m\widehat g+\ell-r\widehat g$. Since $t\ge0$, we also have $\nu\le U(e,\widehat g)+\widehat g t$. Hence the inequalities for $\Phi,\mathcal V$ still hold at $\widehat g$. The cut at $m_U$ is independent of $m_S$. At both endpoints $b_0/r,g_H$, the function $\Phi$ is strictly positive for $m_U\le m\le m_T$, and $\mathcal V$ is strictly positive for $m_L\le m\le m_U$. Thus $d<d_*$.\par
{\sffamily\bfseries\color{accent} Additional bounds for the two isolated cases.} In rows III and IV, if $a\le.72$, then we also have $m<1.31,\ d<6.30$. Within the star the conditional mean given inclusion of the smallest entry is $rL(1-B)$, so $B\le1+e/(srL)$. By $e\le z(b_0/r)$ and $m<m_T$ we may take $H=.56$ in (Y). Set\par
\eqblock{A'=G[1+(m+\ell)v\ell/H],\qquad
B'=(m+\ell)(HL/\ell+vL\ell)-\ell m-A'R_0}
Then $G-pA'>0$. At both endpoints $b_0/r,p$ we have $\Phi>0$ for $1.31\le m\le m_T$ and $\mathcal V(\cdot\,;6.30)>0$ for $m_L\le m\le1.31$. Evaluating at $\widehat g$ gives the assertion. The relevant scripts are \texttt{energy.py}, \texttt{energy32.py} and \texttt{energy39.py}.\par
\Needspace{4\baselineskip}\pdfbookmark[3]{B.3.3  Retaining both spectral projections}{h94}\phantomsection\label{locB.3.3}\headfour{B.3.3\quad Retaining both spectral projections}
Suppose now that $a\le.23$. We shall derive a contradiction. An estimate using only the operator norm loses the correlations of the two indicators with the subset sums. As in \paperref{locA.5.3}{Section A.5.3}, project the centered versions of $f,h_Y$ onto the unit vectors $(X-Q_0)/\sqrt{\nu_X}$ and $(Y+\ell)/\sqrt{\nu}$, respectively. Since $g>0$ and $\mathbb E Y<0$, we have $\nu>0$ and hence $\nu_X>0$. The two directions correspond under $\mathcal U$ and its adjoint. Moreover, $\mathcal P$ acts by a scalar on the degree-one subspace, so the cross terms vanish. Put $w=m+\ell$ and\par
\eqblock{a_X=(\beta Q_0+e)/\sqrt{\nu_X},\qquad a_Y=wg/\sqrt{\nu}.}
Applying the arithmetic--geometric mean inequality with parameter $\theta>0$ to the residual terms gives\par
\eqblock{\tau\beta\le (1+\omega)r\beta g+
 \frac S{2\theta}\left[\theta^2\beta(1-\beta)+g(1-g)-(\theta a_X-a_Y)^2\right].}
Since $G\ge\alpha^2 jQ_0$, for every $\xi>0$ we have\par
\eqblock{(\theta a_X-a_Y)^2\ge
2\xi[\theta\alpha(\beta Q_0+e)-wg]-\xi^2\nu .}
In the resulting upper bound first increase $g$ to $\beta/r$, using $g<\beta/r<1/2$. Write\par
\eqblock{\begin{gathered}
A_2=1+\omega-\frac S{2\theta}(\theta^2+1/r^2),\\
A_1=-\tau+\frac S{2\theta}
  [\theta^2+1/r-2\xi(\theta\alpha Q_0-w/r)].
\end{gathered}}
All the parameters used below satisfy $A_2>0,\ 2A_2 b_0+A_1>0$. Thus we may further increase $\beta$ to $\bar\beta=r\bar g$, where\par
\eqblock{\bar g=\frac{\ell-\eta e}{r-m},\qquad
g<\beta/r\le\bar g,\qquad 0\le e\le z(b_0/r).}
This step uses monotonicity of the quadratic in $\beta$. It does not require $\bar\beta$ to arise from an actual distribution. We obtain the necessary condition\par
\eqblock{I(e,\nu)=A_2\bar\beta^2+A_1\bar\beta+
\frac S{2\theta}[-2\xi\theta\alpha e+\xi^2\nu]\ge0 . \qquad\text{(P)}}
\Needspace{4\baselineskip}\pdfbookmark[3]{B.3.4  Inserting the smallest entry and bounding conditional moments}{h95}\phantomsection\label{locB.3.4}\headfour{B.3.4\quad Inserting the smallest entry and bounding conditional moments}
In the star let $\beta_{11},\beta_{10}$ denote the failure probabilities conditional on including and excluding the smallest entry, respectively. Outside the star let $\gamma_{00}$ denote the success probability conditional on excluding the smallest entry. Choose uniformly a set containing both extreme entries and sample $k$ labels uniformly from its complement. The resulting set is marginally uniform among sets avoiding both entries. Hence\par
\eqblock{(\tau/r)\beta_{11}\le\gamma_{00}\le g/(1-\ell)<\beta/[r(1-\ell)] .}
The identity $\beta=s\beta_{11}+(1-s)\beta_{10}$ gives\par
\eqblock{\beta_{10}>P_0\beta,\qquad P_0=\frac{1-s/[(1-\ell)\tau]}{1-s}>0 .}
Inserting the smallest entry into a set in the star that avoids it, as in the derivation of (D), gives $e\ge s\beta_{10}(B-v/(1-v))$. For $B>v/(1-v)$ we can therefore replace $\beta_{10}$ by $P_0 b_0$. For smaller $B$ the bound by $H_1$ below is immediate. Using also $s rL(B-1)\le e$ gives\par
\eqblock{\begin{aligned}
\ell(B-v\ell)&\le\min\{H_1(e),H_2(e)\},\\
H_1(e)&=\ell[v/(1-v)-v\ell]+\frac{e}{(1-v)P_0 b_0},\\
H_2(e)&=\ell(1-v\ell)+\frac{e}{(1-v)rL}.
\end{aligned} \qquad\text{(M)}}
Put $h=(1-\ell)(.23+v\ell)$. Take $H\ge\max\{h,\ell(B-v\ell)\}$ and $0<h_0\le H$. Substituting $h_0$ for $H$ in the denominator of (Y), write\par
\eqblock{D=1+w v\ell/h_0,\quad B_1=w(HL/\ell+vL\ell)-\ell m,\qquad
N(e)=\frac{U(e,\bar g)+\bar g B_1}{1-\bar g D}.}
We check $1-\bar gD>0$ in every application. Since $t\le D\nu+B_1$ and $\nu\le U(e,g)+gt\le U(e,\bar g)+\bar g t$, it follows that\par
\eqblock{\nu\le N(e),\qquad J_1(e):=DN(e)+B_1-m^2\ge0 .}
Hence for $W\ge0$ we also have the necessary condition\par
\eqblock{\mathcal F(e)=I(e,N(e))+WJ_1(e)\ge0 . \qquad\text{(F)}}
\Needspace{4\baselineskip}\pdfbookmark[3]{B.3.5  Endpoint tests for the continuous ranges}{h96}\phantomsection\label{locB.3.5}\headfour{B.3.5\quad Endpoint tests for the continuous ranges}
For rows I and II write $z_b=z(b_0/r),\ E_0=.066$. If $1.18\le m\le1.55$, take $H=H_2(e),\ h_0=H_2(0)>h$. The convexity argument and sign checks below give $J_1(0),J_1(z_b)<0$, a contradiction. Thus it remains to consider $m_L\le m\le1.18$.\par
For $e\le E_0$ we may take $H=\max(h,H_1(e))$, and for $e\ge E_0$ we may take $H=H_2(e)$. We use the following table. The first two rows correspond to the two terms in the maximum. For the first row we extend the sign check to the whole of $[0,z_b]$. The conditions on $H,h_0$ need hold only where the bounds are applied. To check convexity and the endpoint values we extend the displayed rational expressions algebraically.\par
\par\noindent\makebox[\linewidth][c]{\small\renewcommand{\arraystretch}{1.23}\setlength{\tabcolsep}{5.5pt}\begin{adjustbox}{max width=.996\linewidth}\begin{tabular}{@{}llllll@{}}\toprule
$H$ & $h_0$ & Range of $e$ & $\theta$ & $\xi$ & $W$\\\midrule
$h$ & $h$ & $[0,z_b]$ & $1.50$ & $.68$ & $.19m-.033$\\
$H_1(e)$ & $h$ & $[0,\min(E_0,z_b)]$ & $1.13$ & $.32$ & $.094m-.0248$\\
$H_2(e)$ & $H_2(E_0)$ & $[E_0,z_b]$ if nonempty & $1.13$ & $.32$ & $.094m-.0248$\\
\bottomrule\end{tabular}\end{adjustbox}}\par
For fixed $m,r,v$, the quantity $D$ is constant, and $N(e)$ has a numerator of degree at most two and a positive affine denominator. Put\par
\eqblock{z_*=\frac{\ell-(r-m)/D}{\eta},\quad
R_*=U(z_*,1/D)+B_1(z_*)/D,\quad g_{\max}=\ell/(r-m).}
By polynomial division, $N(e)$ is an affine function plus $R_* /(1-D\bar g)$. For $H=h,H_2(e)$ we verify $R_*>0$, so $N,J_1,\mathcal F$ are convex in $e$. In the second row only $\mathcal F$ needs to be convex. Its second derivative divided by $2[\eta/(r-m)]^2$ is\par
\eqblock{A_2 r^2+\left(WD+\frac{S\xi^2}{2\theta}\right)
 \frac{D^2R_*}{(1-D\bar g)^3}.}
This is again positive. Indeed, even when $R_*<0$ we obtain a positive value by substituting $g_{\max}\ge\bar g$ for $\bar g$.\par
The inequality $z_b\ge E_0$ is equivalent to $m\ge r[1-(\ell-\eta E_0)/b_0]$, and the threshold lies in $[.80,.95]$. Thus in the second row we test the endpoint $z_b$ only up to $m=.95$. At the endpoint $E_0$ of that row and both endpoints of the third row we need only start at $m=.80$. The script \texttt{projection.py} verifies $\mathcal F<0$ at both endpoints of each row, contradicting (F). For the sign tests the first row is split at $m=.69$, and the test at $z_b$ in the second row is split at $m=.82$.\par
\Needspace{4\baselineskip}\pdfbookmark[3]{B.3.6  Estimates for the two isolated cases}{h97}\phantomsection\label{locB.3.6}\headfour{B.3.6\quad Estimates for the two isolated cases}
For rows III and IV we first prove $e>.031$. Otherwise (M) permits the use of (A$-$) for $X$ with $h_X=(1-s)(.23+v\ell)$, since $h_X>s[v/(1-v)-v\ell]+.031/(P_0 b_0)$. Applying Cauchy--Schwarz separately on failure and success gives\par
\eqblock{\nu_X\ge\frac{(\beta Q_0+e)^2}{\beta(1-\beta)}\ge V_0(e)=\frac{(b_0Q_0+e)^2}{b_0(1-b_0)} .}
The second inequality follows from $\beta Q_0>(1-2\beta)e$. Divide (A$-$) by $\beta$ and, in terms involving $e/\beta$ or $X_0(e)/\beta$, decrease $\beta$ to $b_0$. The coefficient of $\nu_X$ remains positive, so\par
\eqblock{V_0(e)\left[1-\frac{v\ell}{h_X}(Q_0+e/b_0)\right]
 -(h_XL/\ell-vLQ_0)(Q_0+e/b_0)-Q_0e/b_0-X_0(e)/b_0\le0 .}
But on $[0,.031]$ the left side is strictly positive. Thus $e\le z_b$ and $m<1.31$ give $.031<e<.13$, with $m>.65$ in row III and $m>.63$ in row IV.\par
In both rows take $\theta=1.14,\ \xi=.30,\ W=.04+.12(m-.70)$ and $h_0=H$. For $e\le.076$ take $H=\max(h,H_1(e))$ and otherwise use $H_2(e)$. On the following rectangles we verify $\mathcal F<0$ directly.\par
\par\noindent\makebox[\linewidth][c]{\small\renewcommand{\arraystretch}{1.23}\setlength{\tabcolsep}{5.5pt}\begin{adjustbox}{max width=.996\linewidth}\begin{tabular}{@{}lll@{}}\toprule
$H$ & $e$ in III & $e$ in IV\\\midrule
$h$ & $[.031,.034]$ & $[.031,.034]$\\
$H_1(e)$ & $[.033,.076]$ & $[.031,.076]$\\
$H_2(e)$ & $[.076,.13]$ & $[.076,.13]$\\
\bottomrule\end{tabular}\end{adjustbox}}\par
Both $H_i$ increase. In III and IV the solutions of $H_1(e)=h$ are, respectively,\par
\eqblock{.033<\frac{46024797}{1391500000}<.034,\qquad .031<\frac{1576991}{48510000}<.034.}
Both lie in the overlaps of the first two rows. In each case $H_2(.076)>h$, as required for the third row. The scripts \texttt{projection32.py} and \texttt{projection39.py} check the signs with splits at $m=.85,.95,1,1.1$. This again contradicts (F), proving $a>.23$ in all four cases.\par
\Needspace{6\baselineskip}\pdfbookmark[2]{B.4  Marking the two or three largest entries}{h98}\phantomsection\label{locB.4}\headthree{B.4\quad Marking the two or three largest entries}
Assume $Q(n-3,k-1)\ge(k-1)/(n-3)$ as in Section~B.1. In the main range $k\ge11$, $28/11\le r\le3$, suppose $a\ge.23$, $\beta\ge b_0=.325+.22v$, $d\le6.95$, and $d\le d_0=6.50$ if $a\le.72$. We show that a strict counterexample requires $a>.72$ and $c<.30$. This range includes $(39,11)$ with $b_0=.345$.\par
For $(32,9)$, suppose instead that $a\ge.23,\ \beta\ge.354,\ d\le7.25$, with $a\le.72$ implying $d\le6.30$. Then $a>.72,\ c<.30$.\par
Use the two-label tests of \paperref{locA.3}{Section~A.3}, including (a), (b) and the bounds $R(B),e_0(B)$. When $w$ is given, check for $D\in\{0,1-(1-a)J,2-(1+b)J\}$ that
\eqblock{Ja-\lambda+Dw\lambda\ge0,\qquad J\mu-1+D[1-(1+w\lambda)b_0]\ge0.}
The scripts \texttt{heads39unified.py} and \texttt{heads32short.py} use \texttt{poly.py} for these tests and the refinements below.\par
\Needspace{4\baselineskip}\pdfbookmark[3]{Two marked entries in the main range}{h101}\headfour{Two marked entries in the main range}
Put $J_0=1.85-2.40v+.12a$.\par
\par\noindent\makebox[\linewidth][c]{\small\renewcommand{\arraystretch}{1.23}\setlength{\tabcolsep}{5.5pt}\begin{adjustbox}{max width=.996\linewidth}\begin{tabular}{@{}lllll@{}}\toprule
Range of $a$ & Range of $\sigma$ & $B$ & $J$ & $w$\\\midrule
$[.23,.40]$ & $\sigma\le R(.519)$ & $.519$ & $2.255-3.53v$ & $.39+1.17v$\\
$[.23,.40]$ & $R(.519)<\sigma\le R(.55)$ & $.55$ & $2.22-3.39v$ & \\
$[.23,.40]$ & $R(.55)<\sigma\le R(.65)$ & $.65$ & $2.125-3.15v$ & \\
$[.23,.40]$ & $\sigma>R(.65)$ & $.96$ & $J_0$ & \\
$[.40,.72]$ & $\sigma\le R(.77)$ & $.77$ & $[1.82+.18(a-.40)/.32]/(1+b)$ & $0$\\
$[.40,.72]$ & $\sigma>R(.77)$ & $.96$ & $J_0$ & \\
\bottomrule\end{tabular}\end{adjustbox}}\par
\Needspace{4\baselineskip}\pdfbookmark[3]{Two marked entries for (32,9)}{h102}\headfour{Two marked entries for $(32,9)$}
Take $d_0=6.30,\ b_0=.354$ and put $J_0=1.66+.08(a-.30)$.\par
\par\noindent\makebox[\linewidth][c]{\small\renewcommand{\arraystretch}{1.23}\setlength{\tabcolsep}{5.5pt}\begin{adjustbox}{max width=.996\linewidth}\begin{tabular}{@{}lllll@{}}\toprule
Range of $a$ & Range of $\sigma$ & $B$ & $J$ & $w$\\\midrule
$[.23,.40]$ & $\sigma\le R(.55)$ & $.55$ & $1.885$ & $.50$\\
$[.23,.40]$ & $R(.55)<\sigma\le R(.65)$ & $.65$ & $1.82$ & \\
$[.23,.40]$ & $\sigma>R(.65)$ & $.93$ & $J_0$ & \\
$[.40,.72]$ & $\sigma\le R(.74)$ & $.74$ & $[1.82+.18(a-.40)/.32]/(1+b)$ & $0$\\
$[.40,.72]$ & $\sigma>R(.74)$ & $.93$ & $J_0$ & \\
\bottomrule\end{tabular}\end{adjustbox}}\par
In both tables the rows specifying $w$ use the usual criterion for two marked entries. The other rows use $e\ge e_0(B')$, where $R(B')$ is the left endpoint of the range of $\sigma$. Put\par
\eqblock{V=p(1-p)\frac M{M-1}\left(d_0-1-a^2-\frac{A^2}M\right).}
Take $z_0=.30$ in the main range, and for $(32,9)$ take $z_0=.35$. The inequality $\mathbf 1_{t>0}\ge t_+-t^2/4$ gives $g_1\ge\mu+e_0(B')-(V+\mu^2)/4>z_0$. Thus, using $\delta_{1a}\le1-g_1$, it suffices to verify\par
\eqblock{J(\mu+e_0(B'))-1-\lambda+Dz>0}
for $D=1-(1-a)J+\lambda$ or $2-(1+b)J+\lambda$ and $z=z_0$ or $1-b_0$.\par
Thus $a>.72$ in both ranges. The endpoint $r=3$ already follows by partition into four equal parts. Elsewhere $d\le7.25$ and $7/2<n/k<4$, so Lemma~\ref{newAthree} gives $c<.30$ in both cases.\par
\Needspace{6\baselineskip}\pdfbookmark[2]{B.5  A tail lemma for two marked entries}{h106}\phantomsection\label{locB.5}\headthree{B.5\quad A tail lemma for two marked entries}
This lemma is independent of Propositions~A and B. It uses (1), (A) and the two-label count and exchange inequality (b) of Section~A.3.\par
\Needspace{4.5\baselineskip}{\sffamily\bfseries\color{accent} \markid{B.1}{newBtail}Lemma B.1.} Suppose $k\ge9,\ 28/11\le r=(n-k)/k\le3$, the two largest entries of a zero-sum population are $1,a$, and\par
\eqblock{.66\le a\le1,\qquad c_{\rm true}:=\max_{\rm tail}w_i\le.355,\qquad d=\sum_i w_i^2\le7.25.}
If no $k$-sum vanishes, at least $\binom{n-1}{k-1}$ of the $k$-sums are positive. In particular these bounds exclude a strict counterexample.\par
{\sffamily\bfseries\color{accent} Proof.} Suppose a strict counterexample exists. We first give the calculations shared with Section~C.5. Only the conditions specified at each step are needed there.\par
\phantomsection\label{newBminimum}{\sffamily\bfseries\color{accent} Minimum and truncation.} Put $M=n-2,\ s=k-1,\ U=M-s,\ v=1/k,\ A=1+a,\ j=s/M,\ f=s/(M-1),\ C=j(1-f)$. Write the sum of a uniform sample of $s$ tail entries as $Z$ and the sum of a uniform sample of $k$ tail entries as $Y$. Set\par
\eqblock{\rho=U/k,\quad\lambda=s/(U+1),\quad h=A/(U-1),\quad
 W=1+Z,\quad \mu=1-jA,\quad e=\mathbb E W_-,\quad t=e/\mu,\quad P=\mathbb E W_+=\mu(1+t),}
\eqblock{g_1=\Pr(W>0),\quad g_a=\Pr(a+Z>0),\quad F=\Pr(Y>0),\quad
 R=\mathbb E(Z-h)_+,\qquad D=\sum_{\rm tail} w_i^2.}
The probability $g_1$ refers to sets containing the maximum and omitting $a$, and $e$ is the mean negative part on this same class. The earlier $g$ of Section~B.3 is the outside probability $g_{\rm out}$ of the main text. Here $F$ refers to sets omitting both marked labels.\par
Assume $\mu>0$ and let $-\sigma$ be the smallest tail entry. Conditional on its inclusion in $Z$, the mean of $W$ is $\mu-U(\sigma-A/M)/(M-1)$. The inclusion probability is $j$, so $e\ge j[U(\sigma-A/M)/(M-1)-\mu]$. As $e=\mu t$, this gives\par
\eqblock{\sigma\le B(t):=(\mu+\mu t/j)(M-1)/U+A/M .                                      \qquad\text{(T1)}}
\Needspace{4\baselineskip}\pdfbookmark[3]{Two improvements to the bound on the smallest tail entry}{h107}\headfour{Two improvements to the bound on the smallest tail entry}
The count with two marked entries and the corresponding truncation inequalities give\par
\eqblock{\rho F+g_1+g_a<1+\lambda e/a,\qquad (1+h)g_1\ge P-R,\quad
 (a+h)g_a\ge P-R-(1-a)g_1 .}
For the first inequality we used $\delta_{1a}\le e/a$ from \paperref{locA.3}{Section~A.3}. Suppose $\mathbb E Y_+\le \alpha(U-1)(1+h)F/(2k)$ with $\alpha\ge1$ and $\alpha(1+h)\le2(a+h)$. A uniform extension of $Z$ has conditional mean $(1-1/U)(Z-h)$, so Jensen's inequality gives $\rho F\ge2R/[\alpha(1+h)]$. When $2a+h-1>0$, the last two truncation bounds yield\par
\eqblock{(a+h)(g_1+g_a)\ge P-R+(2a+h-1)g_1\ge \frac{2(a+h)(P-R)}{1+h}.}
For the bound on $t$, add $\rho F$ to the resulting bound on $g_1+g_a$ and use $0\le R\le P$ to get a lower bound $2P/[\alpha(1+h)]$. For the bound on $g_1$, use only the first inequality in the display and $(a+h)\rho F\ge R$. With $2-\alpha(1+h)\lambda/a>0$ we obtain\par
\eqblock{t<\frac{\alpha(1+h)-2\mu}{\mu[2-\alpha(1+h)\lambda/a]},\qquad
 g_1<\frac{a+h-\mu}{2a+h-1}-
 \frac{\mu(1-\lambda(a+h)/a)}{2a+h-1}t.                                         \qquad\text{(T2)}}
We check the denominator conditions for each choice of parameters.\par
Apply the exchange inequality (b) to $Y$. To specify the parameters, given $B_0,D_0$ set\par
\eqblock{K=(r-2v)B_0+vA,\quad L=K+B_0,\quad E=D_0+B_0A .}
If $\sigma\le K,\ c_{\rm true}\le B_0,\ D\le D_0$ and the positive number $\theta$ satisfies\par
\eqblock{\theta^2-\frac{K-A+vE/L}{v(M-1)}\theta-\frac{K E}{Lv(M-1)}>0 ,              \qquad\text{(T3)}}
then $\mathbb E Y_+\le\theta F$. For Lemma~B.1 we have $\mu>0$, $2a+h-1>0$. First take $D_0=7.25-1-a^2,\ \theta=\alpha(U-1)(1+h)/(2k)$ and use the following two choices in order.\par
\par\noindent\makebox[\linewidth][c]{\small\renewcommand{\arraystretch}{1.23}\setlength{\tabcolsep}{5.5pt}\begin{adjustbox}{max width=.996\linewidth}\begin{tabular}{@{}lll@{}}\toprule
Step & $B_0$ & $\alpha$\\\midrule
1 & $.96$ & $1.09+.21(1-a)$\\
2 & $.58$ & $1+.15(1-a)$\\
\bottomrule\end{tabular}\end{adjustbox}}\par
At the first step $K^2>D_0$. At the second step $K$ exceeds the value obtained by substituting the first bound on $t$ from (T2) into (T1). Both steps satisfy (T3) and the conditions on $\alpha$. Relaxing (T2) after the second step gives\par
\eqblock{\begin{gathered}t<t_0=.1831+.34v-.44(1-a)-.25(r-28/11),\\
 g_1<G(t)=.56411+.104v-(.2646-.0235v)t,\qquad B(t)<1.20 .                                 \qquad\text{(T4)}\end{gathered}}
In particular, $t<.221-.44(1-a)$. If $t_0\le0$ we already have a contradiction.\par
\Needspace{4\baselineskip}\pdfbookmark[3]{A second moment bound on the tail sum of squares}{h108}\headfour{A second moment bound on the tail sum of squares}
\phantomsection\label{newBvariance}Write $u=1-g_1,\ x=\mathbb E W_-^2/\mu^2,\ T=\mathbb E W_+^2$. Applying (1) to $-W$ with $2\le s\le M/2$ yields $x\le x_*=t(t+f)/C$. Center the tail entries as $w_i+A/M$ and apply the exchange inequality \paperref{s3:Aneg}{(A$-$)} to $W$ with parameter $\mu H$. The following conditions suffice for this choice.\par
\eqblock{H\ge (j+t)(M-1)/U,\qquad H\mu\ge(1-j)(c_{\rm true}+A/M).}
By (T1) the first condition guarantees $H\mu\ge j(\sigma-A/M)$. One may also check this directly. Put $b=1/(MH)$, $H_1=(MH-1)/(M-1)$ and $z=\operatorname{Var}W/\mu^2$. Dividing (A$-$) by $\mu^2$ gives $zu\le(H_1+bz)(u+t)+t+x$. Provided $u-b(u+t)>0$, the identity $T/\mu^2=z+1-x$ yields\par
\eqblock{\frac{\operatorname{Var} W}{\mu^2}\le V_*(x):=
 \frac{H_1(u+t)+t+x}{u-b(u+t)},\qquad
 T\le T_*(x):=\mu^2[V_*(x)+1-x].                                                \qquad\text{(T5)}}
To see the dependence on $g_1$ and $x$, write\par
\eqblock{V_*(x)=\frac{H_1}{1-b}+\frac{H_1t/(1-b)+t+x}{(1-b)(1-g_1)-bt},\qquad
 \partial_x T_*=\frac{\mu^2[g_1+b(u+t)]}{u-b(u+t)}\ge0.}
Thus, for $MH>1$ and positive denominator, $V_*$ and $T_*$ are nondecreasing and convex in $g_1$ at fixed $x$. These conclusions and the variance identity in (T6) below apply for any such parameters. In Lemma~B.1 we have $M\ge30$, $H\ge j>.23$ and $g_1\le.576$, so $u-b(u+t)\ge .424-(.424+.221)/(30\cdot.23)>0$.\par
First take $H=.666$. The two conditions follow from (T4). Throughout $0\le t\le.221$, setting $g_1=.45$ gives $P^2-g_1 T_*(x_*)>0$, so Cauchy--Schwarz forces $g_1>.45$. On the other hand, the exact sampling variance for a finite population gives\par
\eqblock{D=\frac{M-1}{jU}\,[T+\mu^2(x-1)]+\frac{A^2}M
 \le\frac{M-1}{jU}\mu^2 V_*(x_*)+\frac{A^2}M <3.15 .                           \qquad\text{(T6)}}
For the last inequality, first substitute $.576-(.2646-.0235v)t$ for $g_1$ and then $t_0$ for $t$. The first substitution uses monotonicity of $V_*$ in $g_1$. For the second, after setting $u=.424+(.2646-.0235v)t$, the numerator of $V_*(x_*)$ is a quadratic with nonnegative coefficients and the denominator is positive and affine. The numerator of the derivative has constant term $.424[H_1+(1-b)(1+f/C)]>0$ and all its other coefficients are nonnegative.\par
Now take $D_0=3.15,\ B_0=.43,\ \theta=.915$ in (T3). We still have $K>B(t_0)$. Thus\par
\eqblock{\mathbb E Y_+\le.915 F .                                                        \qquad\text{(T7)}}
\Needspace{4\baselineskip}\pdfbookmark[3]{The third largest entry and a weighted sum over extensions}{h109}\headfour{The third largest entry and a weighted sum over extensions}
Fix $c=.17$. In the cases $c_{\rm true}\ge c$ and $c_{\rm true}\le c$ we derive separate bounds on $\rho F$. Let $S$ be the sampled $s$-set of tail labels and put $G_S=\mathbf 1_{W>0}$.\par
{\sffamily\bfseries\color{accent} \phantomsection\label{newBextension}Case 1, $c_{\rm true}\ge.17$.} Let $i$ be the label of the third largest entry, of value $c_{\rm true}$. Counting only sets containing $i$ among the $k$-sets of tail labels gives\par
\eqblock{\rho\,\mathbb E Y_+\ge
 \mathbb E\big[\mathbf1_{i\notin S}(Z+c_{\rm true})_+\big].}
Each set containing $i$ has a unique predecessor $S$ in this count, giving the ratio $\binom Mk/\binom Ms=\rho$. Conditional on $i\notin S$, the mean of $W$ is $\mu-f(c_{\rm true}+A/M)$. An exchange coupling using the fact that this entry is the largest in the tail gives the two bounds\par
$\mathbb E[W_-\mid i\notin S]\ge e$ and $\Pr(W>0\mid i\notin S)\le g_1$. Also $(Z+c_{\rm true})_+\ge W_+-(1-c_{\rm true})G_S$, so\par
\eqblock{\rho\mathbb E Y_+\ge(1-j)\big[P-(1-c_{\rm true})g_1-f(c_{\rm true}+A/M)\big].}
Since $g_1>.45>f$, we may replace $c_{\rm true}$ by $c$. Applying (T7) gives\par
\eqblock{\rho F\ge L_1=1.09(1-j)[P-(1-c)g_1-f(c+A/M)].                                   \qquad\text{(T8)}}
If the right side is negative the inequality is automatic.\par
{\sffamily\bfseries\color{accent} Case 2, $c_{\rm true}\le.17$.} If $t\le.09$, take $H=.52$. Using $g_1\le.576-.26t$ and (T5) gives $P^2>g_1T_*(x_*)$, contrary to Cauchy--Schwarz. Thus $t>.09$ and we take\par
\eqblock{H=(j+t)(M-1)/U .}
Both choices satisfy the two requirements for (T5), since $(j+.09)(M-1)/U<.52$ and $(j+.09)(M-1)\mu/U>(1-j)(c+A/M)$.\par
Put $p_i=\mathbb E[G_S\mathbf1_{i\notin S}]$. By an exchange coupling $p_i$ is nonincreasing in $w_i$, and the average of the $p_i$ is $(1-j)g_1$. On the labels with $w_i\le0$ the quantity $w_i^2-cw_i$ is nonnegative and nonincreasing in $w_i$. On the remaining labels it is nonpositive. Thus after sorting the $w_i$ in increasing order, every initial segment of the sequence $w_i^2-cw_i$ has average at least the overall average $(D+cA)/M>0$. Summation by parts gives\par
\eqblock{\sum_i p_i(w_i^2-cw_i)\ge(1-j)g_1(D+cA).}
Substituting $\sum_i p_iw_i=-Ag_1-P+g_1$ yields\par
\eqblock{\mathbb E\,G_S\sum_{i\notin S}w_i^2\ge (1-j)g_1D-c(P-g_1+jAg_1).}
Set $B=B(t)$. For each unselected label $i$ we have\par
\eqblock{G_S(B+w_i)(Z+w_i)\le(B+c)(Z+w_i)_+ .}
Sum over unselected labels and take expectations. Using the preceding bounds and the identity in (T6) gives\par
\eqblock{\begin{aligned}
 \mathcal L={}&[B(U-1)-A-c](P-g_1)-T+2P-g_1-A(B+cj)g_1\\
 &+\frac{g_1}{f}[T+\mu^2(x-1)]+(1-j)A^2g_1/M\\
 \le{}&U(B+c)\,\mathbb E Y_+ .
 \end{aligned}}
Put $m=.166+.3v+2.3t<.708$. From $.915m(B+c)<1$ and (T7) we get\par
\eqblock{\rho F\ge L_2=mv\mathcal L .                                                    \qquad\text{(T9)}}
\Needspace{4\baselineskip}\pdfbookmark[3]{A common quadratic inequality}{h110}\headfour{A common quadratic inequality}
Take $q>1-a$. On $0<W\le1-a$ we have $(W-q)^2\ge(q+a-1)^2$, so\par
\eqblock{g_a\ge g_1-\frac{T-2qP+q^2g_1}{(q+a-1)^2}.}
Thus in each case we must have\par
\eqblock{J:=2g_1-\frac{T-2qP+q^2g_1}{(q+a-1)^2}-1-\lambda\mu t/a+L_i<0.                  \qquad\text{(T10)}}
In the first case take $q=.91+1.35t,\ H=.666$. In the second take $q=.698+1.06v+1.65t$ and the value of $H$ used in deriving (T9).\par
In both cases setting first $T=T_*(x)$ and then $x=x_*$ in (T10) can only decrease the left side. This is immediate in the first case. In the second case the coefficient of $T$ is\par
\eqblock{A(g_1)=-1/(q+a-1)^2+mv(g_1/f-1).}
Since $q<1.19,\ v\le1/9,\ f>.23,\ m<.708$, even at $g_1=1$ we have $A(1)<-.44$. Moreover, $T_*'(x)=\mu^2[g_1+b(u+t)]/[u-b(u+t)]\ge\mu^2g_1$ and $mv/f<.35$, justifying the second substitution as well.\par
After substitution the left side is concave in $g_1$. Indeed, $T_*(x_*)$ is a constant plus a nonnegative constant divided by $g_*-g_1$, where $g_*=1-bt/(1-b)\le1$. On multiplication by $A(g_1)$ the numerator of the term with a pole becomes the original nonnegative constant times $A(g_*)<0$, while all other terms are affine. The first case is similar. Thus we need only consider $g_1=.45$ and $g_1=G(t)$. Write the expression after substituting $T_*(x_*),x_*$ as $J_*$. In the first case both endpoints give $J_*>0$, a contradiction. In the second case the following inequality holds at both endpoints and therefore throughout the interval of $g_1$.\par
\eqblock{J_* > -.00095 +.15(1-a)+.15(r-28/11)+.014v+
 4(t-.184+.09v)^2+.14(G(t)-g_1).                                                    \qquad\text{(T11)}}
We now examine the two smallest entries in the narrow range that remains. This step uses the slack in passing from (T10) to (T11).\par
\Needspace{4\baselineskip}\pdfbookmark[3]{The smallest entry is close to its conditional mean bound}{h111}\headfour{The smallest entry is close to its conditional mean bound}
From $J_*<0$ and (T11) we obtain\par
\eqblock{\begin{gathered}
 .993<a\le1,\qquad 28/11\le r<2.552,\qquad v<.068,\qquad .168<t<.20,\\
 G(t)-.007<g_1<G(t),\qquad .50<g_1<.53 .
 \end{gathered}                                                                   \qquad\text{(T12)}}
The lower bound on $t$ follows from $.014v+4(t-.184+.09v)^2<.00095$. When $t\le.168,\ 0\le v\le.068$ the left side is at least $4\cdot.016^2$. We are still in the case $c_{\rm true}\le.17$.\par
To specify the parameters of (T5), write $H=(j+t)(M-1)/U$ and, when needed, indicate the dependence of $T_*,V_*$ on $H,g_1$ explicitly. We first prove\par
\eqblock{B(t)-.008<\sigma\le B(t).                                                       \qquad\text{(T13)}}
Suppose instead that $\sigma\le B(t)-.008$. In (T5) we can decrease the exchange parameter from $H$ to $H'=H-.008j/\mu$, since $j(\sigma-A/M)\le\mu H'$ and $H'>.58$, which exceeds $(1-j)(.17+A/M)/\mu$. For $\xi\in[H',H]$ put $b_\xi=1/(M\xi)$. Differentiation gives\par
\eqblock{\frac{\partial T_*(x_*;\xi,g_1)}{\partial \xi}=
 \frac{\mu^2(u+t)}{u-b_\xi(u+t)}
 \left(\frac M{M-1}-\frac{b_\xi}{\xi}V_*(x_*;\xi,g_1)\right).}
In the range (T12) we have $j,f>.27,\ \mu>.43,\ .58<\xi<.68,\ b_\xi<.51v$ and $V_*(x_*;\xi,g_1)<2.9$. For the latter bound, note that $x_*<.52,\ u\in[.47,.50]$. The numerator in (T5) is at most $.68\cdot.70+.20+.52$ and the denominator exceeds $.47-.51\cdot.068\cdot.70$. Thus the displayed derivative is at least $1.33\mu^2(1-2.6v)$. Also by (T12),\par
\eqblock{-A(g_1)\ge1/q^2-mv(G(t)/f-1)>.93-3v .}
Keep $B(t)$ in (T9) and change only the exchange parameter in (T5). Then $J_*$ increases by at least\par
\eqblock{.008\cdot(.93-3v)\cdot.43\cdot.27\cdot1.33(1-2.6v)>.00095-.014v .}
This contradicts (T10) and (T11), proving (T13).\par
Set $\Delta T=T_*(x_*;H,g_1)-T$ and $\Delta x=\mu^2(x_*-x)$. Since $g_1>.50$, (T5) gives $\Delta T\ge\Delta x\ge0$. Using $m<.647$ and (T12) we obtain\par
\eqblock{.00095>J-J_*=-A(g_1)\Delta T-mvg_1\Delta x/f
 \ge(.93-3v-mvg_1/f)\Delta T\ge.635\Delta T .}
Hence $\Delta T+\Delta x<.003$. Write $g_L=G(t)-.007$. By (T6),\par
\eqblock{D>D_L:=\frac{M-1}{jU}\left[\mu^2V_*(x_*;H,g_L)-.003\right]+\frac{A^2}M.          \qquad\text{(T14)}}
\Needspace{4\baselineskip}\pdfbookmark[3]{The second smallest entry is also substantially negative}{h112}\headfour{The second smallest entry is also substantially negative}
Write $-\sigma_2$ for the second smallest entry. We prove $\sigma_2>.80$. Conditional on $S$ avoiding the smallest entry, denote $W$ by $W_0$ and put\par
\eqblock{M_0=M-1,\quad U_0=U-1,\quad j_0=f,\quad f_0=s/(M_0-1),\quad
 \bar\mu_0=1-f(A-B(t)).}
Then $\mathbb E W_0=1-f(A-\sigma)\le\bar\mu_0$. From $\sigma>B(t)-.008$ and $.957<B(t)<1.11$ we also have $\mathbb E W_0>.65$. Conditional on inclusion of the smallest entry, the expectation of the negative part is at least the negative of the mean. Thus\par
\eqblock{\mathbb E(W_0)_-\le f(B(t)-\sigma)<e_0=.008 f,\qquad
 \Pr(W_0\le0)\ge u_0=1-G(t)/(1-j).}
The second moment bound for the positive part gives $\mathbb E(W_0)_-^2\le x_0=e_0(e_0+f_0\bar\mu_0)/(j_0(1-f_0))$.\par
If $\sigma_2\le.80$, apply the exchange inequality (A$-$) to $W_0$ with parameter $H_0=.80f$. Here $H_0$ is the unnormalized parameter, before division by the conditional mean. It is large enough because\par
\eqblock{j_0(\sigma_2-(A-\sigma)/M_0)\le H_0,\qquad
 (1-j_0)(.17+(A-\sigma)/M_0)\le H_0 .}
In the unnormalized form of (T5), we have $(M_0H_0-\mathbb E W_0)/(M_0-1)\le H_0$. Hence\par
\eqblock{\operatorname{Var}(W_0)\le
 V_U=\frac{H_0(\bar\mu_0 u_0+e_0)+\bar\mu_0 e_0+x_0}
 {u_0-(\bar\mu_0 u_0+e_0)/(M_0H_0)}.}
To justify the substitutions, divide both parts of the fraction by the actual failure probability before bounding its reciprocal by $1/u_0$. By (T12) we have $G(t)<.53$ and $j<.283$, so $u_0>1-.53/(1-.283)>.26$. Also $v<.068$ implies $M_0H_0=.80(k-1)\ge11.2$. Since $\bar\mu_0\le1$ and $e_0\le.008$, the denominator displayed above satisfies\par
\eqblock{u_0-\frac{\bar\mu_0 u_0+e_0}{M_0H_0}\ge u_0-\frac{u_0+.008}{11.2}>.235.}
On the other hand, (T14) and the sampling variance formula give\par
\eqblock{\operatorname{Var}(W_0)>
 V_L=\frac{j_0U_0}{M_0-1}\left[D_L-B(t)^2-\frac{(A-B(t))^2}{M_0}\right].}
Here $\sigma^2+(A-\sigma)^2/M_0$ increases on the interval (T13). Throughout (T12) we have $V_L>V_U$, a contradiction. Therefore $\sigma_2>.80$.\par
\Needspace{4\baselineskip}\pdfbookmark[3]{Conditioning on the two smallest entries}{h113}\headfour{Conditioning on the two smallest entries}
Put $d_s=A-\sigma-\sigma_2$. We use the following fact repeatedly. Suppose $2\le l\le N/2$. From a population of $N$ real numbers, sample $l$ entries uniformly and add a constant to their sum to obtain $X$. If $\mathbb E X\ge0$ and $X$ is not identically zero, the second moment bound for the positive part and Cauchy--Schwarz give\par
\eqblock{\Pr(X>0)\ \ge\
 \frac{\frac lN(1-\frac l{N-1})}{1-\frac l{N-1}\mathbb E X/\mathbb E X_+}.
                                                                                \qquad\text{(T15)}}
Every sum to which we apply this bound is a $k$-sum in the original population and is nonzero in a strict counterexample.\par
If $d_s\le0$, the conditional mean of $Y$ given that both smallest entries are avoided is nonnegative. By (T15),\par
\eqblock{\rho F\ \ge\ \rho\,\frac{(M-k)(M-k-1)}{M(M-1)}
 \frac{k}{M-2}\left(1-\frac{k}{M-3}\right)>.23 .}
Meanwhile (T12) gives $.504<P<.555$ and $T\le T_*(x_*;H,G(t))<.70$. Hence\par
$g_a\ge[P-(1-a)g_1]^2/T>.35$, contradicting $g_1>.50$ and $\rho F+g_1+g_a<1+\lambda e/a<1.04$. We may therefore assume $d_s>0$.\par
Let $\mathcal E$ be the event that $S$ contains the second smallest entry and avoids the smallest, and let $\mathcal O$ be the event that both are avoided. Put\par
\eqblock{p=\Pr(\mathcal E)=jU/(M-1)>.19,\qquad
 p_0=\Pr(\mathcal O)=(1-j)(U-1)/(M-1)>.51,}
\eqblock{I=(s-1)/(M-2),\quad I'= (s-1)/(M-3),\quad
 I_0=s/(M-2).}
We have $I,I_0<.30,\ I'>.25,\ I(1-I')>.184$. On $\mathcal E$,\par
\eqblock{\nu=\mathbb E[W\mid\mathcal E]=1-\sigma_2-I d_s
 \ge(1/2-I)d_s>0,\qquad
 \nu\le1-.80-I(A-B(t)-.80)<.18 .}
Moreover, $\mathbb E[W_-\mid\mathcal E]\le(1-j)e_0/p=.008$.\par
If $\nu\le.05$, then $d_s<.25$, so $\mathbb E[W\mid\mathcal O]=1-I_0d_s>.925$. Conditional on $\mathcal E$ apply the second moment bound for the positive part to $W,-W$ separately and add the two inequalities to obtain\par
\eqblock{\operatorname{Var}(W\mid\mathcal E)\le
 \mathbb E[W^2\mid\mathcal E]\le \frac{.058^2+.008^2}{.184}.}
The remaining samples under the two conditions come from the same population. Thus the ratio of the conditional variances satisfies\par
$\operatorname{Var}(W\mid\mathcal O)/\operatorname{Var}(W\mid\mathcal E)=I_0(1-I_0)/(I(1-I))<1.2$\par
when the variances are nonzero. If both vanish, use the corresponding weak inequality directly. By Chebyshev's inequality and (T15),\par
\eqblock{g_1>.51\left(1-\frac{1.2(.058^2+.008^2)}{.184\cdot.925^2}\right)+.19\cdot.184>.53,}
contrary to (T12).\par
Finally, suppose $.05<\nu<.18$. On $\mathcal E$ apply (T15) to $W-(1-a)$ and denote its conditional probability of being positive by $g'$. The conditional expectation of its positive part is at most $\nu+.008$, so\par
\eqblock{g'\ge\frac{.184}{1-.25(\nu-.007)/(\nu+.008)} .}
In deriving (T10) we dropped a squared deviation on $W>1-a$. Retaining its contribution within $\mathcal E$ and applying Jensen's inequality increases the original lower bound for the count by at least\par
\eqblock{\frac{\mathbb E[(W-q)^2\mathbf1_{\mathcal E}\mathbf1_{W>1-a}]}{(q+a-1)^2}
 \ \ge\ \frac{.19(.97g'-\nu-.008)^2}{1.11^2g'} .}
Here $.97<q<1.11$ and $.97g'>\nu+.008$. For $.05<\nu\le.12$ we have $g'>.225$, and for $.12\le\nu<.18$ we have $g'>.236$. In the respective ranges the right side is increasing in $g'$. Substitution of the two lower bounds and the corresponding upper bounds on $\nu$ gives\par
\eqblock{\frac{.19(.97\cdot.225-.128)^2}{1.11^2\cdot.225}>.00558,\qquad
\frac{.19(.97\cdot.236-.188)^2}{1.11^2\cdot.236}>.00109 .}
Both quantities exceed $.00095$. Adding this contribution to the lower bound in (T11) yields a positive value, the final contradiction. This proves the lemma.\par
\Needspace{18\baselineskip}\pdfbookmark[3]{Sign checks for rational functions}{h114}\headfour{Sign checks for rational functions}
The script \texttt{tailun.py} uses the common module \texttt{poly.py}. Take $r\in[28/11,3],\ v\in[0,1/9],\ a\in[.66,1]$. For the Cauchy--Schwarz comparisons based on (T5) use $t=.221z$ or $t=.09z$ with $0\le z\le1$. To check (T10) in the first case use $t=[.221-.44(1-a)]z$. In the second case verify (T11) by dividing $[.09,.221]$ into five intervals at $.17,.177,.184,.192$. Starting with (T12), use $r\in[28/11,2.552],\ v\in[0,.068],\ a\in[.993,1],\ t\in[.168,.20]$ directly. In the script $M,U$ denote the quantities $M,U$ of the text divided by $k$, and the variable \texttt{Z} represents $V_*(x_*)$. All parameter ranges are continuous.\par
\Needspace{13\baselineskip}\pdfbookmark[2]{B.6  Completing the proof}{h115}\phantomsection\label{locB.6}\headthree{B.6\quad Completing the proof}
Use the four rows of the \paperref{locB.1}{table in Section~B.1}. The bounds on $\beta,d$ and $a$ from Section~B.3 meet the hypotheses of Section~B.4. In particular $.348>.325+.22/11$ in row~IV and $.3587>.354$ in row~III. Hence $a>.72$, $c<.30$ and $d\le7.25$ in all four rows, contradicting Lemma~\ref{newBtail}. Section~B.1 covers $(25,7)$ and $(50,14)$, and Proposition~A covers $n/k\ge18/5$. This proves Proposition~B.\par
\clearpage\def\where{Appendix C\quad Two deletions and the third moment}\phantomsection\label{appC}
\Needspace{6\baselineskip}\pdfbookmark[1]{Appendix C. Two deletions for ratios at least 7/2}{h116}\headtwo{Appendix C\quad Two deletions for ratios at least $7/2$}
\Needspace{4.5\baselineskip}{\sffamily\bfseries\color{accent} Proposition C.} If $2n\ge7k$, then $Q(n,k)=k/n$.\par
We reduce the last case to two large positive weights and two negative weights. Deleting the latter one at a time will give incompatible bounds on the same conditional probability.\par
\Needspace{6\baselineskip}\pdfbookmark[2]{C.1 Equality, the integer gap and strategy}{h117}\phantomsection\label{locC.1}\headthree{C.1 Equality, the integer gap and strategy}
\Needspace{4\baselineskip}\pdfbookmark[3]{C.1.1 A direct argument for equality}{h118}\phantomsection\label{locC.1.1}\headfour{C.1.1 A direct argument for equality}
For $2n=7k$ write $n=7h,\ k=2h$. By the seven-label count in Section~2.1 and Lemma~2.1 of the main text, $Q(7h,2h)\ge Q(7,2)\ge2/7$. The one-point star gives equality.\par
\Needspace{4\baselineskip}\pdfbookmark[3]{C.1.2 Integer constraints in the open interval}{h119}\phantomsection\label{locC.1.2}\headfour{C.1.2 Integer constraints in the open interval}
Suppose Proposition C fails and choose a counterexample with $k$ minimal. By \paperref{appB}{Appendix~B} and Section C.1.1, $7/2<n/k<39/11$. Thus
\eqblock{k=11(2n-7k)+2(39k-11n)\ge13,\qquad Q(n-3,k-1)\ge\frac{k-1}{n-3},}
where the second assertion follows by minimality since $2(n-3)>7(k-1)$. Apply the strict reduction of Section~2.1 separately to each population. Put
\eqblock{v=1/k,\quad \delta=\frac{2n-7k-1}{2k},\quad r=(n-k)/k=5/2+v/2+\delta<28/11.}
For the rational comparisons we allow $(\delta,v)$ to vary over $[0,1/22]\times[0,1/13]$, interpreting the scaled expressions at $v=0$ by continuity. Sampling statements concern only the original integer pairs.\par
The obstruction is illustrated by $1,1,-1,-1$ with all remaining weights zero. As $k/n\to p=2/7$ and $k\to\infty$, the probability of a strictly positive sum tends to $p(1-p)(2-3p(1-p))=p-6/2401$ by asymptotic independence. The zero sums matter here (see also~\cite{WL}). In Sections C.5--C.6 the two deletions force $g_1<.534$ and $g_1>.545$ for the success probability given inclusion of the maximum and omission of the second largest weight.\par
\Needspace{4\baselineskip}\pdfbookmark[3]{C.1.3 Notation}{h120}\phantomsection\label{locC.1.3}\headfour{C.1.3 Notation}
We use the notation of \paperref{locB.1}{Section~B.1} for $N,r,v,p,q,\ell,L,Q_0,s,j,G,C,C_o,R_0,J$ and the inequalities \paperref{s3:ikt}{(1)}, \paperref{s3:A}{(A)} and \paperref{s3:Aneg}{(A$-$)} of Section~3.2.\par
\Needspace{6\baselineskip}\pdfbookmark[2]{C.2 A uniform bound in the complement of a failed set}{h121}\phantomsection\label{locC.2}\headthree{C.2 A uniform bound in the complement of a failed set}
\Needspace{4.5\baselineskip}{\sffamily\bfseries\color{accent} Proposition.} Suppose $k\ge13$ and $5/2<N/k\le28/11$. Then\par
\eqblock{Q(N,k)\ge .702\,\frac{k}{N}.}
Write $n=N+k$ and use \paperref{locB.2.1}{Section~B.2.1} with local ratio $r=(N-k)/k=3/2+v/2+z$. Integrality gives $2N-5k\ge1$, so $z=(2N-5k-1)/(2k)$ lies in $[0,1/22]$ as in Section~C.1.2. The $z$ in $Y(a)$ is local to that formula.\par
\Needspace{4\baselineskip}\pdfbookmark[3]{General estimates}{h122}\headfour{General estimates}
Use the two scales of \paperref{locB.2.1}{Section~B.2.1}. First set $\mathbb E F_+=pQ_0$ and use $x,y,D,\beta_0,g_0,Y(a)$ to constrain the extreme weights. After proving $ra>\max(B,M_0)$, rescale the maximum to $1$ and use $e(g),E(g),H(g,A)$ and the bound on the second largest weight from that section. If $\beta>s$, exchanging in the minimum within the star as in \paperref{locB.2.2}{Section~B.2.2} gives\par
\eqblock{B\le \frac v{1-v}+\frac{(1-s)e}{s(\beta-s)}. \qquad\text{(D)}}
\Needspace{4\baselineskip}\pdfbookmark[3]{C.2.1 The complement bound and a small population}{h123}\phantomsection\label{locC.2.1}\headfour{C.2.1 The complement bound and a small population}
Suppose there is a strict counterexample. Thus after the reduction a uniform $k$-sum $F$ is positive with probability less than $\mu=\tau/(1+r)$. Put $h=N-2k$. The complement of each negative set containing the maximum has $k+h$ labels and strictly positive total. Center the weights in this complement, reverse their signs and apply a nonnegative-sum bound to a uniform $h$-sum. Passing to complements gives a proportion at least $Q(k+h,h)$ of strictly positive $k$-sums in the original complement. If $Q(k+h,h)\ge c_0h/(k+h)$, the parameters in \paperref{locB.2.1}{Section~B.2.1} may be chosen as follows.\par
\eqblock{c=c_0(r-1),\qquad \beta_0=\frac{1-\tau}{1-c},\qquad g_0=c\beta_0/r.}
We have $h>k/2$ and $17/6\le(k+h)/h<3$. If $h\ge8$, the last row of the auxiliary table in \paperref{locA.1}{Section~A.1} gives $c_0=.706$. If $h=7$, then $k=13$, so we only need the same constant at $(20,7)$.\par
For this purpose work temporarily with $(N,k)=(20,7)$ and $r=13/7,\ v=1/7,\ \tau=.706$. The inner complement has 13 labels. If its weights are constant the conclusion is immediate. Otherwise center the weights, reverse signs and apply (1) of \paperref{locA.1}{Section~A.1} and the Cauchy--Schwarz inequality to six-sums, taking $c_0=(1-v)/(r-v)=1/2$. First normalize $\mathbb E F_+=pQ_0$ and denote the maximum by $a$ and the minimum by $-B$. Since $B\le1$ and\par
\eqblock{Q_0/\tau>\ell+(\mu+qv\ell)(Q_0/\tau+Y_*),}
the shifted exchange inequality (A) gives a contradiction if $ra\le1$. Thus $ra>1$. Rescale to maximum 1 and take $M_0=1,\ H_0=\ell(r/M_0-1)$. Here and below $m$ is the conditional mean of a successful sum outside the star, $g$ is the success probability outside the star, and $e$ is the expected negative part within the star. From\par
\eqblock{0\le (1-v/r)e\le(m-r)g+\ell+\tau-1,\qquad g>g_0}
we obtain $m>1.23$, and for $m\le1.40$ we have $g<.163$. The concave function $H(g,A)$ must be nonpositive. Yet for $1.23\le m\le1.40$ it is strictly positive at both endpoints $g=0,.163$, and for $m\ge1.40$ it is strictly positive at both endpoints $g=0,H_0/m$. Since $mg<H_0$ this is impossible. We have proved $Q(20,7)\ge .706\cdot7/20$.\par
\Needspace{4\baselineskip}\pdfbookmark[3]{C.2.2 The two smallest weights and rescaling}{h124}\phantomsection\label{locC.2.2}\headfour{C.2.2 The two smallest weights and rescaling}
Return to the proposition of this section and take $\tau=.702,\ c_0=.706$. Normalize $\mathbb E F_+=pQ_0$. Use the quantities $x,y,D=x+y,x_0=Q_0/\tau$ from \paperref{locB.2.2}{Section~B.2.2} and put\par
\eqblock{W=.82-v,\qquad M_0=.86-v,\qquad T=.835 .}
We claim that $ra>\max(B,M_0)$. For $ra,B\le W$ the inequalities\par
\eqblock{x_0>\ell W+(\mu+qv\ell/W)(x_0+Y_*),\qquad \mu+qv\ell/W<1}
contradict (A). In the remaining range first suppose $ra\le B,\ W\le B\le1$. Then\par
\eqblock{D>D_0=\frac{x_0-\ell B}{\mu+qv\ell/B}.}
Write $-B_2$ for the second smallest weight. Let $X'$ and $Y'$ denote the uniform $k$-sums conditional on including or avoiding the minimum, respectively. Further conditioning $Y'$ on inclusion of the second smallest weight gives $Z$. Put\par
\eqblock{\eta=1-j,\quad f=(1-v)/(1+r-3v),\quad C_s=f(r-2v)L,\quad V_s=f(r-v)L,\quad
\sigma=jB-\eta B_2 .}
Thus $\mathbb E Z=\sigma$. Let $e'=\mathbb E(X')_+$ and $P=\Pr(Y'>0)\le\tau/r$. Replacing the second smallest weight in $Z$ by the minimum gives the distribution of $X'$ conditional on omitting the second smallest weight, an event of probability $Q_0$. Also $\Pr(Z>0)\le P$, since forcing the second smallest weight into $Y'$ cannot increase the sum. Hence $\mathbb E Z_-\le e'/Q_0+(B-B_2)P-\sigma$. On the other hand, $\mathbb E(Y')_-=\ell(1-B-e'/Q_0)$ and the second smallest weight is selected in $Y'$ with probability $\ell$, so $\mathbb E Z_-\le1-B-e'/Q_0$. For $\mathbb E Z_-$ we may thus use either the average of the two bounds or a relaxation of the second bound, giving respectively\par
\eqblock{z_1=\big(1-B+(B-B_2)\tau/r-\sigma\big)/2,\qquad z_2=1-B.}
The bound $z_2$ also gives $B_2\le1/\eta-B$. Apply (1) to $\pm Z$, add the inequalities and substitute $D_0$ to get\par
\eqblock{C_s\{V_s[D_0-B^2-B_2^2-vL(B+B_2)^2]+\sigma^2\}
 < z_i^2+(z_i+\sigma)^2-f\sigma^2 .}
Suppose $B_2\ge TB$. For $B\ge.92$ this contradicts $\eta(1+T)B>1$. For $W\le B\le.85$ use $z_1$ and restrict $B_2$ to $[TB,B]$. For $.85\le B\le.92$ use $z_2$ and restrict $B_2$ to $[TB,1/\eta-B]$, with an immediate contradiction if this interval is empty. In both cases the left side minus the right side is a concave quadratic, strictly positive at both endpoints. Thus $B_2<TB$.\par
Use $x',S',R,P_*(e'),\theta,h'$ and the shifted exchange inequality for $Y'$ in \paperref{locB.2.2}{Section~B.2.2}. In particular $x'\ge x-S'$, $\eta D\le x'+R$ and $P\le P_*(e')$. Split $0\le e'\le E'=Q_0(1-B)$ at $.16E'$ and take $u=U\ell B$.\par
\par\noindent\makebox[\linewidth][c]{\small\renewcommand{\arraystretch}{1.23}\setlength{\tabcolsep}{5.5pt}\begin{adjustbox}{max width=.996\linewidth}\begin{tabular}{@{}lll@{}}\toprule
Condition & $U$ & Upper bound on $D$ for $0\le e'\le.16E'$\\\midrule
$ra\le.915 B$ & $.916-.56v$ & $x+Y_*$\\
$.915 B\le ra\le B$ & $1-1.20v$ & $x+Y(.915 B/r)$\\
\bottomrule\end{tabular}\end{adjustbox}}\par
Each row satisfies $u\ge\max\{(1-\ell)(a-v\ell B),\ell(TB+v\ell B)\}$. The second uses the strict decrease of $Y(w/r)$ on $0\le w\le1$. For $.16E'\le e'\le E'$ both rows use $D\le(x'+R)/\eta$. Since\par
\eqblock{\ell>\frac G\eta\left(\frac{\tau}r+\frac{v\ell^2}u\right),}
we may replace $x'$ by $x_0-S'$ in the shifted exchange inequality and replace $x$ by $x_0$ in the bound for $D$ on the first interval. For $\Pr(Y'>0)$ use either zero or the secant through the endpoint values of its upper bound $P_*(e')$. In both intervals the resulting right side minus the left side is convex. Evaluating at both endpoints of each interval gives strictly negative values in every case, a contradiction. Thus $ra>\max(B,W)$. Finally, for $W\le w=ra\le M_0$ the inequality\par
\eqblock{x_0>\ell w+(\mu+qv\ell/w)\big(x_0+Y(w/r)\big)}
contradicts (A), proving $ra>\max(B,M_0)$.\par
\Needspace{4\baselineskip}\pdfbookmark[3]{C.2.3 The mean of a positive sum outside the star}{h125}\phantomsection\label{locC.2.3}\headfour{C.2.3 The mean of a positive sum outside the star}
Rescale to maximum 1, denote the second largest weight by $b$ and write $-B$ for the new minimum. We still have $\beta>\beta_0>s,\ g>g_0$. Set\par
\eqblock{m_0=.52+1.80v,\quad H_0=\ell(r/M_0-1),\quad
e(g)=\frac{(m-r)g+\ell+\tau-1}{1-v/r}.}
First we show $m>m_0$. For $v\le.04$ this follows from $(r-m_0)g_0>\ell+\tau-1$ and $0\le e\le e(g)$. If $v\ge.04$ and $m\le m_0$, then $e\le[(m_0-r)g_0+\ell+\tau-1]/(1-v/r)$. Substitute this upper bound and $\beta_0$ into the estimate for the second largest weight and (D) of this appendix to get $b<.08,\ B<.23$. Each coordinate except the largest satisfies $(w_i+.23)(.08-w_i)\ge0$, and together they sum to $-1$. Write $d$ for the rescaled sum of squares. The second moment within the star and Cauchy--Schwarz give\par
\eqblock{(1+r)\ell+\frac{Q_0\beta_0}{j(1-\beta_0)}
 \le d\le1+.23-.08+(N-1)\cdot.23\cdot.08 .}
The lower endpoint strictly exceeds the upper one, a contradiction.\par
We use the concavity of $H(g,A)$ again. For $m\ge1.60$ both endpoint values at $g=0,H_0/m$ are strictly positive. For $1.50\le m\le1.60$ both endpoint values at $g=0,.20$ are strictly positive. Since $mg<H_0$ this implies $m<1.60$, and for $m\ge1.50$ we have $g>.20$. Applying (1) to the positive part of the star sum and using Cauchy--Schwarz gives\par
\eqblock{\tau-rg>1-\beta\ge\frac{C(Q_0+e)}{(1-j)Q_0+e},\qquad
e\le\frac{(1.60-r)\mu+\ell+\tau-1}{1-v/r}.}
Hence $g<.25$. For $g\ge.15$ the condition $e(g)\ge0$ also forces $m>.80$.\par
\Needspace{4\baselineskip}\pdfbookmark[3]{C.2.4 The final exchange}{h126}\phantomsection\label{locC.2.4}\headfour{C.2.4 The final exchange}
The following table covers the remaining region.\par
\par\noindent\makebox[\linewidth][c]{\small\renewcommand{\arraystretch}{1.23}\setlength{\tabcolsep}{5.5pt}\begin{adjustbox}{max width=.996\linewidth}\begin{tabular}{@{}lllll@{}}\toprule
Row & $m$ & $g_*$ & $g^*$ & $u$\\\midrule
1 & $[m_0,1.10]$ & $g_0$ & $.15$ & $.808m-.294-1.05v$\\
2 & $[1.10,1.30]$ & $g_0$ & $.15$ & $.73m-.25-.6v$\\
3 & $[1.30,1.50]$ & $g_0$ & $.15$ & $.65m-.18$\\
4 & $[.80,1.50]$ & $.15$ & $.25$ & $.43m-.092$\\
5 & $[1.50,1.60]$ & $.20$ & $.25$ & $.57m-.35$\\
\bottomrule\end{tabular}\end{adjustbox}}\par
Take $\beta_*=1-\tau+rg_*$. In the first four rows use $e_*=e(g_*)$, and in the last take\par
\eqblock{e_*=\frac{(m-1.50)g^*+\ell+\tau-1}{1-v/r}.}
Thus $\beta\ge\beta_*,\ e\le e_*$. We have $(1-\ell)(b+v\ell)<u$ by $b\le1$ in row 3 and by the second largest weight estimate elsewhere. For the minimum, use (D) in rows 1, 4 and 5 and the conditional mean bound $e\ge srL(B-1)$ for samples containing the minimum in rows 2 and 3. In every case $\ell(B-v\ell)<u$. If the value of $e_*$ substituted above is negative, this already contradicts $e\ge0$. In the sign test for the second largest weight we first clear the denominator containing $e_*$, which is positive whenever the bound is applied.\par
Thus $u$ is an admissible parameter for the shifted exchange outside the star. Put $D_u=1+(m+\ell)v\ell/u$. Each row has $1-\mu D_u>0$. The last exchange inequality in \paperref{locB.2.2}{Section~B.2.2} requires\par
\eqblock{(1-gD_u)m^2-D_u(E(g)-J-\ell^2)-u(L/\ell)(m+\ell)+\ell(1-vL)m-vL\ell^2\le0 .}
But the left side is concave in $g$ and strictly positive at $g_*,g^*$ in each row. This contradiction proves the proposition.\par
The file \texttt{aux350.py} checks the rational expressions in this section. The ranges of $z,v$ are as specified at its start. A closed interval $[a(v),b(v)]$ depending on $v$ is parametrized by $a(v)+(b(v)-a(v))w,\ 0\le w\le1$. Each check thus involves at most three real variables.\par
\Needspace{6\baselineskip}\pdfbookmark[2]{C.3 Sum of squares and second largest weight in the original population}{h127}\phantomsection\label{locC.3}\headthree{C.3 Sum of squares and second largest weight in the original population}
Return to $N=n$. Write $r=(n-k)/k=5/2+v/2+\delta$ with $0\le\delta\le1/22,\ 0<v\le1/13$ and set $\eta=1-v/r$. Section C.2 gives the proportion $\tau/r$ in the complement of a failed set. We use the following common parameters in the spectral bound.\par
\eqblock{\begin{gathered}
\tau=.702,\quad \kappa=.60,\quad b_0=.322+.27v,\quad
S=.7001-.534v-.069\delta,\quad \alpha=1+.299v+.19v^2,\\
\omega=(1/r-1/r^2)/2+.162v+.2v^2.
\end{gathered}}
Substitution into the argument of \paperref{locB.3}{Section~B.3} gives\par
\eqblock{\beta>b_0,\qquad d<6.70,\qquad a\le .76\ \Longrightarrow\ d<6.10,\qquad a>.23.}
Here $a$ is the second largest weight after the maximum is scaled to 1, $d$ is the corresponding sum of squares, and $\beta$ is the failure probability for a uniform sample containing the maximum.\par
\Needspace{4\baselineskip}\pdfbookmark[3]{C.3.1 Extreme weights and disjoint sampling}{h128}\phantomsection\label{locC.3.1}\headfour{C.3.1 Extreme weights and disjoint sampling}
Normalize $\mathbb E F_+=pQ_0$ and write $a_0$ and $-B$ for the maximum and minimum. The argument of \paperref{locA.2.1}{Section~A.2.1} gives $ra_0>\max(B,\kappa)$. Indeed, the case of small extremes $ra_0,B\le\kappa$ contradicts (A) because\par
\eqblock{Q_0-\ell\kappa-(p+qv\ell/\kappa)(Q_0+r/(r-v))>0,\qquad p+qv\ell/\kappa<1 .}
If $ra_0\le B,\ B\ge\kappa$, let $W$ be the uniform sum avoiding the minimum and put $\pi=\Pr(W>0)<1/r,\ u=1-\pi,\ t=\mathbb E W_-/(\ell B)\in[0,(1-\kappa)/\kappa]$. Retaining all coefficients in (2) of \paperref{locA.2.1}{Section~A.2.1} gives\par
\eqblock{\left((1+t)^2/\pi-1\right)[u-vp(u+t)]-
\frac{t(t+L)}{C_o}[\pi+vp(u+t)]-(1+vL)(u+t)-t\le0 .}
The first bracket is positive for $\pi\le1/r$. Substituting $\pi=1-u$ and differentiating, we find that the derivative of the left side with respect to $u$ is at least $(1-vp)(r-1)-1-vL>0$. Yet at $\pi=1/r$ the left side is strictly positive throughout the range of $t$, a contradiction.\par
Henceforth rescale the maximum to $1$, so the minimum $-B$ satisfies $B<r$. Write $d=\sum_i w_i^2$ and continue to denote the sums inside and outside the star by $X,Y$. Put\par
\eqblock{\beta=\Pr(X<0),\quad g=\Pr(Y>0),\quad e=\mathbb E X_-,\quad
m=\mathbb E(Y\mid Y>0),\quad t=\mathbb E(Y^2\mid Y>0).}
A counterexample satisfies $0<g<\beta/r,\ g\le1-\beta,\ g<p$. In particular, $g>0$ follows by taking the complement of a failed star set. On the $n-1$ labels other than the maximum, let $\mathcal U$ be the extension average from the $k$-layer to the ($k-1$)-layer, and $\mathcal P$ the disjointness average on the $k$-layer. For $f=\mathbf1_{X<0},\,h_Y=\mathbf1_{Y>0}$ we have $\langle f,\mathcal U h_Y\rangle=0$ and $\langle f,\mathcal U\mathcal P h_Y\rangle\ge\beta\tau/r$. By the orthogonal decomposition in \paperref{details:shift}{Section~3.4}, the operator norm of $r\mathcal U(\mathcal P+\omega I)$ on the mean-zero subspace is at most $S$. Specifically, we verify\par
\eqblock{S^2>r^2\max\left\{
 (1-v)(1-v/r)(1/(r-v)-\omega)^2,\
 (1-2v)(1-2v/r)\left(\frac{1-v}{(r-v)(r-2v)}+\omega\right)^2\right\}.}
The second entry controls every degree at least two since the extension norm and the absolute disjointness eigenvalue decrease with degree and $\omega\ge0$. By Cauchy--Schwarz and $g<\beta/r<1/2$, \par
\eqblock{\tau\le (1+\omega)\beta+S\sqrt{(1-\beta)(1-\beta/r)/r}.}
At $\beta=b_0$ the difference $\tau-(1+\omega)b_0$ is positive and its square strictly exceeds the square of the radical term. The right side is concave and at $1$ exceeds $\tau$. Hence $\beta>b_0$.\par
\Needspace{4\baselineskip}\pdfbookmark[3]{C.3.2 The sum of squares}{h129}\phantomsection\label{locC.3.2}\headfour{C.3.2 The sum of squares}
We give the argument once for this section and \paperref{locD.3.2}{Section~D.3.2}. Each row uses its own parameters from Sections C.3 or D.3, with $\kappa=.56$ in D. Use $X_0,U,z(g),E(g),\Phi,\mathcal V$ and (Y) from \paperref{locB.3.2}{Section~B.3.2}. Taking $H=(1-\ell)(1+v\ell)$ gives
\eqblock{m^2\le t\le Ad+bm,\qquad A=(q+vpm)L,\quad b=(r-1)L,\quad G-gA\ge G-pL>0}
since $m\le k$. Take $A'=A,\ B'=bm$. From the original normalization and (1),
\eqblock{mg<\ell(r/\kappa-1)<\zeta<8C_o-\ell L,\qquad g\ge g_0=C_o-\ell L/m.}
Hence $m<8$, and $\beta\le mg+\ell$ gives $m>r(1-\ell/b_0)>m_L$.
\par\noindent\makebox[\linewidth][c]{\small\renewcommand{\arraystretch}{1.23}\setlength{\tabcolsep}{5.5pt}\begin{adjustbox}{max width=.996\linewidth}\begin{tabular}{@{}llllllll@{}}\toprule
Range & $m_L$ & $m_T$ & $d_*$ & $g_H$ & $m_H$ & $m_S=m_U$ & $\zeta$\\\midrule
C & $.27$ & $1.62$ & $6.70$ & $.19$ & $.97$ & $1.46$ & $1$\\
D, I & $.08$ & $1.72$ & $7.25$ & $.2001$ & $.96$ & $1.517$ & $1.02$\\
D, II & $.02$ & $1.72$ & $7.25$ & $.2001$ & $.94$ & $1.517$ & $1.02$\\
\bottomrule\end{tabular}\end{adjustbox}}\par
For $m_T\le m\le4$, the function $\Phi$ is strictly positive at both $g_0,p$. For $4\le m\le8$, the same holds at $g_0,\zeta/m$. Thus $m<m_T$.\par
Assuming $d\ge d_*$, we first prove $g<g_H$. Otherwise $m\ge r-\ell/g_H>m_H$ and $e\le z(g_H)$. Apply (A$-$) to $X$ with $h=(1-s)(1+v\ell)\ge s(r-v\ell)$ and put $D=hL/\ell-vLQ_0$. Then\par
\eqblock{\nu_X[\beta-(v\ell/h)(Q_0\beta+e)]-D(Q_0\beta+e)-Q_0e-X_0(e)\le0.}
The coefficient of $\beta$ on the left is positive, and the left side decreases in $e$. After substituting $\beta=rg_H,\ e=z(g_H)$ the coefficient of $\nu_X$ is positive. On $[m_H,m_S]$ use $d_*$ and on $[m_S,m_T]$ use $m(m-b)/A$ as a lower bound for $d$. In both cases the resulting left side is strictly positive, a contradiction.\par
Now put $\widehat g=\max(g,b_0/r)$. Since $\beta\ge r\widehat g$, we have $\eta e\le m\widehat g+\ell-r\widehat g$. Since $U(e,g)\le U(e,\widehat g)$ and $gt\le\widehat g t$, the necessary inequalities for $\Phi,\mathcal V$ still hold with $\widehat g$. At both endpoints $b_0/r,g_H$, the function $\Phi$ is strictly positive for $m_U\le m\le m_T$ and $\mathcal V$ is strictly positive for $m_L\le m\le m_U$. Thus $d<d_*$.\par
{\sffamily\bfseries\color{accent} A refinement for a smaller second weight.} In range C, if $a\le.76$ we also obtain $m<1.31,\ d<6.10$. Within the star the conditional mean given inclusion of the minimum is $rL(1-B)$, so $B\le1+e/(srL)$. By $e\le z(b_0/r)$ and $m<m_T$ we may take $H=.57$ in (Y). With\par
\eqblock{A'=G[1+(m+\ell)v\ell/H],\qquad
B'=(m+\ell)(HL/\ell+vL\ell)-\ell m-A'R_0}
we get $G-pA'>0$. At both endpoints $b_0/r,p$ we have $\Phi>0$ for $1.31\le m\le m_T$ and $\mathcal V(\cdot\,;6.10)>0$ for $m_L\le m\le1.31$. Substituting $\widehat g$ proves the claim. The preceding checks are in \texttt{energy350.py}.\par
\Needspace{4\baselineskip}\pdfbookmark[3]{C.3.3 Retaining both spectral projections}{h130}\phantomsection\label{locC.3.3}\headfour{C.3.3 Retaining both spectral projections}
Suppose for a contradiction that $a\le.23$. As in \paperref{locB.3.3}{Section~B.3.3}, project the centered indicators on the two layers onto the standardized sums inside and outside the star, respectively. Put $w=m+\ell$ and use $\theta,\xi,A_2,A_1$ from that section. We have $G\ge\alpha^2jQ_0$. In every row used in Section C.3.5, $A_2>0$ and $2A_2 b_0+A_1>0$, so we can again take $\bar g=(\ell-\eta e)/(r-m)$ and $\bar\beta=r\bar g$ to obtain\par
\eqblock{ I(e,\nu)=A_2\bar\beta^2+A_1\bar\beta+\frac S{2\theta}[-2\xi\theta\alpha e+\xi^2\nu]\ge0 . \qquad\text{(P)}}
\Needspace{4\baselineskip}\pdfbookmark[3]{C.3.4 Exchanging in the minimum and conditional moments}{h131}\phantomsection\label{locC.3.4}\headfour{C.3.4 Exchanging in the minimum and conditional moments}
As in \paperref{locB.3.4}{Section~B.3.4}, decompose $\beta$. From $(\tau/r)\beta_{11}\le g/(1-\ell)$ we obtain $\beta_{10}>P_0\beta$, where $P_0=[1-s/((1-\ell)\tau)]/(1-s)>0$. Exchanging the minimum into a star sample that omits it gives $e\ge s\beta_{10}(B-v/(1-v))$. Combining this with $srL(B-1)\le e$ yields\par
\eqblock{\begin{aligned}
\ell(B-v\ell)&\le\min\{H_1(e),H_2(e)\},\\
H_1(e)&=\ell[v/(1-v)-v\ell]+\frac{e}{(1-v)P_0 b_0},\\
H_2(e)&=\ell(1-v\ell)+\frac{e}{(1-v)rL}.
\end{aligned} \qquad\text{(M)}}
Put $h=(1-\ell)(.23+v\ell)$. Take $H\ge\max\{h,\ell(B-v\ell)\}$ and $0<h_0\le H$. Replace $H$ by $h_0$ in the denominator in (Y) and write\par
\eqblock{D=1+w v\ell/h_0,\quad B_1=w(HL/\ell+vL\ell)-\ell m,\qquad
N(e)=\frac{U(e,\bar g)+\bar g B_1}{1-\bar g D}.}
We verify $1-\bar gD>0$ in every application below. From $t\le D\nu+B_1$ and $\nu\le U(e,g)+gt\le U(e,\bar g)+\bar g t$ we get\par
\eqblock{\nu\le N(e),\qquad J_1(e):=DN(e)+B_1-m^2\ge0 .}
Consequently, whenever $W\ge0$ we also need\par
\eqblock{\mathcal F(e)=I(e,N(e))+WJ_1(e)\ge0 . \qquad\text{(F)}}
\Needspace{4\baselineskip}\pdfbookmark[3]{C.3.5 Endpoint tests on continuous intervals}{h132}\phantomsection\label{locC.3.5}\headfour{C.3.5 Endpoint tests on continuous intervals}
Write $z_b=z(b_0/r)$. If $1.18\le m\le1.31$, take $H=H_2(e),\ h_0=H_2(0)>h$. The convexity argument and sign tests below give $J_1(0),J_1(z_b)<0$, a contradiction. It remains to consider $m_L\le m\le1.18$.\par
For $e\le .066$ take $H=\max(h,H_1(e))$. For $e\ge .066$ take $H=H_2(e)$. On $.05\le e\le.066$ the key is to use $H_1(.05)>.25$ to improve the lower bound on the denominator. Intersect the $e$-interval in each row with $[0,z_b]$ and skip empty intersections. Use row 1 where $h\ge H_1(e)$ and rows 2 and 3 where $H_1(e)\ge h$. For the convexity argument and the endpoint comparisons we may extend the rational expressions algebraically over the entire interval in each row.\par
\par\noindent\makebox[\linewidth][c]{\small\renewcommand{\arraystretch}{1.23}\setlength{\tabcolsep}{5.5pt}\begin{adjustbox}{max width=.996\linewidth}\begin{tabular}{@{}llllll@{}}\toprule
$H$ & $h_0$ & Range of $e$ & $\theta$ & $\xi$ & $W$\\\midrule
$h$ & $h$ & $[0,z_b]$ & $1.50$ & $.68$ & $.19m-.033$\\
$H_1(e)$ & $h$ & $[0,.05]$ & $1.17$ & $.34$ & $.113m-.029$\\
$H_1(e)$ & $.25$ & $[.05,.066]$ & $1.11$ & $.29$ & $.102m-.027$\\
$H_2(e)$ & $H_2(.066)$ & $[.066,z_b]$ & $1.11$ & $.29$ & $.102m-.027$\\
\bottomrule\end{tabular}\end{adjustbox}}\par
For fixed $m,r,v$ the quantity $D$ is constant, and $N(e)$ has a numerator of degree at most two and a positive affine denominator. Put\par
\eqblock{z_*=\frac{\ell-(r-m)/D}{\eta},\quad
R_*=U(z_*,1/D)+B_1(z_*)/D,\quad g_{\max}=\ell/(r-m).}
Polynomial division expresses $N(e)$ as an affine function plus $R_* /(1-D\bar g)$. For both choices $H=h,H_2(e)$ we verify $R_*>0$. Thus $N,J_1,\mathcal F$ are convex in $e$. In rows 2 and 3 we need convexity only of $\mathcal F$. Differentiating twice and dividing by $2[\eta/(r-m)]^2$ gives\par
\eqblock{A_2 r^2+\left(WD+\frac{S\xi^2}{2\theta}\right)
 \frac{D^2R_*}{(1-D\bar g)^3}.}
This expression is positive. Even when $R_*<0$, positivity holds upon substituting $g_{\max}\ge\bar g$ for $\bar g$.\par
To determine the actual right endpoint of each row, note that $z_b\ge E$ is equivalent to $m\ge r[1-(\ell-\eta E)/b_0]$. At $E=.05,.066$ the two transition points lie in $[.66,.81]$ and $[.79,.92]$, respectively. In row 2 we therefore check $e=0,z_b,.05$ with $m$ ranging over the full interval, $m\le.81$ and $m\ge.66$, respectively. In row 3 we check $e=.05,z_b,.066$ on the respective ranges $m\ge.66,\ .66\le m\le.92,\ m\ge.79$. In row 4 both endpoints use $m\ge.79$. The program \texttt{projection350.py} gives $\mathcal F<0$ at all these endpoints, contradicting (F). Hence $a>.23$.\par
The calculation splits row 1 at $m=.69$. For rows 2 and 3, except at $e=z_b$, and for both endpoints of row 4, it splits the range at each of $.65,.85,.98,1.06$ that lies inside it. These subdivisions are used only for the polynomial sign tests.\par
\Needspace{6\baselineskip}\pdfbookmark[2]{C.4 Distinguishing the two or three largest weights}{h133}\phantomsection\label{locC.4}\headthree{C.4 Distinguishing the two or three largest weights}
\Needspace{4.5\baselineskip}{\sffamily\bfseries\color{accent} Lemma.} Let $v=1/k,\ r=(n-k)/k,\ k\ge13$ with $5/2+v/2\le r\le28/11$. Assume $Q(n-3,k-1)\ge(k-1)/(n-3)$. Scale the largest weight to 1 and denote the second and third largest by $a,c$. If a strict counterexample satisfies\par
\eqblock{a\ge.23,\quad \beta\ge.32+.22v,\quad d\le6.70,\qquad
 a\le.72\ \Longrightarrow\ d\le6.10,}
then $a>.72$ and $c<.30$.\par
Call the first $m$ coordinates the heads, let $A$ be their sum, and denote the minimum among the remaining $M=n-m$ tail coordinates by $-\sigma$. Let $Z_i$ be the sum of $k-i$ uniformly chosen tail entries. Write $Z=Z_1$ and put\par
\eqblock{U=M-k+1,\quad p=(k-1)/M,\quad f=(k-1)/(M-1),\quad
\rho=U/k,\quad \lambda=(k-1)/(U+1),\quad b=A/(U-1).}
\eqblock{\mu=1-pA,\quad e=\mathbb E(1+Z)_-,\quad g_h=\Pr(h+Z>0),\quad
F=\Pr(Z_0>0),\quad T=\mathbb E(Z-b)_+ .}
Let $\delta_{ij}$ be the conditional failure probability when exactly heads $i,j$ are selected among the distinguished labels. Use the analogous notation for three heads. The basic truncation and exchange bounds are\par
\eqblock{(h+b)g_h\ge\mu+e-T-(1-h)g_1,\qquad
\rho F\ge JT.}
The first always holds. For the second we need $J>0$ and the following inequalities from (b) of \paperref{locA.3}{Section~A.3}. Here $d_0$ bounds the sum of squares from above and $B$ is an upper bound on every tail weight.\par
\eqblock{\begin{gathered}
R(B)=((M-k)B+A)/k,\quad W=kR(B),\quad L=B+R(B),\quad E=d_0-\sum_{\rm heads} h^2+BA,\\
\sigma\le R(B),\qquad
t^2-\frac{W-kA+E/L}{M-1}t-\frac{WE}{L(M-1)}>0,\qquad t=\frac{U-1}{kJ}.
\end{gathered}}
Unless a separate upper bound on $\sigma$ is given, we verify $R(B)^2>d_0-\sum_{\rm heads}h^2$. Throughout, terminating decimals represent exact rationals.\par
\Needspace{4\baselineskip}\pdfbookmark[3]{Two heads}{h134}\headfour{Two heads}
We aim to show $\rho F+g_1+g_a-\lambda\delta_{1a}\ge1$. Put $d_0=6.10,\ b_0=.32+.22v$ and suppose for a contradiction that $.23\le a\le.72$. The first two rows below cover $a\le.40$ with $\sigma\le R(.63)$. Row 3 covers the entire $a$ range for larger $\sigma$, and row 4 covers $a\ge.40$ with $\sigma\le R(.63)$. The larger value $.745$ ensures $B\ge a$.\par
\par\noindent\makebox[\linewidth][c]{\small\renewcommand{\arraystretch}{1.23}\setlength{\tabcolsep}{5.5pt}\begin{adjustbox}{max width=.996\linewidth}\begin{tabular}{@{}lllll@{}}\toprule
$a$ & $\sigma$ & $B$ & $J$ & $w$\\\midrule
$[.23,.40]$ & $\sigma\le R(.53)$ & $.53$ & $2.28-3.40v$ & $.39$\\
$[.23,.40]$ & $R(.53)<\sigma\le R(.63)$ & $.63$ & $2.18-3.10v$ & \\
$[.23,.72]$ & $\sigma>R(.63)$ & $.91$ & $1.91-2.50v+.12a$ & \\
$[.40,.72]$ & $\sigma\le R(.745)$ & $.745$ & $[1.82+.18(a-.40)/.32]/(1+b)$ & $0$\\
\bottomrule\end{tabular}\end{adjustbox}}\par
Write $D_1=1-(1-a)J,\ D_2=2-(1+b)J$. Using the truncation bound for $h=a$ and $0\le g_a\le g_1$, we get\par
\eqblock{\rho F+g_1+g_a\ge J(\mu+e)+\min(D_1,D_2)g_1.}
In the two rows specifying $w$, use the two-head estimates of \paperref{locA.3}{Section~A.3}, namely $\delta_{1a}\le e/a$ and $g_1\le1-(1+w\lambda)b_0+w\lambda e/a$. For each of $D=0,D_1,D_2$ we have\par
\eqblock{Ja-\lambda+Dw\lambda>0,\qquad J\mu-1+D[1-(1+w\lambda)b_0]>0.}
In the other two rows use $\delta_{1a}\le1-g_1$. If $\sigma>R(B')$, conditioning on whether $Z$ contains the tail minimum gives\par
\eqblock{e\ge e_0=p\left[\frac{U}{M-1}(R(B')-A/M)-\mu\right]>0.}
By $\mathbf1_{x>0}\ge x_+-x^2/4$ we have\par
\eqblock{g_1\ge\mu+e_0-(V+\mu^2)/4>.30,\qquad
V=p(1-p)\frac M{M-1}(d_0-1-a^2-A^2/M).}
For $D=D_1,D_2$ and $z=.30,1-b_0$ we have $J(\mu+e_0)-1-\lambda+(D+\lambda)z>0$. Since $g_1\le1-b_0$ these two endpoints suffice. All four rows exclude a counterexample, proving $a>.72$.\par
\Needspace{4\baselineskip}\pdfbookmark[3]{Three heads}{h135}\headfour{Three heads}
If $c\ge.30$, then $a>.72$ and $d\le6.70<7.25$ allow us to apply Lemma~\ref{newAthree}, since $7/2<n/k<4$ and $k\ge13$. The assumed estimate for $Q(n-3,k-1)$ gives a contradiction. Thus $c<.30$.\par
The two-head comparisons in \texttt{heads72.py} use $r=r_0+v/2$ on $5/2\le r_0\le28/11,\ 0\le v\le1/13$.\par
\Needspace{6\baselineskip}\pdfbookmark[2]{C.5 A lower bound on the sum of squares after deleting the minimum}{h136}\phantomsection\label{locC.5}\headthree{C.5 A lower bound on the sum of squares after deleting the minimum}
We use the calculations in Section~B.5 with the bounds from Section~C.4. We restate (T1)--(T3) and (T5)--(T6) here for use also in \paperref{locD.5}{Section~D.5}. Each range has its own numerical estimates. Our goal here is to force $g_1<.534$ and to show that the sum of squares stays large after the smallest entry is deleted.\par
Suppose $v=1/k,\ r=(n-k)/k,\ k\ge13,\ 5/2+v/2\le r\le28/11$. The two largest weights are $1,a$ and we call the rest the tail. We know that\par
\eqblock{.72\le a\le1,\qquad c_{\rm true}:=\max_{\rm tail}w_i\le.35,\qquad d=\sum_i w_i^2\le6.70.}
Let $M=n-2,\ s=k-1,\ U=M-s,\ A=1+a,\ j=s/M,\ f=s/(M-1),\ C=j(1-f)$. Write $Z$ for a uniform $s$-sum from the tail and $Y$ for a uniform $k$-sum from the tail. Put\par
\eqblock{\rho=U/k,\quad\lambda=s/(U+1),\quad h=A/(U-1),\quad
 W=1+Z,\quad \mu=1-jA,\quad e=\mathbb E W_-,\quad t=e/\mu,\quad P=\mathbb E W_+=\mu(1+t),}
\eqblock{g_1=\Pr(W>0),\quad g_a=\Pr(a+Z>0),\quad F=\Pr(Y>0),\quad
 R=\mathbb E(Z-h)_+,\qquad D=\sum_{\rm tail} w_i^2.}
The probability $g_1$ and the expectation $e$ are conditional on including the maximum and omitting $a$. In Section~C.3, $g$ denoted the success probability outside the entire star. Write $-\sigma$ for the tail minimum.\par
\Needspace{4\baselineskip}\pdfbookmark[3]{C.5.1 Two estimates for the tail minimum}{h137}\phantomsection\label{locC.5.1}\headfour{C.5.1 Two estimates for the tail minimum}
By \paperref{newBminimum}{the conditional mean calculation in B.5}, with $\mu>0$ and $e=\mu t$,\par
\eqblock{\sigma\le B(t):=(\mu+\mu t/j)(M-1)/U+A/M . \qquad\text{(T1)}}
We use the same two-label count and truncations,\par
\eqblock{\rho F+g_1+g_a<1+\lambda e/a,\qquad (1+h)g_1\ge P-R,\quad
 (a+h)g_a\ge P-R-(1-a)g_1 .}
If $\mathbb E Y_+\le\alpha(U-1)(1+h)F/(2k)$, $\alpha\ge1$ and $\alpha(1+h)\le2(a+h)$, the comparison in \paperref{newBminimum}{B.5} gives, for positive denominators,\par
\eqblock{t<\frac{\alpha(1+h)-2\mu}{\mu[2-\alpha(1+h)\lambda/a]},\qquad
 g_1<\widehat G(t)=\frac{a+h-\mu}{2a+h-1}-
 \frac{\mu(1-\lambda(a+h)/a)}{2a+h-1}t. \qquad\text{(T2)}}
Both denominators are positive for the choices below. For the exchange test (b) of \paperref{locA.3}{Section~A.3}, put\par
\eqblock{K=(r-2v)B_0+vA,\quad L=K+B_0,\quad E=D_0+B_0A .}
If $\sigma\le K,\ c_{\rm true}\le B_0,\ D\le D_0$ and a positive $\theta$ satisfies\par
\eqblock{\theta^2-\frac{K-A+vE/L}{v(M-1)}\theta-\frac{K E}{Lv(M-1)}>0 ,\qquad\text{(T3)}}
then $\mathbb E Y_+\le\theta F$. Start with $D_0=6.70-1-a^2,\ \theta=\alpha(U-1)(1+h)/(2k)$ and use the following choices in order.\par
\par\noindent\makebox[\linewidth][c]{\small\renewcommand{\arraystretch}{1.23}\setlength{\tabcolsep}{5.5pt}\begin{adjustbox}{max width=.996\linewidth}\begin{tabular}{@{}lll@{}}\toprule
Step & $B_0$ & $\alpha$\\\midrule
1 & $.94$ & $1.09+.21(1-a)$\\
2 & $.58$ & $1+.15(1-a)$\\
\bottomrule\end{tabular}\end{adjustbox}}\par
In the first step $K^2>D_0$. In the second, $K$ exceeds the value in (T1) obtained by substituting the first upper bound from (T2). Both steps satisfy (T3) and the requirements on $\alpha$. Relaxing (T2) in the second step gives\par
\eqblock{t<t_0=.2084+.05v-.57(1-a),\quad
 g_1<G(t)=.5715+.022v-.257t,\qquad B(t)<1.25 .\qquad\text{(T4)}}
Here $\widehat G(0)<.5715+.022v$ and $-\widehat G'(0)>.257$. In particular $t<.213,\ g_1<.574$.\par
\Needspace{4\baselineskip}\pdfbookmark[3]{C.5.2 An upper bound on the second moment of the positive part}{h138}\phantomsection\label{locC.5.2}\headfour{C.5.2 An upper bound on the second moment of the positive part}
Use the \paperref{newBvariance}{variance calculation in B.5} with $2\le s\le M/2$, $u=1-g_1$, $x=\mathbb E W_-^2/\mu^2\le x_*=t(t+f)/C$ and $T=\mathbb E W_+^2$. The radius $\mu H$ must satisfy\par
\eqblock{H\mu\ge\max\{j(\sigma-A/M),(1-j)(c_{\rm true}+A/M)\}.}
By (T1), the first term is covered by taking $H\ge H_*(t):=(j+t)(M-1)/U$. Write $b=1/(MH),\ H_1=(MH-1)/(M-1)$. For positive denominator, (A$-$) gives\par
\eqblock{\frac{\operatorname{Var} W}{\mu^2}\le V_*(x):=
 \frac{H_1(u+t)+t+x}{u-b(u+t)},\qquad
 T\le T_*(x):=\mu^2[V_*(x)+1-x].\qquad\text{(T5)}}
Put $\mathcal T(g_1,H)=T_*(x_*)$. Here $H>.35,\ M\ge44$, so for $0\le g_1\le.574$ and $t<.213$ the denominator is positive. Thus $T_*$ is nondecreasing in $x,g_1$, and $\mathcal T$ is convex in $g_1$ for fixed $t,H$.\par
First take $H=H_b=.693-.50v$. The two conditions on the radius follow from (T4). For $0\le t\le t_0$, substitution of $g_1=.45$ gives $P^2-g_1\mathcal T(g_1,H_b)>0$, so Cauchy--Schwarz forces $g_1>.45$. The exact sampling variance for the finite population gives\par
\eqblock{D=\frac{M-1}{jU}\,[T+\mu^2(x-1)]+\frac{A^2}M
 \le\frac{M-1}{jU}\mu^2 V_*(x_*)+\frac{A^2}M <3 .\qquad\text{(T6)}}
First replace $g_1$ by $G(t)$ by monotonicity. To justify the subsequent substitution $t=t_0$, write $u=u_b+\gamma_1t$, where $u_b=1-G(0)$ and $\gamma_1=.257$ here. In $V_*(x_*)$ the numerator is quadratic with nonnegative coefficients and the denominator is positive with slope $(1-b)\gamma_1-b\ge0$. The numerator of the derivative has constant term $u_b[H_1+(1-b)(1+f/C)]>0$ and all other coefficients nonnegative.\par
Now use $D_0=3,\ B_0=.50,\ \theta=.95$ in (T3). We still have $K>B(t_0)$. Hence\par
\eqblock{\mathbb E Y_+\le.95F .\qquad\text{(T7)}}
\Needspace{4\baselineskip}\pdfbookmark[3]{C.5.3 The third largest weight is less than .20}{h139}\phantomsection\label{locC.5.3}\headfour{C.5.3 The third largest weight is less than $.20$}
Suppose $c_{\rm true}\ge c=.20$. Count only tail $k$-sets containing a specified largest tail label. The \paperref{newBextension}{unique predecessor count in B.5} gives, before any numerical substitutions,\par
\eqblock{\rho\mathbb E Y_+\ge(1-j)\big[P-(1-c_{\rm true})g_1-f(c_{\rm true}+A/M)\big].}
Since $g_1>.45>f$, we may replace $c_{\rm true}$ by $c$. Since $1.05\cdot.95<1$, the local bound (T7) gives\par
\eqblock{\rho F\ge L_1=1.05(1-j)[P-(1-c)g_1-f(c+A/M)].\qquad\text{(T8)}}
If the right side is negative this holds automatically.\par
Take $q>1-a$. On $0<W\le1-a$ we have $(W-q)^2\ge(q+a-1)^2$, so\par
\eqblock{T\ge 2qP-q^2g_1+(q+a-1)^2(g_1-g_a).\qquad\text{(T9)}}
Substituting $g_a<1+\lambda\mu t/a-g_1-L_1$ and $T\le\mathcal T(g_1,H_b)$ gives\par
\eqblock{2g_1-\frac{\mathcal T(g_1,H_b)-2qP+q^2g_1}{(q+a-1)^2}-1-\lambda\mu t/a+L_1<0.}
The left side is concave in $g_1$. With $q=.91+1.35t$ it is strictly positive at both endpoints $g_1=.45,G(t)$, a contradiction. Thus $c_{\rm true}<.20$.\par
\Needspace{4\baselineskip}\pdfbookmark[3]{C.5.4 Using both success probabilities}{h140}\phantomsection\label{locC.5.4}\headfour{C.5.4 Using both success probabilities}
If $t\le.08$, take $H=.52$. Then $P^2>G(t)\mathcal T(G(t),H)$, contradicting Cauchy--Schwarz. Thus $t>.08$ and we may now take $H=H_*(t)$. Both choices are admissible because $H_*(.08)<.52$ and $H_*(.08)\mu>(1-j)(.20+A/M)$. If $a\le.91$ then $P^2>\widehat G(t)\mathcal T(\widehat G(t),H_*(t))$, giving the same contradiction. Hence $a>.91$.\par
Given $0\le F_0\le F$, define\par
\eqblock{g_c(F_0)=\tfrac12(1+\lambda\mu t/a-\rho F_0).}
Since $\{a+Z>0\}\subseteq\{1+Z>0\}$ and $g_1+g_a<2g_c(F_0)$, (T9) gives\par
\eqblock{T\ge \mathcal B(g_1;F_0,q):=2qP-q^2g_1+2(q+a-1)^2(g_1-g_c(F_0))_+ .\qquad\text{(T10)}}
For $g_1\le g_c(F_0)$ the difference $\mathcal B(g_1;F_0,q)-\mathcal T(g_1,H)$ is decreasing. For $g_1\ge g_c(F_0)$ it is concave in $g_1$. Thus strict positivity at $g_1=g_c(F_0)$ and $g_1=G(t)$ excludes the case under consideration. If $g_c(F_0)>G(t)$, the first check alone suffices. Indeed $g_c(F_0)\le(1+.4(.50)(.213)/.91)/2<.524$, so (T5) still has positive denominator up to this point. At $G(t)$ we even replace the positive part by the underlying affine expression, and the resulting difference remains strictly positive.\par
\par\noindent\makebox[\linewidth][c]{\small\renewcommand{\arraystretch}{1.23}\setlength{\tabcolsep}{5.5pt}\begin{adjustbox}{max width=.996\linewidth}\begin{tabular}{@{}lllll@{}}\toprule
Condition excluded & $H$ & $F_0$ & $q$ & Range of $t$ in the test\\\midrule
$t\le t_L=.172-.20v$ & $H_*(t)$ & 0 & $.98$ & $[.08,t_L]$\\
$F\ge.021$ & $H_*(t)$ & $.021$ & $1.13$ & $[0,t_0]$\\
$\sigma\le.72$ & $.481-.72v$ & 0 & $1$ & $[0,t_0]$\\
\bottomrule\end{tabular}\end{adjustbox}}\par
In row 3, $H\mu$ strictly exceeds both $j(.72-A/M)$ and $(1-j)(.20+A/M)$. The test interval for row 2 includes $t\le.08$ only to verify algebraic signs. In the application we already have $t>.08$. We conclude that\par
\eqblock{a>.91,\quad t>t_L,\quad g_1<.534,\quad F<.021,\quad .72<\sigma\le B(t)<1.25.\qquad\text{(T11)}}
The upper bound on $g_1$ follows from $g_1<G(t_L)$.\par
\Needspace{4\baselineskip}\pdfbookmark[3]{C.5.5 The relative sum of squares after deleting the minimum}{h141}\phantomsection\label{locC.5.5}\headfour{C.5.5 The relative sum of squares after deleting the minimum}
We next prove\par
\eqblock{\frac{D-\sigma^2}{(A-\sigma)^2}>.88+11F.\qquad\text{(T12)}}
Suppose otherwise. The sampling variance gives\par
\eqblock{\nu=\operatorname{Var}W\le\nu_0+\nu_1F
 =\frac{jU}{M-1}\left[\sigma^2+(.88+11F)(A-\sigma)^2-\frac{A^2}M\right].}
Take $H=j(\sigma-A/M)/\mu$. Since $j(.72-A/M)>(1-j)(.20+A/M)$, this is an admissible exchange parameter. This time use (A) directly to bound $T$, obtaining\par
\eqblock{T\le \Theta(g_1,\sigma,F)=[g_1+b(1-g_1+t)](\nu_0+\nu_1F)
 +\mu^2[H_1(1-g_1+t)+1+t]. \qquad\text{(T13)}}
Equivalently, substitute $x=1+(\nu-T)/\mu^2$ into (T5).\par
In (T10) take $F_0=F,\ q=.98$. For fixed $\sigma,F$ the function $\Theta$ is affine in $g_1$ with slope $(1-b)(\nu_0+\nu_1F)-\mu^2H_1$ between $-.30$ and $.51$. Indeed $0<H_1<H<1$, $\mu<.50$, $jU/(M-1)<.21$ and\par
\eqblock{\sigma^2+(.88+11F)(A-\sigma)^2
\le\max_{s'\in\{.72,1.25\}}\{(s')^2+1.111(2-s')^2\}<2.34 .}
These slope bounds lie strictly between $-q^2$ and $2(q+a-1)^2-q^2$. Thus $\mathcal B-\Theta$ is minimized at $g_1=g_c(F)$. It suffices to show\par
\eqblock{\Delta(F,\sigma)=2qP-q^2g_c(F)-\Theta(g_c(F),\sigma,F)>0.\qquad\text{(T14)}}
For fixed $F$, the function $\Theta(g_c(F),\sigma,F)$ is convex in $\sigma$. Indeed $H_1$ is affine in $\sigma$, while $b$ is proportional to $1/(\sigma-A/M)$. At $\sigma=A/M$ the bracket in the bound on $\nu_0+\nu_1F$ equals $A^2(1-1/M)[(.88+11F)(1-1/M)-1/M]>0$, so dividing it by $\sigma-A/M$ gives an affine function plus a reciprocal term with positive coefficient. It therefore suffices to check (T14) at $\sigma=.72,B(t)$.\par
At either endpoint $\Delta$ is a quadratic in $F$ with leading coefficient $d_2=(1-b)\rho\nu_1/2$. Put $F_m=.021$. At both endpoints we have\par
\eqblock{\Delta(0,\sigma)>0,\qquad
\frac{\Delta(0,\sigma)+\Delta(F_m,\sigma)-d_2 F_m^2}{2}>0,\qquad
\Delta(F_m,\sigma)>0.}
These are the three Bernstein coefficients of $\Delta$ on $[0,F_m]$. Multiplying them by $(1-z)^2,2z(1-z),z^2$, respectively, and adding gives $\Delta(zF_m,\sigma)$. Thus (T14) holds, contradicting (T10) and (T13) and proving (T12).\par
The program \texttt{tail350.py} verifies the rational expressions in this section. To avoid a triangular region, put $r=R_0+v/2$ and take $5/2\le R_0\le28/11$ and $0\le v\le1/13$, which cover the required range. The variables $M,U$ in the program denote $vM,vU$ in the text, respectively. For $t$ in an interval $[l,h']$ substitute $t=l+(h'-l)z,\ 0\le z\le1$. In (T14) we enlarge the range of $t$ to $[t_L,.2084+.05v]$. The program does not subdivide the intervals for $F$ or $\sigma$.\par
\Needspace{6\baselineskip}\pdfbookmark[2]{C.6 The integrated third-moment bound and the two smallest weights}{h142}\phantomsection\label{locC.6}\headthree{C.6 The integrated third-moment bound and the two smallest weights}
This section requires only hand calculations. By integrating the shifted form of (1) over the shift, we show that a small failure probability forces one coordinate to account for most of the total.\par
\Needspace{4\baselineskip}\pdfbookmark[3]{C.6.1 A third-moment bound when few sums are negative}{h143}\phantomsection\label{locC.6.1}\headfour{C.6.1 A third-moment bound when few sums are negative}
Let $N$ real numbers $z_i$ have sum 1. A uniform sample of $k$ entries has sum $X$, where $N\ge 2k,\ k\ge2$. Define\par
\eqblock{\begin{gathered}
p=k/N,\quad f=k/(N-1),\quad C=p(1-f),\quad
b_1=(k-1)/(N-1),\quad d_1=(k-1)/(N-2),\\
L=p(1-b_1),\quad V=\sum z_i^2,\quad T_3=\sum z_i^3,\quad
\epsilon=\Pr(X<0),\quad e=\mathbb E X_-,\quad x=\mathbb E X_-^2,\quad y=\mathbb E X_-^3.
\end{gathered}}
Assume $\epsilon<C,\ 2C>f$. Applying (1) to $-X$ and using Cauchy--Schwarz gives\par
\eqblock{e\le \frac{fp\epsilon}{C-\epsilon},\qquad x\le\frac{e(e+fp)}{C}.}
Let $h(t)=\mathbb E(-X-t)_+$. For every $t\ge0$ the same inequality applied to $-X-t$ gives\par
\eqblock{C\mathbb E(-X-t)_+^2\le h(t)^2+f(p+t)h(t)\le (e+fp+ft)h(t).}
Integrate in $t$ from 0 to infinity. The random variable takes only finitely many values, so we may integrate term by term. The two sides become $Cy/3$ and $(e+fp)x/2+fy/6$, respectively. Hence\par
\eqblock{\boxed{y\le\frac{3(e+fp)x}{2C-f}.} \qquad\text{(I)}}
Expanding by the number of distinct labels gives\par
\eqblock{\mathbb E X^2=p+L(V-1),\qquad
\mathbb E X^3=p+3Ld_1(V-1)+L(1-2d_1)(T_3-1).}
Here the inclusion probabilities for one, two and three specified labels are $p,pb_1,pb_1(k-2)/(N-2)$, respectively. Since $X(X-1)^2$ is nonnegative for $X\ge0$ and equals $-X_-^3-2X_-^2-X_-$ for $X<0$, we obtain\par
\eqblock{(1-2d_1)(T_3-1)\ge (2-3d_1)(V-1)-\frac{e+2x+y}{L}. \qquad\text{(II)}}
For an upper bound, apply (1) separately to $X$ and $-X$ and add to get $C\mathbb E X^2\le (1-f)p^2+2e(p+e)$. Thus\par
\eqblock{V\le1+\frac{2e(p+e)}{CL}. \qquad\text{(III)}}
\Needspace{4\baselineskip}\pdfbookmark[3]{C.6.2 A large negative weight after deleting the minimum}{h144}\phantomsection\label{locC.6.2}\headfour{C.6.2 A large negative weight after deleting the minimum}
Return to the two-head notation of Section C.5. The tail has $M=n-2$ entries, total $-A=-(1+a)$ and sum of squares $D$. Given that one or two specified entries are omitted, the conditional probability of a strictly positive tail $k$-sum is bounded above, respectively, by\par
\eqblock{\frac{M}{M-k}F\le1.43F,\qquad
 \frac{M(M-1)}{(M-k)(M-k-1)}F\le2.06F .}
Here we use $k\ge13$ and $5/2\le r\le28/11$. Let $N=M-1$ or $M-2$. In the preceding notation $p$ satisfies $.282<p<.314$ and $f=p/(1-p/k)<.322$, so\par
\eqblock{L>C\ge p(1-p/.975)>.20 .}
In the last step the quadratic on the right is increasing on this interval. In particular $2C-f>.40-.322>0$, and the failure bound needed for (I) after negating the remaining weights will be $\epsilon\le2.06F<.20<C$. After either deletion the remaining entries have strictly negative total. Otherwise (1) and Cauchy--Schwarz would force a success probability of at least $C$, whereas $2.06F\le2.06\cdot.021<.20$. Here we use the fact that no $k$-sum vanishes in a strict counterexample.\par
Denote the two smallest tail entries in increasing order by $-\sigma,-\sigma_2$. Put $R=A-\sigma$ and $d_s=A-\sigma-\sigma_2$, both positive. First delete $-\sigma$, negate the remaining $N=M-1$ entries and divide by $R$. The new sequence has sum 1. Write\par
\eqblock{b=\frac{\sigma_2}{R}=\max_i z_i,\qquad V=\frac{D-\sigma^2}{R^2}.}
By Section C.5, $V\ge .88+11F$. Here $p<.306,\ f<.314,\ d_1\le .30$. Since $\epsilon\le1.43F$, the formulas of the preceding subsection give\par
\eqblock{\begin{aligned}
e&\le \frac{.314\cdot.306\cdot1.43}{.20-1.43\cdot.021}F\le.81F,\\
x&\le .46F,\qquad y\le1.82F,\qquad
(e+2x+y)/L\le17.75F .
\end{aligned}}
If $b\le.20$ then $T_3\le.20V$. Substitution in (II) gives\par
\eqblock{(1.8-2.6d_1)V-(1-d_1)\le17.75F.}
The left side decreases in $d_1$ and is therefore at least $1.02(.88+11F)-.70=.1976+11.22F$. The difference is at least $.1976-(17.75-11.22)(.021)=.06047>0$. Thus $b>.20$.\par
\Needspace{30\baselineskip}\pdfbookmark[3]{C.6.3 The second deletion and two disjoint events}{h145}\phantomsection\label{locC.6.3}\headfour{C.6.3 The second deletion and two disjoint events}
Delete $-\sigma$ and $-\sigma_2$, reverse the signs of the remaining entries and divide by $d_s$. Let $V_2$ be the sum of squares of the new sequence. Now $\epsilon\le2.06F$, so $e/p\le .322\cdot2.06F/(.20-2.06\cdot.021)\le4.24F$. Since $b_1=(k-1)/(n-5)\le .30$, we may use $L\ge .69p$ and (III) to obtain\par
\eqblock{V_2\le 1+\frac{2\cdot.314\cdot4.24\cdot1.09}{.69\cdot.20} F
\le 1+21.1F<1.45.}
The two normalizations are related by\par
\eqblock{.88+11F\le V=b^2+(1-b)^2 V_2\le b^2+(1+21.1F)(1-b)^2 .}
The right side is convex in $b$. At both endpoints $b=.20,.925$ it is strictly less than the left side by direct substitution of the bounds $0\le F\le.021$. Consequently $b>.925$. Since $\sigma>.72$ and $A\le2$,\par
\eqblock{0<d_s=(1-b)R<.075\cdot1.28=.096 .}
Finally draw $s=k-1$ entries uniformly from the tail and let $W$ be their sum plus 1. Let $\mathcal O$ be the event that neither of the two smallest entries is drawn and $\mathcal E$ the event that the second smallest is drawn but the smallest is omitted. Write $U=M-s$. Then\par
\eqblock{\Pr(\mathcal O)=\frac{U(U-1)}{M(M-1)}\ge \frac{25}{49},\qquad
 \Pr(\mathcal E)=\frac{sU}{M(M-1)}>.20 .}
In the first inequality both factors are at least $5/7$. In the second, clearing denominators reduces the claim to $(1-v)(r-v)>.20(1+r-2v)(1+r-3v)$. The difference is concave in each variable separately, so checking the four corners of $[5/2,28/11]\times[0,1/13]$ suffices.\par
Conditional on $\mathcal O$, put $I_0=s/(M-2)<.29$. The mean is $1-I_0d_s>1-.30\cdot.096$ and the variance is at most\par
\eqblock{I_0(1-I_0)\frac{M-2}{M-3}\,d_s^2 V_2
 <.22\cdot1.45\cdot.096^2 .}
Conditional on $\mathcal E$, put $I=(k-2)/(M-2)$, so $.26<I<.30$. Since $\sigma\ge\sigma_2$,\par
\eqblock{\mathbb E(W\mid\mathcal E)=1-\sigma_2-I d_s
 \ge 1-A/2+(1/2-I)d_s>0 .}
Inequality (1) and Cauchy--Schwarz alone give $\Pr(W>0\mid\mathcal E)\ge I(1-(k-2)/(M-3))>.26\cdot.71$. Apply Chebyshev's inequality on $\mathcal O$. Combining the two contributions yields\par
\eqblock{g_1=\Pr(W>0)>
\frac{25}{49}\left(1-\frac{.22\cdot1.45\cdot.096^2}{(1-.30\cdot.096)^2}\right)+.20\cdot .26\cdot.71>.545 .}
This contradicts $g_1<.534$ from \paperref{locC.5.4}{(T11) in Section~C.5.4} and excludes the last case.\par
\Needspace{6\baselineskip}\pdfbookmark[2]{C.7 Conclusion}{h146}\phantomsection\label{locC.7}\headthree{C.7 Conclusion}
By Sections C.2--C.3 the minimal counterexample of Section C.1.2 meets the hypotheses of Section C.4, so $a>.72$ and $c<.30$. This gives (T11) and (T12) of Section C.5, contradicting Section C.6. Thus Proposition C follows.\par
\clearpage\def\where{Appendix D\quad Two ranges of the ratio}\phantomsection\label{appD}
\Needspace{6\baselineskip}\pdfbookmark[1]{Appendix D. Two intervals between 24/7 and 7/2}{h147}\headtwo{Appendix D\quad Two intervals between $24/7$ and $7/2$}
Following Section~2, fix a counterexample with $3n>10k$ for which $k$ is as small as possible. We work under this assumption for the original populations in \paperref{appD}{Appendix~D} and Appendices E and F. In particular,\par
\eqblock{ Q(m,j)\ge j/m\qquad (1\le j<k,\ 3m>10j). \qquad\text{(IH)}}
For $k\ge2$ we have $3(n-3)-10(k-1)=3n-10k+1>0$, so (IH) applies to $(n-3,k-1)$. We prove here that if $7n\ge24k$, a minimal counterexample must have one of the parameter pairs $(31,9),(38,11),(55,16)$.\par
The sign of $24k-7n$ determines the available complement bound. After two disjoint failed $k$-sets, put $h'=n-3k$. The remaining $k+h'$ labels have positive total. Center them, reverse their signs and delete $h'$ labels. The induction test for this deletion is
\eqblock{3(k+h')-10h'=24k-7n>0.}
Below $24/7$, (IH) therefore supplies the success fraction $h'/(k+h')$. Above $24/7$ we use the moment bound in \paperref{locD.5.3}{Section~D.5.3}. At equality we use grouping.\par
\Needspace{6\baselineskip}\pdfbookmark[2]{D.1 The two intervals and their integer gaps}{h148}\phantomsection\label{locD.1}\headthree{D.1\quad The two intervals and their integer gaps}
\Needspace{4\baselineskip}\pdfbookmark[3]{D.1.1 Ranges to be treated}{h149}\phantomsection\label{locD.1.1}\headfour{D.1.1\quad Ranges to be treated}
By \paperref{appC}{Appendix~C} we may suppose that $n/k<7/2$. Sections D.2--D.5 will exclude the two ranges in the table. Write $r=(n-k)/k,\ v=1/k$.\par
\par\noindent\makebox[\linewidth][c]{\small\renewcommand{\arraystretch}{1.23}\setlength{\tabcolsep}{5.5pt}\begin{adjustbox}{max width=.996\linewidth}\begin{tabular}{@{}llll@{}}\toprule
Range & Ratio & Denominator & Range of $r$\\\midrule
I & $45/13\le n/k<7/2$ & $k\ge13$ & $32/13\le r<5/2$\\
II & $24/7<n/k<45/13$ & $k\ge20$ & $17/7+v/7\le r<32/13$\\
\bottomrule\end{tabular}\end{adjustbox}}\par
Range I has $k=13(7k-2n)+2(13n-45k)\ge13$. In range II the gain $v/7$ follows from $7n-24k\ge1$. For $38/11<n/k<45/13$ we automatically have $k=11(45k-13n)+13(11n-38k)\ge24$.\par
\Needspace{4\baselineskip}\pdfbookmark[3]{D.1.2 The boundary, small denominators and reduction to strict sums}{h150}\phantomsection\label{locD.1.2}\headfour{D.1.2\quad The boundary, small denominators and reduction to strict sums}
At $7n=24k$, grouping (Lemma~2.1) and \paperref{smallcases}{Section~2.5} give $Q(n,k)\ge Q(24,7)=7/24$. In $24/7<n/k<45/13$ put $i=7n-24k,\ j=45k-13n$. If $k<20$, then $13i+7j=3k<60$ and $3\mid i+j$. The positive pairs $(1,2),(2,1),(1,5),(2,4)$ give respectively
\eqblock{(n,k)=(31,9),\ (38,11),\ (55,16),\ (62,18).}
Grouping and (IH) exclude $(62,18)=2(31,9)$. We apply the strict reduction of Section~2.1 separately in each population.\par
\Needspace{4\baselineskip}\pdfbookmark[3]{D.1.3 Notation and two basic inequalities}{h151}\phantomsection\label{locD.1.3}\headfour{D.1.3\quad Notation and two basic inequalities}
Use the parameters $r,v,p,q,\ell,L,Q_0,s,j,G,C,C_o,R_0,J$ of Section~3.1 for the current population $N$ and sample size $k$. For a sum $Z$ of $b$ out of $M$ centered weights $z_i$, shifted by $\theta$, write $\nu=b(M-b)\sum_i z_i^2/[M(M-1)]$. We use (1) from Section~3.2 for $2\le b\le M/2$ and (A) for $u>0$ with
\eqblock{u\ge\max\{(1-b/M)\max_i z_i,-(b/M)\min_i z_i\},\qquad
\Gamma=\frac M{M-1}u+\frac{\nu}{Mu}.}
When $Z$ never vanishes, (A) with $u_0=\Pr(Z<0)$, $e=\mathbb E Z_-$ and $x=\mathbb E Z_-^2$ reads\par
\eqblock{\nu u_0\le(\Gamma-\theta/(M-1))(\theta u_0+e)+\theta e+x.\qquad\text{(A-)}}
\Needspace{6\baselineskip}\pdfbookmark[2]{D.2 The complement bound via a weaker estimate for the extreme weights}{h152}\phantomsection\label{locD.2}\headthree{D.2\quad The complement bound via a weaker estimate for the extreme weights}
\Needspace{4.5\baselineskip}{\sffamily\bfseries\color{accent} Proposition.} For $k\ge13,\ 32/13\le N/k<5/2$ we have\par
\eqblock{Q(N,k)\ge .69\,k/N.}
Write $N=n-k$ and use the local ratio $r=(N-k)/k$ as in \paperref{locC.2}{Section~C.2}. Choose a largest label in this auxiliary population independently of the star in the original population. For a target $\mu=\tau p$ normalize a strict counterexample by $\mathbb E F_+=\lambda=pQ_0$ and denote the extremes by $a,-B$. As in \paperref{locA.1}{Section~A.1},
\eqblock{a,B\le1,\qquad x=\mathbb E F_+^2/\lambda>Q_0/\tau,\qquad y=\mathbb E F_-^2/\lambda\le r/(r-v),\qquad D=x+y=\sum w_i^2 .}
Write $X,Y$ for the sums inside and outside the star, $\beta=\Pr(X<0)$ and $g=\Pr(Y>0)$. Here and in D.3 we abbreviate $g_{\rm out}$ to $g$ and $e_\star$ to $e$ for the current population. A conditional success bound $c/r$ in the complement of each failed star set gives
\eqblock{\beta>1-\tau+rg,\qquad g\ge c\beta/r,\qquad g\le1-\beta,\qquad
g<\mu,\quad \beta>\beta_0=\frac{1-\tau}{1-c},\quad g>g_0=c\beta_0/r .}
After rescaling to maximum one put $m=\mathbb E(Y\mid Y>0)$, $e=\mathbb E X_-$ and denote the new minimum by $-B$. If $ra>\max(B_{\rm old},M_0)$ before rescaling, then\par
\eqblock{\begin{gathered}
mg<H_0=\ell(r/M_0-1),\quad
0\le e\le e(g)=\frac{(m-r)g+\ell+\tau-1}{1-v/r},\\
A=(q+vpm)L,\quad b_*=(r-1)L,\qquad
E(g)=\frac{mg+\ell+e(g)+(1-v/r)e(g)(e(g)+jQ_0)/C}{1-v}+J,\\
H(g,A)=(G-gA)m^2-Gb_*m-AE(g)\le0.
\end{gathered}}
The left side of the final inequality is concave in $g$. To prove that the second largest weight $b$ satisfies $(1-\ell)(b+v\ell)<u$, suppose instead that $b\ge b_0=u/(1-\ell)-v\ell>0$. Given $\beta\ge\beta_*,\,e\le e_*$, condition on whether the sample contains the second largest label. As in the estimate for the second largest weight in \paperref{locA.1}{Section~A.1}, we must have\par
\eqblock{\beta_*\le(1-s)(1-u_0)+\frac{s e_*}{(1-s)b_0},\qquad
u_0=\frac{f(r-2v)L[(1-2j)(1-s)+e_*]}{(1-f)(1-2j)(1-s)+e_*},\quad f=\frac{1-v}{1+r-3v}.}
We use this condition by contradiction. For $\beta>s$, exchanging in the minimum as in \paperref{locC.2}{Section~C.2} gives\par
\eqblock{B\le \frac v{1-v}+\frac{(1-s)e}{s(\beta-s)}. \qquad\text{(D)}}
\Needspace{4\baselineskip}\pdfbookmark[3]{D.2.1 The sampling bound in the smaller complement}{h153}\phantomsection\label{locD.2.1}\headfour{D.2.1\quad The sampling bound in the smaller complement}
Write $h=N-2k$. Then $h\ge6$ and $2+1/h\le k/h\le13/6$. We first prove\par
\eqblock{Q(k+h,h)\ge .768\,h/(k+h).}
Temporarily take the population and sample sizes to be $k+h,h$, respectively, so $r=k/h,\ v=1/h,\ \tau=.768$. Since $r\ge2+v$, the complement of a failed star set has $rh$ labels and strictly positive total. Center the complement and apply (1) and Cauchy's inequality to the $h$-sum. The success probability is at least $(1-1/(r-v))/r\ge1/(2r)$, with the constant population immediate. Thus in the general estimates we may take $c=.5,\ \beta_0=.464,\ g_0=.232/r$.\par
Suppose we have a strict counterexample. Normalize by $\mathbb E F_+=pQ_0$ and denote the extreme weights by $a,-B$. Put $x_0=Q_0/\tau,\ Y_*=r/(r-v)$. Take $M_0=1.14$. We have\par
\eqblock{x_0>\ell M_0+(\mu+qv\ell/M_0)(x_0+Y_*),\qquad \mu+qv\ell/M_0<1 ,}
so $B\le1$ and (A) imply $ra>M_0>B$. Rescale to maximum one. From $g>g_0,\ \ell\le1/3$ and $(m-r)g+\ell+\tau-1\ge0$ we obtain $m/r>.563$. The general estimate in \paperref{locC.2}{Section~C.2} requires $H(g,A)\le0$, where $A=(q+vpm)L$ and $G-\mu L>0$. Yet this concave function is strictly positive at the indicated endpoints in $g$ on each of the two ranges. The endpoint choices are\par
\eqblock{\begin{array}{c|cc}
 m/r&g_{\min}&g_{\max}\\ \hline
[.563,.65]&0&(\ell+\tau-1)/(r-m)\\
{[.65,\infty)}&0&\ell(r/M_0-1)/m
\end{array}}
The two right endpoints follow from $e\ge0$ and the normalization, respectively. This contradiction proves the bound for the smaller complement. In the first row $r-m\ge.35r>0$ and in the second $m\ge.65r>0$. The rectangular domain used in \texttt{aux45.py} is $r=2+v+z,\ 0\le z,v\le1/6$. It contains the triangular range $v+z\le1/6$ required here.\par
\Needspace{4\baselineskip}\pdfbookmark[3]{D.2.2 A lower bound on the positive part by inserting the minimum}{h154}\phantomsection\label{locD.2.2}\headfour{D.2.2\quad A lower bound on the positive part by inserting the minimum}
Return to $N,k$, so $19/13\le r<1.5$. The complement of a failed star set has $k+h$ labels. Center the weights, reverse signs and consider the complementary $h$-sums. The preceding bound shows that the proportion of strictly positive $k$-sums is at least $.768(r-1)/r$. Accordingly set\par
\eqblock{\tau=.69,\qquad c=.768(r-1),\qquad
\beta_0=(1-\tau)/(1-c)>s,\qquad g_0=c\beta_0/r.}
Evaluate $x_0=Q_0/\tau$ and $Y_*=r/(r-v)$ with the outer parameters. Again normalize so that $\mathbb E F_+=pQ_0$. Write $a$ for the largest weight and $-B,-B_2$ for the two smallest in increasing order. We claim that\par
\eqblock{ra>.745\max(B,.689).}
Suppose otherwise. If $B\le.689$, then $ra\le.689$. Both initial inequalities in Section~D.2.1 still hold when $M_0$ is replaced by $.689$, contradicting (A). We may therefore assume $B\ge.689,\ ra\le.745B$. By (A) and $x>x_0$,\par
\eqblock{D=\sum_i w_i^2>D_0=(x_0-\ell B)/(\mu+qv\ell/B).}
Let $X',Y'$ be the sums of uniform $k$-sets containing and avoiding the minimum, respectively. Put $e'=\mathbb E(X')_+$, $t=e'/Q_0$ and $P=\Pr(Y'>0)$. As in \paperref{locC.2.2}{Section~C.2.2},\par
\eqblock{0\le t\le1-B,\quad P\le P_*(t)=\frac{\tau-Ct/(t+jB)}r,\quad h'=\mathbb E(Y')_+=\ell-e'/r.}
Remove a uniformly chosen summand from a sample for $Y'$ and insert the minimum. The resulting sum has the law of $X'$. Given the initial sample, its conditional mean is $(1-v)Y'-B$. Retaining only the contribution from $Y'>0$ gives\par
\eqblock{e'\ge(1-v)h'-BP,\qquad t\ge s-BP_*(t).}
In the first two rows of the next table, $s-BP_*(t)-t$ is strictly positive at both $0,t_0$ and concave in $t$. Hence $t>t_0$. The other rows use only $t\ge0$.\par
\par\noindent\makebox[\linewidth][c]{\small\renewcommand{\arraystretch}{1.23}\setlength{\tabcolsep}{5.5pt}\begin{adjustbox}{max width=.996\linewidth}\begin{tabular}{@{}lllll@{}}\toprule
Row & $B$ & $T$ & $t_0$ & $\delta$\\\midrule
1 & $[.689,.735]$ & $1.841-1.406B$ & $.548-.67B$ & 0\\
2 & $[.735,.783]$ & $1.622-1.11B$ & $.566-.69B$ & 0\\
3 & $[.783,.802]$ & $.753$ & 0 & $.119$\\
4 & $[.802,.86]$ & $.748$ & 0 & $.091$\\
5 & $[.86,.966]$ & $.748$ & 0 & 0\\
6 & $[.966,1]$ & $.748$ & 0 & 0\\
\bottomrule\end{tabular}\end{adjustbox}}\par
Apply the variance inequality for $B_2$ of \paperref{locC.2.2}{Section~C.2.2}, taking
\eqblock{\eta=1-j,\quad f=(1-v)/(1+r-3v),\quad C_s=f(r-2v)L,\quad V_s=f(r-v)L,\quad \sigma=jB-\eta B_2.}
If $B_2\ge TB$, use $z_1$ on $[TB,B]$ for rows 1--4 and $z_2$ on $[TB,1/\eta-B]$ for row 5. The difference of the two sides is concave in $B_2$ and strictly positive at both endpoints. An empty interval or the sixth row is excluded by $B_2\le1/\eta-B$. Thus $B_2<TB$.\par
Take $u=\ell B(T+v\ell)$, which controls both extremes since $u>(1-\ell)(.745B/r-v\ell B)$. Use $x',S',R$ from \paperref{locB.2.2}{Section~B.2.2} with $e'=Q_0t$. For $\theta=\ell B$, $\nu=G[D-(1+r)\ell B^2]$ and $\Gamma=uL/\ell+v\ell\nu/u$ we have $x'\ge x-S'$ and\par
\eqblock{\ell x'\le(\nu-\theta\Gamma+vL\theta^2)P+(\Gamma+(1-vL)\theta)h'.}
Where $\delta>0$ use $D\le x+Y_*$ for $0\le t\le\delta(1-B)$. In every row use $D\le(x'+R)/\eta$ for $\max(t_0,\delta(1-B))\le t\le1-B$. The bound $\ell>(G/\eta)(\tau/r+v\ell^2/u)$ permits the substitutions $x'=x_0-S'$ and, in the first interval, $x=x_0$. As in Section~B.2.2 take $P=0$ and the secant of $P_*$ on each interval (its value at the point for a singleton). These suffice by affinity in $P$ and $P_*''(t)=2CjB/[r(t+jB)^3]>0$. In both cases the right side minus the left side is convex in $t$ with strictly negative endpoint values, proving the claim.\par
\Needspace{4\baselineskip}\pdfbookmark[3]{D.2.3 Two restrictions on the conditional mean outside the star}{h155}\phantomsection\label{locD.2.3}\headfour{D.2.3\quad Two restrictions on the conditional mean outside the star}
Rescale to maximum one, denote the second largest weight by $b$ and write $-B$ for the new minimum. Here $B<r/.745$. Set $H_0=\ell(r/(.745\cdot.689)-1)$. Exchanging the maximum and tracking $\mathbb E F_+$ under rescaling gives\par
\eqblock{e\le e(g)=\frac{(m-r)g+\ell+\tau-1}{1-v/r},\qquad
 mg+e/r<H_0,\qquad e<Q_0(H_0+\ell+\tau-1-rg).}
The last inequality follows by eliminating $mg$ from the first two. Since $7g_0>H_0$, we have $m<7$. Applying (1) and Cauchy's inequality to $X$ gives\par
\eqblock{\tau-rg>1-\beta\ge\frac{C(Q_0+e)}{(1-j)Q_0+e}.}
The right side decreases with $e$. Substituting $g\ge.2561$ and the preceding upper bound on $e$ gives a contradiction, so $g<.2561$. Moreover, if $g\ge.20$, then $m>.90$ since $(r-.90)\cdot.20>\ell+\tau-1$.\par
We next show $m>.775$. Otherwise put $e_*=[(.775-r)g_0+\ell+\tau-1]/(1-v/r)\ge e$. Substitute $\beta_0,e_*$ into the estimate for the second largest weight in \paperref{locC.2}{Section~C.2} and into (D). We obtain $b<.25$ and $B<.63$. For the star sum $X$, inequality (A$-$) admits $u=.26$ because $u>(1-s)(.25+v\ell)$ and $u>s(.63-v\ell)$. Cauchy's inequality gives $\nu_X=\operatorname{Var}X\ge\nu_*=Q_0^2\beta_0/(1-\beta_0)$. With $D_u'=uL/\ell-vLQ_0$, inequalities (A$-$) and (1) give\par
\eqblock{\nu_X[\beta-(v\ell/u)(Q_0\beta+e)]-D_u'(Q_0\beta+e)-Q_0e-e(e+jQ_0)/C\le0 .}
The left side decreases in $e$ and increases in $\beta$ since $\nu_*(1-v\ell Q_0/u)>D_u'Q_0$. At $e_*,\beta_0,\nu_*$ the left side is strictly positive. In particular the coefficient of $\nu_X$ there is positive, a contradiction.\par
\Needspace{4\baselineskip}\pdfbookmark[3]{D.2.4 Completing the exchange argument outside the star}{h156}\phantomsection\label{locD.2.4}\headfour{D.2.4\quad Completing the exchange argument outside the star}
For any $u\ge\max\{(1-\ell)(b+v\ell),\ell(B-v\ell)\}$ with $u>0$ put\par
\eqblock{D_u=1+(m+\ell)v\ell/u,\qquad E_0(g)=\frac{mg+\ell+e(g)+(1-v/r)e(g)(e(g)+jQ_0)/C}{1-v}.}
When $1-\mu D_u>0$, the exchange bound of \paperref{locC.2.4}{Section~C.2.4} for the sum $Y$ outside the star requires\par
\eqblock{(1-gD_u)m^2-D_u(E_0(g)-\ell^2)-u(L/\ell)(m+\ell)+\ell(1-vL)m-vL\ell^2\le0.}
The left side is concave in $g$ since the only quadratic term is $-D_u(1-v/r)e(g)^2/[C(1-v)]$. Initially take $u=\ell(r/.745-v\ell)$. Since $m\le k$, we have $1-\mu D_u>0$. For $2.30\le m\le7$ the left side is strictly positive at both $g=0,.2561$. For $2.15\le m\le7$ the same holds at $g=0,.245$. Consequently $m<2.30$, and $m\ge2.15$ requires $g>.245$.\par
For the remaining ranges use the columns labelled I below. The columns for II will be used in Section~D.2.5. Put $\beta_*=1-\tau+rg_*$. Take $e_*=e(g_*)$ in the first seven rows, $e_*=[(m-1.46)g^*+\ell+\tau-1]/(1-v/r)$ in rows 8--12 and $e_*=Q_0(H_0+\ell+\tau-1-rg_*)$ in the final two. In each case $\beta\ge\beta_*,e\le e_*$.\par
\par\noindent\makebox[\linewidth][c]{\small\renewcommand{\arraystretch}{1.23}\setlength{\tabcolsep}{5.5pt}\begin{adjustbox}{max width=.996\linewidth}\begin{tabular}{@{}lllllll@{}}\toprule
Row & $g_*$ & $g^*$ & $m$ (I) & $u$ (I) & $m$ (II) & $u$ (II)\\\midrule
1 & $g_0$ & $.125$ & $[.775,1.10]$ & $.877m-.435$ & $[.715,1.05]$ & $.85m-.369$\\
2 & $g_0$ & $.125$ & $[1.10,1.22]$ & $.336m+.160$ & $[1.05,1.18]$ & $.29m+.225$\\
3 & $g_0$ & $.125$ & $[1.22,1.46]$ & $.617$ & $[1.18,1.42]$ & $.62$\\
4 & $.125$ & $.16$ & $[.775,1.23]$ & $.83m-.45$ & $[.715,1.12]$ & $.86m-.445$\\
5 & $.125$ & $.16$ & $[1.23,1.46]$ & $.63m-.205$ & $[1.12,1.42]$ & $.35m+.155$\\
6 & $.16$ & $.20$ & $[.775,1.46]$ & $.68m-.44$ & $[.715,1.42]$ & $.68m-.365$\\
7 & $.20$ & $.2561$ & $[.90,1.46]$ & $.40m-.10$ & $[.85,1.42]$ & $.40m-.10$\\
8 & $g_0$ & $.175$ & $[1.46,2.15]$ & $.31m+.205$ & $[1.42,2.15]$ & $.31m+.205$\\
9 & $.175$ & $.21$ & $[1.46,2.15]$ & $.38m+.060$ & $[1.42,2.15]$ & $.37m+.11$\\
10 & $.21$ & $.235$ & $[1.46,2.15]$ & $.717m-.68$ & $[1.42,2.15]$ & $.725m-.633$\\
11 & $.235$ & $.245$ & $[1.46,2.15]$ & $.645m-.60$ & $[1.42,2.15]$ & $.645m-.60$\\
12 & $.245$ & $.2561$ & $[1.46,2.15]$ & $.64m-.625$ & $[1.42,2.15]$ & $.64m-.61$\\
13 & $.245$ & $.250$ & $[2.15,2.30]$ & $.79$ & $[2.15,2.30]$ & $.79$\\
14 & $.250$ & $.2561$ & $[2.15,2.30]$ & $.76$ & $[2.15,2.30]$ & $.76$\\
\bottomrule\end{tabular}\end{adjustbox}}\par
If $g_*>g^*$ or $e_*<0$, discard the corresponding region. To control the positive end of $u$ we use $b\le1$ directly in rows 3, 8, 13 and 14, and the estimate for the second largest weight elsewhere. For the negative end use $e\ge srL(B-1)$ in rows 2, 3, 5, 8 and 9, and (D) elsewhere. In each row $1-\mu D_u>0$, but the left side of the necessary inequality is strictly positive at both $g_*,g^*$, a contradiction.\par
The rational comparisons for range I are in \texttt{aux45.py}. Apart from the inner parameters specified above, the verification covers $19/13\le r\le1.5,\ 0\le v\le1/13$ and the continuous intervals in the tables. In the program $\beta$ denotes $\beta_0$. Every terminating decimal is an exact rational.\par
\Needspace{4\baselineskip}\pdfbookmark[3]{D.2.5 Extension to 17/7<N/k <= 32/13 for k >= 20}{h157}\phantomsection\label{locD.2.5}\headfour{D.2.5\quad Extension to $17/7<N/k\le32/13$ for $k\ge20$}
We prove $Q(N,k)\ge.69\,k/N$. We follow Sections D.2.1--D.2.4 with the changes listed below, adding a variance estimate conditional on selecting both extreme weights.\par
{\sffamily\bfseries\color{accent} The inner estimate.} Write $h=N-2k$. From $7h-3k\ge1$ and $k\ge20$ we get $h\ge9$ and $k/h\le7/3-1/(3h)$. For the inner population of Section~D.2.1 take\par
\eqblock{13/6\le r=k/h\le7/3-v/3,\quad 0<v=1/h\le1/9,\quad
\tau=.345r,\quad c=1-1/(r-v),\quad M_0=1.21 .}
For the sign checks put $r=13/6+z(1-2v),\ 0\le z\le1/6$. Here $c$ is the coefficient from (1) and Cauchy's inequality after centering, as in Section~D.2.1. Again take $\beta_0=(1-\tau)/(1-c)$ and $g_0=c\beta_0/r$. From $.47rg_0>\ell+\tau-1$ we get $m/r>.53$. Replacing $.563$ by $.53$ in the endpoint table of that section leaves all endpoint values strictly positive in both ranges. Thus\par
\eqblock{Q(k+h,h)\ge .345(k/h)\frac h{k+h}=.345\frac k{k+h}.}
{\sffamily\bfseries\color{accent} The outer parameters.} Return to $N,k$, so $10/7+v/7\le r\le19/13,\ 0<v\le1/20$. In the verification take $r=10/7+v/7+z,\ 0\le z\le19/13-10/7$, extending the right endpoint slightly. The preceding bound permits $c=.345$ in Section~D.2.2 and still gives $\beta_0>s$. Keep the first four rows of that table. Move the boundary between rows 5 and 6 to $.925$ and take $T=.772,.84$, respectively. This still yields $ra>.745\max(B,.689)$. In Section~D.2.3, for $g\ge.20$ use $m>.85$. Replace $.775,.25,.63,.26$ in the last paragraph there by $.715,.24,.675,.28$, respectively, to obtain $m>.715$.\par
The arguments in Section~D.2.4 proving $m<2.30$ and showing that $m\ge2.15$ implies $g>.245$ are unchanged. In the three-part definition of $e_*$ replace $1.46$ by $1.42$. Use columns II of the table in Section~D.2.4. In rows 3, 8, 9, 13 and 14 use $b\le1$ directly, and elsewhere use the estimate for the second largest weight. Again use $e\ge srL(B-1)$ in rows 2, 3, 5, 8 and 9. Use the estimate below for row 1 and (D) in the other rows.\par
{\sffamily\bfseries\color{accent} Bounding the minimum in row 1.} Let $d$ be the sum of squares after scaling the maximum to one. Put $z=e/s,\ \rho=rL$. The mean and variance on the star and the bound $\mathbb E X_+^2\ge (Q_0+e)^2/(1-\beta)$ give\par
\eqblock{d\ge d_0(z)=(1+r)\ell+\frac{Q_0^2\beta_*+2Q_0sz}{(1-\beta_*)jQ_0}.}
Let $W$ denote the star sum conditional on also including the minimum. Sampling the remaining $k-2$ labels gives\par
\eqblock{\begin{gathered}
 f_w=(1-2v)/(1+r-3v),\quad C_w=f_w(r-v)L,\quad V_w=f_wrL,\\
 \mathbb E W=\sigma=\rho(1-B),\qquad
 \operatorname{Var} W=V_w[d-1-B^2-vL(1-B)^2].
\end{gathered}}
Since $\mathbb E W_-\le z$, we also have $\mathbb E W_+\le z+\sigma$. Apply (1) to $\pm W$ and add to obtain\par
\eqblock{P(B,z)=C_wV_w[d_0(z)-1-B^2-vL(1-B)^2]-(1-f_w-C_w)\sigma^2-2z(z+\sigma)\le0 .}
If $\ell(B-v\ell)\ge u$, then $B_0=u/\ell+v\ell\le B\le1+z/\rho$. The left side above is concave in $B$, so it suffices to test $B=B_0,1+z/\rho$. Since $z\ge\max(0,\rho(B_0-1))$, we can enlarge the range of $z$ to $[.58\rho(B_0-1),e_*/s]$ at the first endpoint and use $[0,e_*/s]$ at the second. After either substitution the expression is concave in $z$, with $z+\sigma=0$ at the second endpoint. The resulting four endpoint values are strictly positive, a contradiction.\par
Thus the indicated $u$ is admissible in every row. The bound $1-\mu D_u>0$ and the endpoint contradictions in $g$ from Section~D.2.4 all hold. The program \texttt{aux20.py} checks the signs over the stated continuous ranges of both the inner and the outer parameters.\par
\Needspace{6\baselineskip}\pdfbookmark[2]{D.3 Normalization, spectral projection and the second largest weight}{h158}\phantomsection\label{locD.3}\headthree{D.3\quad Normalization, spectral projection and the second largest weight}
Return to the original population, with $r=(n-k)/k,\ v=1/k$, and put $\eta=1-v/r$. In a strict counterexample normalized to have maximum one, we show that the second largest weight $a$, the sum of squares $d$ and the probability $\beta$ of failure conditional on including the maximum satisfy\par
\eqblock{\boxed{\beta>b_0,\qquad d<7.25,\qquad
 a\le.72\ \Longrightarrow\ d<6.10,\qquad a>.21.}}
Both ranges use the complement factor $\tau=.69$ from Section~D.2. The following table specifies the parameters, with $\delta$ the nonnegative offset defined in its first row.\par
\par\noindent\makebox[\linewidth][c]{\small\renewcommand{\arraystretch}{1.23}\setlength{\tabcolsep}{5.5pt}\begin{adjustbox}{max width=.996\linewidth}\begin{tabular}{@{}lll@{}}\toprule
Parameter & Range I & Range II\\\midrule
$\delta$ & $r-32/13$ & $r-17/7-v/7$\\
Upper bound on $\delta$ & $1/26$ & $3/91$\\
$b_0$ & $.30+.24v$ & $.296+.22v$\\
$\omega$ & $(1/r-1/r^2)/2+.166v+.21v^2$ & $(1/r-1/r^2)/2+.168v+.21v^2$\\
$S$ & $.7034-.50v-.077\delta$ & $.7062-.50v-.079\delta$\\
$\alpha$ & $1+.294v+.20v^2$ & $1+.292v+.20v^2$\\
\bottomrule\end{tabular}\end{adjustbox}}\par
For range II the sign tests use the entire rectangle $0\le v\le1/20$, $0\le\delta\le3/91$. At $v>0$ this extends slightly past $r=32/13$. The extension applies to the rational comparisons alone. For a population we first select its range in Section~D.1 and apply the corresponding bound of Section~D.2. Any comparison divided by $v$ uses $v>0$, even when the simplified expression is tested also at $v=0$.\par
\Needspace{4\baselineskip}\pdfbookmark[3]{D.3.1 The extreme weights and a spectral estimate}{h159}\phantomsection\label{locD.3.1}\headfour{D.3.1\quad The extreme weights and a spectral estimate}
Normalize by $\mathbb E F_+=pQ_0$. Denote the extreme weights by $a_0,-B$ and let $F$ be the uniform $k$-sum. In the general estimates of Section~D.2 take $\tau=1$ for the target in the original population only. Then $x=\mathbb E F_+^2/(pQ_0)>Q_0$ and $y=\mathbb E F_-^2/(pQ_0)\le r/(r-v)$. We claim that $ra_0>\max(B,.56)$.\par
If $ra_0,B\le.56$, apply (A) with $u=.56p$. Lowering $x$ to $Q_0$ and raising $y$ to $r/(r-v)$ gives a contradiction by the inequalities\par
\eqblock{Q_0-.56\ell-(p+qv\ell/.56)(Q_0+r/(r-v))>0,\qquad p+qv\ell/.56<1.}
Suppose $ra_0\le B$ and $.56\le B\le.625$. Put $D=x+y,\ H=p+qv\ell/B$. Apply (A) with $u=Bp$. Then condition on the presence of the minimum and use the variance bound preceding (C) in \paperref{locA.1}{Section~A.1} to obtain\par
\eqblock{\begin{gathered}
 x\le\ell B+H D,\qquad (1-j)D\le x+R(B),\\
 R(B)=(1-2j)B^2+\frac{(1-B)(1-B+LB)}{1-L}.
\end{gathered}}
These bounds are incompatible since $1-j>H$ and $(Q_0-\ell B)(1-j)>H(Q_0+R(B))$. For $B\ge.625$ and $ra_0\le B$, apply the test for sums avoiding the minimum in \paperref{locC.3.1}{Section~C.3.1}. Here $\pi<1/r$ and $0\le t\le(1-B)/B\le3/5$. The derivative bound $(1-vp)(r-1)-1-vL$ is positive, and the left side at $\pi=1/r$ is positive on this whole $t$-interval. This proves $ra_0>\max(B,.56)$.\par
Rescale the maximum to one, so $B<r$. Use $X,Y,\beta,g,e,m,t$ as in Section~C.3.1, with $g=\Pr(Y>0)$, $e=\mathbb E X_-$ and $t=\mathbb E(Y^2\mid Y>0)$. Thus $0<g<\beta/r,\ g\le1-\beta,\ g<p$. With the tabulated $S,\omega$ both terms in the squared norm bound of that section are strictly below $S^2$ (including the factor $r^2$). For $\tau=.69$ the same disjoint sampling argument gives
\eqblock{\tau\le (1+\omega)\beta+S\sqrt{(1-\beta)(1-\beta/r)/r}.}
At $\beta=b_0$ the positive gap $\tau-(1+\omega)b_0$ exceeds the radical term including its coefficient, as checked by squaring. Concavity and the value at $\beta=1$ give $\beta>b_0$.\par
\Needspace{4\baselineskip}\pdfbookmark[3]{D.3.2 The sum of squares}{h160}\phantomsection\label{locD.3.2}\headfour{D.3.2\quad The sum of squares}
Apply the corresponding row of \paperref{locC.3.2}{Section~C.3.2} with $\kappa=.56$ and $\zeta=1.02$. This yields $m_L<m<1.72$ and $d<7.25$. We retain the notation of (Y) and the bounds on $\Phi,\mathcal V$ in \paperref{locB.3.2}{Section~B.3.2}.\par
For $a\le.72$ use the refinement at the end of Section~C.3.2 twice. Starting from $m<m_*$, the bounds $B\le1+e/(srL)$ and $e\le z(b_0/r)$ allow the radius $H$ in (Y) for the successive triples
\eqblock{(m_*,H,m')=(1.72,.60,1.36),\qquad (1.36,.55,1.29).}
In each step $G-pA'>0$ and $\Phi>0$ at $b_0/r,p$ on $m'\le m\le m_*$, forcing $m<m'$. At the same endpoints in the second step $\mathcal V(\cdot\,;6.10)>0$ for $m_L\le m\le1.29$, giving $d<6.10$. See \texttt{energy.py} and \texttt{energy20.py}.\par
\Needspace{4\baselineskip}\pdfbookmark[3]{D.3.3 A spectral projection with weights on the failed samples}{h161}\phantomsection\label{locD.3.3}\headfour{D.3.3\quad A spectral projection with weights on the failed samples}
Suppose $a\le.21$. Section~D.3.2 gives $m_L<m<1.29$. We derive the projection bound also used in \paperref{locE.3.4}{Section~E.3.4}. It uses the norm bound $S$ for $r\mathcal U(\mathcal P+\omega I)$ on mean-zero functions, the complement bound $\tau/r$ and $0<g<\beta/r<1/2$. We first derive (P), then use $m<r$ to bound the variance.\par
Write $x=\mathbb E X_-^2$, $w=m+\ell$, $\nu_X=\operatorname{Var}X$, $\nu=\operatorname{Var}Y$ and $h_Y=\mathbf1_{Y>0}$. To count failures with extra weight on the negative part, take $c\ge0$ and put\par
\eqblock{f_c=\mathbf1_{X<0}+c X_-,\qquad
 \mathbb E f_c=\beta+ce,\qquad V_c=\operatorname{Var}f_c=\beta+2ce+c^2x-(\beta+ce)^2 .}
If a star sample fails, replacing the maximum preserves failure, so $\mathcal U h_Y=0$. On the same event $\mathcal U\mathcal P h_Y\ge\tau/r$, since extending and then taking a disjoint set is equivalent in law to sampling uniformly in the complement of the failed set. Both pointwise relations can be multiplied by $f_c$.\par
Project the centered functions $f_c,h_Y$ onto $(X-Q_0)/\sqrt{\nu_X}$ and $(Y+\ell)/\sqrt{\nu}$, respectively. Both variances are positive since $g>0$ and $\mathbb E Y<0$. The projection coefficients are $-a_X,a_Y$, respectively, where\par
\eqblock{a_X=\frac{\beta Q_0+e+c(Q_0e+x)}{\sqrt{\nu_X}},\qquad a_Y=\frac{wg}{\sqrt{\nu}}.}
The two directions correspond under $\mathcal U$ and its adjoint, and $\mathcal P$ acts by a scalar on the linear layer. There are therefore no cross terms between the projections and the remainders. The projected terms contribute at most $Sa_Xa_Y$, and the remainders at most $S\sqrt{(V_c-a_X^2)(g(1-g)-a_Y^2)}$. Applying the arithmetic--geometric mean inequality with parameter $\theta>0$ to the latter gives\par
\eqblock{\tau(\beta+ce)\le(1+\omega)r(\beta+ce)g+
\frac S{2\theta}\left[\theta^2 V_c+g(1-g)-(\theta a_X-a_Y)^2\right].}
Since $G\ge\alpha^2 jQ_0$, completing a square gives, for every $\xi>0$,\par
\eqblock{(\theta a_X-a_Y)^2\ge 2\xi[\theta\alpha(\beta Q_0+e+c(Q_0e+x))-wg]-\xi^2\nu .}
Here $\sqrt{\nu/\nu_X}=\sqrt{G/(jQ_0)}\ge\alpha>0$ multiplies the nonnegative numerator of $a_X$. After substitution the coefficients of $g$ and $g(1-g)$ are nonnegative. Increasing $g$ to $\beta/r$ yields the necessary condition\par
\eqblock{\begin{aligned}
0\le I_c(\beta,e,x,\nu)={}&((1+\omega)\beta-\tau)(\beta+ce)\\
 &+\frac S{2\theta}\left[\theta^2 V_c+\frac\beta r(1-\frac\beta r)
 -2\xi\left(\theta\alpha(\beta Q_0+e+c(Q_0e+x))-\frac{w\beta}r\right)+\xi^2\nu\right].
\end{aligned}\qquad\text{(P)}}
Now take $m<r$. From $\beta+\eta e\le mg+\ell$ and $\beta\ge b_0>0$ we obtain\par
\eqblock{g<\frac\beta r\le\bar g=\frac{\ell-\eta e}{r-m},\qquad 0\le e\le z_b=z(b_0/r).}
Write $D=1+w v\ell/H,\ J_H=w(HL/\ell+vL\ell)-\ell m$. For an admissible radius $H$ in (Y), $m^2\le t\le D\nu+J_H$. Keeping the actual value of $x$, set\par
\eqblock{U_x(e,g)=\frac{mg+\ell+e+\eta x}{1-v}-\ell^2,\qquad
 N_Y=\frac{U_x(e,\bar g)+\bar g J_H}{1-D\bar g}.}
The exchange of the maximum gives $\nu\le U_x(e,g)+gt$ before applying $x\le X_0(e)=e(e+jQ_0)/C$. Increase $g$ to $\bar g$ and insert the upper bound on $t$. If $D\ell/(r-m)<1$ this yields $\nu\le N_Y$.\par
{\sffamily\bfseries\color{accent} A variance bound for any $0<b\le\beta$.}
For an admissible radius $h_x$ in (A$-$) put
\eqblock{D_x=h_xL/\ell-vLQ_0,\qquad L'=v\ell/h_x,\qquad K'=1-L'Q_0.}
The exchange inside the star gives
\eqblock{(K'\beta-L'e)\nu_X\le D_x(Q_0\beta+e)+Q_0e+x.}
Assume $D_x>0$ and $K'b-L'e>0$, so $K'>0$. Divide by $\beta$ and increase $1/\beta$ to $1/b$. This can only decrease the coefficient of $\nu_X$ and increase the right side. Since $\nu=G\nu_X/(jQ_0)$,
\eqblock{\begin{aligned}
 \nu\le N_X(b)&=\frac G{jQ_0}\frac{D_x(Q_0 b+e)+Q_0e+x}{K'b-L'e}\\
 &=\frac G{jQ_0}\left[\frac{D_x Q_0}{K'}+
 \frac{(D_x/K'+Q_0)e+x}{K'b-L'e}\right].
\end{aligned}}
The second form shows that $N_X(b)$ is nonincreasing and convex in $b$. In D.3.4 we fix $b=b_0$. In E.3.4 we take $b=\beta$, so each endpoint for $\beta$ enters both the projection and the variance bound.\par
For $N=N_X(b)$ or $N_Y$ and a multiplier $W\ge0$, combine (P) with $m^2\le D\nu+J_H$ and increase $\nu$ to $N$. We obtain
\eqblock{I_c(\beta,e,x,N)+W(DN+J_H-m^2)\ge0.\qquad\text{(W)}}
The coefficients of $x$ in $N_X(b)$ and $N_Y$ are respectively
\eqblock{\frac G{jQ_0(K'b-L'e)},\qquad \frac{\eta}{(1-v)(1-D\bar g)}.}
Both are at least $G/(jQ_0)=\eta/(1-v)\ge\alpha^2$, since $0<K'b-L'e\le b\le1$ and $0<1-D\bar g\le1$ on the respective branches. Thus the coefficient of $x$ in (W) is at least $S(\theta c-\xi\alpha)^2/(2\theta)\ge0$. We may replace $x$ throughout (W) by $X_0(e)$.\par
\Needspace{4\baselineskip}\pdfbookmark[3]{D.3.4 Absolute value of the minimum at most .74}{h162}\phantomsection\label{locD.3.4}\headfour{D.3.4\quad Absolute value of the minimum at most $.74$}
If $B\le.74$, the radii for $Y,X$ may be taken to be $H=\ell(.74-v\ell),\ h_x=s(.74-v\ell)$, respectively. These exceed $(1-\ell)(.21+v\ell)$ and $(1-s)(.21+v\ell)$, respectively, and $D\ell/(r-m)<1$. Take $\theta=1.47$ and the remaining parameters as follows.\par
\par\noindent\makebox[\linewidth][c]{\small\renewcommand{\arraystretch}{1.23}\setlength{\tabcolsep}{5.5pt}\begin{adjustbox}{max width=.996\linewidth}\begin{tabular}{@{}llllll@{}}\toprule
Range & $c$ & $\xi$ & $e_c$ & $W_X$ & $W_Y$\\\midrule
I & $.46$ & $.65$ & $.054$ & $.063(m-m_L)$ & $.216(m-.40)$\\
II & $.47$ & $.68$ & $.050$ & $.065(m-m_L)$ & $.245(m-.40)$\\
\bottomrule\end{tabular}\end{adjustbox}}\par
For $e\le e_c$ take $N=N_X(b_0)$ and $W=W_X$. We have $D_x>0$ and $K'b_0-L'e_c>0$. For $e\ge e_c$ take $N=N_Y$ and $W=W_Y$. In this branch $m\ge r[1-(\ell-\eta e_c)/b_0]>.40$. Thus $W\ge0$ in each case and (W) holds with $x=X_0(e)$.\par
The terms involving $\beta$ are $A_2\beta^2+(A_1+A_c e)\beta$. For the convexity argument let $K_x$ denote, at fixed $\nu$, the coefficient of $x$ in (P). Then\par
\eqblock{\begin{aligned}
 A_2&=1+\omega-S(\theta^2+1/r^2)/(2\theta)>0,\\
 A_1&=-\tau+S[\theta^2+1/r-2\xi(\theta\alpha Q_0-w/r)]/(2\theta),\\
 A_c&=c(1+\omega-S\theta)>0,\qquad
 K_x=S(\theta^2c^2-2\xi\theta\alpha c)/(2\theta).
\end{aligned}}
With $N_X(b_0)$ the only dependence on $\beta$ is the convex quadratic above. We test $\beta=b_0,r\bar g$, keeping $b=b_0$ in $N_X$ at both endpoints. For $N_Y$, when $m\ge.40$ we have $2A_2b_0+A_1>0$, so only $\beta=r\bar g$ is needed. We show that after these substitutions the endpoint values of $e$ suffice as well. Put $\rho=r\eta/(r-m)$.\par
{\sffamily\bfseries\color{accent} The bound $N_X(b_0)$.} The denominator is positive, affine and decreasing. Its reciprocal has a convergent geometric series with nonnegative coefficients on $[0,e_c]$. The numerator has nonnegative coefficients, so the coefficient of degree two in $N_X(b_0)$ is at least $G/(jQ_0 b_0 C)$. At $\beta=b_0$ the quadratic coefficient on the left of (W) is at least\par
\eqblock{-S\theta c^2/2+K_x/C+\frac{S\xi^2G}{2\theta jQ_0 b_0 C}>0.}
Taking $\beta=r\bar g$ instead increases this coefficient by $A_2\rho^2-A_c\rho>0$. All higher coefficients are nonnegative, so the expression is convex in $e$.\par
{\sffamily\bfseries\color{accent} The bound $N_Y$.} Dividing the quadratic numerator by the affine denominator gives remainder $U(z_*,1/D)+J_H/D>0$, where $z_*=[\ell-(r-m)/D]/\eta$ is the zero of the denominator. Thus $N_Y$ is convex on the interval in use. Apart from the terms containing $N_Y$, the remaining quadratic coefficient is $A_2\rho^2-A_c\rho-S\theta c^2/2+K_x/C>0$, giving the same conclusion.\par
At the indicated endpoints for $\beta$, use $N_X(b_0)$ at $e=0,e_c$ and $N_Y$ at $e=e_c,z_b$. The left side of (W) is strictly negative in each case. To check the signs, subdivide the $m$ interval in range I at $.70,.82,.95$. In range II subdivide at $.70,.76,.95$, with an additional cut in the $N_X$ case at $.40$ and in the $N_Y$ case at $.53$. The programs are \texttt{weight.py} and \texttt{weight20.py}.\par
\Needspace{4\baselineskip}\pdfbookmark[3]{D.3.5 Absolute value of the minimum at least .74}{h163}\phantomsection\label{locD.3.5}\headfour{D.3.5\quad Absolute value of the minimum at least $.74$}
Let $X_{10},X_{11},Y_{00}$ be the random sums conditional on including only the maximum of the two extreme labels, both extremes, and neither extreme, respectively. Write $\beta_{10},\beta_{11}$ for the failure probabilities of the first two. Drawing $k$ labels from the complement of a sample containing both extremes gives a marginally uniform sample avoiding both. Hence\par
\eqblock{(\tau/r)\beta_{11}\le\Pr(Y_{00}>0)\le g/(1-\ell)<\beta/[r(1-\ell)] .}
From $\beta=s\beta_{11}+(1-s)\beta_{10}$ we get\par
\eqblock{\beta_{10}>P_0\beta,\qquad P_0=\frac{1-s/[(1-\ell)\tau]}{1-s},\qquad sP_0>.164.}
In a sample for $X_{10}$, replace a uniformly chosen label other than the maximum by the minimum. When the original sum is $z<0$ the conditional mean of the new sum is $z-(z-1)/(k-1)-B$. Thus\par
\eqblock{e\ge s\beta_{10}(B-v/(1-v))\ge c_B\beta,\qquad
 c_B=.164(B-v/(1-v)),\qquad
 g<\beta/r\le g_*=\frac\ell{r-m+r\eta c_B}.}
Alternatively replace the maximum by a uniform unused label other than the minimum. This gives the distribution of $Y_{00}$. Given an initial sum $z<0$, the conditional mean of the new sum is $z-1+(B-z)/(n-k-1)$. Thus\par
\eqblock{\mathbb E(Y_{00})_-\ge (1-Bv/(r-v))P_0\beta .}
Since $\mu_0=\mathbb E Y_{00}=L(B-1)$ and $h=\mathbb E(Y_{00})_+\le mg/(1-\ell)$, we have\par
\eqblock{L(B-1)+\beta\left[P_0(1-Bv/(r-v))-\frac{m}{r(1-\ell)}\right]\le0.\qquad\text{(M)}}
As $L-P_0v/(r-v)>0$, for the actual $\beta\le1$ the left side of (M) increases with $B$. If $m\le m_0$, first replace $B$ by the lower endpoint $b$ of the range to be excluded, then increase $m$ to $m_0$. The resulting affine function of $\beta$ is strictly positive at both $b_0,r\ell/(r-m_0)$. Thus $B<b$, with the parameters in the next table.\par
\par\noindent\makebox[\linewidth][c]{\small\renewcommand{\arraystretch}{1.23}\setlength{\tabcolsep}{5.5pt}\begin{adjustbox}{max width=.996\linewidth}\begin{tabular}{@{}llll@{}}\toprule
Range & $m_0$ & $b$ & $m_1$\\\midrule
I & $1.29$ & $1.35$ & $1.11$\\
I & $.90$ & $.95$ & $.99$\\
II & $1.29$ & $1.40$ & $1.11$\\
II & $.92$ & $.97$ & $.99$\\
\bottomrule\end{tabular}\end{adjustbox}}\par
Conversely, suppose $B\le b$. In (Y) take $H=\ell(b-v\ell)$, which exceeds $(1-\ell)(.21+v\ell)$. The bound $\nu\le N_Y$ from Section~D.3.3 together with $x\le X_0(e)$ gives\par
\eqblock{D U(e,\bar g)+J_H-m^2(1-D\bar g)\ge0.}
Here $D\ell/(r-m)<1$. The left side is convex in $e$ and strictly negative for $m_1\le m\le1.29$ at both $0,z_b$. Thus $B\le b$ implies $m<m_1$. The two implications use different columns for $m$ in the table.\par
Finally apply (1) separately to $Y_{00}$ and $-Y_{00}$. Write\par
\eqblock{f_0=\frac1{1+r-3v},\quad C_0=L(1-f_0),\quad G_0=L(r-2v)f_0,\qquad h_*=\frac{mg_*}{1-\ell}.}
Since $h_*\ge h\ge\max(0,\mu_0)$, adding the two bounds gives\par
\eqblock{\operatorname{Var}(Y_{00})\le \frac{2h_*(h_*-\mu_0)}{C_0}+(1/L-1)\mu_0^2.}
Removing the minimum from the population outside the star reduces the centered sum of squares by $(B-v\ell)^2L/\ell$. The sampling variance formula gives\par
\eqblock{\nu\le V=G\left[(B-v\ell)^2L/\ell+
 \frac{2h_*(h_*-\mu_0)/C_0+(1/L-1)\mu_0^2}{G_0}\right].}
The next table covers all remaining cases. In its first column of $m$ intervals take $c=0,\ \theta=1.49,\ \xi=.61$. The right side of (P) decreases in $e$. After substitution of $e=c_B\beta,\ \nu=V$ it is convex in $\beta$, with quadratic coefficient $1+\omega-S(\theta^2+1/r^2)/(2\theta)>0$, and strictly negative at both $\beta=b_0,rg_*$. In the second column of $m$ intervals take $H=\ell(B-v\ell)$. We obtain $DV+J_H-m^2<0$ directly.\par
\par\noindent\makebox[\linewidth][c]{\small\renewcommand{\arraystretch}{1.23}\setlength{\tabcolsep}{5.5pt}\begin{adjustbox}{max width=.996\linewidth}\begin{tabular}{@{}llll@{}}\toprule
Range & $B$ & $m$ for (P) & $m$ for (Y)\\\midrule
I & $[.74,.95]$ & $[m_L,.733]$ & $[.733,.99]$\\
I & $[.95,1.35]$ & --- & $[.90,1.11]$\\
II & $[.74,.86]$ & $[m_L,.70]$ & $[.70,.99]$\\
II & $[.86,.97]$ & $[m_L,.74]$ & $[.74,.99]$\\
II & $[.97,1.40]$ & --- & $[.92,1.11]$\\
\bottomrule\end{tabular}\end{adjustbox}}\par
Together the two contradictions exclude $a\le.21$. The computations are in \texttt{large.py} and \texttt{large20.py}.\par
\Needspace{6\baselineskip}\pdfbookmark[2]{D.4 Counting with the two or three largest weights}{h164}\phantomsection\label{locD.4}\headthree{D.4\quad Counting with the two or three largest weights}
\Needspace{4.5\baselineskip}{\sffamily\bfseries\color{accent} Lemma.} Suppose $k\ge13,\ v=1/k,\ 32/13\le r=(n-k)/k\le5/2$. Normalize the maximum to one and denote the second and third largest weights by $a,c$. If a strict counterexample satisfies\par
\eqblock{a\ge.21,\qquad \beta\ge b_0=.30+.24v,\qquad d\le7.25,\qquad a\le.72\ \Longrightarrow\ d\le6.10.}
then $a>.69,\ c<.35$. The first conclusion follows by counting with two distinguished labels and the second by the three-label estimate in Section~D.4.4.\par
\Needspace{4\baselineskip}\pdfbookmark[3]{D.4.1 Common notation}{h165}\phantomsection\label{locD.4.1}\headfour{D.4.1\quad Common notation}
Use the notation and the truncation and exchange bounds of \paperref{locC.4}{Section~C.4} for $m=2,3$. Thus $A$ is the sum of the distinguished weights, $Z_i$ is a uniform $(k-i)$-sum on the $M=n-m$ remaining labels and $Z=Z_1$. With $C=p(1-f)$ and $\phi=\mu+e-T$ we have
\eqblock{(h+b)g_h\ge\phi-(1-h)g_1,\qquad \rho F\ge J T .}
Each row verifies the quadratic test of Section~C.4 for $\rho F\ge JT$. With $M'=vM,\ U'=vU$ use $R(B)=(r-mv)B+vA$, $L=M'B+vA$ and $t=(U'-v)/J$. In the absence of an explicit upper bound on $\sigma$ we check $R(B)^2>d_0-\sum_{\rm heads}h^2$. For $\sigma>R(B')$ the same conditioning as in Section~C.4 gives\par
\eqblock{e\ge e_0(B')=p\left[\frac{U}{M-1}(R(B')-A/M)-\mu\right].}
\Needspace{4\baselineskip}\pdfbookmark[3]{D.4.2 The gain from replacement in the count with two distinguished labels}{h166}\phantomsection\label{locD.4.2}\headfour{D.4.2\quad The gain from replacement in the count with two distinguished labels}
Suppose to the contrary that $.21\le a\le.69$, and take $d_0=6.10$. Write $g=g_1,\ \delta=\delta_{1a}$. Dividing both the number of positive sums and the target by $\binom M{k-1}$, we find that a counterexample requires\par
\eqblock{\rho F+g+g_a-\lambda\delta<1.}
We have $\delta\le\min\{1-g,e/a\}$. Indeed, on failure with both labels present, $Z_2\le-A$. After adding a uniformly chosen tail weight, the sum $1+Z$ remains negative, and its conditional mean is at most $-a$. Splitting the star according to whether the second largest label is present gives\par
\eqblock{g\le \min\{1-b_0,\,1-(1+\lambda)b_0+\lambda e/a\}.}
{\sffamily\bfseries\color{accent} The interval $.21\le a\le.34$.} Replacing a uniformly chosen weight among the $k$ tail weights by $a$ cannot decrease the sum, so $g_a\ge F$. Choose $J(a+b)<1$ and put\par
\eqblock{j_*=\frac{(\rho+1)J}{\rho+(a+b)J},\qquad D=1-(1-a)j_*.}
Then $j_*>J$ and $j_*(a+b)<1$. Split the coefficient of $g_a$ into $j_*(a+b)$ and the remainder. Use truncation for the first part and $g_a\ge F$ for the second to obtain\par
\eqblock{\rho F+g+g_a\ge [\rho+1-j_*(a+b)]F+j_*\phi+Dg\ge j_*(\mu+e)+Dg.}
The first two columns of the table specify $R(B')<\sigma\le R(B)$. The first row has no lower cutoff, and the upper cutoff in the third row follows from the sum of squares.\par
\par\noindent\makebox[\linewidth][c]{\small\renewcommand{\arraystretch}{1.23}\setlength{\tabcolsep}{5.5pt}\begin{adjustbox}{max width=.996\linewidth}\begin{tabular}{@{}lll@{}}\toprule
$B'$ & $B$ & $J$\\\midrule
 & $.525$ & $2.246-3.86v+2.7v^2$\\
$.525$ & $.61$ & $2.162-3.50v$\\
$.61$ & $.95$ & $1.88-2.64v$\\
\bottomrule\end{tabular}\end{adjustbox}}\par
In the first row $D+\lambda<0$. For $0\le e\le ab_0$ substitute $\delta\le e/a$ and $g\le1-(1+\lambda)b_0+\lambda e/a$. The resulting lower bound is affine in $e$, and its endpoint values minus one are\par
\eqblock{j_*\mu-1+D[1-(1+\lambda)b_0]>0,\qquad
j_*(\mu+ab_0)-1-\lambda b_0+D(1-b_0)>0 .}
When $e\ge ab_0$, using $\delta\le1-g,\ g\le1-b_0$ gives the same second lower bound.\par
In the remaining two rows take $z_0=.25$. From $\mathbf1_{x>0}\ge x_+-x^2/4$ we obtain\par
\eqblock{g\ge\mu+e_0(B')-\frac{V+\mu^2}{4}>z_0,\qquad
 V=p(1-p)\frac M{M-1}(d_0-1-a^2-A^2/M).}
Using $\delta\le1-g$, we need only check at $g=z_0,1-b_0$ that $j_*(\mu+e_0(B'))-1-\lambda+(D+\lambda)g>0$. Both endpoints pass the test.\par
{\sffamily\bfseries\color{accent} The interval $.34\le a\le.69$.} Use the truncation for two distinguished labels from \paperref{locC.4}{Section~C.4} to get\par
\eqblock{\rho F+g+g_a\ge J(\mu+e)+\min\{1-(1-a)J,2-(1+b)J\}g .}
If $\sigma\le R(.70)$, take $B=.70,\ J=[1.9+.1(a-.34)/.35]/(1+b)$. For each $D=0,1-(1-a)J,2-(1+b)J$ we verify\par
\eqblock{Ja-\lambda+D\lambda>0,\qquad J\mu-1+D[1-(1+\lambda)b_0]>0 .}
Thus it suffices to use $\delta\le e/a$ and substitute the upper bound on $g$ when its coefficient is nonpositive. If $\sigma>R(.70)$, take $B=.95,\ J=1.91-2.70v+.14(a-.34)$ and repeat the endpoint checks in $g$ for each of the two coefficients with $j_*=J,\ B'=.70,\ z_0=.30$. This proves $a>.69$.\par
\Needspace{4\baselineskip}\pdfbookmark[3]{D.4.3 Variance contraction between adjacent layers}{h167}\phantomsection\label{locD.4.3}\headfour{D.4.3\quad Variance contraction between adjacent layers}
For $2\le s_0\le M/2$ put $U=M-s_0$. Let $\mathcal U$ average functions on the $s_0$-layer over uniform extensions of each $(s_0-1)$-set. The degree-one term in the extension formula of Section~3.3 gives the squared norm on mean-zero functions with uniform probability inner products,\par
\eqblock{ \|\mathcal U\|^2=1-\frac{M}{s_0(U+1)}
 =\left(1-\frac{1}{s_0}\right)\frac{U}{U+1}.}
\Needspace{4\baselineskip}\pdfbookmark[3]{D.4.4 Two variants of Lemma 6.1}{h168}\phantomsection\label{locD.4.4}\headfour{D.4.4\quad Two variants of Lemma 6.1}
Apply the \paperref{triplecomparison}{three-label comparison (6.1)--(6.3)} to a zero-sum population with ordered largest weights $1,a,c$. Use the three rows of \paperref{locK.1}{Section~K.1}, with $p=(k-1)/(n-3)$ and $q=1/(n-k-1)$. We give two variants in which $a\ge.67,\ c\ge.35$ imply $N_+>\binom{n-1}{k-1}$.\par
Both variants use only $Q(n-3,k-1)\ge p$ from (IH), since $3(n-3)-10(k-1)=3n-10k+1>0$. In both, $p\le.30$, so $1\ge pA$ gives $g_1\ge p$. Rows II and III also have $a\ge pA$, giving $g_a\ge p$ and $\delta_{ac}\le1-p$. Thus the choices of $m,\kappa$ in K.1 apply. We have $L_0=a+c-1+q>0$ and take $\gamma=1$ by $g_c\ge F$. Keep $\bar\rho=5/2-4q$ and the tangent bound $\lambda_0$ of Section~6.3.\par
{\sffamily\bfseries\color{accent} First variant.} Suppose $k\ge11,\ 10/3<n/k\le7/2$. Assume $d\le7.25$. The slope and coefficient checks of K.1 still apply. In all three rows take $B=1.06$ and use\par
\eqblock{ E=7.25-1-a^2-c^2+BA,\qquad
 \sigma^2\le 7.25-1-.67^2-.35^2<2.39^2.}
Then $1.056\le D_0<1.10$ and $R=wD_0\ge(25/11)1.056=2.4>\sigma$. Since $a\ge.67$, completing the square in $c$ gives
$E\le7.31+.67(1.06-.67)+.53^2<7.86$. The identity in Section~6.2 now gives, in every row,\par
\eqblock{\frac{\Phi}{t}\ge
 [1+.88w]\frac{w}{1.50}+2.02-1.10w
 -7.86\frac{1.50\cdot1.10+.10}{3.46}
 \ge\frac{17131}{190300}>.09.}
Indeed $J_0\le1.50$, $qw\le.10$ and the quadratic increases for $w\ge25/11$.
The count bound $G$ is independent of $B,d$ and has the same lower bound as in Lemma~6.1. Hence in range I the bound $a>.69$ from Section~D.4.2 implies $c<.35$. The rational computations for the two-label count and variance tests are in \texttt{heads45.py}.\par
{\sffamily\bfseries\color{accent} Second variant.} Suppose $(n,k)=(31,9),\ d\le9.44,\ \sigma\le1.92$. For $k=9$ we check the comparison directly on the actual tail of size $M=28$, with $U=20$ and\par
\eqblock{ p=2/7,\quad q=1/21,\quad w=(n-k-1)/k=7/3,\quad
 v=1/9,\quad \rho=20/9\le5/2-4q .}
Since $q=1/21>.04$, we verify the following two inequalities directly\par
\eqblock{ \begin{aligned}
 s(1-q)c&\ge 1.34\cdot(19/21)\cdot(20/21)\cdot.35>(3/7)^2\ge\lambda\lambda_2,\\
 r_3&\ge3-1.86\cdot(22/21)-2.5\cdot.24>0.
 \end{aligned}}
Also $r_1,r_2$ are still positive by $s\le1.86$. With $p,q$ fixed as above, $G$ remains jointly concave in $(a,c)$. Retaining the three values of $B$ in \paperref{locK.1}{K.1} gives $R\ge(7/3)\cdot.85>1.92$. Since $q$ is fixed, for $z=a,c$ a direct lower bound on the partial derivative is $1.5\cdot8/9-.30-10/(9\cdot2.75^2)>0$. We check $\Phi$ at the lower left corner in each row, and at the four vertices in $(a,c)$ we check $G$. The results are\par
\par\noindent\makebox[\linewidth][c]{\small\renewcommand{\arraystretch}{1.23}\setlength{\tabcolsep}{5.5pt}\begin{adjustbox}{max width=.996\linewidth}\begin{tabular}{@{}lll@{}}\toprule
Row & $\Phi$ & Least vertex value of $G$\\\midrule
I & $107879917/526905000$ & $5729/360150$\\
II & $1444333307/6404973750$ & $2063069/48020000$\\
III & $16005257/10881336$ & $139/14406$\\
\bottomrule\end{tabular}\end{adjustbox}}\par
In each row $\Phi>.20,\ G>.009$, proving the claim. The pair used for induction is $(28,8)$.\par
\Needspace{4\baselineskip}\pdfbookmark[3]{D.4.5 Counting with two and three distinguished labels in range II}{h169}\phantomsection\label{locD.4.5}\headfour{D.4.5\quad Counting with two and three distinguished labels in range II}
Suppose $k\ge20,\ 17/7+v/7\le r\le32/13$. If\par
\eqblock{a\ge.21,\quad\beta\ge b_0=.296+.22v,\quad d\le7.25,\quad
 a\le.72\ \Longrightarrow\ d\le6.10,}
then again $a>.69,\ c<.35$. Use the estimates for two distinguished labels in Sections D.4.1 and D.4.2 with the following parameters.\par
{\sffamily\bfseries\color{accent} Two distinguished labels.} Suppose $.21\le a\le.34$. We first show that $e\le t_0=.075$ implies $d<5.30$. Since $e_0(.53)>t_0$, in this case $\sigma\le R(.53)$. Put\par
\eqblock{h=(1-p)(.53+A/M),\qquad B_1=\frac{Mh-\mu}{M-1},\qquad
\nu_0=\frac{pU}{M-1}\left(5.30-1-a^2-A^2/M\right).}
After centering the tail, $h$ bounds both $(1-p)(a+A/M)$ and $p(\sigma-A/M)$ from above. Write $u=1-g_1\ge b_0,\ \nu=\operatorname{Var}(1+Z)$. By (A$-$) in Section~D.1.3 and the second moment bound for the positive part,\par
\eqblock{\left[u-\frac{\mu u+e}{Mh}\right]\nu
-B_1(\mu u+e)-\mu e-\frac{e(e+f\mu)}C\le0.}
At $u=b_0,\ e=t_0,\ \nu=\nu_0$ the left side is strictly positive, and $(1-\mu/(Mh))\nu_0-B_1\mu>0$. Since $B_1,\mu$ are positive, at $\nu=\nu_0$ the left side increases with $u$ and decreases with $e$. The coefficient of $\nu$ is also strictly positive throughout the region of interest. Hence $\nu<\nu_0$, which gives $d<5.30$.\par
Replace the table for small $a$ by the four rows below. For the first row use $j_*$, the two endpoints in $e$ and $D+\lambda<0$. For the other three rows use the endpoint test with $z_0=.25$ for $g_1$. The last column gives the lower bound on $e$.\par
\par\noindent\makebox[\linewidth][c]{\small\renewcommand{\arraystretch}{1.23}\setlength{\tabcolsep}{5.5pt}\begin{adjustbox}{max width=.996\linewidth}\begin{tabular}{@{}lllll@{}}\toprule
Condition & $d_0$ & $B$ & $J$ & Lower bound on $e$\\\midrule
$e\le .075$ & $5.30$ & $.53$ & $2.38-4.10v$ & \\
$e>.075,\ \sigma\le R(.56)$ & $6.10$ & $.56$ & $2.18-3.65v$ & $.075$\\
$R(.56)<\sigma\le R(.66)$ & $6.10$ & $.66$ & $2.09-3.35v$ & $e_0(.56)$\\
$\sigma>R(.66)$ & $6.10$ & $.95$ & $1.85-2.70v$ & $e_0(.66)$\\
\bottomrule\end{tabular}\end{adjustbox}}\par
On $.34\le a\le.69$, change only the row with $\sigma>R(.70)$ by setting $J=1.87-2.70v+.14(a-.34)$. All other parameters remain unchanged.\par
This proves $a>.69$. Range II satisfies the denominator and ratio conditions of the first variant in Section~D.4.4, so $c<.35$ as well. The rational comparisons for the two-label count and the variance test are in \texttt{heads20.py}.\par
The additional three-label calculations in \texttt{heads45.py} and \texttt{heads20.py} are redundant for this implication.\par
\Needspace{6\baselineskip}\pdfbookmark[2]{D.5 The complement of two disjoint failed sets}{h170}\phantomsection\label{locD.5}\headthree{D.5\quad The complement of two disjoint failed sets}
We use the ranges of Section~D.1, including their upper endpoints for the rational comparisons. The key extra estimate comes from sampling outside two disjoint failed sets.\par
\Needspace{4.5\baselineskip}{\sffamily\bfseries\color{accent} Lemma.} Let $v=1/k$. In either range, normalize a strict counterexample to have maximum one. Write $a$ for the second largest weight and call the remaining weights the tail. Then we cannot have all three inequalities\par
\eqblock{.69\le a\le1,\qquad c_{\rm true}:=\max_{\rm tail}w_i\le.35,\qquad d=\sum_i w_i^2\le7.25.}
Use the notation of \paperref{locC.5}{Section~C.5}. Thus $W=1+Z$ for a uniform $(k-1)$-sum $Z$ on the tail, $t=\mathbb E W_-/\mu$, $g=g_1=\Pr(W>0)$ and $F=\Pr(Y>0)$ for the tail $k$-sum $Y$.\par
\Needspace{4\baselineskip}\pdfbookmark[3]{D.5.1 Two estimates for the smallest tail weight}{h171}\phantomsection\label{locD.5.1}\headfour{D.5.1\quad Two estimates for the smallest tail weight}
Use (T1)--(T3) of \paperref{locC.5.1}{Section~C.5.1} with $D_0=7.25-1-a^2$ and $\theta=\alpha(U-1)(1+h)/(2k)$. The denominators in (T2) are positive for both choices below.\par
\par\noindent\makebox[\linewidth][c]{\small\renewcommand{\arraystretch}{1.23}\setlength{\tabcolsep}{5.5pt}\begin{adjustbox}{max width=.996\linewidth}\begin{tabular}{@{}lll@{}}\toprule
Step & $B_0$ & $\alpha$\\\midrule
1 & $1$ & $1.12+.21(1-a)$\\
2 & $.645$ & $1+.11(1-a)$\\
\bottomrule\end{tabular}\end{adjustbox}}\par
In the first step $K^2>D_0$. In the second, $K$ exceeds the bound obtained by inserting the first upper bound in (T2) into (T1). Both steps satisfy (T3) and the requirements $1\le\alpha\le2(a+h)/(1+h)$. Write\par
\eqblock{\begin{aligned}
t_0&=T_c-\kappa(r-r_0)+.367v-.64(1-a),\\
G_0&=\gamma_0-.16(r-r_0)+.108v,\\
G(t)&=G_0-[\gamma_1+.44(1-a)]t,\qquad G_b(t)=G_0-\gamma_1t .
\end{aligned}}
\par\noindent\makebox[\linewidth][c]{\small\renewcommand{\arraystretch}{1.23}\setlength{\tabcolsep}{5.5pt}\begin{adjustbox}{max width=.996\linewidth}\begin{tabular}{@{}llllll@{}}\toprule
Range & $r_0$ & $T_c$ & $\kappa$ & $\gamma_0$ & $\gamma_1$\\\midrule
I & $32/13$ & $.2315$ & $.575$ & $.5778$ & $.247$\\
II & $17/7$ & $.2525$ & $.590$ & $.5834$ & $.243$\\
\bottomrule\end{tabular}\end{adjustbox}}\par
Applying (T2) in the second step yields\par
\eqblock{t<t_0<.271,\quad g<\widehat G(t)<G(t)\le G_b(t)<.588,\qquad B(t)<1.25.\qquad\text{(T4)}}
For range II use $G_0\le.5834+(.108-.16/7)/20<.588$ and $t_0\le.2525+(.367-.590/7)/20<.271$. For range I use $G_0\le.5778+.108/13<.587$. We check $\widehat G(0)<G_0$ and $-\widehat G'(0)>\gamma_1+.44(1-a)$ separately.\par
\Needspace{4\baselineskip}\pdfbookmark[3]{D.5.2 An upper bound on the second moment of the positive part}{h172}\phantomsection\label{locD.5.2}\headfour{D.5.2\quad An upper bound on the second moment of the positive part}
Apply (T5) of \paperref{locC.5.2}{Section~C.5.2}, with $x=\mathbb E W_-^2/\mu^2\le x_*=t(t+f)/C$, $T=\mathbb E W_+^2$ and $\mathcal T(g,H)=T_*(x_*)$. For $H>.30,\ M\ge43$ and $g\le.588$ we have
\eqblock{u-b(u+t)>.412-(.412+.271)/(43\cdot.30)>0,\qquad u=1-g,\quad b=1/(MH).}
We first take $H=H_b$ as follows.\par
\par\noindent\makebox[\linewidth][c]{\small\renewcommand{\arraystretch}{1.23}\setlength{\tabcolsep}{5.5pt}\begin{adjustbox}{max width=.996\linewidth}\begin{tabular}{@{}llll@{}}\toprule
Range & $H_b$ & $D_b$ & $\theta$\\\midrule
I & $.734-.02v$ & $3.4$ & $.97$\\
II & $.770-.02v$ & $3.15$ & $.90$\\
\bottomrule\end{tabular}\end{adjustbox}}\par
The radius bounds $H_b\ge H_*(t)$ and $\mu H_b\ge (1-j)(c_{\rm true}+A/M)$ follow from (T4). For $0\le t\le t_0$, at $g=.467$ we have $P^2-g\mathcal T(g,H_b)>0$, so Cauchy's inequality forces $g>.467$. The exact sampling variance for a finite population also gives\par
\eqblock{D=\frac{M-1}{jU}\,[T+\mu^2(x-1)]+\frac{A^2}M
 \le\frac{M-1}{jU}\mu^2 V_*(x_*)+\frac{A^2}M <D_b .\qquad\text{(T6)}}
For the last inequality substitute $g=G_b(t)$ and then $t=t_0$ as in Section~C.5.2. The denominator slope $(1-b)\gamma_1-b$ is positive in both ranges.\par
Now apply (T3) with $D_0=D_b,\ B_0=.48$ and the tabulated $\theta$. We still have $K>B(t_0)$, so\par
\eqblock{\mathbb E Y_+\le\theta F .\qquad\text{(T7)}}
\Needspace{4\baselineskip}\pdfbookmark[3]{D.5.3 The complement of two disjoint failed sets}{h173}\phantomsection\label{locD.5.3}\headfour{D.5.3\quad The complement of two disjoint failed sets}
Let $\theta$ be the coefficient in (T7). Extending the sample for $Z$ by one uniform label gives a sum $Y$ of conditional mean $(U-1)(Z-h)/U$. Conditional Jensen's inequality implies $R\le U\theta F/(U-1)$. Substitution into the three inequalities at the start of Section~C.5.1 yields\par
\eqblock{\begin{aligned}
g&<\widehat G(t)-\frac{(a+h)\rho-\theta U/(U-1)}{2a+h-1}F<G(t)-\gamma F,\\
t&<\frac{1+h-2\mu}{\mu[2-(1+h)\lambda/a]}
-\frac{(1+h)\rho-2\theta U/(U-1)}{\mu[2-(1+h)\lambda/a]}F<t_0-\delta F .
\end{aligned}\qquad\text{(T8)}}
The second line uses $g+g_a\ge2(P-R)/(1+h)$. Its first term, independent of $F$, is at most the upper bound from the second step of (T2). The coefficients of $F$ subtracted in the two lines exceed $\gamma,\delta$, respectively. Since $t<t_0$ we also have $\lambda\mu t/a< E_0$. We use the following parameters.\par
\par\noindent\makebox[\linewidth][c]{\small\renewcommand{\arraystretch}{1.23}\setlength{\tabcolsep}{5.5pt}\begin{adjustbox}{max width=.996\linewidth}\begin{tabular}{@{}lllllll@{}}\toprule
Range & $\gamma$ & $\delta$ & $E_0$ & $G_*$ & $F_*$ & $H_+$\\\midrule
I & $1.40$ & $.67$ & $.044$ & $.587$ & $.035$ & $.65$\\
II & $1.49$ & $.79$ & $.046$ & $.588$ & $.033$ & $.647$\\
\bottomrule\end{tabular}\end{adjustbox}}\par
From the $M$ tail labels choose a uniform ordered pair of disjoint $s$-sets $S,S'$, and write $Z_S=\sum_{i\in S} w_i$. Let $J$ be the probability that both $1+Z_S<0,\ a+Z_{S'}<0$ hold. Since the disjointness average has norm $s/U$ on the mean-zero subspace by Section~3.3,\par
\eqblock{J\ge (1-g)(1-g_a)-\frac sU\sqrt{g(1-g)g_a(1-g_a)}
 \ge (1-g)(g-E_0+\rho F)-\frac{s}{4U}.}
Choose a uniform $k$-set in the tail outside $S\cup S'$. It is marginally uniform on the tail. When both failures occur, the $n-2k$ remaining entries have positive total. The selected sum equals this total minus a uniform $(n-3k)$-sum, hence has positive mean. Since $2\le n-3k\le(n-2k)/2$, (1) and Cauchy--Schwarz give the conditional lower bound\par
\eqblock{\chi=\frac{(n-3k)(k-1)}{(n-2k)(n-2k-1)}
 =\frac{(r-2)(1-v)}{(r-1)(r-1-v)}.}
Averaging over all pairs and retaining only these contributions gives\par
\eqblock{F\ge \chi J\ge \chi\left[(1-g)(g-E_0+\rho F)-\frac{s}{4U}\right].\qquad\text{(T9)}}
Suppose $0\le F\le F_*$. By (T4), the lower bound on $g$ proved in Section~D.5.2, and (T8), $.467\le g\le G_*-\gamma F$. Subtract $F$ from the right side of (T9). The result is concave in $g$, so only the endpoints need checking. At the lower endpoint it is affine in $F$. At the upper endpoint it has quadratic coefficient $\chi\gamma(\rho-\gamma)>0$, but the derivative is\par
\eqblock{\chi[\gamma(g-E_0+\rho F)+(1-g)(\rho-\gamma)]-1<0 .}
Indeed, $\chi<.23,\ g<.59,\ F\le.035,\ \rho\le2.5$ and $1-g<.54$. The derivative $\chi(1-.467)\rho-1$ at the lower endpoint is negative as well. Thus it suffices to substitute $F=F_*$ at both endpoints. In each case\par
\eqblock{\chi\left[(1-g)(g-E_0+\rho F_*)-\frac{s}{4U}\right]-F_*>0,}
contradicting (T9). Therefore $F>F_*$.\par
\Needspace{4\baselineskip}\pdfbookmark[3]{D.5.4 The final second moment contradiction}{h174}\phantomsection\label{locD.5.4}\headfour{D.5.4\quad The final second moment contradiction}
By (T8),\par
\eqblock{g<G_F(t):=G(t)-\gamma F_*,\qquad
0\le t<t_F:=T_c+.367v-.55(1-a)-\delta F_* ,}
where $T_c$ is the leading term of $t_0$, equal to $.2315$ in range I and $.2525$ in range II. Note that $t_F>0$. By $H_+\mu>(1-j)(.35+A/M)$ and (T1) we may use $H=\max\{H_+,H_*(t)\}$ in (T5). Testing the two candidate radii separately on $0\le t\le t_F$ gives in each case\par
\eqblock{P^2>G_F(t)\mathcal T(G_F(t),H).}
At the actual point choose the larger of the two radii, so both support restrictions in Section~D.5.2 hold. Monotonicity gives $P^2>gT$, contradicting Cauchy's inequality. This excludes strict counterexamples satisfying the hypotheses of this section in either range.\par
The programs \texttt{tail\_short4513.py} and \texttt{tail\_short20.py} check the signs in ranges I and II, respectively. In both programs $M,U$ stand for $vM,vU$. In range I $R_0=r$, and in range II $R_0=r-v/7$. To check an interval for $t$ of the form $[0,d]$, the programs put $t=dz,\ 0\le z\le1$. The final two checks use $H_*(t)$ and $H_+$, respectively.\par
\Needspace{6\baselineskip}\pdfbookmark[2]{D.6 Conclusion for the two ranges}{h175}\phantomsection\label{locD.6}\headthree{D.6\quad Conclusion for the two ranges}
In both ranges the lower bound on success in the complement from Section~D.2 supplies the input to Section~D.3, whose estimates in turn give all the hypotheses of Section~D.4. That section gives $a>.69,\ c<.35$, contradicting Section~D.5. Combining this with \paperref{appC}{Appendix~C} and Section~D.1.2, the only pairs still to exclude when $7n\ge24k$ are $(31,9),(38,11),(55,16)$.\par
\clearpage
\clearpage\def\where{Appendix E\quad Shared estimates and $(38,11)$}\phantomsection\label{appE}
\Needspace{6\baselineskip}\pdfbookmark[1]{Appendix E. Shared estimates and the pair (38,11)}{h176}\headtwo{Appendix E\quad Shared estimates and the pair $(38,11)$}
\Needspace{6\baselineskip}\pdfbookmark[2]{E.1 Outline}{h177}\phantomsection\label{locE.1}\headthree{E.1\quad Outline}
\Needspace{4\baselineskip}\pdfbookmark[3]{E.1.1 The two cases}{h178}\phantomsection\label{locE.1.1}\headfour{E.1.1\quad The two cases}
Under (IH) the same argument handles the range L and three exceptional pairs. We develop the shared estimates here, complete S and apply the estimates to L and the other two pairs in \paperref{appF}{Appendix~F}.\par
\par\noindent\makebox[\linewidth][c]{\small\renewcommand{\arraystretch}{1.23}\setlength{\tabcolsep}{5.5pt}\begin{adjustbox}{max width=.996\linewidth}\begin{tabular}{@{}llll@{}}\toprule
Case & Hypotheses & $r=(n-k)/k$ & $v=1/k$\\\midrule
L & $k\ge30,\ 10/3<n/k<24/7$ & $7/3+v/3\le r<17/7$ & $0<v\le1/30$\\
S & $(n,k)=(38,11)$ & $27/11$ & $1/11$\\
\bottomrule\end{tabular}\end{adjustbox}}\par
In L the integrality condition $3n-10k\ge1$ gives the lower bound on $r$. We test signs on the closed rectangle $0\le r-7/3-v/3\le2/21$, $0\le v\le1/30$, using combinatorial counts only in the stated range.\par
\Needspace{4\baselineskip}\pdfbookmark[3]{E.1.2 Structure of the argument}{h179}\phantomsection\label{locE.1.2}\headfour{E.1.2\quad Structure of the argument}
For a strict counterexample as in Section~2.1, the complement of a failed star sample has positive total. A nonnegative sum after centering this complement was strictly positive before centering. Thus a bound $Q(n-k,k)\ge\tau/r$ controls the success probability outside the star. We prove this bound with $\tau=.69-.12v$ for L in E.2A and $\tau=.69$ for S in E.2B.\par
Normalize the maximum to $1$, write $a,c$ for the next two weights, and let $d$ be the sum of squares. In S, Section E.3 gives $\beta>.325$ for the star failure probability, $d<7.84$ and $a>.21$. Section E.4B sharpens this to $a>.67,\ c<.35$. Section E.5.4 then rules out the remaining tail. The corresponding steps for L are F.3, F.4.2 and F.5.1.\par
\Needspace{4\baselineskip}\pdfbookmark[3]{E.1.3 Notation and basic inequalities}{h180}\phantomsection\label{locE.1.3}\headfour{E.1.3\quad Notation and basic inequalities}
Use the notation of \paperref{locD.1.3}{Section D.1.3} and inequalities (1), (A) and (A$-$). Section E.7 supplies a tail estimate for $(31,9)$.\par
In E.2 the population has size $N=n-k$, and the local $r$ decreases by one. In E.3 we restore $n,r$. In both steps $g=g_{\rm out}$ is the success probability outside the star. In the two-label count $g=g_1$ conditions on including $1$ and avoiding $a$.\par
\Needspace{6\baselineskip}\pdfbookmark[2]{E.2A The two smallest entries in the auxiliary population}{h181}\phantomsection\label{locE.2A}\headthree{E.2A\quad The two smallest entries in the auxiliary population}
{\sffamily\bfseries\color{accent} Auxiliary proposition.} Assume (IH). For $k\ge30$ and $7/3<N/k<17/7$, we have $Q(N,k)\ge (.69-.12/k)\,k/N$.\par
Suppose otherwise. As in Section~2.1 take a strict counterexample and put\par
\eqblock{\begin{gathered}
 r=(N-k)/k,\quad v=1/k,\quad \tau=.69-.12v,\quad \mu=\tau p,\quad
 p=1/(1+r),\quad q=1-p,\\
 \ell=1/(1+r-v),\quad L=1/(1+r-2v),\quad Q_0=r\ell,\quad
 s=(1-v)\ell,\quad j=(1-v)L,\quad\eta=1-j,\\
 G=(r-v)\ell L,\quad C=(1-v)G,\quad f=(1-v)/(1+r-3v),\quad C_s=f(r-2v)L.
\end{gathered}}
Since $3N-7k\ge1$, write $r=4/3+v/3+\zeta$ with $0\le\zeta\le2/21$. The sign tests for this proposition are in \texttt{unified/Low\_ratio/aux30plus.py}, where the offset $\zeta$ is denoted by $z$.\par
\Needspace{4\baselineskip}\pdfbookmark[3]{1. The complement of a failed star set}{h182}\headfour{1.\quad The complement of a failed star set}
Set $h=N-2k$ and $c=(1+v)/3-.20\zeta$. We have $0<h<k,\ h/k\ge(1+v)/3\ge c$ and $3(k+h)-10h=17k-7N>0$. Thus $Q(k+h,h)\ge h/(k+h)\ge c/r$ by (IH). The complement of a failed star sample has $k+h$ entries and positive total. Center it, reverse signs and delete $h$ entries as in Lemma~2.3. The retained sample succeeds with probability at least $c/r$ in the original weights. Before conditioning on failure, it is uniform outside the star. Thus the failure probability $\beta$ in the star and success probability $g$ outside satisfy\par
\eqblock{ \beta>1-\tau+rg,\qquad g\ge c\beta/r,\qquad
 \beta>\beta_0=(1-\tau)/(1-c),\qquad g>g_0=c\beta_0/r .}
\Needspace{4\baselineskip}\pdfbookmark[3]{2. Counting samples containing neither or just one of the two smallest entries}{h183}\headfour{2.\quad Counting samples containing neither or just one of the two smallest entries}
Normalize by $\mathbb E F_+=pQ_0$, where $F$ is a uniform $k$-sum. Let $a$ be the maximum and let $-B,-B_2$ be the two smallest weights in increasing order. By the normalization identities in \paperref{locD.2}{Section~D.2},\par
\eqblock{ a,B\le1,\qquad x=\frac{\mathbb E F_+^2}{pQ_0}>\frac{Q_0}\tau=x_0,\qquad
 y=\frac{\mathbb E F_-^2}{pQ_0}\le\frac r{r-v}=Y_*,\qquad D=x+y=\sum_i w_i^2 .}
We claim that $ra>\max(.44,.57B)$. Suppose otherwise. If $B\le.63$, then $ra\le.63$. Taking $u=.63p$ in (A) gives a contradiction since\par
\eqblock{ x_0>.63\ell+(\mu+qv\ell/.63)(x_0+Y_*),\qquad \mu+qv\ell/.63<1.}
We now strengthen the lower bound to $B>.67$.\par
Suppose $.63\le B\le.67$. As in \paperref{locD.2.2}{Section D.2.2}, let $X',Y'$ denote the sums on the original scale conditional on including and avoiding the minimum, respectively. Put\par
\eqblock{\begin{gathered}
 t'=\mathbb E (X')_+/Q_0,\quad x'=\mathbb E(Y'_+)^2/\ell,\quad
 R'(t')=(1-2j)B^2+(1-B-t')(1-B-t'+LB)/(1-L),\\
 H_1=\mu+qv\ell/B,\qquad t_0=.52-.615B,\qquad y_0=.6805+.06(B-.63) .
\end{gathered}}
As in \paperref{locD.2.2}{Section~D.2.2}, $D\le(x'+R'(t'))/\eta$ and $0\le t'\le1-B$. Inserting the minimum into $Y'$ gives
\eqblock{\psi(t')\le0,\qquad
 \psi(u)=s-\frac{B\tau}{r}-u+\frac{CBu}{r(u+jB)}.}
For $.63\le B\le.67$ the two endpoint checks are
\eqblock{\psi(0)=s-B\tau/r>0,\qquad
 \psi(t_0)=s-B\tau/r-t_0+\frac{CBt_0}{r(t_0+jB)}>0.}
These are \texttt{start} and \texttt{ep} in the function \texttt{mixed} of \texttt{aux30plus.py}. Concavity of $\psi$ on $[0,t_0]$ forces $t'>t_0$.\par
Since $ra\le B$, applying (A) to $F$ with $u=pB$ gives $x\le\ell B+H_1D$. Also $y_0^2<1-H_1/\eta$. Apply Cauchy--Schwarz to the variable equal to $F_+$ when the minimum is selected and $y_0F_+$ otherwise. This gives\par
\eqblock{ x_0[t'+y_0(1-t')]^2\le x-x'+y_0^2x'
 \le \ell B+H_1R'(t')/\eta .}
The left side increases with $t'$ and the right side decreases. At $t_0$ the left side strictly exceeds the right, a contradiction. Thus $B>.67$. We next bound the second smallest weight.\par
\par\noindent\makebox[\linewidth][c]{\small\renewcommand{\arraystretch}{1.23}\setlength{\tabcolsep}{5.5pt}\begin{adjustbox}{max width=.996\linewidth}\begin{tabular}{@{}ll@{}}\toprule
$B$ bounded below by $B_0$ & Conclusion $B_2<TB$ with the indicated $T$\\\midrule
$.67$ & $.67$\\
$.72$ & $.615$\\
$.75$ & $.59$\\
\bottomrule\end{tabular}\end{adjustbox}}\par
Suppose $B_2\ge TB$ in one of the rows. In units of $B_2$, write $b=B/B_2\in[1,1/T]$. Conditional on selecting only the second smallest of the two labels, denote the uniform sum divided by $B_2$ by $Z$. When only the smallest is selected, the corresponding sum has the law of $Z-(b-1)$. Write\par
\eqblock{ \sigma=\mathbb E Z=j(b+1)-1,\quad z=\mathbb E Z_-,\quad
 h_+=\mathbb E Z_+=z+\sigma,\quad
 S=\Pr(Z>0),\quad S_1=\Pr(Z>b-1).}
Let $u$ be the failure probability when neither is selected. Omitting successes in samples containing both gives\par
\eqblock{ u>U+J(S+S_1),\qquad U=1-\frac{\tau}{r(1-\ell)},\qquad J=\frac{\ell}{1-\ell}.}
From a sample avoiding both labels remove a uniform entry and insert the second smallest. The resulting normalized sum has the law of $Z$. If the initial normalized sum is $t<0$, the conditional mean after replacement is $(1-v)t-1<-1$. Applying Jensen's inequality to the negative part and its square, and then (1) to $-Z$, gives\par
\eqblock{ u\le z,\qquad u\le\mathbb E Z_-^2\le z(z+f\sigma)/C_s.}
Now take $H=1+2.8(b-1)>3.42(b-1)$. Since $3.42>2+\sqrt2$, for every real $t$ we have\par
\eqblock{ \mathbf1_{\{t>0\}}+\mathbf1_{\{t>b-1\}}\ge4t_+/H-2t_+^2/H^2 .}
Indeed, the right side is at most 1 for $0<t\le b-1$ and at most 2 for $t>b-1$. Thus (1) applied to $Z$ gives\par
\eqblock{ u>R(z):=U+J\left[\frac{4(z+\sigma)}H-
 \frac{2(z+\sigma)(z+(1-f)\sigma)}{C_s H^2}\right].}
We also need an upper bound on $z$. Let $X',Y'$ be the sums on the original scale conditional on including and avoiding the minimum, respectively. Set $t'=\mathbb E(X')_+/Q_0$, so that $\mathbb E(Y')_-=\ell(1-B-t')$. In $Y'$ the second smallest entry is chosen with probability $\ell$, hence $B_2z\le1-B-t'$. In $X'$ the second smallest is absent with probability $Q_0$, hence $B_2\mathbb E(Z-(b-1))_+\le t'$. Forcing the second smallest entry into $Y'$ cannot increase the success probability, so $S\le\Pr(Y'>0)<\tau/r$. Using $(Z-(b-1))_+\ge Z_+-(b-1)\mathbf1_{\{Z>0\}}$ we obtain\par
\eqblock{ -\sigma\le z\le z_0=\frac{b(1/B_0-1)-\sigma+(b-1)\tau/r}{2}.}
For $1\le b\le1/.59$ the expression $R(z)-z(z+f\sigma)/C_s$ is strictly positive at both $z=-\sigma,.2$. For $1\le b\le1/T$ the expression $R(z)-z$ is strictly positive at both $z=.2,z_0$. Both functions are concave in $z$, giving a contradiction whether or not $z$ exceeds $.2$. This proves the table.\par
\Needspace{4\baselineskip}\pdfbookmark[3]{3. A lower bound on the maximum by exchange}{h184}\headfour{3.\quad A lower bound on the maximum by exchange}
Apply the exchange argument of \paperref{locD.2.2}{Section D.2.2} to $Y'$. The table denotes the lower bound on $t'$ by $t_0$. The radius $u=\ell B(T+v\ell)$ controls both extremes of $Y'$. At the positive end we need $u>(1-\ell)(\max(.44,.57B)/r-v\ell B)$.\par
\par\noindent\makebox[\linewidth][c]{\small\renewcommand{\arraystretch}{1.23}\setlength{\tabcolsep}{5.5pt}\begin{adjustbox}{max width=.996\linewidth}\begin{tabular}{@{}llll@{}}\toprule
$B$ & $T$ & $t_0$ & $\delta$\\\midrule
$[.67,.72]$ & $.67$ & $.562-.676B$ & 0\\
$[.72,.75]$ & $.615$ & $.562-.676B$ & 0\\
$[.75,.78]$ & $.59$ & $.6217-.755B$ & 0\\
$[.78,1]$ & $.59$ & 0 & $.18$\\
\bottomrule\end{tabular}\end{adjustbox}}\par
For these new intervals put $P_*=(\tau-Ct'/(t'+jB))/r$. In the first three rows the same function $\psi(t')=s-BP_*-t'$ is positive at $0$ and at the new $t_0$, so $t'>t_0$. Write\par
\eqblock{\begin{gathered}
 S'=Q_0t'(t'+jB)/C,\quad
 R'=(1-2j)B^2+(1-B-t')(1-B-t'+LB)/(1-L),\\
 x'=\mathbb E(Y'_+)^2/\ell\ge x-S',\quad
 \nu=G[D-(1+r)\ell B^2],\quad
 \Gamma=uL/\ell+v\ell\nu/u,\quad\theta=\ell B .
\end{gathered}}
By (1) and Cauchy--Schwarz we have $P=\Pr(Y'>0)\le P_*$. Inequality (A) gives\par
\eqblock{ \ell x'\le(\nu-\theta\Gamma+vL\theta^2)P+
 (\Gamma+(1-vL)\theta)\ell(1-t').}
In the fourth row on $0\le t'\le\delta(1-B)$ use $D\le x+Y_*$. Elsewhere use $D\le(x'+R')/\eta$. Since $\ell>(G/\eta)(\tau/r+v\ell^2/u)$, after substitution we may replace $x'$ by $x_0-S'$ and, on the first segment of the fourth row, $x$ by $x_0$. Take $P=0$ or use the secant through the endpoint values of $P_*$. By the convexity calculation in Step 3 of \paperref{locB.2.2}{Section B.2.2}, the right side minus the left is convex in $t'$ on each segment. Indeed, where we use $(x'+R')/\eta$, the substituted $\nu$ is a decreasing concave quadratic. The secant for $P_*$ and the factor $\ell(1-t')$ are both decreasing, so the cross term in their product is nonnegative. The preceding inequality for $\ell$ controls the remaining quadratic terms. The endpoint values are strictly negative on every segment in the table. This contradiction proves $ra>\max(.44,.57B)$.\par
\Needspace{4\baselineskip}\pdfbookmark[3]{4. Normalization and exchanges involving the two extremes}{h185}\headfour{4.\quad Normalization and exchanges involving the two extremes}
Rescale so that the largest weight is 1. Write $b$ for the second largest and write $-B$ for the rescaled minimum, so the new $B$ is the old $B$ divided by $a$ and satisfies $B<r/.57$. Let $X,Y$ be the sums conditional on including and avoiding the maximum, respectively, with $e=\mathbb E X_-$ and $m=\mathbb E(Y\mid Y>0)$. By the replacement and normalization identities in \paperref{locD.2.3}{Section D.2.3},\par
\eqblock{\begin{gathered}
 e\le E(g)=\frac{(m-r)g+\ell+\tau-1}{1-v/r},\qquad
 mg+e/r<H_0=\ell(r/.44-1),\\
 e<Q_0(H_0+\ell+\tau-1-rg),\qquad
 \tau-rg>\frac{C(Q_0+e)}{\eta Q_0+e}.
\end{gathered}}
Since $10g_0>H_0$, we have $m<10$. The right side of the last inequality decreases with $e$. Thus if $g\ge.272$, substituting $g=.272$ and the preceding upper bound evaluated at $.272$ gives a contradiction. Hence $g<.272$.\par
Let $\beta_{11},\beta_{10}$ be the conditional failure probabilities within the star when the minimum is present and absent, respectively. From the complement of a star sample containing both extremes choose a uniform $k$-set. Its marginal law is uniform among samples avoiding both labels. A sample outside the star avoids the minimum with probability $1-\ell$. The complement bound on failure thus gives $(c/r)\beta_{11}\le g/(1-\ell)$. Moreover $\beta=s\beta_{11}+(1-s)\beta_{10}$, so\par
\eqblock{ (1-s)\beta_{10}\ge\max\{T(g),D(g)\},\quad
 T(g)=1-\tau+rg-\frac{srg}{c(1-\ell)},\qquad D(g)=1-\tau+rg-s .}
By (D) in \paperref{locD.2}{Section D.2}, inserting the minimum into a star sample avoiding it gives $e\ge s\beta_{10}(B-v/(1-v))$. The conditional mean given that both extremes are present also gives $e\ge srL(B-1)$.\par
{\sffamily\bfseries\color{accent} First we show $m>.68$.} Otherwise $e\le e_*=E(g_0)$ with $m$ replaced by $.68$. The estimate for the second largest entry in \paperref{locD.2}{Section D.2} at $\beta_0,e_*$ gives $b<.39$. If $B\ge.515$, take $g\in[g_0,.16]$ and again replace $m$ by $.68$. A contradiction follows by checking at both endpoints that\par
\eqblock{ s\left(.515-\frac v{1-v}\right)T(g)>(1-s)E(g).}
For $g\ge.16$ replace $T$ by $D$. The inequality holds at $.16$ and persists since the left side increases and the right side decreases. This again gives a contradiction, so $B<.515$.\par
Apply (A$-$) to $X$ with $h=.247$, which exceeds both $(1-s)(.39+v\ell)$ and $s(.515-v\ell)$. Set $K=hL/\ell-vLQ_0$. By (1) and (A$-$),\par
\eqblock{ \nu_X[\beta-(v\ell/h)(Q_0\beta+e)]-K(Q_0\beta+e)-Q_0e-e(e+jQ_0)/C\le0 .}
Here $\nu_X=\operatorname{Var}(X)\ge(Q_0^2\beta_0+2Q_0e)/(1-\beta_0)$ by Cauchy--Schwarz applied to $X_+$. The left side increases with $\beta$ since $Q_0^2\beta_0(1-v\ell Q_0/h)/(1-\beta_0)>KQ_0$, and the coefficient of $\nu_X$ is still positive at $\beta_0,e_*$. After substituting $\beta_0$ and the lower bound on the variance, the left side is concave in $e$ and strictly positive at both $0,e_*$. This is a contradiction.\par
\Needspace{4\baselineskip}\pdfbookmark[3]{5. Combining the exchange bounds}{h186}\headfour{5.\quad Combining the exchange bounds}
The table specifies the interval $[g_*,g^*]$ for $g$, the radius $u$ for $Y$ and the estimate for the minimum. Rows marked XY also use $X$, with radius $h_X=(1-v)u$ in rows 12 and 13 and $h_X=u$ elsewhere. The rows cover the range because $\beta_0>s$ and $g_0<.125$.\par
\par\noindent\makebox[\linewidth][c]{\small\renewcommand{\arraystretch}{1.23}\setlength{\tabcolsep}{5.5pt}\begin{adjustbox}{max width=.996\linewidth}\begin{tabular}{@{}llllll@{}}\toprule
Row & $m$ & $g$ & $u$ & Minimum & Exchange\\\midrule
1 & $[.68,1.14]$ & $[g_0,.125]$ & $.86m-.350+.55\zeta-1.30v$ & T & Y\\
2 & $[1.14,1.2]$ & $[g_0,.125]$ & $.588+.21\zeta$ & T & Y\\
3 & $[.68,1.15]$ & $[.125,.13]$ & $.812m-.318+.40\zeta-1.30v$ & T & Y\\
4 & $[1.15,1.2]$ & $[.125,.13]$ & $.637+.3\zeta-1.54v$ & T & Y\\
5 & $[.68,.87]$ & $[.13,.142]$ & $.56m-.065$ & T & XY\\
6 & $[.68,.87]$ & $[.142,.165]$ & $.56m-.044$ & D & XY\\
7 & $[.87,1.2]$ & $[.13,.165]$ & $.62m-.14-v$ & P & XY\\
8 & $[.68,1.2]$ & $[.165,.272]$ & $.49m-.01$ & D & XY\\
9 & $[1.2,4/3]$ & $[g_0,.14]$ & $.22m+.403-.14\zeta-1.58v$ & N & Y\\
10 & $[1.2,4/3]$ & $[.14,.17]$ & $.25m+.344+.05\zeta-1.13v$ & N & XY\\
11 & $[1.2,4/3]$ & $[.17,.272]$ & $.51m+.024-.5v$ & D & XY\\
12 & $[4/3,2.12]$ & $[g_0,.272]$ & $.476m+.007-.25\zeta+.31v$ & N & XY\\
13 & $[2.12,10]$ & $[g_0,.272]$ & $1.004+1.15\zeta+.36v$ & M & XY\\
\bottomrule\end{tabular}\end{adjustbox}}\par
{\sffamily\bfseries\color{accent} The positive end.} Put $\beta_*=1-\tau+rg_*$. In rows 1--11 set $e_*=E(g_*)$ and in rows 12--13 set $e_*=[(m-4/3)g^*+\ell+\tau-1]/(1-v/r)$. Then $e\le e_*$, so a negative $e_*$ already excludes a point. Use $s_*=\ell$ for Y and $s_*=s$ for XY. In rows 2, 4, 9, 10, 12 and 13 use $b\le1$ and check $u>(1-s_*)(1+v\ell)$, as well as $h_X>(1-s)(1+v\ell)$ in the last two. Elsewhere insert $\beta_*,e_*$ into the second-largest-entry test of \paperref{locD.2}{Section D.2}. It gives $b<b_0=u/(1-s_*)-v\ell$ with $b_0>0$.\par
{\sffamily\bfseries\color{accent} The negative end.} Put $B_0=u/\ell+v\ell$. We need $B<B_0$, or equivalently $u>\ell(B-v\ell)$. In the T rows check $s(B_0-v/(1-v))T(g)>(1-s)E(g)$ at $g_*,g^*$. In the D rows check $s(B_0-v/(1-v))D(g_*)>(1-s)e_*$. The N rows use $B_0>1+e_* /(srL)$ and the M rows use $B_0>r/.57$. For the XY rows this also gives $h_X>s(B-v\ell)$ since $s=(1-v)\ell$.\par
Row 7, marked P, uses the conditional variance given both extremes. As in \paperref{locD.2.5}{Section D.2.5}, set $z=e/s,\ \rho=rL,\ \sigma=\rho(1-B)$ and $f_w=(1-2v)/(1+r-3v),\ C_w=f_w(r-v)L,\ V_w=f_wrL$. Applying Cauchy--Schwarz to both $X_+,X_-$ yields the following lower bound on the sum of squares\par
\eqblock{ d_0(z)=(1+r)\ell+\frac{Q_0^2\beta_*+2Q_0sz+s^2z^2/\beta_*}{(1-\beta_*)jQ_0}.}
Indeed, $(Q_0+e)^2/(1-\beta)+e^2/\beta$ is increasing on $\beta\ge\beta_*$, automatically if $\beta_*\ge1/2$ and otherwise because $\beta_*Q_0>(1-2\beta_*)e_*$. As in the same section we obtain\par
\eqblock{ P(B,z)=C_w V_w[d_0(z)-1-B^2-vL(1-B)^2]-(1-f_w-C_w)\sigma^2-2z(z+\sigma)\le0 .}
If $B\ge B_0$ then $B\in[B_0,1+z/\rho]$. The preceding expression is concave in $B$, so we test only $B=B_0,1+z/\rho$. After each substitution the expression is still concave in $z$ because\par
\eqblock{ \frac{C_wV_ws^2}{(1-\beta_*)\beta_*jQ_0}
 <\min\{2,\ C_wV_w(1+vL)/\rho^2+1-f_w-C_w\}.}
At the first endpoint test $z=\rho(B_0-1),e_*/s$ and at the second test $z=0,e_*/s$. All four values are strictly positive, giving a contradiction.\par
{\sffamily\bfseries\color{accent} Combined test.} Set $D_u=1+(m+\ell)v\ell/u$ and $J_u=(m+\ell)(uL/\ell+vL\ell)-\ell m$. Applying (A) to $Y$ gives\par
\eqblock{ m^2\le \mathbb E(Y^2\mid Y>0)\le D_u\nu+J_u,\qquad \nu=\operatorname{Var}Y.}
In the Y rows we apply \paperref{locD.2.4}{Section D.2.4} directly, verifying $1-\mu D_u>0$. A necessary condition is therefore\par
\eqblock{ (1-gD_u)m^2-D_u\left[\frac{mg+\ell+E(g)+(1-v/r)E(g)(E(g)+jQ_0)/C}{1-v}-\ell^2\right]-J_u\le0 .}
In the XY rows apply (A$-$) with radius $h_X$ to $X$. As in Step 4, put\par
\eqblock{ \beta_g=1-\tau+rg,\qquad K=h_X L/\ell-vLQ_0,\qquad
 A_g=\beta_g-(v\ell/h_X)(Q_0\beta_g+E(g)).}
Fix $r,v,m$ in the given row. Then $K>0$ and $A_g$ is affine in $g$ and positive at $g_*,g^*$. At a feasible value $E(g)\ge e\ge0$. After division by $\beta>0$, the coefficient of $\nu_X$ is $1-(v\ell/h_X)(Q_0+e/\beta)$. Increasing $e$ to $E(g)$ and decreasing $\beta$ to $\beta_g$ lowers this coefficient to $A_g/\beta_g$ and increases the right side. Multiplication by $\beta_g>0$ gives\par
\eqblock{ A_g\nu_X\le K(Q_0\beta_g+E(g))+Q_0E(g)+E(g)(E(g)+jQ_0)/C.}
Since $\nu=G\nu_X/(jQ_0)$, the two inequalities together require\par
\eqblock{ (m^2-J_u)A_g-\frac{D_uG}{jQ_0}
 \left[K(Q_0\beta_g+E(g))+Q_0E(g)+E(g)(E(g)+jQ_0)/C\right]\le0 .}
In either test the only quadratic term in $g$ is a nonpositive multiple of $E(g)^2$. The left side is strictly positive at $g_*,g^*$, with $m,r,v$ and both radii held fixed. Concavity gives a contradiction throughout, proving the proposition.\par
\Needspace{6\baselineskip}\pdfbookmark[2]{E.2B The auxiliary bound Q(27,11) >= .69 x 11/27 for case S}{h187}\phantomsection\label{locE.2B}\headthree{E.2B\quad The auxiliary bound $Q(27,11)\ge.69\cdot11/27$ for case S}
Use the notation of \paperref{locD.2}{Section D.2} with $r=16/11,\ v=1/11,\ \tau=.69,\ \mu=\tau p$. As in \paperref{appD}{Appendix D}, reduce to a strict counterexample and normalize by $\mathbb E F_+=pQ_0$. Write $a,-B$ for the maximum and minimum. The integer certificate in \paperref{verification}{Finite verification} gives $g(16,5)\ge1287$ (Section~2.5). Reversing signs and taking complements, we may take\par
\eqblock{ c=\frac{16}{11}\frac{1287}{\binom{16}5}=\frac37,\qquad
 \beta_0=.5425,\qquad g_0=c\beta_0/r=.15984375 .}
\Needspace{4\baselineskip}\pdfbookmark[3]{The two smallest weights}{h188}\headfour{The two smallest weights}
First we prove $ra>.65\max(B,.64)$. Suppose the contrary. If $B\le.64$, applying (A) as in \paperref{locD.2.2}{Section D.2.2} with $u=.64p$ gives an immediate contradiction. Suppose $B\ge.64$ and put $x_0=Q_0/\tau,\ \eta=1-j,\ H=\mu+qv\ell/B,\ D=\sum w_i^2$. We have\par
\eqblock{ x\le\ell B+HD,\quad D>D_0=(x_0-\ell B)/H,\qquad
 \eta D\le x'+R(t),\quad R(t)=(1-2j)B^2+\frac{(1-B-t)(1-B-t+LB)}{1-L}.}
Here $X',Y'$ are the sums conditional on including and avoiding the minimum, respectively, and $x'=\mathbb E(Y'_+)^2/\ell,\ t=\mathbb E(X')_+/Q_0\in[0,1-B]$. By \paperref{locD.2.2}{Section D.2.2},\par
\eqblock{ P=\Pr(Y'>0)\le P_*(t)=(\tau-Ct/(t+jB))/r,\qquad t\ge s-BP_*(t).}
For $.64\le B\le.69$ put $t_0=.489-.591B$. The function $s-BP_*(t)-t$ is concave and positive at $0,t_0$, so $t>t_0$. Set $y=.687+.062(B-.64)$. Then $y^2<1-H/\eta$. Weight the positive part by $1,y$ according as the sample contains or avoids the minimum. By Cauchy--Schwarz and $\Pr(F>0)<\tau p$,\par
\eqblock{ x_0[t+y(1-t)]^2 \le x-x'+y^2x'\le x-(H/\eta)x'\le \ell B+HR(t)/\eta .}
The left side increases, the right side decreases, and at $t_0$ the left side is strictly larger. This is impossible.\par
In the remaining range let the second smallest entry be $-B_2$ and use $C_s,V_s,\sigma=jB-\eta B_2$ from \paperref{locD.2.2}{Section D.2.2}. Let $Z$ be the sum on a uniform sample avoiding the minimum and containing the second smallest entry. Put $z=\mathbb E Z_-,\ b=\mathbb E Z_+=z+\sigma,\ P_2=\Pr(Z>0)$. From $\ell z\le\mathbb E(Y^{\prime})_-=\ell(1-B-t)$ and $z\ge-\sigma$ we obtain $z\le1-B-t$ and $B_2\le1/\eta-B$. Replacing the second smallest entry by the minimum gives $b\le t+(B-B_2)P_2$. We prove $B_2<TB$ in each row below.\par
\par\noindent\makebox[\linewidth][c]{\small\renewcommand{\arraystretch}{1.23}\setlength{\tabcolsep}{5.5pt}\begin{adjustbox}{max width=.996\linewidth}\begin{tabular}{@{}lll@{}}\toprule
$B$ & $T$ & $t_0$\\\midrule
$[.69,.72]$ & $.775-1.9(B-.69)$ & $.505-.613B$\\
$[.72,.75]$ & $.67$ & $.525-.645B$\\
$[.75,.80]$ & $.60$ & $.575-.71B$\\
$[.80,.855]$ & $.55$ & $0$\\
$[.855,.90]$ & $.65$ & $0$\\
$[.90,.915]$ & $.83$ & $0$\\
$[.915,1]$ & $.83$ & $0$\\
\bottomrule\end{tabular}\end{adjustbox}}\par
Assume $B_2\ge TB$. In the last row this contradicts $B_2\le1/\eta-B$. In the sixth row take $z_*=1-B$. For the first five rows we use a stronger bound. Put $A=.65B/r\ge a$. From a sample giving $Z$, remove the second smallest entry and insert a uniformly chosen unused label other than the minimum. The new sample is uniform among those avoiding both smallest entries. Given the initial sample, the new sum has conditional mean $Z+B_2+(B-Z)/(N-k-1)$. It is positive on $Z>0$. On $Z<0$, any positive new sum is at most $B_2+A$. Splitting according to whether the sample for $Y'$ contains the second smallest entry gives\par
\eqblock{ \ell(1-t)=\mathbb E(Y')_+
 \le (1-v\ell)b+\big((1-\ell)B_2+v\ell B\big)P_2+(B_2+A)(P-P_2).}
Write $\Delta=B-B_2,\ U=A+\ell B_2-v\ell B,\ V=U-(1-v\ell)\Delta$. Multiply the preceding inequality by $\Delta$ and use $\Delta P_2\ge b-t$ and $P\le[\tau-Ct/(1-B+jB)]/r$ to obtain\par
\eqblock{ V(z+\sigma)\le Kt+\Delta[(B_2+A)\tau/r-\ell],\qquad
 K=U+\Delta\left(\ell-\frac{(B_2+A)C}{r(1-B+jB)}\right).}
In each of these rows $V,K>0$. Substituting $t\le1-B-z$ gives\par
\eqblock{ z\le z_*=\frac{(1-B)K+\Delta[(B_2+A)\tau/r-\ell]-V\sigma}{V+K}.}
Applying (1) to $\pm Z$ and using $D>D_0$ and $z+\sigma\ge0$, we must have\par
\eqblock{ C_s\left(V_s[D_0-B^2-B_2^2-vL(B+B_2)^2]+\sigma^2\right)
 < z_*^2+(z_*+\sigma)^2-f\sigma^2.}
In the first four rows interpolate $B_2$ linearly between $TB,B$. In rows five and six interpolate between $TB,1/\eta-B$. The reverse strict inequality holds on every interval. Thus $B_2<TB$. In the first three rows of the table the preceding concavity argument now yields $t>t_0$. Apply (A) to $Y'$ with $u=\ell B(T+v\ell)$ in all seven rows. In every row we have $u>(1-\ell)(A-v\ell B)$ and $\ell>(G/\eta)(\tau/r+v\ell^2/u)$. In the endpoint argument of \paperref{locD.2.2}{Section D.2.2}, use $\eta D\le x'+R(t)$ throughout. Taking $P=0$ or the secant of $P_*$ gives a strict contradiction at both $t=t_0,1-B$. This proves $ra>.65\max(B,.64)$.\par
\Needspace{4\baselineskip}\pdfbookmark[3]{Combining the variances inside and outside the star}{h189}\headfour{Combining the variances inside and outside the star}
Rescale the maximum to 1 and denote the second largest weight by $b$ and the minimum again by $-B$. Then $B<r/.65$. We have $g>g_0,\ e\le e(g)=[(m-r)g+\ell+\tau-1]/(1-v/r)$ and $mg<\ell[r/(.65\cdot.64)-1]$, which imply $.74<m<8$. For the sum $X$ in the star use (A$-$) with radius $h_x$. For the sum $Y$ outside the star use (A) with radius $h_y$. The choices are as follows.\par
\par\noindent\makebox[\linewidth][c]{\small\renewcommand{\arraystretch}{1.23}\setlength{\tabcolsep}{5.5pt}\begin{adjustbox}{max width=.996\linewidth}\begin{tabular}{@{}lll@{}}\toprule
$m$ & $h_x$ & $h_y$\\\midrule
$[.74,16/11]$ & $.70m-.425$ & $.70m-.425$\\
$[16/11,1.6]$ & $.65$ & $.70$\\
$[1.6,2.04]$ & $.92h_y$ & $.52m-.13$\\
$[2.04,8]$ & $.85$ & $.935$\\
\bottomrule\end{tabular}\end{adjustbox}}\par
In the first row, $e\le e(g_0),\beta>\beta_0$ and the bound on the second largest entry from \paperref{locD.2}{Section D.2} give $b<h_x/(1-s)-v\ell$. Then (D) bounds $B$. In the second and third rows $e\le e(\mu)$ gives $B\le1+e(\mu)/(srL)$. In the last row use $B<r/.65$. In the last three rows we use $b\le1$. Each row satisfies $h_x\ge\max((1-s)(b+v\ell),s(B-v\ell))$ and $h_y\ge\max((1-\ell)(b+v\ell),\ell(B-v\ell))$.\par
Use the combined test of E.2A, Step~5, with $u=h_y,\ h_X=h_x,\ E(g)=e(g)$ and $[g_*,g^*]=[g_0,\mu]$. The coefficients $K,A_g$ and the left side of the XY test are positive at both endpoints. Concavity again gives a contradiction. The comparisons appear in \texttt{aux27.py}.\par
\Needspace{6\baselineskip}\pdfbookmark[2]{E.3 The sum of squares and the second largest weight in the original population}{h190}\phantomsection\label{locE.3}\headthree{E.3\quad The sum of squares and the second largest weight in the original population}
We give the argument for S and indicate the estimates used again in F.3. Restore $r=(n-k)/k$ and set $\eta=1-v/r$. For S we have $r=27/11,\ v=1/11,\ \tau=.69$ and use\par
\eqblock{\kappa=.50,\ B_1=.65,\ b_0=.325,\quad
 \omega=.137623,\ S_0=.65557,\quad m_L=.08,\ m_T=1.86,\ C_m=1.17.}
\Needspace{4\baselineskip}\pdfbookmark[3]{E.3.1 The maximum and the failure probability}{h191}\phantomsection\label{locE.3.1}\headfour{E.3.1\quad The maximum and the failure probability}
In the operator norm and projection formulas we abbreviate $S_0$ to $S$. The context distinguishes this symbol from the name of case S.\par
Initially scale the uniform $k$-sum $F$ so that $\mathbb E F_+=pQ_0$. Write $a_0,-B$ for the largest and smallest weights. As in \paperref{locD.3.1}{Section D.3.1}, put $x=\mathbb E F_+^2/(pQ_0)>Q_0,\ y=\mathbb E F_-^2/(pQ_0)\le r/(r-v)$. We claim that $ra_0>\max(B,\kappa)$.\par
If $ra_0,B\le\kappa$, then (A) with radius $\kappa p$ gives $x\le\ell\kappa+(p+qv\ell/\kappa)(x+y)$. This is impossible since $p+qv\ell/\kappa<1$ and $Q_0>\ell\kappa+(p+qv\ell/\kappa)(Q_0+r/(r-v))$. If $ra_0\le B,\ \kappa\le B\le B_1$, apply (A) with radius $Bp$ and condition on the presence of the minimum. With $H=p+qv\ell/B$ we obtain\par
\eqblock{x\le\ell B+H(x+y),\qquad
(1-j)(x+y)\le x+(1-2j)B^2+\frac{(1-B-t_0)(1-B-t_0+LB)}{1-L}=x+R(B).}
Take $t_0=s-B/r>0$. This choice follows from the estimate for inserting the minimum in \paperref{locD.2.2}{Section D.2.2}. The conditional positive-part expectation given that the minimum is present, divided by $Q_0$, is at least $s-B/r$ and at most $1-B$, so we may retain this term in the upper bound. Here $1-j>H$ and $(Q_0-\ell B)(1-j)>H(Q_0+R(B))$, a contradiction.\par
Finally, if $ra_0\le B,\ B\ge B_1$, apply the last comparison in \paperref{locD.3.1}{Section D.3.1} to the sum $W$ conditional on avoiding the minimum. Write $\pi=\Pr(W>0)<1/r,\ u'=1-\pi,\ t=\mathbb E W_-/(\ell B)\le(1-B)/B$. We have $t\le(1-B_1)/B_1=7/13$. A necessary condition is\par
\eqblock{((1+t)^2/\pi-1)[u'-vp(u'+t)]-\frac{t(t+L)}{C_o}[\pi+vp(u'+t)]-(1+vL)(u'+t)-t\le0 .}
The first square bracket is positive. The derivative of the left side with respect to $u'$ is at least $(1-vp)(r-1)-1-vL>0$, and the left side is already strictly positive at $\pi=1/r$. This proves the claim.\par
Now divide all entries by $a_0$ and recompute the sum of squares. The minimum $-B$ then satisfies $B<r$. Write $d=\sum_i w_i^2$ and again denote the sums in and outside the star by $X,Y$. Set\par
\eqblock{\beta=\Pr(X<0),\quad g=\Pr(Y>0),\quad e=\mathbb E X_-,\quad
m=\mathbb E(Y\mid Y>0),\quad t=\mathbb E(Y^2\mid Y>0).}
In a counterexample $0<g<\beta/r,\ g\le1-\beta,\ g<p$, where $g>0$ follows from the complement of a failed star set. On the $n-1$ labels other than the maximum let $\mathcal U$ average a function of $k$-sets over the extensions of a $k-1$-set. Let $\mathcal P$ average over disjoint $k$-sets. For $f=\mathbf1_{X<0},\,h_Y=\mathbf1_{Y>0}$ we have $\langle f,\mathcal U h_Y\rangle=0$ and $\langle f,\mathcal U\mathcal P h_Y\rangle\ge\beta\tau/r$. The orthogonal decomposition in \paperref{locA.2.2}{Section A.2.2} bounds the norm of $r\mathcal U(\mathcal P+\omega I)$ on the mean-zero space by $S$. Specifically, we verify\par
\eqblock{S^2>r^2\max\left\{
 (1-v)(1-v/r)(1/(r-v)-\omega)^2,\
 (1-2v)(1-2v/r)\left(\frac{1-v}{(r-v)(r-2v)}+\omega\right)^2\right\}.}
By Cauchy--Schwarz and $g<\beta/r<1/2$,\par
\eqblock{\tau\le (1+\omega)\beta+S\sqrt{(1-\beta)(1-\beta/r)/r}.}
At $\beta=b_0$ the difference $\tau-(1+\omega)b_0$ is positive and its square strictly exceeds the square of the radical term. The right side is concave and at $1$ exceeds $\tau$, so $\beta>b_0$.\par
\Needspace{4\baselineskip}\pdfbookmark[3]{E.3.2 Uniform bounds on the sum of squares}{h192}\phantomsection\label{locE.3.2}\headfour{E.3.2\quad Uniform bounds on the sum of squares}
The means in and outside the star are $Q_0,-\ell$, and the respective variances are $\nu_X=jQ_0(d-R_0),\ \nu=G(d-R_0)$. By (B) in \paperref{locA.1}{Section A.1} and by (1),\par
\eqblock{\begin{gathered}
mg+\ell\ge\beta+\eta e,\quad \mathbb E X_-^2\le X_0(e)=e(e+jQ_0)/C,\\
\nu\le U(e,g)+gt,\qquad U(z,g)=\frac{mg+\ell+z+\eta X_0(z)}{1-v}-\ell^2.
\end{gathered}}
Apply (A) to $Y$ with $H\ge\max\{(1-\ell)(a+v\ell),\,\ell(B-v\ell)\}$. Then\par
\eqblock{t\le\nu+(m+\ell)\left[HL/\ell+v\ell\nu/H+vL\ell\right]-\ell m.\qquad\text{(Y)}}
Initially take $H=(1-\ell)(1+v\ell)$ to get $m^2\le t\le Ad+bm$, where $A=(q+vpm)L,\ b=(r-1)L$. Since $m\le k$, we have $G-gA\ge G-pL>0$.\par
Here $mg<\ell(r/\kappa-1)<C_m$. Applying (1) to $Y$ gives $g\ge g_0=C_o-\ell L/m$, and $8C_o-\ell L>C_m$, so $m<8$. From $\beta\le mg+\ell$ and $g<\beta/r$ we get $m>r(1-\ell/b_0)$. The latter lower bound exceeds $.08$.\par
Put $z(g)=[(m-r)g+\ell]/\eta,\ E(g)=U(z(g),g)+J+\ell^2$. Consider any bound $t\le A'd+B'$ with $A'\ge0$ and $G-gA'>0$. Hold $m,A',B'$ fixed as $g$ varies. From $e\le z(g)$ and $Gd\le E(g)+gt$ we obtain\par
\eqblock{\begin{aligned}
\Phi(g)&=(G-gA')m^2-GB'-A'E(g)\le0,\\
\mathcal V(g;d_*)&=(G-gA')d_*-gB'-E(g)\le0\quad\text{if } d\ge d_* .
\end{aligned}}
Combine $Gd\le E(g)+g(A'd+B')$ with $m^2\le A'd+B'$ to get the first inequality. Under the additional hypothesis $d\ge d_*$, the second follows from $G-gA'>0$. All the values of $A'$ used below are positive. Since $E$ is convex, both left sides are concave in $g$.\par
Take $A'=A,\ B'=bm$. When $m_T\le m\le4$, the function $\Phi$ is strictly positive at both $g_0,p$. When $4\le m\le8$ it is strictly positive at the endpoints $g_0,C_m/m$. Hence $m<m_T$. From now on $m<r$. Set $\widehat g=\max(g,b_0/r)$. Then $\beta\ge r\widehat g,\ \widehat g\le p$ and $e\le z(\widehat g)$. Indeed $\eta e\le mg+\ell-\beta\le m\widehat g+\ell-r\widehat g$. Increasing $g$ in $U(e,g)+gt$ gives an upper bound, so we may derive $\Phi,\mathcal V$ anew at $\widehat g$.\par
To improve the bound on the minimum we use the exchange of two labels from \paperref{locD.3.5}{Section D.3.5}.\par
Write $X_{10},X_{11},Y_{00}$ for the sums conditional on selecting only the maximum of the two extremes, both extremes and neither, respectively. Write $\beta_{10},\beta_{11}$ for the first two failure probabilities. Drawing $k$ entries from the complement of a sample containing both extremes gives a marginally uniform sample avoiding both. Hence\par
\eqblock{(\tau/r)\beta_{11}\le\Pr(Y_{00}>0)\le g/(1-\ell)<\beta/[r(1-\ell)] .}
Since $\beta=s\beta_{11}+(1-s)\beta_{10}$,\par
\eqblock{\beta_{10}>P_0\beta,\qquad P_0=\frac{1-s/[(1-\ell)\tau]}{1-s}.}
From the sample giving $X_{10}$ replace a uniform entry other than the maximum by the minimum. If the initial sum is $z<0$, the new conditional mean is $z-(z-1)/(k-1)-B$. For $B>v/(1-v)$ we obtain\par
\eqblock{e\ge s\beta_{10}(B-v/(1-v))\ge c_B\beta,\qquad
 c_B=sP_0(B-v/(1-v)),\qquad
 g<\beta/r\le g_*=\frac\ell{r-m+r\eta c_B}.}
Alternatively, remove the maximum and insert a uniform unused label other than the minimum. The resulting sum has the law of $Y_{00}$. If the initial sum is $z<0$ the new conditional mean is $z-1+(B-z)/(n-k-1)$. Thus\par
\eqblock{\mathbb E(Y_{00})_-\ge (1-Bv/(r-v))P_0\beta .}
We also have $\mu_0=\mathbb E Y_{00}=L(B-1)$ and $h=\mathbb E(Y_{00})_+\le mg/(1-\ell)$, so\par
\eqblock{L(B-1)+\beta\left[P_0(1-Bv/(r-v))-\frac{m}{r(1-\ell)}\right]\le0.\qquad\text{(M)}}
For $B>v/(1-v)$ we have $L-P_0v/(r-v)>0$. To show that $m\le m_0$ implies $B<b$, suppose $B\ge b$ and decrease $B$ to $b$ in (M). This is valid since $\beta\le1$. Substitute $m_0$ for $m$. The resulting expression is affine in $\beta$, so it suffices to check strict positivity at both $b_0,r g_*(b,m_0)$.\par
{\sffamily\bfseries\color{accent} Successive bounds on the sum of squares.} For each row assume $a\le a_*$. The bound $m<m_T'$ is known at the start of the row. We prove $d<d_*$. Each row after the first also uses the bound $B<1.61$ from the first row.\par
\par\noindent\makebox[\linewidth][c]{\small\renewcommand{\arraystretch}{1.23}\setlength{\tabcolsep}{5.5pt}\begin{adjustbox}{max width=.996\linewidth}\begin{tabular}{@{}lllll@{}}\toprule
$a_*$ & $d_*$ & $m_S$ & $g_H$ & $m_T'$\\\midrule
$1$ & $7.84$ & $1.583$ & $.204$ & $1.86$\\
$.95$ & $7.31$ & $1.512$ & $.2002$ & $1.60$\\
$.90$ & $6.95$ & $1.456$ & $.196$ & $1.60$\\
$.80$ & $6.50$ & $1.367$ & $.188$ & $1.60$\\
$.72$ & $6.16$ & $1.296$ & $.180$ & $1.60$\\
$.70$ & $6.10$ & $1.281$ & $.180$ & $1.60$\\
\bottomrule\end{tabular}\end{adjustbox}}\par
Take $H=(1-\ell)(a_*+v\ell),\ h_x=(1-s)(a_*+v\ell)$. Using $B<r$ in the first row and $B<1.61$ in subsequent rows, we check $H\ge\ell(B-v\ell),\ h_x\ge s(B-v\ell)$. Set\par
\eqblock{D=1+(m+\ell)v\ell/H,\quad J_H=(m+\ell)(HL/\ell+vL\ell)-\ell m,\quad
A'=DG,\quad B'=J_H-DGR_0.}
By (Y), $m^2\le t\le D\nu+J_H=A'd+B'$. When $a_*=1$ the upper bound is exactly $Ad+bm$. In each row $G-pA'>0$. Under the assumption $d\ge d_*$, we first show $g<g_H$. Otherwise $e\le z(g_H)$. Apply (A$-$) to $X$. With $D_x=h_xL/\ell-vLQ_0$ this gives\par
\eqblock{\nu_X[\beta-(v\ell/h_x)(Q_0\beta+e)]-D_x(Q_0\beta+e)-Q_0e-X_0(e)\le0.}
On the left the coefficient of $\beta$ is positive and the expression decreases in $e\ge0$. After substituting $\beta=rg_H,\ e=z(g_H)$ the coefficient of $\nu_X$ is positive. For $m\le m_S$ use $d_*$ and for $m\ge m_S$ use $(m^2-B')/A'$ as a lower bound on $d$. Both ranges give a strictly positive left side, a contradiction. Thus $\widehat g\in[b_0/r,g_H]$. At both endpoints we have $\Phi>0$ for $m_S\le m\le m_T'$, and $\mathcal V(\cdot\,;d_*)>0$ for $m_L\le m\le m_S$. This excludes $d\ge d_*$. In the first row, $m^2\le D\nu+J_H$ immediately gives $m<1.60$. Applying (M) with $m_0=1.60,b=1.61$ supplies the hypotheses of the remaining rows. The row $a_*=.72$ similarly gives $m<1.31$. See \texttt{point/energy.py}.\par
\Needspace{4\baselineskip}\pdfbookmark[3]{E.3.3 Replacing both extremes simultaneously}{h193}\phantomsection\label{locE.3.3}\headfour{E.3.3\quad Replacing both extremes simultaneously}
Suppose $a\le.21$. Section E.3.2 gives $m<1.31$. Set\par
\eqblock{D_0=1/[(1-\ell)\tau],\qquad \beta_{11}\le D_0\beta,\qquad
P_0=(1-sD_0)/(1-s),\qquad
z_b=z(b_0/r),\quad\bar g=(\ell-\eta e)/(r-m).}
We have $g<\beta/r\le\bar g$ and $0\le e\le z_b$. If $B\le b$, take $H=\ell(b-v\ell)$. For every choice of $b$ below, $H\ge(1-\ell)(.21+v\ell)$ and $D\ell/(r-m)<1$. From $\nu\le U(e,\bar g)+\bar g t$ and $m^2\le t\le D\nu+J_H$ we necessarily have\par
\eqblock{D U(e,\bar g)+J_H-m^2(1-D\bar g)\ge0.\qquad\text{(U)}}
The left side is convex in $e$. For each triple first apply (M) at the two endpoints described in Section E.3.2 to deduce $B<b$. The left side of (U) at both $e=0,z_b$ is then strictly negative whenever $m\ge m_1$, proving $m<m_1$.\par
Use $(m_0,b,m_1)=(1.31,1.30,1.12)$ and then $(1.12,1.13,1.07)$.\par
We now seek a bound in the other direction. Suppose $v/(1-v)\le B\le1$. From the sample giving $X_{11}$ remove both the maximum and minimum and insert two uniformly chosen labels from the $n-k$ unused ones. Before conditioning on failure the new sum has the law of $Y_{00}$ by symmetry among all labels other than the extremes. Given the initial set with sum $z<0$, the unused labels have sum $-z$, so the new conditional mean is $(1-2v/r)z-1+B$. Writing $e_{11}=\mathbb E(X_{11})_-$, we have\par
\eqblock{\mathbb E(Y_{00})_-\ge(1-B)\beta_{11}+(1-2v/r)e_{11},\qquad
e_{11}\ge(B-v/(1-v))\beta_{10}.}
The second inequality follows by inserting the minimum into a sample giving $X_{10}$. This exchange also gives $\beta_{11}\ge\beta_{10}$. Fixing $\beta=s\beta_{11}+(1-s)\beta_{10}$, we have $\beta\le\beta_{11}\le D_0\beta$. For the affine lower bound we can take the smaller endpoint value. Put\par
\eqblock{W=(1-2v/r)(B-v/(1-v)),\qquad K=\min\{1-B+W,(1-B)D_0+WP_0\}.}
From $\mathbb E(Y_{00})_+\le mg/(1-\ell)$ and $\mathbb E Y_{00}=L(B-1)$ we obtain\par
\eqblock{\frac{mg}{1-\ell}+L(1-B)\ge K\beta.}
To deduce $m>m_2$, it suffices to verify at both endpoints of the $B$ interval, for each candidate for $K$, that\par
\eqblock{b_0\left(K-\frac{m_2}{r(1-\ell)}\right)>L(1-B).}
This implies positivity of the bracket and justifies using $\beta\ge b_0$.\par
On $[.71,.85]$ take $m_2=1$, contradicting (U) at $b=.85$. On $[.85,1]$ take $m_2=.86$. For $B\ge1$, (M) at $b=1,m_0=.86$ also gives $m>.86$. Thus if $B\ge.71$ we need only consider $B\in[.85,1.13],\ m\in[.86,1.07]$. Relax the bound $g_*$ by replacing $sP_0$ with its lower bound $.163$.\par
Finally apply (1) to each of $Y_{00}$ and $-Y_{00}$. Write\par
\eqblock{f_0=\frac1{1+r-3v},\quad C_0=L(1-f_0),\quad G_0=L(r-2v)f_0,\qquad h_*=\frac{mg_*}{1-\ell}.}
Since $h_*\ge h\ge\max(0,\mu_0)$, adding the two inequalities gives\par
\eqblock{\operatorname{Var}(Y_{00})\le \frac{2h_*(h_*-\mu_0)}{C_0}+(1/L-1)\mu_0^2.}
Removing the minimum from the population outside the star decreases the centered sum of squares by $(B-v\ell)^2L/\ell$. By the sampling variance formula,\par
\eqblock{\nu\le V=G\left[(B-v\ell)^2L/\ell+
 \frac{2h_*(h_*-\mu_0)/C_0+(1/L-1)\mu_0^2}{G_0}\right].}
For $H=\ell(B-v\ell)$ we have $DV+J_H-m^2<0$ throughout this rectangle, a contradiction. Thus $B<.71$, and (U) at $b=.71$ gives $m<.96$. See \texttt{point/pair.py}.\par
\Needspace{4\baselineskip}\pdfbookmark[3]{E.3.4 Retaining the failure probability in a weighted spectral projection}{h194}\phantomsection\label{locE.3.4}\headfour{E.3.4\quad Retaining the failure probability in a weighted spectral projection}
Continue under the hypothesis $a\le.21$. Then E.3.2--E.3.3 give $B<.71$ and $.08<m<.96<r$. Use the weighted projection in \paperref{locD.3.3}{Section~D.3.3} with the norm and complement bounds of E.3.1. Write $x=\mathbb E X_-^2$, $w=m+\ell$ and $V_c=\beta+2ce+c^2x-(\beta+ce)^2$, the variance of $\mathbf1_{X<0}+cX_-$. For $G\ge\alpha^2jQ_0$ the projection gives\par
\eqblock{\begin{aligned}
0\le I_c(\beta,e,x,\nu)={}&((1+\omega)\beta-\tau)(\beta+ce)\\
 &+\frac S{2\theta}\left[\theta^2 V_c+\frac\beta r(1-\frac\beta r)
 -2\xi\left(\theta\alpha(\beta Q_0+e+c(Q_0e+x))-\frac{w\beta}r\right)+\xi^2\nu\right].
\end{aligned}\qquad\text{(P)}}
Use the bounds of D.3.3 with $\eta=1-v/r$. Since $\beta+\eta e\le mg+\ell$,\par
\eqblock{g<\frac\beta r\le\bar g=\frac{\ell-\eta e}{r-m},\qquad 0\le e\le z_b=z(b_0/r).}
For $D,J_H$ from E.3.2, (Y) gives $m^2\le t\le D\nu+J_H$. For the exchange outside the star use\par
\eqblock{U_x(e,g)=\frac{mg+\ell+e+\eta x}{1-v}-\ell^2,\qquad
 N_Y=\frac{U_x(e,\bar g)+\bar g J_H}{1-D\bar g}.}
For the exchange inside the star use $N_X(b)$ with $D_x=h_xL/\ell-vLQ_0$, $L'=v\ell/h_x$, $K'=1-L'Q_0$.\par
Take $B_*=.71$, $H=\ell(B_*-v\ell)$ for $Y$ and $h_x=s(B_*-v\ell)$ for $X$. Both radii control both extremes, $D\ell/(r-m)<1$ and $D_x,K'>0$. Use\par
\eqblock{c=.50,\ \theta=1.44,\ \xi=.66,\ \alpha=1.029,\ e_c=.0625,\ m_0=.40,\ 
 W_X=.045(m-.08),\ W_Y=.24(m-.40).}
For $e\le e_c$ we take $b=\beta$ in the shared bound. Thus\par
\eqblock{\nu\le N_X(\beta)=\frac G{jQ_0}
\left[\frac{D_x Q_0}{K'}+\frac{(D_x/K'+Q_0)e+x}{K'\beta-L'e}\right].}
The denominator is positive even at $\beta=b_0,\ e=e_c$. For $e\ge e_c$ use $N_Y$. Then $m\ge r[1-(\ell-\eta e_c)/b_0]>m_0$. Thus the respective weights $W_X,W_Y$ are nonnegative on their branches. Combine (P) with $m^2\le D\nu+J_H$. Writing $N,W$ for the appropriate bound and weight, we obtain\par
\eqblock{I_c(\beta,e,x,N)+W(DN+J_H-m^2)\ge0.\qquad\text{(W)}}
As proved in D.3.3, the coefficient of $x$ in (W) is nonnegative, so use $x=X_0(e)$. For fixed $e$ the coefficient of $N$ is $S\xi^2/(2\theta)+WD>0$.\par
The explicit terms in $\beta$ are $A_2\beta^2+(A_1+A_c e)\beta$. To study convexity write $K_x$ for the coefficient in (P), with $\nu$ fixed, of $x$. Thus\par
\eqblock{\begin{aligned}
 A_2&=1+\omega-S(\theta^2+1/r^2)/(2\theta)>0,\\
 A_1&=-\tau+S[\theta^2+1/r-2\xi(\theta\alpha Q_0-w/r)]/(2\theta),\\
 A_c&=c(1+\omega-S\theta)>0,\qquad
 K_x=S(\theta^2c^2-2\xi\theta\alpha c)/(2\theta).
\end{aligned}}
In the first branch $A_2>0$ and $N_X(\beta)$ is convex in $\beta$. Check $\beta=b_0,r\bar g$, using the same endpoint in $I_c$ and $N_X(\beta)$ each time. For $N_Y$, when $m\ge m_0$ we have $2A_2b_0+A_1>0$, so only $\beta=r\bar g$ is needed. Set $\rho=r\eta/(r-m)$.\par
{\sffamily\bfseries\color{accent} Convexity in the first branch.} At $\beta=b_0$ the power series of $N_X$ in $e$ has nonnegative coefficients. Its quadratic coefficient is at least $G/(jQ_0b_0 C)$ since $K'\le1$ and the denominator remains positive at $e_c$. Thus the quadratic coefficient in (W) is at least\par
\eqblock{-S\theta c^2/2+K_x/C+\frac{S\xi^2G}{2\theta jQ_0 b_0 C}>0.}
For $\beta=r\bar g$ the denominator is decreasing and affine, remains positive at $e_c$ and at $0$ is less than $1$. Thus the corresponding quadratic coefficient in the expansion is at least $G/(jQ_0C)$. Since $G/(jQ_0)\ge\alpha^2$, we have $K_x+S\xi^2G/(2\theta jQ_0)\ge0$. The remaining contribution satisfies $A_2\rho^2-A_c\rho-S\theta c^2/2>0$. In both cases the higher coefficients are nonnegative, so the left side of (W) is convex on $[0,e_c]$.\par
{\sffamily\bfseries\color{accent} The branch using $N_Y$.} Dividing the quadratic numerator by the affine denominator leaves the remainder $U(z_*,1/D)+J_H/D>0$, where $z_*=[\ell-(r-m)/D]/\eta$ is the root of the denominator. Thus $N_Y$ is convex on the required interval. Outside the term involving $N_Y$ the remaining quadratic coefficient is $A_2\rho^2-A_c\rho-S\theta c^2/2+K_x/C>0$, giving the same conclusion.\par
At the indicated $\beta$ endpoints, the left side of (W) is strictly negative at $e=0,e_c$ for the first branch and at $e=e_c,z_b$ for the second. The sign tests split the $m$ interval at $.55,.68,.74,.80,.85,.90$. In \texttt{point/wt.py} the tested quantity is the negative of the left side of (W). This excludes $a\le.21$.\par
\Needspace{6\baselineskip}\pdfbookmark[2]{E.4A Shared bounds for two or three distinguished entries}{h195}\phantomsection\label{locE.4A}\headthree{E.4A\quad Shared bounds for two or three distinguished entries}
Normalize the maximum to $1$ and let $a,c$ be the next two entries. We write $\beta$ for the failure probability in the star and $d$ for the sum of squares.\par
For each $m=2,3$ put $M=n-m,\ U=M-k+1$. Write $\rho=U/k$ throughout. Let $\sigma$ be the absolute value of the minimum in the tail, $A$ the sum of the first $m$ weights, and $Z_i$ a uniform sum of $k-i$ tail weights. Set $Z=Z_1$. In particular, $p=(k-1)/M,\ f=(k-1)/(M-1),\ C=p(1-f),\ \lambda=(k-1)/(U+1),\ b=A/(U-1),\ \mu=1-pA,\ e=\mathbb E(1+Z)_-$. Write $g_h=\Pr(h+Z>0),\ F=\Pr(Z_0>0),\ T=\mathbb E(Z-b)_+$ and $P=\mu+e$. We repeatedly use the exchange test of \paperref{locD.4.1}{Section D.4.1}. Set\par
\eqblock{ R(B)=(M-k)B/k+A/k,\quad L=B+R(B),\quad E=d_0-\sum_{\rm heads}h^2+BA,\qquad t=\frac{U-1}{kJ}.}
Suppose $B$ bounds the largest tail entry from above, $\sigma\le R(B)$, $d\le d_0$ and $J>0$. The following strict inequality implies $\rho F\ge JT$.\par
\eqblock{ v(M-1)t^2-t(R(B)-A)-\frac{R(B)+vt}{L}E>0.\qquad\text{(I)}}
Let $H$ be the sum of squares of the head entries and set $V(d_0)=pU(d_0-H-A^2/M)/(M-1)$. From the conditional mean of $1+Z$ given that the smallest tail entry is selected, we obtain\par
\eqblock{ \sigma\le S=(\mu+e/p)(M-1)/U+A/M,\qquad
 \sigma\ge R(B)\ \Longrightarrow\ e\ge e_0(B)=p\big[\tfrac{U}{M-1}(R(B)-A/M)-\mu\big].}
\Needspace{4\baselineskip}\pdfbookmark[3]{1. Transferring second moments between adjacent layers}{h196}\headfour{1.\quad Transferring second moments between adjacent layers}
For $a>0$ take $m=2$ and write $g=g_1,\ \delta=\Pr(1+a+Z_2<0)$. By \paperref{locD.4.2}{Section D.4.2},\par
\eqblock{ \rho F+g+g_a<1+\lambda\delta,\qquad g_a\ge F,\qquad
 (a+b)g_a\ge P-T-(1-a)g.}
Put $w=\beta,\ u=1-g,\ z=e-a\delta$. Here $w$ still refers to the full star, while $e$ refers only to sets containing $1$ and avoiding $a$. Add a uniform unused tail label to a sample counted by $\delta$. Its weight is at most $a$, hence $1+Z<0$ and $\delta\le u$. With $q=1/(U+1)$ the conditional mean of $-1-Z$ is $(1-q)(-1-Z_2)+qa>a$ on this event. Thus $e\ge a\delta$ and $z\ge0$. Since $u+\lambda\delta=(1+\lambda)w$, we have $u\ge w\ge\delta$.\par
Suppose $P-(1-a)g\ge\Delta>(1+\lambda)w(a+b)$ with $a,w>0$. Put $j=(1+\lambda)w/\Delta,\ J=j\rho/(\rho+1-j(a+b))$. Then $0<j(a+b)<1$.\par
If (I) holds, combining the two lower bounds on $g_a$ gives\par
\eqblock{ \rho F+g_a\ge [\rho+1-j(a+b)]F+j[P-T-(1-a)g]\ge j\Delta=u+\lambda\delta.}
This contradicts strict failure. To test (I), note that $(\rho+1)/(1+\lambda)=r$, so\par
\eqblock{ t=\frac{r-2v}{r-v}\left(r\Delta/w-a-b\right).}
To improve $d_0$, use the failure probability on the layer of $k-2$-sets to bound the negative-part second moment on the layer of $k-1$-sets. Put $X=(1+Z)_-$, $X_2=(1+Z_2)_-$, $p_2=(k-2)/M,\ f_2=(k-2)/(M-1),\ C_2=p_2(1-f_2)$. By the conditional mean above and Jensen, $e_2=\mathbb E X_2\le e/(1-q)$. Write $z_2=e_2-a\delta$. Then $0\le\mathbb E(X_2-a)_+\le z_2$. Using $X_2^2\le 2aX_2-a^2\mathbf1_{\{X_2>a\}}+(X_2-a)_+^2$ and applying the positive-part second moment inequality (1) to $-1-a-Z_2$ gives\par
\eqblock{ \mathbb E X_2^2\le 2ae_2-a^2\delta+
 \frac{z_2[z_2+f_2(1+a-p_2 A)]}{C_2}.}
Conversely, delete a uniform summand from $Z$ and put $s=1-1/(k-1)$. Conditional Jensen gives\par
\eqblock{ \mathbb E X_2^2\ge\mathbb E(sX-1+s)_+^2
 \ge s^2\mathbb E X^2-2s(1-s)e.}
Write $\nu=\operatorname{Var} Z=V(d)$. For $h\ge\max\{(1-p)(a+A/M),p(\sigma-A/M)\}$, (A$-$) gives\par
\eqblock{ \left[u-\frac{\mu u+e}{Mh}\right]\nu
 \le \frac{Mh-\mu}{M-1}(\mu u+e)+\mu e+\mathbb E X^2 .}
Alternatively we can use $\mathbb E X^2\le e(e+f\mu)/C$ directly by (1).\par
\Needspace{4\baselineskip}\pdfbookmark[3]{2. Truncation for two distinguished entries}{h197}\headfour{2.\quad Truncation for two distinguished entries}
Assume (I), $\beta\ge b_0>0$ and $a>0$. We have $\delta\le\min(1-g,e/a)$ and\par
\eqblock{g\le\min\{1-b_0,1-(1+\lambda)b_0+\lambda e/a\}.}
When $J(a+b)\le1$, put $j=(1+\rho)J/(\rho+(a+b)J)$ and $D=1-(1-a)j$. As above $\rho F+g+g_a\ge jP+Dg$. If $D<0,\ ja>\lambda$, a contradiction follows from\par
\eqblock{ j\mu-1+D[1-(1+\lambda)b_0]>0,\qquad j(\mu+ab_0)-1-\lambda b_0+D(1-b_0)>0.}
Indeed, use $\delta\le e/a$ and the upper bound for $g$. The resulting lower bound for $jP+Dg-1-\lambda\delta$ is affine between $e=0$ and $e=ab_0$ and increasing thereafter.\par
If $e\ge e_{\min}$, we may instead use $\delta\le1-g$ and test\par
\eqblock{j(\mu+e_{\min})-1-\lambda+(D+\lambda)g>0}
at the endpoints of the range of $g$. Here $g\ge P-[V(d_0)+\mu^2]/4$ by $x_+\le\mathbf1_{\{x>0\}}+x^2/4$.\par
For arbitrary $J>0$, use $0\le g_a\le g$ in the truncation bound to obtain\par
\eqblock{ \rho F+g+g_a\ge JP+\min\{D_1,D_2\}g,\qquad D_1=1-(1-a)J,\quad D_2=2-(1+b)J.}
\Needspace{6\baselineskip}\pdfbookmark[2]{E.4B Counting by the two and three largest weights for (38,11)}{h200}\phantomsection\label{locE.4B}\headthree{E.4B\quad Counting by the two and three largest weights for $(38,11)$}
\Needspace{4.5\baselineskip}{\sffamily\bfseries\color{accent} Lemma.} Use the notation of \paperref{locD.4.1}{Section D.4.1} and take $k=11,n=38$. Normalize the largest entry of a strict counterexample to 1. Suppose\par
\eqblock{a\ge .21,\quad \beta\ge b_0=.325,\quad d\le7.84,\quad\sigma\le1.61,\qquad
d\le
\begin{cases}
6.10 & (a\le .67),\\
6.50 & (a\le .80),\\
6.95 & (a\le .90),
\end{cases}}
Each conditional bound holds under its own hypothesis. Then $a>.67$ and $c<.35$.\par
\Needspace{4\baselineskip}\pdfbookmark[3]{The two largest weights}{h201}\headfour{The two largest weights}
Suppose $.21\le a\le.67$ and take $d_0=6.10$. Use E.4A with $m=2,\ M=36,\ U=26$.\par
First suppose $.21\le a\le.34$. We show that $e\le t_0=.072$ implies $d<5.30$. Indeed, $e_0(.53)>t_0$ gives $\sigma\le R(.53)$. Put\par
\eqblock{ h=(1-p)(.53+A/M),\quad B_1=(Mh-\mu)/(M-1),\quad
 \nu_0=V(5.30),\quad u=1-g,\quad \nu=V(d).}
Since $(1-p)(.53+A/M)-p[R(.53)-A/M]=(.53+A/M)/11>0$, the radius $h$ is admissible. By E.4A,\par
\eqblock{ \left[u-\frac{\mu u+e}{Mh}\right]\nu-B_1(\mu u+e)-\mu e-\frac{e(e+f\mu)}C\le0.}
At $u=b_0,e=t_0,\nu=\nu_0$ the left side is strictly positive and $(1-\mu/(Mh))\nu_0-B_1\mu>0$. Thus under $u\ge b_0,e\le t_0$ we cannot have $\nu\ge\nu_0$.\par
Apply (I) in the following rows.\par
\par\noindent\makebox[\linewidth][c]{\small\renewcommand{\arraystretch}{1.23}\setlength{\tabcolsep}{5.5pt}\begin{adjustbox}{max width=.996\linewidth}\begin{tabular}{@{}lllll@{}}\toprule
Hypotheses & $d_0$ & $B$ & $J$ & $e_{\min}$\\\midrule
$e\le .072$ & $5.30$ & $.53$ & $2$ & \\
$e>.072,\ \sigma\le R(.55)$ & $6.10$ & $.55$ & $1.87$ & $.072$\\
$R(.55)<\sigma\le R(.66)$ & $6.10$ & $.66$ & $1.786$ & $e_0(.55)$\\
$\sigma>R(.66)$ & $6.10$ & $.95$ & $1.604$ & $e_0(.66)$\\
\bottomrule\end{tabular}\end{adjustbox}}\par
All rows satisfy $J(a+b)<1$. In the first row $D<0,\ ja>\lambda$ and both tests at $e=0,ab_0$ in E.4A hold. In the other rows $g\ge\mu+e_{\min}-(V(6.10)+\mu^2)/4>.25$ and the second test in E.4A holds at $g=.25,1-b_0$.\par
Now suppose $.34\le a\le.67$. We use the general truncation bound of E.4A.\par
If $\sigma\le R(.70)$, take $B=.70,\ J=[1.90+.30(a-.34)]/(1+b)$. For each of the choices $D=0,1-(1-a)J,2-(1+b)J$ we have\par
\eqblock{ Ja-\lambda+D\lambda>0,\qquad J\mu-1+D[1-(1+\lambda)b_0]>0.}
Thus for negative $D$ use the upper bound on $g$ and for nonnegative $D$ use $g\ge0$. Both contradict the counterexample inequality.\par
If $\sigma>R(.70)$, take $B=.95$, $J=1.624+.14(a-.34)$ and $e_{\min}=e_0(.70)$. Section~E.4A gives
\eqblock{\mu+e_{\min}-\frac{V(6.10)+\mu^2}{4}\le g\le1-b_0.}
The lower bound exceeds $.30$. Using $\delta\le1-g$, for each $D\in\{D_1,D_2\}$ we check
\eqblock{J(\mu+e_{\min})-1-\lambda+(D+\lambda)g>0
 \qquad\text{at }g=.30,\ 1-b_0=.675.}
Each expression is affine in $g$, so the endpoint tests exclude the whole interval. This proves $a>.67$. The checks are in \texttt{heads38.py}.\par
\Needspace{4\baselineskip}\pdfbookmark[3]{The third largest weight}{h202}\headfour{The third largest weight}
The first row of case S in Section E.3.2 gives $\sigma<1.61$, and we have $d\le7.84,\ a>.67$. By (IH), $Q(35,10)\ge10/35$, so Lemma 6.1 of the main text excludes $c\ge.35$.\par
\Needspace{6\baselineskip}\pdfbookmark[2]{E.5 The complement of two disjoint failed sets and the tail estimate}{h203}\phantomsection\label{locE.5}\headthree{E.5\quad The complement of two disjoint failed sets and the tail estimate}
We collect (T1)--(T3), (T5)--(T6) and (T8)--(T9) from Sections~C.5 and D.5. The numerical bounds (T4) and (T7) in \paperref{locD.5}{Section~D.5} are specific to its two ranges. Here we choose new constants in each application. The largest two entries are $1,a$. The tail comprises all remaining entries and has maximum $c_{\rm true}$.\par
Put $M=n-2,\ s=k-1,\ U=M-s,\ A=1+a,\ j=s/M,\ f=s/(M-1),\ C=j(1-f)$. Let a uniform sample of $s$ tail entries have sum $Z$, and a uniform sample of $k$ tail entries have sum $Y$. Write\par
\eqblock{\rho=U/k,\quad\lambda=s/(U+1),\quad h=A/(U-1),\quad
 W=1+Z,\quad \mu=1-jA,\quad e=\mathbb E W_-,\quad t=e/\mu,\quad P=\mathbb E W_+=\mu(1+t),}
\eqblock{g=g_1=\Pr(W>0),\quad g_a=\Pr(a+Z>0),\quad F=\Pr(Y>0),\quad
 R=\mathbb E(Z-h)_+,\qquad D=\sum_{\rm tail} w_i^2.}
Let $-\sigma$ be the smallest tail entry. Given its inclusion in the sample for $Z$, the mean of $W$ is $\mu-U(\sigma-A/M)/(M-1)$. Thus\par
\eqblock{\sigma\le B(t):=(\mu+\mu t/j)(M-1)/U+A/M . \qquad\text{(T1)}}
Counting by the two largest labels and truncating gives\par
\eqblock{\rho F+g+g_a<1+\lambda e/a,\qquad (1+h)g\ge P-R,\quad
 (a+h)g_a\ge P-R-(1-a)g .}
To see the first inequality, condition on failure in a sample containing both $1,a$. Starting with its $k-2$ tail entries, add a uniform unused tail entry to obtain a tail sample of size $s$. The conditional mean of $W$ is at most $-a$. Hence the failure probability given inclusion of both $1,a$ is at most $e/a$.\par
If $\mathbb E Y_+\le \alpha(U-1)(1+h)F/(2k)$, extending the sample for $Z$ by a uniform entry gives $\rho F\ge2R/[\alpha(1+h)]$. Provided $1\le\alpha$ and $\alpha(1+h)\le2(a+h)$, the bounds $0\le R\le P$, $g+g_a\ge 2(P-R)/(1+h)$ and $(a+h)\rho F\ge R$ imply\par
\eqblock{t<\frac{\alpha(1+h)-2\mu}{\mu[2-\alpha(1+h)\lambda/a]},\qquad
 g<\widehat G(t)=\frac{a+h-\mu}{2a+h-1}-
 \frac{\mu(1-\lambda(a+h)/a)}{2a+h-1}t. \qquad\text{(T2)}}
Our parameters satisfy $2a+h-1>0$ and $\alpha(1+h)\lambda/a\le2(a+h)\lambda/a<2$. We shall apply the following exchange test several times. Given $B_0,D_0$, put\par
\eqblock{K=(r-2v)B_0+vA,\quad L=K+B_0,\quad E=D_0+B_0A .}
If $\sigma\le K,\ c_{\rm true}\le B_0,\ D\le D_0$ and a positive number $\theta$ satisfies\par
\eqblock{\theta^2-\frac{K-A+vE/L}{v(M-1)}\theta-\frac{K E}{Lv(M-1)}>0 ,\qquad\text{(T3)}}
then $\mathbb E Y_+\le\theta F$. We also need the exchange bound of \paperref{locD.5.2}{Section D.5.2}.\par
Write $u=1-g,\ x=\mathbb E W_-^2/\mu^2,\ T=\mathbb E W_+^2$. The positive-part second moment bound (1) applied to $-W$ gives $x\le x_*=t(t+f)/C$. Centre the tail entries to obtain $w_i+A/M$ and apply the shifted exchange inequality (A) to $W$ with radius $\mu H$. It suffices that\par
\eqblock{H\mu\ge\max\{j(\sigma-A/M),(1-j)(c_{\rm true}+A/M)\}.}
By (T1) the first requirement follows from $H\ge H_*(t):=(j+t)(M-1)/U$. Temporarily put $b=1/(MH),\ H_1=(MH-1)/(M-1)$. Rearranging the exchange inequality gives\par
\eqblock{\frac{\operatorname{Var} W}{\mu^2}\le V_*(x):=
 \frac{H_1(u+t)+t+x}{u-b(u+t)},\qquad
 T\le T_*(x):=\mu^2[V_*(x)+1-x].\qquad\text{(T5)}}
Write $\mathcal T(g,H)=T_*(x_*)$. The corresponding bound on the tail sum of squares is\par
\eqblock{D\le\mu^2 V_*(x_*)\frac{M-1}{jU}+\frac{A^2}M .\qquad\text{(T6)}}
When the denominator is positive, $V_*(x),T_*(x)$ are nondecreasing in both $x,g$ on the ranges used here. If $\mathbb E Y_+\le\theta F$, combining $R\le U\theta F/(U-1)$ with the preceding count gives\par
\eqblock{\begin{aligned}
g&<\widehat G(t)-\frac{(a+h)\rho-\theta U/(U-1)}{2a+h-1}F,\\
t&<\frac{1+h-2\mu-[(1+h)\rho-2\theta U/(U-1)]F}{\mu[2-(1+h)\lambda/a]} .
\end{aligned}\qquad\text{(T8)}}
Now choose a uniform ordered pair of disjoint $s$-sets in the tail and adjoin $1,a$, respectively, to obtain two $k$-sets. If both fail, their common complement contains $n-2k$ tail entries and has positive total. Suppose a uniform sample of $k$ entries in every such complement succeeds with probability at least $\chi$. If $\lambda\mu t/a<E_0$, then\par
\eqblock{F\ge\chi\left[(1-g)(g-E_0+\rho F)-\frac{s}{4U}\right].\qquad\text{(T9)}}
Indeed, the norm of the disjointness operator bounds the joint failure probability below by $(1-g)(1-g_a)-s/(4U)$. The subsequent sample of $k$ entries is marginally uniform in the tail. See \paperref{locD.5.3}{Section D.5.3} for details.\par
\Needspace{7\baselineskip}{\sffamily\bfseries\color{accent} A common exclusion test for E and F.}
Write $y=\mathbb E Y_+$. In (T8) one may use separate lower bounds on $(1+h)\rho F-2Uy/(U-1)$ and $(a+h)\rho F-Uy/(U-1)$, since $R\le Uy/(U-1)$. Suppose this gives $t<\bar t$ and $g<\gamma(t)$. If $\bar t\le0$, then $t\ge0$ already gives a contradiction. Otherwise write $t=z\bar t$, $0\le z\le1$. Let $H_-,H_+>0$ satisfy the lower and upper entry requirements, respectively, for the radius in (T5). It suffices to check, for each $H\in\{H_-,H_+\}$ and $\gamma=\gamma(t)\in(0,1)$,\par
\eqblock{1-\gamma-\frac{1-\gamma+t}{MH}>0,\qquad P^2>\gamma\,\mathcal T(\gamma,H).}
Indeed, take $H=\max(H_-,H_+)$. The first test implies $MH>1$ and positivity of the denominator for all smaller values of $g$. Monotonicity in (T5) and Cauchy--Schwarz then give $P^2\le gT\le g\mathcal T(g,H)\le\gamma\mathcal T(\gamma,H)$, a contradiction.\par
\Needspace{5\baselineskip}\pdfbookmark[3]{E.5.1 A common tail lemma}{h204}\phantomsection\label{locE.5.1}\headfour{E.5.1\quad A common tail lemma}
Assume the normalization of E.1 with maximum $1$, and (IH). A strict counterexample with $c_{\rm true}\le.35$ and $d\le7.25$ is impossible in either of the following ranges.
\eqblock{\begin{array}{ll}
 k\ge25,\quad 10/3<n/k<24/7, & a\ge.69,\\
 (n,k)=(55,16), & a\ge.67.
\end{array}}
The second range uses the external seven-sum bound of Section~2.5. We give the \paperref{locE.5proof}{proof} immediately after two calculations in E.5.2 and E.5.3. It is independent of E.6 and F.1--F.4. The first range starts at $k=25$. In \paperref{locF.5.1}{Section~F.5.1} we apply it to case L, where $k\ge30$.\par
\Needspace{4\baselineskip}\pdfbookmark[3]{E.5.2 Clearing the denominators in the common test}{h205}\phantomsection\label{locE.5.2}\headfour{E.5.2\quad Clearing the denominators in the common test}
We give the polynomial form of the test for $P^2>\gamma\mathcal T(\gamma,H)$. For an upper bound $s_0$ on $\sigma$ take $H_-=j(s_0-A/M)/\mu$. With no such bound take $H_-=H_*(t)$. Use $H_+=.661$ in the common lemma. Write either radius as $H=p/q$ with $p,q>0$ and put\par
\eqblock{\begin{aligned}
 M'&=vM,\quad N'=M'-v,\quad U'=vU,\quad C'=U'-v,\quad B'=1-v,\\
 X&=t(tN'+B')M',\quad Y=B'C',\quad w=1-\gamma+t,\quad D'=(1-\gamma)M'p-vqw.
\end{aligned}}
For $H_+$ take $(p,q)=(.661,1)$. With $m=M'-AB'\ge r-1\ge4/3$, the choices for $H_-$ are\par
\eqblock{(p,q)=\begin{cases}
 (B'(s_0M'-vA),M'm), & \text{if }s_0\text{ is specified},\\
 ((B'+tM')N',M'U'), & \text{otherwise}.
 \end{cases}}
Then $x_*=X/Y$ and the denominator in (T5) at $g=\gamma$ is $D'/(M'p)$. For $\Delta=(P^2-\gamma\mathcal T(\gamma,H))/\mu^2$, substitution in (T5) gives\par
\eqblock{\begin{aligned}
 YD'qN'\Delta
 &=\big[(1+t)^2Y-\gamma(Y-X)\big]D'qN'\\
 &\quad-\gamma M'p\big[(M'p-vq)wY+qN'(tY+X)\big].
\end{aligned}}
All factors on the left multiplying $\Delta$ are positive when the radius and denominator tests hold. In particular $Y,q,N'>0$ by their definitions, and $D'>0$ is precisely the first test at $\gamma$. This identity also gives the scaled polynomial at $v=0$.\par
\Needspace{4\baselineskip}\pdfbookmark[3]{E.5.3 The conditional mean after removing the minimum}{h206}\phantomsection\label{locE.5.3}\headfour{E.5.3\quad The conditional mean after removing the minimum}
Suppose $F>0$, $R_s=A-\sigma>0$ and $2k\le M-1$. Fix one label of minimum weight. Let $Y_0,Y_1$ have the law of $Y$ conditional on avoiding and including this label, respectively. Set $q_0=1-k/M$ and\par
\eqblock{P_0=\Pr(Y_0>0),\quad p_0=k/(M-1),\quad f_0=k/(M-2),\quad C_0=p_0(1-f_0).}
Replacing the minimum in a sample giving $Y_1$ by a uniform unused label can only increase its sum. The result has the law of $Y_0$ by symmetry, so $P_0>0$. Define $\omega=\mathbb E(Y_0\mid Y_0>0)$ and assume $P_0\le F/q_0<C_0$. The $M-1$ entries available to $Y_0$ sum to $-R_s$. Applying (1) gives\par
\eqblock{C_0\mathbb E(Y_0)_+^2\le P_0\omega(P_0\omega+f_0p_0R_s).}
Subtracting $C_0P_0\omega^2$ and dividing by $C_0$ gives\par
\eqblock{\mathbb E[(Y_0-\omega)^2\mathbf1_{Y_0>0}]
\le P_0\omega(1-P_0/C_0)(\omega_*-\omega),\qquad
\omega_*=\frac{f_0p_0R_s}{C_0-P_0}.}
In the replacement above the unused entries have total $-A-Y_1$. Given the original sample, the mean of the new sum is $\alpha_0Y_1+\beta_0$, where\par
\eqblock{\alpha_0=1-1/(M-k),\qquad \beta_0=\sigma-A/(M-k).}
The preceding variance bound gives $\omega\le\omega_*$. If $\beta_0>\omega$, conditional Jensen applied to $(x-\omega)_+^2$, followed on $Y_1>0$ by $(u+v)^2\ge4uv$, yields\par
\eqblock{4\alpha_0(\beta_0-\omega)\mathbb E(Y_1)_+
 \le\mathbb E(Y_0-\omega)_+^2
 \le P_0\omega(\omega_*-\omega).}
Consequently, if $(1-q_0)\omega\le4q_0\alpha_0(\beta_0-\omega)$, then\par
\eqblock{\mathbb E Y_+=q_0P_0\omega+(1-q_0)\mathbb E(Y_1)_+
 \le q_0P_0\omega_*\le F\omega_* .}
Finally $P_0\le F/q_0<C_0$ gives\par
\eqblock{\frac{\omega_*}{R_s}
 \le\frac{f_0p_0}{C_0-F/q_0}
 =\left[r-4v-F\frac{(1+r-4v)(1+r-3v)(1+r-2v)}{r-2v}\right]^{-1}.}
We verify these conditions in Step~3 of the following proof.\par
\Needspace{6\baselineskip}\pdfbookmark[3]{Proof of the common tail lemma (E.5.1)}{proofE51}\phantomsection\label{locE.5proof}\headfour{Proof of the common tail lemma (E.5.1)}
Assume $c_{\rm true}\le.35$ and $d\le7.25$ in either range of \paperref{locE.5.1}{Section~E.5.1}. We use (T1)--(T3), (T5)--(T6) and (T8)--(T9) of E.5. For $k\ge25$ we have $10/3<n/k<24/7$ and $a\ge.69$. For $(55,16)$ we assume $a\ge.67$. The first range splits at $r=12/5$ in Step~2.\par
\Needspace{4\baselineskip}\pdfbookmark[4]{1. Four rounds of exchange to bound the tail sum of squares}{h249}\headfour{1. Four rounds of exchange to bound the tail sum of squares}
Set $r=(n-k)/k,\ v=1/k$. Define\par
\eqblock{\begin{aligned}
 t_1&=.334-.56(r-7/3)+.410v-.45(1-a),\\
 G_{01}&=.6001-.16(r-7/3)+.108v,\\
 t_0&=.319-.58(r-7/3)+.395v-.80(1-a),\\
 G_0&=.60001-.16(r-7/3)+.108v,\qquad
 G(t)=G_0-[.228+.56(1-a)]t .
\end{aligned}}
Apply (T3) successively with the parameters in the following table. In the first two rounds $\theta=\alpha(U-1)(1+h)/(2k)$. The last two specify $\theta$ directly.\par
\par\noindent\makebox[\linewidth][c]{\small\renewcommand{\arraystretch}{1.23}\setlength{\tabcolsep}{5.5pt}\begin{adjustbox}{max width=.996\linewidth}\begin{tabular}{@{}llll@{}}\toprule
Round & $B_0$ & $D_0$ & $\alpha$ or $\theta$\\\midrule
1 & $1+.135(1-a)$ & $7.25-1-a^2$ & $\alpha=1.134+.283(1-a)$\\
2 & $.721$ & $7.25-1-a^2$ & $\alpha=1.008+.230(1-a)$\\
3 & $.56$ & $3.95$ & $\theta=1.05$\\
4 & $.531$ & $3.62$ & $\theta=.955$\\
\bottomrule\end{tabular}\end{adjustbox}}\par
For the exceptional pair $(55,16)$ use $B_0=.51,\ D_0=3.58$ in round four.\par
Throughout the three parameter ranges we have $M\ge53,\ U-1\ge37,\ .27<j\le.30,\ .40\le\mu<.55,\ \lambda\le3/7,\ h<.055$. Thus $2a+h-1>0$ and $2(a+h)\lambda/a<2$, ensuring positivity of the relevant denominators in (T2) and (T8). In round one $K^2>D_0$. In round two $K>B(t)$ after we substitute the bound from the first application of (T2) for $t$. In both rounds $\alpha(1+h)\le2(a+h)$ and (T3) holds. Substituting into (T2) and comparing the constant terms and slopes separately gives\par
\eqblock{ t<t_1<.344,\qquad
 g<G_{01}-[.227+.44(1-a)]t\le G_{01}-.227t<.604,\qquad B(t_1)<1.45 .}
In (T5) take $H_b=.910-.02v$, which meets both requirements. Since $M\ge53$, the denominator is positive under $H>.30,\ g\le.604,\ t<.344$. Substituting $t=t_1 z,\ 0\le z\le1$ verifies $P^2>.44\mathcal T(.44,H_b)$, so Cauchy--Schwarz gives $g>.44$. Set $g=G_{01}-.227t,\ H=H_b$ on the right side of (T6). The resulting expression increases with $t$. Indeed, if $u=u_0+\gamma t,\ u_0>0$, then the derivatives of $(u+t)/[u-b(u+t)]$ and $t/[u-b(u+t)]$ have numerators $u_0$ and $(1-b)u_0$, respectively, both positive. Also $x_* /[u-b(u+t)]$ is the product of the second increasing ratio and $(t+f)/C$. Setting $t=t_1$ yields $D<3.95$.\par
In round three $K>B(t_1)$, giving $\mathbb E Y_+\le1.05 F$. Since $1.05\le(U-1)(1+h)/(2k)$, apply (T2) again with $\alpha=1$ to get $t<t_0<.328,\ g<G(t)$. By the same argument take $H_b=.889-.02v,\ g=.445,\ t=t_0 z$ to deduce $g>.445$. Then using $g=G_0-.228t,\ t=t_0$ shows that $D$ is less than the upper bound required in round four. In round four we have $K>B(t_0)$ and (T3) holds, so\par
\eqblock{ \mathbb E Y_+\le.955F,\qquad g<G(t)-1.29F .}
The second inequality follows from the first line of (T8).\par
\Needspace{4\baselineskip}\pdfbookmark[4]{2. Success probability in the complement}{h250}\headfour{2. Success probability in the complement}
Use the following parameters in (T9). In each row $G_0<G_*,\ \lambda\mu t/a<E_0$.\par
\par\noindent\makebox[\linewidth][c]{\small\renewcommand{\arraystretch}{1.23}\setlength{\tabcolsep}{5.5pt}\begin{adjustbox}{max width=.996\linewidth}\begin{tabular}{@{}lllll@{}}\toprule
Parameter range & $\chi$ & $E_0$ & $G_*$ & $F_*$\\\midrule
$k\ge25,\ 7/3+v/3\le r\le12/5$ & $(r-2)/(r-1)$ & $.057$ & $.60002+.055v$ & $.0388+.056v$\\
$k\ge25,\ 12/5\le r<17/7$ & $.79(r-2)/(r-1)$ & $.053$ & $.594$ & $.0338$\\
$(55,16)$ & $.79(r-2)/(r-1)$ & $.053$ & $.594$ & $.0338$\\
\bottomrule\end{tabular}\end{adjustbox}}\par
At $r=12/5$ choose either of the first two rows in its entirety. The actual induction range in row two satisfies $r<17/7$. For sign checks on rational functions we may use its closure. Write $h'=n-3k$. Center the $k+h'$ entries, reverse their signs and delete $h'$ entries. In the first two rows we have $0<h'<k$ and\par
\eqblock{ 3(k+h')-10h'=24k-7n>0.}
In the first two rows (IH) gives $Q(k+h',h')\ge h'/(k+h')=(r-2)/(r-1)$. We use this bound directly in the first row and multiply it by $.79$ in the second. In the third row $(k+h',h')=(23,7)$. Here we invoke the external result $Q(23,7)=7/23$ of Hartke--Stolee \cite[Table~3]{HS}, cited in Section~2.5, and use $.79$ times this value.\par
In each row $\chi\le2/7$, $\rho<2.44$ and $F_*\le .0388+.056/25<.042$. If $F\le F_*$, the right side of (T9) minus $F$ is concave in $g$, so we need only check the endpoints $.445,\ G_*-1.29F$. The difference decreases with $F$ at both endpoints. At the upper endpoint its derivative is at most\par
\eqblock{ (2/7)\big[1.29(.604+2.44\cdot.042)+.555(2.44-1.29)\big]-1<0 .}
At the lower endpoint the derivative is $\chi(1-.445)\rho-1<0$. Both endpoint values are positive at $F=F_*$, so $F>F_*$.\par
\Needspace{4\baselineskip}\pdfbookmark[4]{3. Keeping the dependence on F in (T8)}{h251}\headfour{3. Keeping the dependence on $F$ in (T8)}
When $F<.055,\ \sigma>.93$, write $R_s=A-\sigma$. Since $B(t_1)<1.45$, we have $0<R_s<1.07$. Use the variables and the conditional Jensen estimate after exchanging out the minimum in \paperref{locE.5.3}{Section~E.5.3}, and set\par
\eqblock{ \Omega(F)=\left[r-4v-F\frac{(1+r-4v)(1+r-3v)(1+r-2v)}{r-2v}\right]^{-1}.}
We have $q_0>.69,\ p_0>.29,\ f_0<.32$, so $P_0\le F/q_0<C_0$. Since $M-k\ge37$, we have $\alpha_0>.972,\ \beta_0>.875$. Direct sign checks in all variables give $\Omega(F_*)<.636,\ \Omega(.055)<.731$, with positive denominators. Thus $\omega\le\omega_*\le R_s\Omega(F)<.783$, whence\par
\eqblock{ \frac{(1-q_0)\omega}{4\alpha_0(\beta_0-\omega)}
 <\frac{.31\cdot.783}{4\cdot.972(.875-.783)}<.69 .}
The conditional Jensen argument of Section~E.5.3 therefore gives $\mathbb E Y_+\le R_s\Omega(F)F$.\par
We can now write the term subtracted in (T8) that depends on $F$ as\par
\eqblock{ L(F)=F\left[b_0\rho-i R_s\Omega(F)\frac U{U-1}\right],
 \qquad (b_0,i)\in\{(1+h,2),(a+h,1)\}.}
Write $\Omega(F)=(b-d_1F)^{-1}$ with $b,d_1>0$. Then $(F\Omega(F))^{\prime\prime}=2bd_1/(b-d_1F)^3>0$. Thus $L$ is concave on $[F_*,.055]$, so it suffices to compare the endpoints. At $F_*$ replace $\Omega$ by $.636$, and at $.055$ replace $\Omega$ by $.731$. Both substitutions give lower bounds. The second bound minus the first decreases with $R_s$ and remains strictly positive at $R_s=1.07$. Thus throughout the interval we may use\par
\eqblock{ L(F)\ge F_*\left[b_0\rho-i R_s\cdot.636\,\frac U{U-1}\right].}
\Needspace{4\baselineskip}\pdfbookmark[4]{4. Five cases}{h252}\headfour{4. Five cases}
Each row below uses $u[b_0\rho-i\theta U/(U-1)]$ as a lower bound on the corresponding term subtracted in (T8). The first two rows follow from the fourth exchange and positivity of the square bracket. The last three follow from the preceding step and $R_s\le2-\sigma$. In these three rows $\theta$ is used only in the stated lower bound.\par
\par\noindent\makebox[\linewidth][c]{\small\renewcommand{\arraystretch}{1.23}\setlength{\tabcolsep}{5.5pt}\begin{adjustbox}{max width=.996\linewidth}\begin{tabular}{@{}llll@{}}\toprule
Range & $u$ & $\theta$ & Upper bound $s_0$ on $\sigma$\\\midrule
$\sigma\le.93$ & $F_*$ & $.955$ & $.93$\\
$F\ge.055$ & $.055$ & $.955$ & None\\
$F<.055,\ .93<\sigma\le1.015$ & $F_*$ & $.681$ & $1.015$\\
$F<.055,\ 1.015<\sigma\le1.038$ & $F_*$ & $.627$ & $1.038$\\
$F<.055,\ 1.038<\sigma$ & $F_*$ & $.612$ & None\\
\bottomrule\end{tabular}\end{adjustbox}}\par
Applying (T8) in each row gives $t<\bar t,\ g<\bar g(t)$, where\par
\eqblock{\begin{aligned}
 \bar t&=\frac{35}{22}\big[.2-(7/3-2\theta)u\big]+.0001-.49(r-7/3)-.60(1-a)+.43v,\\
 \bar g(t)&=G(t)-(r-\theta-.82v)u .
\end{aligned}}
Take $H_+=.661$, which satisfies $\mu H_+>(1-j)(.35+A/M)$. When $s_0$ is given set $H_-=j(s_0-A/M)/\mu$, and otherwise set $H_-=H_*(t)$. Here $j(s_0-A/M)/\mu>.27(.93-2/53)/.55>.30$ and $H_*(t)>.27(1-1/53)/.73>.30$. If $\bar t\le0$, we already have a contradiction. Otherwise $\bar t<.328$ since $\theta\le.955,\ u\ge.0338,\ v\le1/16$. We have $0<g<\bar g(t)<.604$, so the denominator in (T5) is positive. Set $t=\bar t z$ and partition the unit interval for $z$ at $0,.45,.65,.8,1$. For both $H=H_-,H_+$ we verify\par
\eqblock{ P^2>\bar g(t)\mathcal T(\bar g(t),H).}
The common exclusion test in \paperref{locE.5}{Section~E.5} rules out each row. Only the bounds on the two deductions in (T8) are needed in the last three rows.\par
In the order of the table in Step 2, the scripts are \texttt{tail25A.py}, \texttt{tail25B.py} and \texttt{tail16.py}. Their $M,U$ are $vM,vU$ in our notation. The first checks $r=R_0+v/3$ on $7/3\le R_0\le12/5$, the second $r=R_0$ on $12/5\le R_0\le17/7$, both with $0\le v\le1/25$. The third fixes $(r,v)=(39/16,1/16)$. Each checks five pairs of upper bounds in (T8) and the final margin on two radii and four $z$ intervals per row, as in \paperref{locE.5.2}{Section~E.5.2}. The first domain extends past $12/5$ for the sign tests alone. This proves the lemma. $\square$\par
\Needspace{4\baselineskip}\pdfbookmark[3]{E.5.4 Four exchanges for the single pair}{h207}\phantomsection\label{locE.5.4}\headfour{E.5.4\quad Four exchanges for the single pair}
In S we have $M=36,\ U=26,\ s=10,\ a\ge.67,\ c_{\rm true}\le.35,\ d\le7.84$. We use (T3) four times with the following parameters.\par
\par\noindent\makebox[\linewidth][c]{\small\renewcommand{\arraystretch}{1.23}\setlength{\tabcolsep}{5.5pt}\begin{adjustbox}{max width=.996\linewidth}\begin{tabular}{@{}llll@{}}\toprule
Step & $B_0$ & $D_0$ & $\theta_i$\\\midrule
1 & $.985+.22(1-a)$ & $7.84-1-a^2$ & $1.424+.36(1-a)$\\
2 & $.77$ & $7.84-1-a^2$ & $1.322+.30(1-a)$\\
3 & $.60$ & $5.32$ & $(U-1)(1+h)/(2k)$\\
4 & $.48$ & $3.50$ & $1.06$\\
\bottomrule\end{tabular}\end{adjustbox}}\par
In the first three steps put $y_i=2k\theta_i/(U-1)$. Then $1+h\le y_i\le2(a+h)$. Whenever the hypotheses of (T3) hold at that step, (T2) gives\par
\eqblock{t<T_i=\frac{y_i-2\mu}{\mu(2-y_i\lambda/a)},\qquad g<\widehat G(t).}
In the first step $K^2>D_0$. In the second $K>B(T_1)$ and $T_2<t_2=.397-.39(1-a)$. For (T5) consider the two radii\par
\eqblock{H=H_*(t),\qquad H=(1-j)(.35+A/M)/\mu .}
The larger of the two satisfies both radius conditions. Each exceeds $.37$, and $\widehat G(0)<.589$ and $t<.397$ ensure positivity of the denominator in (T5). On $t=t_2 z,\ 0\le z\le1$ replace $g$ in (T6) by $\widehat G(t)$. This upper bound on $g$ gives $D<5.32$ for either radius. In the third step $K>B(t_2)$ and $T_3<t_3=.269-.73(1-a)$. Repeating the test of (T6) with $t=t_3 z$ gives $D<3.50$. On the same interval, substituting $g=.427$ yields $P^2>g\mathcal T(g,H)$, so the actual $g>.427$. In the fourth step $K>B(t_3)$, giving $\mathbb E Y_+\le1.06 F$. The strict inequality (T3) holds at all four steps.\par
The complement of the two failed sets has 16 entries. The count of five-sums in Section 2.5 gives $\chi=1287/4368$. Here $\lambda\mu t/a<.045$. If $F\le.049$, subtract $F$ from the right side of (T9). The result decreases with $F$ and is concave in $g$. At $F=.049$ it is strictly positive at both $g=.427,.589$. Thus $F>.049$. By (T8),\par
\eqblock{g<g_*(t)=\widehat G(t)-\frac{(a+h)\rho-1.06\,U/(U-1)}{2a+h-1}\cdot .049.}
On $t=t_3 z,\ 0\le z\le1$ both choices of $H$ give $P^2>g_*(t)\mathcal T(g_*(t),H)$. This contradicts (T5) and Cauchy--Schwarz. The script is \texttt{point/tail.py}. This excludes S.\par
\Needspace{6\baselineskip}\pdfbookmark[2]{E.6 Conclusion for (38,11)}{h208}\phantomsection\label{locE.6}\headthree{E.6\quad Conclusion for $(38,11)$}
Sections E.3, E.4B and E.5.4 exclude S. Together with \paperref{appD}{Appendix~D} this leaves only $(31,9)$ and $(55,16)$ when $7n\ge24k$.\par
\Needspace{6\baselineskip}\pdfbookmark[2]{E.7 A tail estimate for (31,9) when d <= 8.40}{h209}\phantomsection\label{locE.7}\headthree{E.7\quad A tail estimate for $(31,9)$ when $d\le8.40$}
{\sffamily\bfseries\color{accent} Conditional lemma.} A strict counterexample at $(31,9)$ with maximum $1$ cannot satisfy $a\ge.67,\ c_{\rm true}\le.35$ and $d\le8.40$ simultaneously.
In the notation of Section E.5 we have $M=29,\ U=21,\ s=8,\ \chi=210/715$. The last constant follows from the bound $g(13,4)\ge210$ in Section 2.5. Center the complement of the two failed sets, reverse signs and choose four entries for deletion. Put $u=1-a$ and make the first choice in (T3) as follows.\par
\eqblock{ D_0=8.4-1-a^2,\quad B_0=1.04+.22u,\quad \theta_1=1.526+.34u.}
Then $K^2>D_0$ and the exchange test holds. Write\par
\eqblock{ y_1=\frac{2k\theta_1}{U-1},\quad
 T(y)=\frac{y-2\mu}{\mu(2-y\lambda/a)},\quad
 t_1=.716-.21u,\quad t_m=.45-.20u,\quad t_3=.285-.63u.}
Since $1+h\le y_1\le2(a+h)$, (T2) gives $t<T(y_1)<t_1,\ g<\widehat G(t)$. We also have $T(1+h)<t_3<t_m<t_1$.\par
{\sffamily\bfseries\color{accent} Inverting the exchange parameter.} Suppose $t\ge t_3$ and define\par
\eqblock{ y(t)=\frac{2\mu(1+t)}{1+\lambda\mu t/a},\qquad
 \theta(t)=\frac{U-1}{2k}y(t),\qquad B_0(t)=\frac{B(t)-vA}{r-2v}.}
On $[1+h,y_1]$ the derivative of $T$ is $2(1-\lambda\mu/a)/[\mu(2-y\lambda/a)^2]>0$, so $T$ increases strictly and has inverse $y(t)$. Hence $1+h<y(t)<y_1$. The choice of $B_0(t)$ gives $K=B(t)$, as required by (T1). To verify $B_0(t)>.35$ and (T3) we use\par
\eqblock{D_0=\begin{cases}8.4-1-a^2,&t_m\le t\le t_1,\\
\text{right side of (T6) at }g=\widehat G(t),&t_3\le t\le t_m.\end{cases}}
Use both radii of E.5.4 in the second case. Since $H>.36$, $t\le.716$ and $g\le\widehat G(0)<.593$, the denominator in (T5) is positive.
After parametrizing $t$ linearly on each interval, all the required inequalities are strict. Thus $\mathbb E Y_+\le\theta(t)F$, and (T2) gives $t<T(y(t))=t$, a contradiction. Hence $t<t_3$.\par
{\sffamily\bfseries\color{accent} Excluding the tail.} On $0\le t\le t_3$ both choices of $H$ in (T6), with $\widehat G(t)$ substituted for $g$, give $D<3.82$. Taking $g=.458$ in (T5) gives $P^2>g\mathcal T(g,H)$ for each choice, so $g>.458$. Substituting $B_0=.48,\ D_0=3.82,\ \theta=1.028$ in (T3) gives $K>B(t_3)$ and the exchange test holds. Moreover $\lambda\mu t/a<.047$. If $F\le.0515$, subtract $F$ from the right side of (T9). The result decreases with $F$ and is concave in $g$. It is strictly positive at $F=.0515,\ g=.458,.593$. Hence $F>.0515$. Substitution into (T8) yields\par
\eqblock{g<g_*(t)=\widehat G(t)-\frac{(a+h)\rho-1.028\,U/(U-1)}{2a+h-1}\cdot .0515.}
On the same $t$ interval both choices of $H$ give $P^2>g_*(t)\mathcal T(g_*(t),H)$, contradicting Cauchy--Schwarz. The rational checks for this section are in \texttt{p31/tail31.py}.\par
\clearpage\def\where{Appendix F\quad The low ratio range, $(31,9)$ and $(55,16)$}\phantomsection\label{appF}
\Needspace{6\baselineskip}\pdfbookmark[1]{Appendix F. The low ratio range and two exceptional pairs}{h210}\headtwo{Appendix F\quad The low ratio range and two exceptional pairs}
\Needspace{6\baselineskip}\pdfbookmark[2]{F.1  Parameter ranges and outline of the proof}{h211}\phantomsection\label{locF.1}\headthree{F.1\quad Parameter ranges and outline of the proof}
We finish L and treat the two pairs left by E.6. With $r=(n-k)/k,\ v=1/k$, Section F.2 gives $Q(n-k,k)\ge\tau/r$, and F.3--4 give the indicated bounds in a strict counterexample. Section F.5 excludes all three cases.\par
\par\noindent\makebox[\linewidth][c]{\small\renewcommand{\arraystretch}{1.23}\setlength{\tabcolsep}{5.5pt}\begin{adjustbox}{max width=.996\linewidth}\begin{tabular}{@{}llllll@{}}\toprule
Case & Hypotheses & $\tau$ & $a>$ & $c<$ & $d<$\\\midrule
L & $k\ge30,\ 10/3<n/k<24/7$ & $.69-.12v$ & $.69$ & $.35$ & $7.25$\\
A & $(31,9)$ & $.695$ & $.67$ & $.35$ & $8.95$\\
B & $(55,16)$ & $.69$ & $.69$ & $.35$ & $7.20$\\
\bottomrule\end{tabular}\end{adjustbox}}\par
Case A also gives $B<1.76$ and, if $a\le.90$, $d<7.70$. In L write $u=r-7/3-v/3$. Its sign tests through F.4 are in \texttt{unified/Low\_ratio}. We use the conventions of E.1.3, in particular (1) only for sample sizes between two and half the population.\par
\Needspace{6\baselineskip}\pdfbookmark[2]{F.2  Complements of failed samples in the star}{h212}\phantomsection\label{locF.2}\headthree{F.2\quad Complements of failed samples in the star}
The population in this section has size $N=n-k$. Thus the local parameter $r=(N-k)/k$ is one less than the value of $r$ for the original population.\par
\Needspace{4\baselineskip}\pdfbookmark[3]{F.2.1  The complement bound in case L}{h213}\phantomsection\label{locF.2.1}\headfour{F.2.1\quad The complement bound in case L}
Apply \paperref{locE.2A}{Section~E.2A} with $N=n-k$. Since $7/3<N/k<17/7$ and $k\ge30$, the complement bound follows.\par
\Needspace{4\baselineskip}\pdfbookmark[3]{F.2.2  The complement bound for (22,9)}{h217}\phantomsection\label{locF.2.2}\headfour{F.2.2\quad The complement bound $Q(22,9)\ge .695\cdot 9/22$}
Use the notation of Sections~2A and 2B of \paperref{appE}{Appendix~E}. Set $N=22,\ k=9,\ r=13/9,\ v=1/9,\ \tau=.695$. By $g(13,4)\ge210$ from the integer certificate in Section~2.5, centering the complement of a strictly negative sample, reversing signs and deleting four entries gives a success probability of at least $210/715$ for the retained sample. We may therefore take\par
\eqblock{c=(13/9)(210/715)=14/33,\qquad \beta_0=(1-\tau)/(1-c),\qquad g_0=c\beta_0/r .}
\Needspace{4\baselineskip}\pdfbookmark[3]{Keeping both squared remainders in a single exchange}{h218}\headfour{Keeping both squared remainders in a single exchange}
First scale so that $\mathbb E F_+=pQ_0$. Denote the largest entry by $a$ and the two smallest by $-B,-B_2$. We claim that $ra>.68\max(B,.50)$. Suppose otherwise. If $B\le.50$, applying (A) with radius $.50p$ gives a contradiction as in Step~2 of \paperref{locE.2A}{Section~E.2A}.\par
Suppose $.50\le B\le.66$. As in \paperref{locE.2B}{Section~E.2B}, let $X',Y'$ be the sums of uniform samples containing and avoiding the smallest entry, respectively, and put $P=\Pr(Y'>0),\ \pi=\Pr(X'>0),\ t=\mathbb E(X')_+/Q_0$. Then\par
\eqblock{ \pi+rP<\tau,\quad t\ge s-BP,\quad
 \pi\le\tau-r(s-t)/B,\quad t_0=.435-.525B<t\le1-B .}
The lower bound follows from the concavity of $s-B(\tau-Ct/(t+jB))/r-t$ and its strict positivity at $0,t_0$. Set $x_0=Q_0/\tau,\ H=\mu+qv\ell/B,\ \eta=1-j,\ y=.674+.109(B-.66)$. Then $y^2<1-H/\eta$. The weighted Cauchy--Schwarz argument in the same section gives\par
\eqblock{\begin{aligned}
 R(t)&=(1-2j)B^2+(1-B-t)(1-B-t+LB)/(1-L),\\
 x_0[t+y(1-t)]^2&\le
 \mathcal M=\frac{\mathbb E(X')_+^2+r y^2\mathbb E(Y')_+^2}{Q_0}
 \le\ell B+HR(t)/\eta .
\end{aligned}}
At $t_0+.04$ the left side already exceeds the right side, ruling out $t\ge t_0+.04$ by monotonicity. It remains to consider $t\in[t_0,t_0+.04]$.\par
In the sample giving $X'$, replace the smallest entry by a uniformly chosen unselected entry to obtain $Y'$. Whenever $X'>0$, we have $Y'>0$. Conditional on the original sample, the new sum has mean $(1-v/r)X'+B$. Set $z=.63,\ \xi=.13,\ \psi=.31$ and expand\par
\eqblock{Q_0\mathcal M=2zQ_0[t+y(1-t)]-z^2(\pi+rP)+
 \mathbb E[(X'-z)^2\mathbf1_{X'>0}]
 +r\mathbb E[(yY'-z)^2\mathbf1_{Y'>0}].}
For each squared remainder retain only the contribution from $X'>0$. On this event use $w^2\ge 2\xi w-\xi^2$ and $w^2\ge2\psi w-\psi^2$, respectively. Set $K=-2\xi z-\xi^2+r[2\psi(yB-z)-\psi^2]<0$. The upper bound on $\pi$ gives\par
\eqblock{ \mathcal M\ge2z[t+y(1-t)]-z^2/x_0+
 2t[\xi+r\psi y(1-v/r)]+\frac{K}{Q_0}[\tau-r(s-t)/B].}
Subtracting $\ell B+HR(t)/\eta$ from this affine lower bound gives a concave function of $t$ that is strictly positive at both $t_0,t_0+.04$, a contradiction.\par
\Needspace{4\baselineskip}\pdfbookmark[3]{The labels of the two minima and the second moment outside the star}{h219}\headfour{The labels of the two minima and the second moment outside the star}
Only $B\in[.66,1]$ remains. We apply Step~2 of \paperref{locE.2A}{Section~E.2A}. In the first three rows we take the lower endpoint of the $B$ interval as $B_0$ and prove $B\ge B_0\Rightarrow B_2<TB$. The last two rows use the conclusion of the third.\par
\par\noindent\makebox[\linewidth][c]{\small\renewcommand{\arraystretch}{1.23}\setlength{\tabcolsep}{5.5pt}\begin{adjustbox}{max width=.996\linewidth}\begin{tabular}{@{}llll@{}}\toprule
$B$ & $T$ & $t_0$ & $\gamma$\\\midrule
$[.66,.69]$ & $.68$ & $.495-.615B$ & $2.3$\\
$[.69,.73]$ & $.60$ & $.522-.654B$ & $2.5$\\
$[.73,.79]$ & $.52$ & $.578-.731B$ & $2.5$\\
$[.79,.815]$ & $.52$ & $0$ & $2.5$\\
$[.815,1]$ & $.52$ & $0$ & $2.5$\\
\bottomrule\end{tabular}\end{adjustbox}}\par
Suppose to the contrary that $B_2\ge TB$. Write $b=B/B_2$ and replace the parameter $H$ in Step~2 of \paperref{locE.2A}{Section~E.2A} by $1+\gamma(b-1)>3.42(b-1)$. Use the notation $\sigma=j(b+1)-1,\ z=\mathbb E Z_-,\ R(z)$ and $z_0$ from that step. We check that $R(z)-z(z+f\sigma)/C_s$ is strictly positive at $-\sigma,\ C_s-f\sigma$ and that $R(z)-z$ is strictly positive at $C_s-f\sigma,\ z_0$. The two differences agree at the breakpoint $C_s-f\sigma$ and are concave on their respective intervals. Thus $B_2<TB$.\par
Return to $X',Y'$. In the first three rows verify $t\ge t_0$ as before. Write\par
\eqblock{\begin{aligned}
 E&=Q_0t,\quad h=\ell-E/r,\quad x'=\mathbb E(Y')_+^2/\ell,\quad
 S'=E(E+jQ_0B)/(CQ_0),\\
 P_*&=(\tau-Ct/(t+jB))/r,\quad (s-t)/B\le P\le P_*.
\end{aligned}}
Apply (A) to $Y'$ with $u=\ell B(T+v\ell)>(1-\ell)(.68B/r-v\ell B)$ and $\theta=\ell B$. As in Step~3 of \paperref{locE.2A}{Section~E.2A}, we have $D\le x+Y_*\le x'+S'+Y_*$, so\par
\eqblock{\begin{aligned}
 \nu&=G[x'+S'+Y_*-(1+r)\ell B^2],\qquad
 \Gamma=uL/\ell+v\ell\nu/u,\\
 \ell x'&\le(\nu-\theta\Gamma+vL\theta^2)P+
 [\Gamma+(1-vL)\theta]h .
\end{aligned}}
The coefficient of the variance on the right is $P+(v\ell/u)(h-\theta P)\ge0$. In the left side minus the right side, the coefficient of $x'$ is at least $\ell-G(\tau/r+v\ell^2/u)>0$.\par
For the first four rows we again use the exchange from $X'$ to $Y'$. Set $z=.87,\ d=.68,\ K=d^2-2d(B-z)>0$. On $Y'>0$ write $Y'^2=2zY'-z^2+(Y'-z)^2$. Retain only the contribution to the squared remainder from $X'>0$ and bound the square below by $2d(Y'-z)-d^2$. Since $\pi\le\tau-rP$, we obtain\par
\eqblock{\ell x'\ge 2zh-z^2P+2d(1-v/r)E-K(\tau-rP).}
Substitute this lower bound into the exchange inequality above. The left side minus the right side is concave in $P$ because $rK-z^2>0$ and $1-v\ell\theta/u>0$. At each endpoint $P=(s-t)/B,\ P_*$ we substitute $t=t_0+(1-B-t_0)w$ and check in each row that the difference is strictly positive for $0\le w\le1$.\par
For the last row split the interval at $.20(1-B)$. Use $D\le x'+S'+Y_*$ on the first subinterval and $D\le(x'+R(t))/\eta$ on the second to bound the variance. Since $\ell-(G/\eta)(\tau/r+v\ell^2/u)>0$, we can substitute $x'\ge x_0-S'$ in both subintervals. The resulting difference of the left and right sides is affine in $P$. It is strictly positive at $P=0$ and $P=P_*$ for $0\le w\le1$, where we use $t=.20w(1-B)$ on the first subinterval and $t=(.20+.80w)(1-B)$ on the second. This proves $ra>.68\max(B,.50)$.\par
\Needspace{4\baselineskip}\pdfbookmark[3]{An exchange inequality with unequal endpoint bounds}{h220}\headfour{An exchange inequality with unequal endpoint bounds}
Suppose $M$ numbers sum to zero and satisfy $-\alpha\le z_i\le\gamma$, where $\alpha,\gamma>0$ and $\alpha k\ge\gamma(M-k)$. Write $D_c=\sum_i z_i^2$, let $T$ be the sum of a uniform sample of $k$ entries, and put $Z=T+\theta$, $P=\Pr(Z>0)$ and $h=\mathbb E Z_+$. Then\par
\eqblock{\begin{aligned}
\left[(\alpha+\gamma)(M-1)+\frac{\alpha k-\gamma(M-k)}{k}\right]
 \mathbb E[T^2\mathbf1_{Z>0}]
 \le \alpha kD_cP+[D_c+\alpha\gamma M-M\theta(\alpha+\gamma)](h-\theta P).
\end{aligned}}
Indeed, as in the proof of (A), for $i\in S,\ j\notin S$ weight the exchange by $(z_i+\alpha)(\gamma-z_j)$. Pairing reverse exchanges gives $M(\alpha+\gamma)\mathbb E[T Z_+]$ on the left. The right side is the expected value of $\mathbf1_{Z>0}$ times the expression\par
\eqblock{(\alpha k+T)D_c+[\gamma(M-k)-\alpha k]\sum_{i\in S}z_i^2
 +\alpha\gamma M T+(\alpha+\gamma)T^2.}
Substituting $\sum_{i\in S}z_i^2\ge T^2/k$ and rearranging gives the result.\par
\Needspace{4\baselineskip}\pdfbookmark[3]{Joint exchange inside and outside the star}{h221}\headfour{Joint exchange inside and outside the star}
Rescale the largest entry to $1$. Let $b$ be the second largest entry and $-B$ the smallest, so that $B<r/.68$. Use $m,g,e,\beta$ as in \paperref{locE.2B}{Section~E.2B} and put $\beta_g=1-\tau+rg,\ E(g)=[(m-r)g+\ell+\tau-1]/(1-v/r)$ and $H_0=\ell[r/(.68\cdot.50)-1]$. The inequalities $0\le e\le E(g)$ and $mg<H_0$ give $.65<m<9$. Write\par
\eqblock{\begin{aligned}
N(g)&=1+E(g)/(srL)-v\ell,&
D(a,c)&=v/(1-v)+(1-s)E(c)/[s(\beta_a-s)]-v\ell,\\
M_0&=r/.68-v\ell,& P_0&=1+v\ell.
\end{aligned}}
In each row below, $g_*,g^*$ are the lower and upper endpoints of the range of $g$. The parameters $\alpha,\gamma$ bound the negative and positive extremes of the $21$ entries remaining after removing the largest entry and centering the rest. Thus $\alpha\ge B-v\ell,\ \gamma\ge b+v\ell$. In the first row write $A_0=D(g_0,g_0),\ h_0=s A_0+.004$.\par
\par\noindent\makebox[\linewidth][c]{\small\renewcommand{\arraystretch}{1.23}\setlength{\tabcolsep}{5.5pt}\begin{adjustbox}{max width=.996\linewidth}\begin{tabular}{@{}lllll@{}}\toprule
$m$ & $g$ & $\alpha$ & $\gamma$ & $h_x$\\\midrule
$[.65,1.39]$ & $[g_0,\mu]$ & $A_0$ & $h_0/(1-s)$ & $h_0$\\
$[1.39,r]$ & $[g_0,\mu]$ & $N(g_0)$ & $.96$ & $(1-s)\gamma$\\
$[r,1.493]$ & $[g_0,.18]$ & $N(.18)$ & $.96+1.78(m-r)$ & $(1-s)\gamma$\\
$[1.493,1.70]$ & $[g_0,.18]$ & $N(.18)$ & $P_0$ & $(1-s)\gamma$\\
$[r,1.58]$ & $[.18,\mu]$ & $N(\mu)$ & $P_0$ & $.65$\\
$[1.58,1.70]$ & $[.18,\mu]$ & $N(\mu)$ & $P_0$ & $.69$\\
$[1.70,2.06]$ & $[g_0,.23]$ & $N(.23)$ & $P_0$ & $s\alpha$\\
$[1.70,1.90]$ & $[.23,\mu]$ & $D(.23,\mu)$ & $P_0$ & $.70$\\
$[1.90,2.06]$ & $[.23,.26]$ & $D(.23,.26)$ & $P_0$ & $s\alpha$\\
$[1.90,2.06]$ & $[.26,\mu]$ & $D(.26,\mu)$ & $P_0$ & $.70$\\
$[2.06,2.31]$ & $[g_0,\mu]$ & $M_0$ & $P_0$ & $s\alpha$\\
$[2.31,4.90]$ & $[g_0,\mu]$ & $M_0$ & $P_0$ & $s\alpha$\\
$[4.90,9]$ & $[g_0,H_0/m]$ & $M_0$ & $P_0$ & $s\alpha$\\
\bottomrule\end{tabular}\end{adjustbox}}\par
Use $E(g_0)$ in the first two rows and $E(g^*)$ in all others as upper bounds for $e$. The negative endpoint bounds $N$, $D$ and $M_0$ come respectively from the conditional mean given inclusion of both extreme entries, the exchange inequality (D) for inserting the minimum and the first normalization. In the first three rows the bound $\gamma$ follows from the estimate for the second largest entry in \paperref{appD}{Appendix~D}. In the other rows simply use $b\le1$.\par
All rows except the first and the last two satisfy $9\alpha>12\gamma$. Apply the preceding exchange inequality to the sum $Y$ outside the star with $M=21,\ k=9,\ \theta=-\ell$. Since $\mathbb E(T^2\mid Y>0)\ge(m+\ell)^2$, we obtain\par
\eqblock{D_c\ge d_Y=
 \frac{[20(\alpha+\gamma)+(9\alpha-12\gamma)/9](m+\ell)^2
 -21[\alpha\gamma+\ell(\alpha+\gamma)](m+\ell)}
 {9\alpha+m+\ell}.}
In the first and last two rows use (A) instead. Since $h_y=\ell\alpha>(1-\ell)\gamma$, we may take\par
\eqblock{d_Y=\frac{m^2+\ell m-(m+\ell)(h_yL/\ell+vL\ell)}{G[1+(m+\ell)v\ell/h_y]}.}
In every row $h_x\ge\max\{s\alpha,(1-s)\gamma\}$. Apply the XY test of E.2A with $h_X=h_x$, using $K,A_g>0$ and $\nu_X=jQ_0 D_c\ge jQ_0d_Y$. A necessary condition is\par
\eqblock{ jQ_0d_Y A_g-K(Q_0\beta_g+E(g))-Q_0E(g)-E(g)(E(g)+jQ_0)/C\le0.}
In every row the left side is concave in $g$ and strictly positive at both endpoints $g_*,g^*$, a contradiction. The script \texttt{aux22.py} verifies the signs used above.\par
\Needspace{4\baselineskip}\pdfbookmark[3]{F.2.3  The complement bound for (39,16)}{h222}\phantomsection\label{locF.2.3}\headfour{F.2.3\quad The complement bound $Q(39,16)\ge .69\cdot 16/39$}
Set $N=39,\ k=16,\ r=23/16,\ v=1/16,\ \tau=.69$. Since $3\cdot23-10\cdot7=-1$, here we use $Q(23,7)=7/23$ of Hartke--Stolee \cite[Table~3]{HS}. Deleting seven entries as in Lemma~2.3 gives $c=(23/16)(7/23)=7/16,\ \beta_0=(1-\tau)/(1-c),\ g_0=c\beta_0/r$.\par
Follow \paperref{locE.2B}{Section~E.2B}, changing only two entries of the table for the second smallest weight. Take $T=.58$ for $B\in[.80,.855]$ and $.85$ for $B\in[.915,1]$. In the last row $\eta(1+.85)\cdot.915>1$ with $\eta=1-j$. This gives $ra>.65\max(B,.64)$.\par
After normalizing the largest entry to $1$ we again have $.74<m<8$. Use the following exchange radii inside and outside the star.\par
\par\noindent\makebox[\linewidth][c]{\small\renewcommand{\arraystretch}{1.23}\setlength{\tabcolsep}{5.5pt}\begin{adjustbox}{max width=.996\linewidth}\begin{tabular}{@{}lll@{}}\toprule
$m$ & $h_x$ & $h_y$\\\midrule
$[.74,23/16]$ & $.70m-.425$ & $.70m-.425$\\
$[23/16,1.6]$ & $.65$ & $.70$\\
$[1.6,2.04]$ & $.97h_y$ & $.52m-.13$\\
$[2.04,8]$ & $.873$ & $.94$\\
\bottomrule\end{tabular}\end{adjustbox}}\par
In the first row use (D) and the bound on the second largest entry in \paperref{locE.2B}{Section~E.2B}. For rows two and three use the conditional mean bound when both extreme entries are selected, and in the last row use $B<r/.65$ from the first stage. The final joint variance test of that section gives strict contradictions at both $g_0,\mu$. The corresponding checks are in \texttt{aux39.py}.\par
\Needspace{6\baselineskip}\pdfbookmark[2]{F.3  Normalization by the maximum and the sum of squares}{h223}\phantomsection\label{locF.3}\headthree{F.3\quad Normalization by the maximum and the sum of squares}
Restore $r=(n-k)/k$ and use the notation of E.3.1. We first normalize by $\mathbb E F_+=pQ_0$ and prove $ra_0>\max(B,\kappa)$ for the largest and smallest entries $a_0,-B$.\par
\Needspace{4\baselineskip}\pdfbookmark[3]{F.3.1  Normalization and spectral constants}{h224}\phantomsection\label{locF.3.1}\headfour{F.3.1\quad Normalization and spectral constants}
\par\noindent\makebox[\linewidth][c]{\small\renewcommand{\arraystretch}{1.23}\setlength{\tabcolsep}{5.5pt}\begin{adjustbox}{max width=.996\linewidth}\begin{tabular}{@{}lllllll@{}}\toprule
Case & $\kappa$ & $B_1$ & Upper bound on $t$ & $C_m$ & $m_L$ & $m_T$\\\midrule
L & $.53$ & $.68$ & $8/17$ & $1.11$ & $0$ & $1.86$\\
A & $.50$ & $2/3$ & $1/2$ & $1.18$ & $.20$ & $2.21$\\
B & $.50$ & $.65$ & $7/13$ & $1.17$ & $.08$ & $1.86$\\
\bottomrule\end{tabular}\end{adjustbox}}\par
In L and B apply the three comparisons of \paperref{locE.3.1}{Section~E.3.1} with the indicated $\kappa,B_1$. For $\kappa\le B\le B_1$ use $t_0=s-B/r>0$, and for $B\ge B_1$ take $t\le(1-B_1)/B_1$.\par
\Needspace{4\baselineskip}\pdfbookmark[3]{Comparison of the extreme entries for (31,9)}{h225}\headfour{Comparison of the extreme entries for $(n,k)=(31,9)$}
Use the notation of \paperref{locE.3.1}{Section~E.3.1} with $r=22/9,\ v=1/9$. Suppose $\Pr(F>0)<p$ and scale so that $\mathbb E F_+=pQ_0$. Denote the largest entry by $a_0$ and the smallest by $-B$. Then $0<B\le1$, $D=\sum_i w_i^2$ and $x=\mathbb E F_+^2/(pQ_0)>Q_0$. We shall prove\par
\eqblock{ra_0>\max(B,.55).}
Suppose otherwise. Write $b=\max(B,.55)$. Applying (A) with $u=bp$ gives\par
\eqblock{x\le\ell b+HD,\qquad H=p+qv\ell/b,\qquad D>D_0=(Q_0-\ell b)/H.}
Let $X',Y'$ denote the sums of uniform samples containing and avoiding the smallest entry, respectively, and put $t=\mathbb E(X')_+/Q_0$. Then $\mathbb E(Y')_+=\ell(1-t)$ and $\mathbb E(Y')_-=\ell(1-B-t)$. When we insert the smallest entry into a sample giving $Y'$ in exchange for a uniformly chosen entry, the conditional mean of the new sum is $(1-v)Y'-B$. Thus $Q_0t\ge(1-v)\ell(1-t)-B\Pr(Y'>0)$, whence $t\ge s-B/r$.\par
\Needspace{4\baselineskip}\pdfbookmark[3]{B at most .55}{h226}\headfour{$B\le .55$}
Since $(a_0-w_i)(w_i+B)\ge0$, we have $D\le31a_0B$. If $B\le .23$, then $31(.55/r)\cdot .23<D_0$, a contradiction.\par
Suppose $.23\le B\le .55$. Set $\eta=1-j,\ y=.734$, so $y^2<1-H/\eta$. Put $x'=\mathbb E(Y')_+^2/\ell$. The weighted Cauchy--Schwarz argument of \paperref{locE.2B}{Section~E.2B} gives\par
\eqblock{\begin{aligned}
R(t)&=(1-2j)B^2+(1-B-t)(1-B-t+LB)/(1-L),\\
\eta D&\le x'+R(t),\\
Q_0[t+y(1-t)]^2
 &\le x-(1-y^2)x'\le \ell b+HR(t)/\eta.
\end{aligned}}
At $t_0=s-B/r>0$ the left side of the last inequality already exceeds the right side. Since $t_0\le t\le1-B$, the left side increases and the right side decreases over the relevant interval, a contradiction.\par
\Needspace{4\baselineskip}\pdfbookmark[3]{B between .55 and 2/3}{h227}\headfour{$.55\le B\le2/3$}
Here $b=B$. We use the inner product of the negative part of $Y'$ with the original linear function to retain the degree-one contribution to the disjointness bound. Write\par
\eqblock{\theta=\mathbb E Y'=\ell B,\quad
\nu=\operatorname{Var}(Y')=G[D-(1+r)\ell B^2],\quad
f=(Y')_-,\quad e=\mathbb E f,\quad z=\mathbb E f^2.}
Let $\mathcal K$ be the disjointness averaging operator on the $9$-subsets of a set of $30$ labels. Put $\rho=9/21,\ \rho_2=9\cdot8/(21\cdot20)$. Its eigenvalue on the mean-zero linear subspace is $-\rho$, and all eigenvalues of higher degree are at most $\rho_2$. Indeed, applying $\mathcal K$ to the indicator of containing a fixed $i$-set gives the indicator of being disjoint from that set multiplied by $\binom9i/\binom{21}i$. By inclusion--exclusion the induced action modulo functions of degree below $i$ is multiplication by $(-1)^i\binom9i/\binom{21}i$. The assertion follows by self-adjointness.\par
Since $\langle f,Y'-\theta\rangle=-z-\theta e$, the squared norm of the orthogonal projection onto the degree-one subspace is at least $(z+\theta e)^2/\nu$. As $f\ge0$, we obtain\par
\eqblock{0\le \nu\langle f,\mathcal K f\rangle
\le\nu[(1-\rho_2)e^2+\rho_2 z]-(\rho+\rho_2)(z+\theta e)^2.}
On the other hand, $e\le\ell(1-B)$ and\par
\eqblock{z=\nu+\theta^2-\ell x'\ge z_*=\nu+\theta^2-\ell(\ell B+HD).}
Write $D=D_0+w,\ w\ge0$. On $.55\le B\le 2/3$ we have\par
\eqblock{\nu>0,\quad z_*>0,\quad 2(\rho+\rho_2)z_*>\rho_2\nu,\quad
(1-\rho_2)\nu>(\rho+\rho_2)\theta^2 .}
Thus the right side of the spectral bound above is decreasing in $z$ and convex in $e$. Set $z=z_*$. The bound is strictly negative at both $e=0$ and $e=\ell(1-B)$, a contradiction. To verify these six signs, substitute $B=(.55+(2/3)u)/(1+u)$, clear positive denominators and inspect the coefficients in $u,w$.\par
\Needspace{4\baselineskip}\pdfbookmark[3]{B at least 2/3}{h228}\headfour{$B\ge2/3$}
Apply the last comparison of E.3.1 with $t=\mathbb E(Y')_-/(\ell B)\le1/2$. The first bracket and the derivative bound are positive, and at $\pi=1/r$ the left side is positive throughout $[0,1/2]$. This proves the claim. See \texttt{norm31.py}.\par
\Needspace{4\baselineskip}\pdfbookmark[3]{F.3.2  Successive bounds on the failure probability and the sum of squares}{h229}\phantomsection\label{locF.3.2}\headfour{F.3.2\quad Successive bounds on the failure probability and the sum of squares}
Rescale the maximum to $1$, so the new minimum satisfies $-B>-r$. Use $X,Y,\beta,g,e,m,t$ from E.3.1 and write $x=\mathbb E X_-^2$. Section F.2 and the spectral estimate of E.3.1 give $\beta>b_0$ with the following constants.\par
\par\noindent\makebox[\linewidth][c]{\small\renewcommand{\arraystretch}{1.23}\setlength{\tabcolsep}{5.5pt}\begin{adjustbox}{max width=.996\linewidth}\begin{tabular}{@{}llll@{}}\toprule
Case & $\omega$ & $S$ & $b_0$\\\midrule
L & $(1/r-1/r^2)/2+.172v+.21v^2$ & $.7144-.49v-.086u$ & $.284+.047v+.11u$\\
A & $.142236$ & $.64473$ & $.3349$\\
B & $.132252$ & $.672804$ & $.3155$\\
\bottomrule\end{tabular}\end{adjustbox}}\par
More explicitly, we check the norm bounds for the two layers and the inequality $\tau-(1+\omega)b_0>S\sqrt{(1-b_0)(1-b_0/r)/r}$. As in \paperref{locE.3.2}{Section~E.3.2}, we have $mg<\ell(r/\kappa-1)<C_m$ and $8C_o-\ell L>C_m$, whence $m<8$. Set $g_0=C_o-\ell L/m$. For $m\in[m_T,4]$ take the endpoints $g_0,p$, and for $[4,8]$ take $g_0,C_m/m$. At these endpoints we verify that $\Phi$ from \paperref{locE.3.2}{Section~E.3.2} is strictly positive, giving $m<m_T$. From $m>r(1-\ell/b_0)$ and $m>0$ it follows that $m>m_L$.\par
Use $X_0,z,U,\nu,\nu_X,H,h_x,D,J_H$ as defined in E.3.2.\par
Each row in this section assumes $a\le a_*$, where $a$ is the second largest entry. The first row of each case starts with $m<m_T,\ B<r$. Each subsequent row starts with the bounds in the last two columns of the preceding row. Since the thresholds $a_*$ decrease within each case, the hypothesis of each earlier row is still available. The goal is to prove $d<d_*,\ m<m',\ B<B'$.\par
\par\noindent\makebox[\linewidth][c]{\small\renewcommand{\arraystretch}{1.23}\setlength{\tabcolsep}{5.5pt}\begin{adjustbox}{max width=.996\linewidth}\begin{tabular}{@{}lllllll@{}}\toprule
Case & $a_*$ & $d_*$ & $m_S$ & $g_H$ & $m'$ & $B'$\\\midrule
L & $1$ & $7.25$ & $1.480$ & $.208$ & $1.50$ & $1.64$\\
L & $.72$ & $6.10$ & $1.24$ & $.19$ & $1.26$ & $1.40$\\
A & $1$ & $8.95$ & $1.6985$ & $.2099$ & $1.70$ & $1.76$\\
A & $.96$ & $8.50$ & $1.642$ & $.207$ & $1.65$ & $1.76$\\
A & $.90$ & $7.70$ & $1.545$ & $.202$ & $1.55$ & $1.57$\\
A & $.80$ & $7$ & $1.435$ & $.193$ & $1.45$ & $1.45$\\
A & $.67$ & $6.45$ & $1.324$ & $.181$ & $1.33$ & $1.32$\\
A & $.53$ & $5.90$ & $1.209$ & $.17$ & $1.22$ & $1.23$\\
B & $1$ & $7.20$ & $1.505$ & $.203$ & $1.52$ & $1.60$\\
B & $.72$ & $5.90$ & $1.25$ & $.18$ & $1.26$ & $1.35$\\
\bottomrule\end{tabular}\end{adjustbox}}\par
The radii $H,h_x$ are admissible by the preceding bound on $B$. Assume $d\ge d_*$. As in E.3.2 the star inequality at $\beta=rg_H,\ e=z(g_H)$ excludes $g\ge g_H$. For $m\le m_S$ use $d_*$ as a lower bound on $d$, and for $m\ge m_S$ use $(m^2-J_H)/(GD)+R_0$. The coefficient of $\beta$ and the resulting coefficient of $\nu_X$ are both positive.\par
Thus $y=\max(g,b_0/r)\le g_H$ with $Dg_H<1$. For $A'=DG$ and intercept $J_H-DGR_0$ in E.3.2, the endpoint tests are $\Phi(y)>0$ for $m\ge m_S$ and $\mathcal V(y;d_*)>0$ for $m\le m_S$, each at $y=b_0/r,g_H$.\par
Both intervals give contradictions, so $d<d_*$. Now $m^2\le D\nu+J_H$ implies $m<m'$. Evaluating (M) of \paperref{locE.3.2}{Section~E.3.2} at $B=B',m=m'$ and at both endpoints for $\beta$ gives $B<B'$. See \texttt{energy.py} in each of the three corresponding directories.\par
\Needspace{4\baselineskip}\pdfbookmark[3]{F.3.3  A small second largest entry and the two extreme labels}{h230}\phantomsection\label{locF.3.3}\headfour{F.3.3\quad A small second largest entry and the two extreme labels}
Use (M), (U) and $X_{10},X_{11},Y_{00}$ from E.3.2--E.3.3. We apply (P) and (W) of \paperref{locD.3.3}{Section~D.3.3} with the endpoint choices of \paperref{locE.3.4}{Section~E.3.4}. Write $D_0=1/[(1-\ell)\tau]$, $P_0=(1-sD_0)/(1-s)$ and $z_b=z(b_0/r)$. We first develop the stronger exchange and projection estimates on the layers in case L, then apply them to the two exceptional pairs.\par
\Needspace{4\baselineskip}\pdfbookmark[3]{F.3.3.1  Case L with a large negative extreme}{h231}\phantomsection\label{locF.3.3.1}\headfour{F.3.3.1\quad Case L with a large negative extreme}
Use the notation and argument of \paperref{locE.3.3}{Section~E.3.3}. Suppose $a\le.21$. By Section~F.3.2 we already have $B\le1.4,\ m\le1.27$ in case L. The following table rules out $B\ge.63$.\par
\par\noindent\makebox[\linewidth][c]{\small\renewcommand{\arraystretch}{1.23}\setlength{\tabcolsep}{5.5pt}\begin{adjustbox}{max width=.996\linewidth}\begin{tabular}{@{}llll@{}}\toprule
Range $[x,y]$ of $B$ & Lower bound $m_0$ on $m$ & Upper bound $m_1$ on $m$ & Source of lower bound\\\midrule
$[.63,.69]$ & $.897$ & $.897$ & $K$\\
$[.69,.84]$ & $.955$ & $.955$ & $K$\\
$[.84,.92]$ & $.905$ & $.97$ & $K$\\
$[.92,1]$ & $.841$ & $1$ & $K$\\
$[1,1.1]$ & $.84$ & $1.05$ & (M)\\
$[1.1,1.2]$ & $.96$ & $1.09$ & (M)\\
$[1.2,1.3]$ & $1.05$ & $1.13$ & (M)\\
$[1.3,1.4]$ & $1.15$ & $1.15$ & (M)\\
\bottomrule\end{tabular}\end{adjustbox}}\par
In the first four rows $K$ is the lower bound obtained in \paperref{appE}{Appendix~E} by exchanging out both extreme labels at once. We again take\par
\eqblock{ W=(1-2v/r)(B-v/(1-v)),\qquad K=\min\{1-B+W,(1-B)D_0+WP_0\}.}
At both endpoints $B=x,y$ and for both candidates check $b_0[K-m_0/(r(1-\ell))]>L(1-B)$. In the last four rows use (M) with $B=x,\ m=m_0$ and check positivity at both endpoints $\beta=b_0,r g_*(x,m_0)$. This gives $m>m_0$.\par
In each row take $H=\ell(y-v\ell)$. Checking (U) at $e=0,z_b$ gives $m<m_1$. This rules out rows 1, 2 and 8. For the middle five rows $sP_0>.160$ allows us to use the variance bound $V$ at the end of \paperref{locE.3.3}{Section~E.3.3} with\par
\eqblock{ g_*=\ell/[r-m+(r-v)\cdot.160(B-v/(1-v))].}
On each of the corresponding rectangles in the table, now take $H=\ell(B-v\ell)$. In every case $m^2>DV+J_H$, a contradiction. See \texttt{pair21.py} for the checks.\par
\Needspace{4\baselineskip}\pdfbookmark[3]{F.3.3.2  Case L with the remaining negative extremes}{h232}\phantomsection\label{locF.3.3.2}\headfour{F.3.3.2\quad Case L with the remaining negative extremes}
We retain the local notation and inequalities (U), (P) and (W) of \paperref{locE.3}{Section~E.3}. Set $r=7/3+v/3+u,\ 0\le u\le2/21,\ 0\le v\le1/30$ and\par
\eqblock{ \tau=.69-.12v,\quad b_0=.284+.047v+.11u,\quad
 \omega=(1/r-1/r^2)/2+.172v+.21v^2,\quad S=.7144-.49v-.086u .}
Assume that $\beta>b_0$ is known. We shall derive a contradiction under the hypotheses $a\le.21,\ B\le.63,\ m\le1.31$. Write $B_*= .55+.20u$.\par
\Needspace{4\baselineskip}\pdfbookmark[3]{1. Retaining e when exchanging out both extremes}{h233}\headfour{1. Retaining $e$ when exchanging out both extremes}
Suppose $B_*\le B\le.63$. For $Y,X$ use $H=\ell(B-v\ell),\ h_x=s(B-v\ell)$, respectively. The positive endpoint bounds already hold at $B=B_*$. Applying (U) at both endpoints $e=0,z_b$ first gives $m<.90$.\par
Write $\delta=v/(1-v),\ \kappa=(1-2v/r)/(1-s\delta)$. Exchange the minimum into a sample giving $X_{10}$. If the original sum is $z<0$, the conditional mean of the new sum is $(1-\delta)z-B+\delta$. Hence, writing $e_{ij}=\mathbb E(X_{ij})_-$, we have\par
\eqblock{ e_{11}\ge(B-\delta)\beta_{10}+(1-\delta)e_{10},\qquad
 e_{11}\ge\frac{(1-s)(B-\delta)\beta_{10}+(1-\delta)e}{1-s\delta}.}
The second inequality uses $e=se_{11}+(1-s)e_{10}$ and $1-s\delta=1-v\ell>0$. Substituting into the estimate of \paperref{locE.3.3}{Section~E.3.3} for exchanging out both extreme labels gives\par
\eqblock{ \frac{mg}{1-\ell}+L(1-B)
 \ge(1-B)\beta_{11}+\kappa(1-s)(B-\delta)\beta_{10}+\kappa(1-\delta)e .}
With $\beta=s\beta_{11}+(1-s)\beta_{10}$ fixed, the slope of the right side as a function of $\beta_{11}$ is $1-B-\kappa s(B-\delta)>0$. Using $\beta_{11}\ge\beta$ and $g<\beta/r$ gives\par
\eqblock{ e\le E_B=\frac{L(1-B)-[1-B+\kappa(1-s)(B-\delta)-m/(r(1-\ell))]b_0}{\kappa(1-\delta)} ,}
where the square bracket is positive for $m\le.90$. Applying (U) again at the endpoints $e=0,E_B$ yields $m<.73$. Finally, in the bound $N_X$ from \paperref{locE.3.4}{Section~E.3.4} first substitute $x\le X_0(e)$ and then $\beta=b_0,\ e=E_B$. The denominator is positive and $DN_X+J_H<m^2$, a contradiction. The script \texttt{split21.py} verifies these steps.\par
\Needspace{4\baselineskip}\pdfbookmark[3]{2. Splitting according to failure probability and the mean negative part}{h234}\headfour{2. Splitting according to failure probability and the mean negative part}
Only $B<B_*$ remains. Now take $H=\ell(B_*-v\ell),\ h_x=s(B_*-v\ell)$. Applying (U) at $e=0,z_b$ gives $m<.86$. Set\par
\eqblock{ \alpha=1+.284v+.20v^2,\qquad b_1=b_0+.039 .}
For a given upper bound $g'$ on $g$ write\par
\eqblock{ N_Y(g')=\frac{U_x(e,g')+g'J_H}{1-Dg'}.}
Thus $N_Y$ in \paperref{locE.3.4}{Section~E.3.4} equals $N_Y(\bar g)$. Use (W) separately for each row of the table. In the rows marked $X$ use $N_X(\beta)$ with the same endpoint for $\beta$ as in $I_c$. Throughout the table set $x=X_0(e)$. As in \paperref{appE}{Appendix~E}, this is valid because the coefficient of $x$ in both expressions $N$ is at least $G/(jQ_0)$.\par
\par\noindent\makebox[\linewidth][c]{\small\renewcommand{\arraystretch}{1.23}\setlength{\tabcolsep}{5.5pt}\begin{adjustbox}{max width=.996\linewidth}\begin{tabular}{@{}llllll@{}}\toprule
Hypotheses & Variance bound & $c$ & $\theta$ & $\xi$ & $W$\\\midrule
$e\le.057$ & $N_X$ & $.46$ & $1.27$ & $.55$ & $.062m$\\
$e\le.066,\ \beta\ge b_1$ & $N_X$ & $.47$ & $1.40$ & $.64$ & $.045m+.24(m-.75)_+$\\
$.057\le e\le.066,\ \beta\le b_1$ & $N_Y(b_1/r)$ & $.36$ & $1.30$ & $.575$ & $.106(m-.30)$\\
$e\ge.066$ & $N_Y(\bar g)$ & $.45$ & $1.49$ & $.70$ & $.213(m-.33)$\\
\bottomrule\end{tabular}\end{adjustbox}}\par
In the last two rows the inequality $m\ge r[1-(\ell-\eta e)/b_0]$ gives $m>.30,.38$, respectively. Thus all weights in the table are nonnegative.\par
For the first two rows use the convexity argument in the first branch of \paperref{locE.3.4}{Section~E.3.4}. Take the endpoints $\beta=b_0,r\bar g$ in the first row and $\beta=b_1,r\bar g$ in the second. The endpoints for the mean negative part are $0,.057$ and $0,.066$, respectively. In the last two rows $2A_2b_0+A_1+.057 A_c>0$, so we may substitute the upper bound on $\beta$. In the third row, after substituting $b_1$, the left side of (W) is quadratic in $e$. Its leading coefficient\par
\eqblock{ -S\theta c^2/2+K_x/C+
 \left[S\xi^2/(2\theta)+WD\right]\frac{\eta}{(1-v)(1-Db_1/r)C}}
is positive, so it suffices to check $.057,.066$. In the fourth row substitute $r\bar g$. The same division and convexity test as in the second branch of \paperref{locE.3.4}{Section~E.3.4} reduce the check to $.066,z_b$. Subdivide the range of $m$ at $.55,.65,.70,.75$. The left side of (W) is strictly negative at all the indicated endpoints. See \texttt{wt21e.py}.\par
\Needspace{4\baselineskip}\pdfbookmark[3]{F.3.4  A small second largest entry for the two exceptional pairs}{h235}\phantomsection\label{locF.3.4}\headfour{F.3.4\quad A small second largest entry for the two exceptional pairs}
\Needspace{4\baselineskip}\pdfbookmark[3]{A shorter argument for case B}{h236}\headfour{A shorter argument for case B}
If $a\le.21$, then $m<1.26$. Apply (M) first with $(m_0,b)=(1.26,1.25)$ and then with $(1.05,1.06)$. Now (U) with $H=\ell(b-v\ell)$ gives\par
\eqblock{ B<1.25,\qquad m<1.05,\qquad B<1.06,\qquad m<1.}
If $.64\le B\le.84$, the bound $K$ of \paperref{locE.3.3}{Section~E.3.3} gives $m>.92$, whereas (U) with $b=.84$ gives $m<.92$. If $.84\le B\le1$, then $K$ gives $m>.89$. If $B\ge1$, (M) also gives $m>.89$. Hence on the rectangle $B\in[.84,1.06],\ m\in[.89,1]$ we may relax the bound $V$ of \paperref{locE.3.3}{Section~E.3.3} using $sP_0>.163$. Taking $H=\ell(B-v\ell)$ gives $DV+J_H<m^2$, a contradiction.\par
We now have $B<.64$, and (U) gives $m<.87$. Follow the two branches of \paperref{locE.3.4}{Section~E.3.4} with $B_*=.64$ and $c=.50,\theta=1.44,\xi=.66,\alpha=1.019,\ e_c=.0625$. Take $W_X=.045(m-.08), W_Y=.24(m-.40)$. In the second branch $m>.40$. The conditions on convexity, slopes, denominators and remainders still hold in both branches. Splitting the $m$ interval at $.70$, we find that the left side of (W) is strictly negative at every endpoint. Hence $a>.21$.\par
\Needspace{4\baselineskip}\pdfbookmark[3]{Combined inequalities in case A}{h237}\headfour{Combined inequalities in case A}
Suppose $a\le.16$. We have $m<1.22$. Applying (M) with $m_0=1.22$ gives $B<1.20$, and then (U) gives $m<1.16$. Consider first $B\ge.65$. On $[.65,1]$ use $K$ from \paperref{locE.3.3}{Section~E.3.3}, and on $[1,1.20]$ use (M). Both give $m>.74$.\par
Write $\delta=v/(1-v),\ \kappa=(1-2v/r)/(1-s\delta)$. In this argument we use the actual value of $\beta$ and define\par
\eqblock{ y=\beta/r,\quad h=\frac{my}{1-\ell},\quad \mu_0=L(B-1),\quad
 H=\ell(B-v\ell),\quad c_B=sP_0(B-\delta).}
In the formula for $V$ in \paperref{locE.3.3}{Section~E.3.3} replace $h_*$ by $h$ and denote the result by $V(h)$. Since $g<y$, we still have $h\ge\mathbb E(Y_{00})_+\ge\max(0,\mu_0)$. Define\par
\eqblock{\begin{aligned}
 U_1&=D U(e,y)+J_H-m^2(1-Dy),\\
 T_j&=h-\mu_0-\beta[(1-B)j+\kappa(B-\delta)(1-sj)]-\kappa(1-\delta)e,\\
 V_1&=DV(h)+J_H-m^2,\qquad
 M_1=h-\mu_0-(1-Bv/(r-v))P_0\beta .
\end{aligned}}
Here $j$ is a parameter only in $T_j$. Since $1-Dy>0$, the derivation of (U) gives $U_1\ge0$. The variance bound and (M) yield $V_1,M_1\ge0$. For $B\le1$ take $j=\beta_{11}/\beta\in[1,D_0]$. The exchange inequality in Section~F.3.3.2 that retains $e$ gives $T_j\ge0$. This expression is affine in $j$, so it is nonnegative at one or both endpoints. If $B\le.8$, then $1-B-\kappa s(B-\delta)>0$, and we may use $j=1$. If $.85\le B\le1$, the same expression is negative, and we may use $j=D_0$. \par
{\sffamily\bfseries\color{accent} The first row.} For $.65\le B\le.70$ and $.74\le m\le.88$ take $j=1$. The necessary inequalities give
\eqblock{124U_1+841T_1+35V_1\ge0.}
For fixed $B,m$ this expression is convex in $(\beta,e)$. The only quadratic terms come from $e^2$ in $U_1$ and $h^2$ in $V_1$, each with a positive coefficient. Inserting the minimum and using $e\le z(y)$ give
\eqblock{\beta\ge b_0,\qquad c_B\beta\le e\le z(\beta/r).}
These constraints describe a triangle with vertices
\eqblock{(b_0,c_B b_0),\quad (b_0,z_b),\quad (b_*,c_B b_*),\qquad
 b_*=\frac{r\ell}{r-m+(r-v)c_B}.}
The denominator is positive since $m\le1.16<r$ and $c_B\ge0$. If $b_*<b_0$ the region is empty. At $B=.65,\ m=.74$, use $b_0=.3349$ from F.3.2. Then $b_*=252285/655619$ and the values of the combination at these vertices are less than $-3.05$, $-14.46$ and $-8.46$, respectively. The same vertex test over the entire rectangle gives strict negativity, a contradiction.\par
The last four columns give the multipliers in each row. A blank in the $j$ column means that $T_j$ has zero weight. In the row marked \emph{both}, check the combination separately at $j=1$ and $j=D_0$. At least one of these choices gives $T_j\ge0$, so strict negativity at both excludes the row.\par
\par\noindent\makebox[\linewidth][c]{\small\renewcommand{\arraystretch}{1.23}\setlength{\tabcolsep}{5.5pt}\begin{adjustbox}{max width=.996\linewidth}\begin{tabular}{@{}lllllll@{}}\toprule
$B$ & $m$ & $j$ & $U_1$ & $T_j$ & $V_1$ & $M_1$\\\midrule
$[.65,.70]$ & $[.74,.88]$ & $1$ & 124 & 841 & 35 & 0\\
$[.65,.70]$ & $[.88,1.16]$ & $1$ & 19 & 81 & 0 & 0\\
$[.70,.80]$ & $[.74,1.16]$ & $1$ & 17 & 83 & 0 & 0\\
$[.80,.85]$ & $[.74,1.16]$ & both & 18 & 82 & 0 & 0\\
$[.85,.90]$ & $[.74,1.16]$ & $D_0$ & 20 & 80 & 0 & 0\\
$[.90,.94]$ & $[.74,.91]$ & $D_0$ & 0 & 45 & 41 & 14\\
$[.94,1.20]$ & $[.74,.91]$ &  & 0 & 0 & 41 & 59\\
$[.90,.92]$ & $[.91,1.01]$ & $D_0$ & 15 & 28 & 56 & 0\\
$[.92,1.20]$ & $[.91,1.01]$ &  & 45 & 0 & 955 & 0\\
$[.90,1.20]$ & $[1.01,1.16]$ &  & 38 & 0 & 42 & 20\\
\bottomrule\end{tabular}\end{adjustbox}}\par
The same quadratic terms make each weighted sum convex in $(\beta,e)$. When both $U_1$ and $T_j$ have zero weight, the two vertices with $\beta=b_0$ give the same value. The checks in \texttt{p31/pair.py} give strict negativity at all the required vertices. Hence $B<.65$.\par
\Needspace{4\baselineskip}\pdfbookmark[3]{Projection estimates over four ranges in case A}{h238}\headfour{Projection estimates over four ranges in case A}
Applying (U) with $B_*=.65$ gives $m<1.02$. Use the four-row argument in the second part of Section~F.3.3.2 with $\alpha=1.036,\ b_1=.361$. Here $c$ is a projection parameter.\par
\par\noindent\makebox[\linewidth][c]{\small\renewcommand{\arraystretch}{1.23}\setlength{\tabcolsep}{5.5pt}\begin{adjustbox}{max width=.996\linewidth}\begin{tabular}{@{}llllll@{}}\toprule
Hypotheses & Variance bound & $c$ & $\theta$ & $\xi$ & $W$\\\midrule
$e\le.065$ & $N_X$ & $.45$ & $1.4$ & $.58$ & $.049(m-.20)$\\
$e\le.0705,\ \beta\ge b_1$ & $N_X$ & $.47$ & $1.485$ & $.645$ & $.0376(m-.20)$\\
$.065\le e\le.0705,\ \beta\le b_1$ & $N_Y(b_1/r)$ & $.40$ & $1.33$ & $.52$ & $.166(m-.697)$\\
$e\ge.0705$ & $N_Y(\bar g)$ & $.42$ & $1.416$ & $.569$ & $.505(m-.736)$\\
\bottomrule\end{tabular}\end{adjustbox}}\par
In the last two rows we have $m>.697,\ m>.736$, respectively. Check the convexity conditions for (W) as before, using $2A_2 b_0+A_1+.065A_c>0$ in the last two rows. Split each $m$ interval at those of $.70,.91$ that lie in its interior. The left side is strictly negative at every endpoint in every row. Hence $a>.16$. Each of the directories \texttt{p55} and \texttt{p31} contains both \texttt{pair.py} for the extreme entries and \texttt{wt.py} for the projection.\par
\Needspace{6\baselineskip}\pdfbookmark[2]{F.4  Two-head and three-head counts}{h239}\phantomsection\label{locF.4}\headthree{F.4\quad Two-head and three-head counts}
Hereafter $c$ again denotes the third largest entry. As in \paperref{locE.4A}{Section~E.4A}, $e=\mathbb E(1+Z_1)_-$ now conditions on including the largest entry and avoiding the other marked entries. The probability $\beta$ still refers to the full star. We first treat the two exceptional pairs, then case L.\par
\Needspace{4\baselineskip}\pdfbookmark[3]{F.4.1  Two-head and three-head counts for the exceptional pairs}{h240}\phantomsection\label{locF.4.1}\headfour{F.4.1\quad Two-head and three-head counts for the exceptional pairs}
Use the notation and exchange criterion (I) of Sections~4A and 4B of \paperref{appE}{Appendix~E}. Suppose a strict counterexample satisfies $a\ge .16$. For $(31,9)$ also assume $\sigma\le1.76$, as guaranteed by the first row of case A in Section~F.3.2. We prove the two assertions in the following table.\par
\par\noindent\makebox[\linewidth][c]{\small\renewcommand{\arraystretch}{1.23}\setlength{\tabcolsep}{5.5pt}\begin{adjustbox}{max width=.996\linewidth}\begin{tabular}{@{}lllll@{}}\toprule
$(n,k)$ & Lower bound $b_0$ on $\beta$ & Bound on $d$ & Further upper bounds on $d$ & Conclusion\\\midrule
$(31,9)$ & $.325$ & $8.95$ & $5.90,6.45,7,7.70,8.50$ for $a\le .50,.67,.80,.90,.96$, respectively & $a>.67,\ c<.35$\\
$(55,16)$ & $.315$ & $7.20$ & $5.90$ for $a\le .72$ & $a>.69,\ c<.35$\\
\bottomrule\end{tabular}\end{adjustbox}}\par
\Needspace{4\baselineskip}\pdfbookmark[3]{Two heads}{h241}\headfour{Two heads}
Use the two-entry estimates of E.4A, with $g=g_1,\ u=1-g,\ \delta=\delta_{1a}$.\par
{\sffamily\bfseries\color{accent} Continuous parameters for a small second largest entry.} When $.16\le a\le .235,\ 0\le e\le .105$, take\par
\eqblock{ B=(kS-A)/(M-k),\quad \Delta=P-(1-a)(1-b_0),\quad
 j=\frac{(1+\lambda)b_0}{\Delta},\qquad J=\frac{\rho j}{1+\rho-(a+b)j}.}
We have $B>a,\ \Delta>(1+\lambda)b_0(a+b),\ D+\lambda<0$, whence\par
\eqblock{ jP+Dg-1-\lambda\delta\ge jP-1-\lambda+(D+\lambda)(1-b_0)=0 .}
To verify (I) for $e\ge .088$, take $d_0=5.90$. For $e\le .088$ put $h=p(S-A/M)>(1-p)(a+A/M),\ H_1=(Mh-\mu)/(M-1)$. By (A-) and the moment bound for the positive part in \paperref{locE.4A}{Section~E.4A},\par
\eqblock{ [u-(\mu u+e)/(Mh)]V(d)\le H_1(\mu u+e)+\mu e+e(e+f\mu)/C.}
Dividing both sides by $u$ and using $u\ge b_0$ gives\par
\eqblock{ d\le d_0=H+\frac{A^2}{M}+
 \frac{M-1}{pU}\frac{H_1(\mu b_0+e)+\mu e+e(e+f\mu)/C}{b_0-(\mu b_0+e)/(Mh)}.}
The denominator is strictly positive. Substitute into (I) and split the range at $.060$. The sign is strictly positive on both subintervals.\par
{\sffamily\bfseries\color{accent} Remaining cases with $a\le .34$.} Take $d_0=5.90$ for both exceptional pairs. The bounds on $\sigma$ in the table mean $R(B')<\sigma\le R(B)$, with a blank indicating no restriction on the corresponding side. In the last row the upper bound follows from $R(B)^2>d_0-H$.\par
\par\noindent\makebox[\linewidth][c]{\small\renewcommand{\arraystretch}{1.23}\setlength{\tabcolsep}{5.5pt}\begin{adjustbox}{max width=.996\linewidth}\begin{tabular}{@{}lllll@{}}\toprule
$a$ & $B'$ & $B$ & $J$ & $e_{\min}$\\\midrule
$[.235,.34]$ &  & $.55$ & $1.84$ or $1.89$, respectively & \\
$[.235,.34]$ & $.55$ & $.66$ & $1.76$ & $e_0(.55)$\\
$[.16,.34]$ &  & $.66$ & $1.75$ & $.105$, used only for $e\ge.105$\\
$[.16,.34]$ & $.66$ & $.79$ & $1.675$ & $e_0(.66)$\\
$[.16,.34]$ & $.79$ & $.95$ & $1.59$ & $e_0(.79)$\\
\bottomrule\end{tabular}\end{adjustbox}}\par
Every row satisfies (I) and $J(a+b)<1$. In the first row $D<0,\ ja>\lambda$. As in the second part of \paperref{locE.4A}{Section~E.4A}, check the endpoints $e=0,ab_0$. Beyond the second endpoint the expression increases with $e$. In the other rows we verify $g\ge P-[V(d_0)+\mu^2]/4>.25$ and check $j(\mu+e_{\min})-1-\lambda+(D+\lambda)g>0$ at both $g=.25,1-b_0$.\par
{\sffamily\bfseries\color{accent} Larger values of $a$.} Use the upper bound on $d$ applicable to each row. Set $x=a-.34$. The following table uses the same tests as \paperref{locE.4B}{Section~E.4B}. In rows without $B'$ verify $Ja-\lambda+D\lambda>0$ and $J\mu-1+D[1-(1+\lambda)b_0]>0$ for $D=0,D_1,D_2$. In rows with $B'$ verify $g>.30$ and check $J(\mu+e_0(B'))-1-\lambda+(D_i+\lambda)g>0$ at $g=.30,1-b_0$.\par
\par\noindent\makebox[\linewidth][c]{\small\renewcommand{\arraystretch}{1.23}\setlength{\tabcolsep}{5.5pt}\begin{adjustbox}{max width=.996\linewidth}\begin{tabular}{@{}lllll@{}}\toprule
$n$ & $a$ & $B'$ & $B$ & $J$\\\midrule
31 & $[.34,.50]$ &  & $.69$ & $1.78+.28x$\\
31 & $[.34,.50]$ & $.69$ & $.95$ & $1.61+.16x$\\
31 & $[.50,.55]$ &  & $.69$ & $1.74+.23(a-.50)$\\
55 & $[.34,.68]$ &  & $.70$ & $(1.95+.05x/.34)/(1+b)$\\
55 & $[.34,.69]$ & $.70$ & $.96$ & $1.69+.17x$\\
\bottomrule\end{tabular}\end{adjustbox}}\par
For $n=31,\ .50\le a\le.67$, if $\sigma>R(.69)$ take $B=1,\ J=1.56,\ e_{\min}=e_0(.69)$. If $\sigma\le R(.69)$ and $e\ge.055$, take $B=.69,\ J=1.74,\ e_{\min}=.055$. Both choices satisfy (I), $D_1,D_2>0,\ Ja>\lambda$ and $J\mu-1+(J-\lambda/a)e_{\min}>0$, giving a contradiction in each case.\par
{\sffamily\bfseries\color{accent} Final part of the two-head argument.} For $n=55,\ .68\le a\le.69,\ \sigma\le R(.70)$ verify (I) with $B=.70,\ J=1.93,\ d_0=5.90$. Set $J_0=2/(1+b)<J$ and use $J_0$ in the truncation inequality. We have $1-(1-a)J_0>0,\ J_0a>\lambda$ and $J_0\mu-1+(J_0-\lambda/a)\cdot.005>0$, so $e<.005$. We now treat the two remaining cases together, using the same definition of the truncation parameter in both rows.\par
\par\noindent\makebox[\linewidth][c]{\small\renewcommand{\arraystretch}{1.23}\setlength{\tabcolsep}{5.5pt}\begin{adjustbox}{max width=.996\linewidth}\begin{tabular}{@{}llllllllll@{}}\toprule
$n$ & $a$ & $B$ & Upper bound $t$ on $e$ & Lower bound $u_0$ on $u$ & $d_0$ & $J$ & $E_0$ & $\chi$ & $F_*$\\\midrule
31 & $[.55,.67]$ & $.69$ & $.055$ & $.39$ & $4.80$ & $2.02$ & $.037$ & $210/715$ & $.035$\\
55 & $[.68,.69]$ & $.70$ & $.005$ & $.41$ & $4$ & $2.30$ & $.003$ & $(7/23)(15/22)$ & $.014$\\
\bottomrule\end{tabular}\end{adjustbox}}\par
We now have $\sigma\le R(B)$. The upper bound on $g$ gives $u\ge u_0$. Set $h=(1-p)(B+A/M)$, so that $h\ge p(R(B)-A/M)$. With $e=t,\ u=u_0,\ V(d)=V(d_0)$ in (A-), the left side strictly exceeds the right side and $(1-\mu/(Mh))V(d_0)-H_1\mu>0$. Hence $d<d_0$, and Cauchy--Schwarz gives $g\ge\mu^2/(\mu^2+V(d_0))>.30$. Both rows satisfy $\lambda e/a<E_0$. The first value of $\chi$ uses only $g(13,4)\ge210$ from Section~2.5. In the second row (1) and Cauchy--Schwarz on the centered, sign-reversed population of size $23$ give $\chi=(7/23)(15/22)$ for the seven deletions. The constant population satisfies the bound directly. This particular use of (T9) is independent of the stronger input in F.2.3. By (T9) of \paperref{locE.5}{Section~E.5},\par
\eqblock{ F\ge \chi[(1-g)(g-E_0+\rho F)-(k-1)/(4U)] .}
If $F\le F_*$, subtracting $F$ from the right side gives a function decreasing in $F$ and concave in $g$. It is positive at both endpoints $F=F_*,\ g=.30,1-u_0$, so $F>F_*$. Verify (I) with the parameters in the table. Truncating at $J_0$ and retaining the remaining contribution from $\rho F$ gives\par
\eqblock{ 1>J_0\mu+(J_0-\lambda/a)e+\rho F(1-J_0/J)
 \ge J_0\mu+\rho F_*(1-J_0/J)>1 .}
This proves the required lower bound on $a$ for each exceptional pair. See \texttt{low31.py} and \texttt{low55.py} for the checks.\par
\Needspace{4\baselineskip}\pdfbookmark[3]{The third largest entry}{h242}\headfour{The third largest entry}
For $(31,9)$ we have $a>.67,\ d\le8.95,\ \sigma\le1.76$, so the second case of \paperref{locD.4.4}{Section~D.4.4} gives $c<.35$. For $(55,16)$ we have $a>.69,\ d\le7.20,\ \sigma<1.60$, so Lemma~6.1 gives $c<.35$ directly. The smaller pairs required in the two applications are $(28,8)$ and $(52,15)$, respectively. Both satisfy the hypotheses of (IH).\par
\Needspace{4\baselineskip}\pdfbookmark[3]{F.4.2  Two-head and three-head counts in case L}{h243}\phantomsection\label{locF.4.2}\headfour{F.4.2\quad Two-head and three-head counts in case L}
\Needspace{4.5\baselineskip}{\sffamily\bfseries\color{accent} Proposition.} Assume (IH) and use \paperref{locE.4A}{Section~E.4A} with\par
\eqblock{ 0<v=1/k\le\tfrac1{30},\qquad
 7/3+v/3\le r=(n-k)/k<17/7,\qquad
 a\ge .21,\quad\beta\ge .284,\quad d\le7.25,\quad
 a\le.72\ \Longrightarrow\ d\le6.10 .}
Then a strict counterexample must satisfy $a>.69,\ c<.35$. Except in the estimate for a small second largest entry, we write $r=r_0+v/3$ and use the full interval $7/3\le r_0\le17/7$. In the text $M=n-m,\ U=M-k+1$ denote actual counts. In the scripts $M,U$ have each been multiplied by $v$.\par
\Needspace{4\baselineskip}\pdfbookmark[3]{1. The second largest entry in [.21,.2875]}{h244}\headfour{1. The second largest entry in $[.21,.2875]$}
Take $m=2$ and use $w=\beta,\ z=e-a\delta$ from E.4A. Here $.2875<p<.30,\ b<.019,\ 203/510\le\lambda=(1-v)/r\le3/7$. Thus $(1-a)\lambda-a\ge-\varepsilon$ for $\varepsilon=.004$. Since $0\le\delta\le w$,\par
\eqblock{ \begin{aligned}
 P-(1-a)g
 &=a-pA+w+z+[(1-a)\lambda-a](w-\delta)\\
 &\ge\Delta=a-pA+(1-\varepsilon)w+z .
 \end{aligned}}
Set $j=(1+\lambda)w/\Delta,\ J=j\rho/(\rho+1-j(a+b))$. We have\par
\eqblock{ \Delta-(1+\lambda)w(a+b)
 \ge .7a-.30+[1-\varepsilon-(10/7)(a+.019)]\cdot .284>0.}
Hence $j>0,\ j(a+b)<1$. By the first part of \paperref{locE.4A}{Section~E.4A} it suffices to check the exchange inequality (I).\par
If $w\ge.52$ or $z\ge.075$, then\par
\eqblock{ t\ge .985\left[\frac73\left(.996+\frac{.7a-.30+z}{w}\right)-a-.019\right]\ge\frac{360707}{260000}>1.387.}
The bound is separately affine in $a$ and $1/w$, increasing in $z$ and, at $z=0$, increasing in $w$. Check both endpoints for $a$ with $(w,z)=(.52,0),(.284,.075),(1,.075)$. With $B=1,\ d_0=6.10$ we have $R(1)>2.27>\sqrt{5.10}$. At $t=1.387$ the left side of (I) is at least\par
\eqblock{ 3.244t^2-t(17/7-A)-.725(5.10-a^2+A)>0,}
since $(R(1)+vt)/(1+R(1))<.725$ and the displayed bound increases with $a$ from $1699811/218750000$. The quadratic in (I) has positive leading coefficient and nonpositive constant term, so the inequality persists for larger $t$.\par
In the remaining cases split the range of $v$ at $1/40$ and denote the endpoints of each resulting $v$ interval by $l,h$. Split the range of $r_0=r-v/3$ at $2.35$. For the two resulting intervals take $(R_l,R_h)=(7/3,2.362)$ and $(2.35,17/7)$, respectively, so that $R_l+v/3\le r\le R_h$ in each case. The first interval uses $r\le2.35+1/90<2.362$. In the second we retain the original upper bound $17/7$. Write\par
\eqblock{ \begin{aligned}
 p_-&=\frac{1-h}{1+R_h-2h},& p_+&=\frac{1-l}{1+R_l-5l/3},&
 m_-&=1+R_l-5h/3,& u_+&=\frac{1+R_l-8l/3}{R_l-2l/3},\\
 P_-&=\frac{1-2h}{1+R_h-2h},& F_+&=\frac{1-2l}{1+R_l-8l/3},&
 s_-&=1-h/(1-h),& q_*&=\frac h{R_l-2h/3}.
 \end{aligned}}
We then have $p_-\le p\le p_+,\ vM\ge m_-,\ (M-1)/U\le u_+,\ p_2\ge P_-,\ f_2\le F_+,\ s\ge s_-$ and $q/(1-q)\le q_*$. Set\par
\eqblock{ \begin{aligned}
 m_0&=1-p_- A,\qquad E_0=aw+z,\qquad E_2=(1+q_*)E_0,\qquad z_2^*=E_2-aw,\\
 x_0&=s_-^{-2}\left[2aE_2-a^2w+
 \frac{z_2^*(z_2^*+F_+(1+a-P_- A))}{P_-(1-F_+)}
 +2s_-(1-s_-)E_0\right].
 \end{aligned}}
In the transfer argument of \paperref{locE.4A}{Section~E.4A}, first bound $e_2$ by $(1+q_*)(a\delta+z)$. Then $2ae_2-a^2\delta$ is bounded by an increasing affine function of $\delta$, and $z_2\le(1+q_*)z+q_*a\delta$. We may now use $\delta\le w$ in both bounds. Since $s\ge s_->1/2$, the cross term $2s(1-s)e$ is at most $2s_-(1-s_-)E_0$. This gives $\mathbb E X^2\le x_0$. Take\par
\eqblock{ T_0=u_+(m_0+E_0/p_-)+hA/m_-,\qquad
 B=\frac{T_0-vA}{r-2v},\qquad H_0=u_+[p_+(1-p_+A)+E_0].}
Then $R(B)=T_0\ge \sigma$ and $B>a$. Since $p(1-pA)$ increases with $p$ on this interval, $H_0\ge p(\sigma-A/M)$. We also have $H_0\ge(1-p)(a+A/M)$. Using $1.38<u_+\le10/7$ gives $.30<H_0<.60<\mu,\ T_0>1.10$. Use $H_0$ as the parameter in (A-) and divide by $1-g\ge w$ as in \paperref{locE.4A}{Section~E.4A} to obtain\par
\eqblock{ \nu\le V=\frac{H_0(m_0w+E_0)+m_0E_0+x_0}
 {w-h(m_0w+E_0)/(m_-H_0)} .}
The denominator is positive because $m_->3$, $m_0<1$, $w\in[.284,.52]$, $E_0\le .2875\cdot .52+.075<.225$ and $h\le1/30$. Set\par
\eqblock{ B_-=\frac{T_0-hA}{R_h-2l},\quad B_+=\frac{T_0-lA}{R_l-5h/3},\quad
 d_0=1+a^2+hA^2/m_-+V/[p_-(1-p_-)],}
\eqblock{ t_0=(1-q_*)\left[(R_l+l/3)
 \left(1-\varepsilon+\frac{a-p_+A+z}{w}\right)-a-\frac{hA}{R_l-5h/3}\right].}
Thus $B_-\le B\le B_+,\ t\ge t_0>0,\ d\le d_0$. It suffices to split the range at $z=.020$ and verify\par
\eqblock{ (m_--h)t_0^2-(T_0-A)t_0-
 \frac{T_0+ht_0}{T_0+B_-}(d_0-1-a^2+B_+ A)>0.}
These eight tests in \texttt{smallone.py} prove (I).\par
\Needspace{4\baselineskip}\pdfbookmark[3]{2. The remaining intervals for the two-head argument}{h245}\headfour{2. The remaining intervals for the two-head argument}
Take $d_0=6.10,\ b_0=.284$. Use the two-head test in the second part of \paperref{locE.4A}{Section~E.4A} with the following parameters.\par
\par\noindent\makebox[\linewidth][c]{\small\renewcommand{\arraystretch}{1.23}\setlength{\tabcolsep}{5.5pt}\begin{adjustbox}{max width=.996\linewidth}\begin{tabular}{@{}llll@{}}\toprule
$a$ & Range of $\sigma$ & $B$ & $J$\\\midrule
$[.2875,.355]$ & $\sigma\le R(.70)$ & $.70$ & $1.895$\\
$[.2875,.355]$ & $\sigma>R(.70)$ & 1 & $1.69$\\
$[.355,.55]$ & $\sigma\le R(.70)$ & $.70$ & $[1.94+.06(a-.355)/.195]/(1+b)$\\
$[.355,.69]$ & $\sigma>R(.70)$ & 1 & $1.69+.20(a-.355)$\\
\bottomrule\end{tabular}\end{adjustbox}}\par
In rows one and two $J(a+b)<1$. In row one $D<0,\ ja>\lambda$ and the tests at $e=0,ab_0$ in E.4A hold. Row two uses $e_{\min}=e_0(.70)$ and $g\in[.25,1-b_0]$. Row three uses the two tests in E.4B for $D=0,D_1,D_2$. In row four use $\delta\le e/a,\ g\le1-b_0$ and verify for the same three choices of $D$ that\par
\eqblock{ Ja>\lambda,\qquad J(\mu+e_0(.70))-1-\lambda e_0(.70)/a+D(1-b_0)>0.}
It remains to consider $.55\le a\le.69,\ \sigma\le R(.70)$. Take $J_0=2/(1+b)$ and verify (I) with $B=.70$. Truncation gives $J_0(\mu+e)<1+\lambda e/a$. But $J_0a>\lambda$ and the inequality fails at $e=.020$. Hence $e<.020$, giving $g<.63,\ \lambda e/a<.016,\ \sigma\le R(.69)$. In the variance test of \paperref{locE.4B}{Section~E.4B} use $e=.020,\ u=.37,\ h=(1-p)(.69+A/M),\ d_0=3.50$ to obtain $d<3.50$, hence $g\ge\mu^2/(\mu^2+V(3.50))>.35$. It follows that $B=.69,\ J=2.62$ satisfies (I).\par
For (T9) in \paperref{locE.5}{Section~E.5} take $E_0=.016,\ \chi=1/4,\ F_*=.0365$. Indeed, $h'=n-3k$ satisfies $0<h'<k$ and $3(k+h')-10h'=24k-7n>0$. By (IH) and Lemma~2.3 the success probability is at least $(r-2)/(r-1)\ge1/4$. If $F\le F_*$, (T9) implies\par
\eqblock{0\ge\tfrac14[(1-g)(g-.016+2.30F)-.108]-F.}
Here $\rho=r-v\ge 2.30$ and $(k-1)/(4U)=(1-v)/(4(r-v))<.108$. The right side is concave in $g$ and decreasing in $F$, yet positive at $g=.35,.63$ with $F=F_*$. Thus $F>F_*$. Using $\rho F\ge2.62T$ to cancel $J_0 T$ in the truncation estimate now gives\par
\eqblock{ 1>J_0\mu+\rho F_*(1-J_0/2.62)>1 .}
Thus $a>.69$. See \texttt{twocommon.py} for the checks.\par
\Needspace{4\baselineskip}\pdfbookmark[3]{3. The third largest entry}{h246}\headfour{3. The third largest entry}
We now have $a>.69,\ d\le7.25$ and $\sigma<1.64$ by F.3.2. Since $k\ge30,\ 10/3<n/k<24/7$, Lemma~6.1 and (IH) give $c<.35$.\par
\begingroup\setlength{\parskip}{1.05pt}\linespread{.975}\normalsize
\Needspace{6\baselineskip}\pdfbookmark[2]{F.5  Estimates for the tail beyond the first two entries}{h247}\phantomsection\label{locF.5}\headthree{F.5\quad Estimates for the tail beyond the first two entries}
\Needspace{4\baselineskip}\pdfbookmark[3]{F.5.1  Applying the common tail lemma to L and B}{h248}\phantomsection\label{locF.5.1}\headfour{F.5.1\quad Applying the common tail lemma to L and B}
In L and B, F.3.2 and F.4 give $d<7.25$, $a>.69$ and $c_{\rm true}<.35$.
Thus \paperref{locE.5.1}{E.5.1} excludes L by its first case and
B, the pair $(55,16)$, by its second. For the latter the
\paperref{locE.5proof}{proof} uses the external seven-sum bound.\par
\Needspace{4\baselineskip}\pdfbookmark[3]{F.5.2  Combining two constraints on the tail for (31,9)}{h253}\phantomsection\label{locF.5.2}\headfour{F.5.2\quad Combining two constraints on the tail for $(31,9)$}
\paperref{locE.7}{Section~E.7} has already ruled out $.67\le a\le1,\ c\le.35,\ d\le8.40$. By Section~F.3.2, if $a\le.90$ then $d<7.70$. It therefore remains to consider\par
\eqblock{ .90\le a\le1,\quad c\le.35,\quad d\le8.95,\quad \sigma<1.76.}
Use the tail notation of Sections~5 and 7 of \paperref{appE}{Appendix~E}. In particular, $M=29,\ U=21,\ s=8,\ k=9$ and $A=1+a,\ j=s/M,\ h=A/(U-1),\ \mu=1-jA,\ \lambda=s/(U+1),\ \rho=U/k$. Set $\chi=210/715$ by the same argument as in \paperref{locE.7}{Section~E.7}. Here $t$ is the expected negative part of the shifted tail sum divided by $\mu$, and $F$ is the probability that a sum of $k$ entries drawn entirely from the tail is positive.\par
{\sffamily\bfseries\color{accent} First round.} Set $u=1-a$. In (T3) take\par
\eqblock{ B_0=.71,\qquad D_0=8.95-1-a^2,\qquad\theta_1=1.417+.25u.}
Then $K>1.76$ and the exchange criterion holds. Write\par
\eqblock{ y_1=\frac{2k\theta_1}{U-1},\qquad
 T(y)=\frac{y-2\mu}{\mu(2-y\lambda/a)},\qquad
 t_1=.551,\quad t_m=.46,\quad t_3=.285-.63u .}
We have $1+h<y_1<2(a+h)$, so (T2) gives $t<T(y_1)<t_1,\ g<\widehat G(t)\le\widehat G(0)<.593$. Also $T(1+h)<t_3<t_m<t_1$. For (T5) and (T6) we again test separately the two choices\par
\eqblock{ H_-(t)=(j+t)(M-1)/U,\qquad
 H_+=(1-j)(.35+A/M)/\mu .}
Both exceed $.36$. The larger satisfies the hypotheses, and the denominator of (T5) is positive. Substituting $t=t_1z,\ 0\le z\le1$ gives $P^2>.395\,\mathcal T(.395,H)$ for both candidates, hence $g>.395$. The bound $\lambda\mu t/a<.107$ and (T9) give $F>.038$. Indeed, if $F\le.038$, the right side of (T9) minus $F$ decreases with $F$, is concave in $g$ and is positive at both endpoints $F=.038,\ g=.395,.593$.\par
{\sffamily\bfseries\color{accent} Keeping the dependence of the failure count on $F$.} We may apply the same upper bound $\mathbb E Y_+\le\theta_1 F$ from the first exchange to both lines of (T8) simultaneously. Set\par
\eqblock{ \Delta=\frac{(a+h)\rho-\theta_1 U/(U-1)}{2a+h-1}>.775,\qquad
 C_1=2\theta_1 U/(U-1)-(1+h)\rho>0 .}
Then\par
\eqblock{ g<\widehat G(t)-\Delta F,\qquad
 \mu[2-(1+h)\lambda/a]t<1+h-2\mu+C_1F .}
When $t\ge.46$, the second inequality together with\par
\eqblock{ .46\mu[2-(1+h)\lambda/a]>1+h-2\mu+.18C_1}
implies $F>.18$. This strengthens the first inequality for large $t$. Use $F_0=.18$ on $[t_m,t_1]$ and $F_0=.038$ on $[t_3,t_m]$. The right side of (T6) with $g=\widehat G(t)-\Delta F_0$ gives an upper bound $D_0(t)$ on the tail sum of squares.\par
\Needspace{24\baselineskip}{\sffamily\bfseries\color{accent} Inverting the exchange bound.} For $t\ge t_3$ use\par
\eqblock{ y(t)=\frac{2\mu(1+t)}{1+\lambda\mu t/a},\quad
 \theta(t)=\frac{U-1}{2k}y(t),\quad B_0(t)=\frac{B(t)-vA}{r-2v}.}
Here $B(t)$ is from (T1), so $K=B(t)\ge\sigma$. We have $1+h<y(t)<y_1$. Parametrize $t$ linearly on each of the two intervals above. For both candidates for $H$ we verify $B_0(t)>.35$ and the strict inequality in (T3). Thus (T2) gives $t<T(y(t))=t$, a contradiction.\par
Finally, for $0\le t<t_3$ we no longer need the original bound on the sum of squares. As in the last part of \paperref{locE.7}{Section~E.7}, (T6) gives $D<3.82$ and (T5) gives $g>.458$. Take $B_0=.48,\ D_0=3.82,\ \theta=1.028$ to obtain (T3) and $K>B(t_3)$. By $\lambda\mu t/a<.047$ and (T9), $F>.0515$. The first line of (T8) allows us to bound $g$ above by\par
\eqblock{ g_*(t)=\widehat G(t)-\frac{(a+h)\rho-1.028U/(U-1)}{2a+h-1}\cdot.0515 .}
Both candidates satisfy $P^2>g_*(t)\mathcal T(g_*(t),H)$, contradicting Cauchy--Schwarz. The corresponding checks are in \texttt{p31/tail9.py}.\par
\Needspace{6\baselineskip}\pdfbookmark[2]{F.6  Possible parameters of a minimal counterexample}{h254}\phantomsection\label{locF.6}\headthree{F.6\quad Possible parameters of a minimal counterexample}
Sections F.2--5 exclude L, A and B. By Appendices D and E this leaves only $k<30,\ 10/3<n/k<24/7$. A common divisor greater than one would allow grouping and (IH). The pair $(17,5)$ is excluded by Section~2.5. The remaining coprime pairs are precisely the 24 listed in Section~2.4, as required for Proposition~2.4.\par
\endgroup\clearpage\def\where{Appendix G}\phantomsection\label{appG}
\Needspace{6\baselineskip}\pdfbookmark[1]{Appendix G. Extreme weights and exceptional intervals}{h255}\headtwo{Appendix G\quad Extreme weights and exceptional intervals}
For G.1 first read the definitions of $\tau,\mu,x,x_0,Y_*$ in
\paperref{locI.1}{I.1} and the statement of (4.3) in
\paperref{locI.2}{I.2}. We prove (4.3) here on the first scale.
The rest of I.2 uses it to choose the two exchange radii on the
second scale.\par
We also prove $ra_0>1/2$ for the auxiliary population of size nineteen and settle the outstanding cases of (4.4). We use the first normalization $\mathbb E F_+=pQ_0$ throughout this appendix and denote the largest, smallest and second smallest weights by $a_0,-B,-B_2$. All interval comparisons use rational arithmetic. In G.1 and G.2 take $N=n-k$, and in G.3--G.6 take $N=n$.\par
\Needspace{6\baselineskip}\pdfbookmark[2]{G.1  The auxiliary population for k >= 11}{h256}\phantomsection\label{locG.1}\headthree{G.1\quad The auxiliary population for $k\ge11$}
Here $N=n-k$, $\mu=\tau p$ and $\Pr(F>0)<\mu$. By I.1,
$x=\mathbb E F_+^2/(pQ_0)>x_0=Q_0/\tau$ and $D-x\le Y_*=r/(r-v)$.
Suppose $ra_0\le\kappa\max(B,.50)$, with $\kappa=.69$ for $(37,11)$
and $.57$ otherwise, as in (4.3). Put $b=\max(B,.50)$, $H=\mu+qv\ell/b$. Applying (A) with radius $pb$ gives $x\le\ell b+HD$. If $B\le.50$ then $H<1$ and $x_0>\ell b+H(x_0+Y_*)$ contradict $D\le x+Y_*$.\par
\Needspace{4\baselineskip}\pdfbookmark[3]{G.1.1  Common estimates}{h257}\phantomsection\label{locG.1.1}\headfour{G.1.1\quad Common estimates}
Assume $B\ge.50$. Let $X',Y'$ be sums containing and avoiding the minimum, respectively. Inserting the minimum into $Y'$ and applying (1) to the positive part of $X'$ gives the estimates of \paperref{locF.2.2}{Section~F.2.2},\par
\eqblock{\begin{gathered}
 \pi=\Pr(X'>0),\quad P=\Pr(Y'>0),\quad E=\mathbb E X'_+=Q_0t,\quad
 h=\mathbb E Y'_+=\ell(1-t),\\
 0\le t\le1-B,\qquad (s-t)/B\le P\le P_*=(\tau-Ct/(t+jB))/r,\qquad
 \pi\le\bar\pi=\tau-rP,\\
 x'=\mathbb E[(Y'_+)^2]/\ell,\quad S=E(E+jQ_0B)/(CQ_0),\quad
 x'\ge x_0-S,\qquad D\le x'+S+Y_* .
\end{gathered}}
Since $\mathbb E Y'_-=\ell(1-B-t)$, applying (1) to $-Y'$ and expanding the variance gives\par
\eqblock{ \zeta D\le x'+R(t),\quad \zeta=1-j,\qquad
 R(t)=(1-2j)B^2+(1-B-t)(1-B-t+LB)/(1-L).}
Whenever we claim a positive lower bound $t_0$ below, we verify strict positivity of the concave function $s-BP_*-t$ at $0,t_0$. For $0<y<1$ and $y^2<1-H/\zeta$, the mixed Cauchy inequality reads\par
\eqblock{ x_0[t+y(1-t)]^2\le
 \mathcal M=\frac{\mathbb E[(X'_+)^2]+ry^2\mathbb E[(Y'_+)^2]}{Q_0}
 \le\ell B+HR(t)/\zeta .}
The right side uses $\mathcal M=x-(1-y^2)x'$. The left side increases and the right side decreases, so the inequality bounds $t$ from above.\par
\Needspace{4\baselineskip}\pdfbookmark[3]{G.1.2  The 22 pairs other than (37,11)}{h258}\phantomsection\label{locG.1.2}\headfour{G.1.2\quad The 22 pairs other than $(37,11)$}
For $.50\le B\le.66$ set $t_0=.435-.525B$ and $y=.668+.109(B-.66)$. The mixed Cauchy inequality gives $t<t_0+.04$. Take $z=.63,\xi=.13,\psi=.31$ and write\par
\eqblock{ K=-2\xi z-\xi^2+r[2\psi(yB-z)-\psi^2]<0 .}
As in \paperref{locF.2.2}{Section~F.2.2}, replace the minimum when $X'>0$ and take tangents to both squared residuals, for the old and the new sums. This gives\par
\eqblock{ \mathcal M\ge 2z[t+y(1-t)]-z^2/x_0+
 2t[\xi+r\psi y(1-v/r)]+(K/Q_0)[\tau-r(s-t)/B].}
Subtracting $\ell B+HR(t)/\zeta$ from this lower bound gives a concave function of $t$ which is strictly positive at $t_0,t_0+.04$.\par
For $B\ge.66$ use the following table. Set $T_3=.53$ if $n=47$, $T_3=.55$ if $n\in\{87,97\}$, and $T_3=.54$ otherwise.\par
\par\noindent\makebox[\linewidth][c]{\small\renewcommand{\arraystretch}{1.23}\setlength{\tabcolsep}{5.5pt}\begin{adjustbox}{max width=.996\linewidth}\begin{tabular}{@{}llll@{}}\toprule
$B$ & $T$ & $t_0$ & $\gamma$\\\midrule
$[.66,.69]$ & $.68$ & $.495-.615B$ & $2.3$\\
$[.69,.73]$ & $.60$ & $.522-.654B$ & $2.5$\\
$[.73,.79]$ & $T_3$ & $.578-.731B$ & $2.5$\\
$[.79,.815]$ & $T_3$ & $0$ & $2.5$\\
$[.815,1]$ & $T_3$ & $0$ & $2.5$\\
\bottomrule\end{tabular}\end{adjustbox}}\par
For each of the first three rows, with left endpoint $B_0$, we show that $B\ge B_0$ implies $B_2<TB$. The last two rows use the third conclusion. Suppose instead that $B_2\ge TB$, and put $b'=B/B_2\in[1,1/T]$ and $H'=1+\gamma(b'-1)>3.42(b'-1)$. As in the second step of \paperref{locE.2A}{Section~E.2A} for the two smallest labels, write\par
\eqblock{\begin{aligned}
 \sigma&=j(b'+1)-1,\qquad z_0=[b'(1/B_0-1)-\sigma+(b'-1)\tau/r]/2,\\
 R_1(z)&=1-\frac{\tau}{r(1-\ell)}+
 \frac{\ell}{1-\ell}\left[\frac{4(z+\sigma)}{H'}
 -\frac{2(z+\sigma)(z+\sigma-f\sigma)}{C_s(H')^2}\right].
\end{aligned}}
Within $[-\sigma,z_0]$ there must be a $z$ satisfying $R_1(z)\le\min\{z,z(z+f\sigma)/C_s\}$. Yet $R_1(z)-z(z+f\sigma)/C_s$ is positive at $-\sigma,C_s-f\sigma$, and $R_1(z)-z$ is positive at $C_s-f\sigma,z_0$. Concavity on each piece and equality of the two expressions at the join give a contradiction.\par
Apply (A) to $Y'$ with $u=\ell B(T+v\ell)>(1-\ell)(\kappa B/r-v\ell B)$ and put $\theta=\ell B$, $\nu=G[D-(1+r)\ell B^2]$, $\Gamma=uL/\ell+v\ell\nu/u$. Then\par
\eqblock{ F_0=\ell x'-(\nu-\theta\Gamma+vL\theta^2)P-[\Gamma+(1-vL)\theta]h\le0.}
In the exchange bound on the right the coefficient of the variance $P+(v\ell/u)(h-\theta P)$ is nonnegative since $u>v\ell\theta$. After using $D\le x'+S+Y_*$, the coefficient of $x'$ on the left is at least $\ell-G(\tau/r+v\ell^2/u)>0$. For the first four rows use also the squared residual after replacing the minimum. With $z=.87,d=.70,K=d^2-2d(B-z)>0$ we have $rK>z^2$ and\par
\eqblock{ \ell x'\ge 2zh-z^2P+2d(1-v/r)E-K(\tau-rP).}
The resulting left side is concave in $P$. At both endpoints $(s-t)/B,P_*$ use $t=t_0+(1-B-t_0)w$, $0\le w\le1$ to verify strict positivity. In the last row split at $.20(1-B)$. Retain the preceding bound on $D$ in the first part and use $D\le(x'+R(t))/\zeta$ in the second. Since $\ell-(G/\zeta)(\tau/r+v\ell^2/u)>0$, in both parts we may insert $x'\ge x_0-S$. The resulting left side is affine in $P$ and strictly positive at $0,P_*$.\par
\Needspace{4\baselineskip}\pdfbookmark[3]{G.1.3  A third moment bound for (37,11)}{h259}\phantomsection\label{locG.1.3}\headfour{G.1.3\quad A third moment bound for $(37,11)$}
Now $N=26,\tau=.686,\kappa=.69$. In the notation of G.1.1 write $R=R(t)$, $\theta=\ell B$, $\nu=G[D-(1+r)\ell B^2]$. The following three quantities are nonpositive.\par
\eqblock{\begin{aligned}
 F_1(z,d)&=2zh-z^2P+2d(1-v/r)E-[d^2-2d(B-z)]\bar\pi-\ell x',\\
 F_2&=\zeta D-x'-R,\\
 F_3(c)&=x'+(2cE-c^2\bar\pi)/Q_0-\ell B-HD.
\end{aligned}}
The first uses the squared residual after replacing the minimum, with $d^2-2d(B-z)>0$ throughout this argument. The second is the bound on the sum of squares from G.1.1. The third follows from $x=x'+\mathbb E[(X'_+)^2]/Q_0\le\ell B+HD$ and a tangent to the square.\par
As before, use $t\ge s-BP$ and the upper bound on $P$ to check signs at $0,t_0$ for the lower endpoint. For $B\in[.50,.655]$ take $t_0=.465-.557B$. The mixed Cauchy inequality with $y=.6639+.09(B-.65)$ gives $t<t_0+.048$. Since $1-H/\zeta>0$, in $F_3(.75)$ insert $D\le(x'+R)/\zeta$ and then the lower bound on $x'$ from $F_1(.74,.70)\le0$. At both endpoints of $P$ this gives a strictly positive value, a contradiction. For $B\in[.655,.80]$ and $[.80,.86]$, the choices $y=.664,.668$ respectively give $t<.14$. For $B\ge.86$ use $t\le1-B$.\par
By the two-minimum estimate in G.1.2, for each triple $(B_0,T,\gamma)$ below, $B\ge B_0$ implies $B_2<TB$.\par
\eqblock{ (.655,.72,2.5),\quad(.66,.69,2.4),\quad(.67,.65,2.2),\quad(.68,.61,2.2),\quad(.70,.56,2.3).}
Use the last applicable $T$. Put $M=25,\ \alpha=B(T+v\ell),\ u=\ell\alpha,\ \Gamma=uL/\ell+v\ell\nu/u$. Since $u>(1-\ell)(\kappa B/r-v\ell B)$, inequality (A) again gives $F_0\le0$ with $F_0$ from G.1.2.\par
{\sffamily\bfseries\color{accent} Third moment.} After centering the $M$ weights other than the minimum we have $z_i\ge-\alpha$. The third central moment under sampling without replacement is\par
\eqblock{ G\frac{M-2k}{M-2}\sum_i z_i^3\ge-\frac{M-2k}{M-2}\alpha\nu.}
Expand the cube and group the terms by whether all three indices coincide, exactly two coincide or all are distinct. Multiply by the respective inclusion probabilities. Since $Y'\le W=k\kappa B/r$, use $(W-y)(y-z)^2\ge0$ on the positive side and $y(y-d)^2\ge0$ with $y$ equal to the negative part to obtain\par
\eqblock{\begin{aligned}
 F_4(z,d)={}&\theta^3+\left(3\theta-\frac{M-2k}{M-2}\alpha\right)\nu
 -(W+2z)\ell x'+(2zW+z^2)h-z^2WP\\
 &+2d(\nu+\theta^2-\ell x')-d^2(h-\theta)\le0 .
\end{aligned}}
Thus $F_4$ is a lower bound for the third moment minus an upper bound. In each of the following cases add the rightmost entry to $F_0$.\par
\par\noindent\makebox[\linewidth][c]{\small\renewcommand{\arraystretch}{1.23}\setlength{\tabcolsep}{5.5pt}\begin{adjustbox}{max width=.996\linewidth}\begin{tabular}{@{}lll@{}}\toprule
$B$ & $t_0$ & Additional terms\\\midrule
$[.655,.66]$ & $.5118-.628B$ & $1.46F_1(.74,.80)+.719F_2+.954F_3(.90)$\\
$[.66,.67]$ & $.5118-.628B$ & $.51F_1(.74,.80)+.19F_2$\\
$[.67,.68]$ & $.524-.647B$ & $.120F_4(.84,.95)$\\
$[.68,.70]$ & $.524-.647B$ & $.117F_4(.84,.95)$\\
$[.70,.79]$ & $.594-.748B$ & $.108F_4(.87,.75)$\\
$[.79,.86]$ & $0$ & $.104F_4(.87,.65)$\\
$[.86,1]$ & $0$ & $.091F_4(.87,.95)$\\
\bottomrule\end{tabular}\end{adjustbox}}\par
Write $D$ as $\nu/G+(1+r)\ell B^2$. Denote the coefficients of $x',\nu$ by $c_x,c_\nu$. In each row $c_\nu<0$ and $c_x+Gc_\nu>0$. Hence first set $D=x'+S+Y_*$ and then $x'=x_0-S$ for a lower bound. The combination and both coefficients are affine in $P$, so it suffices to check the two endpoints. Interpolating linearly between the bounds on $t$ gives strict positivity in every case, a contradiction. This proves (4.3).\par
\Needspace{6\baselineskip}\pdfbookmark[2]{G.2  Extreme weights in the auxiliary population (19,8)}{h260}\phantomsection\label{locG.2}\headthree{G.2\quad Extreme weights in the auxiliary population $(19,8)$}
Take $\tau=.672$, $\lambda=pQ_0$ and write $a=a_0$ in this section. Then\par
\eqblock{\begin{gathered}v=1/8,\quad p=8/19,\quad \ell=4/9,\quad L=8/17,\quad r=11/8,\quad Q_0=11/18,\\
s=7/18,\quad j=7/17,\quad G=80/306,\quad C=70/306 .\end{gathered}}
We have $B\le1$, $D-x\le Y_*=11/10$, $x>x_0=Q_0/\tau$. We prove $ra>M=1/2$. Suppose $ra\le M$. Then $W=8M/r$ bounds the positive part of every eight-sum. For $b=\max(M,B)$ use (A) with radius $pb$ to get\par
\eqblock{x\le\ell b+H D,\qquad H=\mu+(1-p)v\ell/b .}
{\sffamily\bfseries\color{accent} Small negative extreme.} For $B\le.50$ the third moment gives\par
\eqblock{-\tfrac3{17}M D\le \mathbb EF^3/\lambda
\le (W+2c+2d)x-2cW-c^2+c^2W/x_0-2dD+d^2 .}
Here $c=.9,d=1.1$. The left side follows from $\mathbb EF^3/\lambda=(3/17)\sum w_i^3$. The right side uses $(W-y)(y-c)^2\ge0$ on $0<y\le W$ and $y(y-d)^2\ge0$ on $y\ge0$. Replace $x$ by $\ell b+HD$. The difference is affine in $D$, and there is a strict contradiction at $D=(x_0-\ell b)/H,(Y_*+\ell b)/(1-H)$.\par
{\sffamily\bfseries\color{accent} Separating the minimum.} For $B\ge.50$ take $b=B$. Use $t,h,P,\bar\pi,x',S,\zeta,R(t)$ and the bounds of G.1.1. Here $X',Y'$ are eight-sums conditioned on containing and avoiding the minimum, respectively. Use $U=F_2$ and $I=F_3(z)$ from G.1.3, so\par
\eqblock{U=\zeta D-x'-R(t)\le0,\qquad I=x'+X_z-\ell B-HD\le0,\qquad X_z=2zt-z^2\bar\pi/Q_0.}
Verify the positive lower bounds $t_0$ as in G.1.1. For each upper bound $t_1<1-B$ the mixed Cauchy inequality fails at $t_1$ with $y=.642+.08(B-.55)$, where $0<y<1$ and $y^2<1-H/\zeta$.\par
Assume $B_2\le TB$. The other 18 weights after centering are at least $-\alpha=-B(T+v\ell)$. Put $\theta=\ell B,\ \nu=G[D-(1+r)\ell B^2]$. Use $J=F_4(c,d)\le0$ from G.1.3 with $W=8M/r$ and third moment coefficient $(18-16)/(18-2)=1/8$ for the 18 remaining labels.\par
For $.50\le B\le.64$ take $T=1$ and use the following table.\par
\par\noindent\makebox[\linewidth][c]{\small\renewcommand{\arraystretch}{1.23}\setlength{\tabcolsep}{5.5pt}\begin{adjustbox}{max width=.996\linewidth}\begin{tabular}{@{}llllll@{}}\toprule
$B$ & $t_0$ & $t_1$ & $c$ & $d$ & $z$\\\midrule
$[.50,.56]$ & $.465-.568B$ & $.20$ & $.87$ & $.95$ & $.95$\\
$[.56,.60]$ & $.465-.568B$ & $.18$ & $.90$ & $.95$ & $.80$\\
$[.60,.64]$ & $.493-.610B$ & $.16$ & $.90$ & $.95$ & $.82$\\
\bottomrule\end{tabular}\end{adjustbox}}\par
From $U,I\le0$ we get $x'\le\ell B+HD-X_z,\ D\le(\ell B+R(t)-X_z)/(\zeta-H)$. In $J$ insert first the upper bound on $x'$ and then that on $D$. Before the second substitution the coefficient of $D$, namely $G(3\theta-\alpha/8+2d)-(W+2c+2d)\ell H$, is strictly negative. The resulting lower bound is affine in $P$ and strictly positive at both endpoints.\par
{\sffamily\bfseries\color{accent} Large negative extreme.} Use the two-minimum estimate of G.1.2 with the following table to prove that $B\ge B_0$ implies $B_2<TB$. Take $H'$ equal to $1+\gamma(B/B_2-1)$ and use the other parameters for $(19,8)$.\par
\par\noindent\makebox[\linewidth][c]{\small\renewcommand{\arraystretch}{1.23}\setlength{\tabcolsep}{5.5pt}\begin{adjustbox}{max width=.996\linewidth}\begin{tabular}{@{}lllllll@{}}\toprule
$B_0$ & .64 & .65 & .66 & .67 & .69 & .70\\\midrule
$T$ & .76 & .71 & .665 & .625 & .56 & .54\\
$\gamma$ & 2.90 & 2.60 & 2.40 & 2.25 & 2.25 & 2.35\\
\bottomrule\end{tabular}\end{adjustbox}}\par
Set $u=\ell\alpha>(1-\ell)(M/r-v\ell B)$. We may thus use $A=F_0\le0$ from G.1.2, with $\Gamma=uL/\ell+v\ell\nu/u$.\par
In each row use the value of $T$ from the preceding table for the largest $B_0$ at most the left endpoint of the $B$-interval. Interpolate $t_0$ linearly between the specified values. Combine the necessary conditions to get\par
\eqblock{A+\rho J+\lambda_U U+\lambda_I I\le0.}
\par\noindent\makebox[\linewidth][c]{\small\renewcommand{\arraystretch}{1.23}\setlength{\tabcolsep}{5.5pt}\begin{adjustbox}{max width=.996\linewidth}\begin{tabular}{@{}lllllllll@{}}\toprule
$B$ & Endpoints of $t_0$ & $t_1$ & $c$ & $d$ & $z$ & $\rho$ & $\lambda_U$ & $\lambda_I$\\\midrule
$[.64,.65]$ & $.10680,.10079$ & .15 & .87 & .95 & .90 & .852 & .785 & 2.884\\
$[.65,.66]$ & $.10079,.09469$ & .15 & .87 & .95 & 1 & .352 & 0 & .70\\
$[.66,.67]$ & $.09469,.08851$ & .15 & .87 & .95 & 0 & .138 & 0 & 0\\
$[.67,.69]$ & $.08851,.07585$ & .15 & .87 & .95 & 0 & .137 & 0 & 0\\
$[.69,.70]$ & $.07585,.06729$ & .15 & .87 & .95 & 0 & .135 & 0 & 0\\
$[.70,.78]$ & $.06729,.01256$ & .15 & .90 & .80 & 0 & .1365 & 0 & 0\\
$[.78,.79]$ & $.012,.001$ & .13 & .90 & .80 & 0 & .1365 & 0 & 0\\
$[.79,.86]$ & $0,0$ & .13 & .90 & .68 & 0 & .1405 & 0 & 0\\
$[.86,1]$ & $0,0$ & $1-B$ & .90 & .80 & 0 & .132 & 0 & 0\\
\bottomrule\end{tabular}\end{adjustbox}}\par
The same two coefficient tests and substitutions as at the end of G.1.3 give a positive lower bound at both endpoints of $P$, a contradiction. This proves $ra>.50$.\par
\Needspace{6\baselineskip}\pdfbookmark[2]{G.3  The middle interval for (47,14)}{h261}\phantomsection\label{locG.3}\headthree{G.3\quad The middle interval for $(47,14)$}
From now on set $N=n,\ \mu=p$ and suppose (4.4) fails. Set $\eta$ equal to $1-v/r$ and use $\delta$ for $x-Q_0$. The general argument of Section 4.4 and \paperref{locI.4}{I.4} already excludes $B\le.648$ and $B\ge.685$. Take $.648\le B\le.685$ and write\par
\eqblock{ b=B-.648,\quad H=p+qv\ell/B,\quad D_0=(Q_0-\ell B)/H,\qquad
 D_1=1.6184+.53b .}
Again $D>D_0$. Put $\lambda=pQ_0$. We compare two second moment estimates on the same sample, deriving a lower bound on $\delta$ in terms of $D$. This will force each of the next two smallest entries to be sufficiently negative.\par
{\sffamily\bfseries\color{accent} Retaining $\delta$ in the spectral estimate.} In the notation of (E1) put $\sigma=\rho+\rho_2,\ h=.385-.60b$. As in the middle interval of Section~4.4 and \paperref{locI.4}{I.4}, $.55e_1<e\le e_1,\ e_1=\ell(1-B),\ z\ge z_*$. In (E1) replace $(z+\theta e)^2$ by the lower bound $2h\nu(z+\theta e)-h^2\nu^2$ to obtain\par
\eqblock{ z\le \bar z(D)=\frac{(1-\rho_2)e_1^2-2h\sigma\theta e_1+h^2\sigma\nu}{2h\sigma-\rho_2}.}
The denominator is positive and $(1-\rho_2)1.55e_1>2h\sigma\theta$, so the convex quadratic attains its maximum at $e_1$. Substitution of $D=D_1+w,\ w\ge0$ gives $z_*>\bar z(D)$ and hence $D<D_1$. From $\mathbb E[(Y'_+)^2]\le\ell x$ we also have the affine lower bound\par
\eqblock{ \delta\ge\delta_*(D)=[\nu+\theta^2-\bar z(D)]/\ell-Q_0 .\qquad\text{(E2)}}
This bound does not require a nonnegative right side.\par
{\sffamily\bfseries\color{accent} Preserving constraints from the entire population after deletion.} Let the three smallest entries be $-B_1,-B_2,-B_3$, with $B_1=B$. We prove\par
\eqblock{ B_2>L_2=.621+1.5b,\qquad B_3>L_3=.520+3b .}
Take $i=1,2$ successively. Assume $B_j\ge L_2$ for $j\le i$ but $B_{i+1}\le L_{i+1}$. From the remaining $M=n-i$ entries take a uniform $k$-set with sum $V$. Put\par
\eqblock{ S=\sum_{j\le i} B_j,\quad \theta_i=kS/M,\quad
 \nu_i=\frac{k(M-k)}{M(M-1)}
 (D-\sum_{j\le i}B_j^2-S^2/M),\quad u_i=\frac kM(L_{i+1}+S/M).}
As $u_i>(1-k/M)(B/r-S/M)$, both extremes are controlled. By (A),\par
\eqblock{ \mathbb E[(V_+)^2]\le C_i\Pr(V>0)+A_i\mathbb E V_+,}
where $\Gamma_i=Mu_i/(M-1)+\nu_i/(Mu_i)$,\par
$A_i=\Gamma_i+(M-2)\theta_i/(M-1)$,\par
and $C_i=\nu_i-\theta_i\Gamma_i+\theta_i^2/(M-1)$.\par
Write $\psi(t)=t^2-A_i t-C_i,\ \eta=1-v/r$. We claim that\par
\eqblock{ \psi(t)\le .34[(t-Q_0)^2+r(\eta t+B_j-Q_0)^2],\qquad t>0,\quad j\le i .\qquad\text{(E3)}}
Indeed $C_i>0,\ A_i>.12$, so this is immediate for $t\le.12$. Otherwise $\eta t+B_j-Q_0\ge .12\eta+L_2-Q_0>0$, and it suffices to replace $B_j$ by $L_2$. The right side minus the left then has positive leading coefficient and strictly negative discriminant.\par
The loss on replacing label $j$ is at most $B-B_j\le B-L_2\le.027$. We can therefore apply the following estimate with $b_*=.12$ and $\gamma=.34i$.\par
\Needspace{5\baselineskip}{\sffamily\bfseries\color{accent} Deletion estimate.} We give the argument with variable coefficients for use also in Sections~G.4--G.6. Take $\psi(t)=t^2-At-C$ such that $\mathbb E[\psi(V)\mathbf1_{\{V>0\}}]\le0$ for the sample avoiding the first $i$ labels. Let $\gamma_j\ge0$ for $1\le j\le i$, $\gamma=\sum_{j\le i}\gamma_j$ and $\epsilon=p-\Pr(F>0)>0$. Suppose $b_*\ge B-B_j$ for each $j$. For a positive sum $t$ of a sample containing $j$, assume\par
\eqblock{\psi(t)\le\begin{cases}
 \gamma_j(t-Q_0)^2,&0<t\le b_*,\\
 \gamma_j[(t-Q_0)^2+r(\eta t+B_j-Q_0)^2],&t>b_*.
 \end{cases}}
Then\par
\eqblock{p[Q_0^2-AQ_0-C+(1-\gamma)Q_0\delta]+(C+\gamma Q_0^2)\epsilon\le0.\qquad\text{(E4)}}
To prove this, write $S$ for the full random sample in this paragraph. Group the positive samples meeting $[i]$ by the events $I_j=\{F>0,\ \min(S\cap[i])=j\}$, understood to require $S\cap[i]\ne\varnothing$. Fix $j$. On $j\in S$ exchange $j$ for a uniform unused label, giving sum $F'_j$. Conditional only on $j\in S$, the new sample is uniform among those avoiding $j$, since each has $k$ preimages. Given $S$, its mean sum is $\eta F+B_j$. When $F>b_*$ the new sum is positive. Put $H_+(t)=(t-Q_0)^2\mathbf1_{\{t>0\}}$. Jensen's inequality on this last range, followed by enlargement of each nonnegative term, gives\par
\eqblock{\begin{aligned}
 \mathbb E[\mathbf1_{I_j}\psi(F)]
 &\le\gamma_j\big\{\mathbb E[\mathbf1_{\{j\in S\}} H_+(F)]
 +r p\,\mathbb E[H_+(F'_j)\mid j\in S]\big\}\\
 &=\gamma_j\mathbb E H_+(F).
\end{aligned}}
The equality uses $rp=q$. Uniformity is used only after removing the restriction to $I_j$. Summing over $j$ retains the full factor $\gamma$ even if the enlarged families overlap. Samples avoiding $[i]$ contribute at most zero by hypothesis. Now $\mathbb E F_+=pQ_0$ and $\mathbb E F_+^2=pQ_0(Q_0+\delta)$ give $\mathbb E H_+(F)=pQ_0\delta-Q_0^2\epsilon$. Expanding $\mathbb E[\psi(F)\mathbf1_{\{F>0\}}]\le\gamma\mathbb E H_+(F)$ proves (E4).\par
In the present application take $A=A_i,\ C=C_i,\ \gamma_j=.34$. By (E3) and the small-$t$ estimate, (E4) holds with $C_i+\gamma Q_0^2>0$ and $1-\gamma>0$.\par
Hence $Q_0^2+(1-.34i)Q_0\,\delta_*(D)-A_i Q_0-C_i<0$. Yet the left side is strictly positive at both $D=D_0,D_1$. For fixed $t$ the difference between the two sides of (E3) is also affine in $D$, so these two endpoints suffice for all the checks. For $i=2$ set $B_2=L_2+w(B-L_2)$ and let $0\le w\le1$. This proves the required bounds on the three smallest weights and the sum of squares.\par
\Needspace{10\baselineskip}\pdfbookmark[3]{Lemma G.1. Three negative weights}{h262}\phantomsection\label{locG.count}
The bounds just proved give $B_1+B_2+B_3>1.789$ for $(47,14)$.
The next lemma therefore excludes the remaining interval for this pair.
It also applies to the three negative entries in G.4--G.6. Its notation
is local.\par
\noindent\markid{G.1}{threeNeg}{\sffamily\bfseries\color{accent} Lemma G.1 (Three negative weights).}
Let $(n,k)$ be $(47,14)$, $(37,11)$ or $(27,8)$. Suppose a zero-sum population is normalized by
$\mathbb E F_+=\lambda=p(n-k)/(n-1)$, where $F$ is a uniform $k$-sum and $p=k/n$.
If three weights $-B_i\le0$ satisfy
\eqblock{S=\sum_{i=1}^3 B_i\ge S_0,\qquad
 S_0=\begin{cases}1.60& k=8,\\1.595& k=11,14,\end{cases}}
then $\Pr(F>0)\ge p$. 

\emph{Proof.}
Put $M=n-3$, $\mu=kS/M$ and
$p_j=\binom{M}{k-j}/\binom nk$ for $j=0,1$.
Divide the following conditional sums by $\mu$.
Let $V$ be the normalized sum of a uniform $k$-set of the remaining $M$ labels.
Replace a uniform member of this set by $-B_i$ to obtain a normalized sum $Z_i$.
Write
\eqblock{\begin{aligned}
 d&=(k-1)/k,&
 R&=d(M-k+1)/(M-k),&
 A&=M/k-3d,\\
 g&=\Pr(V>0),&
 q_i&=\Pr(Z_i>0),&
 z_i&=\mathbb E(Z_i)_+.
\end{aligned}}
Then $\mathbb EV=1$, $\mathbb E Z_i=-m_i=d-B_i/\mu$,
$\sum_i m_i=A$ and $\operatorname{Var}(Z_i)=RT$ for $T=\operatorname{Var}(V)$.
Suppose $\Pr(F>0)<p$. Counting sets meeting the three labels at most once gives
\eqblock{\sum_i q_i<K(g)=\frac{p-p_0g}{p_1},\qquad
 \lambda\ge\mu\left(p_0+p_1\sum_i z_i\right).}
Here $\mathbb E[Z_i\mid V]=dV-B_i/\mu$. Since $z_i\ge\mathbb E[Z_i\mathbf1_{V>0}]\ge d-(B_i/\mu)g$,
\eqblock{G=\frac{p_0k/M+3p_1(k-1)/M-\lambda/S_0}{p_1}\le g<H=p/p_0.}
Cantelli's inequality gives $T\ge(1-g)/g>0$.

Set $c=(k-1)(M-k)/(M(M-1))$, $f=(k-1)/(M-1)$, $L=1-f-c$,
$D(g)=3c-K(g)$ and $h=c\sqrt{L(1-c)}$.
For reference, substitution of the three pairs gives
\eqblock{\begin{gathered}
 0<G<H<1,\quad A>0,\quad L>\max\{2f^2,2f(1-f)\},\\ .20<c<.21,\quad
 K(G)<.39,\quad 0<2c-K(G)<.03,\\
 D(g)(1-g)>.064,\quad D(g)/g>.31,\quad cLA^2/R<.016,\quad hA/d<.055,\\
 d(1-c)D(G)>h(A+d)+.0001.
\end{gathered}}
The file \texttt{unified/G/three.py} checks these substitutions in rational arithmetic. Only endpoints are needed since $D(g)(1-g)$ is concave and $D(g)/g$ increases
by $3cp_1<p$. Comparisons involving $h$ follow by squaring positive quantities.

{\sffamily\bfseries\color{accent} Eliminating the variance.} For a uniform $(k-1)$-sum $Z$ on $M$ labels, with any fixed shift, write
$\theta=\mathbb E Z$. Inequality (1) in Section~3.2 gives
\eqblock{c\,\mathbb E Z_+^2\le (\mathbb E Z_+)^2-f\theta\,\mathbb E Z_+.}
It applies because $2\le k-1\le M/2$. Use this for both $Z_i$ and $-Z_i$.
Since $\mathbb E(Z_i)_-=z_i+m_i$ and $z_i^2\le q_i\mathbb E(Z_i)_+^2$, we obtain
\eqblock{cRT\le Lm_i^2+2z_i(z_i+m_i),\qquad
 (c-q_i)z_i\le fm_iq_i.}
For $m_i<0$ we have $z_i>0$ and hence $q_i\ge c$.
For $m_i\ge0$ we claim $q_i\ge c-bm_i$, where $b=\sqrt{cL/(RT)}$.
Otherwise $m_i<c/b$ and $z_i\le f(c/b-m_i)$.
The resulting upper bound for $cRT$ is a strictly convex quadratic in $m_i$,
with larger endpoint value $L(c/b)^2=cRT$ at $c/b$, a contradiction.

If all $m_i\ge0$, then $D(g)<bA$ and
\eqblock{.064\cdot .31<D(g)^2(1-g)/g\le D(g)^2T<cLA^2/R<.016,}
which is impossible. Since $K(G)<2c$, exactly one $m_i$ is negative,
say $m_3=-u$ with $0<u\le d$. Write $q=q_3\ge c$ and $B=2c-K(g)>0$.
Using the preceding bounds on $q_1+q_2$ and Cauchy--Schwarz for the covariance of
$Z_3$ and $\mathbf1_{Z_3>0}$ gives
\eqblock{(B+q)\sqrt{RT}<\sqrt{cL}(A+u),\qquad
 d(1-g)+u(g-q)\le z_3-uq\le\sqrt{RTq(1-q)}.}
Eliminating $T$, we obtain
\eqblock{[d(1-g)+u(g-q)](B+q)<\sqrt{cLq(1-q)}(A+u).}
Both sides are affine in $u$. At $u=0$, $(B+q)/\sqrt{q(1-q)}$ is increasing
for $q\ge c$ since $B<c$ follows from $K(g)>q\ge c$ and the derivative has the sign of $q-(1-2q)B$. Taking $q=c$ gives the opposite inequality by
$d(1-g)D(g)>hA$.
At $u=d$, replace $B$ by the smaller $B_0=2c-K(G)$.
The function $(B_0+q)\sqrt{(1-q)/q}$ increases for $c\le q\le K(G)$
since its derivative has the sign of $q(1-2q)-B_0$, positive at $.20$ and $.39$ and hence on the whole interval by concavity. At $q=c$ the reverse inequality follows from
$d(1-c)D(G)>h(A+d)$. This proves the count. $\square$
\Needspace{6\baselineskip}\pdfbookmark[2]{G.4  Extreme weights in the main population (37,11)}{h263}\phantomsection\label{locG.4}\headthree{G.4\quad Extreme weights in the main population $(37,11)$}
We treat the small negative extremes for both $(37,11)$ and $(27,8)$ by the same argument. One further application will restrict every negative weight in G.6.\par
\Needspace{4\baselineskip}\pdfbookmark[3]{Conditioning on a negative label}{h264}\headfour{Conditioning on a negative label}
Fix any weight $-b<0$. Assume $B,ra_0\le R$, so with $H=p+qv\ell/R$ the full exchange bound gives $Q_0<x\le\ell R+HD$. The first four rows below exclude $b=B$ under the indicated bounds. The last row excludes any label in the indicated range.\par
\begin{center}\small
\begin{tabular}{@{}llll@{}}\toprule
$(n,k)$ & $R$ & $b$ & $d$\\\midrule
$(37,11)$ & $.52$ & $[.20,.52]$ & $0$\\
$(37,11)$ & $b$ & $[.52,.644]$ & $b-.28$\\
$(27,8)$ & $.50$ & $[.2896,.50]$ & $0$\\
$(27,8)$ & $b$ & $[.50,.605]$ & $b-.28$\\
$(27,8)$ & $.68$ & $[.375,.540]$ & $b-.28$\\
\bottomrule\end{tabular}\end{center}
Let $X,Y$ be the conditional sums including and excluding the label. Write $\theta=\ell b,\ t=\mathbb E X_+/Q_0,\ \pi=\Pr(X>0)$ and $t_0=s-b/r>0$. Replacing a uniform member of a sample for $Y$ by $-b$ gives $Q_0t\ge(1-v)\ell(1-t)-b\Pr(Y>0)$. Since $\pi+r\Pr(Y>0)<1$,\par
\eqblock{u=t-\theta\pi/Q_0\ge t_0,\qquad
 Q_0(x-Q_0)\ge \mathbb E[\mathbf1_{X>0}((X-Q_0)^2+r(\eta X+b-Q_0)_+^2)].}
Here $u\ge t_0>0$ implies $\pi>0$. For the second inequality use $\mathbb E[(F-Q_0)^2\mathbf1_{F>0}]<pQ_0(x-Q_0)$ and bound the contribution avoiding the label from below by $q\mathbb E(Y-Q_0)_+^2$. Exchanging $-b$ for a uniform unused label gives conditional mean $\eta X+b$. Jensen's inequality proves the claim.\par
Put $h'=\theta\pi/(Q_0u)>0$. Then $t=(1+h')u$ and $\mathbb E(X\mid X>0)=\theta(1+h')/h'$. Use the $d$ of the table. Using $(y_+)^2\ge2dy-d^2$ and Cauchy--Schwarz gives\par
\eqblock{ x-Q_0\ge u\,c(h'),\quad
 c(h)=\frac h\theta\left[(z_h-Q_0)^2+rd\big(2(\eta z_h+b-Q_0)-d\big)\right],\quad
 z_h=\theta(1+h)/h.}
At $h=0$ define $hc(h)$ by continuity to be $\theta$. For $d=0$ the product $hc(h)$ is nonnegative by inspection. For $d>0$ it is strictly positive on $[0,1]$. In both cases we verify\par
\eqblock{ (\theta-Q_0)^2+rd(2(\eta\theta+b-Q_0)-d)>\theta^2 .}
The latter inequality shows that $c(h)$ increases for $h\ge1$. Thus, on taking $h=\min(h',1)$, we obtain\par
\eqblock{ D\ge\frac{Q_0+c(h)t_0-\ell R}H,\quad
 t\ge(1+h)t_0,\quad
 \mathbb E X_+^2\ge \theta Q_0 t_0(1+h)^2/h .}
The last bound follows from Cauchy--Schwarz and the fact that $(1+h)^2/h$ increases for $h\ge1$.\par
Apply (E1) of Section~4.4 to $Y$. Scaling by $h$ and using $\ell x=\mathbb E Y_+^2+\mathbb E X_+^2/r$ gives\par
\eqblock{\begin{aligned}
 hD&=[(Q_0-\ell R)h+hc(h)t_0]/H+w,\\
 V&=h\operatorname{Var}(Y)=G[hD-(1+r)\ell b^2h],\\
 e&=\mathbb E Y_-\le e_*=\ell[1-b-(1+h)t_0],\\
 Z&=h\mathbb E Y_-^2\ge Z_*=V+h\theta^2-\ell(\ell Rh+HhD)+(1+h)^2\ell t_0\theta.
\end{aligned}}
Here $w\ge0$. The required projection inequality is\par
\eqblock{ (\rho+\rho_2)(Z+h\theta e)^2\le V[(1-\rho_2)he^2+\rho_2Z].}
In each row we verify $V,Z_*>0$, $2(\rho+\rho_2)Z_*>\rho_2 V$ and $(1-\rho_2)V>(\rho+\rho_2)h\theta^2$. The left side minus the right side thus increases in $Z$ and is concave in $e$. It is strictly positive at $Z=Z_*$ for both $e=0,e_*$, a contradiction. The 52 rational sign checks in \texttt{unified/G/common.py} bisect the $b,h$ rectangle when needed and use coefficients in $w\ge0$.\par
This proves $ra_0>\max(B,.52)$ for $(37,11)$ when $B\le.644$, and $ra_0>\max(B,.50)$ for $(27,8)$ when $B\le.605$. Indeed, take $b=B$ in the first four rows. Below the respective lower endpoints $.20,.2896$, the bound $D\le nBR/r$ from $(w_i+B)(R/r-w_i)\ge0$ already contradicts $Q_0<\ell R+HD$ with $R=.52,.50$, respectively.\par
\Needspace{4\baselineskip}\pdfbookmark[3]{.644 <= B <= .715}{h266}\headfour{$.644\le B\le.715$}
For $B\ge.715$ use the final interval argument of Section~4.4 and \paperref{locI.4}{I.4} with $T\le285/715$. On the remaining interval suppose $ra_0\le B$. Apply the successive deletion argument for $(47,14)$ with the following parameters.\par
\eqblock{ b=B-.644,\quad D_1=1.663+.70b,\quad h=.377-.75b,\quad
 L_2=.585+b,\quad L_3=.366+b.}
Inequalities (E1), (E2) and $D_0<D<D_1$ still hold. In (E3) use $.33$ in place of $.34$ and take $b_*=.16$. We have $.16\eta+L_2-Q_0>0$ and $B-L_2=.059<.16$. With $\gamma=.33i$ the contradiction to (E4) is $Q_0^2+(1-.33i)Q_0\delta_*(D)-A_iQ_0-C_i>0$. The radius comparison here requires $u_i>(1-k/M)(.205-S/M)$. Thus we use this argument to deduce $B_2>L_2,\ B_3>L_3$ only after proving the following bound on the maximum.\par
{\sffamily\bfseries\color{accent} Bounding the maximum under the first normalization.} Suppose $.205\le a_0\le B/r$ and write $a=a_0$ in this paragraph. Denote the conditional sums for samples containing and avoiding the maximum by $X,Y$, respectively. Put\par
\eqblock{ \beta=\Pr(X<0),\quad g=\Pr(Y>0),\quad e_X=\mathbb E X_-,\quad
 m=\mathbb E(Y\mid Y>0).}
The event defining $g$ is the one defining $\gout$ in Section~4.
Here $e_X=a\estar$ since we have kept the first scale.
The means of $X,Y$ are $Q_0a,-\ell a$ and their variances are\par
$\nu_X=jQ_0[D-(1+r)\ell a^2],\ \nu_Y=G[D-(1+r)\ell a^2]$.\par
The unconditional expectation of the positive part and the exchange of the maximum in \paperref{locE.3.2}{Appendix~E Section~3.2} give\par
\eqblock{ mg=\ell(1-a)-e_X/r,\qquad
 a\beta+\eta e_X\le mg+\ell a,\qquad g<\beta/r.}
Here $g>0$ also follows from the upper bound on $e_X$ below and $a\le B/r<1-\ell$. Using $\eta+1/r=1/Q_0$ gives\par
\eqblock{ e_X\le Q_0(\ell-a\beta),\qquad
 (m+\ell a-a)\beta>Q_0(1-\ell-a)>0 .}
For $Y$ use the exchange radius $H_Y=\ell(B-v\ell a)$. Since $a\le B/r$ we have $H_Y\ge(1-\ell)(1+v\ell)a$. Put\par
\eqblock{ A=H_YL/\ell+v\ell\nu_Y/H_Y+(1+vL)\ell a,\qquad
 W=\frac12\left(A+\frac{A^2+4\nu_Y}{2t}+\frac t2\right),\quad t=1.2 .}
By (A) and Cauchy--Schwarz, $(m+\ell a)^2\le\nu_Y+A(m+\ell a)$. The arithmetic--geometric mean inequality then gives $m+\ell a\le W$. Thus\par
\eqblock{ \beta\ge\beta_*=\frac{Q_0(1-\ell-a)}{W-a},\quad
 0\le e_X\le e_*=Q_0(\ell-a\beta_*).}
For $X$ use the exchange radius $H_X=\ell(1+v\ell)B$. It is at least as large as both $(1-s)(1+v\ell)a$ and $s(B-v\ell a)$. Put $K=H_X L/\ell+v\ell\nu_X/H_X-vLQ_0a$. By (A-) and (1),\par
\eqblock{ \nu_X\beta-K(Q_0a\beta+e_X)-Q_0a e_X-e_X(e_X+jQ_0a)/C\le0 .}
But $\nu_X-KQ_0a>0,\ K+Q_0a>0$, and the left side is already strictly positive after substituting $\beta_*,e_*$. The sign checks use only $a=.205+(B/r-.205)w,\ D=D_0+(D_1-D_0)y$ with $0\le w,y\le1$. This proves the upper bound on the maximum.\par
We conclude that $B_1+B_2+B_3>.644+.585+.366=1.595$. \paperref{threeNeg}{Lemma~G.1} gives the contradiction.\par
\Needspace{6\baselineskip}\pdfbookmark[2]{G.5  Extreme weights and restrictions on negative entries for (27,8)}{h268}\phantomsection\label{locG.5}\headthree{G.5\quad Extreme weights and restrictions on negative entries for $(27,8)$}
For $B\le.605$ apply G.4. Assume $ra_0\le B$ and $B\ge.605$. We will rule out $B\ge.68$ and derive bounds on the rest of this interval.\par
{\sffamily\bfseries\color{accent} Bounds on the sum of squares and the maximum.} For $.605\le B\le.75$ put\par
\eqblock{ h=.380-.75(B-.64),\qquad
 D_1=1.748+u(B-.65)^2,\qquad
 u=\begin{cases}12,&B\le.68,\\8.6,&B\ge.68.\end{cases}}
Either value can be used at the common endpoint. Applying the proof of (E1) and (E2) in the successive deletion argument for $(47,14)$ gives $D_0<D<D_1$ and $\delta\ge\delta_*(D)$, where $D_0=(Q_0-\ell B)/H$. The breakpoints for the sign checks are $.605,.625,.68,.71,.75$. On the first two intervals $D_1<1.78$, and on the last two $D_1<1.85$. Next apply the proof of the upper bound on the maximum under the first normalization for $(37,11)$, using $t=1.3$ and replacing $.205$ by\par
\eqblock{ a_*=
 \begin{cases}
 .2+.65(B-.6),&.605\le B\le.68,\\
 .239+.90(B-.68),&.68\le B\le.71 .
 \end{cases}}
We pair each upper bound with the corresponding deletion parameters below. In particular, at $B=.68$ the deletion argument for the second interval uses $a_*=.239$. On both intervals we verify $a_0<a_*$. For $.71\le B\le.75$ we need only $a_0\le a_*=B/r$.\par
{\sffamily\bfseries\color{accent} Two successive deletions.} For $.68\le B\le.75$, in each row of the following table we have $B_2>L_2,B_3>L_3$. The columns $c_1,c_2$ give the coefficients on the right side of (E3) for $i=1,2$, respectively.\par
\par\noindent\makebox[\linewidth][c]{\small\renewcommand{\arraystretch}{1.23}\setlength{\tabcolsep}{5.5pt}\begin{adjustbox}{max width=.996\linewidth}\begin{tabular}{@{}lllll@{}}\toprule
$B$ & $L_2$ & $L_3$ & $c_1$ & $c_2$\\\midrule
$[.68,.71]$ & $.615+1.67(B-.68)$ & $.348+3(B-.68)$ & $.325$ & $.325$\\
$[.71,.75]$ & $.648+1.45(B-.70)$ & $.461+.8(B-.70)$ & $.325$ & $.344$\\
\bottomrule\end{tabular}\end{adjustbox}}\par
Use the notation and proof of the successive deletion argument for $(47,14)$. In the radius comparison substitute $a_*$ for $B/r$. At step $i$ replace each $B_j$ by a common lower bound, namely $L'_1=B$ for the first step and $L'_2=L_2$ for the second. Use $.30$ as the breakpoint. Specifically, we verify\par
\eqblock{ C_i>-.06,\quad A_i>.30,\quad B-L_2<.30,\quad .30\eta+L_2-Q_0>0 .}
For $0<t\le.30$ we have $\psi(t)\le.06<.325(Q_0-.30)^2\le c_i(t-Q_0)^2$, so the original sample alone suffices. For $t>.30$, replacing any selected label among the first $i$ by a uniformly chosen unused label still gives a positive sum. In (E3), after substituting $L'_i$ for $B_j$, the right side minus the left side is a quadratic with positive leading coefficient and negative discriminant.\par
Here $C_i$ may be negative. Use (E4) in \paperref{locG.3}{Section~G.3} with $b_*=.30$, common coefficient $c_i$ for all $i$ groups and hence $\gamma=i c_i$. The deficit has coefficient $C_i+i c_i Q_0^2>0$. Since $1-i c_i>0$, (E2) gives\par
\eqblock{ Q_0^2+(1-i c_i)Q_0\delta_*(D)-A_iQ_0-C_i<0.}
The reverse inequality holds at $D_0,D_1$. Hence $S=B_1+B_2+B_3>.68+.615+.348>1.60$, contradicting \paperref{threeNeg}{Lemma~G.1}. For $B\ge.75$ the final argument of \paperref{locI.4}{I.4} has $T=e/\theta\le1/3$, and $W_0(T)>T(T+L)/C_o$ contradicts (1).\par
\Needspace{6\baselineskip}\pdfbookmark[2]{G.6  The middle interval for the main population (27,8)}{h272}\phantomsection\label{locG.6}\headthree{G.6\quad The middle interval for the main population $(27,8)$}
Use the first normalization $\mathbb E F_+=pQ_0$ and assume $\Pr(F>0)<p,\ ra_0\le B$ and $.605\le B\le.68$. Keep the notation from the normalization argument, in particular\par
\eqblock{ H=p+qv\ell/B,\qquad D_0=(Q_0-\ell B)/H,\qquad
 \delta=\mathbb E F_+^2/(pQ_0)-Q_0\le \ell B+HD-Q_0.}
Section~G.5 gives $D_0<D<1.78$ and $a_0<a_*=.2+.65(B-.6)$. By the last row of G.4 every negative magnitude lies outside $[u_0,u_1]=[.375,.540]$. List the weights below $-u_1$ as $-B_1=-B\le\cdots\le -B_m$. We have $m\ge1$. If $m\ge3$, then $B_1+B_2+B_3>.605+2\cdot.54>1.60$, contradicting \paperref{threeNeg}{Lemma~G.1}. Thus $m=1$ or $2$.\par
\Needspace{4\baselineskip}\pdfbookmark[3]{Improving the lower bound on delta by conditioning on label m}{h273}\headfour{Improving the lower bound on $\delta$ by conditioning on label $m$}
Take $b=B_m$. For the conditional sums $X,Y$ of samples containing and avoiding this label, respectively, use the insertion argument of G.4. Set\par
\eqblock{ \theta=\ell b,\quad \nu=G[D-(1+r)\ell b^2],\quad
 t=\mathbb E X_+/Q_0,\quad \pi=\Pr(X>0),\quad t_0=(s-b/r)_+ .}
Write $e=\mathbb E Y_-$, $z=\mathbb E Y_-^2$. When $t_0>0$, insertion gives $t\ge t_0+b\pi/r>t_0$, so $\mathbb E X_+^2\ge Q_0\theta t^2/(t-t_0)$. Put $y=\min(t/t_0,2)-1$ in this case and $y=1$ if $t_0=0$. Since $u^2/(u-1)$ decreases up to $2$ and increases thereafter for $u>1$, we have\par
\eqblock{
 0<y\le1,\quad e\le e_1-\ell t_0y,\quad e_1=\ell(1-b-t_0),\quad
 \mathbb E X_+^2\ge Q_0\theta t_0(2+y+1/y).}
By the full exchange bound, $z\ge z_0=\nu+\theta^2-\ell(\ell B+HD)$. Set $e_0=.55e_1,\ e_2=e_1-\ell t_0$. We verify $e_1,\nu>0$ and $z_0>e_0(e_0+L\theta)/C_o$, so (1) gives $e>e_0$. Put $h=.385-.62(b-.6),\ \sigma=\rho+\rho_2$. As in (E2), use the tangent at $h\nu$ to bound $(z+\theta e)^2$ in (E1) and obtain\par
\eqblock{ z\le Z(e)=\frac{(1-\rho_2)e^2-2h\sigma\theta e+h^2\sigma\nu}{2h\sigma-\rho_2}.}
The denominator is positive and $(1-\rho_2)(e_2+e_0)>2h\sigma\theta$, so the maximum on $[e_0,e_1-\ell t_0 y]$ occurs at its upper endpoint. For $t_0>0$ we further verify\par
\eqblock{(1-\rho_2)(e_1+e_2)-2h\sigma\theta>1.7225\theta(2h\sigma-\rho_2).}
This bounds the secant slope from $e_1-\ell t_0y$ to $e_1$ below by $1.7225\theta$. Thus $z\le Z(e_1)-1.7225\ell\theta t_0y$, also true when $t_0=0$. Using $\ell(Q_0+\delta)=\nu+\theta^2-z+\mathbb E X_+^2/r$ and $2.7225y+1/y\ge3.3$ gives a single bound\par
\eqblock{\delta\ge d_*=(\nu+\theta^2-Z(e_1))/\ell+5.3\theta t_0-Q_0.}
\Needspace{4\baselineskip}\pdfbookmark[3]{Using the upper bound on the maximum to control the exchange}{h274}\headfour{Using the upper bound on the maximum to control the exchange}
Put $M=n-m,\ P=k/M,\ S=\sum_{i\le m} B_i,\ \mu=PS$ and write\par
\eqblock{ \nu_m=\frac{P(M-k)}{M-1}\left(D-\sum_{i\le m}B_i^2-\frac{S^2}M\right),\qquad
 u=\max\{P(u_0+S/M),(1-P)(a_*-S/M)\}.}
For the sum of a sample avoiding the first $m$ labels, apply (A) with radius $u$. This is admissible since all remaining weights lie in $[-u_0,a_*]$. Write\par
\eqblock{ \Gamma=\frac M{M-1}u+\frac{\nu_m}{Mu},\quad
 A=\Gamma+\frac{M-2}{M-1}\mu,\quad C=\nu_m-\mu\Gamma+\frac{\mu^2}{M-1},
 \qquad \psi(t)=t^2-At-C.}
Take $(c_1,c_2,\lambda)=(.27,0,0)$ for $m=1$ and $(.20,.29,.40)$ for $m=2$.\par
We verify $A>.25,\ C>0$. For each $j\le m$ use $T_j=7a_*-B_j$ as an upper bound on the sum of any sample containing label $j$. On $.25\le t\le T_j$ we have\par
\eqblock{ \psi(t)\le c_j\big[(t-Q_0)^2+r(\eta t+B_j-Q_0)^2\big],\qquad \eta=1-v/r .}
Indeed, the right side minus the left side has negative quadratic coefficient $c_j(1+r\eta^2)-1$. At $.25$ the difference is positive since $\psi(.25)<0$. Thus we need only verify $T_j>.25$ and the comparison at the right endpoint. We may discard samples with $0<t\le.25$ since $\psi(t)<0$.\par
For $t>.25$ the exchange of label $j$ decreases the sum by at most $B-B_j\le.14$. Apply the deletion estimate (E4) in \paperref{locG.3}{Section~G.3} with $i=m$, $b_* = .25$ and $\gamma=\sum_{j\le m}c_j=c_1+c_2$. The omitted term when $m=1$ is zero. Since $C+\gamma Q_0^2>0$, we obtain\par
\eqblock{ Q_0^2+(1-c_1-c_2)Q_0\delta-C-AQ_0<0.}
For both choices we verify\par
\eqblock{ Q_0^2+(1-c_1-c_2)Q_0d_*-C-AQ_0-\lambda(\ell B+HD-Q_0-d_*)>0 .}
Together with $d_*\le\delta\le\ell B+HD-Q_0$ and $\lambda\ge0$, this gives a contradiction.\par
\Needspace{4\baselineskip}\pdfbookmark[3]{Verification}{h275}\headfour{Verification}
At fixed $B,b$ and exchange radius the comparisons are affine in $D$. Use $D=D_0,1.78$ and check the two candidate radii separately. Keep $.54\le b\le B$ for $m=2$, and $b=B$ for $m=1$. The sign of $s-b/r$ changes at $b=sr$, so use the domains $b\le B\le sr$, $b\le sr\le B$ and $sr\le b\le B$, omitting the middle one for $m=1$. At each $B$ map the allowed interval of $b$ affinely from $[0,1]$. All 197 sign checks in \texttt{unified/G/common.py} are strict. Together with G.4 and G.5 this proves (4.4) for $(27,8)$.\par
\clearpage\def\where{Appendix H\quad Bounds for the second largest weight}\phantomsection\label{appH}
\Needspace{6\baselineskip}\pdfbookmark[1]{Appendix H. Finite comparisons for the second largest weight}{h276}\headtwo{Appendix H\quad Finite comparisons for the second largest weight}
\Needspace{6\baselineskip}\pdfbookmark[2]{H.1 Conditioning on the two extreme labels}{h277}\phantomsection\label{locH.1}\headthree{H.1 Conditioning on the two extreme labels}
Start with \paperref{locJ.1}{J.1} for the moment inequalities and
the criterion for excluding a box. In H.1--H.4 we use its notation.
In particular $g=\gout$, $e=\estar$ and $\eta=\eta_{\star}$ refer to
the complete star comparison of Section~4. The minimum on this scale
is $-B=-\sigma$. The complement coefficients of \paperref{locI.1}{I.1}
include $\tau=.686$ for $(37,11)$ and $.672$ for $(27,8)$.\par
 The two subscripts record whether the sample contains the largest and the smallest weight, respectively. Write $X_{10},X_{11},Y_{00}$ for the corresponding conditional sample sums and put $\beta_{ij}=\Pr(X_{ij}<0)$ and $e_{ij}=\mathbb E(X_{ij})_-$. Draw a uniform sample containing both extremes and then draw $k$ labels uniformly from its complement. By permutation symmetry among the other $n-2$ labels, the second sum has the marginal distribution of $Y_{00}$. Restricting to failures of the first sample gives a lower bound on the joint probability of failure followed by success, by Lemma~4.1. Hence\par
\eqblock{ (\tau/r)\beta_{11}\le\Pr(Y_{00}>0)\le g/(1-\ell)<\beta/[r(1-\ell)].}
In the sample defining $X_{10}$, replace a uniformly chosen label other than the maximum by the minimum. The sum cannot increase, so $\beta_{11}\ge\beta_{10}$. Since $\beta=s\beta_{11}+(1-s)\beta_{10}$, we have $\beta\le\beta_{11}\le D_0\beta$ and $\beta_{10}\ge P_0\beta$. In all cases $P_0>0$.\par
Given $X_{10}=z<0$, the conditional mean of the sum after this replacement is $(1-\delta)z-B+\delta$. Thus $e_{11}\ge(1-\delta)e_{10}+(B-\delta)\beta_{10}$, and we always have $e_{11}\ge e_{10}$. Combining these bounds with $e=se_{11}+(1-s)e_{10}$ gives $e\ge c_0\beta$ and\par
\eqblock{ e_{11}\le E_{11}=e/s,\qquad e_{10}\le E_{10}=(e-c_0\beta)/(1-s\delta).}
Write $M=n-2$ and let $d_i=k-1,k-2$ for $i=10,11$, respectively. Set\par
\eqblock{ t_{10}=1+(k-1)(b-1)/M,\qquad t_{11}=(1-u)_+(n-k)/M.}
Both quantities are nonnegative upper bounds on the corresponding conditional means. Applying (1) to $-X_i$ gives the following bound, labeled {\small\ttfamily split} in the certificate.\par
\eqblock{x\le (1-s)R_{10}+sR_{11},\qquad
R_i=\frac{E_i(E_i+d_i t_i/(M-1))}{d_i(M-d_i-1)/(M(M-1))}.}
Now consider $Z=Y_{00}$. Write $\mu=L(B-1)$ and $\mu_-=L(u-1)$, where the subscript denotes the left endpoint of the interval. Put $f=k/(M-1)$ and $C_0=L(1-f)$. Then\par
\eqblock{\Pr(Z>0)\le\pi=\frac{\beta}{r(1-\ell)},\qquad
\mathbb E Z_+\le h=m\pi,\qquad
\operatorname{Var}(Z)\ge N_0=L(r-2v)f\,[\nu/G-(b-v\ell)^2L/\ell].}
For the variance bound, deleting the minimum reduces the centered sum of squares by $(B-v\ell)^2L/\ell$, and $b\ge v\ell$ on every interval used here. Apply (A-) to $Z$ with radius\par
$h_0=\max\{(1-L)(A-\mu_-/k),L(b+L(b-1)/k)\}$.\par
We have $Mh_0\ge kb+L(b-1)\ge\mu_-$ and $0\le\mu\Pr(Z<0)+\mathbb E Z_-=\mathbb E Z_+-\mu\Pr(Z>0)\le R=h+(-\mu_-)_+\pi$. Applying (1) to $-Z$ gives\par
\eqblock{\mu\mathbb E Z_-+\mathbb E Z_-^2
\le\frac{(h-\mu_-)[h-(1-f-C_0)\mu_-]}{C_0}.}
To see this, first write the right-hand side in terms of the actual positive-part expectation and the actual mean. Both factors are nonnegative and $1-f-C_0=(1-L)(1-f)>0$, so we can relax each factor separately. Provided the bracket on the left below is nonnegative, this gives the following bound, labeled {\small\ttfamily A0} in the certificate.\par
\eqblock{\left[1-\pi-\frac{R}{M h_0}\right]N_0
\le \left(\frac{M h_0-\mu_-}{M-1}\right)R+
\frac{(h-\mu_-)[h-(1-f-C_0)\mu_-]}{C_0}.}
Before using this row, the program replaces $m,\beta$ by their upper endpoints on the current interval and uses the lower bound $L(b+L(b-1)/k)>0$ for the radius to check that the bracket is strictly positive. We require $b>v\ell$ whenever this row is used to ensure that the sufficient condition applies.\par
We have three more necessary conditions. First, conditional on $X_{10}<0$, replace the maximum by a uniformly chosen unselected label other than the minimum. If the original sum is $z$, the conditional mean of the resulting $Y_{00}$ is $z-1+(B-z)/(n-k-1)$. Since $1-Bv/(r-v)>0$, taking negative parts gives\par
\eqblock{ h-\mu\ge\mathbb E Z_-\ge(1-Bv/(r-v))\beta_{10}\ge(1-Bv/(r-v))P_0\beta .}
We denote the nonnegative difference between the first and last expressions by {\small\ttfamily M}. Second, apply (1) to $Z,-Z$ separately, bound the positive-part expectation above by $h\ge\max(0,\mu)$, add the two inequalities and subtract the square of the mean. This gives\par
\eqblock{ \nu\le V(h):=G\left[\frac L\ell(B-v\ell)^2+
 \frac{2h(h-\mu)/C_0+(1/L-1)\mu^2}{L(r-2v)f}\right].}
The nonnegative quantity $V(h)-\nu$ is denoted by {\small\ttfamily V}. Finally, if $b\le1$, remove both extremes from the sample defining $X_{11}$ and replace them by a uniformly chosen pair of unselected labels. Given $X_{11}=z<0$, the conditional mean of the new sum is $(1-2v/r)z-1+B$. Hence $h-\mu\ge(1-B)\beta_{11}+(1-2v/r)e_{11}$. Using\par
\eqblock{ e_{11}\ge[(1-s)(B-\delta)\beta_{10}+(1-\delta)e]/(1-s\delta)}
and setting $\kappa=(1-2v/r)/(1-s\delta)$ and $t=\beta_{11}/\beta\in[1,D_0]$, we obtain\par
\eqblock{ T_t=h-\mu-\beta[(1-B)t+\kappa(B-\delta)(1-st)]-\kappa(1-\delta)e\ge0 .}
The certificate row {\small\ttfamily T} uses $t=1$ when $1-B-\kappa s(B-\delta)\ge0$ and $t=D_0$ when the sign is reversed. If $[u,b]$ straddles the point of sign change, we check both $t=1$ and $t=D_0$ on the entire rectangle.\par
\Needspace{6\baselineskip}\pdfbookmark[2]{H.2 Unstratified moment bounds and first-level projections}{h278}\phantomsection\label{locH.2}\headthree{H.2 Unstratified moment bounds and first-level projections}
Rows \texttt{z}, \texttt{x} and \texttt{Y} use $\ell+(m-r)\beta/r\ge\eta e$,
$e(e+jQ_0)/C\ge x$ and $D\nu+J\ge2m_cm-m_c^2$, respectively. These follow from the maximum exchange, (1) for $-X$ and $m^2\ge2m_cm-m_c^2$.
In row \texttt{NX} apply (A$-$) inside the star with $\operatorname{Var}X=jQ_0\nu/G$ to get
\eqblock{(h_xL/\ell-vLQ_0)(Q_0\beta+e)+Q_0e+x
\ge (jQ_0\nu/G)[\beta-v\ell(Q_0\beta+e)/h_x].}
For row \texttt{NY} replace a random label of an outside sample by the maximum. The conditional mean of $X$ is $1+(1-v)Y$. In the reverse exchange $X<0$ implies $Y<0$, so
\eqblock{(1-v)\mathbb E Y_-^2-\mathbb E Y_-=
 \mathbb E[-XY_-]\le \mathbb E[X_-Y_-]=e+\eta x.}
Using $\mathbb E Y_-=mg+\ell$ and $\mathbb E Y_+^2\le g(D\nu+J)$ gives
\eqblock{\nu\le(m\beta/r+\ell+e+\eta x)/(1-v)-\ell^2+(\beta/r)(D\nu+J).}
The projection rows use (P) from \paperref{locE.3.4}{Section~E.3.4}. To see why the relaxation in $\beta$ does not require $m<r$, take $c\ge0$ and set $f_c=\mathbf1_{X<0}+cX_-$. Write $h=\mathbf1_{Y>0}$. At every point of the support of $f_c$ we have $\mathcal U h=0$ by exchange and $\mathcal U\mathcal P h\ge\tau/r$ by the complement bound. Weighting these relations by $f_c\ge0$ and averaging replaces $\beta$ by $\mathbb E f_c=\beta+ce$ in the hypotheses of the operator argument. The squared norm after centering is the full variance of $f_c$. Apply the centered spectral bound of Section~3, choosing the directions $(X-Q_0)/\sqrt{\operatorname{Var}X}$ and $(Y+\ell)/\sqrt\nu$ on the first level. The respective projection coefficients are $-a_X,a_Y$, where\par
\eqblock{ a_X=\frac{\beta Q_0+e+c(Q_0 e+x)}{\sqrt{\operatorname{Var}X}},\qquad a_Y=\frac{(m+\ell)g}{\sqrt\nu}.}
Here $\nu>0$ since $g>0$ and $\mathbb E Y<0$. The operator that adds a label and its adjoint map each of the two distinguished directions to the other, up to a scalar. Thus the projections and the residuals contribute no cross terms. Bounding the product of the residual norms by the arithmetic--geometric mean inequality with parameter $\theta>0$ gives\par
\eqblock{ \tau(\beta+ce)\le r(1+\omega)g(\beta+ce)+\frac S{2\theta}
 \left[\theta^2\operatorname{Var}f_c+g(1-g)-(\theta a_X-a_Y)^2\right].}
Take $0<\alpha^2<G/(jQ_0)$ and $\alpha,\xi>0$. We use\par
\eqblock{ (\theta a_X-a_Y)^2\ge 2\xi[\theta\alpha(\beta Q_0+e+c(Q_0e+x))-(m+\ell)g]-\xi^2\nu.}
The right-hand side follows by completing the square in $\sqrt\nu(\theta a_X-a_Y)$. Using $g<\beta/r<1/2$ gives the nonnegative row\par
\eqblock{\begin{aligned}
 I={}&[(1+\omega)\beta-\tau](\beta+ce)\\
 &+\frac{S}{2\theta}\bigg[\theta^2\big(\beta+2ce+c^2x-(\beta+ce)^2\big)+\frac\beta r(1-\beta/r)\\
 &\hspace{32mm}-2\xi\left(\theta\alpha(\beta Q_0+e+c(Q_0e+x))-(m+\ell)\beta/r\right)+\xi^2\nu\bigg].
\end{aligned}}
The suffix of {\small\ttfamily i} records $(100c,100\theta,100\xi)$ in that order. We retain the actual values of $x,\nu$. Replace $-e^2$ by $-.12e+.0036$. In $A_c\beta e$, replace $\beta$ by the endpoint of the current interval that maximizes the term according to the sign of $A_c$, where $A_c=c(1+\omega-S\theta)$. We check that $1+\omega-S(\theta^2+1/r^2)/(2\theta)>0$.\par
\Needspace{6\baselineskip}\pdfbookmark[2]{H.3 Stronger bounds for (27,8)}{h279}\phantomsection\label{locH.3}\headthree{H.3 Stronger bounds for $(27,8)$}
Here $A=.27$ and $M=25$. We give the additional conditions used by \texttt{small27}.\par
{\sffamily\bfseries\color{accent} Convex bounds from an extremal population.} The $n-1$ weights other than the maximum lie in $[-b,A]$ and sum to $-1$. The expectation of a convex function of the sample sum is convex in the weights. Varying two interior weights with fixed sum, we may move one to the boundary without decreasing this expectation. Iterating leaves at most one interior weight. Set
\eqblock{ M'=n-1,\quad U=A+b,\quad q=\lfloor (M'A+1)/U\rfloor,\quad z=M'A+1-qU.}
Take $q$ copies of $-b$, one copy of $A-z$ and $M'-q-1$ copies of $A$. All intervals used here satisfy $q<M'$. For a sample of size $d$ let $S_d$ denote the sum. With probability\par
$\binom qi\binom1j\binom{M'-q-1}{d-i-j}/\binom{M'}d$ this sum equals $dA-iU-jz$. When values coincide, add their probabilities. Put $X'=1+S_{k-1},Y'=S_k$. Thus for $t\ge0$,\par
\eqblock{ e+t\beta\le\mathbb E(t-X')_+,\qquad
 x\le\mathbb E[(X'_-)^2],\qquad
 \beta+\eta e\le\ell+\mathbb E(Y'-t)_++t\beta/r.}
For \texttt{xh} and \texttt{x2} retain the original failure event. For \texttt{yh} use $\beta+\eta e\le\ell+mg$ and $mg\le\mathbb E(Y-t)_++tg$. The row \texttt{xsq} uses
\eqblock{ x+2te+t^2\beta\le \mathbb E(t-X)_+^2\le \mathbb E(t-X')_+^2.}
We take $t=0$ and $t\in(0,1)$ in the support of $X'$ for \texttt{xh} and \texttt{xsq}, and all positive support values of $Y'$ for \texttt{yh}. The suffix indexes this choice. Summing $(z_i+B-v\ell)(A+v\ell-z_i)\ge0$ gives the row \texttt{range}, namely $\nu\le G(n-1)(A+v\ell)(B-v\ell)$.\par
For each row {\small\ttfamily sk}, add the following term to the lower bound for $\mathbb E Y_-^3$.\par
\eqblock{(3-A)\left[\frac{(\nu/G+v\ell-(k-1)Ab)\beta-(b-A)(\beta+e)}{n-k}-\frac{x}{(n-k)^2}\right].}
Indeed, given a failing sample $S$ that contains the maximum, set $T=X_-$ and exchange the maximum for a uniformly chosen weight $W$ in the complement. Then $Z=Y_-=1+T-W\ge1-A+T$, with conditional mean $y=1+\eta T$. The identity $Z^3-y^3-3y^2(Z-y)=(Z-y)^2(Z+2y)$ gives a lower bound of $y^3+(3-A)\operatorname{Var}(W\mid S)$ on the conditional third moment. The sum of squares of all weights except the maximum is $\nu/G+v\ell$. The other $k-1$ selected weights sum to $-1-T$, and each satisfies $w_i^2\le (A-b)w_i+Ab$. Their sum of squares is therefore at most $(k-1)Ab+(b-A)(1+T)$. Since the mean of the complement is $T/(n-k)$, the stated correction follows. This term is affine in the pair $\beta,e$ and in the pair $\nu,x$ separately, so the endpoint argument still applies.\par
{\sffamily\bfseries\color{accent} Retaining both extremes.} When $\delta\le u\le b\le1$, the sum $X_{11}$ is the sum of six weights drawn uniformly from the remaining 25 plus $1-B$, and its mean is nonnegative. Adding $(1-B)/6$ to each of the 25 remaining weights gives a population with sum $19(1-B)/6\ge0$. By the induction hypothesis for $(25,6)$ in Section~2 and the absence of zero sums in a strict counterexample, $\beta_{11}\le19/25$. If $1-u\le\kappa s(u-\delta)$, the coefficient of $\beta_{11}$ in $(1-B)\beta_{11}+\kappa(B-\delta)(\beta-s\beta_{11})$ is nonpositive throughout $[u,b]$. Substituting $19/25$ for $\beta_{11}$ therefore gives a valid lower bound on this expression. This is row {\small\ttfamily T2}.\par
\Needspace{8\baselineskip}\headfour{Fourth-moment bounds outside the star}
We continue with $(n,k)=(27,8)$. After removing the maximum, set $N=n-1=26,\ z_i=w_i+1/N$ and $P_j=\sum z_i^j,\ Z=Y+\ell,\ q_i=\binom ki/\binom Ni$. Then $P_1=0,\ P_2=\nu/G$. In the fourth-power expansion, group the terms according to the number $1,2,3,4$ of distinct indices. Before multiplication by inclusion probabilities, their respective sums are
\eqblock{P_4,\qquad 3P_2^2-7P_4,\qquad 12P_4-6P_2^2,\qquad 3P_2^2-6P_4.}
The second group equals $4\sum_{i\ne j}z_i^3z_j+3\sum_{i\ne j}z_i^2z_j^2$, and the third equals $6\sum_i z_i^2(2z_i^2-P_2)$. The last group then follows from $P_1^4=0$. Multiplying each group by the corresponding $q_i$ and summing gives
\eqblock{\begin{aligned}
 \mathbb E Z^4&=c_4P_4+c_{22}P_2^2,\\
 c_4&=q_1-7q_2+12q_3-6q_4=-486/7475,\\
 c_{22}&=3(q_2-2q_3+q_4)=1071/7475 .
\end{aligned}}
Write $R=\max\{b-v\ell,A+v\ell\}$. Using $P_4\le R^2P_2$, $\nu^2\ge2w\nu-w^2$ and the third-moment expansion of \paperref{locJ.1}{J.1} gives, for arbitrary $w,t$,
\eqblock{\begin{aligned}
 \mathbb E Z^4&\ge L_4=c_4R^2\nu/G+c_{22}(2w\nu-w^2)/G^2,\\
 \mathbb E Z^3&\ge L_3=\frac{N-2k}{N-2}\left[(2t-b+v\ell)\nu-GNt^2(b-v\ell)\right].
\end{aligned}}
In this paragraph set $d=m_c,U=kA,V=kb,W=D(m)\nu+J(m)$. For $i=2,3,4$ we have $\mathbb E Y_+^i\le A_i$, where
\eqblock{\begin{aligned}
 A_2&=\beta W/r,\\
 A_3&=(\beta/r)[(U+2d)W-(2Ud+d^2)m+Ud^2],\\
 A_4&=(\beta/r)[(U^2+2Ud+3d^2)(W-2dm+d^2)+4d^3m-3d^4].
\end{aligned}}
The first two bounds are in \paperref{locJ.1}{J.1}. For the third apply
$y^4-4d^3y+3d^4=(y-d)^2(y^2+2dy+3d^2)$ on $[0,U]$ with the last factor bounded by $U^2+2Ud+3d^2$. Since the resulting conditional bound is nonnegative, replace $g$ by $\beta/r$.\par
Take $h>0$. For $0\le y\le V$, expanding $y(V-y)(y-h)^2\ge0$ gives $y^4\le(V+2h)y^3-(2Vh+h^2)y^2+Vh^2y$. Apply this bound to $Y_-$ and substitute $\mathbb E Y_-^3=\mathbb E Y_+^3-\mathbb E Y^3$, $\mathbb E Y_-^2=\nu+\ell^2-\mathbb E Y_+^2$ and $\mathbb E Y_-=\ell+gm$. Rearrangement yields the necessary condition
\eqblock{
 \begin{aligned}
 0\le {}&A_4+(V+2h)(A_3+3\ell\nu+\ell^3)-(2Vh+h^2)(\nu+\ell^2-A_2)\\
 &+Vh^2(\ell+m\beta/r)-L_4-(V+2h-4\ell)L_3-6\ell^2\nu-\ell^4 .
 \end{aligned}
}
\par
Here $\mathbb E Y^3=\mathbb E Z^3-3\ell\nu-\ell^3$ and $\mathbb E Y^4=\mathbb E Z^4-4\ell\mathbb E Z^3+6\ell^2\nu+\ell^4$. Combine these identities before using $L_3$, since the combined coefficient of $\mathbb E Z^3$ is $-(V+2h-4\ell)<0$. The program uses rows {\small\ttfamily four} and {\small\ttfamily four2} with $(h,t,w)$ equal to $(1.4,.20,.60)$ and $(1.2,.17,.55)$, respectively. Once the box endpoints are fixed, the new row is affine in $\nu$ and separately affine in $m$ and $\beta$, so the endpoint argument is unchanged.
\par\Needspace{9\baselineskip}\headfour{Averaging over extensions and the positive part inside the star}
Put $H_+=\mathcal U\mathbf1_{\{Y>0\}}$. Given a sample containing the maximum, this is the conditional probability of success after removing the maximum and adding a random label. If $X\le0$, then $H_+=0$. Conversely, given a sample outside the star, remove a uniformly chosen label and insert the maximum. This gives
\eqblock{
 \mathbb E H_+=g,\qquad \mathbb E[X_+H_+]=\mathbb E[XH_+]=g[1+(1-v)m] .
}
By Lemma~3.2 the largest eigenvalue of $\mathcal U^*\mathcal U$ on the mean-zero subspace is $\xi_1=(1-v)(1-v/r)$. Since $g<\beta/r\le\beta_H/r$,
\eqblock{
 \mathbb E H_+^2\le g^2+\xi_1 g(1-g)\le g\Lambda,\qquad
 \Lambda=\xi_1+(1-\xi_1)\beta_H/r .
}
Take $u_0\ge1,t>0$. Expanding $\mathbb E(X_+-u_0\mathbf1_{\{X>0\}}-tH_+)^2\ge0$ and using $\mathbb E X_+=Q_0+e$ and the absence of zero sums in a strict counterexample gives
\eqblock{
 \mathbb E X_+^2\ge 2u_0(Q_0+e)-u_0^2(1-\beta)+2t(1-v)mg-[2t(u_0-1)+t^2\Lambda]g .
}
We use this bound only when $m_->0$ and $K=2t(1-v)-[2t(u_0-1)+t^2\Lambda]/m_->0$. The bracket is nonnegative, so the last two terms sum to at least $Kmg$. Substituting $mg\ge\beta+\eta e-\ell$ and $\mathbb E X_+^2=(jQ_0/G)\nu+Q_0^2-x$ gives the affine necessary condition
\eqblock{
 0\le(jQ_0/G)\nu+Q_0^2-x-2u_0(Q_0+e)+u_0^2(1-\beta)-K(\beta+\eta e-\ell).
}
The label \texttt{xp110.75} stands for $u_0=1.10,t=.75$, and the other labels are interpreted similarly. The parameters for projection rows \texttt{i} are as in Section~H.2.
\par
\Needspace{6\baselineskip}\pdfbookmark[2]{H.4 Parameter coverage and an example}{h280}\phantomsection\label{locH.4}\headthree{H.4 Parameter coverage and an example}
Each batch has a \texttt{spectral} field in
\texttt{certificates.json} under \texttt{anc/checks/small/} for
$k\ge11$ or \texttt{anc/checks/small27/} for $(27,8)$. The entries,
in order, are $(\omega,S,b_0,\alpha)$. For instance, the batch for
$(41,12)$ in \texttt{small} has
\eqblock{(\omega,S,b_0,\alpha)=
 \left(\frac{684543}{5000000},\frac{6631071}{10000000},
 .3182361,\frac{5131499}{5000000}\right).}
The first entry gives the shift in (P), the second bounds the norm of
the shifted operator on centred functions, the third bounds $\beta$
from below and the fourth is used in H.2.
For each batch we check the following inequalities.\par
\eqblock{\begin{gathered}
 S^2>r^2\max\left\{(1-v)(1-v/r)\big(1/(r-v)-\omega\big)^2,\ 
 (1-2v)(1-2v/r)\left(\frac{1-v}{(r-v)(r-2v)}+\omega\right)^2\right\},\\
 \tau>(1+\omega)b_0+S\sqrt{(1-b_0)(1-b_0/r)/r},\qquad 0<\alpha^2<G/(jQ_0).
\end{gathered}}
The spectral bound in Section~3 then gives $\beta>b_0$. For $(27,8)$ we take\par
\eqblock{ (\omega,S,b_0,\alpha)=(11506/78125,3212911/5000000,.3020791,5202659/5000000).}

{\sffamily\bfseries\color{accent} Convexity and endpoints.} Each row is jointly affine in $(\nu,x)$, separately convex in $m,B$ and jointly convex in $(\beta,e)$. Indeed, after the relaxation in Section~H.2 the projection row has quadratic part a nonnegative multiple of $\beta^2$. In the conditional second-moment rows the quadratic terms are nonnegative combinations of squares of affine functions. The remaining cases follow directly from the formulas. We apply \paperref{locJ.1}{J.1} to the following batches.\par
\par\noindent\makebox[\linewidth][c]{\small\renewcommand{\arraystretch}{1.23}\setlength{\tabcolsep}{5.5pt}\begin{adjustbox}{max width=.996\linewidth}\begin{tabular}{@{}lllll@{}}\toprule
Module & Parameters & $A$ & Region in $(B,m)$ & Boxes\\\midrule
small & 23 pairs with $k\ge11$ & $.20$ & $[0,1.4]\times[0,1.4]$ & 574\\
small27 & $(27,8)$ & $.27$ & $[0,2.6]\times[0,2.16]$ & 959\\
\bottomrule\end{tabular}\end{adjustbox}}\par
In \texttt{certificates.json} each batch specifies $(n,k,\tau,A)$ and the spectral constants. Each box specifies $(u,b,m_-,m_+)$ and the $z$-interval (default $[0,1]$). Omitted coefficients vanish. The closed boxes lie in the target cuboid, have disjoint interiors and fill its volume. This gives coverage by closedness, also checked by slicing at the endpoints.\par
Among boxes with $b\le1$, $70+74=144$ straddle the sign change in row {\small\ttfamily T}. In $17+31=48$ of those boxes the weight of {\small\ttfamily T} is zero. Testing both choices only when needed gives
\eqblock{16(1533+144-48)=26{,}064\ \text{vertex evaluations}.}
The value at the base point and both slopes are strictly negative at every vertex, giving $78{,}192$ strict signs. In each module {\small\ttfamily verify.py} takes unit differences and {\small\ttfamily pointwise.py} reconstructs the affine coefficients directly. Both use the supplied integer weights without rerunning the linear program.\par
\Needspace{18\baselineskip}{\sffamily\bfseries\color{accent} An example.} Take $(41,12)$, $\tau=.69$ and $B\in[1,7/5],\ m\in[0,7/10]$. On this box $b_0=.3182361,\ \nu_*=0$. We may simplify the original combination to\par
\eqblock{ 8\,[V(h)-\nu]+160\,[h-\mu-(1-Bv/(r-v))P_0\beta]+\mathrm{sk}_{140}.}
At the $2^4$ endpoint choices for $m,B,\beta,e$, the value at $(\nu,x)=(0,0)$ and the slopes in $\nu,x$ are less than $-5.38,-6.16,-5.31$, respectively. These bounds, verified by {\small\ttfamily small/example.py}, exclude the whole box.\par
\Needspace{20\baselineskip}\pdfbookmark[2]{H.5 Signs for the two-label argument}{h281}\phantomsection\label{locH.5}\headthree{H.5 Signs for the two-label argument}
Here we switch to the events of Section~5.2. The local $g,e$ in
the table denote $g_1,e_1$ for the sample containing $1$ and avoiding
$a$. The symbol $\eta$ now denotes the second breakpoint in Section~5.3.\par
For each of the 23 pairs with $k\ge11$, the script \texttt{two\_heads.py} in \texttt{unified/Two\_heads} uses the exact zeros $\alpha,\eta$ from Section~5.3. It checks 36 strict rational inequalities on closed domains by \paperref{signmethod}{the polynomial sign test}, in addition to scalar comparisons. The comparisons over $[\eta,.60]$ in the third row also provide a check on the direct argument in Section~5.4.\par
\begin{center}\small
\begin{tabular}{@{}lrl@{}}
\toprule
Range & Tests & Quantities checked\\\midrule
$[.20,\alpha]$ & 14 & Radius, $pA-a$, three endpoint pairs and the mixed moment\\
$[\alpha,\eta]$ & 3 & Radius for $[\alpha,.67]$, first truncation and (I$'$)\\
$[\eta,.67]$ & 7 & Monotonicity, variance, two exchanges and two thresholds\\
$[.60,.67],\ e\le.025$ & 12 & Bounds on $g$, variance, disjointness, exchange and final count\\
\bottomrule
\end{tabular}
\end{center}
Only the upper range needs an $e$-interval, $[0,.08]$, with the ray above it covered by monotonicity. The last row handles the remaining corner where the second truncation threshold may fail. Every use of (V$'$) tests $Mh>\mu$ and positivity of the denominator.\par
See \texttt{checks/shortcut.py} and \texttt{unified/Two\_heads/outer.py} for Sections~5.5 and J.5.\par

\clearpage\def\where{Appendix I\quad Complement and variance estimates}\phantomsection\label{appI}
\pdfbookmark[1]{Appendix I. Complement and variance estimates}{hI}\headtwo{Appendix I\quad Complement and variance estimates}
Each part I.$j$ supplies the calculations for Section~4.$j$. Equations
(4.1), (4.2), (4.2a), (4.4), (C) and (E1) are in the main text.
We give (4.3), (4.5) and (4.6) here. In I.1--I.3 we take $N=n-k$.
In I.4--I.6 we return to $N=n$. When the maximum is scaled to $1$,
we abbreviate the notation of \paperref{sec4}{Section~4} by
\eqblock{g=\gout,\qquad e=\estar,\qquad \eta=\eta_{\star}=1-v/r.}
In I.1--I.3 we also write $\beta_g=1-\tau+rg$ as in (4.2).
In I.4 the local $e$ refers to the sample avoiding the minimum,
as in \paperref{loc4.4}{Section~4.4}.
\Needspace{7\baselineskip}\pdfbookmark[2]{I.1 Coefficients in Lemma 4.1}{hI1}\phantomsection\label{locI.1}\headthree{I.1\quad Coefficients in Lemma 4.1}
Take $\tau=\lceil690-120/k\rceil/1000$ except at the following pairs.
\eqblock{\begin{array}{c|cccccc}
(n,k)&(27,8)&(37,11),(67,20)&(41,12),(65,19),(89,26)&(44,13)&(47,14)&(57,17)\\\hline
1000\tau&672&686&690&685&680&683
\end{array}}
For $N=n-k$ set $\mu=\tau p$ and for $N=n$ take $\mu=p$. In both
cases put $f=(1-v)/(1+r-3v)$, $C_s=f(r-2v)L$ and $\zeta=1-j$.
On the scale $\mathbb E F_+=pQ_0$, write $a_0$ and $-B$ for the extremes. The variance formula, Cauchy--Schwarz and (1) for $-F$ give\par
\eqblock{ x=\frac{\mathbb E F_+^2}{pQ_0}>x_0=\frac{pQ_0}{\mu},\qquad
 D-x=\frac{\mathbb E F_-^2}{pQ_0}\le Y_*=\frac r{r-v}.}
On the second scale we use (4.1) and (C) of \paperref{loc4.1}{Section~4.1}.
For $N=n-k$, $h=N-2k=n-3k$ gives $3(k+h)-10h=24k-7n>0$.
Thus Lemma~2.3 gives $q_0=h/(k+h)=c/r$ with $c=h/k$.
Then $g\ge c\beta/r$, $\beta>1-\tau+rg$ and $g\le1-\beta$ yield
(4.2) by elimination. For all 23 pairs of $\Rzero$, $\beta_0>s$.
The tables for the energy bounds are in \texttt{checks/energy}.
See \texttt{params.jsonl} for $k\ge11$ and \texttt{limit27/rows.json} for $(27,8)$.
\Needspace{7\baselineskip}\pdfbookmark[2]{I.2 Exchange radii and the joint variance test}{hI2}\phantomsection\label{locI.2}\headthree{I.2\quad Exchange radii and the joint variance test}
First consider the $23$ pairs in $\mathcal R_0$. For a population
violating the first target of Section~4, the bound needed on the
first scale is\par
\eqblock{ ra_0>\kappa\max(B,.50),\qquad
 \kappa=\begin{cases}.69,&(n,k)=(37,11),\\ .57,&\text{otherwise}.\end{cases} \qquad\text{(4.3)}}
The proof in \paperref{locG.1}{G.1} starts from the first-scale
estimates in I.1. Divide by $a_0$ and write the weights as
$1,b,\ldots,-B$ in decreasing order, reusing $B$ for the rescaled
magnitude of the minimum. Since $\kappa<1$, the bound furnished by
(4.3) on this scale is $B<r/\kappa$. Put\par
\eqblock{ E(g)=\frac{(m-r)g+\ell+\tau-1}{1-v/r},\quad H_0=\ell\left(\frac r{.50\kappa}-1\right).}
From (4.1)--(4.3), applying (1) and Cauchy--Schwarz to $X$, we get\par
\eqblock{ B<r/\kappa,\quad 0\le e\le E(g),\quad mg+e/r<H_0,\quad
 \tau-rg>\frac{C(Q_0+e)}{\zeta Q_0+e}.}
Thus for $g\ge g_*$ we need only consider\par
\eqblock{ \max\{0,r-(\ell+\tau-1)/g_*\}\le m\le\min\{k,H_0/g_*\}.}
Here $\ell+\tau>1$ in all 23 cases and (4.2) makes the lower bound strict,
so a degenerate $m$ interval can be discarded. Split each rectangle
$[m_-,m_+]\times[g_*,g^*]$ at $m=r$ if necessary. On each resulting
rectangle (4.1) and (4.2) give $\beta\ge\beta_*$ and $0\le e\le e_*$,
where
\eqblock{\beta_*=\beta_{g_*}=1-\tau+rg_*,\qquad
 e_*=\begin{cases}E(g_*),&m\le r,\\ E(g^*),&m\ge r.\end{cases}}
The two choices agree at $m=r$. A point with $e_*<0$ is already
excluded. The ratio $(Q_0+e)/(\zeta Q_0+e)$ decreases in $e$, so
$C(Q_0+e_*)>(\tau-rg_*)(\zeta Q_0+e_*)$ throughout a rectangle
excludes that rectangle.\par
{\sffamily\bfseries\color{accent} Negative end.} Let $\beta_{11},\beta_{10}$ be the conditional failure probabilities in the star given inclusion and exclusion of the smallest label, respectively. Then $\beta=s\beta_{11}+Q_0\beta_{10}$. The conditional mean
and exchange argument of Step~4 in \paperref{locE.2A}{Section~E.2A}
gives\par
\eqblock{ e\ge srL(B-1),\quad e\ge s\beta_{10}(B-v/(1-v)),\quad
 \beta_{11}\le\frac{rg}{c(1-\ell)}.}
Indeed the star sum containing the minimum has mean $rL(1-B)$.
To obtain it from the other layer, replace a uniform summand other than
the maximum by $-B$. Given a failure of sum $z<0$, the new sum is
negative with mean $(1-1/(k-1))z-B+1/(k-1)$. These observations yield
the first two bounds. For the third, draw a disjoint sample after a
uniform star sample containing the minimum. The second sample is
uniform among sets avoiding both extremes. Its success probability
is at least $(c/r)\beta_{11}$, and this layer has mass $1-\ell$
outside the star. Hence $g\ge(1-\ell)(c/r)\beta_{11}$.
Thus $B$ is bounded by each applicable expression below.\par
\eqblock{ \frac r\kappa,\quad
 1+\frac{e_*}{srL},\quad
 \frac v{1-v}+\frac{Q_0e_*}{s(\beta_{g_*}-s)},\quad
 \frac v{1-v}+\frac{Q_0}{s}\max_{g'\in\{g_*,g^*\}}\frac{E(g')}{T(g')},
 \quad T(g')=\beta_{g'}-\frac{srg'}{c(1-\ell)} .}
Use the last expression only when $T$ is positive at both endpoints. The linear fractional function of $g'$ then attains its maximum at an endpoint. The first three expressions are affine in $m$ and the fourth is the maximum of two affine functions. Thus each is bounded above by its own chord. Choose a single candidate minimizing the sum of its two endpoint values and subtract $v\ell$ from its chord to obtain $\alpha$. Connecting the pointwise minima at the two endpoints could use different candidates and would give no such guarantee.\par
{\sffamily\bfseries\color{accent} Positive end.}
We use the conditional estimate in \paperref{newBsecond}{Section~B.2.1}.
Here are its hypotheses and the short argument in the present notation.
The weights have zero total and maximum $1$, and we have strict signs,
$0<b\le1$, $2\le k-1<(N-2)/2$, $2j<1$, $\beta\ge\beta_*$
and $0\le e\le e_*$. The estimate is independent of the size of $B$.\par
Let $W$ and $U$ be the star sums conditional on including and avoiding
the second label, respectively. Replacing $b$ in $W$ by a uniform
unused weight gives $U$. A failure stays negative with conditional
mean deficit $b+(1-v/r)W_-$. Thus
\eqblock{Q_0 b\Pr(W<0)\le Q_0\mathbb E U_-\le e_*,
 \qquad \mathbb E U=1-j(1+b)\ge1-2j>0.}
Apply (1) and Cauchy--Schwarz to $U$ on $N-2$ labels with sample
size $k-1$. Writing $y=(1-2j)Q_0$, we get
\eqblock{\Pr(U>0)\ge C_s
 \frac{\mathbb E U+\mathbb E U_-}{(1-f)\mathbb E U+\mathbb E U_-}
 \ge C_s\frac{y+e_*}{(1-f)y+e_*}.}
Indeed the fraction increases in the mean and decreases in the mean
deficit. Using $\beta=s\Pr(W<0)+Q_0\Pr(U<0)$ gives
\eqblock{\beta_*\le Q_0\left(1-C_s\frac{y+e_*}{(1-f)y+e_*}\right)
 +\frac{s e_*}{Q_0 b}.}
For the choice $\beta_*=\beta_{g_*}$ and the corresponding $e_*$
above, put
\eqblock{H(t)=\beta_{g_*}-Q_0+Q_0 C_s\frac{y+t}{(1-f)y+t}.}
If $H(e_*)>0$, then\par
\eqblock{ b\le \frac{s e_*}{Q_0 H(e_*)}.}
This is automatic for $b\le0$. Since $H$ is decreasing, positivity at both endpoints implies positivity throughout. Write $u=(1-f)y$ and $H(t)=(A+Dt)/(u+t)$. Then $A-Du=Q_0C_s f y>0$. If $A>0$, we have\par
\eqblock{ \frac{d^2}{dt^2}\frac t{H(t)}=\frac{2A(A-Du)}{(A+Dt)^3}>0.}
If $A\le0$, then $D<0$, contrary to $H(e_*)>0$. Use this chord when $H$ is positive at both endpoints and the two endpoint bounds sum to less than $2$. Otherwise use $b\le1$. Add $v\ell$ to obtain $\gamma$.\par
Finally, take $h_x,h_y$ to be the chords of the following functions at the endpoints of the interval for $m$, respectively.\par
\eqblock{ \max\{s\alpha,Q_0\gamma,.20\},\qquad
 \max\{\ell\alpha,(1-\ell)\gamma,.20\}.}
Both functions are convex. The resulting exchange radii are valid throughout the rectangle and depend only on $m$.\par
{\sffamily\bfseries\color{accent} Joint tests.}
Take the notation of \paperref{loc4.2}{Section~4.2}, writing $D=D_y$,
$J=J_y$ and $U_g=W$ in this calculation only. Set $A_g=\beta_g-v\ell U_g/h_x$.
In \paperref{jointvariance}{(4.2a)} the lower bound on the centred
sum of squares is $d_Y=(m^2-J)/(DG)$. Before substituting the
endpoints the upper bound follows from
\eqblock{jQ_0 D_c\left[1-\frac{v\ell}{h_x}\left(Q_0+\frac e\beta\right)\right]
 \le K\left(Q_0+\frac e\beta\right)+\frac{Q_0e+e(e+jQ_0)/C}{\beta}.}
For $K>0$, making the substitutions $e\mapsto E(g)$, $\beta\mapsto\beta_g$
weakens this inequality. Multiply by $\beta_g$. If $A_g>0$, replacing
$D_c$ by $d_Y$ gives
\eqblock{ jQ_0d_Y A_g-KU_g-Q_0E(g)-E(g)(E(g)+jQ_0)/C\le0 .}
We check $K>0$ and test both $A_g>0$ and strict positivity of the
last left side at $g_*,g^*$. This suffices because $A_g$ is affine
and the last left side is concave in $g$.\par
For every pair we also use (C) with $q_0=c/r$, replacing $\beta$ on the right by $\beta_g$. If $\chi_*(m+\ell)-Q_0$ is positive, use $g_*,e_*$ on the left and $g^*,e_*$ on the right, since $g-q_0\beta_g$ is increasing. If the lower bound inside the positive part is strictly positive and its square exceeds the upper bound on the right, this too excludes the rectangle.\par
Start from $[g_0,\mu]$ and the displayed bounds on $m$, splitting only at $m=r$, where the slope of $E$ changes sign. If all three tests are inconclusive, bisect the $m$ interval when its width is at least $15$ times that of the $g$ interval. Otherwise bisect in $g$ and intersect the current $m$ interval with its bounds for the new $g_*$. The factor $15$ controls only the order of bisection. The program \texttt{unified/Complement/check.py} closes all 468 rectangles, 115 by (C), 17 by the bound using $e_*$ and 336 by the joint variance test.\par
\Needspace{7\baselineskip}\pdfbookmark[2]{I.3 The auxiliary pair (19,8)}{hI3}\phantomsection\label{locI.3}\headthree{I.3\quad The auxiliary pair (19,8)}
It remains to treat $(n,k)=(27,8)$, for which $N=19$ and $\tau=.672$. Here\par
\eqblock{ q_0=3/11,\quad\chi_*=7/10,\quad r=11/8,\quad \ell=4/9,\quad
 Q_0=11/18,\quad j=7/17,\quad C=70/306 .}
In the first normalization \paperref{locG.2}{Section G.2} establishes $ra_0>M=1/2$ by 171 rational sign checks on the extreme entries. These checks are implemented in \texttt{checks/extra27/deriv.py}. On the second scale, substituting in (4.1) and eliminating $mg$ by (4.2) gives\par
\eqblock{ 0\le e<e_*=Q_0(Q_0/M+\tau-1-rg).}
Let $f$ be the number of successful $8$-sets outside the star. Adjoining the largest label to each member of their lower shadow gives distinct successful sets in the star. Use the binomial expansion\par
\eqblock{f_0=\binom{15}{8}+\binom{14}{7}+\binom{12}{6}+\binom{10}{5}=11043.}
If $f\ge f_0$, apply the Kruskal--Katona theorem~\cite{Ka,Kr} to any $f_0$ of the successful sets outside the star. Their shadow contains at least $\binom{15}{7}+\binom{14}{6}+\binom{12}{5}+\binom{10}{4}=10440$ sets. As in \paperref{loc4.3}{Section~4.3}, the total is at least
$21{,}483>.672\binom{18}{7}=21{,}385.728$, a contradiction.\par
Thus $g\le11042/43758<.253$. Put $u=g-g_0$. Since $g_0=984/6875>.1431$, we have $0<u<.112$.\par
By (4.1), $mg>\beta_g-\ell+(1-v/r)e$. Use this lower bound on the left of (C) and replace $\beta$ on the right by $\beta_g$. The resulting expression inside the positive part is strictly positive. We obtain\par
\eqblock{ P(e,u)=\left(\frac{4e}{11}+\frac{4118}{309375}+\frac{53u}{80}\right)^2
 -\frac{153}{77}u e\left(e+\frac{77}{306}\right)<0.}
As a quadratic in $e$ the left side has positive linear coefficient $32944/3403125-u/55$. Hence on $[0,e_*]$ it is either increasing or concave, and it suffices to check the endpoints. Clearly $P(0,u)>0$. Put $z=.112-u$. Then $e_*=121z/144+134497/405000$ and expansion gives\par
\eqblock{ P(e_*,u)=\frac{22627z^3}{16128}
 +\frac{136022321z^2}{90720000}
 +\frac{22889118727z}{350831250000}
 +\frac{586541717111}{2480878125000000}>0.}
This contradiction proves Lemma 4.1. $\square$\par
\Needspace{7\baselineskip}\pdfbookmark[2]{I.4 Extreme entries in Lemma 4.2}{hI4}\phantomsection\label{locI.4}\headthree{I.4\quad Extreme entries in Lemma 4.2}
Return to $N=n$ and the scale $\mathbb E F_+=pQ_0$. Reset all sampling parameters. Here $\mu=p$, and $\tau$ still denotes the corresponding complement coefficient from Lemma 4.1.\par
\Needspace{4.5\baselineskip}{\sffamily\bfseries\color{accent} Proof.} Set aside $(47,14),(37,11),(27,8)$ for the moment and consider the other $21$ pairs. Suppose for a contradiction that $ra_0\le b=\max(B,.52)$. Use the exchange radius $pb$ and set $H=p+qv\ell/b$. Inequality (A) and Cauchy--Schwarz give\par
\eqblock{ Q_0<x=\mathbb E F_+^2/(pQ_0)\le \ell b+HD.}
{\sffamily\bfseries\color{accent} Small negative end.} Suppose $B\le .52$. Use $b_s,y$ from the parameter table for the sum of squares, in fields \texttt{bStart} and \texttt{y}. If $B\le b_s$, summing $(w_i+B)(.52/r-w_i)\ge0$ over all entries gives $D\le n(.52/r)b_s$, which contradicts the preceding inequality. For $b_s\le B\le.52$ let $X',Y'$ be the sums conditional on including and excluding the smallest label, respectively, and put $t=\mathbb E X'_+/Q_0$. By the mixed Cauchy--Schwarz inequality of \paperref{locF.3.1}{Section F.3.1} and $t\ge t_0=s-B/r>0$, using $(1-j)(1-y^2)>H$ to eliminate $D$ gives\par
\eqblock{ Q_0[t_0+y(1-t_0)]^2\le \ell b+\frac H{1-j}
 \left[(1-2j)B^2+\frac{(1-B-t_0)(1-B-t_0+LB)}{1-L}\right],}
whereas the strict reverse inequality holds throughout this interval.\par
For the remaining ranges let $Y'$ be the sum excluding the smallest
label. Set $\theta=\ell B,\ \nu=\Var Y'=G[D-(1+r)\ell B^2]$,
$e=\E Y'_-,\ z=\E[(Y'_-)^2]$. Apply (E1) of
\paperref{loc4.4}{Section~4.4} with
$\rho=1/(r-v),\ \rho_2=\rho(1-v)/(r-2v)$.
{\sffamily\bfseries\color{accent} Middle range.} Suppose $.52\le B\le .667$. Write $D=(Q_0-\ell B)/H+w$ with $w\ge0$. We have\par
\eqblock{ z\ge z_*=\nu+\theta^2-\ell(\ell B+HD),\qquad
 e\le e_1=\ell(1-B).}
For a lower bound on $e$, set $e_0=.55 e_1$ and verify\par
\eqblock{ z_*>\frac{e_0(e_0+L\theta)}{C_o}.}
Applying (1) to $-Y'$ now gives $e>e_0$. We also check $\nu>0$, $2(\rho+\rho_2)z_*>\rho_2\nu$ and\par
$(1-\rho_2)\nu>(\rho+\rho_2)\theta^2$. Therefore the left side of (E1) minus its right side increases in $z$ and is concave in $e$. At $z=z_*$ it is strictly positive at both endpoints $e=e_0,e_1$, a contradiction.\par
{\sffamily\bfseries\color{accent} Final range.} Suppose $B\ge .667$. Put $T=e/\theta,\ W=z/\theta^2,\ V=\nu/\theta^2,\ u'=1-\Pr(Y'>0)>u=1-1/r$. By $e\le e_1$ we have $0\le T\le333/667$. As in the large negative end argument of \paperref{locF.3.1}{Section F.3.1}, take the exchange radius $\theta(1+1/(n-1))$ to obtain\par
\eqblock{ \frac{(1+T)^2}{1-u'}-1+W\le V\le
 \frac{(1+vL)(u'+T)+T+W}{u'-vp(u'+T)} .}
The left side increases in $u'$, the right side is nonincreasing in $u'$, and the denominator is strictly positive at $u$. We may therefore substitute $u$ for $u'$. Put\par
\eqblock{ W_0(T)=\frac{[r(1+T)^2-1][u-vp(u+T)]-(1+vL)(u+T)-T}{1/r+vp(u+T)} .}
We obtain $W\ge W_0(T)$. For $T\le.35$ inequality (1) gives $W\le T(T+L)/C_o$, while $W_0(T)$ is strictly larger. On the remaining interval $.35\le T\le333/667$, substitute the exchange upper bound for $V$ in (E1). The resulting necessary condition is\par
\eqblock{ (\rho+\rho_2)(W+T)^2\le
 \frac{(1+vL)(u+T)+T+W}{u-vp(u+T)}
 \left[(1-\rho_2)T^2+\rho_2 W\right].}
Writing $W=W_0(T)+w,\ w\ge0$ makes the left side minus the right side strictly positive. This excludes the final range. Each sign check in the middle and final ranges involves a variable on a closed interval and a nonnegative variable. For the latter we check coefficients directly.\par
The same final range argument applies to the three exceptional pairs after shortening the interval for $T$. For $(27,8)$ this gives $T\le1/3$, so only the first comparison is needed. See \paperref{appG}{Appendix G} for the remaining parts of the proof. The intervals in the following table include both endpoints.\par
\par\noindent\makebox[\linewidth][c]{\small\renewcommand{\arraystretch}{1.23}\setlength{\tabcolsep}{5.5pt}\begin{adjustbox}{max width=.996\linewidth}\begin{tabular}{@{}lllll@{}}\toprule
$(n,k)$ & General argument of I.4 & Separate interval & Final range starts at & Reference\\\midrule
$(47,14)$ & $B\le.648$ & $[.648,.685]$ & $.685$ & \paperref{locG.3}{Section G.3}\\
$(37,11)$ & --- & $[0,.715]$ & $.715$ & \paperref{locG.4}{Section G.4}\\
$(27,8)$ & --- & $[0,.75]$ & $.75$ & \paperref{appG}{Appendix G}, G.5 and G.6\\
\bottomrule\end{tabular}\end{adjustbox}}\par
The intervals cover $0\le B\le1$, proving the lemma. $\square$\par
\Needspace{7\baselineskip}\pdfbookmark[2]{I.5 Failure probability and conditional mean}{hI5}\phantomsection\label{locI.5}\headthree{I.5\quad Failure probability and conditional mean}
Divide by $a_0$, so the weights are $1,a,\ldots,-\sigma$ and $d=D/a_0^2$. From here on set $B=\sigma$ as in \paperref{locF.3.2}{Section F.3.2}. By Lemma 4.2 and (4.1), $B<r$ and $mg<\ell(r/\delta-1)$. Lemma 4.1 gives a success proportion of at least $\tau/r$ in the complement of every failing set. Together with the counterexample hypothesis and the exchange of the largest entry, this gives\par
\eqblock{ 0<g<\beta/r,\quad g\le1-\beta,\quad g<p.}
{\sffamily\bfseries\color{accent} Failure probability.} By (P) of Section 3.4 it suffices to check the norm bound for the two layers there and prove\par
\eqblock{ \tau-(1+\omega)b_0>S\sqrt{(1-b_0)(1-b_0/r)/r},}
to conclude that $\beta>b_0$. For $k\ge11$ take $\omega,S,b_0,m_T$ from fields \texttt{om}, \texttt{S}, \texttt{b0} and \texttt{mt}, respectively, in the parameter table for the sum of squares. Both strict inequalities hold in each row. For $(27,8)$ take\par
\eqblock{ \omega=.1472769,\qquad S=.6425825,\qquad b_0=.30207,\qquad m_T=2.}
With the same $\omega,S$ in (P), the strict comparison above still holds at $b_0=.3020791$. Indeed, the left side is positive and its square exceeds the square of the right side by more than $4.8\cdot10^{-9}$. Hence Section 5 may use $\beta>.3020791$. For the sum of squares below we need only the weaker threshold $.30207$.\par
{\sffamily\bfseries\color{accent} Conditional mean.} Set\par
\eqblock{\begin{gathered}
 t=\mathbb E(Y^2\mid Y>0),\quad \nu=G(d-R_0),\quad \nu_X=jQ_0(d-R_0),\\
 X_0(z)=z(z+jQ_0)/C,\quad z(g)=((m-r)g+\ell)/\eta,\qquad
 U(z,g)=\frac{mg+\ell+z+\eta X_0(z)}{1-v}-\ell^2.
\end{gathered}}
Take $H\ge\max\{(1-\ell)(a+v\ell),\ell(B-v\ell)\}$ as the exchange radius outside the star and write\par
\eqblock{ D=1+(m+\ell)v\ell/H,\qquad J_H=(m+\ell)(HL/\ell+vL\ell)-\ell m .}
Here $D$ denotes only the coefficient in the exchange inequality outside the star. By (4.1), (1) and the exchange estimates inside and outside the star in \paperref{locE.3.2}{Section E.3.2}, we have\par
\eqblock{ \begin{gathered}
 e\le z(g),\quad g\ge g_0=C_o-\ell L/m,\quad \mathbb E X_-^2\le X_0(e),\\
 m^2\le t\le D\nu+J_H,\qquad \nu\le U(e,g)+gt .
 \end{gathered} \qquad\text{(4.5)}}
Here $D,J_H$ equal $D_y,J_y$ of Section~4.2 with $h_y=H$.
The lower bound on $g$ follows from (1) applied to $Y$ and the inequality $t\ge m^2$. Whenever $1-gD>0$, eliminating $\nu,t$ gives the necessary condition\par
\eqblock{ \Phi(g)=(1-gD)m^2-J_H-DU(z(g),g)\le0. \qquad\text{(4.6)}}
For $k\ge11$ we have $mg<1.18<8C_o-\ell L$, so $m<8$. Initially take $H=(1-\ell)(1+v\ell)$. Since $m\le k$, we have $GD=(q+vpm)L\le L$ and $G>pL$. For $m_T\le m\le4$ we check the endpoints $g_0,p$, and for $4\le m\le8$ we check $g_0,1.18/m$. In all cases $\Phi>0$. By concavity of $\Phi$ in $g$ this forces $m<m_T<r$.\par
{\sffamily\bfseries\color{accent} Case $(27,8)$.} Here $mg<1.154<6C_o-\ell L$, so $m<6$. First use the preceding value of $H$ and set\par
\eqblock{ h_x=(1-s)(1+v\ell),\quad K=h_xL/\ell-vLQ_0,\quad
 V_0=(m^2-J_H)/D,\quad V_X=jQ_0 V_0/G .}
By (4.5), $\nu\ge V_0$ and $\nu_X\ge V_X$. To exclude $m\ge2$, choose the breakpoint $g_c$ and upper bound $g_u$ as in the table.\par
\par\noindent\makebox[\linewidth][c]{\small\renewcommand{\arraystretch}{1.23}\setlength{\tabcolsep}{5.5pt}\begin{adjustbox}{max width=.996\linewidth}\begin{tabular}{@{}lll@{}}\toprule
$m$ & $g_c$ & $g_u$\\\midrule
$[2,4]$ & $.227$ & $p$\\
$[4,5]$ & $.21$ & $1.154/m$\\
$[5,6]$ & $.18$ & $1.154/m$\\
\bottomrule\end{tabular}\end{adjustbox}}\par
When $g\le g_c$, the inequalities $1-gD>0$ and $\nu\ge V_0$ give\par
\eqblock{ (1-gD)m^2-J_H-DU(z(g),g)\le0.}
The left side is concave in $g$ and strictly positive at both $g_0,g_c$. When $g\ge g_c$ the left side of (A$-$) increases in $\beta$ and decreases in $e$ since $V_X(1-v\ell Q_0/h_x)>KQ_0$ and $K+Q_0>0$. After substituting $rg,z(g)$ the coefficient of the variance is positive, giving the necessary condition\par
\eqblock{ V_X\left[rg-\frac{v\ell}{h_x}(Q_0rg+z(g))\right]
 -K(Q_0rg+z(g))-Q_0z(g)-X_0(z(g))\le0 .}
This left side is also concave in $g$ and strictly positive at both $g_c,g_u$, a contradiction. Thus $m<2<r$.\par
\Needspace{7\baselineskip}\pdfbookmark[2]{I.6 Bounds in Lemma 4.3}{hI6}\phantomsection\label{locI.6}\headthree{I.6\quad Bounds in Lemma 4.3}
\Needspace{4.5\baselineskip}{\sffamily\bfseries\color{accent} Lemma 4.3 (Second normalization).} For $k\ge12$, $k=11$ and $k=8$, respectively, a strict counterexample has failure probability $\beta$ in the star strictly exceeding the corresponding threshold in the list $.29032,.30814,.3020791$. For each upper bound $a_*$ on the second largest entry, the tables below give strict upper bounds on $d,m,\sigma$.\par
\par\noindent\makebox[\linewidth][c]{\small\renewcommand{\arraystretch}{1.23}\setlength{\tabcolsep}{5.5pt}\begin{adjustbox}{max width=.996\linewidth}\begin{tabular}{@{}lllll@{}}\toprule
Parameters & $a_*$ & $d$ & $m$ & $\sigma$\\\midrule
$k\ge12$ & $1$ & $8.51$ & $1.626$ & $1.80$\\
$k\ge12$ & $.69$ & $6.38$ & $1.293$ & $1.39$\\
$k\ge12$ & $.60$ & $6.07$ & $1.222$ & $1.31$\\
$k\ge12$ & $.50$ & $5.90$ & $1.184$ & $1.27$\\
$(37,11)$ & $1$ & $9.44$ & $1.722$ & $1.92$\\
$(37,11)$ & $.69$ & $6.69$ & $1.342$ & $1.43$\\
$(37,11)$ & $.60$ & $6.34$ & $1.270$ & $1.35$\\
$(37,11)$ & $.50$ & $6.16$ & $1.231$ & $1.31$\\
\bottomrule\end{tabular}\end{adjustbox}}\par
For $(27,8)$ only the following bounds enter the subsequent counts. The verifier also checks the intermediate steps.
\eqblock{\begin{array}{c|rrrr}
a_*&.60&.70&.95&1\\ \hline
d&7.18&7.51&10.97&12.13\\
m&1.397&1.463&1.862&1.971\\
\sigma&1.505&1.588&2.17&2.355
\end{array}}
\Needspace{47\baselineskip}{\sffamily\bfseries\color{accent} Proof.} The probability bounds follow from \paperref{locI.5}{I.5}. For each $(n,k)$, in decreasing order of $a_*$ apply the rows $(a_*,d_*,m_S,g_H,m',B')$ of the parameter table for the sum of squares. In the first row we have $m<m_T,\ B<r$. Each later row uses the upper bounds on $m,B$ from the preceding row. Given $m<m_u,\ B<B_u$ and $a\le a_*$, take\par
\eqblock{ H=\max\{(1-\ell)(a_*+v\ell),\ell(B_u-v\ell)\},\qquad
 h_x=\max\{(1-s)(a_*+v\ell),s(B_u-v\ell)\} .}
{\sffamily\bfseries\color{accent} Step 1.} Assuming $d\ge d_*$, we prove $g<g_H$. Otherwise $\beta\ge rg_H$, and since $m<r$ we have $e\le z(g)\le z(g_H)$. In the exchange inequality (A$-$) inside the star, put $K=h_xL/\ell-vLQ_0$. Combining it with (1) gives\par
\eqblock{ \nu_X[\beta-(v\ell/h_x)(Q_0\beta+e)]-K(Q_0\beta+e)-Q_0e-X_0(e)\le0.}
Since $jQ_0(d_*-R_0)(1-v\ell Q_0/h_x)>KQ_0$ and $K+Q_0>0$, the left side increases in $\beta$ and decreases in $e$. After substituting $rg_H,z(g_H)$, the coefficient of $\nu_X$ is positive. For $0\le m\le m_S$ substitute $d_*$ for $d$, and for $m_S\le m\le m_u$ use (4.5) to substitute $(m^2-J_H)/(GD)+R_0$ for $d$. In both ranges the left side is strictly positive, a contradiction.\par
{\sffamily\bfseries\color{accent} Step 2.} Set $y=\max(g,b_0/r)$, so $b_0/r\le y\le g_H$. Since $\beta\ge ry$, (4.1) gives $\eta e\le mg+\ell-\beta\le my+\ell-ry$ and hence $e\le z(y)$. We also have $1-Dy>0$. It follows from (4.5) that $(1-Dy)\nu\le U(z(y),y)+yJ_H$. The left sides below are concave in $y$ and strictly positive at both endpoints $b_0/r,g_H$.\par
\eqblock{\begin{aligned}
 (1-Dy)m^2-J_H-DU(z(y),y)&>0 &&(m_S\le m\le m_u),\\
 (1-Dy)G(d_*-R_0)-yJ_H-U(z(y),y)&>0 &&(0\le m\le m_S).
\end{aligned}}
The first inequality contradicts (4.5) and the second contradicts $d\ge d_*$. Hence $d<d_*$. Next, on $m'\le m\le m_u$ we verify $m^2>DG(d_*-R_0)+J_H$, so $m<m'$.\par
{\sffamily\bfseries\color{accent} Step 3.} By the two-label exchange inequality (M) of \paperref{locE.3.2}{Section E.3.2}, when $B>v/(1-v)$, putting $P_0=(1-s/[(1-\ell)\tau])/(1-s)$ gives\par
\eqblock{ \begin{gathered}
 L(B-1)+\beta\left[P_0(1-Bv/(r-v))-\frac{m}{r(1-\ell)}\right]\le0,\\
 \beta\le\frac{r\ell}{r-m+r\eta sP_0(B-v/(1-v))}.
 \end{gathered}}
Since $P_0>0$ and $L-P_0v/(r-v)>0$, if $B\ge B'>v/(1-v)$, we may replace $B,m$ by $B',m'$, respectively, in the two inequalities. The first left-hand side is affine in $\beta$. It is strictly positive at $b_0$ and at the upper bound given by the second inequality after substitution. Thus $B<B'$, completing the argument for this row.\par
The verification checks these signs row by row. A row valid up to $a_*$ also applies at every smaller threshold. For $(37,11)$ the row $a_*=.55$ gives $d<6.16,\ m<1.231,\ \sigma<1.31$ throughout $a\le.50$. Taking maxima over the relevant pairs gives the tables. $\square$\par
For example, the first row for $(37,11)$ has
\eqblock{(a_*,d_*,m_S,g_H,m',B')=(1,9.44,1.7202,.21754,1.722,1.92).}
With $B_u=r$ the two radii are $925/1296$ and $481/648$. In Step~3 the resulting interval for $\beta$ is $[15407/50000,1751750/3165039]$. The first left side is positive at both ends, giving $B<1.92$ for the next row.\par
\clearpage\def\where{Appendix J\quad The two largest labels}\phantomsection\label{appJ}
\pdfbookmark[1]{Appendix J. Details for the two largest labels}{appJmain}\headtwo{Appendix J\quad Details for the two largest labels}
This appendix supplies the comparisons used in \paperref{sec5}{Section~5}.
We use the following bounds from \paperref{loc4.6}{Lemma~4.3} and its
tables in \paperref{locI.6}{I.6}. Write $\beta$ for the probability
of failure inside the star of $1$ and $m$ for the mean sum conditional on
success outside it.\par
\par\noindent\makebox[\linewidth][c]{\small\renewcommand{\arraystretch}{1.23}\setlength{\tabcolsep}{5.5pt}\begin{adjustbox}{max width=.996\linewidth}\begin{tabular}{@{}llll@{}}\toprule
Range & Hypothesis & Upper bounds used & Lower bound on $\beta$\\\midrule
$k\ge11$ & $a\le .20$ & $\sigma,m\le1.40$ & $.288$\\
$k\ge11$ & $a\le .50$ & $d\le6.20$ & $.288$\\
$k\ge12$ & $a\le .69$ & $d\le6.50,\ \sigma\le1.40$ & $.288$\\
$(37,11)$ & $a\le .69$ & $d\le6.80,\ \sigma\le1.47$ & $.288$\\
$(27,8)$ & $a\le .60$ & $d\le7.18,\ \sigma\le1.505$ & $.302$\\
\bottomrule\end{tabular}\end{adjustbox}}\par
\Needspace{6\baselineskip}\pdfbookmark[2]{J.1 Elimination of the third moments}{appJ1}\phantomsection\label{locJ.1}\headthree{J.1\quad Elimination of the third moments}
Use the full star as in \paperref{sec5a}{Section~5.1}. Throughout
J.1 and H.1--H.4, $X$ and $Y$ are the sums inside and outside this
star, $g=\gout=\Pr(Y>0)$, $e=\estar$ and $\eta=\eta_{\star}$.
Here $B=\sigma$ and $A$ is an assumed upper bound on $a$. Take
$A=.20$ for $k\ge11$ and $A=.27$ for $(27,8)$. Write\par
\eqblock{\begin{gathered}
 v=1/k,\quad r=(n-k)/k,\quad \ell=k/(n-1),\quad L=k/(n-2),\quad s=(1-v)\ell,\quad Q_0=1-s,\\
 j=(1-v)L,\quad G=(r-v)\ell L,\quad C=(1-v)G,\quad \eta=1-v/r,\\
 \nu=\operatorname{Var}Y,\qquad x=\mathbb E X_-^2,\qquad e=\mathbb E X_- .
\end{gathered}}
On a rectangle $B\in[u,b],\ m\in[m_-,m_+]$ put $m_c=(m_-+m_+)/2$. Apply \paperref{s3:A}{(A)} to $Y$ with\par
\eqblock{\begin{aligned}
 H&=\max\{\ell(b-v\ell),(1-\ell)(A+v\ell)\},\qquad
 h_x=\max\{s(b-v\ell),(1-s)(A+v\ell)\},\\
 D&=1+(m+\ell)v\ell/H,\qquad J=(m+\ell)(HL/\ell+vL\ell)-\ell m .
\end{aligned}}
Use $h_x$ for (A$-$) inside the star. Outside it, (A) gives $m^2\le\mathbb E(Y^2\mid Y>0)\le D\nu+J$. Replace the largest label of a star sample by a uniform unused label, obtaining a sum distributed as $Y$. For $X<0$, this sum is negative with conditional mean $-1-\eta X_-$. For a parameter $\lambda$, Jensen's inequality and $z^3\ge2\lambda z^2-\lambda^2z$ for $z\ge0$ give\par
\eqblock{\mathbb E Y_-^3\ge \beta+(3\eta-\eta^3\lambda^2)e+(3\eta^2+2\lambda\eta^3)x.}
For the positive part, $(kA-y)(y-m_c)^2\ge0$ for $0<y\le kA$. Since $g=\Pr(Y>0)<\beta/r$, we obtain\par
\eqblock{\mathbb E Y_+^3\le\frac{\beta}{r}
\big[(kA+2m_c)(D\nu+J)-(2kA m_c+m_c^2)m+kA m_c^2\big].}
The square bracket is an upper bound on the conditional third moment given success, so replacing $g$ by its upper bound preserves the inequality. For the remaining $n-1$ entries set $z_i=x_i+v\ell$. These centered entries sum to zero and satisfy $G\sum z_i^2=\nu$. Expanding the third moment for sampling without replacement gives\par
\eqblock{\mathbb E[(Y+\ell)^3]=G\zeta\sum z_i^3,\qquad
\zeta=(n-1-2k)/(n-3).}
To see this, group the products according to which of their three indices coincide. Use $\sum_{i\ne j}z_i^2z_j=-\sum_i z_i^3$ and the fact that the sum of ordered products over three distinct labels equals $2\sum_i z_i^3$. Applying $\sum_i(z_i+b-v\ell)(z_i-t_0)^2\ge0$ with $t_0=.15$ gives\par
\eqblock{\mathbb E Y^3\ge -\ell^3+[-3\ell-\zeta(b-v\ell-2t_0)]\nu
-\zeta G(n-1)t_0^2(b-v\ell).}
Since $\mathbb E Y^3=\mathbb E Y_+^3-\mathbb E Y_-^3$, the upper bound on $\mathbb E Y_+^3$ minus the two lower bounds is nonnegative. We call this condition $\mathrm{sk}_{100\lambda}$. For $(27,8)$ we retain a conditional variance term in \paperref{locH.3}{Section~H.3}.\par
{\sffamily\bfseries\color{accent} Finite comparisons.} Let $\tau/r$ be a lower bound from \paperref{loc4.1}{Lemma~4.1} for the success probability in the complement of a failed star sample. Put\par
\eqblock{ \delta=\frac1{k-1},\qquad D_0=\frac1{(1-\ell)\tau},\qquad
 P_0=\frac{1-sD_0}{1-s},\qquad c_0=sP_0(u-\delta)_+.}
Set $c(B)=sP_0(B-\delta)_+$. Exchanging in the smallest entry as in \paperref{locH.1}{H.1} gives $e\ge c(B)\beta$, and exchanging out the largest gives $\beta+\eta e\le mg+\ell$. Using $g<\beta/r$ and $\beta\le1$ yields
\eqblock{[r-m+(r-v)c(B)]\beta\le r\ell,\qquad
 \beta\le T(B,m):=\frac{r\ell}{\max\{r\ell,r-m+(r-v)c(B)\}}.}
The maximum keeps $T$ defined on all boxes. For each pair the
\texttt{spectral} field in \texttt{certificates.json} lists the
parameters $(\omega,S,b_0,\alpha)$ in that order. The files are in
\texttt{anc/checks/small/} for the 23 pairs and
\texttt{anc/checks/small27/} for $(27,8)$. By the spectral test in
\paperref{locH.4}{H.4}, $\beta>b_0$. Thus every feasible point has
$T(B,m)>b_0$, and we may set
\eqblock{z=\frac{\beta-b_0}{T(B,m)-b_0}\in[0,1].}
On a box $[u,b]\times[m_-,m_+]\times[z_0,z_1]$ put
\eqblock{L_*=\max\{b_0,T(b,m_-)\},\qquad U_*=T(u,m_+).}
If $U_*<b_0$, the box contains no feasible point. Otherwise monotonicity and $0\le z_0\le z_1\le1$ imply that every feasible point in the box satisfies
\eqblock{\begin{aligned}
 \beta_L:=b_0+z_0(L_*-b_0)&\le\beta\le b_0+z_1(U_*-b_0)=:\beta_H,\\
 c_0\beta&\le e\le[\ell+(m_+-r)\beta/r]/\eta .
\end{aligned}\qquad\text{(5.1)}}
Here $T$ is nonincreasing in $B$ and nondecreasing in $m$. We have $x\ge0$ and, from $m^2\le D\nu+J$,
\eqblock{\nu\ge\nu_*=\max\{0,[m_-^2-\max(J(m_-),J(m_+))]/D(m_+)\}.}
Write the inequalities from the third moments and
\paperref{locH.1}{H.1}--\paperref{locH.3}{H.3} as $R_i\ge0$.
For each box form $\mathcal C=\sum_i c_iR_i$ with the nonnegative integer
weights in its certificate. If the coefficient in row
\texttt{T} of H.1 changes sign, check the two choices separately
over the entire box. For fixed $m,B,\beta,e$ the combination is
affine in $(\nu,x)$. Its three coefficients are given by
\eqblock{\begin{aligned}
 C_0&=\mathcal C(\nu_*,0),\qquad C_1=\mathcal C(\nu_*+1,0)-C_0,\qquad
 C_2=\mathcal C(\nu_*,1)-C_0,\\
 \mathcal C(\nu,x)&=C_0+C_1(\nu-\nu_*)+C_2x .
\end{aligned}}
At both endpoints of $m$ and $B$ and all four endpoint choices in
(5.1), the checks in \paperref{locH.4}{H.4} give $C_0,C_1,C_2<0$.
Fix any $\nu\ge\nu_*$ and $x\ge0$. Then $\mathcal C<0$ at each of these
vertices. The two bounds on $e$ in (5.1) are affine in $\beta$.
Consequently each admissible $(\beta,e)$ is a convex combination
of the four endpoint pairs. By joint convexity in $(\beta,e)$ and
separate convexity in $m,B$, the value of $\mathcal C$ anywhere in the box
is bounded above by an average of the vertex values. This contradicts
$\mathcal C\ge0$ at any feasible point.\par
Lemma~4.3 puts $(B,m)$ in $[0,1.4]^2$ for $k\ge11$ and $a\le.20$, and in $[0,2.6]\times[0,2.16]$ for $(27,8)$ and $a\le.27$. The 574 and 959 boxes of \paperref{locH.4}{Section~H.4} cover these domains, proving $a>.20$ and $a>.27$, respectively.\par
\Needspace{6\baselineskip}\pdfbookmark[2]{J.2 Exchange and variance bounds}{appJ2}\phantomsection\label{locJ.2}\headthree{J.2\quad Exchange and variance bounds}
For the rest of Appendix~J use the notation of
\paperref{sec5b}{Section~5.2}, with the abbreviations
\eqblock{g=g_1=\Pr(W>0),\qquad e=e_1=\mathbb E W_-,\qquad w=\beta.}
Thus $g,e$ refer to sets containing $1$ and omitting $a$, while $w$
is the failure probability in the full star. In particular,
$A=1+a$, $s=k-1$ and $p=s/M$. Put
\eqblock{v=1/k,\quad r=(n-k)/k,\quad H=1+a^2,\quad
 f=s/(M-1),\quad C=p(1-f),\quad u=1-g.}
Let $w_*=.288$ for $k\ge11$ and $.302$ for $(27,8)$. In each application below $w\ge w_*$ by the table above.\par
In what follows $B$ is an exchange parameter. Choose $B\ge a$ and $d'\ge d$ with $R=((M-k)B+A)/k\ge\sigma$. For $q>0$ consider the test\par
\eqblock{ t=\frac{U-1}{k}q,\qquad
 \frac{M-1}{k}t^2-(R-A)t-\frac{R+vt}{B+R}(d'-H+BA)>0. \qquad\text{(I')}}
The tail has total $-A$, sum of squares $d-H$ and entries in
$[-R,B]$. Thus (I$'$) is precisely the test $\Phi(t)>0$ in
\paperref{sec5b}{Section~5.2} at $t=(M-k)q/k$. There we proved that
if $F>0$, this gives $\mathbb E(Z_0)_+/F<t$ and hence
$T\le q\rho F$. For $F=0$ we have $T=0$ directly. Since the quadratic
is positive at every larger argument once the test passes, any
smaller positive test point suffices.\par
We use two choices of $Q$ in \paperref{s5:order}{Lemma~5.1} in the calculations below. In the first truncation $Q=Q_*>a+b$ and $q=((1+\rho)Q_*-a-b)/\rho$, giving (D5), equivalently
\eqblock{P<(1-a)g+Q_*(1-g+\lambda\delta).}
In the second truncation $Q=q\ge\max\{1-a,(1+b)/2\}$, giving $P<q(1+\lambda\delta)$. Both require (I$'$).\par
To control the sum of squares write\par
\eqblock{ S(E)=(\mu+E/p)(M-1)/U+A/M .}
If $e\le E$, the conditional mean of $W$ given inclusion of the smallest entry is $\mu-U(\sigma-A/M)/(M-1)$, and the probability of inclusion is $p$. Thus
\eqblock{E\ge e\ge p\left[\frac U{M-1}(\sigma-A/M)-\mu\right],\qquad
 \sigma\le S(E).} Assume also that $u\ge u_0>0$, $x\ge\mathbb E[W_-^2]$ and\par
$h\ge\max\{p(\sigma-A/M),(1-p)(a+A/M)\}$. Dividing \paperref{s3:Aneg}{(A$-$)} by $u$ and then bounding the resulting terms gives\par
\eqblock{ d\le H+\frac{A^2}M+\frac{M-1}{pU}
 \frac{(Mh-\mu)(\mu u_0+E)/(M-1)+\mu E+x}
 {u_0-(\mu u_0+E)/(Mh)}.\qquad\text{(V')}}
Indeed $\operatorname{Var}W=pU(d-H-A^2/M)/(M-1)$. After division by $u$, use $e/u\le E/u_0$ and $\mathbb E W_-^2/u\le x/u_0$ and collect the variance terms. We verify $Mh>\mu$ and positivity of the denominator in each application.\par
\Needspace{6\baselineskip}\pdfbookmark[2]{J.3 The lower interval for the ordinary pairs}{appJ3}\phantomsection\label{locJ.3}\headthree{J.3\quad The lower interval for the ordinary pairs}
In J.3 and J.4 fix a pair in $\Rzero$. First assume $k\ge11$ and $.20\le a\le\alpha$. Use $\alpha,\eta,L(a)$ and $z$ from \paperref{sec5c}{Section~5.3}. Put $q_1=1/(U+1)$. The extension of the tail sample gives
\eqblock{ z=e-a\delta\ge (1-q_1)\mathbb E(W_2)_-\ge0.}
Write $d_0=6.80$ for $k=11$ and $6.50$ otherwise. See \paperref{locH.5}{Section~H.5} for the list of rational comparisons in J.3 and J.4.\par
{\sffamily\bfseries\color{accent} The lower range $[.20,\alpha]$.} Since $L(a)\ge0$, any bound $\delta\le\theta w$ gives the following estimate, where $\theta$ denotes $\theta_\delta$ of Section~5.4.
\eqblock{P-(1-a)g\ge K=a-pA+w+z+L(a)(1-\theta)w .}
Take $Q_*=K/[(1+\lambda)w]$ in the first truncation. For $Q_*>a+b$ and (I$'$) at $t=(U-1)(rK/w-a-b)/U$, (D5) contradicts this lower bound.\par
If $w\ge.61$ or $z\ge.11$, set $\theta=1$, $B=.68$, $d'=d_0$. Since $a-pA<0$, the minimum of $K/w$ occurs among $(w,z)=(.61,0),(w_*,.11),(1,.11)$. Both tests pass for each choice.\par
On $w_*\le w\le.61$, $0\le z\le.11$, take $\theta=1-2/(5k)$. To see why, the failure events in the coupling above have intersection probability $\delta$. Applying Cauchy--Schwarz to their centered indicators, with squared operator norm $\gamma=(1-1/s)(1-q_1)$ from \paperref{s3:S}{(S)}, gives
\eqblock{\delta(1-u)\le\gamma u(1-\delta).}
Indeed the covariance is $\delta(1-u)$, and cancellation after squaring is valid unless this is zero, when the claim is immediate. Put $h_\theta=1+\lambda-\lambda\theta$. Direct substitution for the 23 pairs gives
\eqblock{\theta[1-.61(1-\gamma)h_\theta]\ge\gamma h_\theta.}
If $\delta>\theta w$ then $u<h_\theta w$, and the covariance bound would imply
$\theta w[1-(1-\gamma)h_\theta w]<\gamma h_\theta w$,
contrary to the displayed comparison. Thus $u\ge u_0=h_\theta w$ and $e\le E=a\theta w+z$.\par
Reverse the coupling by deleting a uniform label. On $W<0$, the conditional mean of $-W_2$ is $(1-1/s)W_--a-1/s$. Hence
\eqblock{ (1-1/s)\mathbb E[W_-^2]-(a+1/s)e
 \le \mathbb E[W_-(W_2)_-]
 =a\mathbb E(W_2)_-+(1-q_1)\mathbb E[(W_2)_-^2] .}
Set $p_2=(k-2)/M,\ f_2=(k-2)/(M-1),\ C_2=p_2(1-f_2)$. Apply (1) to $-W_2$ and take\par
\eqblock{ x=\frac{(a+1/s)E+az/(1-q_1)+z[z/(1-q_1)+f_2 A(1-p_2)]/C_2}{1-1/s}.}
This bounds $\mathbb E W_-^2$. Choose $B$ by $R=S(E)$, $h=p(S(E)-A/M)$ and $d'$ by (V$'$). The radius conditions, including $B\ge a$ and $h\ge(1-p)(a+A/M)$, and the tests $Q_*>a+b$ and (I$'$) hold on this rectangle.\par
\Needspace{6\baselineskip}\pdfbookmark[2]{J.4 The other intervals for the ordinary pairs}{appJ4}\phantomsection\label{locJ.4}\headthree{J.4\quad The other intervals for the ordinary pairs}
For the two ranges treated here use $B=.67$, so $R\ge\sigma$. In (V$'$) we can take $h=(1-p)(B+A/M)$ since
\eqblock{p(\sigma-A/M)\le p(R-A/M)=\frac{(k-1)(M-k)}{kM}(B+A/M)\le h.}
{\sffamily\bfseries\color{accent} The middle range $[\alpha,\eta]$.} Here $e\ge a\delta\ge\lambda(1-a)\delta$ and $a-pA\le0$. Thus the identity of Section~5.3, written as $P-(1-a)g=a-pA+(1-a)(1+\lambda)w+e-\lambda(1-a)\delta$, yields
\eqblock{\frac{P-(1-a)g}{(1+\lambda)w}\ge 1-a+\frac{a-pA}{(1+\lambda)w_*}=:Q_* .}
This affine threshold works for every $e\ge0$. Since $\eta<.50$, take $d'=6.20$. We have $Q_*>a+b$ and (I$'$) holds at $t=(U-1)((1+\rho)Q_*-a-b)/U$, contradicting the displayed bound by (D5).\par
{\sffamily\bfseries\color{accent} The upper range $[.60,.67]$.} Now $\mu\ge1-a$. Define
\eqblock{Q(e)=\frac{\mu+e}{1+\lambda e/a}.}
Since $a>\lambda\mu$, this increases from $\mu$. Thus if $Q(e)\ge(1+b)/2$ and (I$'$) holds for $q=Q(e)$, the second truncation gives
\eqblock{P<Q(e)(1+\lambda\delta)\le Q(e)(1+\lambda e/a)=P.}
For $e\le.08$ the test passes with $d'$ from (V$'$), $u_0=w_*$, $E=e$ and $x=E(E+f\mu)/C$ by (1) for $-W$. For $e\ge.08$ it passes with $d'=d_0$ at $Q(.08)$, hence at $Q(e)$. In this range $2Q(.025)>1+b$. The additional tests on $[\eta,.60]$ in \paperref{locH.5}{H.5} are cross-checks of the analytic argument in Section~5.4.\par
{\sffamily\bfseries\color{accent} Disjoint samples when $a\ge.60$ and $e\le.025$.} Take $E=.025$. Since $g=1-(1+\lambda)w+\lambda\delta$ and $\delta\le E/a$, we have $g<.62$. Use (V$'$) with $u_0=.38$ and $x=E(E+f\mu)/C$. Then (I$'$) holds with $q=.4$ and Cauchy--Schwarz gives
\eqblock{g\ge\frac{\mu^2}{\mu^2+pU(d'-H-A^2/M)/(M-1)}>.39.}
For the event $\mathcal B$ in \paperref{sec5d}{Section~5.4},
\paperref{s3:D}{(D)} gives
$\Pr(\mathcal B)\ge(1-g)(1-g_a)-s/(4U)$.
Using $F\ge\chi\Pr(\mathcal B)$ and
$1-g_a>g+\rho F-\lambda\delta\ge g+\rho F-\lambda E/a$ gives
\eqblock{F\ge\chi[(1-g)(g-\lambda E/a+\rho F)-s/(4U)],\qquad\chi=\frac{n-3k}{n-2k}.}
The right side minus $F$ has slope $\chi\rho(1-g)-1<0$ in $F$ and
is concave in $g$. It increases with $a$. At $F=.04$, $a=.60$,
substitution of the 23 pairs gives the following minima, both at
$(97,29)$.
\eqblock{\begin{array}{c|cc}
 g&.39&.62\\ \hline
 \text{minimum difference}&46235041/7729254000&3686281/3864627000
\end{array}}
Both are positive, so $F>.04$. Write $T_0=(1+b)/2$. Since $a+b\ge T_0>q$ and $g\ge g_a$, truncation gives
\eqblock{P\le T_0(g+g_a)+q\rho F<T_0(1+\lambda e/a)-(T_0-q)\rho\cdot.04.}
Here $a>\lambda T_0$, and $\mu-T_0+(T_0-q)\rho\cdot.04$
decreases with $a$ since $\rho\cdot.04<1$. At $a=.67$ its minimum
over the 23 pairs is $59/184800$ at $(37,11)$. Thus the last upper
bound is less than $\mu+e=P$, a contradiction. This proves $a>.67$.\par
\Needspace{6\baselineskip}\pdfbookmark[2]{J.5 The pair (27,8)}{appJ5}\phantomsection\label{locJ.5}\headthree{J.5\quad The pair (27,8)}
At $(27,8)$ the small-entry argument in Section~5.1 gives $a>.27$. Suppose $a\le.60$. By Lemma~4.3,
$d\le7.18$, $\sigma\le1.505$ and $w=\beta\ge w_*=.302$. Throughout this section $e$ and $g$ refer to $W=1+Z_1$ in Section~5.2, so the second label is absent. Here
\eqblock{M=25,\quad U=18,\quad p=7/25,\quad f=7/24,\quad
 \lambda=7/19,\quad \rho=9/4,\quad b=A/17.}
Recall that $1-g+\lambda\delta=(1+\lambda)w$. Adding one uniformly chosen tail label to a six-set, as in Section~5.3, gives $\delta\le w\le1-g$ and $a\delta\le e$.

\par\smallskip\noindent\emph{The first truncation on $[.27,.45]$.}
Write $z=a-.27\in[0,.18]$ and choose
\eqblock{
\begin{array}{c|cc}
 & E & Q_*\\\hline
 e\le.087 & .087 & .522+.4z\\
 e\ge.087 & .087+y & .535+.4z+2y,\qquad y=\min\{e-.087,.013\}.
\end{array}}
Either choice works at equality. In each row $Q_*>a+b$ and $a>\lambda Q_*$ by the endpoint values. Put $Q=Q_*$ and clear the denominator in (D5) of
\paperref{sec5d}{Section~5.4}. Define
\eqblock{\Delta=P-(1-a)g-Q(1+\lambda)w
 =\mu-Q+e+(Q-1+a)g-\lambda Q\delta.}
Since $(1+\lambda)w>0$, (D5) would imply $\Delta<0$.
We prove $\Delta\ge0$ for both rows.

If $Q\ge1-a$, then $g\ge0$ and $a\delta\le e$ give $a\Delta\ge a(\mu-Q)+(a-\lambda Q)e$. In the first row $\mu-Q=.68(.18-z)\ge0$. In the second row $e\ge E$, so
\eqblock{a\Delta\ge a(\mu+E-Q)-\lambda E Q\ge1569/380000.}
The last expression before the numerical bound is concave in each of $z,y$ separately. Its minimum follows by testing the four corners of $[0,.18]\times[0,.013]$.

If $Q\le1-a$, write
\eqblock{\Delta=a-pA+e+(1-a-Q)(1-g)-\lambda Q\delta.}
In the first row substitute $1-g=(1+\lambda)w-\lambda\delta$
and use $w\ge w_*$ to get
\eqblock{\Delta\ge a-pA+(1-a-Q)(1+\lambda)w_*+e-\lambda(1-a)\delta.}
The first three terms are affine in $z$ with sum at least $213/593750$. The last two have nonnegative sum since $a>\lambda(1-a)$. In the second row use $1-g\ge\delta$ to get
\eqblock{\Delta\ge a-pA+e-[(1+\lambda)Q-1+a]\delta.}
Here $1-a<(1+\lambda)Q<1$, so $\delta\le e/a$ and $e\ge E$ yield
\eqblock{a\Delta\ge a(a-pA)+E[1-(1+\lambda)Q]\ge71/593750.}
Indeed, the lower bound is increasing in $z$ and concave in $y$. Thus (D5) is impossible in both rows.

It remains to verify (I$'$) for the first truncation. With $D=d'$, put
\eqblock{\begin{gathered}
 t=\frac{17}{18}\left(\frac{13}4 Q-a-b\right),\qquad R=\frac{17B+A}8,\\
 \Psi=(R+B)[3t^2+(A-R)t]-(R+t/8)(D-H+BA).
\end{gathered}}
The test is $\Psi>0$. If $e\le.10$ then $e\le E$. Take $B=.58$, $h=(1-p)(B+A/25)$, $u_0=w_*$ and $x=E(E+f\mu)/C$ by (1) for $-W$. Use the right side of (V$'$) for $D$, with denominator $J=u_0-(\mu u_0+E)/(25h)$. The requisite affine comparisons at the corners give
\eqblock{R-S(E)\ge\frac{17}{3360},\qquad
 h-p(S(E)-A/25)\ge\frac{301}{3750},\qquad
 25hJ\ge\frac{156721}{50000}.}
In particular $25h>\mu$. If $e\ge.10$ take the second row at $y=.013$, with $B=.64$ and $D=7.18$. Then $R\ge1.505+11/800$.

The table groups terms by the power $j$ of $y$. It bounds the coefficients of $25hJ\Psi$ from below in the first two ranges, and those of $\Psi$ in the last. Unlisted coefficients vanish.
\eqblock{
\begin{array}{c|c|rrrrr}
e&j&1&z&z^2&z^3&z^4\\\hline
{}[0,.087] &0&.11&21&5&.48&.013\\
{}[.087,.10] &0&1&22&5&.48&.013\\
 &1&27&143&21&.82&0\\
 &2&62&29&1&0&0\\
 &3&-433&-28&0&0&0\\
{}[.10,\infty)&0&.16&6&2&.19&0
\end{array}}
Since $0\le y\le.013$, both $62-433y$ and $29-28y$ are positive. Thus $\Psi>0$ throughout, proving the desired contradiction.

\Needspace{28\baselineskip}\par\smallskip\noindent\emph{A single truncation on $[.45,.60]$.}
As in Section~5.4 put $Q(e)=(\mu+e)/(1+\lambda e/a)$. Here $a>\lambda\mu$, $\mu>1-a$ and $2\mu>1+b$. Set $e_*=.116$, $e'=\min(e,e_*)$, $q=Q(e')$. Since $Q$ increases, the second truncation gives $P<q(1+\lambda\delta)\le P$ once (I$'$) holds. We prove the latter by another coefficient comparison.\par
Write $t=17q/8$, $R=(17B+A)/8$ and
\eqblock{\Phi=3t^2+(A-R)t-(R+t/8)(D-H+BA)/(R+B).}
For $e\ge e_*$ take $B=.623,D=7.18$, giving $R\ge1.505125$. For $e\le e_*$ take $B=.60$, $L=25(1-p)(B+A/25)$ and
\eqblock{u_0=(1+\lambda)w_*-\lambda e/a,\quad
 J=u_0-(\mu u_0+e)/L.}
Then $1-g\ge u_0$ by $\delta\le e/a$. The endpoint bounds $R-S(e)\ge181/3360$, $L/25-p(S(e)-A/25)\ge73/750$, $L\ge11.844$, $u_0>.318$ and $\mu<.60$ give $J>.28$. Thus take $D$ from (V$'$) with $h=L/25$, $E=e$, $x=e(e+f\mu)/C$.\par
Set $a=.45+.15X$ and $e'=.116Y$. For the two respective choices at small and large $e$ define
\eqblock{\Pi_-(X,Y)=(a+\lambda e')^2aLJ\Phi,\qquad
 \Pi_+(X)=(a+\lambda e_*)^2(R+B)\Phi\big|_{Y=1}.}
These are polynomials of bidegree $(6,4)$ and degree $5$, since $L/(R+B)=144/25$ for the first choice. Write $\Pi_-=\sum c_{ij}X^iY^j$. Direct expansion gives
\eqblock{c_{0j}+\sum_{i>0}\max(c_{ij},0)<-b_j,\qquad
 (b_1,b_2,b_3,b_4)=(.59,.54,.08,.002).}
Thus $\Pi_-(X,Y)\ge \Pi_-(X,1)$ on the unit square. The endpoint polynomials have the coefficientwise lower bounds
\eqblock{\begin{aligned}
 \Pi_-(X,1)&\ge .007+.152X+.040X^2-.023X^3-.007X^4,\\
 \Pi_+(X)&\ge .101-.002X-.080X^2-.019X^3.
\end{aligned}}
In the first bound, $.023X^3+.007X^4\le.030X^2$ on $[0,1]$.
The second lower bound vanishes at $X=1$. The constant term of
$\Pi_+$ is $4935666596794423/48640000000000000>.101$, so the second
bound is strict throughout $[0,1]$. Hence $\Phi>0$ in both ranges.
This proves $a>.60$ for $(27,8)$.\hfill$\square$\par
\clearpage\def\where{Appendix K\quad The third largest weight}\phantomsection\label{appK}
\Needspace{6\baselineskip}\pdfbookmark[1]{Appendix K. The third largest weight}{auxk}\headtwo{Appendix K\quad Comparisons for the third largest weight}
\Needspace{6\baselineskip}\pdfbookmark[2]{K.1 The three parameter choices for Lemma 6.1}{auxk1}\phantomsection\label{locK.1}\headthree{K.1\quad The three parameter choices for Lemma 6.1}
We verify the hypotheses of the \paperref{triplecomparison}{three-label
comparison} for Lemma~6.1. As in Section~6.3, use $\gamma=1$,
$\bar\rho=5/2-4q$ and $\lambda_0=(1-q)(100p-9)/49$. In the exchange
criterion of Section~6.2 set $d_*=9.44$, $J=J_0(1-2q)$ and $s=HJ$.
The three rows cover $.67\le a\le1$, $.35\le c\le a$.\par
\par\noindent\makebox[\linewidth][c]{\small\renewcommand{\arraystretch}{1.23}\setlength{\tabcolsep}{5.5pt}\begin{adjustbox}{max width=.996\linewidth}\begin{tabular}{@{}lllllll@{}}\toprule
Row & $a$ & $c$ & $B$ & $J_0$ & $H$ & $\kappa$\\\midrule
I & $[.67,.75]$ & $[.55,a]$ & $.85$ & $1.50$ & $1.24$ & $1$\\
II & $[.67,1]$ & $[.35,.55]$ & $.85$ & $1.47$ & $1.14$ & $1-p$\\
III & $[.75,1]$ & $[.55,a]$ & $1$ & $1.34$ & $1$ & $1-p$\\
\bottomrule\end{tabular}\end{adjustbox}}\par
From $3n\ge10k+1$, $n\le7k/2$ and $k\ge11$ we obtain\par
\eqblock{ \frac{25}{11}\le\frac73-\frac{2v}{3}\le w\le\frac52-v,\qquad
 v=qw,\quad 0<q\le.04,\quad .28\le p\le.30,\quad \rho\le5/2-4q .}
The lower bound on $p$ follows from $(k-1)/(7k/2-3)\ge.28$. The last inequality uses $\rho=w-v$ and $v\ge2q$.\par
We have $L_0\ge.02+q>0$. Section~6.3 gives $g_1\ge p$ and $g_c\ge F$.
In row I use $m=\min(r_1,r_2,r_3)$ and the trivial bound
$\delta_{ac}\le1$. In rows II and III, $.7a\ge.3(1+c)$ gives
$a\ge pA$, so $g_a\ge p$ and $\delta_{ac}\le1-p$. We can therefore
use $m=\min(r_2,r_3)$ and $\kappa=1-p$.\par
The first two rows have $c\le.75$, and the third uses $B=1$.
Thus $B\ge c$ throughout. In every row $R\ge(25/11)\cdot.85>1.92$ and
$s(1-q)c\ge1.34\cdot.92\cdot.96\cdot.35>(3/7)^2\ge\lambda\lambda_2$.
In (6.3), $r_1,r_2>0$ since $s\le1.86$, and
$s(1+b)=HJ_0[1+q(A-2)]$ gives $r_3\ge3-1.86\cdot1.04-2.5\cdot.24>0$.\par
\headfour{Exchange}
On the rectangle $25/11\le w\le5/2,\ 0\le q\le.04$ we have $1.5<t<2,\ 0<E<10,\ v\le.1,\ B+R>2.75$. In particular, $E\le 8.44+B+B^2/2$. For $z=a,c$ the derivative in Section~6.2 gives\par
\eqblock{\partial_z\Phi>1.35-.30-1/2.75^2>0.}
Indeed $2z-B\ge-.30$ and $vt<B$. For the other two variables use
the identity for $\Phi/t$ in Section~6.2.
Its derivative in $w$ is\par
\eqblock{ [1+2w(1-3q)]/J_0-D_0+E(J_0D_0^2-qB)/(B+wD_0)^2>0,}
since $.85\le D_0\le1.04$. The quotient $\Phi/t$ decreases in $q$ for fixed $w,a,c$. Indeed $D_0'=A-2B\ge0$ and the derivative of the fraction has numerator
$w(B+wD_0)+(J_0B-qw^2)D_0'>0$.
Thus for $\Phi>0$ it suffices to test the smallest $a,c$ in each row
at $w=25/11,\ q=.04$. The positive values in the table below give
$JT\le\rho F$ by Section~6.2.\par
{\sffamily\bfseries\color{accent} Reduction to vertices.} For fixed $p,q$, the function $G$ is jointly concave in $(a,c)$, since $m$ is the minimum of affine functions and $y$ is the maximum of affine functions. With the other variables fixed, $G$ is concave in $p$. In row I this follows from the convexity of $\lambda$ in $p$. In rows II and III use\par
\eqblock{ (1-p)y=\max\bigl(0,\ \max_{0\le i\le2}\{(i+1)p(1-q)-(1-p)sL_i\}\bigr).}
For fixed $p,a,c$, the function $G$ is also concave in $q$. Indeed, $sL_i$ is a concave quadratic and $s(1+b)$ is affine. It therefore suffices to take the four vertices of the region for $(a,c)$ and the two endpoints of each interval for $p,q$. Of the 16 evaluations in each row, the minimum always occurs at $p=.30,q=.04$.\par
\par\noindent\makebox[\linewidth][c]{\small\renewcommand{\arraystretch}{1.23}\setlength{\tabcolsep}{5.5pt}\begin{adjustbox}{max width=.996\linewidth}\begin{tabular}{@{}llll@{}}\toprule
Row & $\Phi$ at test point & $(a,c)$ minimizing $G$ & $\min G$\\\midrule
I & $>.087$ & $(.75,.75)$ & $139/87500$\\
II & $>.096$ & $(1,.35)$ & $2691727/875000000$\\
III & $>1.285$ & $(1,1)$ & $291/17500$\\
\bottomrule\end{tabular}\end{adjustbox}}\par
All the hypotheses of \eqref{s6:gain} now hold, giving
$\Delta\ge139/87500$. The file \texttt{checks/verify\_corners.py}
also evaluates the corners over the rationals.\par
\Needspace{6\baselineskip}\pdfbookmark[2]{K.2 The initial range and the two-label failure probability}{auxk2}\phantomsection\label{locK.2}\headthree{K.2\quad The initial range and the two-label failure probability}
We use the notation of Section~6.4 throughout K.2--K.5. Since
$(\mathbb E|W|)^2\le\mathbb E W^2$ and $\mathbb E|W|=\mu+2e$, we obtain\par
\eqblock{ 4\mu^2t(1+t)\le\operatorname{Var}W\le
 j(1-j)\frac M{M-1}\left(d_*-1-a^2-\frac{(1+a)^2}M\right).}
Taking the left endpoint for $a$ on the right and the right endpoint for $a$ in $\mu$ gives $t<1.3$ in all rows.\par
For $\mathcal R_0$ use $E=\lambda\mu t/a$. For $(27,8)$ and $\sigma\le u$, define\par
\eqblock{ d_1=a-c_0,\qquad d_p=\max\left\{a-c_0,\frac{1+pa-(s-p)u}{p-1}\right\}\quad(2\le p\le s).}
If $p\ge1$ deletions from $S$ lead to failure on inserting $1,a$, each deleted weight exceeds $W+a$ and is at most $c_0$. Also $W-1>p(W+a)-(s-p)u$. Thus $-W>d_p$. A uniform deletion leaves a uniform $(k-2)$-set, so averaging $p/s\le W_-\max_{1\le i\le s}i/(s d_i)$, valid also at $p=0$, gives the choice\par
\eqblock{ E=\lambda\mu t\min\left\{1/a,\ \max_{1\le p\le s}p/(s d_p)\right\}.}
\Needspace{6\baselineskip}\pdfbookmark[2]{K.3 Correcting the extension by the minimum}{auxk3}\phantomsection\label{locK.3}\headthree{K.3\quad Correcting the extension by the minimum}
For the event in the definition of $J_b$ in Section~6.5, write $m$ for the
chosen minimum label.\par
For $0\le l\le\sigma$ let $x_b=\mathbb E[\mathbf1_{\{m\notin S\}}(W_b)_+]$. Conditioning on $m\notin S$ yields
$x_b\ge C_l:=(1-j)[a-f(A-l)]$.
Since $(W_b)_+\le W_+$, for any $T_0\ge\E W_+^2$ Cauchy--Schwarz bounds the probability of the event defining $J_b$ below by $x_b^2/T_0$. On that event $\sigma-Z\ge a+l-W_b$. Thus\par
\eqblock{ J_b\ge(a+l)x_b^2/T_0-x_b\ge J:=(a+l)C_l^2/T_0-C_l
 \quad\text{if }C_l>0,\ (a+l)C_l>T_0.}
The last step uses monotonicity for $x_b\ge C_l$. Otherwise take $J=0$.\par
From the two lower bounds for $g+g_a$ in Section~6.5, substitute
$R=(U\theta F-J)/(U-1)$ and $g+g_a<1+E-\rho F$. Write\par
\eqblock{ \Delta_g=(a+h)\rho-\frac{U\theta}{U-1},\qquad
 \Delta_t=(1+h)\rho-\frac{2U\theta}{U-1},\qquad
 G=\frac{(a+h)(1+E)-P}{L}.}
Combining these bounds with the count for two distinguished labels yields\par
\eqblock{ g<G-\frac{\Delta_gF+J/(U-1)}{L},\qquad
 2P-(1+h)(1+E)+\Delta_t F+\frac{2J}{U-1}<0 . \qquad\text{(T10)}}
\Needspace{6\baselineskip}\pdfbookmark[2]{K.4 Bounds for the successful mean and the variance}{auxk4}\phantomsection\label{locK.4}\headthree{K.4\quad Bounds for the successful mean and the variance}
{\sffamily\bfseries\color{accent} The minimum weight and the mean of a successful tail sum.} Put $D=\sum_{\rm tail}x_i^2$. Given that $S$ contains the designated minimum, the mean of $W$ is $\mu-U(\sigma-A/M)/(M-1)$. This event has probability $j$ and its contribution to the expected negative part is at most $e$. Hence\par
\eqblock{ \sigma\le B(t)=(\mu+e/j)(M-1)/U+A/M . \qquad\text{(T1)}}
For $l\le\sigma\le u$ we have a contradiction if $B(t)<l$. Otherwise choose\par
\eqblock{ K\ge\max\{\min(B(t),u),(A+(U-1)c_0)/k\},\quad B_0=(kK-A)/(U-1).}
Given $D\le D_0$, write $E_0=D_0+B_0 A$. Apply (AT) of Section~3.2 with $R=K,\ B=B_0$. If a positive number $\theta$ satisfies\par
\eqblock{ (M-1)\theta^2-[k(K-A)+E_0/(K+B_0)]\theta-kK E_0/(K+B_0)>0 ,\qquad\text{(T3)}}
then $\mathbb E Y_+\le\theta F$. Initially use $D_0=d_*-1-a^2$.\par
{\sffamily\bfseries\color{accent} Tail variance.}
For the centered tail entries $x_i+A/M$, choose $\mu H\ge\max\{j(u-A/M),(1-j)(c_0+A/M)\}$. In K.4--K.5 write $\beta=1/(MH)$, $\alpha=(MH-1)/(M-1)$. By (1) for $-W$ and (A$-$) for $W$,\par
\eqblock{
 x:=\frac{\mathbb E W_-^2}{\mu^2}\le X(t):=\frac{t(t+f)}{j(1-f)},\qquad
 \frac{\operatorname{Var}W}{\mu^2}\le
 \frac{\alpha(1-g+t)+t+x}{(1-\beta)(1-g)-\beta t},}
provided the denominator is positive. For $MH>1$ the last fraction is increasing in $x$ and nondecreasing in $g$ (the derivative in $g$ has numerator $\alpha t+(1-\beta)(t+x)$). Its coefficient of $x$ is at least one, so the same substitutions bound $\mathbb E W_+^2/\mu^2=1+\operatorname{Var}W/\mu^2-x$.
For $0<g_H<1$ with $g\le g_H$ and $D_g(t):=(1-\beta)(1-g_H)-\beta t>0$, set\par
\eqblock{
 V(t)=\frac{\alpha(1-g_H+t)+t+X(t)}{D_g(t)},\qquad
 T(t)=1+V(t)-X(t).}
This gives the two moment bounds used in (6.5).\par
\Needspace{6\baselineskip}\pdfbookmark[2]{K.5 Verification on closed intervals}{auxk5}\phantomsection\label{locK.5}\headthree{K.5\quad Verification on closed intervals}
For each of the $23+2$ inputs of Lemma~6.2, split $[0,\sigma_*]$ at $.90$. Within each part consider a box
$[a_-,a_+]\times[t_-,t_+]\times[l,u]$, starting with the given range of $a$ and $0\le t\le1.3$. Subscripts $\pm$ on $A,\mu,h$ indicate evaluation at $a_\pm$. Initialize $D_0=d_*-1-a_-^2,\ g_H=1$ and lower bounds for $F,J$ at zero. Retain each improved bound in subsequent rounds.\par
{\sffamily\bfseries\color{accent} Exchange.}
Reduce $u$ by (T1) at $(a_-,t_+)$, since $B(t)$ decreases in $a$ and increases in $t$. If $u<l$ the box is empty. Put
$K=\max\{u,(A_++(U-1)c_0)/k\}$.
In (T3) use $K-A_-$ and bound $E_0/(K+B_0)$ at $A_+$. Indeed $B_0\ge c_0>A_+/(U-1)$, so $AB_0$ increases and $K+B_0$ decreases in $A$. Round the positive root up by integer square roots and check strict positivity at the resulting $\theta$.\par
{\sffamily\bfseries\color{accent} Count.}
Take $E=C\mu t$ with $C$ the coefficient of $\mu t$ in K.2 evaluated
at $a_-$ and the reduced $u$. This bounds $\lambda\delta$ since each
$d_i$ increases in $a$. We have $E\le\bar E=C\mu_-t_+$ and
$F\le\overline F=(1+\bar E)/(\rho+2)$. For either coefficient
$D_*\in\{\Delta_g,\Delta_t\}$ in (T10), let $d_0$ be its value at
$a_-$. Since $\theta$ is fixed on the box and $h$ increases with $a$,
we have $D_*\ge d_0$. Thus with the current lower bound $\underline F$,\par
\eqblock{D_*F\ge \min\{d_0\underline F,d_0\overline F\}.}
Check $C(1+h_+)<2$ and $C(a_++h_+)<1$.
The term $2P-(1+h)(1+E)$ equals
$\mu[2+(2-C(1+h))t]-(1+h)$. It increases in $t$ and decreases in
$a$, so take $(a_+,t_-)$. A positive lower bound for the left side
of the second inequality in (T10) excludes the box. If $d_0<0$ and
the terms apart from $\Delta_tF$ have lower bound $b>0$, then
$b+d_0F<0$ gives $F>b/(-d_0)$.\par
In the first inequality in (T10) the coefficient of $t$ in
$(a+h)(1+E)-P$ is $\mu[C(a+h)-1]<0$, so take $t_-$.
Subtract the constant lower bound for $\Delta_g F+J/(U-1)$ and
bound $g$ by the largest ratio of corresponding degree-two Bernstein
coefficients of this numerator and $L$ on $[a_-,a_+]$. The numerator
is quadratic and $L$ is positive affine, so the quotient is a weighted
average of the three ratios.\par
{\sffamily\bfseries\color{accent} Variance.}
Use $\mu_+H=\max\{j(u-A_-/M),(1-j)(c_0+A_+/M)\}$. Check $MH>1,\ 0<g_H<1,\ D_g(t_+)>0$. By (6.5), $P_*(t)\le0$ for the cubic\par
\eqblock{
 P_*(r)=((1+r)^2-g_H)D_g(r)
 -g_H[\alpha(1-g_H+r)+r+X(r)(1-D_g(r))].}
Exclude the box if all four Bernstein coefficients are positive. For width $w=t_+-t_-$ these are the two endpoint values and $P_*(t_-)+wP_*'(t_-)/3,\ P_*(t_+)-wP_*'(t_+)/3$.\par
Otherwise, $V$ and $T$ are nondecreasing. Indeed $D_g$ decreases,
$0<D_g<1$ and
$T=1+[\alpha(1-g_H+t)+t+X(t)(1-D_g)]/D_g$. Take
$T_0=\mu_-^2 T(t_+)$, $g_L=(1+t_-)^2/T(t_+)$, and bound $D$ in (6.5)
with $\mu_-,V(t_+),A_+$. Use (6.4) with $\bar E$ to improve
$\underline F$. Since $C_l$ increases with $a$, K.3 at $a_-$ gives
a common lower bound for $J_1,J_a$ whenever its two tests hold.\par
{\sffamily\bfseries\color{accent} Coverage.}
After eight inconclusive rounds or an unmet prerequisite, bisect the longer of the $a,t$ intervals relative to its initial length, choosing $t$ for ties. Both children are closed. The program \texttt{unified/Tail/tail.py} uses rational arithmetic with outward rounding of selected bounds to multiples of $2^{-22}$. It checks coverage by area and by scanning the strips between successive $a$-endpoints. The 50 initial boxes have $1{,}769$ terminal boxes, excluded by (T1), (T10) and the cubic in $27$, $657$ and $1{,}085$ cases respectively. The maximum depth is 17 and none remain unresolved.\par
Of the leaves, $1{,}347$ occur in the first row, $68$ in the second and $354$ in the third.
The program \texttt{recount.py} in the same directory reads
\texttt{tail\_JF.csv} and checks all subdivisions and strict margins.\par

\Needspace{32\baselineskip}{\sffamily\bfseries\color{accent}One terminal box for $(27,8)$.}
The first data row of \texttt{tail\_JF.csv} has path \texttt{UR}.
Taking the upper half of the $t$ interval and then the right half of
the $a$ interval in the lower $\sigma$ range gives\par
\eqblock{a\in[13/20,7/10],\qquad t\in[13/20,13/10],\qquad
         \sigma\in[0,9/10].}
Here $M=25$, $s=7$, $U=18$, $\rho=9/4$, $\lambda=7/19$ and $c_0=1/2$.
The bound (T1) at $(a_-,t_+)$ is $8639/2100$, so $u=9/10$ is
unchanged. The initial exchange uses\par
\eqblock{D_0=\frac{4283}{400},\qquad K=\frac{51}{40},\qquad
 B_0(A_+)=\frac12,\qquad
 \frac{D_0+A_+ B_0(A_+)}{K+B_0(A_+)}=\frac{4623}{710}.}
After these substitutions and division by $M-1$, the rounded
value of $\theta$ satisfies the test in (T3), since\par
\eqblock{\theta^2-\frac{831}{5680}\theta-\frac{78591}{28400}>0,
 \qquad \theta=\frac{7290859}{4194304}.}
In K.2 the maximum of $i/(s d_i)$ is $20/7$ at $i=3$, so
$C=\lambda\min\{20/13,20/7\}=140/247$. Thus\par
\eqblock{\begin{gathered}
 (\mu_-,\mu_+)=(269/500,131/250),\qquad(h_-,h_+)=(33/340,1/10),\\
 \bar E=C\mu_-t_+=\frac{1883}{4750},\qquad
 \overline F=\frac{1+\bar E}{\rho+2}=\frac{13266}{40375}.
\end{gathered}}
The initial correction is $J=0$. For the second test in (T10) we get\par
\eqblock{\begin{aligned}
 2P-(1+h)(1+E)&\ge 2\mu_+(1+t_-)-(1+h_+)(1+C\mu_+t_-)=\frac{198}{475},\\
 \Delta_t&\ge(1+h_-)\rho-\frac{2U\theta}{U-1}
 =-\frac{108084303}{89128960}.
\end{aligned}}
Since the lower bound for $\Delta_t$ is negative, use the upper bound on $F$.
The left side of the second inequality in (T10) is at least\par
\eqblock{\frac{198}{475}-\frac{108084303}{89128960}\cdot\frac{13266}{40375}
 =\frac{33097016601}{1799290880000}>0.}
This excludes the box in the first round.\par

\clearpage\def\where{Appendix L\quad The two shadow estimates}\phantomsection\label{appL}
\pdfbookmark[1]{Appendix L. Parameters for the shadow argument}{lclose}
\headtwo{Appendix L\quad Parameters for the shadow argument}
For $k=8$ we apply the \paperref{triplecomparison}{three-label
comparison} of Section~6.1 to the two rows of
\paperref{s7:count}{Proposition~7.1}. With $A=1+a+c$ use
$M=24$, $U=17$, $p=7/24$, $q=1/18$, $\rho=17/8$,
$\lambda=7/18$, $\lambda_2=6/19$ and $b=A/16$.
Here $\lambda_0=\lambda$ and $\bar\rho=\rho$. Section~7 gives
$g_1\ge p$ in both rows and $g_a\ge p$ in row II. After the direct
count for large $F$ in row II, the remaining cases satisfy
$g_c\ge\gamma F$ and $\delta_{ac}\le\kappa$ with
$(\gamma,\kappa)=(1,1)$ in I and $(17/14,.634)$ in II.
Thus we use $m$ as in \eqref{s7:gain}.
Choose $B\ge c$, $s>1$, $H\ge1$ and put $J=s/H$.
In both rows $L_0\ge.08+q>0$ and
$s(1-q)c>(17/18)\cdot.38>\lambda\lambda_2$, giving \eqref{s6:fail}.
The exchange criterion in Section~6.2 gives $J\E(Z_7-b)_+\le\rho F$ if
\[
\begin{gathered}
 R=2B+A/8\ge\sigma,\qquad E=d_*-1-a^2-c^2+BA,\qquad t=2/J,\\
 \Phi(t)=\tfrac{23}8t^2+(A-R)t-\frac{R+t/8}{B+R}E>0 .
\end{gathered}
\]
To apply \eqref{s6:gain} it remains to check $R\ge\sigma_*$,
$\Phi>0$, the signs of the three $r_j$, and $G>1/2500$.\par
\medskip\noindent\textit{Row I.}
Take $B=.70,\ J=1.45,\ s=1.80,\ H=s/J$.
Then $R>1.588$ and $\Phi(t)$ is increasing in $a,c$ by the derivative in Section~6.2, since $2c\ge B$, $E<9$ and
$(1-1/8)t>(.70/8)\cdot9/(2.1)^2$.
At $(.60,.50)$ it exceeds $.34$.
The $r_j$ are affine and $G$ is concave in $(a,c)$.
Substitution of $a=.60,.70$ with $c=.50,a$ gives $r_j>0$ and
$\min G=21103/417600$ at $(.70,.70)$.

\medskip\noindent\textit{Row II.}
Here we vary the parameters continuously. With $z=1-a,\ u=c-.38$, take
\[
\begin{aligned}
 B&=1.02875+.12z-1.15z^2,\\
 s&=1.30-.70z+1.25z^2-.23u,\\
 H&=1.179-.46z+.76z^2-.266u .
\end{aligned}
\]
Then $R=2.355+2.3z(.05-z)+u/8\ge\sigma_*$.
As $u\le.62-z$, $H-1\ge .01408-.194z+.76z^2>0$ by the discriminant.
Set $Y_0=0$ and $Y_i=i\lambda-sL_{i-1}$ for $1\le i\le3$.
The tests reduce to the signs of $B-c,s-1,r_1,r_2,r_3$ and
\[
\begin{aligned}
 \Psi&=(B+R)s^2\Phi(t)
 =(B+R)(\tfrac{23}2H^2+2Hs(A-R))-(Rs+H/4)sE,\\
 G_{ij}&=s\mu-1+\lambda-.634Y_i+pr_j,\quad
 0\le i\le3,\quad j=2,3.
\end{aligned}
\]
Indeed $G=\min_{i,j}G_{ij}$. Substitute $z=.30X,\ c=.38+(a-.38)Y$
on the unit square, which covers the entire trapezoid.
For $\sum p_{ij}X^iY^j$ of bidegree $(m,n)$ use the coefficients
\[
 b_{uv}=\sum_{i\le u,\ j\le v}p_{ij}
 \frac{\binom ui\binom vj}{\binom mi\binom nj}.
\]
The Bernstein basis is nonnegative and sums to one. The smallest
coefficients in the five groups, computed by
\texttt{unified/Three\_heads/combined.py}, are
\[
\begin{array}{ccccc}
 B-c & s-1 & r_1,r_2,r_3 & \Psi & G_{ij}\\ \hline
 23/800 & 869/10000 & 2557/4000 & 576615813/16000000000 & 9929/24000000
\end{array}
\]
The program also recovers them by clearing denominators as in
\paperref{Msign}{Appendix~M.2} and dividing by the corresponding
binomial coefficients. Since $9929/24000000>1/2500$,
\eqref{s6:gain} gives $\Delta>1/2500$ in both rows. This proves the
proposition by \eqref{s6:count}.
\clearpage\def\where{Appendix M\quad Finite verification}\phantomsection\label{verification}
\pdfbookmark[1]{Appendix M. Finite verification and external inputs}{mverification}
\headtwo{Appendix M\quad Finite verification and external inputs}
The files accompanying this paper contain both the data and the tests of
the inequalities used above. The sign tests use rational arithmetic or scaled integers. For a convenient
entry point, run \texttt{python -B run\_all.py} from the verification directory
with assertions enabled. We describe the separate roles of the calculations.

\pdfbookmark[2]{M.1 Integer certificates for small samples}{headM1}\headthree{M.1\quad Integer certificates for small samples}
We include integer proofs for the following inputs, following the
branch-and-cut method of Hartke and Stolee~\cite{HS}. The target $T$
is the required number of nonnegative sets. Two targets below the star
size are used for complementary samples in Appendices E and F.
\begin{center}\small
\begin{tabular}{@{}lrrr@{\qquad}lrrr@{}}
\toprule
$(n,k)$ & $T$ & Nodes & Leaves & $(n,k)$ & $T$ & Nodes & Leaves\\
\midrule
$(7,2)$&6&1&1 & $(16,5)$&1,287&541&271\\
$(11,3)$&45&9&5 & $(17,5)$&1,820&863&432\\
$(13,4)$&210&45&23 & $(18,5)$&2,380&419&210\\
$(14,4)$&286&51&26 & $(19,5)$&3,060&241&121\\
$(15,4)$&364&47&24 & $(23,6)$&26,334&5,319&2,660\\
\bottomrule
\end{tabular}\end{center}
Suppose fewer than $T$ sums are nonnegative. Make the signs strict as in
Section~2 and order the centered weights $x_1\ge\cdots\ge x_n$. Write
a set as an increasing tuple and compare tuples coordinatewise. At each
branch, test the sign of a set. The union $P$ of the principal downsets
generated by positive sets on the path consists of positive sets. Thus
$S$ is forced negative whenever $|P\cup{\downarrow}S|\ge T$.
Intersections of principal downsets are obtained by taking coordinatewise
minima. We count such downsets recursively according to whether the last
coordinate reaches its upper bound.

At a leaf, either $|P|\ge T$ or the file supplies a nonempty positive
integer combination $a$ of signed incidence vectors of sets whose signs
are known on the path or forced by the preceding test. The sign is chosen so
that $a\cdot x>0$. The verifier checks $n\sum_{i\le j}a_i\le j\sum_i a_i$
for every $j$. Writing $\bar a=\sum_i a_i/n$ gives the contradiction
\[
  a\cdot x=\sum_{j=1}^{n-1}(x_j-x_{j+1})\sum_{i=1}^j(a_i-\bar a)\le0.
\]
The two verifiers in \texttt{finite} use inclusion--exclusion and direct
enumeration, respectively. A third count in \texttt{union\_check.py}
splits the downsets according to the largest selected label.
The direct enumeration checks all
$100{,}947$ six-sets for $(23,6)$. Grouping reduces $(21,6)$ to $(7,2)$
and $(22,6)$ to $(11,3)$.

\paragraph{One complete leaf.}
For $(7,2)$ the pairs $(3,4),(3,5),(4,5),(2,6),(1,7)$ have
downset sizes $6,9,10,9,6$. With $T=6$ all five are forced negative
at the root. With multipliers $1,1,1,2,2$ their negative incidence
vectors sum to $(-2,\ldots,-2)$, which has dot product zero with every
centered population. This is the entire one-node certificate.

\paragraph{Scope.}
The five $k=7$ inputs in Section~2.5 are separate results of
Hartke and Stolee~\cite[Table~3 and Section~4.2]{HS}. The exact checks
reported here do not certify the floating-point computations in that work.
\Needspace{25\baselineskip}\pdfbookmark[2]{M.2 Inequalities with real parameters}{headM2}\phantomsection\label{Msign}\headthree{M.2\quad Inequalities with real parameters}
Terminating decimals are exact. On $[l,h]$ substitute
$x=(l+hz)/(1+z)$ in a polynomial of degree at most $d$ and multiply
by $(1+z)^d$. Nonnegative coefficients with positive constant and
degree-$d$ terms certify strict positivity on the closed interval.
On boxes repeat in each variable, requiring positive corner coefficients.
On $[l,\infty)$ translate by $l$ and require nonnegative coefficients
with positive constant. A zero polynomial certifies only a weak inequality.
Check denominator signs separately, including the domain conditions
before cancellation. A second calculation uses Bernstein coefficients
on the unit box.

For the finite comparison in Section~6 we round outwards, bounding
square roots by integer comparisons. At each split the closed
children cover the parent. Each terminal box gives a contradiction.

The directory \texttt{unified} follows the reduction in Section~2,
the sign tests in Sections~4--7 and the shared estimates in the
appendices. For example, in Section~4 the same three tests cover all
23 pairs with $k\ge11$. Of the 468 terminal rectangles, 115 close by
covariance, 17 by the probability bound and 336 by the joint variance
test. The directory \texttt{trace} lists the substitutions and domains
for 6,308 calls in the accompanying A--F computations, including
additional comparisons. The sign of each denominator before cancellation
is a separate hypothesis. For the tail estimate used in E and F, see the \paperref{locE.5proof}{proof of E.5.1}.

Among the 1,533 boxes in H.4, 144 straddle a change of sign in
row \texttt{T}. In 48 of these its multiplier vanishes.
There are $16(1533+144-48)=26{,}064$ active vertices and $78{,}192$
strict signs. In H.5 the verifier compares the 828 sign domains with
the required closed intervals. Monotonicity reduces the ray $e\ge.08$
to its left endpoint.
For $(27,8)$, \texttt{shortcut.py} and \texttt{outer.py} check the two
polynomial arguments in Sections~5.5 and J.5. For Lemma~6.2,
\texttt{recount.py} checks coverage and a rational margin on each of the
1,769 leaves. The separate file \texttt{order\_check.py} checks the three partial sums in Lemma~5.1,
the quadratic estimate in Section~5.4 and each of the 23 rows it uses. These tests concern the inequalities obtained after the
sampling arguments.

\pdfbookmark[2]{M.3 A restricted check for seven-sums}{headM3}\headthree{M.3\quad A restricted check for seven-sums}
For the five seven-sum inputs, \texttt{six\_values.py} checks the
star bound for populations with at most six distinct real weights,
over all 221,397 compositions into six contiguous nonempty blocks.
Adjacent blocks may have equal values. This calculation does not
supply the unrestricted results cited in Section~2.5.
\Needspace{8\baselineskip}
\headthree{Files for the calculations}
\noindent The verification files accompany the paper in the \texttt{anc} directory.
The archive includes integer trees, rational coefficients,
subdivision data, source code, instructions and run transcripts.
All input data for the checks are included. No external solver
is needed. The five unrestricted seven-sum counts remain external inputs.

\end{extended}

\begin{thebibliography}{10}\setlength{\itemsep}{6pt}
\bibitem{FC} L. Fan, Y. Chen, A proof of the Manickam--Mikl\'os--Singhi conjecture,
preprint (2026), \ax{2611.41040}.
\bibitem{HS} S.G. Hartke, D. Stolee, A linear programming approach to the
Manickam--Mikl\'os--Singhi conjecture, \emph{European J. Combin.}
\textbf{36} (2014) 53--70.
\href{https://doi.org/10.1016/j.ejc.2013.06.047}{doi:10.1016/j.ejc.2013.06.047}.
For the table and section numbers cited here, see the preprint
\emph{A branch-and-cut strategy for the Manickam--Mikl\'os--Singhi conjecture},
\ax{1302.3636}.
\bibitem{IKT} E. Iarovikova, A. Kupavskii, A. Tian, Proof of the MMS conjecture,
preprint (2026), \ax{2612.08455}.
\bibitem{Ka} G.O.H. Katona, A theorem of finite sets, in \emph{Theory of Graphs},
Proc. Colloq. Tihany, 1966, Academic Press, New York, 1968, pp.~187--207.
\bibitem{Kr} J.B. Kruskal, The number of simplices in a complex,
in \emph{Mathematical Optimization Techniques}, University of California Press,
Berkeley, 1963, pp.~251--278.
\bibitem{Liu} S. Liu, A sharp bound for weighted Bernoulli sums at their means,
preprint (2026), \ax{2612.17934}.
\bibitem{old} S. Liu, Disjointness and slice moments in a proof of the Manickam--Mikl\'os--Singhi conjecture, unpublished manuscript.
\bibitem{MM} N. Manickam, D. Mikl\'os, On the number of non-negative partial sums
of a non-negative sum, in \emph{Combinatorics (Eger, 1987)},
Colloq. Math. Soc. J\'anos Bolyai \textbf{52} (1988) 385--392.
\bibitem{MS} N. Manickam, N.M. Singhi, First distribution invariants and EKR theorems,
\emph{J. Combin. Theory Ser. A} \textbf{48} (1988) 91--103.
\href{https://doi.org/10.1016/0097-3165(88)90077-5}{doi:10.1016/0097-3165(88)90077-5}.
\bibitem{WL} J. Wen, B. Lv, Counting nonnegative $k$-sums: The Manickam--Mikl\'os--Singhi
conjecture and beyond, preprint (2026), \ax{2612.12625}.
\end{thebibliography}
\end{document}